\documentclass[12pt,a4paper]{article}

\usepackage{amsmath,amssymb,amsthm}
\usepackage{xcolor,needspace}
\usepackage[hidelinks,bookmarksdepth=2]{hyperref}
\hypersetup{
  pdflang={en},
  pdftitle={Self-commutators and sharp factor norms in the Jiang–Su algebra}
}

\theoremstyle{plain}
\newtheorem{theorem}{Theorem}[section]
\newtheorem{lemma}[theorem]{Lemma}

\newtheorem{corollary}[theorem]{Corollary}
\newtheorem*{theorem*}{Theorem}
\newtheorem{maintheorem}{Theorem}

\newtheorem{maincorollary}{Corollary}[maintheorem]

\theoremstyle{definition}

\newtheorem{example}[theorem]{Example}
\newtheorem{mainexample}[maincorollary]{Example}

\theoremstyle{remark}

\theoremstyle{plain}

\newcommand{\frontsubsection}[2]{%
  \subsection*{#1}%
  \addcontentsline{toc}{subsection}{#1}%
  \hypertarget{#2}{}}
\definecolor{blueplot}{HTML}{235E86}
\definecolor{redplot}{HTML}{A24C2B}

\newcommand{\nc}{\mathcal{Z}}
\newcommand{\JSdisplay}[1]{\[#1\]\par}
\newcommand{\topic}[1]{\subsubsection*{#1}}
\newcommand{\smalltopic}[1]{%
  \par\smallskip\Needspace{3\baselineskip}%
  \noindent\textit{#1}\par\nobreak}
\newcommand{\runinheading}[1]{\paragraph*{#1}}

\title{Self-commutators and sharp factor norms in the Jiang–Su algebra} 

\author{Bernhard Burgstaller
\thanks{Departamento de Matematica, 
Universidade Federal de Santa Catarina,  
CEP 88.040-900, 
Florianópolis-SC, 
Brasil
\newline
Email: \href{mailto:bernhardburgstaller@yahoo.de}{\nolinkurl{bernhardburgstaller@yahoo.de}}
\newline
URL: \href{http://mathematik.work/bernhardburgstaller/index.html}{\nolinkurl{http://mathematik.work/bernhardburgstaller/index.html}}}}
\date{04. December 2026}

\begin{document}

\maketitle
\begingroup\setlength{\leftmargini}{.5\leftmargini}
\begin{abstract}Let $h$ be a self-adjoint element of the Jiang–Su algebra $\nc$ with normalized trace $\tau$. We show that $h=zz^*-z^*z$ has a solution $z\in\operatorname{her}(|h|)$ if and only if $\tau(h)=0$. When the tracial distribution is symmetric, we determine the infimum of $\|z\|^2$ and the infimum of the product of the norms of ordinary commutator factors. We construct an explicit $H\in Z_{2,3}$ with Lebesgue distribution whose image in every trace-compatible finite building block lies at positive distance from all finite sums of commutators. Its image $h$ in $\nc$ is a single self-commutator. For this same $h$ we study simultaneous decompositions of its positive and negative parts. Above the critical sum of squared norms we determine the full range of the first factor’s trace contribution. In the tracial factor we compute sharp bounds for upper spectral sums. At the critical sum we obtain an exact decomposition in $\nc$ with three prescribed factor norms.\end{abstract}
\endgroup
\tableofcontents
\paragraph*{ \rm
{\textit{2020 Mathematics Subject Classification.} 46L35, 47B47.} 
}
\clearpage
\section*{Introduction}\phantomsection\addcontentsline{toc}{section}{Introduction}
Write $[x,y]=xy-yx$ and set $\Gamma(z)=[z,z^*]$. Every trace vanishes on $\Gamma(z)$. To solve $\Gamma(z)=h$ for a given element of $\nc$ one must find a single factor. Trace-zero elements admit finite commutator decompositions \cite{ng,ng-robert}. The proof in Section~\ref{th1} starts with the tracial distribution of $h$ and constructs a factor inside its hereditary subalgebra.

The distinction between one commutator and a sum already arises in the inductive-limit description of the Jiang–Su algebra. Jiang and Su constructed their simple unital projectionless algebra from prime dimension-drop algebras \cite{jiang-su}. For a finite building block, evaluation at each fibre gives a trace against which every finite sum of commutators vanishes. The limit has a unique tracial state. In Theorem~C a single element detects this difference quantitatively. In every trace-compatible target of matrix size \(d\) its distance from all finite commutator sums is at least \(1/(32d^4)\), whereas its image in the limit has an exact self-commutator representation.

Ng showed that each trace-zero element of \(\mathcal Z\) is a sum of at most five commutators \cite{ng}. For a unital pure algebra with compact primitive ideal space and strict comparison of full positive elements by traces, Ng and Robert express each element annihilated by all bounded traces as a sum of three ordinary commutators with norm control \cite[Theorem~4.10]{ng-robert}. For a self-adjoint element of \(\mathcal Z\), Theorem~A produces a single self-commutator and places its factor in \(\operatorname{her}(|h|)\). The ambient algebra matters here. Wen, Fang and Yao proved that every self-adjoint trace-zero element in a type~\(\mathrm{II}_1\) factor is a self-commutator \cite{wen-fang-yao}. Applied after taking the tracial weak closure, their result locates a factor in that closure. The hereditary conclusion in Theorem~A is a norm-algebra statement about the original element. Cui and Ma show that an element annihilated by all tracial states of a simple unital real-rank-zero algebra is a single ordinary commutator when its tracial state space is nonempty, it has strict comparison of projections, and it has either a unique trace or stable rank one \cite{cui-ma}. The projectionless algebra \(\mathcal Z\) lies outside that real-rank-zero setting. For a general, possibly non-self-adjoint trace-zero element of \(\mathcal Z\), the conclusion here is the two-term formula of Corollary~A.1.

The norm questions enter even when existence is known. For traceless self-adjoint matrices, Fong estimated the minimum of \(\|z\|^2\) over all self-commutator factors \(z\) \cite{fong}. For an element with symmetric tracial distribution, Theorem~B calculates the infima over exact representations of that same element. Prescribing the initial and final positive sums leads to the equivalence of positive elements studied by Cuntz and Pedersen \cite{cuntz-pedersen} and to Robert’s comparison by traces \cite{robert}. Theorems~D–H ask what further information is available once the individual factor norms or their trace contributions are prescribed. The Hopf line bundle in Theorem~E shows that attainment of the least sum of squared norms can depend on the algebra. For the fixed uniformly distributed element, three prescribed critical squared norms are attained within \(\mathcal Z\). Whether two suffice there for every prescribed critical split remains open, even though Theorem~G realizes two in the tracial von Neumann algebra.

If $a=h_+$ and $b=h_-$, a \emph{simultaneous decomposition} is a family $(v_j)$ satisfying
\JSdisplay{\begin{gathered}[c]
a=\sum_j v_jv_j^*,\\
b=\sum_j v_j^*v_j,\qquad v_j\in\overline{a\nc b}.
\end{gathered}}
Since $ba=0$, we have $v_i v_j=0$ for all $i,j$, and hence $h=\sum_j\Gamma(v_j)$. Prescribing both positive sums of products imposes additional conditions on the factors in the equation $h=\Gamma(z)$.

\runinheading{The fixed element.} For relatively prime $p,q$ we write
\JSdisplay{Z_{p,q}=\left\{\begin{gathered}
F\in C([0,1],M_p\otimes M_q):\\
F(0)\in M_p\otimes1_q,\\
F(1)\in1_p\otimes M_q
\end{gathered}\right\}.}
Fix a unital embedding $\iota_0:Z_{2,3}\hookrightarrow\nc$ for which $\tau$ pulls back to the integrated normalized matrix trace. Section~\ref{modelH} constructs an explicit $H=H^*\in Z_{2,3}$. Its image $h_0=\iota_0(H)$ satisfies
\JSdisplay{\begin{gathered}[c]
\tau(f(h_0))=\int_{-1/2}^{1/2} f(u)\,du\\
(f\in C([-1/2,1/2])).
\end{gathered}}
We also write \(A=\mathcal Z\). In statements concerning this copy, both the element and the embedding are fixed before the factors are chosen. Statements involving other embeddings specify the quantifier. For a general $h$ we use $R$ for its norm. In the fixed model, $R=1/2$ and $\tau(a)=\tau(b)=1/8$. In $M=\pi_\tau(\nc)''$ the support projections $p=s(a)$ and $q=s(b)$ each have trace $1/2$. The normalized trace on either corner is $\sigma=2\tau$. We write $\operatorname{her}(c)=\overline{c\nc c}$ for $c\in\nc_+$ and set $d_\tau(c)=\tau^{**}(s(c))$.

The last two theorems use upper spectral sums in the two finite corners just described. For positive \(X\), the variational formula of Fack and Kosaki identifies \(\Phi_X(s)\), the integral of the decreasing quantile over \([0,s]\), with the supremum of \(\sigma(eX)\) over projections \(e\) of normalized trace \(s\) \cite[Lemma~4.1]{fack-kosaki}. Subadditivity makes the excess \(\Phi_{B_1}(s)+\Phi_{B_2}(s)-\Phi_{B_1+B_2}(s)\) nonnegative. Theorems~L and~M determine how large it can be for the two initial products of an exact critical pair. At half the trace the sharp upper value in the tracial factor is \(1/16\). Along sequences with asymptotically commuting products the sharp limiting value is \(1/32\).

Theorems A–M lead from the existence question to two sharp bounds for upper spectral sums. The sections that follow give the proofs, further results and the constructions used in the examples.

\subsection*{AI Disclosure}\addcontentsline{toc}{subsection}{AI Disclosure}

This work was done completely autonomously by OpenAI ChatGPT Astra 6 and 6.2, 
including asking the research questions, the mathematical research and the text writing.

\clearpage
\section*{Main results and examples}\phantomsection\addcontentsline{toc}{section}{Main results and examples}\label{kernstart}
\frontsubsection{Trace zero and sharp factor norms}{kern1.2}
The first question asks for a factor in the hereditary subalgebra generated by $h$. The second asks how small the factors can be for that same $h$.

\hypertarget{kern75}{}
\begin{maintheorem}\leavevmode\label{r75x0}\hypertarget{r75x0}{}\ignorespaces
Let \(\tau\) be the normalized trace on the Jiang–Su algebra \(\mathcal Z\). For \(h=h^*\in\mathcal Z\) put \(E=\overline{\left\lvert h\right\rvert \mathcal Z\left\lvert h\right\rvert }\). Then

\JSdisplay{\begin{gathered}[c]
\tau(h)=0\\
\Longleftrightarrow\\
h=zz^*-z^*z\quad\text{for some }z\in E .
\end{gathered}}
\end{maintheorem}

\runinheading{An example with asymmetric tracial distribution.} Let \(u\in\mathcal Z\) be uniformly distributed on \([0,1]\). Then \(h=u^2-\tfrac13 1\) has trace zero and spectrum \([-1/3,2/3]\). By \hyperlink{r75x0}{Theorem~A}, there is a factor \(z\in\operatorname{her}(\left\lvert h\right\rvert )\) for this \(h\).

\begin{maincorollary}\leavevmode\label{r75x4}\hypertarget{r75x4}{}\ignorespaces
For every \(a\in\mathcal Z\) with \(\tau(a)=0\) there exist \(z,w\in\mathcal Z\) such that

\JSdisplay{a=[z,z^*]+\mathrm i[w,w^*].}
\end{maincorollary}

Apply the theorem separately to the real and imaginary parts.

We first construct $h=[D,C]$ with $D=D^*\in\mathcal M(E)$ and $C=-C^*\in E$. The passage from a multiplier to factors in $E$ is algebraic. Set $Y=-\mathrm i C$, $S=\operatorname{sgn}(Y)|Y|^{1/3}$ and $L=DS^2+SDS+S^2D$. Then $[L,S]=[D,S^3]$, and a factor is given by $z=(L-\mathrm iS)/\sqrt2$. Section~\ref{th1} proves convergence of the construction of $D,C$.

\hypertarget{kern80}{}
Let $h=h^*\in\mathcal Z$, put $R=\|h\|$ and $E=\operatorname{her}(|h|)$, and let $\mu_h$ be its tracial distribution.\par
\begin{maintheorem}\leavevmode\label{r80x1}\hypertarget{r80x1}{}\ignorespaces
If \(\mu_h\) is symmetric about zero, then for every \(\varepsilon>0\) there exist \(z,w\in E\) such that

\JSdisplay{\begin{gathered}[c]
\Gamma(z)=h,\qquad w^2=0,\\
\left\lVert w\right\rVert =\sqrt R,\qquad \left\lVert z-w\right\rVert <\varepsilon .
\end{gathered}}
There is even a fixed square-zero element \(w_\star\in E\) such that all the comparison factors \(w\) belong to the unitary orbit of \(w_\star\) under \(\mathcal U(\widetilde E)\). In particular,

\JSdisplay{\begin{gathered}[c]
\inf_{\substack{z\in E\\\Gamma(z)=h}}\left\lVert z\right\rVert ^2=R,\\[3pt]
\inf_{\substack{A,B\in E_{\mathrm{sa}}\\\mathrm i[A,B]=h}}
            \left\lVert A\right\rVert \left\lVert B\right\rVert =R/2 .
\end{gathered}}
Both infima are taken over exact representations of the given element.\par
\end{maintheorem}

For ordinary commutators it follows that $\inf_{[x,y]=h}\|x\|\,\|y\|=R/2$. For the upper bound take $x=\mathrm iA$ and $y=B$ from the self-adjoint representation. The lower bound follows from $\|[x,y]\|\le2\|x\|\,\|y\|$.

\runinheading{An asymmetric example.} For $k=u^2-\frac13 1$ in the example following Theorem~A, we have $\|k\|=2/3$ and the sharp values\JSdisplay{\begin{gathered}[c]
\inf_{\Gamma(z)=k}\|z\|^2=\tfrac23,\\
\inf_{A=A^*,\,B=B^*,\;\mathrm i[A,B]=k}\|A\|\,\|B\|=\tfrac12.
\end{gathered}} Half the norm, $1/3$, is strictly smaller than the second infimum. Section~\hyperlink{j88}{2.3} proves the lower bound and constructs a minimizing sequence.

\frontsubsection{The fixed element and its finite-stage images}{kern2.2}
\hypertarget{kern12}{}
\phantomsection\label{ex12}
The standard trace on a building block \(D=Z_{p,q}\) is

\JSdisplay{\tau_{\mathrm L}(F)=\int_0^1\operatorname{tr}_{pq}\!\bigl(F(t)\bigr)\,dt .}
\begin{maintheorem}\leavevmode\label{r12x2}\hypertarget{r12x2}{}\ignorespaces
There exists a self-adjoint \(H\in Z_{2,3}\) that is Hölder continuous with exponent \(1/3\) and satisfies

\JSdisplay{\begin{gathered}[c]
\tau_{\mathrm L}\!\bigl(f(H)\bigr)=\int_{-1/2}^{1/2}f(x)\,dx\\
\bigl(f\in C([-1/2,1/2])\bigr).
\end{gathered}}
Let \(\Phi:Z_{2,3}\to Z_{r,s}\) be a unital homomorphism of \(C^*\)-algebras. If the target admits a trace \(\sigma\) satisfying \(\sigma\Phi=\tau_{\mathrm L}\), then, for \(d=rs\), every \(\ell\ge1\) and all \(X_j,Y_j\in Z_{r,s}\),

\JSdisplay{\left\lVert\Phi(H)-\sum_{j=1}^{\ell}[X_j,Y_j]\right\rVert
\ \ge\ \frac{1}{32d^4}.}
\end{maintheorem}

\runinheading{The positive distance.} In every fibre of the target the normalized matrix trace vanishes on the sum of commutators. One fibre satisfying $|\operatorname{tr}_d(\Phi(H)(t))|\ge 1/(32d^4)$ therefore gives the stated distance bound for any number of summands. The construction forces such a fibre to exist. After embedding in $\mathcal Z$, the element $h_0$ has trace zero, so Theorem~A applies to this very copy.

For the embeddings of Section~\hyperlink{j32}{4.3}, the only solution of $h\xi+\xi h=0$ in $L^2(M,\tau)$ is zero. A single factor $v$ with $vv^*=a$ and $v^*v=b$ would satisfy $av=vb$ and hence $hv+vh=0$. These embeddings therefore exclude a single factor with the prescribed initial and final products, although the element is a self-commutator.

\frontsubsection{Common factors and the number of summands}{kern3.2}
\hypertarget{kern113}{}
\begin{maintheorem}\leavevmode\label{r113x0}\hypertarget{r113x0}{}\ignorespaces
Let \(a,b\in\mathcal Z_+\) satisfy \(\tau(a)=\tau(b)\) and put \(s=\max\{\left\lVert a\right\rVert ,\left\lVert b\right\rVert \}\). Among all finite or countable representations

\JSdisplay{a=\sum_j x_jx_j^*,\qquad b=\sum_j x_j^*x_j}
the minimum of \(\sum_j\left\lVert x_j\right\rVert ^2\) is \(s\). All the \(x_j\) may be chosen in \(\overline{aAb}\). 
\end{maintheorem}
The existence of the two series follows from Cuntz–Pedersen equivalence \cite{cuntz-pedersen,robert}, as recalled in Section~\hyperlink{j47}{12.3}. Here the least possible sum of squared operator norms is also attained.

\hypertarget{kern117}{}
\phantomsection\label{ex117}
Attainment in \hyperlink{r113x0}{Theorem~D} depends on the algebra. Take \(D=C(S^2,M_2)\), let \(p\) be a constant rank-one projection, and let \(q\) be the projection onto the tautological complex line bundle over \(\mathbb CP^1=S^2\). The two projections have the same trace in every fibre. The bundle of \(q\) is nontrivial, but its restriction to each punctured sphere is trivial \cite[Section~1.2, Example~1.10 and Proposition~1.11]{hatcher}.

\begin{maintheorem}\leavevmode\label{r117x1}\hypertarget{r117x1}{}\ignorespaces
For \(n\ge2\) consider all \(x_1,\ldots,x_n\in D\) satisfying

\JSdisplay{p=\sum_{i=1}^n x_ix_i^*,\qquad
q=\sum_{i=1}^n x_i^*x_i .}
Then

\JSdisplay{\min\sum_{i=1}^n\left\lVert x_i\right\rVert ^2=\frac{n}{n-1}.}
A single factor is impossible. For countably many factors the infimum is \(1\), and no series attains it.
\end{maintheorem}

\runinheading{Lower bound.} The two sums imply that \(x_i\) lies in \(pDq\) and hence is a section of the line bundle \(\operatorname{Hom}(q,p)\). Each such section vanishes at some \(z_i\), since a nowhere-vanishing section would give an isomorphism of the two line bundles. With \(f_i(z)=\left\lVert x_i(z)\right\rVert ^2\) and \(t_i=\left\lVert x_i\right\rVert ^2\) we have \(\sum_i f_i=1\) and \(0\le f_i\le t_i\). At \(z_i\) this gives

\JSdisplay{1\le\sum_{j\ne i}t_j .}
Summing over \(i\) yields \(n\le(n-1)\sum_i t_i\). At any one zero with \(t_i>0\), the same inequality rules out \(\sum_i t_i=1\) even for an infinite series.

\runinheading{Attainment for each finite \(n\ge2\).} Choose distinct points \(z_i\) and continuous functions \(0\le\beta_i\le1\) with pairwise disjoint supports such that \(\beta_i=1\) near \(z_i\). Put

\JSdisplay{\begin{aligned}[c]
g_i&=\beta_i+\frac{1}{n}\left(1-\sum_j\beta_j\right),\\
f_i&=(1-g_i)/(n-1).
\end{aligned}}
Then \(\sum_i f_i=1\). The function \(f_i\) vanishes on a neighbourhood of \(z_i\) and takes the value \(1/(n-1)\) at each \(z_j\) with \(j\ne i\). On \(S^2\setminus\{z_i\}\) choose a continuous fibrewise unitary map \(u_i\) from \(q\) to \(p\). Extending the section \(\sqrt{f_i}u_i\) by zero at \(z_i\) gives \(x_i\in pDq\). We have

\JSdisplay{x_ix_i^*=f_i p,\qquad x_i^*x_i=f_i q .}
This attains the bound for \(n\) factors. Letting \(n\to\infty\) gives infimum one over all countable representations. In \(M_2(D)\) the same minima hold for decompositions of the positive and negative parts of \(\operatorname{diag}(p,-q)\) by factors whose only entry is \(x_i\) in the upper right corner.

For the rest of this section take $h=h_0$, $a=h_+$, $b=h_-$ and $R=1/2$. The triangle inequality gives $R\le\sum_j\|v_j\|^2$. We call a split of the squared norms \emph{critical} when equality holds.

\hypertarget{kern135}{}
\begin{maintheorem}\leavevmode\label{r135x1}\hypertarget{r135x1}{}\ignorespaces
Let \(t_1,t_2,t_3>0\) satisfy \(t_1+t_2+t_3=R\). There exist \(v_1,v_2,v_3\in\overline{aAb}\) such that

\JSdisplay{\begin{aligned}[c]
a&=\sum_{i=1}^3 v_i v_i^*,\\
b&=\sum_{i=1}^3 v_i^*v_i,\\
\left\lVert v_i\right\rVert ^2&=t_i\quad(1\le i\le3).
\end{aligned}}
In particular, \(h=\sum_i\Gamma(v_i)\) with \(v_iv_j=0\) for all \(i,j\). Every simultaneous representation of \(a,b\) satisfies \(\sum_i\left\lVert v_i\right\rVert ^2\ge\left\lVert b\right\rVert\), so the minimum over finite families is attained. For the equal split this gives

\JSdisplay{\begin{gathered}[c]
\left\lVert v_1\right\rVert ^2=\left\lVert v_2\right\rVert ^2=\left\lVert v_3\right\rVert ^2=1/6,\\
\sum_{i=1}^3\tau(v_i^*v_i)=\tau(b)=1/8 .
\end{gathered}}
\end{maintheorem}

The proof also applies to every \(0\ne h=h^*\in\mathcal Z\) with symmetric tracial distribution and no atom at \(R=\left\lVert h\right\rVert\). The only use of the distribution beyond Section~\hyperlink{j127}{6.4} is the strict interval inequality in Section~\hyperlink{j136}{6.4}. For the embeddings in Section~\hyperlink{j32}{4.3}, the smallest number of norm-optimal factors with prescribed initial and final sums is thus either two or three.

\hypertarget{kern124}{}
For a representation $\pi$ let $s(\pi(a))$ denote the support projection of $\pi(a)$ in $\pi(\mathcal Z)^{\prime\prime}$.\par
\begin{maintheorem}\leavevmode\label{r124x1}\hypertarget{r124x1}{}\ignorespaces
Let \(\pi\) be a nonzero nondegenerate representation of \(\mathcal Z\), put \(N=\pi(\mathcal Z)''\) and fix \(0<t<R\). There exist \(v,w\in s(\pi(a))N s(\pi(b))\) such that

\JSdisplay{\begin{aligned}[c]
\pi(a)&=vv^*+ww^*,\\
\pi(b)&=v^*v+w^*w,\\
\left\lVert v\right\rVert ^2&=t,\qquad \left\lVert w\right\rVert ^2=R-t .
\end{aligned}}
In particular, \(v^2=w^2=vw=wv=0\). Taking \(t=R/2\) gives two factors of norm \(1/2\). For each \(t\) the sum of squared norms is a minimum, since the first product equation gives the lower bound \(\left\lVert \pi(a)\right\rVert =R\). 
\end{maintheorem}
The theorem applies in particular to \(\mathcal Z^{**}\). For the embeddings in the dense \(G_\delta\) set of Section~\hyperlink{j32}{4.3}, two is already the smallest number in the tracial factor.

In the original algebra, for each $0<t<R$ there are exact two-term decompositions with $\|v\|^2=t$ and $R-t\le\|w\|^2<R-t+\varepsilon$. Whether a single pair attains both critical norms for the prescribed $h_0$ is open. Section~\hyperlink{j133}{3.7} also constructs arbitrarily close uniformly distributed elements for which two factors are both necessary and sufficient.

\frontsubsection{Prescribed norms, tracial moments and a localized remainder}{kern4.2}
\hypertarget{kern175}{}
\phantomsection\label{ex175}
Let \(A=\mathcal Z\), take \(h=\iota_0(H)\) from Section~\hyperlink{j12}{3.4} and put \(a=h_+\), \(b=h_-\) and \(R=1/2\). Write \(\tau\) for the tracial state of \(A\). For \(0<p,q<R\) with \(p+q>R\) set

\JSdisplay{\begin{aligned}[c]
m_-(q)&=\tfrac12(R-q)^2,\\
m_+(p)&=Rp-\tfrac12 p^2 .
\end{aligned}}
\begin{maintheorem}\leavevmode\label{r175x2}\hypertarget{r175x2}{}\ignorespaces
Precisely for those \(m\) satisfying \(m_-(q)<m<m_+(p)\), there exist \(v,w\in\overline{aAb}\) such that

\JSdisplay{\begin{aligned}[c]
a&=vv^*+ww^*,\\
b&=v^*v+w^*w,\\
\left\lVert v\right\rVert ^2&=p,\qquad \left\lVert w\right\rVert ^2=q,\\
\tau(v^*v)&=m .
\end{aligned}}
\end{maintheorem}

For fixed \(h\), both factor norms and the trace contribution of the first factor can thus be prescribed simultaneously. We have \(\tau(w^*w)=1/8-m\). Below the line \(p+q=R\) the triangle inequality rules out every pair. On the line, for \(0<p<R\), the existence of an exact pair in the fixed \(A\) remains open.

\begin{mainexample}\leavevmode\label{r175x5}\hypertarget{r175x5}{}\ignorespaces
For each \(0<\delta<1/4\) there are two factors satisfying both product equations and

\JSdisplay{\begin{aligned}[c]
\left\lVert v\right\rVert ^2&=\tfrac14,\qquad \left\lVert w\right\rVert ^2=\tfrac14+\delta,\\
\tau(v^*v)&=\tau(w^*w)=\tfrac1{16}.
\end{aligned}}
This holds for each prescribed \(\delta\). Section~\hyperlink{j179}{7.1} gives pairs with additional control of all four products as \(\delta=0\) is approached.
\end{mainexample}

\hypertarget{kern239}{}
Let \(A=\mathcal Z\), take \(h=\iota_0(H)\) from Section~\hyperlink{j12}{3.4} and put \(a=h_+\), \(b=h_-\), \(R=1/2\) and \(s=0.83\). Set \(I_\rho=(Rs,Rs+\rho)\) and let \(P_\rho=1_{I_\rho}(a)\) in \(A^{**}\).

\begin{maintheorem}\leavevmode\label{r239x1}\hypertarget{r239x1}{}\ignorespaces
For every \(\rho,\varepsilon>0\) there are a self-adjoint element \(H\in\operatorname{her}(a)\) and a norm-continuous family \(v_r,w_r\in\overline{aAb}\) indexed by \(1/8\le r\le3/8\) such that

\JSdisplay{\begin{aligned}[c]
v_r^*v_r+w_r^*w_r&=b,\\
v_rv_r^*+w_rw_r^*&=a-H,\\
\left\lVert v_r\right\rVert ^2&=r,\qquad \left\lVert w_r\right\rVert ^2=R-r,\\
H&=P_\rho H P_\rho,\qquad \left\lVert H\right\rVert <\varepsilon .
\end{aligned}}
The same remainder works for all \(r\). One may also arrange \(H=[z,z^*]\) with \(z\in\operatorname{her}(\lvert H\rvert)\) and \(\left\lVert z\right\rVert ^2<\varepsilon\). For \(k=h-H\) and every bounded Borel function \(g\) vanishing on \(I_\rho\), one has \(g(k)=g(h)\).
\end{maintheorem}

The vector version in Section~\hyperlink{j245}{8.2} also preserves the Borel functional calculus on finitely many prescribed vectors in irreducible representations. For upper spectral intervals one can preserve prescribed analytic trace tests exactly. For example, $\tau((h-H)^2)=1/12$ and $\tau((h-H)^4)=1/80$ can be imposed simultaneously. Section~\hyperlink{j169}{8.3} gives the conditions on the location of the interval for each assertion.

\frontsubsection{Restriction to a subspace or to a fixed factor}{kern5.2}
\hypertarget{kern259}{}
Let \(A=\mathcal Z\), take \(h=\iota_0(H)\) from Section~\hyperlink{j12}{3.4} and put \(a=h_+\) and \(b=h_-\). Write \(\tau\) for the tracial state. The uniform distribution gives

\JSdisplay{\begin{aligned}[c]
\left\lVert a\right\rVert =\left\lVert b\right\rVert &=R=\tfrac12,\\
\tau(a^2)=\tau(b^2)&=\int_0^{1/2}s^2\,ds=\tfrac1{24}.
\end{aligned}}
\begin{maintheorem}\leavevmode\label{r259x2}\hypertarget{r259x2}{}\ignorespaces
Let \(L\subset\overline{aAb}\) be a complex vector space of dimension at most two, and suppose that the unital \(C^*\)-algebra \(D\) has a tracial state. Assume that \(X_1,X_2\in L\otimes D\) in the minimal tensor product satisfy

\JSdisplay{\begin{aligned}[c]
\sum_i X_i^*X_i&=b\otimes1,\\
\sum_i X_iX_i^*&=a\otimes1.
\end{aligned}}
Then there exist \(x_1,x_2\in L\) such that

\JSdisplay{\begin{aligned}[c]
\sum_i x_i^*x_i&=b,\qquad \sum_i x_ix_i^*=a,\\
\left\lVert x_i\right\rVert &\le\left\lVert X_i\right\rVert \qquad(i=1,2).
\end{aligned}}
The admissible pairs of upper norm bounds are the same for \(L\) and \(L\otimes D\). 
\end{maintheorem}
For the reverse inclusion take \(x_i\otimes1\). In particular this applies to \(D=M_k(\mathbb C)\) and \(D=\mathcal Z\). If \(\left\lVert X_i\right\rVert ^2\le1/4\), then \(\left\lVert b\right\rVert =1/2\) forces equality in both scalar bounds. For factors between the two sign supports, compression to those supports shows that the two product equations are equivalent to the equation for \(h\).

More generally, this descent for the product equations holds in any \(C^*\)-algebra \(A\) with a faithful tracial state, for \(a,b\ge0\) satisfying \(\tau(a^2)=\tau(b^2)\) and any subspace \(L\subset A\) of dimension at most two. The case \(a=b=0\) is immediate.

A two-dimensional space can contain three exact factors whose sum of squared norms is arbitrarily close to $1/2$, while that sum stays a fixed distance above the critical value for every pair. Section~\ref{th9} gives the construction and a counterexample for coefficient algebras without a trace.

\hypertarget{kern286}{}
Let \(A=\mathcal Z\), take \(h=\iota_0(H)\) from Section~\hyperlink{j12}{3.4} and put \(a=h_+\), \(b=h_-\) and \(E=\overline{aAb}\). The self-adjoint element \(h\) has uniform tracial distribution on \([-1/2,1/2]\). We have \(R=\left\lVert a\right\rVert =\left\lVert b\right\rVert =1/2\). Fix \(0<t<R\), put \(s=R-t\) and fix one factor \(w\in E\) with \(\left\lVert w\right\rVert ^2=s\). Assume that both remainders are positive,

\JSdisplay{\begin{aligned}[c]
S&=b-w^*w\ge0,\\
T&=a-ww^*\ge0 .
\end{aligned}}
Write \(Q_S,Q_T\) for their increasing quantiles on the supports of \(b\) and \(a\), respectively, in each case with the trace normalized to one on the support. Put

\JSdisplay{\begin{aligned}[c]
g&=\left\lVert Q_S-Q_T\right\rVert _\infty,\\
d_b&=\lvert\left\lVert S\right\rVert -t\rvert,\qquad d_a=\lvert\left\lVert T\right\rVert -t\rvert .
\end{aligned}}
\begin{maintheorem}\leavevmode\label{r286x4}\hypertarget{r286x4}{}\ignorespaces
The error bounds \(e_b,e_a\ge0\) can be achieved to arbitrary accuracy if and only if

\JSdisplay{\begin{gathered}[c]
e_b\ge d_b,\qquad e_a\ge d_a,\\
e_b+e_a\ge g .
\end{gathered}}
More precisely, for each \(\varepsilon>0\) we can choose \(x\in E\) with squared norm exactly as prescribed, \(\left\lVert x\right\rVert ^2=t\), so that

\JSdisplay{\begin{aligned}[c]
\left\lVert S-x^*x\right\rVert &\le e_b+\varepsilon,\\
\left\lVert T-xx^*\right\rVert &\le e_a+\varepsilon
\end{aligned}}
Thus the infimum of the larger error is \(\max(d_b,d_a,g/2)\).
\end{maintheorem}

\runinheading{Distance to the sum of self-commutators.} For \(v\in E\) write \(\Gamma(v)=[v,v^*]=vv^*-v^*v\). In the error \(h-\Gamma(x)-\Gamma(w)\), the terms \(T-xx^*\) and \(-(S-x^*x)\) lie in the orthogonal hereditary subalgebras generated by \(a\) and \(b\). Its norm is therefore the maximum of the two error norms. For the prescribed \(w\),

\JSdisplay{\begin{gathered}[c]
\inf_{\substack{x\in E\\ \left\lVert x\right\rVert ^2=t}}
\left\lVert h-\Gamma(x)-\Gamma(w)\right\rVert \\
=\max(d_b,d_a,g/2).
\end{gathered}}
\runinheading{One exact product.} If \(\left\lVert S\right\rVert =t\), then

\JSdisplay{\inf_{\substack{x\in E\\ x^*x=S}}\left\lVert T-xx^*\right\rVert =g .}
Every admissible factor satisfies \(x^*x+w^*w=b\) and has squared norm \(t\). When \(\left\lVert T\right\rVert =t\) the corresponding assertion holds with \(xx^*=T\) fixed. Under the respective norm hypothesis the infimum is zero if and only if the two remainder distributions agree. An infimum of zero is attained precisely when there exists \(x\in E\) with \(x^*x=S\) and \(xx^*=T\).

\runinheading{An example with explicit errors.} In the following construction the second factor is fixed throughout.

\hypertarget{kern299}{}
\phantomsection\label{ex299}
In the moment construction of Section~\hyperlink{j293}{10.4} take \(m=2\) and \(r=1/600<1/512\). For the original \(h\) there is a fixed \(w\in E\) with positive remainders of norm \(1/4\) such that

\JSdisplay{\begin{aligned}[c]
\tau(S)&=\tau(T),\\
\tau(S^2)&=\tau(T^2),\\
\tau(S^3)&<\tau(T^3).
\end{aligned}}
Write \(\Gamma(y)=yy^*-y^*y\). For this choice of \(w\), Section~\hyperlink{j286}{10.1} gives

\JSdisplay{\begin{aligned}[c]
\inf_{x\in E,\ x^*x=S}\left\lVert T-xx^*\right\rVert 
 &=1/600,\\
\inf_{\substack{x\in E\\ \left\lVert x\right\rVert ^2=1/4}}
 \left\lVert h-\Gamma(x)-\Gamma(w)\right\rVert 
 &=1/1200 .
\end{aligned}}
\frontsubsection{Two sharp bounds for upper spectral sums}{kern6.2}
\hypertarget{kern325}{}
\JSdisplay{\begin{gathered}[c]
M=\pi_\tau(\mathcal Z)'',\qquad a=h_+,\quad b=h_-,\\
p=s(a),\quad q=s(b),\\ 
R=1/2,\qquad t=R/2 .
\end{gathered}}
On either corner \(\sigma=2\tau\) is the normalized trace. Both \(a\in pMp\) and \(b\in qMq\) have the uniform distribution on \([0,R]\) in their respective corners. An \textbf{exact critical pair} consists of \(z_1,z_2\in pMq\) satisfying

\JSdisplay{\begin{gathered}[c]
B_j=z_j^*z_j,\qquad C_j=z_jz_j^*,\\
B_1+B_2=b,\qquad C_1+C_2=a,\\
\left\lVert z_1\right\rVert ^2=\left\lVert z_2\right\rVert ^2=t .
\end{gathered}}
Thus \(h=\sum_j(z_jz_j^*-z_j^*z_j)\). For \(s\in[0,1]\) let \(\Phi_B(s)\) denote the integral of the decreasing quantile of \(B\) over the top fraction \(s\) of the trace. Consider the excess of the sum of the two upper spectral sums over that of their sum,

\JSdisplay{\begin{aligned}[c]
D(s)&=\Phi_{B_1}(s)+\Phi_{B_2}(s)-\Phi_b(s),\\
\Phi_b(s)&=R(s-s^2/2).
\end{aligned}}
Using \(C_1,C_2,a\) gives the same \(D\), by polar decomposition of each \(z_j\) and the equality \(\tau(p)=\tau(q)\).

\begin{maintheorem}\leavevmode\label{r325x7}\hypertarget{r325x7}{}\ignorespaces
For every initial embedding and every exact critical pair,

\JSdisplay{\begin{gathered}[c]
0\le D(s)\le U(s),\\
U(s)=\tfrac R2\min\{s,1-s\}^2 .
\end{gathered}}
In the tracial factor, for this fixed \(h\) there is a sequence of exact critical pairs with \(D_n\to U\) uniformly. In particular,

\JSdisplay{\sup D(1/2)=R/8=1/16 .}
\end{maintheorem}

\hypertarget{kern330}{}
\phantomsection\label{ex330}
\begin{maintheorem}\leavevmode\label{r330x0}\hypertarget{r330x0}{}\ignorespaces
Let the pair be exact and critical. If \(B_1,B_2\) commute, or if \(C_1,C_2\) commute, then for \(\rho=\min\{s,1-s\}\) we have

\JSdisplay{\begin{gathered}[c]
D(s)\le R V(s),\\
V(s)=\tfrac12\rho^2-(\rho-\tfrac14)_+^2.
\end{gathered}}
In particular, \(D(1/2)>R/16=1/32\) forces noncommuting products on \emph{both} sides.
\end{maintheorem}

\begin{center}\begin{minipage}{.85\linewidth}\centering\setlength{\unitlength}{\dimexpr\linewidth/279\relax}
\begin{picture}(279,105)
{\color{black!15}\put(27,17.00){\line(1,0){236}}}\put(23,17.00){\makebox(0,0)[r]{\scriptsize $0$}}
{\color{black!15}\put(27,56.00){\line(1,0){236}}}\put(23,56.00){\makebox(0,0)[r]{\scriptsize $1/32$}}
{\color{black!15}\put(27,95.00){\line(1,0){236}}}\put(23,95.00){\makebox(0,0)[r]{\scriptsize $1/16$}}
\put(27.00,15){\line(0,1){3}}\put(27.00,8){\makebox(0,0){\scriptsize $0$}}
\put(86.00,15){\line(0,1){3}}\put(86.00,8){\makebox(0,0){\scriptsize $1/4$}}
\put(145.00,15){\line(0,1){3}}\put(145.00,8){\makebox(0,0){\scriptsize $1/2$}}
\put(204.00,15){\line(0,1){3}}\put(204.00,8){\makebox(0,0){\scriptsize $3/4$}}
\put(263.00,15){\line(0,1){3}}\put(263.00,8){\makebox(0,0){\scriptsize $1$}}
\put(27,17){\line(1,0){236}}\put(27,17){\line(0,1){78}}
\put(275,16){\makebox(0,0){\small $s$}}
{\color{blueplot}\linethickness{1pt}
\qbezier(27.00,17.00)(27.59,17.00)(28.18,17.01)
\qbezier(28.18,17.01)(28.77,17.02)(29.36,17.03)
\qbezier(29.36,17.03)(29.95,17.05)(30.54,17.07)
\qbezier(30.54,17.07)(31.13,17.10)(31.72,17.12)
\qbezier(31.72,17.12)(32.31,17.16)(32.90,17.20)
\qbezier(32.90,17.20)(33.49,17.24)(34.08,17.28)
\qbezier(34.08,17.28)(34.67,17.33)(35.26,17.38)
\qbezier(35.26,17.38)(35.85,17.44)(36.44,17.50)
\qbezier(36.44,17.50)(37.03,17.57)(37.62,17.63)
\qbezier(37.62,17.63)(38.21,17.71)(38.80,17.78)
\qbezier(38.80,17.78)(39.39,17.86)(39.98,17.94)
\qbezier(39.98,17.94)(40.57,18.03)(41.16,18.12)
\qbezier(41.16,18.12)(41.75,18.22)(42.34,18.32)
\qbezier(42.34,18.32)(42.93,18.42)(43.52,18.53)
\qbezier(43.52,18.53)(44.11,18.64)(44.70,18.75)
\qbezier(44.70,18.75)(45.29,18.88)(45.88,19.00)
\qbezier(45.88,19.00)(46.47,19.13)(47.06,19.25)
\qbezier(47.06,19.25)(47.65,19.39)(48.24,19.53)
\qbezier(48.24,19.53)(48.83,19.67)(49.42,19.82)
\qbezier(49.42,19.82)(50.01,19.97)(50.60,20.12)
\qbezier(50.60,20.12)(51.19,20.28)(51.78,20.44)
\qbezier(51.78,20.44)(52.37,20.61)(52.96,20.78)
\qbezier(52.96,20.78)(53.55,20.95)(54.14,21.13)
\qbezier(54.14,21.13)(54.73,21.31)(55.32,21.49)
\qbezier(55.32,21.49)(55.91,21.68)(56.50,21.88)
\qbezier(56.50,21.88)(57.09,22.07)(57.68,22.27)
\qbezier(57.68,22.27)(58.27,22.48)(58.86,22.69)
\qbezier(58.86,22.69)(59.45,22.90)(60.04,23.12)
\qbezier(60.04,23.12)(60.63,23.34)(61.22,23.56)
\qbezier(61.22,23.56)(61.81,23.79)(62.40,24.02)
\qbezier(62.40,24.02)(62.99,24.26)(63.58,24.50)
\qbezier(63.58,24.50)(64.17,24.74)(64.76,24.99)
\qbezier(64.76,24.99)(65.35,25.24)(65.94,25.49)
\qbezier(65.94,25.49)(66.53,25.76)(67.12,26.02)
\qbezier(67.12,26.02)(67.71,26.29)(68.30,26.55)
\qbezier(68.30,26.55)(68.89,26.83)(69.48,27.11)
\qbezier(69.48,27.11)(70.07,27.39)(70.66,27.68)
\qbezier(70.66,27.68)(71.25,27.97)(71.84,28.26)
\qbezier(71.84,28.26)(72.43,28.56)(73.02,28.86)
\qbezier(73.02,28.86)(73.61,29.17)(74.20,29.48)
\qbezier(74.20,29.48)(74.79,29.80)(75.38,30.11)
\qbezier(75.38,30.11)(75.97,30.44)(76.56,30.76)
\qbezier(76.56,30.76)(77.15,31.09)(77.74,31.42)
\qbezier(77.74,31.42)(78.33,31.76)(78.92,32.10)
\qbezier(78.92,32.10)(79.51,32.45)(80.10,32.80)
\qbezier(80.10,32.80)(80.69,33.15)(81.28,33.50)
\qbezier(81.28,33.50)(81.87,33.87)(82.46,34.23)
\qbezier(82.46,34.23)(83.05,34.60)(83.64,34.97)
\qbezier(83.64,34.97)(84.23,35.35)(84.82,35.73)
\qbezier(84.82,35.73)(85.41,36.11)(86.00,36.50)
\qbezier(86.00,36.50)(86.59,36.89)(87.18,37.29)
\qbezier(87.18,37.29)(87.77,37.69)(88.36,38.09)
\qbezier(88.36,38.09)(88.95,38.50)(89.54,38.91)
\qbezier(89.54,38.91)(90.13,39.33)(90.72,39.74)
\qbezier(90.72,39.74)(91.31,40.17)(91.90,40.59)
\qbezier(91.90,40.59)(92.49,41.03)(93.08,41.46)
\qbezier(93.08,41.46)(93.67,41.90)(94.26,42.34)
\qbezier(94.26,42.34)(94.85,42.79)(95.44,43.24)
\qbezier(95.44,43.24)(96.03,43.70)(96.62,44.15)
\qbezier(96.62,44.15)(97.21,44.62)(97.80,45.08)
\qbezier(97.80,45.08)(98.39,45.55)(98.98,46.02)
\qbezier(98.98,46.02)(99.57,46.50)(100.16,46.98)
\qbezier(100.16,46.98)(100.75,47.47)(101.34,47.96)
\qbezier(101.34,47.96)(101.93,48.45)(102.52,48.95)
\qbezier(102.52,48.95)(103.11,49.45)(103.70,49.96)
\qbezier(103.70,49.96)(104.29,50.47)(104.88,50.98)
\qbezier(104.88,50.98)(105.47,51.50)(106.06,52.01)
\qbezier(106.06,52.01)(106.65,52.54)(107.24,53.07)
\qbezier(107.24,53.07)(107.83,53.60)(108.42,54.14)
\qbezier(108.42,54.14)(109.01,54.68)(109.60,55.22)
\qbezier(109.60,55.22)(110.19,55.77)(110.78,56.32)
\qbezier(110.78,56.32)(111.37,56.88)(111.96,57.44)
\qbezier(111.96,57.44)(112.55,58.00)(113.14,58.57)
\qbezier(113.14,58.57)(113.73,59.14)(114.32,59.71)
\qbezier(114.32,59.71)(114.91,60.29)(115.50,60.88)
\qbezier(115.50,60.88)(116.09,61.46)(116.68,62.05)
\qbezier(116.68,62.05)(117.27,62.65)(117.86,63.25)
\qbezier(117.86,63.25)(118.45,63.85)(119.04,64.46)
\qbezier(119.04,64.46)(119.63,65.07)(120.22,65.68)
\qbezier(120.22,65.68)(120.81,66.30)(121.40,66.92)
\qbezier(121.40,66.92)(121.99,67.55)(122.58,68.18)
\qbezier(122.58,68.18)(123.17,68.81)(123.76,69.45)
\qbezier(123.76,69.45)(124.35,70.09)(124.94,70.73)
\qbezier(124.94,70.73)(125.53,71.39)(126.12,72.04)
\qbezier(126.12,72.04)(126.71,72.70)(127.30,73.35)
\qbezier(127.30,73.35)(127.89,74.02)(128.48,74.69)
\qbezier(128.48,74.69)(129.07,75.36)(129.66,76.04)
\qbezier(129.66,76.04)(130.25,76.72)(130.84,77.40)
\qbezier(130.84,77.40)(131.43,78.09)(132.02,78.78)
\qbezier(132.02,78.78)(132.61,79.48)(133.20,80.18)
\qbezier(133.20,80.18)(133.79,80.89)(134.38,81.59)
\qbezier(134.38,81.59)(134.97,82.31)(135.56,83.02)
\qbezier(135.56,83.02)(136.15,83.74)(136.74,84.46)
\qbezier(136.74,84.46)(137.33,85.19)(137.92,85.92)
\qbezier(137.92,85.92)(138.51,86.66)(139.10,87.40)
\qbezier(139.10,87.40)(139.69,88.14)(140.28,88.88)
\qbezier(140.28,88.88)(140.87,89.64)(141.46,90.39)
\qbezier(141.46,90.39)(142.05,91.15)(142.64,91.91)
\qbezier(142.64,91.91)(143.23,92.68)(143.82,93.45)
\qbezier(143.82,93.45)(144.41,94.22)(145.00,95.00)
\qbezier(145.00,95.00)(145.59,94.22)(146.18,93.45)
\qbezier(146.18,93.45)(146.77,92.68)(147.36,91.91)
\qbezier(147.36,91.91)(147.95,91.15)(148.54,90.39)
\qbezier(148.54,90.39)(149.13,89.64)(149.72,88.88)
\qbezier(149.72,88.88)(150.31,88.14)(150.90,87.39)
\qbezier(150.90,87.39)(151.49,86.66)(152.08,85.92)
\qbezier(152.08,85.92)(152.67,85.19)(153.26,84.46)
\qbezier(153.26,84.46)(153.85,83.74)(154.44,83.02)
\qbezier(154.44,83.02)(155.03,82.31)(155.62,81.59)
\qbezier(155.62,81.59)(156.21,80.89)(156.80,80.18)
\qbezier(156.80,80.18)(157.39,79.48)(157.98,78.78)
\qbezier(157.98,78.78)(158.57,78.09)(159.16,77.40)
\qbezier(159.16,77.40)(159.75,76.72)(160.34,76.04)
\qbezier(160.34,76.04)(160.93,75.36)(161.52,74.69)
\qbezier(161.52,74.69)(162.11,74.02)(162.70,73.35)
\qbezier(162.70,73.35)(163.29,72.70)(163.88,72.04)
\qbezier(163.88,72.04)(164.47,71.39)(165.06,70.73)
\qbezier(165.06,70.73)(165.65,70.09)(166.24,69.45)
\qbezier(166.24,69.45)(166.83,68.81)(167.42,68.18)
\qbezier(167.42,68.18)(168.01,67.55)(168.60,66.92)
\qbezier(168.60,66.92)(169.19,66.30)(169.78,65.68)
\qbezier(169.78,65.68)(170.37,65.07)(170.96,64.46)
\qbezier(170.96,64.46)(171.55,63.85)(172.14,63.25)
\qbezier(172.14,63.25)(172.73,62.65)(173.32,62.05)
\qbezier(173.32,62.05)(173.91,61.46)(174.50,60.88)
\qbezier(174.50,60.88)(175.09,60.29)(175.68,59.71)
\qbezier(175.68,59.71)(176.27,59.14)(176.86,58.57)
\qbezier(176.86,58.57)(177.45,58.00)(178.04,57.44)
\qbezier(178.04,57.44)(178.63,56.88)(179.22,56.32)
\qbezier(179.22,56.32)(179.81,55.77)(180.40,55.22)
\qbezier(180.40,55.22)(180.99,54.68)(181.58,54.14)
\qbezier(181.58,54.14)(182.17,53.60)(182.76,53.07)
\qbezier(182.76,53.07)(183.35,52.54)(183.94,52.01)
\qbezier(183.94,52.01)(184.53,51.50)(185.12,50.98)
\qbezier(185.12,50.98)(185.71,50.47)(186.30,49.95)
\qbezier(186.30,49.95)(186.89,49.45)(187.48,48.95)
\qbezier(187.48,48.95)(188.07,48.45)(188.66,47.96)
\qbezier(188.66,47.96)(189.25,47.47)(189.84,46.98)
\qbezier(189.84,46.98)(190.43,46.50)(191.02,46.02)
\qbezier(191.02,46.02)(191.61,45.55)(192.20,45.08)
\qbezier(192.20,45.08)(192.79,44.62)(193.38,44.15)
\qbezier(193.38,44.15)(193.97,43.70)(194.56,43.24)
\qbezier(194.56,43.24)(195.15,42.79)(195.74,42.34)
\qbezier(195.74,42.34)(196.33,41.90)(196.92,41.46)
\qbezier(196.92,41.46)(197.51,41.03)(198.10,40.59)
\qbezier(198.10,40.59)(198.69,40.17)(199.28,39.74)
\qbezier(199.28,39.74)(199.87,39.33)(200.46,38.91)
\qbezier(200.46,38.91)(201.05,38.50)(201.64,38.09)
\qbezier(201.64,38.09)(202.23,37.69)(202.82,37.29)
\qbezier(202.82,37.29)(203.41,36.89)(204.00,36.50)
\qbezier(204.00,36.50)(204.59,36.11)(205.18,35.73)
\qbezier(205.18,35.73)(205.77,35.35)(206.36,34.97)
\qbezier(206.36,34.97)(206.95,34.60)(207.54,34.23)
\qbezier(207.54,34.23)(208.13,33.87)(208.72,33.50)
\qbezier(208.72,33.50)(209.31,33.15)(209.90,32.79)
\qbezier(209.90,32.79)(210.49,32.45)(211.08,32.10)
\qbezier(211.08,32.10)(211.67,31.76)(212.26,31.42)
\qbezier(212.26,31.42)(212.85,31.09)(213.44,30.76)
\qbezier(213.44,30.76)(214.03,30.44)(214.62,30.11)
\qbezier(214.62,30.11)(215.21,29.80)(215.80,29.48)
\qbezier(215.80,29.48)(216.39,29.17)(216.98,28.86)
\qbezier(216.98,28.86)(217.57,28.56)(218.16,28.26)
\qbezier(218.16,28.26)(218.75,27.97)(219.34,27.68)
\qbezier(219.34,27.68)(219.93,27.39)(220.52,27.11)
\qbezier(220.52,27.11)(221.11,26.83)(221.70,26.55)
\qbezier(221.70,26.55)(222.29,26.29)(222.88,26.02)
\qbezier(222.88,26.02)(223.47,25.76)(224.06,25.49)
\qbezier(224.06,25.49)(224.65,25.24)(225.24,24.99)
\qbezier(225.24,24.99)(225.83,24.74)(226.42,24.50)
\qbezier(226.42,24.50)(227.01,24.26)(227.60,24.02)
\qbezier(227.60,24.02)(228.19,23.79)(228.78,23.56)
\qbezier(228.78,23.56)(229.37,23.34)(229.96,23.12)
\qbezier(229.96,23.12)(230.55,22.90)(231.14,22.69)
\qbezier(231.14,22.69)(231.73,22.48)(232.32,22.27)
\qbezier(232.32,22.27)(232.91,22.07)(233.50,21.88)
\qbezier(233.50,21.88)(234.09,21.68)(234.68,21.49)
\qbezier(234.68,21.49)(235.27,21.31)(235.86,21.13)
\qbezier(235.86,21.13)(236.45,20.95)(237.04,20.78)
\qbezier(237.04,20.78)(237.63,20.61)(238.22,20.44)
\qbezier(238.22,20.44)(238.81,20.28)(239.40,20.12)
\qbezier(239.40,20.12)(239.99,19.97)(240.58,19.82)
\qbezier(240.58,19.82)(241.17,19.67)(241.76,19.53)
\qbezier(241.76,19.53)(242.35,19.39)(242.94,19.25)
\qbezier(242.94,19.25)(243.53,19.13)(244.12,19.00)
\qbezier(244.12,19.00)(244.71,18.88)(245.30,18.75)
\qbezier(245.30,18.75)(245.89,18.64)(246.48,18.53)
\qbezier(246.48,18.53)(247.07,18.42)(247.66,18.32)
\qbezier(247.66,18.32)(248.25,18.22)(248.84,18.12)
\qbezier(248.84,18.12)(249.43,18.03)(250.02,17.94)
\qbezier(250.02,17.94)(250.61,17.86)(251.20,17.78)
\qbezier(251.20,17.78)(251.79,17.71)(252.38,17.63)
\qbezier(252.38,17.63)(252.97,17.57)(253.56,17.50)
\qbezier(253.56,17.50)(254.15,17.44)(254.74,17.38)
\qbezier(254.74,17.38)(255.33,17.33)(255.92,17.28)
\qbezier(255.92,17.28)(256.51,17.24)(257.10,17.20)
\qbezier(257.10,17.20)(257.69,17.16)(258.28,17.12)
\qbezier(258.28,17.12)(258.87,17.10)(259.46,17.07)
\qbezier(259.46,17.07)(260.05,17.05)(260.64,17.03)
\qbezier(260.64,17.03)(261.23,17.02)(261.82,17.01)
\qbezier(261.82,17.01)(262.41,17.00)(263.00,17.00)
}
{\color{redplot}\linethickness{1pt}
\qbezier(27.00,17.00)(27.59,17.00)(28.18,17.01)
\qbezier(28.18,17.01)(28.77,17.02)(29.36,17.03)
\qbezier(29.36,17.03)(29.95,17.05)(30.54,17.07)
\qbezier(30.54,17.07)(31.13,17.10)(31.72,17.12)
\qbezier(31.72,17.12)(32.31,17.16)(32.90,17.20)
\qbezier(32.90,17.20)(33.49,17.24)(34.08,17.28)
\qbezier(34.08,17.28)(34.67,17.33)(35.26,17.38)
\qbezier(35.26,17.38)(35.85,17.44)(36.44,17.50)
\qbezier(36.44,17.50)(37.03,17.57)(37.62,17.63)
\qbezier(37.62,17.63)(38.21,17.71)(38.80,17.78)
\qbezier(38.80,17.78)(39.39,17.86)(39.98,17.94)
\qbezier(39.98,17.94)(40.57,18.03)(41.16,18.12)
\qbezier(41.16,18.12)(41.75,18.22)(42.34,18.32)
\qbezier(42.34,18.32)(42.93,18.42)(43.52,18.53)
\qbezier(43.52,18.53)(44.11,18.64)(44.70,18.75)
\qbezier(44.70,18.75)(45.29,18.88)(45.88,19.00)
\qbezier(45.88,19.00)(46.47,19.13)(47.06,19.25)
\qbezier(47.06,19.25)(47.65,19.39)(48.24,19.53)
\qbezier(48.24,19.53)(48.83,19.67)(49.42,19.82)
\qbezier(49.42,19.82)(50.01,19.97)(50.60,20.12)
\qbezier(50.60,20.12)(51.19,20.28)(51.78,20.44)
\qbezier(51.78,20.44)(52.37,20.61)(52.96,20.78)
\qbezier(52.96,20.78)(53.55,20.95)(54.14,21.13)
\qbezier(54.14,21.13)(54.73,21.31)(55.32,21.49)
\qbezier(55.32,21.49)(55.91,21.68)(56.50,21.88)
\qbezier(56.50,21.88)(57.09,22.07)(57.68,22.27)
\qbezier(57.68,22.27)(58.27,22.48)(58.86,22.69)
\qbezier(58.86,22.69)(59.45,22.90)(60.04,23.12)
\qbezier(60.04,23.12)(60.63,23.34)(61.22,23.56)
\qbezier(61.22,23.56)(61.81,23.79)(62.40,24.02)
\qbezier(62.40,24.02)(62.99,24.26)(63.58,24.50)
\qbezier(63.58,24.50)(64.17,24.74)(64.76,24.99)
\qbezier(64.76,24.99)(65.35,25.24)(65.94,25.49)
\qbezier(65.94,25.49)(66.53,25.76)(67.12,26.02)
\qbezier(67.12,26.02)(67.71,26.29)(68.30,26.55)
\qbezier(68.30,26.55)(68.89,26.83)(69.48,27.11)
\qbezier(69.48,27.11)(70.07,27.39)(70.66,27.68)
\qbezier(70.66,27.68)(71.25,27.97)(71.84,28.26)
\qbezier(71.84,28.26)(72.43,28.56)(73.02,28.86)
\qbezier(73.02,28.86)(73.61,29.17)(74.20,29.48)
\qbezier(74.20,29.48)(74.79,29.80)(75.38,30.11)
\qbezier(75.38,30.11)(75.97,30.44)(76.56,30.76)
\qbezier(76.56,30.76)(77.15,31.09)(77.74,31.42)
\qbezier(77.74,31.42)(78.33,31.76)(78.92,32.10)
\qbezier(78.92,32.10)(79.51,32.45)(80.10,32.80)
\qbezier(80.10,32.80)(80.69,33.15)(81.28,33.50)
\qbezier(81.28,33.50)(81.87,33.87)(82.46,34.23)
\qbezier(82.46,34.23)(83.05,34.60)(83.64,34.97)
\qbezier(83.64,34.97)(84.23,35.35)(84.82,35.73)
\qbezier(84.82,35.73)(85.41,36.11)(86.00,36.50)
\qbezier(86.00,36.50)(86.59,36.89)(87.18,37.27)
\qbezier(87.18,37.27)(87.77,37.65)(88.36,38.03)
\qbezier(88.36,38.03)(88.95,38.40)(89.54,38.77)
\qbezier(89.54,38.77)(90.13,39.13)(90.72,39.50)
\qbezier(90.72,39.50)(91.31,39.85)(91.90,40.20)
\qbezier(91.90,40.20)(92.49,40.55)(93.08,40.90)
\qbezier(93.08,40.90)(93.67,41.24)(94.26,41.58)
\qbezier(94.26,41.58)(94.85,41.91)(95.44,42.24)
\qbezier(95.44,42.24)(96.03,42.56)(96.62,42.89)
\qbezier(96.62,42.89)(97.21,43.20)(97.80,43.52)
\qbezier(97.80,43.52)(98.39,43.83)(98.98,44.14)
\qbezier(98.98,44.14)(99.57,44.44)(100.16,44.74)
\qbezier(100.16,44.74)(100.75,45.03)(101.34,45.32)
\qbezier(101.34,45.32)(101.93,45.61)(102.52,45.89)
\qbezier(102.52,45.89)(103.11,46.17)(103.70,46.45)
\qbezier(103.70,46.45)(104.29,46.71)(104.88,46.98)
\qbezier(104.88,46.98)(105.47,47.24)(106.06,47.51)
\qbezier(106.06,47.51)(106.65,47.76)(107.24,48.01)
\qbezier(107.24,48.01)(107.83,48.26)(108.42,48.50)
\qbezier(108.42,48.50)(109.01,48.74)(109.60,48.98)
\qbezier(109.60,48.98)(110.19,49.21)(110.78,49.44)
\qbezier(110.78,49.44)(111.37,49.66)(111.96,49.88)
\qbezier(111.96,49.88)(112.55,50.10)(113.14,50.31)
\qbezier(113.14,50.31)(113.73,50.52)(114.32,50.73)
\qbezier(114.32,50.73)(114.91,50.93)(115.50,51.12)
\qbezier(115.50,51.12)(116.09,51.32)(116.68,51.51)
\qbezier(116.68,51.51)(117.27,51.69)(117.86,51.87)
\qbezier(117.86,51.87)(118.45,52.05)(119.04,52.22)
\qbezier(119.04,52.22)(119.63,52.39)(120.22,52.56)
\qbezier(120.22,52.56)(120.81,52.72)(121.40,52.88)
\qbezier(121.40,52.88)(121.99,53.03)(122.58,53.18)
\qbezier(122.58,53.18)(123.17,53.33)(123.76,53.47)
\qbezier(123.76,53.47)(124.35,53.61)(124.94,53.75)
\qbezier(124.94,53.75)(125.53,53.87)(126.12,54.00)
\qbezier(126.12,54.00)(126.71,54.12)(127.30,54.24)
\qbezier(127.30,54.24)(127.89,54.36)(128.48,54.47)
\qbezier(128.48,54.47)(129.07,54.58)(129.66,54.68)
\qbezier(129.66,54.68)(130.25,54.78)(130.84,54.88)
\qbezier(130.84,54.88)(131.43,54.97)(132.02,55.06)
\qbezier(132.02,55.06)(132.61,55.14)(133.20,55.22)
\qbezier(133.20,55.22)(133.79,55.29)(134.38,55.37)
\qbezier(134.38,55.37)(134.97,55.43)(135.56,55.50)
\qbezier(135.56,55.50)(136.15,55.56)(136.74,55.62)
\qbezier(136.74,55.62)(137.33,55.67)(137.92,55.72)
\qbezier(137.92,55.72)(138.51,55.76)(139.10,55.80)
\qbezier(139.10,55.80)(139.69,55.84)(140.28,55.88)
\qbezier(140.28,55.88)(140.87,55.90)(141.46,55.93)
\qbezier(141.46,55.93)(142.05,55.95)(142.64,55.97)
\qbezier(142.64,55.97)(143.23,55.98)(143.82,55.99)
\qbezier(143.82,55.99)(144.41,56.00)(145.00,56.00)
\qbezier(145.00,56.00)(145.59,56.00)(146.18,55.99)
\qbezier(146.18,55.99)(146.77,55.98)(147.36,55.97)
\qbezier(147.36,55.97)(147.95,55.95)(148.54,55.93)
\qbezier(148.54,55.93)(149.13,55.90)(149.72,55.88)
\qbezier(149.72,55.88)(150.31,55.84)(150.90,55.81)
\qbezier(150.90,55.81)(151.49,55.76)(152.08,55.72)
\qbezier(152.08,55.72)(152.67,55.67)(153.26,55.62)
\qbezier(153.26,55.62)(153.85,55.56)(154.44,55.50)
\qbezier(154.44,55.50)(155.03,55.43)(155.62,55.37)
\qbezier(155.62,55.37)(156.21,55.29)(156.80,55.22)
\qbezier(156.80,55.22)(157.39,55.14)(157.98,55.06)
\qbezier(157.98,55.06)(158.57,54.97)(159.16,54.88)
\qbezier(159.16,54.88)(159.75,54.78)(160.34,54.68)
\qbezier(160.34,54.68)(160.93,54.58)(161.52,54.47)
\qbezier(161.52,54.47)(162.11,54.36)(162.70,54.25)
\qbezier(162.70,54.25)(163.29,54.12)(163.88,54.00)
\qbezier(163.88,54.00)(164.47,53.87)(165.06,53.75)
\qbezier(165.06,53.75)(165.65,53.61)(166.24,53.47)
\qbezier(166.24,53.47)(166.83,53.33)(167.42,53.18)
\qbezier(167.42,53.18)(168.01,53.03)(168.60,52.88)
\qbezier(168.60,52.88)(169.19,52.72)(169.78,52.56)
\qbezier(169.78,52.56)(170.37,52.39)(170.96,52.22)
\qbezier(170.96,52.22)(171.55,52.05)(172.14,51.87)
\qbezier(172.14,51.87)(172.73,51.69)(173.32,51.51)
\qbezier(173.32,51.51)(173.91,51.32)(174.50,51.12)
\qbezier(174.50,51.12)(175.09,50.93)(175.68,50.73)
\qbezier(175.68,50.73)(176.27,50.52)(176.86,50.31)
\qbezier(176.86,50.31)(177.45,50.10)(178.04,49.88)
\qbezier(178.04,49.88)(178.63,49.66)(179.22,49.44)
\qbezier(179.22,49.44)(179.81,49.21)(180.40,48.98)
\qbezier(180.40,48.98)(180.99,48.74)(181.58,48.50)
\qbezier(181.58,48.50)(182.17,48.26)(182.76,48.01)
\qbezier(182.76,48.01)(183.35,47.76)(183.94,47.51)
\qbezier(183.94,47.51)(184.53,47.24)(185.12,46.98)
\qbezier(185.12,46.98)(185.71,46.71)(186.30,46.44)
\qbezier(186.30,46.44)(186.89,46.17)(187.48,45.89)
\qbezier(187.48,45.89)(188.07,45.61)(188.66,45.32)
\qbezier(188.66,45.32)(189.25,45.03)(189.84,44.74)
\qbezier(189.84,44.74)(190.43,44.44)(191.02,44.14)
\qbezier(191.02,44.14)(191.61,43.83)(192.20,43.52)
\qbezier(192.20,43.52)(192.79,43.20)(193.38,42.89)
\qbezier(193.38,42.89)(193.97,42.56)(194.56,42.24)
\qbezier(194.56,42.24)(195.15,41.91)(195.74,41.58)
\qbezier(195.74,41.58)(196.33,41.24)(196.92,40.90)
\qbezier(196.92,40.90)(197.51,40.55)(198.10,40.20)
\qbezier(198.10,40.20)(198.69,39.85)(199.28,39.50)
\qbezier(199.28,39.50)(199.87,39.13)(200.46,38.77)
\qbezier(200.46,38.77)(201.05,38.40)(201.64,38.03)
\qbezier(201.64,38.03)(202.23,37.65)(202.82,37.27)
\qbezier(202.82,37.27)(203.41,36.89)(204.00,36.50)
\qbezier(204.00,36.50)(204.59,36.11)(205.18,35.73)
\qbezier(205.18,35.73)(205.77,35.35)(206.36,34.97)
\qbezier(206.36,34.97)(206.95,34.60)(207.54,34.23)
\qbezier(207.54,34.23)(208.13,33.87)(208.72,33.50)
\qbezier(208.72,33.50)(209.31,33.15)(209.90,32.79)
\qbezier(209.90,32.79)(210.49,32.45)(211.08,32.10)
\qbezier(211.08,32.10)(211.67,31.76)(212.26,31.42)
\qbezier(212.26,31.42)(212.85,31.09)(213.44,30.76)
\qbezier(213.44,30.76)(214.03,30.44)(214.62,30.11)
\qbezier(214.62,30.11)(215.21,29.80)(215.80,29.48)
\qbezier(215.80,29.48)(216.39,29.17)(216.98,28.86)
\qbezier(216.98,28.86)(217.57,28.56)(218.16,28.26)
\qbezier(218.16,28.26)(218.75,27.97)(219.34,27.68)
\qbezier(219.34,27.68)(219.93,27.39)(220.52,27.11)
\qbezier(220.52,27.11)(221.11,26.83)(221.70,26.55)
\qbezier(221.70,26.55)(222.29,26.29)(222.88,26.02)
\qbezier(222.88,26.02)(223.47,25.76)(224.06,25.49)
\qbezier(224.06,25.49)(224.65,25.24)(225.24,24.99)
\qbezier(225.24,24.99)(225.83,24.74)(226.42,24.50)
\qbezier(226.42,24.50)(227.01,24.26)(227.60,24.02)
\qbezier(227.60,24.02)(228.19,23.79)(228.78,23.56)
\qbezier(228.78,23.56)(229.37,23.34)(229.96,23.12)
\qbezier(229.96,23.12)(230.55,22.90)(231.14,22.69)
\qbezier(231.14,22.69)(231.73,22.48)(232.32,22.27)
\qbezier(232.32,22.27)(232.91,22.07)(233.50,21.88)
\qbezier(233.50,21.88)(234.09,21.68)(234.68,21.49)
\qbezier(234.68,21.49)(235.27,21.31)(235.86,21.13)
\qbezier(235.86,21.13)(236.45,20.95)(237.04,20.78)
\qbezier(237.04,20.78)(237.63,20.61)(238.22,20.44)
\qbezier(238.22,20.44)(238.81,20.28)(239.40,20.12)
\qbezier(239.40,20.12)(239.99,19.97)(240.58,19.82)
\qbezier(240.58,19.82)(241.17,19.67)(241.76,19.53)
\qbezier(241.76,19.53)(242.35,19.39)(242.94,19.25)
\qbezier(242.94,19.25)(243.53,19.13)(244.12,19.00)
\qbezier(244.12,19.00)(244.71,18.88)(245.30,18.75)
\qbezier(245.30,18.75)(245.89,18.64)(246.48,18.53)
\qbezier(246.48,18.53)(247.07,18.42)(247.66,18.32)
\qbezier(247.66,18.32)(248.25,18.22)(248.84,18.12)
\qbezier(248.84,18.12)(249.43,18.03)(250.02,17.94)
\qbezier(250.02,17.94)(250.61,17.86)(251.20,17.78)
\qbezier(251.20,17.78)(251.79,17.71)(252.38,17.63)
\qbezier(252.38,17.63)(252.97,17.57)(253.56,17.50)
\qbezier(253.56,17.50)(254.15,17.44)(254.74,17.38)
\qbezier(254.74,17.38)(255.33,17.33)(255.92,17.28)
\qbezier(255.92,17.28)(256.51,17.24)(257.10,17.20)
\qbezier(257.10,17.20)(257.69,17.16)(258.28,17.12)
\qbezier(258.28,17.12)(258.87,17.10)(259.46,17.07)
\qbezier(259.46,17.07)(260.05,17.05)(260.64,17.03)
\qbezier(260.64,17.03)(261.23,17.02)(261.82,17.01)
\qbezier(261.82,17.01)(262.41,17.00)(263.00,17.00)
}
\end{picture}\par\raggedright\small\textbf{Figure 1.} Sharp upper bounds for $R=1/2$. The blue curve gives $U$ for general critical pairs. The red curve gives $RV$ for commuting products. The two coincide on the outer quarters.\end{minipage}\end{center}
For a sequence of exact critical pairs, the condition $\|[B_{1,n},B_{2,n}]\|_{2,\sigma}\to0$ suffices for the limiting upper bound $RV$. In the tracial factor there are exact critical pairs for the fixed $h_0$ whose curves converge uniformly to $RV$ and whose commutators on both sides tend to zero in operator norm. In $\mathcal Z$ one obtains a sequence satisfying both product equations exactly, with one squared norm equal to $1/4$ and the other converging to $1/4$ (Section~\hyperlink{j332}{11.6}).

\clearpage\section{Trace zero and a single self-commutator}\label{th1}
The trace is the only condition on the self-adjoint element. The recursion requires trace zero exactly in every matrix corner. A small unitary correction of the model compressions gives this equality for the prescribed element.

\subsection{The trace criterion}
\hypertarget{j75}{}
\begin{proof}[Proof of \hyperlink{kern75}{Theorem A}]\leavevmode\par

We construct a self-adjoint multiplier \(D\) and a skew-adjoint factor \(C\in E\) with \(h=[D,C]\). A real cube root then removes the multiplier (Section~\hyperlink{j79}{1.5}). The real diagonal entries of \(D\) require a stronger estimate for the recursive compressions than the one in Section~\hyperlink{j53}{1.2}. We prove that estimate below.

\subsection{Hereditary matrix corners and ordered spectral models}
\hypertarget{j53}{}
Let \(B=\operatorname{her}_{\mathcal Z}(b_0)\) with \(b_0\ge0\) and \(b_0\ne0\), and suppose that \(B\) is nonunital. The following lemma holds equally in any algebra isomorphic to \(B\). Write \(\tau_B\) for the normalized restriction of the trace and also for its extension to \(\mathcal M(B)\). Let \(T=T^*\in B\) satisfy \(\tau_B(T)=0\).

\begin{lemma}\leavevmode\label{r53x1}\hypertarget{r53x1}{}\ignorespaces
For every integer \(m\ge2\) and every \(\varepsilon>0\) there exist pairwise orthogonal projections \(P_1,\ldots,P_m\in\mathcal M(B)\) satisfying

\JSdisplay{\begin{gathered}[c]
\sum_{i=1}^m P_i=1,\qquad \tau_B(P_i)=1/m,\\
\tau_B(P_iTP_i)=0,\\
\left\lVert P_iTP_i\right\rVert \le
\frac{\operatorname{diam}\sigma(T)}{m}+\varepsilon .
\end{gathered}}
Each corner \(P_iBP_i\) is again isomorphic to a nonunital hereditary subalgebra of \(\mathcal Z\). The projections decompose the entire given algebra \(B\). 
\end{lemma}
This matters at the next compression, whose support can be strictly smaller than \(P_i\).

\smalltopic{An ordered matrix model in the given corner, including atoms}
For \(N=mL\) one has \(B\cong M_N(C)\) with \(C=\operatorname{her}_A(x)\) as in Section~\hyperlink{j14}{12.1} \cite{bassi,coward-elliott-ivanescu}. More precisely, let \(r\) be the trace of the support of a strictly positive coordinate of \(B\) in a hereditary realization. Choose a coordinate \(y\in A\) uniformly distributed on \([0,1]\), and set \(x=(N/r)(y-(1-r/N)1)_+\). Its distribution with respect to the normalized trace on its support is uniform on \([0,1]\). The Hilbert module of a strictly positive element of \(B\) and the direct sum of \(N\) copies of the module of \(x\) have the same noncompact Cuntz class \(r\). Stable rank one gives the module isomorphism and hence the algebra isomorphism. Under this isomorphism \(\tau_B=\operatorname{tr}_N\otimes\tau_C\) by the trace extension in Section~\hyperlink{j14}{12.1}. Each block of \(L\) coordinates has noncompact class \(r/m\) and is therefore also isomorphic to a hereditary subalgebra of \(A\). If \(T=0\), these blocks suffice.

Suppose now that \(T\ne0\). Its spectrum \([\alpha,\beta]\) contains zero and points of both signs. A gap would give a nontrivial projection by functional calculus. The distribution \(\mu\) with respect to the normalized trace \(\tau_B\) has full support. Its nondecreasing quantile \(q\) on \([0,1]\) is therefore continuous, even if \(\mu\) has atoms. Choose \(0<\theta<1\) with \(q(\theta)=0\). For \(\kappa>0\) the function

\JSdisplay{q_\kappa(u)=q(u)+\kappa(u-\theta)}
is strictly increasing. Its distribution under Lebesgue measure is atomless, its distance from \(q\) is at most \(\kappa\), and the absolute value of its mean is at most \(\kappa\).

For fixed \(\kappa\) and arbitrarily large \(N=mL\), construct real continuous functions \(g_j\) on \([0,1]\). Choose \(\ell_j<u_j\) in the interior of quantile interval number \(j\) of \(q_\kappa\). On \([0,\delta]\) let the branch run linearly from zero to \(\ell_j\), then continue within its interval to \(u_j\). If \(\theta\) is a division point \(j/N\), this specifies all branches. Otherwise set \(j_0=\lfloor N\theta\rfloor+1\) and \(\omega=N\theta-\lfloor N\theta\rfloor\). Choose \(\delta<\min(\omega,1/N)\) and \(\ell_{j_0}<0<u_{j_0}\), and let this one branch pass through zero at time \(\omega\). In both cases take \(\delta<1/N\) and choose all piecewise slopes to be nonzero.

The mixture \(\nu=N^{-1}\sum_j(g_j)_*\lambda\) is atomless and its support is an interval. Here \(\lambda\) denotes Lebesgue measure on \([0,1]\). We have \(F_\nu(0)=\theta\). Set

\JSdisplay{f_j=q\circ F_\nu\circ g_j .}
The functions \(f_j\) are ordered, vanish at zero and give \emph{exactly} the measure \(\mu\) on averaging. For each point of \([\delta,1]\) precisely one value \(g_j(t)\) lies in each quantile interval of \(q_\kappa\). Thus \(F_\nu\) differs uniformly from the distribution function of \(q_\kappa\) by at most \(\delta+1/N\). Writing \(\omega_{q_\kappa}\) for the modulus of continuity, we obtain

\JSdisplay{\left\lVert f_j-g_j\right\rVert _\infty
\le\kappa+\omega_{q_\kappa}(\delta+1/N).}
The diagonal matrix \(T_0=\operatorname{diag}(f_j(x))\) belongs to \(M_N(C)\) and has the same distribution under \(\tau_B\) as \(T\). The traces of the support projections therefore agree for every positive spectral cut of either sign part. Each nonzero cut has spectrum accumulating at zero and a noncompact Cuntz class. The corresponding classes thus agree in the hereditary algebra \cite{bassi}. The uniqueness theorem for the interval tree rooted at zero gives unitary conjugates \(T_n\) of \(T\), by unitaries in \(\widetilde B\), which converge in norm to \(T_0\) \cite[Theorem~2]{ciuperca-elliott-santiago}. This argument uses the distribution on both branches of the spectrum.

\smalltopic{Exact trace zero in each of the \(m\) blocks}
Divide the \(N=mL\) coordinates into \(L\) groups. Group \(j\), with \(1\le j\le L\), consists of the indices \(j+sL\) for \(0\le s<m\). Apply the scalar Fourier matrix of order \(m\) to each group. To form one new block, take the coordinate with the same Fourier index from each of the \(L\) groups. The compression of \(T_0\) to this block is diagonal with entries

\JSdisplay{\frac1m\sum_{s=0}^{m-1}f_{j+sL}(x).}
For \(t\ge\delta\), the corresponding value of \(g_{j+sL}(t)\) belongs to coarse quantile interval number \((s+1)\) among the \(m\) intervals of \(q_\kappa\). The group mean differs from the integral of \(q_\kappa\) by at most the sum of the interval lengths divided by \(m\). For \(t\le\delta\) the mean is its value at \(\delta\) multiplied by a scalar between zero and one. This gives the required model norm bound up to an arbitrarily small error. First choose \(\kappa\) small, then \(L\) large, observing that \(\operatorname{diam}q_\kappa([0,1])=\beta-\alpha+\kappa\).

To make the trace exact for the actual element \(T_n\), form the scalar Hermitian matrices

\JSdisplay{S_n=\bigl(\tau_C((T_n)_{ij})\bigr)_{i,j},
\qquad S_n\longrightarrow S_0 .}
The matrix \(S_0\) is diagonal, with entries in nondecreasing order. Choose scalar unitaries \(V_n\) such that \(V_n^*S_nV_n\) is diagonal in increasing order. Along a subsequence \(V_n\) converges to \(V\) with \(VS_0=S_0V\). Equal diagonal entries of \(S_0\) come from equal functions \(f_i=f_j\), since \(f_i\le f_j\) and the distribution of the coordinate \(x\) has full support. Thus \(V\) also commutes with \(T_0\), and \(V_n^*T_nV_n\to T_0\).

Now apply the Fourier matrices group by group. Each of the \(m\) large blocks receives the same scalar trace contribution from each group. Its trace is therefore exactly \(\tau_B(T)/m=0\). For sufficiently large \(n\) the slack in the norm estimate transfers the model bound to all \(m\) blocks at once. Conjugating the block projections back gives \(P_i\) in \(\mathcal M(B)\).

\subsection{Balancing quantiles}
\hypertarget{j76}{}
Let \(B\) be isomorphic to a nonunital hereditary subalgebra of \(\mathcal Z\), with normalized trace \(\tau_B\). We also use its extension to the multiplier algebra. Let \(0\ne T=T^*\in B\) satisfy \(\tau_B(T)=0\). The support of its normalized tracial distribution \(\mu_T\) is the entire spectral interval. Indeed, a spectral gap would yield a nonzero projection in \(B\) by functional calculus. Faithfulness of the trace then gives full support. It follows that the nondecreasing quantile \(q\) on \([0,1]\) is continuous even in the presence of atoms.

For compactly supported probability measures, let \(d_\infty\) denote the essential supremum of the difference of their quantiles in absolute value. In a common space with normalized trace,

\JSdisplay{d_\infty(\mu_S,\mu_T)\le\left\lVert S-T\right\rVert .}
Indeed, when \(\left\lVert S-T\right\rVert \le a\), the spectral projection of \(S\) for \((t+a,\infty)\) and that of \(T\) for \((-\infty,t]\) have zero meet in the finite tracial closure. The sum of their traces is at most one. Interchanging \(S,T\) gives the other quantile inequality.

Fix

\JSdisplay{\begin{gathered}[c]
n=2048,\qquad m=2n,\\
\rho=\frac1{16m},\qquad \lambda=\frac1{4m}.
\end{gathered}}
For \(R>0\) consider the following \textbf{condition at radius \(R\)}. There is a probability measure \(\nu\) such that

\JSdisplay{\begin{gathered}[c]
\tau_B(T)=0,\qquad d_\infty(\mu_T,\nu)\le R/n,\\
\operatorname{supp}(\nu)\subset[-R,R],\\
\nu\ \ge\ \tfrac14\,\operatorname{Unif}[-R,R].
\end{gathered}}
The last inequality is an inequality of measures. The quantile of \(\nu\) is \(8R\)-Lipschitz, since the mass of each subinterval is at least its length divided by \(8R\). In terms of the modulus of continuity \(\omega_q\), we obtain

\JSdisplay{\begin{gathered}[c]
\left\lVert T\right\rVert \le(1+1/n)R,\\
\omega_q(1/n)\le10R/n,\\
q(1/16)\le-R/2+R/n,\\
q(15/16)\ge R/2-R/n .
\end{gathered}}
\runinheading{Balancing.} Take \(k\ge4\) even. Divide the \(N=kL\) fine quantiles \(c_j=q((j-1/2)/N)\) into \(k\) consecutive groups of \(L\) values each. Form \(L\) rows, each taking one value from every group. At each step add the values of the next group in reverse order of the current row sums. For any two rows the differences between the old sums and between the new summands have opposite signs. The diameter of the new row sums is therefore bounded by the larger of the previous diameter and the diameter of the incoming group. By induction it is at most \(\omega_q(1/k)\).

For row \(g\), let \(l_g,u_g\) be the means of its lower and upper halves, respectively, and let \(b_g=(l_g+u_g)/2\) be its overall mean. With \(\bar c_N=N^{-1}\sum_j c_j\to0\) we obtain

\JSdisplay{\left\lvert b_g\right\rvert \le \frac{\omega_q(1/k)}k+\left\lvert \bar c_N\right\rvert .}
\runinheading{At radius \(R\).} Choose \(k=n\) and \(r=\rho R\). The lower and upper \(n/16\) values of each row differ pairwise by at least \((1-2/n)R\). All remaining differences between the upper and lower halves are nonnegative. Hence

\JSdisplay{\begin{gathered}[c]
u_g-l_g\ge (1-2/n)R/8,\\
2\left\lvert b_g\right\rvert \le20R/n^2+2\left\lvert \bar c_N\right\rvert .
\end{gathered}}
Since \(20/n^2<1/(64n)\), for all sufficiently large \(L\) the following holds simultaneously in all rows,

\JSdisplay{2\left\lvert b_g\right\rvert <r/2,\qquad l_g<-r<r<u_g .}
\runinheading{The first step for an arbitrary distribution.} Define

\JSdisplay{\begin{aligned}[c]
d&=2\int_{1/2}^1q(s)\,ds\\
 &=-2\int_0^{1/2}q(s)\,ds>0 .
\end{aligned}}
The strict inequality follows since \(q\) is monotone and nonconstant. Set \(r=d/4\). With \(\Delta=\operatorname{diam}\sigma(T)\) we have in each row

\JSdisplay{\max\bigl\{\left\lvert l_g+d\right\rvert ,\left\lvert u_g-d\right\rvert \bigr\}\le 2\Delta/k .}
On either half of \([0,1]\) both the row mean and the integral lie between the lower and upper Riemann sums for the normalized measure on that half. Hence, for all sufficiently large even \(k\), the same strict inequalities hold for \(b_g,l_g,u_g\). This choice of \(k\) depends on \(T\) and is needed only at the first stage.

\subsection{Exact compressions of the given element}
\hypertarget{j77}{}
\topic{Four diagonal entries and a uniformly distributed component}
\runinheading{Decomposition lemma.} In either case of Section~\hyperlink{j76}{1.3} there are \(p=2k\) orthogonal projections \(P_i\in\mathcal M(B)\) with sum one and \(\tau_B(P_i)=1/p\). Each corner \(B_i=P_iBP_i\) is again isomorphic to a nonunital hereditary subalgebra of \(\mathcal Z\). For its normalized corner trace, each \(T_i=P_iTP_i\) satisfies the condition of Section~\hyperlink{j76}{1.3} at radius \(r\). In the regular step \(p=m\) and \(r=\rho R\).

\runinheading{Matrix model.} Choose \(a=2p\). The first part of Section~\hyperlink{j53}{1.2} gives a representation

\JSdisplay{B\cong M_{aN}\bigl(\operatorname{her}(x)\bigr),}
in which the distribution of \(x\) with respect to the normalized trace on its support is uniform on \([0,1]\). To see this, split the noncompact Cuntz class of \(B\) into \(aN\) equal classes. Module classification in stable rank one identifies their direct sum with the module of \(B\) \cite{bassi,coward-elliott-ivanescu}. Each group of the same number of coordinates again has a noncompact class.

In the matrix model take \(a\) copies of the same list \(f_1(x),\ldots,f_N(x)\) from Section~\hyperlink{j53}{1.2}. The resulting diagonal matrix has precisely the tracial distribution \(\mu_T\). Put \(w_\delta(t)=\min(t/\delta,1)\). For each prescribed error \(\eta>0\), sufficiently large \(L\) and a suitable \(0<\delta<1/N\), we have

\JSdisplay{\max_j\left\lVert f_j-w_\delta c_j\right\rVert _\infty<\eta .}
Indeed, Section~\hyperlink{j53}{1.2} first gives branches \(g_j\) that start linearly from zero on \([0,\delta]\) and then lie in fine quantile interval number \(j\) of \(q_\kappa\). Both at the end of the initial linear segment and on \([\delta,1]\), their distance from \(c_j\) is at most \(\kappa+\omega_q(1/N)\). The subsequent quantile correction giving \(f_j\) changes each branch by at most \(\kappa+\omega_{q_\kappa}(\delta+1/N)\). Choosing first \(\kappa\) small and then \(L\) large proves the assertion and also gives \(f_j(0)=0\).

On each sign branch the model matrix and \(T\) have the same Cuntz classes for all positive spectral cuts. For each nonzero such cut \(b\), passing to \((b-\varepsilon)_+\) strictly decreases the support trace for every sufficiently small \(\varepsilon>0\), since the distribution has full interval support. Thus the class of \(b\) is noncompact and is determined by its support trace \cite{bassi}. The uniqueness theorem for the interval tree rooted at zero now gives arbitrarily close unitary approximation in norm in the same \(B\) \cite[Theorem~2]{ciuperca-elliott-santiago}. This also applies if \(\mu_T\) has an atom at zero.

\runinheading{Rotating a row.} Take two copies of a row and denote its three means by \(l,u,b\). This gives a block of size \(p=2k\). First use the constant row values \(c_j\). In each copy conjugate the lower and upper halves separately by Fourier matrices of order \(k/2\). Their diagonals are constant with values \(l\) and \(u\), respectively, and all entries between the two halves vanish.

Within each copy pair the lower index numbered \(j\) with the upper index numbered \(j\). A real rotation with weights \(\sqrt{1-s}\) and \(\sqrt s\) gives the two diagonal values

\JSdisplay{v=(1-s)l+su,\qquad 2b-v .}
Choose the first diagonal value to be \(v(t)\) in the first copy and \(-v(t)\) in the second. For \(t\le\delta\) take \(v(t)=-r\), then let \(v\) run linearly from \(-r\) to \(r\). The rotations are continuous because \(l<-r<r<u\). The two second coordinates belong to different copies, so the entry joining them is zero. Another rotation with weights \(1/\sqrt2,1/\sqrt2\) replaces their diagonal entries by their mean. The four entries in each group are now

\JSdisplay{v(t),\quad -v(t),\quad 2b,\quad 2b .}
For the comparison matrix with entries \(w_\delta(t)c_j\), multiply all four expressions by \(w_\delta(t)\). Their absolute values are at most \(r\). On \([\delta,1]\), for uniformly distributed \(t\), each of the first two entries has uniform distribution on \([-r,r]\). The matrix unitaries used here are continuous functions of \(x\) with values in the multiplier algebra. At zero they may take arbitrary scalar unitary values.

\runinheading{Distribution among \(p\) corners.} Take \(p\) copies of the double block of each row, using precisely \(p^2L=aN\) coordinates. Assign one coordinate from each double block to each of the \(p\) corners. Shift the assignment cyclically through the \(p\) copies so that each corner receives each position in the double block exactly once. The compressions are therefore diagonal across double blocks. With the normalized corner trace, each compressed comparison matrix has a distribution \(\nu_i\) satisfying

\JSdisplay{\begin{gathered}[c]
\operatorname{supp}(\nu_i)\subset[-r,r],\\
\nu_i\ge \frac{1-\delta}{2}\,
             \operatorname{Unif}[-r,r].
\end{gathered}}
Here \((1-\delta)/2>1/4\). Applying the same rotations to the model matrix with the exact functions \(f_j\) gives \(A\). Each position of a double block occurs exactly once in each corner, so for the fixed coordinate projections \(Q_i\) we have the exact equalities

\JSdisplay{\tau_B(Q_i A Q_i)=\tau_B(A)/p=0 .}
Each compression of \(A\) is at norm distance less than \(\eta\) from its comparison matrix.

\hypertarget{j78}{}
\topic{Exact vanishing of the trace for compressions of the given element}
At this point the equality concerns the model \(A\). To iterate we need it for the original \(T\). We therefore track an off-diagonal entry through the rotation.

At \(t_0=(1+\delta)/2\) we have \(v(t_0)=0\) and \(w_\delta(t_0)=1\). The entry joining the first and second coordinates of the first copy in the rotated two-by-two block has absolute value \(\sqrt{(-l)u}\). After the two second coordinates are rotated, the entry joining the first coordinate to one of them has absolute value

\JSdisplay{\sqrt{(-l)u/2}>r/\sqrt2 .}
Label these two positions first and second in the double block. The comparison matrix has a nonzero entry there. If \(\eta<r/(4n)\), the same holds for \(A\), since \(x\) has full spectrum. By the cyclic assignment, for every pair of adjacent indices one has

\JSdisplay{V_i=Q_{i+1}A Q_i\ne0,\quad 1\le i<p .}
Put \(K_i=V_i-V_i^*\in B\). For \(s\in\mathbb R^{p-1}\) and \(S=S^*\in B\) satisfying \(\tau_B(S)=0\), consider

\JSdisplay{\begin{gathered}[c]
U(s)=\exp\left(\sum_i s_iK_i\right),\\
G_j(s,S)=\tau_B\bigl(Q_jU(s)SU(s)^*Q_j\bigr).
\end{gathered}}
The sum of the \(G_j\) is zero, and \(G(0,A)=0\). At this point the derivative with respect to \(s\) has columns

\JSdisplay{\partial_i G(0,A)
=2\tau_B(V_i^*V_i)(e_{i+1}-e_i).}
All the weights are positive. These columns form a basis for the hyperplane of coordinate sum zero in \(\mathbb R^p\). For each traceless \(S\) sufficiently close to \(A\), the implicit function theorem therefore gives parameters satisfying \(G(s(S),S)=0\), with \(s(S)\to0\) as \(S\to A\).

The unitary norm approximation in Section~\hyperlink{j77}{1.4} supplies elements \(S=W T W^*\) arbitrarily close to \(A\). The model rotation may lie in \(\mathcal M(B)\). Having chosen the model, we can thus arrange \(\left\lVert U(s) S U(s)^*-A\right\rVert <r/(4n)\). Pull back the \(Q_i\) by \(U(s)W\). For the \emph{actual} compressions the following now hold simultaneously in the normalized corners,

\JSdisplay{\begin{gathered}[c]
\tau_{B_i}(P_iTP_i)=0,\\
d_\infty(\mu_{P_iTP_i},\nu_i)<r/n .
\end{gathered}}
The second estimate follows by comparing both matrices in norm with the comparison matrices and applying the quantile bound in Section~\hyperlink{j76}{1.3}. The decomposition is exact for each given \(T\). In each next corner we start again with its actual compression. This proves the decomposition lemma.

\subsection{Recursion and removal of the multiplier}
\hypertarget{j79}{}
\runinheading{Recursion.} Suppose first that \(h\) satisfies the condition at radius \(R\) in a corner \(B\). The tracial distribution of the fixed \(h=\iota_0(H)\) is uniform on \([-1/2,1/2]\). It has no atom at zero, so the support of \(\left\lvert h\right\rvert\) has trace one. In \(E\) we may therefore start directly with \(R=1/2\). Start with \(P_{\varnothing}=1_{\mathcal M(B)}\) and apply the decomposition lemma recursively. Each node \(v\) has \(m\) children. For \(T_v=P_v hP_v\) it follows that

\JSdisplay{\left\lVert T_v\right\rVert \le (1+1/n)\rho^{\left\lvert v\right\rvert }R.}
All child projections lie in \(\mathcal M(B)\). Indeed, for a multiplier projection \(P\), extension by zero on the complementary Hilbert module identifies \(\mathcal M(PBP)\) with \(P\mathcal M(B)P\). Any two projections in the tree are nested or orthogonal.

Put \(a_j=(j-1)/m\) for \(1\le j\le m\). The series defining the self-adjoint multiplier \(D\) converges in norm.

\JSdisplay{\begin{gathered}[c]
D=\sum_{d=0}^{\infty}\lambda^d D_d,\\
D_d=\sum_{\left\lvert v\right\rvert =d}\sum_{j=1}^m a_jP_{vj},\\
\left\lVert D\right\rVert \le(1-\lambda)^{-1}<2 .
\end{gathered}}
Let \(i\ne j\) be two children of \(v\) and put \(d=\left\lvert v\right\rvert\). On \(P_{vi} B P_{vj}\) all earlier digits of \(D\) act equally on the two sides. The digits at position \(d\) differ by \(a_i-a_j\). The total contribution from subsequent digits is

\JSdisplay{\begin{gathered}[c]
\lambda^{-d}[D,X]=(a_i-a_j)X+F(X),\\
\left\lVert F\right\rVert \le\frac{2\lambda}{1-\lambda}
             <\frac{3}{4m}.
\end{gathered}}
Since \(\left\lvert a_i-a_j\right\rvert \ge1/m\), the Neumann series gives the unique solution \(X_{vij}\) of \([D,X_{vij}]=P_{vi}hP_{vj}\) in this matrix corner, with

\JSdisplay{\left\lVert X_{vij}\right\rVert \le 4m\lambda^{-d}\left\lVert T_v\right\rVert .}
Since \(D\) and \(h\) are self-adjoint, \(X_{vji}=-X_{vij}^*\). Sum all off-diagonal solutions at level \(d\) to obtain \(C_d\in B\). The parent blocks are orthogonal. The norm of an \(m\) by \(m\) block matrix is at most \(m\) times the largest block norm. Thus

\JSdisplay{\begin{gathered}[c]
C_d^*=-C_d,\qquad \rho/\lambda=1/4,\\
\left\lVert C_d\right\rVert \le4m^2(1+1/n)R\,4^{-d}.
\end{gathered}}
The series \(C=\sum_d C_d\) converges in \(B\). With \(H_d=\sum_{\left\lvert v\right\rvert =d}P_vhP_v\) we have \([D,C_d]=H_d-H_{d+1}\) and \(\left\lVert H_d\right\rVert \to0\). This gives exactly

\JSdisplay{\begin{gathered}[c]
h=[D,C],\\
D^*=D,\qquad C^*=-C .
\end{gathered}}
\runinheading{An arbitrary \(h\) satisfying \(\tau(h)=0\).} If \(h=0\), take \(z=0\). Otherwise the spectrum contains points of both signs and \(E=\operatorname{her}(\left\lvert h\right\rvert )\) is nonunital. A unit of \(E\) would be a nonzero projection in \(\mathcal Z\), hence \(1\), forcing the strictly positive element \(\left\lvert h\right\rvert\) to be invertible. The normalized trace on \(E\) vanishes on \(h\).

Apply the initial step for an arbitrary tracial distribution in Section~\hyperlink{j76}{1.3} to \(E,h\). It gives finitely many corners satisfying the condition at the same radius \(r\). In each of them the recursion just proved gives \(P_i h P_i=[D_i,C_i]\) with \(D_i=D_i^*\), \(\left\lVert D_i\right\rVert <2\) and \(C_i^*=-C_i\). In \(\mathcal M(E)\) define

\JSdisplay{D=\sum_{j=1}^{p}\bigl(5jP_j+D_j\bigr).}
On \(P_i E P_j\) for \(i\ne j\) the map \([D,\,\cdot\,]\) acts as \(5(i-j)\) times the identity plus \(X\mapsto D_iX-XD_j\). The latter map has norm less than four, so the Neumann series also solves these finitely many off-diagonal equations. Placing the \(C_i\) on the diagonal again gives \(h=[D,C]\) with \(C\in E\) and \(C^*=-C\).

\runinheading{Both factors in \(E\).} Set \(Y=-\mathrm i C=Y^*\) and use continuous functional calculus to form the real cube root

\JSdisplay{\begin{gathered}[c]
S=\operatorname{sgn}(Y)\left\lvert Y\right\rvert ^{1/3}\in E,\\
L=DS^2+SDS+S^2D\in E .
\end{gathered}}
The function \(t\mapsto\operatorname{sgn}(t)\left\lvert t\right\rvert ^{1/3}\) vanishes at zero. We have \(L=L^*\) and \([L,S]=[D,S^3]=[D,Y]\). It follows that

\JSdisplay{\begin{gathered}[c]
z=\frac{L-\mathrm i S}{\sqrt2}\in E,\\
zz^*-z^*z=\mathrm i[L,S]=h .
\end{gathered}}
The converse in \hyperlink{r75x0}{Theorem~A} follows from the trace identity. 
\end{proof}
For the fixed \(h\) every self-commutator satisfies \(\left\lVert z\right\rVert ^2\ge\left\lVert h\right\rVert =1/2\), since \(0\le zz^*,z^*z\le\left\lVert z\right\rVert ^2 1\).

\subsection{Norm control with prescribed relative trace}
\hypertarget{j90}{}
\begin{lemma}\leavevmode\label{r90x0}\hypertarget{r90x0}{}\ignorespaces
Let \(0\ne T=T^*\in\mathcal Z\) satisfy \(\tau(T)=0\). Put \(F=\operatorname{her}(\left\lvert T\right\rvert )\) and denote the normalized trace on the support by \(\tau_F\). For \(0<\beta\le1\) we have

\JSdisplay{\begin{gathered}[c]
\tau_F(\left\lvert T\right\rvert )\ge\beta\left\lVert T\right\rVert \\
\Longrightarrow\quad T=\Gamma(d),\quad d\in F,\\
\left\lVert d\right\rVert ^2\le C_\beta\left\lVert T\right\rVert .
\end{gathered}}
\end{lemma}

\begin{proof}
 Let \(q\) be the quantile of \(T\) for \(\tau_F\) and put \(m_0=q(1/2)\). Since \(\int_0^1 q=0\), the number \(d_0\) of Section~\hyperlink{j76}{1.3} satisfies

\JSdisplay{\begin{aligned}[c]
d_0&=2\int_{1/2}^1q(t)\,dt,\\
d_0&=\int_0^1\left\lvert q(t)-m_0\right\rvert \,dt,\\
\left\lvert m_0\right\rvert &\le d_0,\\
\beta\left\lVert T\right\rVert &\le\tau_F(\left\lvert T\right\rvert )\le2d_0 .
\end{aligned}}
Choose an even integer \(k\ge256/\beta\) and set \(p=2k\) and \(r=d_0/4\). The lower and upper row means \(l_g,u_g\) of Section~\hyperlink{j76}{1.3} differ from \(-d_0,d_0\) by at most \(4\left\lVert T\right\rVert /k\le d_0/32\). Hence with \(b_g=(l_g+u_g)/2\) the bounds \(2\left\lvert b_g\right\rvert <r/2\) and \(l_g<-r<r<u_g\) hold. Section~\hyperlink{j77}{1.4} now gives exactly \(p\) trace-zero compressions at radius \(r\).

Let \(n=2048\), \(m=2n\) and \(K=(16/3)m^2(1+1/n)\). Summing the level estimates from Section~\hyperlink{j79}{1.5} gives \(\left\lVert D_i\right\rVert <2\) and \(\left\lVert C_i\right\rVert \le Kr\) in each corner. At the first stage, with diagonal shifts \(5i\), the inverses of the off-diagonal maps have norm at most \((5\left\lvert i-j\right\rvert -4)^{-1}\le1\). Since \(r\le\left\lVert T\right\rVert\), this gives in total

\JSdisplay{\begin{gathered}[c]
T=[D,C],\qquad D=D^*,\\
C=-C^*,\\
\left\lVert D\right\rVert \le5p+2,\quad \left\lVert C\right\rVert \le(K+p)\left\lVert T\right\rVert  .
\end{gathered}}
The cube root in Section~\hyperlink{j79}{1.5} gives \(L,S\in F_{\mathrm{sa}}\) with \(\mathrm i[L,S]=T\) and \(\left\lVert L\right\rVert \left\lVert S\right\rVert \le3\left\lVert D\right\rVert \left\lVert C\right\rVert\). Rescale \(L,S\) by reciprocal factors until their norms are equal. For \(d=(L-\mathrm iS)/\sqrt2\) the assertion follows with

\JSdisplay{C_\beta=6(5p+2)(K+p).\qedhere}
\end{proof}

\clearpage\section{Sharp norms and spectral endpoints}\label{th2}
We first determine the norm infima for symmetric spectral distributions. We then study the equality case at the spectral endpoints and the stability of the associated square-zero relation.

\subsection{Symmetric distributions and optimal factor norms}
\hypertarget{j80}{}
\topic{Sharp factor norms for an exact self-commutator}
\begin{proof}[Proof of \hyperlink{kern80}{Theorem B}]\leavevmode\par

\begin{corollary}\leavevmode\label{r80x6}\hypertarget{r80x6}{}\ignorespaces
First consider the norm estimates resulting from approximation by \(w\). When \(w^2=0\), the positive elements \(ww^*\) and \(w^*w\) are orthogonal. Hence \(w+w^*\) and \(\mathrm i(w-w^*)\) both have norm \(\left\lVert w\right\rVert\). Setting

\JSdisplay{A=\frac{z+z^*}{\sqrt2},\qquad
B=\frac{z^*-z}{\mathrm i\sqrt2},}
gives \(h=\mathrm i[A,B]\). As \(\varepsilon\downarrow0\), both norms tend to \(\sqrt{R/2}\). The lower bounds follow from \(\left\lVert \Gamma(z)\right\rVert \le\left\lVert z\right\rVert ^2\) and \(\left\lVert [A,B]\right\rVert \le2\left\lVert A\right\rVert \left\lVert B\right\rVert\). Moreover,

\JSdisplay{\left\lVert z^2\right\rVert \le\varepsilon(2\sqrt R+\varepsilon).}
\end{corollary}

The construction in Section~\hyperlink{j81}{2.1} proves the theorem. If \(h=0\), take \(z=w=0\).

\hypertarget{j81}{}
\topic{Two small diagonal blocks and a large off-diagonal entry}
Assume \(R>0\). Use a fixed identification \(E\cong M_2(C)\) with \(C=\operatorname{her}(x)\) as in Sections~\hyperlink{j53}{1.2} and \hyperlink{j62}{12.5}. The positive coordinate \(x\) is uniformly distributed on \([0,1]\) for the normalized trace on its support. To obtain it, divide the noncompact Cuntz class of the module of \(\left\lvert h\right\rvert\) into two equal classes \cite{bassi,coward-elliott-ivanescu}. The distribution for the normalized trace on \(E\) is obtained from the distribution in \(\mathcal Z\) by removing the mass at zero and normalizing the remainder. This applies because \(\left\lvert h\right\rvert\) is strictly positive in \(E\).

Let \(q\) be the quantile of \(\left\lvert h\right\rvert\) for this normalized support trace, and put \(b=q(x)\in C\). Then \(q(0)=0\), \(q(s)>0\) for \(s>0\), and \(\left\lVert b\right\rVert =R\). This quantile is continuous since the spectrum of \(\left\lvert h\right\rvert\) is the entire interval \([0,R]\) and the trace is faithful. Atoms above zero are allowed. Symmetry gives, in the normalized trace on \(M_2(C)\),

\JSdisplay{\mu_{\operatorname{diag}(b,-b)}=\mu_h^{E},}
where the distribution on the right is taken in the normalized corner \(E\).

Let \(\chi\) be the function that is affine on the indicated subintervals and takes the following vertex values,

\JSdisplay{\begin{gathered}[c]
\chi=0\quad\text{on }[0,1/2],\qquad \chi(1)=0,\\
\chi(5/8)=1,\qquad \chi(7/8)=-1 .
\end{gathered}}
For \(0<r<q(1/2)\) set

\JSdisplay{\begin{gathered}[c]
f_r=r\chi(x),\qquad g_r=(b^2-f_r^2)^{1/2},\\
M_r=\begin{pmatrix} f_r&g_r\\g_r&-f_r\end{pmatrix},\\
M_0=\begin{pmatrix}0&b\\b&0\end{pmatrix}.
\end{gathered}}
We have \(\left\lvert f_r\right\rvert \le b\). The entries commute, and the two pointwise eigenvalues of \(M_r\) are \(q(s),-q(s)\). Thus \(M_r\) has precisely the distribution of \(h\) in \(E\) with its normalized trace. We also have \(\left\lVert g_r-b\right\rVert \le r\). The distribution of each diagonal entry under the normalized trace on \(C\) is

\JSdisplay{\nu_r=\tfrac12\delta_0+\tfrac12\operatorname{Unif}[-r,r].}
Indeed, on the second half of \([0,1]\), the function \(\chi\) takes almost every value in \([-1,1]\) twice, on segments of absolute slope eight.

\runinheading{The actual compression.} As in Section~\hyperlink{j77}{1.4}, the Cuntz classes of all positive cuts on both sign branches of \(M_r\) and \(h\) agree. Theorem 2 of Ciuperca, Elliott and Santiago \cite{ciuperca-elliott-santiago} gives unitary conjugates of the image of \(h\) arbitrarily close to \(M_r\). The small unitary trace correction from Section~\hyperlink{j78}{1.4} is one-dimensional here. For \(V=e_{22}M_re_{11}\) we have \(V\ne0\), and the derivative of the second block trace in the direction \(V-V^*\) is \(2\tau_E(V^*V)>0\). The two block traces sum to zero. Consequently, with \(n=2048\) from Section~\hyperlink{j76}{1.3}, there is a unitary conjugate \(T\) of the \emph{given} \(h\) satisfying both

\JSdisplay{\begin{gathered}[c]
\left\lVert T-M_r\right\rVert <r/n,\\
\tau_C(T_{11})=\tau_C(T_{22})=0 .
\end{gathered}}
The quantiles of the two compressions are therefore at distance less than \(r/n\) from those of \(\nu_r\). They satisfy the condition of Section~\hyperlink{j76}{1.3} at radius \(r\). The regular part of Section~\hyperlink{j79}{1.5} gives, for \(j=1,2\),

\JSdisplay{\begin{gathered}[c]
T_{jj}=[D_j,C_j],\\
D_j=D_j^*\in\mathcal M(C),\qquad \left\lVert D_j\right\rVert <2,\\
C_j=-C_j^*\in C,\qquad \left\lVert C_j\right\rVert \le K r .
\end{gathered}}
Here \(K=(16/3)m^2(1+1/n)\) with \(m=2n\) is fixed, since the norm of the contribution at each level is bounded by \(4m^2(1+1/n)r\,4^{-d}\). The linear estimate in \(r\) is needed to assemble the blocks.

\runinheading{The off-diagonal entry.} Take \(t\downarrow0\) with \(0<t<1/4\) and choose \(r=Rt^2\). In \(\mathcal M(M_2(C))\) put

\JSdisplay{\begin{gathered}[c]
J=\operatorname{diag}(1,-1),\\
D=J+t\operatorname{diag}(D_1,D_2).
\end{gathered}}
The equation for the upper off-diagonal entry \(X\in C\) reads

\JSdisplay{2X+t(D_1X-XD_2)=T_{12}.}
As a map from \(C\) to \(C\) the perturbation has norm at most \(4t\). The Neumann series gives \(X\), and \(\left\lVert T_{12}-b\right\rVert \le r/n+r\) implies \(X\to b/2\). On the diagonal, \(\left\lVert C_j/t\right\rVert \le KRt\). Consequently, in the fixed matrix coordinates,

\JSdisplay{\begin{gathered}[c]
C'=\begin{pmatrix} C_1/t&X\\-X^*&C_2/t\end{pmatrix},\\
[D,C']=T,\qquad C'^*=-C',\\
D\longrightarrow J,\qquad C'\longrightarrow C_0,\\
C_0=\tfrac12\begin{pmatrix}0&b\\-b&0\end{pmatrix}.
\end{gathered}}
Both limits are in norm. The element \(D\) belongs to the multiplier algebra, and \(C'\) belongs to \(M_2(C)\). The unitaries taking us back to the original \(h\) may depend on \(t\).

\hypertarget{j82}{}
\topic{Two factors obtained from the square root of the same absolute value}
\begin{lemma}\leavevmode\label{r82x0}\hypertarget{r82x0}{}\ignorespaces
Let \(I\) be a \(C^*\)-algebra, and let \(D=D^*\in\mathcal M(I)\) and \(Y=Y^*\in I\). Set

\JSdisplay{\begin{gathered}[c]
S=\operatorname{sgn}(Y)\left\lvert Y\right\rvert ^{1/2},\\
P=S_+,\qquad Q=S_-,\qquad Y=S\left\lvert S\right\rvert  .
\end{gathered}}
Give the function \(y\mapsto\operatorname{sgn}(y)\sqrt{\left\lvert y\right\rvert }\) the value zero at zero. There exists \(L=L^*\in I\), norm-continuous in \((D,Y)\), such that \([L,S]=[D,Y]\). If \(DS=-SD\), this choice also gives \(L=D\left\lvert S\right\rvert\).
\end{lemma}

\runinheading{Formula.} Define the norm-convergent integral

\JSdisplay{H=\int_0^\infty
        P e^{-uP}\,D\,Q e^{-uQ}\,du .}
For \(u>0\), the two outer factors each have norm at most \(\min(\left\lVert S\right\rVert ,1/(eu))\). The product of these bounds gives an integrable majorant uniform on bounded sets of \(D,Y\). The integrand lies in \(I\). This yields \(H\in I\) and norm continuity even when zero is an accumulation point of \(\sigma(Y)\).

Integrating the negative derivative of the integrand gives \(PH+HQ=PDQ\). Since \(PQ=0\), we have \(HP=QH=0\). Hence

\JSdisplay{\begin{gathered}[c]
[H,S]=-PDQ,\\
[H^*,S]=QDP .
\end{gathered}}
Now put

\JSdisplay{L=D\left\lvert S\right\rvert +\left\lvert S\right\rvert D-2(H+H^*).}
The commutator of the sum of the first two terms with \(S\) is \([D,Y]-2PDQ+2QDP\). Substitution gives \([L,S]=[D,Y]\). From \(DS=-SD\) we obtain \(PD=DQ\) and \(D\left\lvert S\right\rvert =\left\lvert S\right\rvert D\). In this case,

\JSdisplay{H=D\int_0^\infty Q^2e^{-2uQ}\,du=DQ/2 .}
This follows by scalar functional calculus, including the value at zero. We thus have \(H+H^*=D\left\lvert S\right\rvert /2\) and \(L=D\left\lvert S\right\rvert\).

\runinheading{Application to Section~\hyperlink{j81}{2.1}.} Put \(Y=-\mathrm i C'\) and \(Y_0=-\mathrm i C_0\). Then

\JSdisplay{\begin{gathered}[c]
Y\longrightarrow Y_0,\qquad JY_0=-Y_0J,\\
\left\lvert Y_0\right\rvert =\tfrac12\operatorname{diag}(b,b).
\end{gathered}}
The corresponding factors from the lemma converge in norm to

\JSdisplay{\begin{gathered}[c]
S_0=\operatorname{sgn}(Y_0)\left\lvert Y_0\right\rvert ^{1/2},\\
L_0=J\left\lvert S_0\right\rvert .
\end{gathered}}
We have \(L_0^2=S_0^2\) and \(L_0S_0=-S_0L_0\). In \(M_2(C)\) define

\JSdisplay{z_t=\frac{L-\mathrm iS}{\sqrt2},\qquad
w_0=\frac{L_0-\mathrm iS_0}{\sqrt2}.}
For each parameter \(t\) and for the limiting factor,

\JSdisplay{\begin{gathered}[c]
\Gamma(z_t)=\mathrm i[D,Y]=T,\qquad z_t\to w_0,\\
w_0^2=0,\qquad
\Gamma(w_0)=\mathrm i[J,Y_0]=M_0 .
\end{gathered}}
Hence \(\left\lVert w_0\right\rVert ^2=\left\lVert \Gamma(w_0)\right\rVert =\left\lVert b\right\rVert =R\). For each \(t\) apply the same inverse conjugation and inverse corner identification to \(z_t,w_0\). The resulting \(z,w\in E\) satisfy \(\Gamma(z)=h\), \(w^2=0\) and \(\left\lVert z-w\right\rVert =\left\lVert z_t-w_0\right\rVert \to0\). The inverse image of \(w_0\) under the fixed corner identification is the required \(w_\star\). The orbit approximation in \cite{ciuperca-elliott-santiago} uses unitaries of the unitization. The trace correction is also the exponential of a skew-adjoint element of the corner. Thus all the resulting \(w\) lie in the stated unitary orbit. This proves \hyperlink{r80x1}{Theorem~B}.
\end{proof}

\hypertarget{j83}{}
\topic{Tracial distributions admitting factors with arbitrarily small square}
\begin{theorem}\leavevmode\label{r83x0}\hypertarget{r83x0}{}\ignorespaces
Let \(h=h^*\in\mathcal Z\) satisfy \(\tau(h)=0\) and \(E=\operatorname{her}(\left\lvert h\right\rvert )\). Then

\JSdisplay{\begin{gathered}[c]
\mu_h=\mu_{-h}\\
\Longleftrightarrow\\
\inf_{\substack{z\in E\\\Gamma(z)=h}}\left\lVert z^2\right\rVert =0 .
\end{gathered}}
\end{theorem}

The set in the infimum is nonempty by Section~\hyperlink{j75}{1.1}. The forward implication follows from Section~\hyperlink{j80}{2.1}. For the converse we prove two norm estimates valid in every unital \(C^*\)-algebra with a tracial state. Write

\JSdisplay{\begin{gathered}[c]
p=zz^*,\qquad q=z^*z,\\
M=\left\lVert z\right\rVert ^2,\qquad s=\left\lVert z^2\right\rVert .
\end{gathered}}
Then \(\left\lVert p^{1/2}q p^{1/2}\right\rVert =s^2\), since this is also the norm of \(z p z^*=z^2(z^2)^*\). From \(p^2=p^{1/2}(h+q)p^{1/2}\) and \(h=p-q\) we obtain

\JSdisplay{\begin{gathered}[c]
M^2\le R M+s^2,\qquad R=\left\lVert h\right\rVert ,\\
R\le M\le\frac{R+\sqrt{R^2+4s^2}}2 .
\end{gathered}}
In particular, \(s\to0\) already forces \(M\to R\). Also, \(\left\lVert pq\right\rVert \le M s\) by factoring through \(p^{1/2}q^{1/2}\). In the expansion of \((p-q)^j\) each mixed word contains adjacent letters \(pq\) or \(qp\). For odd \(j\ge3\) the traces of the pure powers \(p^j,q^j\) cancel. Thus

\JSdisplay{\left\lvert \tau(h^j)\right\rvert \le(2^j-2)M^{j-1}s .}
If there is a sequence with \(s\to0\), all odd moments vanish. Polynomials are dense in \(C([-R,R])\), so the distributions of \(h\) and \(-h\) agree.

\runinheading{An explicit bound for an asymmetric distribution.} For the third moment cyclicity gives the sharper estimate

\JSdisplay{\begin{gathered}[c]
\tau(h^3)=3\tau(pq^2-p^2q),\\
\left\lvert \tau(h^3)\right\rvert \le3M\,\tau(pq)\le3M s^2 .
\end{gathered}}
Indeed, \(\tau(pq^2)\) and \(\tau(p^2q)\) both lie between zero and \(M\tau(pq)\), and \(\tau(pq)=\tau((z^2)^*z^2)\). In the example \(h=u^2-\tfrac13 1\) of Section~\hyperlink{j75}{1.1}, with \(u\) uniformly distributed on \([0,1]\), we have

\JSdisplay{\begin{gathered}[c]
\left\lVert h\right\rVert =2/3,\\
\tau(h^3)=\int_0^1(t^2-1/3)^3\,dt=\frac{16}{945},\\
\Gamma(z)=h\quad\Longrightarrow\quad
\left\lVert z^2\right\rVert >1/11 .
\end{gathered}}
For \(R>0\) the quadratic bound gives \(M\le R+s^2/R\). If \(s\le1/11\), this would give \(3Ms^2\le2/121+9/(2\cdot121^2)<16/945\). By Section~\hyperlink{j75}{1.1} the element is a single exact self-commutator, although the square of every possible factor stays a positive norm distance from zero.

\runinheading{Approximation and attainment.} For the uniformly distributed embeddings of Section~\hyperlink{j32}{4.3} that admit no square-zero factor, the infimum in \hyperlink{r83x0}{Theorem~2.3} is zero and is unattained. No minimizing sequence has a norm-convergent subsequence, since its limit would satisfy both \(\Gamma(z)=h\) and \(z^2=0\). Whether a factor for the fixed \(h=\iota_0(H)\) attains the norm bound \(\left\lVert z\right\rVert ^2=1/2\) is a separate question.

\subsection{Endpoint vectors and necessary trace conditions}
\hypertarget{j71}{}
\topic{Minimizing pairs at the two spectral endpoints}
Let \(A\) be a unital \(C^*\)-algebra with \(h=h^*=XY-YX\ne0\) and \(R=\left\lVert h\right\rVert\). Put \(D=XY+YX\) and \(M=\left\lVert X\right\rVert \left\lVert Y\right\rVert\). In the operator order,

\JSdisplay{D^*D,\ DD^*\ \le\ 4M^2 1-h^2 .}
Indeed, \(D^*D+h^2=2((XY)^*(XY)+(YX)^*(YX))\). Interchanging the products gives the second inequality. If \(M=R/2\), then \(D\) belongs to \(\operatorname{her}_A(R^2 1-h^2)\), as follows by cutting down on both sides with an approximate identity obtained from the continuous functional calculus of \(R^2 1-h^2\).

\begin{theorem}\leavevmode\label{r71x3}\hypertarget{r71x3}{}\ignorespaces
In any unital representation write \(p_s=1_{\{sR\}}(h)\) for \(s=\pm1\) and omit the representation symbol. For a minimizing pair,

\JSdisplay{\begin{gathered}[c]
p_sXp_s=p_sYp_s=0,\\
XYp_s=\tfrac{sR}{2}p_s,\qquad
YXp_s=-\tfrac{sR}{2}p_s .
\end{gathered}}
Furthermore \(X/\left\lVert X\right\rVert\), \(Y/\left\lVert Y\right\rVert\) and their adjoints are isometries on \(p_s\mathcal H\). 
\end{theorem}
Indeed, take \(P=X/\left\lVert X\right\rVert\) and \(Q=Y/\left\lVert Y\right\rVert\). Conditions \(Dp_s=0\) and \(hp_s=sRp_s\) give \(PQp_s=sp_s\) and \(QPp_s=-sp_s\). Equality in the contraction bound gives

\JSdisplay{Qp_s=sP^*p_s,\qquad Pp_s=-sQ^*p_s .}
Compress and take the adjoint of the first equality. The second gives \(p_sPp_s=0\) and hence \(p_sQp_s=0\).

\runinheading{The fixed source algebra.} Let \(h=\iota_0(H)\) be as in Section~\hyperlink{j12}{3.4}. Every unital completely positive extension \(\Theta\) of either endpoint evaluation to \(\mathcal Z\) satisfies, for every minimizing pair,

\JSdisplay{\begin{gathered}[c]
\Theta(X)=\Theta(Y)=0,\\
\Theta(XY)=-\tfrac14\,1,\qquad
\Theta(YX)=\tfrac14\,1 .
\end{gathered}}
Indeed, \(H(0)=H(1)=-1/2\). In a Stinespring representation \(\Theta(a)=V^*\pi(a)V\), the range of \(V\) is contained in the eigenspace of \(\pi(h)\) for \(-1/2\). This follows by compressing the positive operator \(\pi(h)+1/2\). Section~\hyperlink{j16}{3.4} explains the existence of these extensions.

\hypertarget{j84}{}
\topic{When a minimizing pair exchanges the spectral endpoints}
Let \(h=h^*\ne0\) in a unital \(C^*\)-algebra and put \(R=\left\lVert h\right\rVert\) and \(\Gamma(z)=zz^*-z^*z\). The assertions also hold for factors in a hereditary subalgebra, with order estimates taken in the unitization.

\begin{theorem}\leavevmode\label{r84x1}\hypertarget{r84x1}{}\ignorespaces
Suppose \(h=\mathrm i[A,B]\) with \(A=A^*\), \(B=B^*\) and \(\left\lVert A\right\rVert \left\lVert B\right\rVert =R/2\). Then the same algebra contains \(z\) such that \(\Gamma(z)=h\) and \(\left\lVert z\right\rVert ^2=R\). For every unital representation \(\pi\) put \(H_\pm=\ker(\pi(h)\mp R1)\). The operator \(\pi(z)/\sqrt R\) restricts to a unitary map \(V\).

\JSdisplay{V\colon H_-\longrightarrow H_+ .}
The restriction of \(\pi(z)^*/\sqrt R\) is its inverse. Thus one representation in which exactly one of the two spaces is zero rules out an attaining self-adjoint pair.
\end{theorem}

\begin{proof}
 Put \(M=\left\lVert A\right\rVert \left\lVert B\right\rVert\) and rescale the factors by reciprocal positive scalars until \(\left\lVert A\right\rVert =\left\lVert B\right\rVert =\sqrt M\). For

\JSdisplay{\begin{gathered}[c]
z=(A-\mathrm iB)/\sqrt2,\\
p=zz^*,\qquad q=z^*z
\end{gathered}}
we have

\JSdisplay{\begin{gathered}[c]
p-q=h,\\
p+q=A^2+B^2\le2M1,\\
2p\le2M1+h,\quad 2q\le2M1-h .
\end{gathered}}
When \(M=R/2\) this gives \(R\le\left\lVert z\right\rVert ^2=\left\lVert p\right\rVert =\left\lVert q\right\rVert \le R\). Put \(v=z/\sqrt R\) and \(T=h/R\). Suppress the representation symbol \(\pi\). For \(\xi\in H_-\),

\JSdisplay{v^*v\xi=\xi,\qquad vv^*\xi=0 .}
Indeed, the positive operators \(1-v^*v\) and \(vv^*\) sum to \(1+T\), which vanishes on \(H_-\). Thus \(v\) is isometric on \(H_-\) and \(vv^*v\xi=v\xi\). Since \(2vv^*\le1+T\), we get \(Tv\xi=v\xi\). On \(H_+\) the same calculation with \(v^*\) gives the inverse. This proves the assertion.
\end{proof}

\runinheading{One optimal self-commutator.} Under the hypotheses \(\Gamma(v)=T\) and \(\left\lVert v\right\rVert =\left\lVert T\right\rVert =1\) alone, every unit vector \(\xi\in H_-\) still satisfies

\JSdisplay{\begin{gathered}[c]
\left\lVert v\xi\right\rVert =1,\\
\langle (1-T)v\xi,v\xi\rangle=\left\lVert v^2\xi\right\rVert ^2 .
\end{gathered}}
The formula follows from \(v^*v\xi=\xi\). Thus \(v\xi\) belongs to the positive endpoint eigenspace precisely when \(v^2\xi=0\). Section~\hyperlink{j86}{3.6} gives an example where the vector misses that eigenspace although \(v\) has optimal norm.

\runinheading{A criterion on the factor.} Given \(z\) with \(\Gamma(z)=h\), put \(D_z=R1-zz^*-z^*z\). The two self-adjoint factors \(A=(z+z^*)/\sqrt2\) and \(B=(z^*-z)/(\mathrm i\sqrt2)\) both have norm \(\sqrt{R/2}\) if and only if

\JSdisplay{-D_z\le z^2+(z^*)^2\le D_z .}
Expanding gives the two conditions \(A^2,B^2\le(R/2)1\). The commutator lower bound then forces equality in both norm bounds. By the rescaling above, the existence of such a \(z\) is equivalent to attainment of \(R/2\) for self-adjoint pairs.

\runinheading{Nearly minimizing pairs.} Again take \(h=\mathrm i[A,B]\) and \(\left\lVert A\right\rVert =\left\lVert B\right\rVert =\sqrt M\), now with arbitrary \(M\). For a unit vector \(\xi\in H_-\) write \(a=\left\lVert z\xi\right\rVert ^2\). Then \(R\le a\le M+R/2\) and \(\left\lVert z^*\xi\right\rVert ^2=a-R\). The first order estimate for \(p\) gives

\JSdisplay{\begin{gathered}[c]
\langle(R1-h)z\xi,z\xi\rangle\\
{}\le (R+2M)a-2\left\lVert q\xi\right\rVert ^2\\
{}\le (R+2M)a-2a^2 .
\end{gathered}}
Consequently, for \(\eta=z\xi/\sqrt a\) and \(d>0\),

\JSdisplay{\begin{gathered}[c]
0\le\langle(R1-h)\eta,\eta\rangle\le 2M-R,\\
\left\lVert 1_{(-\infty,R-d)}(h)\eta\right\rVert ^2
   \le \frac{2M-R}{d}.
\end{gathered}}
Here and in these estimates \(h\) acts through \(\pi\). If \(H_+=0\) and \(M_n\to R/2\), it follows that \(\eta_n\rightharpoonup0\). Indeed, \((R1-h)^{1/2}\eta_n\) tends to zero in norm and \((R1-h)^{1/2}\) has dense range. At the same time \(\left\lVert z_n\xi\right\rVert \to\sqrt R\) and \(\left\lVert z_n^*\xi\right\rVert \to0\). For \emph{every} minimizing sequence rescaled in this way, \(A_n\xi\) and \(B_n\xi\) tend weakly to zero while their norms tend to \(\sqrt{R/2}\). Neither factor has a strongly convergent subsequence in this representation.

\hypertarget{j85}{}
\topic{A lower bound from the entire tracial distribution}
\begin{theorem}\leavevmode\label{r85x0}\hypertarget{r85x0}{}\ignorespaces
For \(h=\mathrm i[A,B]\) with self-adjoint factors write \(r_\pm=\left\lVert h_\pm\right\rVert\). Then

\JSdisplay{\left\lVert A\right\rVert \left\lVert B\right\rVert \ge R-\tfrac12\min(r_+,r_-).}
\end{theorem}

Indeed, after rescaling as in Section~\hyperlink{j84}{2.2} one has \(\left\lVert p\right\rVert =\left\lVert q\right\rVert \ge R\), whereas \(2p\le(2M+r_+)1\) and \(2q\le(2M+r_-)1\). For the element \(h=u^2-\tfrac13 1\) studied in Sections~\hyperlink{j75}{1.1} and \hyperlink{j83}{2.1}, where \(u\) is uniform on \([0,1]\), this gives

\JSdisplay{R=2/3,\qquad \left\lVert A\right\rVert \left\lVert B\right\rVert \ge1/2 .}
For each tracial state \(\tau\) one may also use the distribution within the spectrum. Let \(Q\) be the nondecreasing quantile of \(h\). Then

\JSdisplay{\begin{aligned}[c]
&\left\lVert A\right\rVert \left\lVert B\right\rVert\\
&\quad{}\ge
\operatorname*{ess\,sup}_{0<s<1}
  \left\lvert Q(s)+\tfrac12Q(1-s)\right\rvert  .
\end{aligned}}
\begin{proof}
 The trace identity shows that \(p\) and \(q\) have identical moments and hence identical distributions. From \(h\le p\) and \(q\le M1-h/2\) it follows almost everywhere that

\JSdisplay{\begin{aligned}[c]
Q(s)&\le Q_p(s)=Q_q(s)\\
    &\le M-\tfrac12Q(1-s).
\end{aligned}}
We have used monotonicity of quantiles under the operator order. For \(a\le b\) the spectral projections of \(a\) on \((t,\infty)\) and of \(b\) on \((-\infty,t]\) have zero meet. In the finite tracial closure this gives the corresponding inequality of distribution functions. Applying the same estimate to \(-h\) and then using \(s\mapsto1-s\) gives the opposite sign. The result follows even in the presence of atoms.
\end{proof}

\begin{example}[Equal spectral radii]\leavevmode\label{r85x9}\hypertarget{r85x9}{}\ignorespaces
 Let \(Q\) be affine on the four equal subintervals of \([0,1]\), with successive values

\JSdisplay{-1,\quad -1/2,\quad -3/8,\quad 7/8,\quad 1 .}
For \(k=Q(u)\) the trapezoidal rule gives \(\tau(k)=0\), and \(\sigma(k)=[-1,1]\). Nevertheless, by continuity \(s=3/4\) forces

\JSdisplay{\begin{gathered}[c]
k=\mathrm i[A,B],\quad A=A^*,\ B=B^*\\
\Longrightarrow\qquad
\left\lVert A\right\rVert \left\lVert B\right\rVert \ge 7/8-1/4=5/8 .
\end{gathered}}
The endpoints alone would give the lower bound \(1/2\). Self-adjoint factors exist in both examples by Section~\hyperlink{j75}{1.1}, on taking the real and imaginary parts of a single self-commutator factor.
\end{example}

\subsection{An asymmetric distribution with a computable infimum}
\hypertarget{j88}{}
\phantomsection\label{ex88}
\begin{theorem}\leavevmode\label{r88x0}\hypertarget{r88x0}{}\ignorespaces
Let \(u=u^*\in\mathcal Z\) be uniformly distributed on \([0,1]\). For the prescribed \(k=u^2-\tfrac13 1\) and \(E=\operatorname{her}(\left\lvert k\right\rvert )\) we have

\JSdisplay{\begin{gathered}[c]
\inf_{\substack{A,B\in E_{\mathrm{sa}}\\
                 \mathrm i[A,B]=k}}\left\lVert A\right\rVert \left\lVert B\right\rVert =1/2,\\
\inf_{\substack{z\in E\\\Gamma(z)=k}}\left\lVert z\right\rVert ^2=2/3 .
\end{gathered}}
One sequence of exact factors simultaneously satisfies \(\left\lVert z_n\right\rVert ^2\to2/3\) and \(\left\lVert z_n^3\right\rVert \to0\). Yet for \emph{every} exact factor, \(\left\lVert z^2\right\rVert >1/11\) by Section~\hyperlink{j83}{2.1}. Thus the cube is the first power whose norm can be arbitrarily small under the exact equation.
\end{theorem}

\runinheading{Three spectral values with sum zero.} Take a continuous map \(\omega:[0,1]\to S^2\) carrying Lebesgue measure to normalized area measure and satisfying \(\omega(0)=(1,1,1)/\sqrt3\). Such a map is obtained from the Hilbert curve with equal time intervals for squares of equal area as in Section~\hyperlink{j12}{3.4}. Denote the two jointly uniform square coordinates by \(v,w\). On the sphere use height \(2v-1\) and angle \(2\pi w\). In these coordinates the area element is the product of height and angle measure. A fixed spatial rotation gives the required initial value. Each of the three sphere coordinates is then uniform on \([-1,1]\).

Each of the three continuous functions \(\omega_j^2-1/3\) has the tracial distribution of \(k\), and their pointwise sum is zero. Arrange their values in decreasing order,

\JSdisplay{\begin{gathered}[c]
a^2,\qquad b^2-a^2,\\
-b^2,\qquad a,b\ge0 .
\end{gathered}}
All vanish at the initial point. Their common zero set has Lebesgue measure zero, since the corresponding eight points on the sphere have area zero. At every other point \(ab>0\). For each parameter value define

\JSdisplay{\begin{gathered}[c]
W=a e_{12}+b e_{23},\quad \ell=(a^2+b^2)/2,\\
A_*=(W+W^*)/\sqrt2,\\
B_*=(W^*-W)/(\mathrm i\sqrt2).
\end{gathered}}
We have \(W^3=0\) and \(\Gamma(W)=\operatorname{diag}(a^2,b^2-a^2,-b^2)\). Both Hermitian matrices have eigenvalues \(0,\pm\sqrt\ell\). Over the parameter interval \(\max\ell=1/2\) and \(\max\left\lVert W\right\rVert ^2=2/3\). These values are attained above a coordinate axis of the sphere.

\smalltopic{Three small compressions with trace exactly zero}
Put \(c=\sqrt{a^2+b^2}\) and \(J=\operatorname{diag}(1,0,-1)\). For \(c>0\) let \(U\) be the real orthogonal matrix with columns

\JSdisplay{\begin{gathered}[c]
(a,c,b)^{\mathsf T}/(\sqrt2\,c),\\
(b,0,-a)^{\mathsf T}/c,\\
(a,-c,b)^{\mathsf T}/(\sqrt2\,c).
\end{gathered}}
Conjugation by \(U^*\) takes \(A_*,B_*,W\) to \(A_0,B_0,W_0\). All three extend continuously by zero at \(c=0\) since their norms are at most \(c\). Write \(Y_0=\sqrt\ell\,B_0\). Then

\JSdisplay{\begin{gathered}[c]
A_0=\sqrt\ell\,J,\qquad (Y_0)_{jj}=0,\\
T_0=\Gamma(W_0)=\mathrm i[J,Y_0],\\
(T_0)_{12}=(T_0)_{23}=ab/\sqrt2 .
\end{gathered}}
The diagonal of \(B_0\) is zero because \(B_*\) is purely imaginary and skew-symmetric and \(U\) is real. The stated entries of \(T_0\) follow by multiplying by the three columns. As in Section~\hyperlink{j53}{1.2} fix an identification of \(E\) with \(M_3(C)\) for \(C=\operatorname{her}(x)\) and a positive coordinate \(x\) that is uniform on its support. Evaluate the matrix functions vanishing at zero at \(x\). The constant matrix \(J\) acts as a multiplier. The tracial distribution of \(k\) has no atom at zero. For the normalized trace on \(C\) and the normalized matrix trace, \(T_0\) has exactly the normalized tracial distribution of \(k\) in \(E\).

We construct three diagonal blocks of trace exactly zero to which the regular part of Section~\hyperlink{j79}{1.5} applies at radius \(r\downarrow0\). Choose finitely many disjoint closed intervals of total length \(d>1/2\) on which \(ab\ge\kappa>0\). This is possible since the open set \(\{ab>0\}\) has full measure. Divide each interval into three equal pieces. On each piece let a continuous function \(f\) pass linearly through \(0,r,-r,0\) in the time proportions \(1/4,1/2,1/4\). Prescribe as the diagonal the three cyclic permutations of \((f,-f,0)\) on the three pieces and zero elsewhere. Each diagonal entry has mean zero and distribution

\JSdisplay{(1-2d/3)\delta_0+(2d/3)\operatorname{Unif}[-r,r].}
Small continuous rotations of \(T_0\) produce this diagonal. More precisely, take \(K_j=e_{j+1,j}-e_{j,j+1}\) for \(j=1,2\). The derivative of the diagonal of \(\exp(\sum s_j K_j)T_0\exp(-\sum s_j K_j)\) at \(s=0\) has columns \(\sqrt2\,ab(e_{j+1}-e_j)\). On the chosen intervals it is uniformly invertible onto the plane of coordinate sum zero. The implicit function theorem with the matrix as parameter gives a unique small continuous choice of both angles on the compact parameter image. The angles vanish at the endpoints of the pieces. For the rotated model \(T_r\) this gives \(\left\lVert T_r-T_0\right\rVert \to0\).

As in Section~\hyperlink{j77}{1.4}, the Cuntz classes of all cuts on either sign branch agree for \(k\) and the model. Their spectrum is the full interval \([-1/3,2/3]\), and the traces of the supports of the nonzero cuts determine their classes. The uniqueness theorem \cite{ciuperca-elliott-santiago} and the trace correction of Section~\hyperlink{j78}{1.4} yield a unitary conjugate \(T\) of the original \(k\) simultaneously satisfying

\JSdisplay{\left\lVert T-T_r\right\rVert <r/n,\qquad \tau_C(T_{jj})=0 .}
The entries \((T_r)_{12},(T_r)_{23}\) used for the trace correction remain nonzero by proximity to the model. Since \(2d/3>1/4\), the actual compressions satisfy the quantile condition at radius \(r\) in Section~\hyperlink{j76}{1.3}. Thus \(T_{jj}=[D_j,C_j]\) with \(D_j=D_j^*\), \(\left\lVert D_j\right\rVert <2\), \(C_j^*=-C_j\) and \(\left\lVert C_j\right\rVert \le K r\) for a fixed \(K\).

\smalltopic{Recovering exact factors with the model norms}
Choose \(r=t^2\) for \(t\downarrow0\) and put \(D=J+t\operatorname{diag}(D_j)\). Solve \(T=\mathrm i[D,Y]\) with \(Y_{jj}=-\mathrm i C_j/t\). At every off-diagonal entry the corresponding digits of \(J\) differ by at least one in absolute value, whereas \(X\mapsto t(D_iX-XD_j)\) has norm at most \(4t\). As in Section~\hyperlink{j81}{2.1}, the Neumann series give a self-adjoint \(Y\) and

\JSdisplay{D\to J,\qquad Y\to Y_0 .}
On the diagonal, convergence follows from \(\left\lVert C_j/t\right\rVert \le Kt\) and \((Y_0)_{jj}=0\). Off the diagonal the limits are uniquely determined by \(\mathrm i[J,Y_0]=T_0\).

By \hyperlink{r82x0}{Lemma~2.2} we obtain \(L,S\in E_{\mathrm{sa}}\) in the matrix coordinates, with \(\mathrm i[L,S]=T\). The signed square root of \(Y_0\) is \(B_0\) since \(B_0\left\lvert B_0\right\rvert =\sqrt\ell\,B_0\). For the limit of the other factor we show that \(L(J,Y_0)=A_0\).

At \(\ell>0\), the matrix \(B_0\) has three distinct eigenvalues \(s_i\in\{-\sqrt\ell,0,\sqrt\ell\}\). In this eigenbasis \(J\) has zero diagonal. Indeed, \(B_*=\Omega A_*\Omega^*\) with \(\Omega=\operatorname{diag}(1,-\mathrm i,-1)\). The eigenvectors of \(B_*\) are therefore \(\Omega\) times real eigenvectors of \(A_*\). The expectation of \(A_*\) at each such vector is zero, since \(\Omega^*A_*\Omega\) is purely imaginary and skew-symmetric. Conjugation by \(U^*\) proves the assertion for \(J=A_0/\sqrt\ell\).

The formula of \hyperlink{r82x0}{Lemma~2.2} therefore also has zero diagonal in the eigenbasis of \(B_0\). For \(i\ne j\) the commutator equation gives

\JSdisplay{\begin{aligned}[c]
L(J,Y_0)_{ij}
 &=J_{ij}\frac{s_i\left\lvert s_i\right\rvert -s_j\left\lvert s_j\right\rvert }{s_i-s_j}\\
 &=\sqrt\ell\,J_{ij}.
\end{aligned}}
At \(\ell=0\) both sides are zero. Hence \(L,S\) converge in norm to \(A_0,B_0\). The calculation is pointwise for the model functions, followed by evaluation at \(x\). Norm continuity for the perturbed factors is part of \hyperlink{r82x0}{Lemma~2.2}. With \(z=(L-\mathrm iS)/\sqrt2\) we obtain in the model coordinates

\JSdisplay{\begin{gathered}[c]
\Gamma(z)=T,\qquad z\to W_0,\\
\left\lVert L\right\rVert \left\lVert S\right\rVert \longrightarrow1/2,\\
\left\lVert z\right\rVert ^2\longrightarrow2/3,\qquad \left\lVert z^3\right\rVert \to0 .
\end{gathered}}
For each \(t\) the inverse conjugation recovers the original \(k\) and preserves all norms. The lower bounds are given by Section~\hyperlink{j85}{2.2} and \(\left\lVert \Gamma(z)\right\rVert \le\left\lVert z\right\rVert ^2\). This proves the theorem.

\runinheading{A dense family attaining both values.} For a model copy both infima can be attained simultaneously in the hereditary subalgebra generated by \(\left\lvert k\right\rvert\). Denote the three ordered values on the sphere by \(\lambda_1\ge\lambda_2\ge\lambda_3\), and put \(m=\lambda_2\) and \(d=\max(\lambda_1,-\lambda_3)\). In the ordered eigenbasis set

\JSdisplay{\begin{gathered}[c]
K=\operatorname{diag}(\lambda_1,\lambda_2,\lambda_3),\\
V=\sqrt d\,e_{13}
  +\sqrt{m_+}\,e_{21}+\sqrt{m_-}\,e_{32}.
\end{gathered}}
If \(m\ge0\) then \(d=-\lambda_3\), and if \(m\le0\) then \(d=\lambda_1\). In either case the nonzero coefficients form at most two successive edges. Direct multiplication gives \(\Gamma(V)=K\), \(V^3=0\) and \(\left\lVert V\right\rVert ^2=d\) pointwise. For the two self-adjoint factors from \(V\) the pointwise squared norms are \((d+\left\lvert m\right\rvert )/2\). Since \(d+\left\lvert m\right\rvert \le\lambda_1-\lambda_3\le1\), this gives the global norm product \(1/2\) for the pair and squared norm \(2/3\) for \(V\), with equality in each case on a coordinate axis.

The functions \(1_2\otimes K\) and \(1_2\otimes V\) belong to \(Z_{2,3}\) because they vanish at zero and satisfy the right endpoint condition. Every coefficient satisfies \(\left\lvert V_{ij}\right\rvert ^2\le2\min(\left\lvert \lambda_i\right\rvert ,\left\lvert \lambda_j\right\rvert )\). For the entry \((1,3)\) this follows from the ordering of the three values and their zero sum. Continuous cutoffs at \(\left\lvert \lambda_i\right\rvert \le\delta\) therefore give norm convergence on both sides and hence \(V\in\operatorname{her}(\left\lvert K\right\rvert )\) in these building-block coordinates. Let \(k_*\) be the image of \(1_2\otimes K\) under a trace-preserving embedding. Then \(u_*=(k_*+\tfrac13 1)^{1/2}\) is uniform on \([0,1]\). Unitary conjugation now gives a norm-dense family of \(u\) attaining both minima \cite[Theorem~2.1(ii)]{rordam}. For every prescribed \(u\) the infima are as in \hyperlink{r88x0}{Theorem~2.8}.

\subsection{Norm convergence and square-zero factors}
\hypertarget{j73}{}
\topic{A criterion for norm convergence of a factor}
\begin{theorem}\leavevmode\label{r73x0}\hypertarget{r73x0}{}\ignorespaces
Let \(h=h^*\ne0\) in a unital \(C^*\)-algebra \(A\). The following conditions are equivalent.

\textup{(1)}\enspace There exists \(w\in E=\operatorname{her}_A(\left\lvert h\right\rvert )\) with \(w^2=0\) and \(ww^*-w^*w=h\).

\textup{(2)}\enspace There exist \(X,Y\in A\) with \(XY-YX=h\) and \(XY+YX=0\).

\textup{(3)}\enspace There are bounded sequences \(X_n,Y_n\in A\) satisfying \([X_n,Y_n]=h\) and \(\left\lVert X_nY_n+Y_nX_n\right\rVert \to0\), at least one of which has a norm-convergent subsequence.

Under these conditions the factors in (2) may be chosen in \(E\) with \(\left\lVert X\right\rVert \left\lVert Y\right\rVert =\left\lVert h\right\rVert /2\). 
\end{theorem}
For the symmetrically distributed \(h\) of Section~\hyperlink{j72}{12.5} the bounded sequences satisfying both product conditions in (3) have already been constructed.

\smalltopic{Recovering a square-zero factor from a subsequence}
Starting from (1), take \(X=w+w^*\) and \(Y=(w^*-w)/2\). Constant sequences give (3). Conversely, after passing to a subsequence in (3) we may assume \(X_n\to X\). If \(Y_n\) converges, use \((Y_n,-X_n)\) instead. Put \(D_n=X_nY_n+Y_nX_n\) and \(L=\sup_n\left\lVert Y_n\right\rVert >0\). Then

\JSdisplay{\begin{gathered}[c]
X_nY_n\longrightarrow h/2,\qquad
Y_nX_n\longrightarrow -h/2,\\
X_nh+hX_n=[X_n,D_n]\longrightarrow0 .
\end{gathered}}
From \((Y_nX_n)^*(Y_nX_n)\le L^2 X_n^*X_n\) and the analogous estimate for \((X_nY_n)(X_nY_n)^*\) we get

\JSdisplay{\begin{gathered}[c]
Xh=-hX,\\
X^*X,\ XX^*\ge h^2/(4L^2).
\end{gathered}}
Write \(p=1_{(0,\infty)}(\left\lvert h\right\rvert )\) in the bidual. Since \(X\) commutes with \(\left\lvert h\right\rvert\), the projection \(p\) reduces \(X\). The two inequalities show that the polar factor \(V\) of \(pXp\) is unitary in \(pA^{**}p\). It commutes with \(\left\lvert h\right\rvert\) and satisfies \(Vh=-hV\) on \(p\). Consequently \(w=Vh_-^{1/2}\) has products

\JSdisplay{w^*w=h_-,\quad ww^*=h_+,\quad w^2=0 .}
This element belongs to \(E\). More precisely, in norm,

\JSdisplay{w=\lim_{\epsilon\downarrow0}
     X(\left\lvert X\right\rvert +\epsilon1)^{-1}h_-^{1/2}.}
On \(\left\lvert h\right\rvert \le\delta\) the error in norm is at most \(\sqrt\delta\), and on \(\left\lvert h\right\rvert >\delta\) it is at most \(2L\epsilon\sqrt{\left\lVert h\right\rVert }/\delta\) by \(\left\lvert X\right\rvert \ge \left\lvert h\right\rvert /(2L)\). Commutation of \(\left\lvert X\right\rvert\) with \(h\) follows from anticommutation of \(X\) and \(X^*\). Thus \(w\) belongs to \(A\) and is supported on both sides by \(p\), hence belongs to \(E\).

\hypertarget{j93}{}
\topic{An order criterion for attainment of the squared factor norm}
Write \(p=s(h_+)\), \(q=s(h_-)\) and \(B=\operatorname{her}(h_-)\). On \(\overline{\left\lvert h\right\rvert \mathcal Z}=\overline{h_+\mathcal Z}\oplus\overline{h_-\mathcal Z}\) the projections \(p,q\) are the summand projections and belong to \(\mathcal M(E)\). Consider factors \(z\in E\) satisfying

\JSdisplay{pzp=qzq=0 .}
The factor of Section~\hyperlink{j91}{6.7} has this form. Let \(b=h_-\). The following are equivalent.

\textup{(1)}\enspace There exists such a factor with \(\Gamma(z)=h\) and \(\left\lVert z\right\rVert ^2=R\).

\textup{(2)}\enspace There exist a unitary module operator \(W\colon\overline{b\mathcal Z}\to\overline{h_+\mathcal Z}\) and an element \(d\in B\) such that, for \(c=W^*h_+W\) in the lower corner,

\JSdisplay{\Gamma(d)=c-b,\qquad d^*d\le Rq-c .}
The inequality is equivalent to \(dd^*\le Rq-b\). It controls how the error vanishes at the upper spectral endpoints. If \(0<\delta<R\), then in every nondegenerate representation of \(B\),

\JSdisplay{\begin{aligned}[c]
\left\lVert d\,1_{[R-\delta,R]}(c)\right\rVert ^2&\le\delta,\\
\left\lVert d^*\,1_{[R-\delta,R]}(b)\right\rVert ^2&\le\delta .
\end{aligned}}
\begin{proof}
 Given (2), Section~\hyperlink{j91}{6.7} constructs the factor \(z\) with \(\left\lVert z\right\rVert ^2=\left\lVert c+d^*d\right\rVert \le R\). The equation \(\Gamma(z)=h\) implies \(\left\lVert z\right\rVert ^2\ge R\). For (1), write \(u=pzq\) and \(v=qzp\). Then

\JSdisplay{uu^*=h_++v^*v,\qquad u^*u=b+vv^* .}
Thus \(uu^*\) and \(u^*u\) have full supports \(p\) and \(q\) in their respective summands. The polar decomposition \(u=W\left\lvert u\right\rvert\) gives the unitary module operator \(W\). Indeed, the isometry \(\left\lvert u\right\rvert \xi\mapsto u\xi\) extends from a dense submodule to the entire lower summand, with dense range in the upper summand. With \(d=vW\in B\) and \(P=\left\lvert u\right\rvert\) one obtains \(P^2=c+d^*d=b+dd^*\). By \(\left\lVert P\right\rVert ^2\le\left\lVert z\right\rVert ^2=R\) this gives (2). Compression of the order inequalities yields both spectral estimates.
\end{proof}

For the norm product \(1/4\) of a self-adjoint pair the criterion of Section~\hyperlink{j84}{2.2} still applies.

\hypertarget{j101}{}
\topic{Consequences of projectionlessness for minimizers}
\begin{theorem}\leavevmode\label{r101x0}\hypertarget{r101x0}{}\ignorespaces
Let \(z\in\mathcal Z\) with \(\Gamma(z)=h\) and \(R=\left\lVert h\right\rVert\). For all \(\theta\in\mathbb R\),

\JSdisplay{\begin{aligned}[c]
a_\theta&=\operatorname{Re}(e^{\mathrm i\theta}z),\\
\operatorname{dist}(0,\sigma(a_\theta))^2
 &\le \left\lVert z\right\rVert ^2-R .
\end{aligned}}
In particular, if \(\left\lVert z\right\rVert ^2=R\), the spectrum of each of these real parts must contain zero. If \(h=\mathrm i[A,B]\) with \(A,B\) self-adjoint in \(\mathcal Z\), \(R>0\) and \(\left\lVert A\right\rVert \left\lVert B\right\rVert =R/2\), then in fact

\JSdisplay{\begin{gathered}[c]
\sigma(A)=[-\left\lVert A\right\rVert ,\left\lVert A\right\rVert ],\\
\sigma(B)=[-\left\lVert B\right\rVert ,\left\lVert B\right\rVert ].
\end{gathered}}
\end{theorem}

\begin{proof}
 Put \(s=\operatorname{dist}(0,\sigma(a_\theta))\). For \(s>0\) the element \(a_\theta\) has constant sign, since otherwise its positive spectral projection would be nontrivial in \(\mathcal Z\). After choosing the sign, the real part of \(e^{\mathrm i\theta}z\) is therefore at least \(s1\). In a faithful representation both the operator and its adjoint are then bounded below by \(s\). This gives invertibility and

\JSdisplay{s^2 1\le P\le\left\lVert z\right\rVert ^2 1,\quad P\in\{zz^*,z^*z\}.}
The difference has norm at most \(\left\lVert z\right\rVert ^2-s^2\). When \(s=0\) the general estimate \(\left\lVert \Gamma(z)\right\rVert \le\left\lVert z\right\rVert ^2\) suffices. For the assertion about \(A,B\) shift \(A\) by the midpoint of its spectral interval. The commutator is unchanged, so half the interval length must be at least \(R/(2\left\lVert B\right\rVert )=\left\lVert A\right\rVert\). Thus both spectral endpoints \(-\left\lVert A\right\rVert\) and \(\left\lVert A\right\rVert\) are attained. A gap would give a nontrivial projection. The same calculation applies to \(B\).
\end{proof}

\begin{theorem}\leavevmode\label{r101x7}\hypertarget{r101x7}{}\ignorespaces
For the fixed \(h=\iota_0(H)\) and \(c=\sqrt{R/2}=1/2\) let \(\mathcal P\) denote all pairs \(A,B\in C_M(U)_{\mathrm{sa}}\) with \(\mathrm i[A,B]=h\) and \(\left\lVert A\right\rVert =\left\lVert B\right\rVert =c\). Write \(d_{\mathcal Z}(X)=\operatorname{dist}(X,\mathcal Z)\). For every embedding,

\JSdisplay{\sup_{(A,B)\in\mathcal P}
\min\bigl\{d_{\mathcal Z}(A),d_{\mathcal Z}(B)\bigr\}=c .}
More precisely, \(A\) and \(B\) can be simultaneously arbitrarily close to \(cJ\) and \(cL\), where the self-adjoint unitaries \(J,L\in C_M(U)\) each have both signs in their spectrum. For the corresponding norm-minimizing single factors \(z=(A-\mathrm iB)/\sqrt2\), it follows from \(A=\sqrt2\operatorname{Re}(z)\) that the supremum of their distances from \(\mathcal Z\) is at least \(c/\sqrt2=1/(2\sqrt2)\).
\end{theorem}

\smalltopic{A second choice of optimal pairs on spectral intervals}
Again normalize \(\left\lVert T\right\rVert =1\) in the proof and choose \(0<\delta<1/8\). Use the cells and \(D_s,C_s,J_0,K_0\) from Section~\hyperlink{j97}{5.1}. For the upper endpoint \(r<1\) put

\JSdisplay{\begin{gathered}[c]
\alpha=\beta=1-\min(\delta,(1-r)/4),\\
r<\alpha\beta,\qquad d=\sqrt{\beta^2-(r/\alpha)^2}.
\end{gathered}}
For \(A_s=\alpha D_s/\sqrt2\) now choose

\JSdisplay{B_s=-\mathrm i(\sqrt2/\alpha)C_s+(d/\sqrt2)D_s .}
The added term commutes with \(A_s\), so \(\mathrm i[A_s,B_s]=T_s\) still holds. In the cell,

\JSdisplay{\begin{gathered}[c]
\sqrt2 A_s\longrightarrow\alpha J_0,\\
\sqrt2 B_s\longrightarrow dJ_0+(\gamma/\alpha)K_0 .
\end{gathered}}
By anticommutation of \(J_0,K_0\) the limiting norms are at most \(\alpha\) and \(\beta\), both strictly less than one. The two self-adjoint unitaries of the cell are \(J_0\) and

\JSdisplay{L_I=\bigl(dJ_0+(r/\alpha)K_0\bigr)/\beta .}
The distance of the second limit from \(L_I\) is at most \((1-\beta)+(r-l)/\alpha\). As in Section~\hyperlink{j97}{5.1}, choose \(s\) separately in each cell and conjugate all operators back. On an endpoint block take \(J_0,K_0\). On a possible kernel take both symmetries equal to one and both factors equal to \(1/\sqrt2\). The global factors have norm exactly \(1/\sqrt2\). As \(\delta\downarrow0\), the distances of the normalized factors from the symmetries tend uniformly to zero, since the mesh size is smaller than \(\delta^2\). Rescaling and summing over the phases proves the assertion in \(C_M(U)\). Both signs occur on every nonzero interior cell.

For every nontrivial symmetry \(J\) in \(M\) we have \(\operatorname{dist}(J,\mathcal Z)=1\). Any closer element would have a closer real part. The Hausdorff distance between spectra of self-adjoint elements is at most their norm distance. The spectrum of this real part would therefore meet both components of the open neighbourhood of \(\{-1,1\}\) of radius strictly less than one and lie in that neighbourhood. Functional calculus would give a nontrivial projection in \(\mathcal Z\). The upper bound follows from \(0\in\mathcal Z\). The same calculation for \(L\), together with \(\left\lVert A\right\rVert =\left\lVert B\right\rVert =c\), gives the asserted supremum.

For the embeddings of Section~\hyperlink{j32}{4.3}, neither member of such an exact pair can be exactly \(c\) times a symmetry. Indeed \(A^2=c^2 1\) and \(h=\mathrm i[A,B]\) would imply \(Ah+hA=\mathrm i[A^2,B]=0\), contradicting Section~\hyperlink{j32}{4.3}. The same reasoning applies to \(B^2=c^2 1\).

\subsection{Numerical radius, complete positivity and generated algebras}
\hypertarget{j102}{}
\topic{The infimum of the numerical radius}
Take \(h=\iota_0(H)\) from Section~\hyperlink{j12}{3.4} and let \(R=\left\lVert h\right\rVert =1/2\), \(a=\sqrt R\), \(E=\operatorname{her}(\left\lvert h\right\rvert )\) and \(\Gamma(z)=zz^*-z^*z\). For an element of a unital algebra write

\JSdisplay{w(z)=\sup_{\theta\in\mathbb R}
       \left\lVert \operatorname{Re}(e^{\mathrm i\theta}z)\right\rVert .}
\begin{theorem}\leavevmode\label{r102x2}\hypertarget{r102x2}{}\ignorespaces
For every trace-preserving unital embedding \(\iota_0\),

\JSdisplay{\inf_{\substack{z\in E\\\Gamma(z)=h}}w(z)
=\inf_{\substack{z\in\mathcal Z\\\Gamma(z)=h}}w(z)
=\frac1{2\sqrt2}.}
On the dense \(G_\delta\) set of reparametrizations in Section~\hyperlink{j87}{3.6}, the inequality is strict for \emph{every} exact factor in \(\mathcal Z\). In the tracial closure, and even in \(C_M(U)=\{U\}'\cap M\), the infimum is attained for every fixed embedding (Section~\hyperlink{j104}{2.5}).
\end{theorem}

\runinheading{Infimum.} The lower bound follows from \(\left\lVert \Gamma(z)\right\rVert \le\left\lVert z\right\rVert ^2\) and \(\left\lVert z\right\rVert \le2w(z)\). The second inequality follows from \(z=\operatorname{Re}z+\mathrm i\operatorname{Im}z\). If \(v^2=0\), then \(w(v)=\left\lVert v\right\rVert /2\), since the square of each rotated real part equals \((v^*v+vv^*)/4\) and the two positive summands are orthogonal. By Section~\hyperlink{j99}{5.3}, in \(E\) there are exact factors \(z_j\) and comparison elements \(y_j\) with

\JSdisplay{\begin{gathered}[c]
\Gamma(z_j)=h,\qquad y_j^2=0,\qquad \left\lVert y_j\right\rVert =a,\\
\left\lVert z_j-y_j\right\rVert \longrightarrow0,\qquad
\left\lVert [U,z_j]\right\rVert \longrightarrow0 .
\end{gathered}}
The Lipschitz estimate \(\left\lvert w(z_j)-w(y_j)\right\rvert \le\left\lVert z_j-y_j\right\rVert\) gives the upper bound.

\runinheading{Nonattainment.} Suppose \(w(z)=a/2\). Then \(\left\lVert z\right\rVert =a\). In the representation of Section~\hyperlink{j87}{3.6} there is a unit eigenvector at \(-R\) and no eigenvector at \(+R\). The next lemma says that \(z/a\) takes the first vector isometrically into the second eigenspace, a contradiction.

\hypertarget{j103}{}
\topic{Consequences of minimal factor norm at a spectral endpoint}
\begin{lemma}\leavevmode\label{r103x0}\hypertarget{r103x0}{}\ignorespaces
Let \(v\) be a contraction in a unital \(C^*\)-algebra, with \(T=\Gamma(v)\). In a unital representation use the same letters for the image operators. Take \(T\xi=-\xi\) with \(\left\lVert \xi\right\rVert =1\). Put

\JSdisplay{\begin{gathered}[c]
\eta=v\xi,\qquad b=\left\lVert v^2\xi\right\rVert ,\\
X_\theta=\operatorname{Re}(e^{\mathrm i\theta}v).
\end{gathered}}
Then \(\xi,\eta\) form an orthonormal pair. The compression of \(v\) to their span is \(s=e_{21}\in M_2\). For each angle,

\JSdisplay{\begin{aligned}[c]
\max\sigma(X_\theta)&\ge\tfrac12+b^2/12,\\
\min\sigma(X_\theta)&\le-\tfrac12-b^2/12 .
\end{aligned}}
In addition, \(\left\lVert X_\theta\right\rVert \ge\sqrt{1+b^2}/2\) for each angle. Here \(b=0\) holds exactly when \(T\eta=\eta\). In this case the two-dimensional space reduces \(v\). At the positive spectral endpoint the lemma holds with \(v^*\) and \(-T\).
\end{lemma}

\smalltopic{Proof of the two one-sided estimates}
Positivity of \(1+T=(1-v^*v)+vv^*\) gives \(v^*v\xi=\xi\) and \(v^*\xi=0\). Thus \(\eta\) is a unit vector orthogonal to \(\xi\) and satisfies \(v^*\eta=\xi\). Moreover \(v\eta\) is orthogonal to \(\xi\) and to \(\eta\). This gives \(vv^*\eta=\eta\) and

\JSdisplay{\langle(1-T)\eta,\eta\rangle=\left\lVert v\eta\right\rVert ^2.}
The orthogonal components of \(2X_\theta\eta\) are \(e^{-\mathrm i\theta}\xi\) and \(e^{\mathrm i\theta}v^2\xi\), giving the norm estimate. For \(\psi_\pm=(\xi\pm e^{\mathrm i\theta}\eta)/\sqrt2\) the expectation of \(X_\theta\) equals \(\pm1/2\). The component of \(X_\theta\psi_\pm\) perpendicular to the plane has norm \(b/(2\sqrt2)\). Thus the variance in either case is \(b^2/8\). For a self-adjoint operator \(X\) with spectral endpoints \(m,M_0\) and vector expectation \(t\),

\JSdisplay{\operatorname{Var}(X)\le(M_0-t)(t-m).}
This follows from \((M_0-X)(X-m)\ge0\). At \(t=1/2\) we have \(t-m\le3/2\), and at \(t=-1/2\) we have \(M_0-t\le3/2\) since \(\left\lVert X_\theta\right\rVert \le1\). This proves the assertion.

\begin{corollary}[Operator norm]\leavevmode\label{r103x11}\hypertarget{r103x11}{}\ignorespaces
 Let \(z\in\mathcal Z\) be an exact factor with \(\left\lVert z\right\rVert ^2=R\). In every direction the spectrum of \(\operatorname{Re}(e^{\mathrm i\theta}z)\) contains the interval \([-a/2,a/2]\). For the embeddings of Section~\hyperlink{j87}{3.6} the same factor would give a common larger interval for \emph{every} \(\theta\). With the endpoint vector \(\xi\) from that section,

\JSdisplay{\begin{gathered}[c]
v=\pi(z)/a,\quad b=\left\lVert v^2\xi\right\rVert ,\\
c=a(1/2+b^2/12)>a/2,\\
[-c,c]\subseteq
\sigma\bigl(\operatorname{Re}(e^{\mathrm i\theta}z)\bigr).
\end{gathered}}
\end{corollary}

For the first assertion it suffices to take any representation with eigenvalue \(-R\). Extend point evaluation on \(C^*(1,h)\) to a state and apply the GNS construction. The spectrum in the algebra contains the endpoints given by the lemma and is an interval, since any spectral gap for a self-adjoint element would yield a nontrivial projection in \(\mathcal Z\). For the embeddings of Section~\hyperlink{j87}{3.6} we have \(b>0\), since the eigenspace at \(+R\) is zero.

\runinheading{A two-dimensional quotient.} If an exact factor \(z\) attains the numerical radius \(a/2\), the reducing plane gives a surjective unital homomorphism

\JSdisplay{C^*(1,z)\longrightarrow M_2,\qquad z/a\longmapsto e_{21}.}
Then \(\iota_0(Z_{2,3})\) cannot lie in \(C^*(1,z)\). Up to conjugation every unital two-dimensional representation of \(Z_{2,3}\) is evaluation at the left endpoint. Indeed, the irreducible representations have dimension \(2\) at the left endpoint, \(6\) in the interior, and \(3\) at the right endpoint, by central functional calculus and evaluation in the corresponding matrix fibre. At the left endpoint \(H(0)=-R1_2\). Under the quotient above, however, \(h=\Gamma(z)\) has image \(R\operatorname{diag}(-1,1)\). This holds for every embedding.

\hypertarget{j104}{}
\topic{An exact factor as the image of a matrix unit}
Write \(s=e_{21}\) and \(a=1/\sqrt2\). A map \(\Phi:M_2\to N\) is called ucp if it is unital and completely positive. For the condition

\JSdisplay{h=K^2\Gamma(\Phi(s)),\qquad K>0,}
the exact lower threshold is \(a\). For \emph{every} \(K>a\) such maps into \(\mathcal Z\) exist with \(K\Phi(s)\in E\). At \(K=a\) they exist for every fixed embedding with values in \(C_M(U)\). For the reparametrizations of Section~\hyperlink{j87}{3.6} they do not exist at \(K=a\) with values in \(\mathcal Z\).

\smalltopic{Completely positive maps into the Jiang–Su algebra}
For a contraction \(y\) satisfying \(y^2=0\) put \(d=(1-yy^*)^{1/2}\). We have \(yd=y\). Hence

\JSdisplay{\begin{pmatrix}d^2&y^*\\ y&yy^*\end{pmatrix}
=\binom{d}{y}\begin{pmatrix}d&y^*\end{pmatrix}\ge0 .}
This is the matrix \([\Psi_y(e_{ij})]\) of a ucp map with \(\Psi_y(s)=y\). The diagonal entries sum to one. The criterion for complete positivity of a map on a matrix algebra is positivity of this matrix \cite{choi}. It applies to any \(C^*\) target, for instance by a Hilbert space representation and finite-dimensional compressions.

Take \(y_j,z_j\) as in Section~\hyperlink{j102}{2.5} and let \(c=a/K<1\). Mix \(\Psi_{y_j/a}\) with the map \(\Delta(x)=\operatorname{tr}_2(x)1\) using weights \(c\) and \(1-c\). The matrix of the mixture is bounded below by \((1-c)1/2\). Add \((z_j-y_j)/K\) to the lower off-diagonal entry and its adjoint to the upper one. For large \(j\) the perturbation norm is less than \((1-c)/2\). The new map \(\Phi_j\) is ucp and satisfies

\JSdisplay{\begin{gathered}[c]
K\Phi_j(s)=z_j,\qquad \Gamma(z_j)=h,\\
\sup_{\left\lVert x\right\rVert \le1}\left\lVert [U,\Phi_j(x)]\right\rVert \longrightarrow0 .
\end{gathered}}
The last assertion holds on all four matrix units. For the diagonal use \(\left\lVert [U,y_j]\right\rVert \to0\) and unitarity of \(U\). Every ucp map is contractive and order-preserving. Since \(\left\lVert \operatorname{Re}(e^{\mathrm i\theta}s)\right\rVert =1/2\), we get \(w(\Phi(s))\le1/2\). By \hyperlink{r102x2}{Theorem~2.12}, the case \(K<a\) is always excluded, as is \(K=a\) in \(\mathcal Z\) for the generic embeddings considered there.

\smalltopic{Attainment at the limiting scale in the tracial closure}
Normalize \(T=h/R\) and work on the phase corners of Section~\hyperlink{j97}{5.1}. On an interior cell with \(0<l\le r<1\) the factors \(v_t=(A_t-\mathrm iB_t)/\sqrt2\) of that section give precisely \(\Gamma(v_t)=T_t\) in the model coordinates, a unitary conjugate of the given restriction of \(T\). For the Pauli matrices \(J_0,K_0\) of Section~\hyperlink{j97}{5.1},

\JSdisplay{\begin{gathered}[c]
v_t\longrightarrow v_0,\qquad l1\le\gamma\le r1,\\
v_0=\tfrac12\bigl(\sqrt r\,J_0-\mathrm i\gamma K_0/\sqrt r\bigr).
\end{gathered}}
The operator \(u=(J_0-\mathrm iK_0)/2\) is unitarily equivalent to \(s\) in the scalar matrix algebra. Choose unital homomorphisms \(\rho_+,\rho_-\) with \(\rho_+(s)=u\) and \(\rho_-(s)=u^*\). The coefficients \(d_\pm=(1\pm\gamma/r)/2\) are positive, sum to one, and commute with the scalar matrix algebra. Hence

\JSdisplay{\begin{aligned}[c]
\Phi_0(x)={}&\sqrt r\bigl(d_+\rho_+(x)+d_-\rho_-(x)\bigr)\\
&+(1-\sqrt r)\Delta(x)
\end{aligned}}
is ucp and gives \(\Phi_0(s)=v_0\). Its matrix \([\Phi_0(e_{ij})]\) is bounded below by \((1-\sqrt r)1/2\). In this cell choose \(t\) small enough that \(\left\lVert v_t-v_0\right\rVert <(1-\sqrt r)/2\). As above, replace the lower and upper off-diagonal entries by \(v_t\) and \(v_t^*\), respectively. Conjugate the resulting map back to the original cell.

On a possible endpoint block \(\left\lvert T\right\rvert =1\) take the matrix units of Section~\hyperlink{j97}{5.1}, and on the kernel use \(\Delta\). Orthogonal strong sums over the cells and phases preserve both positivity at every matrix level and the unit. This gives a ucp map \(\Phi:M_2\to C_M(U)\) satisfying \(\Gamma(\Phi(s))=T\). For \(z=a\Phi(s)\) it follows that

\JSdisplay{\begin{gathered}[c]
\Gamma(z)=h,\\
\left\lVert z\right\rVert =a,\qquad w(z)=a/2 .
\end{gathered}}
\runinheading{Finite factors.} The cell construction of Section~\hyperlink{j97}{5.1} applies to every \(T=T^*\ne0\) with symmetric tracial distribution in any \(\mathrm{II}_1\) factor \(F\). Normalizing \(T\) gives a ucp map \(\Phi:M_2\to F\) with

\JSdisplay{\begin{gathered}[c]
T=\left\lVert T\right\rVert \,\Gamma(\Phi(s)),\\
\min_{\substack{z\in F\\\Gamma(z)=T}} w(z)
=\frac{\sqrt{\left\lVert T\right\rVert }}{2} .
\end{gathered}}
\runinheading{All matrix norms of the linear expressions.} For the above factor of \(h\) and \(v=z/a\), at every matrix level and for all \(A,B,C\in M_n(\mathbb C)\),

\JSdisplay{\begin{aligned}[c]
L&=A\otimes1+B\otimes v+C\otimes v^*,\\
\left\lVert L\right\rVert &=\left\lVert\begin{pmatrix}A&C\\ B&A\end{pmatrix}\right\rVert.
\end{aligned}}
The upper bound follows from \(\operatorname{id}_{M_n}\otimes\Phi\) and the lower bound from the quotient of Section~\hyperlink{j103}{2.5} applied to \(C^*(1,v)\) in the tracial closure. The endpoint state may be singular. Every rotated real part of \(v\) thus has spectral endpoints \(-1/2\) and \(1/2\). For the sequence \(v_j=z_j/a\) in \(\mathcal Z\) the same matrix norm formula holds in the limit. For \(y_j/a\) it holds exactly, since this square-zero contraction has norm one and its self-commutator has spectral endpoint \(-1\). This follows from the orthogonal positive and negative parts of its self-commutator, each of norm one. The error for \(v_j\) is at most \((\left\lVert B\right\rVert +\left\lVert C\right\rVert )\left\lVert z_j-y_j\right\rVert /a\), independently of \(n\).

\hypertarget{j105}{}
\topic{Sums of finitely many commuting conjugates}
Fix a trace-preserving unital embedding \(\iota_0:Z_{2,3}\to\mathcal Z\). We have \(M=\pi_\tau(\mathcal Z)''\), \(\alpha=\sqrt2-1\) and \(h_\phi=\iota_0(H\circ\phi)\). Equip the complete space \(\mathcal P\) of continuous Lebesgue-measure-preserving maps of \([0,1]\) fixing both endpoints with the supremum metric.

\begin{theorem}\leavevmode\label{r105x1}\hypertarget{r105x1}{}\ignorespaces
There is a dense \(G_\delta\) subset of \(\mathcal P\) with the following property simultaneously for all \(n\ge1\). Let \(u_0,\ldots,u_{n-1}\) be arbitrary unitaries in \(M\) such that the conjugates \(h_j=u_j^*h_\phi u_j\) commute pairwise, and let \(S=\sum_{j=0}^{n-1}h_j\). Write \(\mathcal A(S)=\{t:\tau(1_{\{t\}}(S))>0\}\) for the atoms of the tracial distribution. Then

\JSdisplay{\begin{aligned}[c]
\mathcal A(S)&=\varnothing &&(n=2k+1),\\
\mathcal A(S)&\subseteq k\alpha+\mathbb Z[1/2] &&(n=2k).
\end{aligned}}
In particular, \(1_{\{0\}}(S)=0\) for every \(n\). For even \(n\) this follows from the irrationality of \(\alpha\). The embeddings \(\iota_0(F\circ\phi)\) with this property are dense among all trace-preserving unital embeddings. The \(G_\delta\) assertion concerns \(\mathcal P\) for fixed \(\iota_0\).
\end{theorem}

\begin{proof}
 Put \(q=\iota_0(t\mapsto t1_6)\), \(a_1=x-1/2\) and \(a_2=y-1/2\) as in Section~\hyperlink{j12}{3.4}. The diagonal projections \(E_1,E_2\) in the weak closure of the source algebra (Section~\hyperlink{j32}{4.3}) give

\JSdisplay{h_\phi=\sum_{i=1}^2a_i(\phi(q))E_i .}
The coordinate \(q\) and the two projections remain fixed throughout. First construct countably many measures, also independent of \(\phi\).

\smalltopic{Joint coordinate measures for arbitrarily many conjugates}
Write \(B=\{q\}'\cap M\). For \(n\ge2\) let \(\mathcal K_n\) be the relative tensor product of \(n-1\) copies of \(L^2(M,\tau)\) over \(B\), where \(\mathcal K_2=L^2(M,\tau)\) \cite[Section~13.2]{anantharaman-popa}. At the \(n\) positions, copies of \(q\) act by multiplication at the left endpoint, at each interior junction and at the right endpoint. These actions commute. At an interior junction, right multiplication on the preceding copy agrees with left multiplication on the next because \(q\in Z(B)\).

On bounded elementary tensors the inner product uses the trace-preserving expectation \(E_B\). For \(k=n-1\) it is \(\tau(b_k)\), where

\JSdisplay{b_0=1,\qquad b_i=E_B(x_i^*b_{i-1}y_i).}
Taking the quotient and completing gives \(\mathcal K_n\). For every \(j\) the Hilbert norm of an elementary tensor is at most \(\left\lVert x_j\right\rVert _2\prod_{i\ne j}\left\lVert x_i\right\rVert\), by the recursion, positivity of \(E_B\) and the trace identity. Thus \(\mathcal K_n\) is separable. Multiplication by \(Z(B)\) at an interior position is a normal representation. By the inner-product formula, central unitaries act isometrically. For a decreasing sequence of central projections with infimum zero the same \(2\)-norm estimate gives strong convergence to zero on elementary tensors. The argument at the outer positions is identical.

Let \(\mu_n\) be a probability measure of maximal joint spectral type for these \(n\) coordinates, formed from the vector measures of a dense sequence. All marginals are absolutely continuous with respect to Lebesgue measure \(\lambda\) because the tracial distribution of \(q\) is \(\lambda\) and the actions are normal.

\smalltopic{Atoms removed by a small random reparametrization}
Fix \(n\) and indices \(i_j\in\{1,2\}\). At a point \((t_0,\ldots,t_{n-1})\) group together positions with exactly the same coordinate value \(t_j\). Suppose a group has \(k_1\) indices of the first type and \(k_2\) of the second. Let \(D\) be the Borel set of tuples in which at least one group satisfies \(k_1\ne k_2\). On \(D\), for a dense \(G_\delta\) set of \(\phi\), the pushforward of \(\mu_n|_D\) by

\JSdisplay{F_\phi(t)=\sum_{j=0}^{n-1}a_{i_j}(\phi(t_j))}
is atomless. Indeed these pushforwards vary weakly continuously. For a finite measure \(\rho\) the sum of the squares of its atom masses equals \((\rho\otimes\rho)(\Delta)\) for the closed diagonal \(\Delta\), so it is upper semicontinuous. Absence of atoms is a \(G_\delta\) condition.

For density replace a given \(\phi_0\) by \(\phi_0\circ\psi\), where \(\psi\) is the random piecewise affine threefold covering of Section~\hyperlink{j32}{4.3} with independent parameters in the cells of a fine grid. The perturbation tends uniformly to zero. Consider two tuples under the product measure \((\mu_n|_D)^{\otimes2}\). Almost surely the tuples share no coordinate, since all marginals are atomless. The mass of pairs with distinct coordinates in the same grid cell tends to zero, pointwise for each finite pair of tuples away from the cell boundaries.

For the remaining pairs, distinct coordinates have independent absolutely continuously distributed images under \(\psi\). This is still true after applying \(\phi_0\) since \((\phi_0)_*\lambda=\lambda\). For \(u\) with absolutely continuous distribution,

\JSdisplay{\begin{gathered}[c]
k_1a_1(u)+k_2a_2(u)
 = (k_1-k_2)x(u)\\
\quad+k_2(x(u)+y(u))\\
\quad-(k_1+k_2)/2
\end{gathered}}
is atomless whenever \(k_1\ne k_2\). Indeed, \(x\) is uniform under \(\lambda\) and \(x+y\) lies almost everywhere in the countable set \(\alpha+\mathbb Z[1/2]\). A group with unequal counts therefore contributes an atomless variable independently of the other groups. The two values of \(F_{\phi_0\circ\psi}\) agree with probability zero. By Fubini, the expected sum of the squared atom masses is bounded by the mass of the excluded grid cases, which tends to zero. This proves density for every required strict upper bound.

Outside \(D\) every group satisfies \(k_1=k_2=m\). Each contributes \(m(x+y-1)\), and \(\sum m=n/2\). Since the marginals are absolutely continuous and \(\phi\) preserves Lebesgue measure, for \emph{every} \(\phi\) the sums lie almost surely in \((n/2)\alpha+\mathbb Z[1/2]\) there. For odd \(n\), \(D\) is the whole space.

On the same dense \(G_\delta\) set we may also require, for all \(i,j\), that the equality \(a_i(\phi(s))=a_j(\phi(t))\) on \(s\ne t\) be a \(\mu_2\)-null event. The same grid argument applied to one pair of distinct coordinates suffices. Their images in distinct cells are independent, and both marginal distributions are atomless. The mass of the equality set for the fixed restricted measure is upper semicontinuous. Baire’s theorem allows intersection over all \(n\) and index lists.

\runinheading{Centrality of the source coordinates.} For \(b\in\{h_\phi\}'\cap M\) each vector \(E_i b E_j\in L^2(M)\) solves the equation with multiplier \(a_i(\phi(s))-a_j(\phi(t))\) for \((L_q,R_q)\). The additional condition implies that this vector is supported by \(s=t\). Summation gives \(qb=bq\), so \(q\) is central in \(\{h_\phi\}'\cap M\). Since \(a_1(\phi(q))\ne a_2(\phi(q))\) almost everywhere, each \(E_i\) also belongs to \(W^*(q,h_\phi)\). It is the spectral projection for equality of \(h_\phi\) and \(a_i(\phi(q))\). The exceptional set \(x=y\) is null because \(x+y\) takes at most countably many values and \(x\) is uniform. Thus both \(E_i\) are central in \(\{h_\phi\}'\cap M\).

\smalltopic{Transferring the fixed measures to the chosen unitaries}
Write \(q_j=u_j^*q u_j\) and \(E_{j,i}=u_j^*E_i u_j\). Since the \(h_j\) commute pairwise, all the \(q_j,E_{j,i}\) commute with one another. Each of these first commutes with every \(h_k\) by centrality for \(h_j\), just proved. A second application of centrality for \(h_k\) gives the assertion.

By simultaneous conjugation we may assume \(u_{n-1}=1\). In \(\mathcal K_n\) take the unit vector

\JSdisplay{\begin{gathered}[c]
r_k=u_{k-1}u_k^*\quad(1\le k<n),\\
\zeta=r_1\otimes_B\cdots\otimes_Br_{n-1}.
\end{gathered}}
Its joint distribution in the \(n\) fixed coordinates is the tracial distribution of \((q_0,\ldots,q_{n-1})\). To see this, move a factor \(f(q)\) at position \(j\) to the right. After passing through the copies up to position \(k\) one obtains \(u_k f(q_j)u_k^*\) there. This operator lies in \(B\) because \(q_j\) commutes with \(q_k\), and can therefore move across the next tensor junction. At the right endpoint \(f(q_j)\) remains. For a product of functions this gives \(\prod_j f_j(q_j)\). By the inner-product formula \(y\mapsto\zeta y\) is an isometry on \(M\) for the \(2\)-norm. The assertion follows first for products of continuous functions and then for the joint Borel measure. The joint measure is consequently absolutely continuous with respect to \(\mu_n\).

On the joint projection \(\prod_j E_{j,i_j}\), the element \(S\) is the function \(F_\phi\) of the \(q_j\). Its tracial distribution on that projection is dominated by the corresponding pushforward of the joint measure. Summing over the finitely many index lists gives the asserted restriction on the atoms. For \(n=1\) it already follows from the uniform distribution of \(h_\phi\).
\end{proof}

\runinheading{A criterion for the original embedding.} Restrict each \(\mu_n\) to tuples having a fixed pattern of equal coordinates. Project onto one representative of each of the \(k\) distinct coordinates. If every resulting measure is absolutely continuous with respect to \(\lambda^k\), the theorem already holds at \(\phi=\mathrm{id}\). Under product measure each group with unequal counts contributes an atomless sum. If all groups are balanced, the dyadic formula applies. For \(n=2\) the product measure of the equality set of the two eigenvalue functions off the diagonal is also zero. Centrality and the transfer argument thus apply directly.

\hypertarget{j106}{}
\topic{Algebras generated by an exact commutator}
\begin{theorem}\leavevmode\label{r106x0}\hypertarget{r106x0}{}\ignorespaces
For the reparametrizations of Section~\hyperlink{j105}{2.5} assume that in \(M\)

\JSdisplay{h_\phi=[x,y].}
Then none of the three finite von Neumann algebras

\JSdisplay{\begin{gathered}[c]
W^*(1,h_\phi,x),\qquad W^*(1,h_\phi,y),\\
W^*(1,x,y)
\end{gathered}}
has a nonzero central type I summand. In particular every exact self-commutator factor \(z\) satisfying \(\Gamma(z)=h_\phi\) generates a von Neumann algebra \(W^*(1,z)\) of type \(\mathrm{II}_1\), possibly with centre. This is true for every factor norm. The individual assertions of Section~\hyperlink{j16}{3.4} involved the entire copy of the dimension-drop algebra. Here \(h_\phi\) alone suffices.
\end{theorem}

\begin{proof}
 Let \(N\subseteq M\) be unital with \(h_\phi\in N\), and suppose that the centre-valued trace of \(h_\phi\) in \(N\) vanishes. If \(N\) had a type I part, it would have a nonzero central summand \(eN\) of type \(\mathrm I_n\) for some finite \(n\). This is an algebra of measurable \(n\) by \(n\) matrices over its centre \cite[Remark~5.5.6]{anantharaman-popa}. Diagonalize \(eh_\phi\) measurably, for example by ordering the eigenvalues and applying Gram–Schmidt to the projections of the standard basis vectors onto the eigenspaces. The matrix trace is zero fibrewise. Cyclically permuting the \(n\) diagonal entries gives \(n\) commuting conjugates of \(eh_\phi\) with zero sum on \(e\). Extend the conjugating unitaries by the identity on \(1-e\). The resulting conjugates of \(h_\phi\) commute in \(M\) and the kernel of their sum contains \(e\), contrary to \hyperlink{r105x1}{Theorem~2.15}.

For \(N=W^*(1,h_\phi,x)\) the trace-preserving expectation \(E_N\) gives \(h_\phi=[x,E_N(y)]\). For \(N=W^*(1,h_\phi,y)\) we have \(h_\phi=[E_N(x),y]\). In \(W^*(1,x,y)\) this is already the prescribed equation. All three centre-valued traces vanish.
\end{proof}

\runinheading{Norm approximation by type \(\mathrm I_2\).} For the elements \(y_j\) of Section~\hyperlink{j102}{2.5} we also have

\JSdisplay{y_j^2=0,\qquad \left\lVert \Gamma(y_j)-h_\phi\right\rVert \longrightarrow0 .}
Each \(W^*(1,y_j)\) is type I with fibres of dimension at most two. The polar factor of \(y_j\) identifies the orthogonal supports of \(y_j^*y_j\) and \(y_jy_j^*\). On their sum one obtains \(2\) by \(2\) matrices over the abelian algebra generated by the absolute value on its support, and scalars on the complement. Norm convergence follows from \(\left\lVert y_j-z_j\right\rVert \to0\) and \(\Gamma(z_j)=h_\phi\).

\begin{corollary}\leavevmode\label{r106x10}\hypertarget{r106x10}{}\ignorespaces
For the same \(h_\phi\) there is, even in the tracial closure, no \(z\) satisfying

\JSdisplay{\begin{gathered}[c]
\Gamma(z)=h_\phi,\qquad z^3=0,\\
[z^*z,zz^*]=0 .
\end{gathered}}
\end{corollary}

The last condition is the abelian self-commutator condition \cite[definition following Proposition~1.1]{nagy}. The attainment result for the numerical radius in the tracial closure from Section~\hyperlink{j104}{2.5} holds at the same time. One may also intersect the dense \(G_\delta\) set of Section~\hyperlink{j87}{3.6} with that of Section~\hyperlink{j105}{2.5}.

\smalltopic{Two or three spectral values along a nilpotent chain}
Write \(P=z^*z\), \(Q=zz^*\), \(z=uP^{1/2}\), \(p=s(P)\) and \(q'=s(Q)\). We have \(Q=uPu^*\), and \(P,Q,p,q'\) commute pairwise. Set \(e=pq'\). From \(z^3=0\) we get \(z^2q'=0\), since the closure of the range of \(z\) is the range of \(q'\). As \(P^{1/2}e\) has dense range in \(e\), we get \(pue=0\). The corresponding assertion for \(z^*\) gives \(q'u^*e=0\). Consequently,

\JSdisplay{\begin{aligned}[c]
e_-&=u^*eu\le p(1-q'),\\
e_+&=ueu^*\le q'(1-p)
\end{aligned}}
are projections. Together with \(e\) they are pairwise orthogonal. The projection \(e_-\) commutes with \(P\) since \(e\) commutes with \(Q=uPu^*\). Likewise \(e_+\) commutes with \(Q\). Thus all three projections reduce \(h_\phi=Q-P\).

If \(e\ne0\), the operator \(u\) identifies first \(e_-\) with \(e\) and then \(e\) with \(e_+\). Transporting to the middle corner yields the three restrictions, with \(P_e=ePe\) and \(Q_e=eQe\),

\JSdisplay{-Q_e,\qquad Q_e-P_e,\qquad P_e .}
They commute and sum to zero. The cyclic unitary on the three corners, given by \((u^*)^2\) on returning from \(e_+\) to \(e_-\), produces three commuting conjugates with sum zero on this nonzero summand. Take the identity on its complement. This contradicts Section~\hyperlink{j105}{2.5}. If \(e=0\), the two supports \(p,q'\) are orthogonal. On their sum \(u+u^*\) is a unitary taking \(Q-P\) to \(P-Q\). The two-term sum now contradicts Section~\hyperlink{j105}{2.5}. Since \(h_\phi\ne0\), the corner summand is nonzero.

The case of a cube-zero factor without the commutation condition is also left open by \hyperlink{r106x10}{Korollar~2.17}.

\clearpage\section{Matrix intervals and dimension-drop algebras}\label{th3}
In an interval building block a commutator must have zero trace in every fibre. The integrated trace alone gives a weaker condition. We construct examples admitting an exact factorization after a change of stage, as well as an element for which every trace-compatible finite change of stage leaves a computable error.

\subsection{Two positive matrix functions and common factors}
\hypertarget{j6}{}
\begin{theorem}\leavevmode\label{r6x0}\hypertarget{r6x0}{}\ignorespaces
Let \(J\) be a locally compact real interval. Assume that \(a,b\in C_0(J,M_n)_+\) satisfy, at every point,

\JSdisplay{\begin{gathered}[c]
\operatorname{Tr}a(t)=\operatorname{Tr}b(t),\\
\operatorname{rank}a(t),\ \operatorname{rank}b(t)\le2 .
\end{gathered}}
Then there exist \(v_1,v_2\in C_0(J,M_n)\) such that

\JSdisplay{a=v_1v_1^*+v_2v_2^*,\qquad b=v_1^*v_1+v_2^*v_2 .}
\end{theorem}

\begin{corollary}\leavevmode\label{r6x4}\hypertarget{r6x4}{}\ignorespaces
For every self-adjoint matrix function \(H\) of fibrewise trace zero with \(\operatorname{rank}H_\pm(t)\le2\),

\JSdisplay{H=[v_1+v_2^*,\,v_1^*-v_2].}
This covers every traceless self-adjoint \(3\times3\) matrix function on \(J\), including arbitrary eigenvalue crossings. It also covers \(4\times4\) fibres with two positive and two negative eigenvalues. For \(J=(0,1]\) these formulas give exact equations under every embedding of the matrix cone into \(\mathcal Z\).
\end{corollary}

\smalltopic{Continuous factors through changes of rank}
Let \(\Omega=\{t:\operatorname{Tr}a(t)>0\}\). We use an elementary selection property of intervals. If \(O\subset J\times Y\) is open and every fibre \(O_t\) is nonempty and path-connected, then \(O\) admits a continuous section. Begin with constant local sections on a locally finite subdivision. At each junction connect the two constants by a path in the fibre. By compactness the whole path remains admissible over a transition interval, and these transition intervals can be chosen disjoint.

\runinheading{Reduction to two columns.} Construct a continuous \(n\times2\) matrix \(A\) with \(AA^*=a\). On each interval component of \(\Omega\) choose \(f(t)\) continuously with \(a(t)f(t)\ne0\). The selection property applies since the complement of a proper complex linear subspace is path-connected. Put

\JSdisplay{e_1(t)=\frac{a(t)f(t)}{\left\lVert a(t)f(t)\right\rVert }.}
On the open rank-two set, \(\operatorname{ran}a(t)\ominus\mathbb C e_1(t)\) is a complex line bundle. Choose a continuous unit vector \(e_2(t)\) on each interval component. Take \(a^{1/2}e_1\) and \(a^{1/2}e_2\) for the columns of \(A\), making the second zero at rank one. At a rank-one point \(\left\lVert a^{1/2}(1-e_1e_1^*)\right\rVert\) tends to zero. At \(a=0\) both columns vanish continuously. Define \(BB^*=b\) analogously. Put \(P=A^*A\) and \(Q=B^*B\).

\runinheading{A common positive part.} A continuous right rotation of \(B\) gives \(S=P+Q>0\) on \(\Omega\). Indeed the admissible \(U\in U(2)\) satisfying \(P+UQU^*>0\) form an open path-connected fibre. If either matrix is invertible, every \(U\) is admissible. For two rank-one matrices, \(U\) may take the range line of \(Q\) to any line other than the range line of \(P\). The admissible lines form a punctured complex projective line and the stabilizer is \(U(1)\times U(1)\). The selection property gives \(U(t)\). Replace \(B\) by \(BU^*\) and \(Q\) by \(UQU^*\).

\JSdisplay{\begin{aligned}[c]
T&=S^{-1/2}(P-Q)S^{-1/2},\\
C&=\tfrac12 S^{1/2}(1-\left\lvert T\right\rvert )S^{1/2}.
\end{aligned}}
Since \(-1\le T\le1\), we have \(C\ge0\). Multiplication gives

\JSdisplay{\begin{aligned}[c]
P-C&=S^{1/2}T_+S^{1/2},\\
Q-C&=S^{1/2}T_-S^{1/2}.
\end{aligned}}
The traceless Hermitian \(2\times2\) matrix \(P-Q\) is either zero or has one positive and one negative eigenvalue. Congruence preserves these counts. Thus \(P-C\) and \(Q-C\) have rank at most one and the same trace \(\ell(t)\). Wherever \(\ell>0\), choose continuous unit vectors \(\xi,\zeta\) in their ranges. Then

\JSdisplay{Y_1=C^{1/2},\qquad Y_2=\sqrt{\ell}\,\xi\zeta^*}
give both decompositions of \(P,Q\). At \(\ell=0\) set \(Y_2=0\). At zeros of \(a,b\) each \(Y_j\) extends by zero since \(Y_jY_j^*\le P\).

\runinheading{Returning to \(M_n\).} Let \(A=L P^{1/2}\) and \(B=M Q^{1/2}\) be the pointwise polar decompositions. The factors \(v_j=LY_jM^*\) are continuous. More precisely, uniformly,

\JSdisplay{\begin{aligned}[c]
&A(P+\epsilon1)^{-1/2}\,Y_j\,(Q+\epsilon1)^{-1/2}B^*\\
&\quad{}\longrightarrow\ v_j .
\end{aligned}}
Since \(Y_jY_j^*\le P\) and \(Y_j^*Y_j\le Q\), the norm error is at most \(2\sqrt{\epsilon}\), by applying \(\sqrt{s}\,(1-\sqrt{s/(s+\epsilon)})\le\sqrt{\epsilon}\) on each side. Even if the right rotation of \(B\) has no limit at a zero, \(B\) still tends to zero in norm there. The two sum identities \(AA^*=a\) and \(BB^*=b\) now give the assertion. The associated finite matrix problem has also been studied in terms of ranks of states with prescribed marginals \cite[Section~2]{li-poon-wang}.

\subsection{Nilpotent factors on intervals and gluing at the endpoints}
\hypertarget{j7}{}
\topic{A self-commutator on every matrix cone}
\begin{theorem}\leavevmode\label{r7x0}\hypertarget{r7x0}{}\ignorespaces
Let \(J\) be a locally compact real interval and let \(n\ge2\). For every \(H=H^*\in C_0(J,M_n)\),

\JSdisplay{\begin{aligned}[c]
&\operatorname{Tr}H(t)=0\quad(t\in J)\\
&\quad\Longleftrightarrow\quad
H=[Z,Z^*],\quad Z^n=0,\\
&\hspace{6em} Z\in C_0(J,M_n).
\end{aligned}}
For each \(\gamma>0\) one may also arrange

\JSdisplay{\begin{gathered}[c]
\left\lVert Z(t)\right\rVert ^2\le
\bigl(\lfloor n/2\rfloor+\gamma\bigr)\left\lVert H(t)\right\rVert\\
(t\in J).
\end{gathered}}
\end{theorem}

\begin{corollary}[Application to \(\mathcal Z\)]\leavevmode\label{r7x4}\hypertarget{r7x4}{}\ignorespaces
 If a self-adjoint function \(H\in Z_{p,q}\) vanishes at both endpoints and has zero trace in each fibre, then the prescribed \(H\) has an exact representation with \(Z^{pq}=0\) in the same building block. The same holds for its image under every embedding in \(\mathcal Z\). For a matrix cone, vanishing at the cone point suffices. In particular every \(3\times3\) cone admits a choice of factor with \(Z^3=0\).
\end{corollary}

\smalltopic{Proof without continuous diagonalization of \(H\)}
On \(\Omega=\{t:H(t)\ne0\}\) set \(G(t)=H(t)/\left\lVert H(t)\right\rVert\). Choose a continuous traceless Hermitian matrix function \(K\) with simple spectrum uniformly as close as desired to \(G\). To do so, approximate \(G\) on the interval components by locally polygonal paths. The repeated-eigenvalue set in the traceless Hermitian matrices has real codimension at least three. For one double eigenvalue and otherwise simple eigenvalues, the unitary orbit has dimension \(n^2-n-2\) and the eigenvalue parameters have dimension \(n-2\). The other multiplicity strata have at most this dimension. The translations that make a fixed segment intersect one of these strata thus form a Lebesgue-null set. An arbitrarily small traceless translation avoids them simultaneously for all the countably many segments.

On each interval component the ordered eigenvalues of \(K\) admit a continuous unitary eigenframe \(U\). Write

\JSdisplay{\begin{aligned}[c]
K&=U\operatorname{diag}(\lambda_1,\ldots,\lambda_n)U^*,\\
p_j&=\sum_{i=1}^{j}\lambda_i,\\
Y&=U\left(\sum_{j=1}^{n-1}\sqrt{p_j}\,e_{j,j+1}\right)U^* .
\end{aligned}}
Order the eigenvalues decreasingly. For \(\left\lVert K\right\rVert \ge1/2\) and \(\operatorname{Tr}K=0\) we have \(p_j>0\) when \(1\le j<n\). Moreover,

\JSdisplay{\begin{gathered}[c]
Y^n=0,\qquad [Y,Y^*]=K,\\
\left\lVert Y\right\rVert ^2=\max_{j<n}p_j\le\lfloor n/2\rfloor\,\left\lVert K\right\rVert .
\end{gathered}}
\runinheading{Exact correction.} On the real space of traceless Hermitian matrices define, for \(L=L^*\),

\JSdisplay{Y_L=e^L Y e^{-L},\qquad F_Y(L)=[Y_L,Y_L^*].}
The differential at zero satisfies

\JSdisplay{\operatorname{Tr}\bigl(L\,DF_Y(0)[L]\bigr)
=2\left\lVert [L,Y]\right\rVert _{\mathrm{HS}}^2 .}
Indeed the derivative of \(Y_L\) is \([L,Y]\), and cyclicity of the trace gives the identity. A Hermitian \(L\) commuting with \(Y\) preserves the flag of kernels \(\ker Y^j\). Thus \(L\) is diagonal in the weighted-shift frame. Since all weights are positive, it is scalar. The differential is therefore invertible on the traceless space.

All \(Y\) given by the formula above with ordered eigenvalues, zero trace and \(1/2\le\left\lVert K\right\rVert \le2\) lie in a compact family of such regular matrices. The inverse function theorem with parameters gives, uniformly on this family, a unique small solution \(L\) of \(F_Y(L)=G\) for all sufficiently small \(\left\lVert G-K\right\rVert\). It depends continuously on \((Y,G-K)\). Explicitly one can use the contraction \(L\mapsto L+DF_Y(0)^{-1}(G-F_Y(L))\) on a common small ball. The norm of \(L\) tends uniformly to zero with the approximation error.

\JSdisplay{Z(t)=
\begin{cases}
\begin{aligned}[c]
&\sqrt{\left\lVert H(t)\right\rVert }\ e^{L(t)}\\
&\quad Y(t)e^{-L(t)},
\end{aligned}&H(t)\ne0,\\
0,&H(t)=0 .
\end{cases}}
Similarity preserves nilpotence, and the real scalar factor restores the original scale. By \(\left\lVert e^LYe^{-L}\right\rVert ^2\le e^{4\left\lVert L\right\rVert }\left\lVert Y\right\rVert ^2\) a sufficiently fine approximation gives the stated norm bound. This also yields continuity at all zeros and vanishing at infinity. The converse follows by taking the matrix trace.

\hypertarget{j9}{}
\topic{A self-commutator in the full dimension-drop block}
For \(p,q\ge1\) and \(n=pq\) let

\JSdisplay{Z_{p,q}=\left\{\begin{gathered}
H\in C([0,1],M_n)\,\bigm\vert\\
\begin{aligned}[c]
H(0)&\in M_p\otimes1_q\\
H(1)&\in1_p\otimes M_q
\end{aligned}
\end{gathered}\right\}.}
\begin{theorem}\leavevmode\label{r9x2}\hypertarget{r9x2}{}\ignorespaces
For every \(H=H^*\in Z_{p,q}\),

\JSdisplay{\begin{aligned}[c]
&\operatorname{tr}_n H(t)=0\quad(0\le t\le1)\\
&\quad\Longleftrightarrow\quad
\exists\, Z\in Z_{p,q}\colon H=[Z,Z^*].
\end{aligned}}
Here \(\operatorname{tr}_n=n^{-1}\operatorname{Tr}\). The endpoint values of \(H\) are arbitrary traceless elements of the respective endpoint fibres. 
\end{theorem}
Evaluation in each fibre gives necessity. For sufficiency, construct a path of exact factors at every nonzero endpoint value.

\smalltopic{Regular factors and their correction}
Write \(\Gamma(Y)=[Y,Y^*]\). For Hermitian \(A,B\),

\JSdisplay{\begin{gathered}[c]
Y=(A-iB)/\sqrt2,\\
\Gamma(Y)=i[A,B].
\end{gathered}}
Call \(Y\) regular if every Hermitian matrix commuting with \(Y\) is scalar. On the real space of traceless Hermitian matrices put \(F_Y(L)=\Gamma(e^LYe^{-L})\). By Section~\hyperlink{j7}{3.2},

\JSdisplay{\operatorname{Tr}\!\left(L\,DF_Y(0)[L]\right)
=2\left\lVert [L,Y]\right\rVert _{\mathrm{HS}}^2 .}
For regular \(Y\) the map \(DF_Y(0)\) is invertible. Set \(\rho(Y)=\min\{1,\left\lVert DF_Y(0)^{-1}\right\rVert ^{-1}\}\) using the operator norm induced by the Hilbert–Schmidt norm. On \(\left\lVert Y\right\rVert \le M\) there is a \(c_M>0\) such that every traceless Hermitian perturbation \(\Delta\) satisfying \(\left\lVert \Delta\right\rVert _{\mathrm{HS}}\le c_M\rho(Y)^2\) admits a small solution depending continuously on \((Y,\Delta)\),

\JSdisplay{\begin{aligned}[c]
F_Y(L)&=\Gamma(Y)+\Delta,\\
\left\lVert L\right\rVert _{\mathrm{HS}}&\le 2\left\lVert \Delta\right\rVert _{\mathrm{HS}}/\rho(Y).
\end{aligned}}
Indeed, the second derivatives are bounded on \(\left\lVert Y\right\rVert \le M\), \(\left\lVert L\right\rVert _{\mathrm{HS}}\le1\). Starting at zero, the iteration \(L\mapsto L+DF_Y(0)^{-1}(\Gamma(Y)+\Delta-F_Y(L))\) is a contraction on a ball of radius \(2c_M\rho(Y)\) with Lipschitz constant at most \(1/2\). In particular, \(L(Y,0)=0\).

For \(K=V\operatorname{diag}(\lambda_0,\ldots,\lambda_{n-1})V^*\) with decreasingly ordered eigenvalues and trace zero, use the following regular factor. Let \(F_n\) be the unitary Fourier matrix with entries \(e^{2\pi i aj/n}/\sqrt n\), and put \(U=VF_n\) and \(C=U^*KU\). In this frame set

\JSdisplay{\begin{aligned}[c]
A'&=\operatorname{diag}(0,1,\ldots,n-1),\\
B'_{jk}&=\frac{C_{jk}}{i(j-k)}\ (j\ne k),\qquad B'_{jj}=0,\\
Y&=U(A'-iB')U^*/\sqrt2 .
\end{aligned}}
The diagonal of \(C\) is zero. For \(K\ne0\) the graph of nonzero entries \(C_{jk}\) is connected. Indeed, with \(\omega=e^{2\pi i/n}\),

\JSdisplay{\begin{aligned}[c]
&(1-\omega)\sum_{a=0}^{n-1}\lambda_a\omega^a\\
&\quad{}=\sum_{a=1}^{n-1}(\lambda_{a-1}-\lambda_a)(1-\omega^a).
\end{aligned}}
The right side has positive real part, so every pair of adjacent columns is joined by an edge. A Hermitian matrix commuting with \(A',B'\) is diagonal and constant along every edge. Thus \(Y\) is regular and \(\Gamma(Y)=K\). For \(1/2\le\left\lVert K\right\rVert \le2\) these factors form a compact regular family even at repeated eigenvalues.

\smalltopic{A path keeping the endpoint value fixed}
After interchanging the tensor factors if necessary, the normalized endpoint value has the form

\JSdisplay{\begin{gathered}[c]
G_0=(V_r\operatorname{diag}(\mu_0,\ldots,\mu_{r-1})V_r^*)\otimes1_m,\\
n=rm .
\end{gathered}}
The \(\mu_a\) are in decreasing order, their sum is zero, and \(r\ge2\). Put \(V=V_r\otimes1_m\). For \(0\le\theta\le1\), \(0\le a,c<r\) and \(0\le b,d<m\) define

\JSdisplay{\begin{gathered}[c]
\begin{aligned}[c]
&(F_\theta)_{am+b,\,cm+d}=\frac1{\sqrt n}\\
&\quad\exp\!\left(2\pi i
  \left(\frac{ac}{r}+\frac{bd}{m}+\frac{\theta bc}{n}\right)\right),
\end{aligned}\\
\alpha_{cd}=mc+\theta d,\\
U_\theta=VF_\theta .
\end{gathered}}
Summing over \(a\) and then over \(b\) proves unitarity. For \(C_\theta=U_\theta^*G_0U_\theta\), \(\widehat\mu(k)=r^{-1}\sum_a\mu_a e^{2\pi i ak/r}\) and \(\ell=c'-c\) we have

\JSdisplay{\begin{aligned}[c]
&(C_\theta)_{cd,c'd'}=\widehat\mu(\ell)\frac1m\sum_{b=0}^{m-1}\\
&\quad\exp\!\left(2\pi i b
  \left(\frac{d'-d}{m}+\frac{\theta\ell}{n}\right)\right).
\end{aligned}}
In the frame \(U_\theta\) choose \(A'=\operatorname{diag}(\alpha_{cd})\) and

\JSdisplay{B'_{cd,c'd'}=
\begin{cases}
0,&c=c',\\[2pt]
\dfrac{(C_\theta)_{cd,c'd'}}{i(\alpha_{cd}-\alpha_{c'd'})},&c\ne c'.
\end{cases}}
The blocks with \(c=c'\) vanish in \(C_\theta\), and every denominator used has absolute value at least one. Thus \(Y_\theta=U_\theta(A'-iB')U_\theta^*/\sqrt2\) depends continuously on \(\theta\) and satisfies \(\Gamma(Y_\theta)=G_0\). At \(\theta=0\), both \(F_0=F_r\otimes F_m\) and \(A',B'\) have the form \(T\otimes1_m\), so \(Y_0\) belongs to the endpoint fibre.

For \(\theta>0\) the \(\alpha_{cd}\) are pairwise distinct. At \(c'=c+1\) we have \(\widehat\mu(1)\ne0\), and the geometric sum has nonzero numerator \(1-e^{2\pi i\theta/r}\). All copies of adjacent levels are therefore connected and \(Y_\theta\) is regular.

At the other endpoint \(F_1\) is the Fourier matrix \(F_n\) with column permutation \(cm+d\mapsto c+rd\). To match the factor of part 1 exactly, remove the permutation by a path. For an edge \(C_{jk}=z\ne0\) the compression to its two columns has the form

\JSdisplay{\begin{gathered}[c]
M=\begin{pmatrix}0&z\\\bar z&0\end{pmatrix},\\
R_s=\exp\!\left(\frac{\pi i s}{2\left\lvert z\right\rvert }M\right),\quad 0\le s\le1.
\end{gathered}}
Replace these two columns of \(U\) by their rotation by \(R_s\). The compression stays \(M\) and its diagonal stays zero. Every outside row joined to the pair retains at least one connection, so the graph stays connected. At the end the columns have exchanged places up to phases. Transpositions along the edges of a connected graph generate all column permutations. Throughout the path choose \(A'=\operatorname{diag}(0,\ldots,n-1)\) and \(B'\) as in part 1. Column phases do not alter the factor \(Y\) in the original coordinates. The extended path thus ends at exactly the factor for \(V F_n\).

\smalltopic{Continuous gluing at both endpoints and at the zeros}
On \(\Omega=\{t:H(t)\ne0\}\) put \(G=H/\left\lVert H\right\rVert\). At a left endpoint with \(G(0)=G_0\) reparametrize the entire path of part 2 on \([0,1]\). It is regular for \(\theta>0\). Write

\JSdisplay{\rho_j=\min_{1/(j+1)\le s\le1}\rho(Y_s)>0 .}
Choose \(t_j\downarrow0\) with \(\sup_{0\le t\le t_j}\left\lVert G(t)-G_0\right\rVert _{\mathrm{HS}}\le\min(c_M,1/j)\rho_j^2\) and interpolate \(\theta(t_j)=1/j\) linearly. On \((0,t_1]\) the correction of part 1 is then defined with \(Y=Y_{\theta(t)}\) and \(\Delta=G(t)-G_0\), and \(L(t)\to0\) as \(t\downarrow0\). At the right endpoint reverse time. Both endpoint intervals can be arbitrarily short.

On the remaining intervals approximate \(G\) by a traceless function \(K\) with a continuous ordered eigenframe. At each junction prescribe \(K=G_0\) and the eigenframe \(V\) of the corresponding endpoint value used in part 2. Keep the error below the uniform correction bound in part 1 by choosing the endpoint intervals short enough that \(\left\lVert G-G_0\right\rVert _{\mathrm{HS}}\) is less than one quarter of that bound. On a short interval at the junction, split the eigenvalues in the prescribed frame by a small decreasing traceless diagonal perturbation starting at zero. Elsewhere use a locally finite polygonal approximation as in Section~\hyperlink{j7}{3.2}. With a fixed simple endpoint, adjacent free vertices may be chosen generically since the rays from that endpoint meeting the discriminant have a null set of directions. Between two prescribed endpoints insert at least one free vertex. The eigenline bundles over an interval are trivial, and their phases can be matched independently to the prescribed frame at both junctions.

The preliminary factors \(Y(t)\) of parts 1 and 2 agree at each junction, as do the \(\Delta(t)=G(t)-\Gamma(Y(t))\). Throughout \(\Omega\) use the correction of part 1, with \(L=0\) at the endpoint itself. Set

\JSdisplay{Z(t)=
\begin{cases}
\begin{aligned}[c]
&\sqrt{\left\lVert H(t)\right\rVert }\ e^{L(t)}\\
&\quad Y(t)e^{-L(t)},
\end{aligned}&H(t)\ne0,\\
0,&H(t)=0 .
\end{cases}}
The Fourier factors belong to a compact family and there are at most two additional endpoint paths. Moreover \(\left\lVert L(t)\right\rVert\) is uniformly bounded. This proves continuity at every zero, even if \(\Omega\) has infinitely many components. The endpoint values of \(Z\) belong to the prescribed fibres and \(\Gamma(Z)=H\). If \(n=1\), take \(Z=0\).

\hypertarget{j10}{}
\topic{The exact distance to a self-commutator}
\begin{corollary}\leavevmode\label{r10x0}\hypertarget{r10x0}{}\ignorespaces
For \(H=H^*\in Z_{p,q}\) and \(g(t)=\operatorname{tr}_{pq}H(t)\),

\JSdisplay{\min_{Z\in Z_{p,q}}\left\lVert H-[Z,Z^*]\right\rVert =\max_{0\le t\le1}\left\lvert g(t)\right\rvert .}
\end{corollary}

The fibre traces give the lower bound. The element \(H-g1_{pq}\) satisfies the theorem of Section~\hyperlink{j9}{3.2} and attains that bound.

\begin{corollary}[The Jiang–Su algebra]\leavevmode\label{r10x3}\hypertarget{r10x3}{}\ignorespaces
 For every \(h=h^*\in\mathcal Z\),

\JSdisplay{\inf_{z\in\mathcal Z}\left\lVert h-[z,z^*]\right\rVert =\left\lvert \tau(h)\right\rvert .}
\end{corollary}

\begin{proof}
 Write \(\mathcal Z=\overline{\bigcup_j D_j}\) as the closure of an increasing sequence of unital prime dimension-drop blocks. Denote the embedding from stage \(j\) to stage \(k\) by \(\phi_{jk}\). For fixed \(a=a^*\in D_j\),

\JSdisplay{\sup_{0\le t\le1}
\left\lvert\operatorname{tr}_{n_k}\!\left(\phi_{jk}(a)(t)\right)-\tau(a)\right\rvert
\longrightarrow0 .}
Otherwise, along a subsequence some evaluation traces would differ from \(\tau(a)\) by a fixed positive amount. By separability their state extensions to \(\mathcal Z\) have a weak-\(*\) convergent subsequence. Its limit is tracial on the dense union of the building blocks and hence equals \(\tau\), a contradiction. The building-block formula and norm approximation of \(h\) by self-adjoint elements from individual stages give the upper bound. The trace \(\tau\) gives the lower bound. See also \cite[proof of Theorem~2.1]{rordam}.
\end{proof}

\subsection{An exact change of stage and a nonlinear example}
\hypertarget{j11}{}
\phantomsection\label{ex11}
\topic{The central coordinate function after a change of stage}
Let \(h_0(s)=(s-\tfrac12)1_6\) in \(Z_{2,3}\). At the initial stage the distance from \(h_0\) to the self-commutators is \(1/2\) by Section~\hyperlink{j10}{3.2}.

\begin{theorem}\leavevmode\label{r11x1}\hypertarget{r11x1}{}\ignorespaces
There exist a unital embedding \(\Phi:Z_{2,3}\hookrightarrow Z_{12,11}\) preserving the integrated normalized fibre traces and an element \(W\in Z_{12,11}\) such that

\JSdisplay{\begin{gathered}[c]
\Phi(h_0)=[W,W^*],\\
W^7=0,\qquad
\left\lVert W\right\rVert ^2=\tfrac12 .
\end{gathered}}
The norm is optimal since \(\left\lVert [W,W^*]\right\rVert \le\left\lVert W\right\rVert ^2\). Under each standard trace-preserving embedding of \(Z_{12,11}\) into \(\mathcal Z\) \cite[Theorem~2.1]{rordam} this element has Lebesgue distribution on \([-1/2,1/2]\).
\end{theorem}

\smalltopic{The 22 evaluations and the two endpoint representations}
Put \(r=42/53\) and \(\xi_j(t)=1/2+\eta_j(t)\) for \(1\le j\le22\). On \([0,r]\), eleven of the \(\eta_j\) equal \(d\) and eleven equal \(-d\). Let the piecewise affine path \(d\) interpolate

\JSdisplay{\begin{gathered}[c]
d(0)=d(42/53)=0,\\
d(21/53)=1/2,\\
d(1/53)=d(41/53)=1/12.
\end{gathered}}
On \([r,1]\) write \(s=(t-r)/(1-r)\). Here \(\eta_j(t)=v_j u(s)\), where \(u\) is piecewise affine and

\JSdisplay{\begin{gathered}[c]
u(0)=0,\quad u(1/4)=-1,\\
u(1/2)=0,\quad u(1)=1,\\
(v_j)=\bigl((-\tfrac12)^{\times4},\ (\tfrac12)^{\times6},
                 \ (-\tfrac1{12})^{\times12}\bigr).
\end{gathered}}
The exponent \(\times k\) denotes \(k\) repetitions. Both paths satisfy \(\sum_j\eta_j(t)=0\) in every fibre. Define

\JSdisplay{\begin{aligned}[c]
&\Phi(F)(t)\\
&\quad{}=U(t)\left(\bigoplus_{j=1}^{22}F(\xi_j(t))\right)U(t)^* .
\end{aligned}}
At the left endpoint there are 22 copies of \(F(1/2)\). A fixed permutation \(P_L\) rearranges them as \((F(1/2)\oplus F(1/2))\otimes1_{11}\). At the right endpoint there are four evaluations at zero, six at one and twelve at \(5/12\). Write \(F(0)=A_0\otimes1_3\) and \(F(1)=1_2\otimes A_1\). A fixed permutation \(P_R\) puts the right fibre in the form

\JSdisplay{\begin{aligned}[c]
&1_{12}\otimes\bigl(A_0\oplus A_1\oplus F(5/12)\bigr)\\
&\quad{}\in1_{12}\otimes M_{11}.
\end{aligned}}
For \(U\) take a unitary path on \([0,r]\) from \(P_L\) to \(P_R\) and the constant \(P_R\) on \([r,1]\). The left evaluations alone cover \([0,1]\), so \(\Phi\) is injective.

Under Lebesgue measure on \([0,1]\), the variable \(u\) is uniform on \([-1,1]\). Averaged over the 22 branches, the \(\eta_j\) therefore give the following density contributions. For \(\left\lvert x\right\rvert <1/12\) they are \(12/53\) on the left and \(41/53\) on the right. For \(1/12<\left\lvert x\right\rvert <1/2\) they are \(48/53\) on the left and \(5/53\) on the right. Divide the length of each affine subinterval by the length of its image and multiply by the weight of the branch. Each of the two totals is one, with no atoms at the division points. Thus for every \(F\in Z_{2,3}\),

\JSdisplay{\begin{aligned}[c]
&\int_0^1\operatorname{tr}_{132}\bigl(\Phi(F)(t)\bigr)\,dt\\
&\quad{}=\int_0^1\operatorname{tr}_6\bigl(F(s)\bigr)\,ds .
\end{aligned}}
\smalltopic{An explicit nilpotent factor and further elements for the same embedding}
On the left, before applying \(U(t)\), two fixed \(66\)-dimensional subspaces have eigenvalues \(d(t)\) and \(-d(t)\). Choose a partial isometry \(E\) from the second onto the first with \(E^2=0\). Set

\JSdisplay{\begin{gathered}[c]
W(t)=\sqrt{d(t)}\,U(t)EU(t)^*,\\
0\le t\le r .
\end{gathered}}
On the right \(\Phi(h_0)(t)=u(s)(1_{12}\otimes D)\), where

\JSdisplay{D=(-\tfrac12)1_2\oplus(\tfrac12)1_3\oplus(-\tfrac1{12})1_6 .}
After a common reordering of the eleven coordinates, \(D\) consists of two pairs \((1/2,-1/2)\) and the tuple \((1/2,-1/12,\ldots,-1/12)\) of length seven. In the same frame choose

\JSdisplay{\begin{aligned}[c]
&S=\frac{e_{12}}{\sqrt2}\oplus\frac{e_{12}}{\sqrt2}\\
&\quad{}\oplus\left(\sum_{j=1}^{6}\sqrt{\frac{7-j}{12}}\,e_{j,j+1}\right).
\end{aligned}}
Then \([S,S^*]=D\), \(S^7=0\) and \(\left\lVert S\right\rVert ^2=1/2\). In the original coordinates put

\JSdisplay{\begin{gathered}[c]
\begin{aligned}[c]
&W(t)=1_{12}\\
&\quad{}\otimes
\left(\sqrt{u(s)_+}\,S+\sqrt{u(s)_-}\,S^*\right),
\end{aligned}\\
r\le t\le1 .
\end{gathered}}
Both expressions vanish at \(t=r\). At the left endpoint \(W(0)=0\), and at the right endpoint \(W(1)\) belongs to \(1_{12}\otimes M_{11}\). These formulas prove all the assertions.

\runinheading{Further elements.} For \(F=F^*\in Z_{2,3}\) write \(f(x)=\operatorname{tr}_6 F(1/2+x)\). The two parts of the construction and Section~\hyperlink{j9}{3.2} give the equivalence

\JSdisplay{\begin{aligned}[c]
\exists\, Z&\in Z_{12,11}\colon \Phi(F)=[Z,Z^*]\\
\quad&\Longleftrightarrow\\
&\begin{cases}
f(-x)=-f(x),& \left\lvert x\right\rvert \le1/2,\\
f(6x)=6f(x),& \left\lvert x\right\rvert \le1/12 .
\end{cases}
\end{aligned}}
On the left the pairs \(\pm d\) force precisely the first condition. On the right it gives \(2f(u/2)-12f(u/12)=0\). In particular the same embedding works for every \(F\) with affine fibre trace \(\operatorname{tr}_6 F(s)=a(s-1/2)\).

\runinheading{An obstruction to square-zero factors.} Let \(p,q\) be relatively prime, and let \(pq>1\) and \(h_{p,q}(t)=(t-\tfrac12)1_{pq}\). For every unital \(*\)-homomorphism \(\Psi:Z_{p,q}\to Z_{p',q'}\) with relatively prime \(p',q'\), the target building block satisfies

\JSdisplay{\begin{gathered}[c]
\Psi(h_{p,q})=[X,Y]\quad\Longrightarrow\quad X^2\ne0,\\
Y^2\ne0 .
\end{gathered}}
\begin{proof}
 For a square-zero factor the positive and negative parts have identical nonzero eigenvalues with multiplicity in each finite-dimensional representation, by Section~\hyperlink{j4}{4.1}. In an endpoint representation of the target the eigenvalues \(-1/2\) and \(1/2\) can occur only from the two endpoint evaluations of the source. Their multiplicities therefore satisfy \(p k_0=q k_1\) for suitable \(k_0,k_1\ge0\). Each is divisible by \(pq\). Every interior evaluation has dimension \(pq\), since a finite-dimensional irreducible representation evaluates the centre at a point and factors through the corresponding full matrix fibre. Thus the dimension of each target endpoint representation is divisible by \(pq\). This would give both \(pq\mid p'\) and \(pq\mid q'\).
\end{proof}

For an arbitrary prescribed uniformly distributed \(h\in\mathcal Z\), Section~\hyperlink{j10}{3.2} gives infimum zero. The construction in Section~\hyperlink{j11}{3.3} gives an exact factor for the embedding fixed there.

\hypertarget{j13}{}
\phantomsection\label{ex13}
\topic{An exact change of stage for strictly monotone Lipschitz fibre traces}
\begin{theorem}\leavevmode\label{r13x0}\hypertarget{r13x0}{}\ignorespaces
Let \(p,q\) be relatively prime, let \(F=F^*\in Z_{p,q}\), and put

\JSdisplay{g(t)=\operatorname{tr}_{pq}\!\bigl(F(t)\bigr),\qquad
\int_0^1g(t)\,dt=0 .}
If \(g\) is strictly monotone and Lipschitz, there exist an integer \(N\) relatively prime to \(pq\) and a unital embedding

\JSdisplay{\begin{aligned}[c]
\Phi&:Z_{p,q}\hookrightarrow Z_{pq,N},\\
\tau_{\mathrm L}\Phi&=\tau_{\mathrm L},\\
\Phi(F)&=[W,W^*]\qquad(W\in Z_{pq,N}).
\end{aligned}}
The embedding depends only on \(p,q\) and on the function \(g\). It therefore applies simultaneously to every self-adjoint \(F\) with this fibre trace.
\end{theorem}

\runinheading{A uniformly distributed example with nonlinear fibre trace.} On \([0,1]\) let

\JSdisplay{\begin{gathered}[c]
B_\pm(u)=u\pm\tfrac12u(1-u),\\
Q_\pm=B_\pm^{-1}.
\end{gathered}}
Put

\JSdisplay{\begin{aligned}[c]
&F(t)=\operatorname{diag}\!\left(Q_+(t)-\tfrac12,\,
 Q_-(t)-\tfrac12\right)\\
&\quad{}\otimes1_3\in M_6 .
\end{aligned}}
At both endpoints \(F\) is scalar, so \(F\in Z_{2,3}\). The distribution function of \(F+1_6/2\) under \(\tau_{\mathrm L}\) is \((B_++B_-)/2\), hence \(u\mapsto u\). Its fibre trace

\JSdisplay{g(t)=\frac{Q_+(t)+Q_-(t)}{2}-\frac12}
is strictly increasing with Lipschitz constant at most two and satisfies \(g'(0)=4/3\). By \(g(1)-g(0)=1\) it is not affine. In this example it suffices to take

\JSdisplay{\Phi:Z_{2,3}\hookrightarrow Z_{6,11}.}
\smalltopic{Proof and choice of target size}
Write \(P=pq\), \(g([0,1])=[a,b]\) and \(L=\operatorname{Lip}(g)\). We have \(a<0<b\). Choose \(k\ge1\) large enough that

\JSdisplay{\begin{gathered}[c]
N=p+q+Pk\ge3,\\
\frac{3}{N(b-a)}<\frac1L,\\
v=-\frac{p\,g(0)+q\,g(1)}{Pk}\ \in(a,b).
\end{gathered}}
Since \(\gcd(p,q)=1\), we have \(\gcd(P,N)=1\). In the example above \(k=1\) meets both conditions with \(N=11\) and \(v=-1/12\).

The pushforward \(\mu=g_*\lambda\) satisfies \(\mu\ge L^{-1}\,dx\) on \([a,b]\). This follows for intervals from the Lipschitz inequality for \(g\), and then for Borel sets. Consider the convex polytope

\JSdisplay{K=\left\{\begin{gathered}
(x_1,\ldots,x_N)\in[a,b]^N:\\
\sum_{j=1}^N x_j=0
\end{gathered}\right\}.}
There is a probability measure \(\pi\) with full support on \(K\), all of whose coordinate marginals equal \(\mu\). Indeed let \(\omega\) be normalized \((N-1)\)-dimensional volume on \(K\). By permutation symmetry its coordinates have the same marginal density \(r\), of mean zero. The density is bounded. Parallel coordinate slices of the bounded polytope have bounded \((N-2)\)-dimensional volume, and projection of its affine hull onto a coordinate has constant positive Jacobian.

For sufficiently small \(\varepsilon>0\) the following domination of measures holds,

\JSdisplay{\begin{gathered}[c]
\mu_0=\frac{\mu-\varepsilon r(x)\,dx}{1-\varepsilon}\\
\text{dominates}\quad
\frac{3}{N(b-a)}\,dx .
\end{gathered}}
By Puccetti, B. Wang and R. Wang \cite[Theorem~3.4]{puccetti-wang-wang}, an absolutely continuous distribution with this density lower bound admits a coupling of \(N\) identical marginals with constant coordinate sum. This continues to hold with a singular remainder. Keep the indicated constant density component and spread the remaining mass uniformly over successively finer subintervals. The means of the approximations converge to the mean zero of \(\mu_0\). A weak cluster point of the couplings on the compact cube thus has marginals \(\mu_0\) and coordinate sum zero. Let \(\pi_0\) be such a coupling. Then

\JSdisplay{\pi=(1-\varepsilon)\pi_0+\varepsilon\omega}
has the required properties. The measure \(\pi\) is atomless, since strict monotonicity already makes \(\mu=g_*\lambda\) atomless.

\runinheading{Continuous parametrization.} On any compact convex polytope of positive dimension an atomless probability measure of full support is the image of \(\lambda\) under a continuous path with any two prescribed endpoints. To see this, choose a surjection \(T\) onto the polytope such that every open time interval contains a compact interval whose image has nonempty relative interior. The Hilbert path has this property on the square \cite{sagan}. For higher-dimensional cubes proceed inductively, replacing the first coordinate of the square path by a space-filling path in a lower-dimensional cube. In dimension one the identity suffices. A homeomorphism of a cube of the appropriate dimension onto the polytope preserves this property. Choose preimages of the prescribed initial and final points. Traverse \(T\) from the first preimage to zero, then from zero to one and finally to the second preimage, omitting pieces of zero length.

For a countable base of open time intervals \(I_j\), \(j\ge1\), choose compact \(J_j\subset I_j\) and nonempty relatively open \(O_j\subset T(J_j)\). A measurable right inverse of \(T\) can be required to take its values on \(O_j\) in \(J_j\). Choose the smallest preimage in \(J_j\) there, and elsewhere the smallest preimage in \([0,1]\). This choice is measurable since images of compact initial subintervals are closed. Lift \(\pi\) using this right inverse to a measure \(\sigma_j\) on the parameter interval. Then \(\sigma_j(I_j)\ge\pi(O_j)>0\). The measure \(\sum_{j\ge1}2^{-j}\sigma_j\) is atomless, has full support and has pushforward \(\pi\). Its distribution function is a homeomorphism. Composing \(T\) with its inverse gives the required path.

\runinheading{The endpoint fibres.} Choose this path \(x=(x_1,\ldots,x_N)\) on \(K\) with

\JSdisplay{\begin{aligned}[c]
x(0)&=(0,\ldots,0),\\
x(1)&=\bigl(g(0)^{\times p},\ g(1)^{\times q},\
                          v^{\times Pk}\bigr).
\end{aligned}}
The exponents denote multiplicities. The choice of \(v\) ensures \(x(1)\in K\). Set \(\xi_j(t)=g^{-1}(x_j(t))\). Since every coordinate of the path has distribution \(\mu\), each \(\xi_j\) is uniform on \([0,1]\). Up to unitary conjugation define

\JSdisplay{\begin{aligned}[c]
&\Phi(A)(t)\\
&\quad{}=U(t)\left(\bigoplus_{j=1}^N A(\xi_j(t))\right)U(t)^* .
\end{aligned}}
At the left there are \(N\) copies of \(A(g^{-1}(0))\) in \(M_P\). On the right write \(A(0)=A_0\otimes1_q\) and \(A(1)=1_p\otimes A_1\). The \(p\) evaluations at zero give \(P\) copies of \(A_0\), and the \(q\) evaluations at one give \(P\) copies of \(A_1\). After reordering, the right endpoint is exactly

\JSdisplay{\begin{aligned}[c]
&1_P\otimes\bigl(A_0\oplus A_1\oplus
                A(g^{-1}(v))^{\oplus k}\bigr)\\
&\quad{}\in 1_P\otimes M_N .
\end{aligned}}
A unitary path \(U\) joins the two endpoint permutations. The uniform evaluations give \(\tau_{\mathrm L}\Phi=\tau_{\mathrm L}\) and hence, by faithfulness, injectivity. Finally, pointwise,

\JSdisplay{\begin{aligned}[c]
&\operatorname{tr}_{PN}\!\bigl(\Phi(F)(t)\bigr)
=\frac1N\sum_{j=1}^N g(\xi_j(t))\\
&\quad{}=\frac1N\sum_{j=1}^N x_j(t)=0 .
\end{aligned}}
Section~\hyperlink{j9}{3.2} supplies the self-commutator in this very block.

\subsection{The fixed uniformly distributed element and its distance at every later stage}
\hypertarget{j12}{}
\phantomsection\label{modelH}
\topic{A uniformly distributed element at positive distance at every later finite stage}
\begin{proof}[Proof of \hyperlink{kern12}{Theorem C}]\leavevmode\par

\smalltopic{Constructing \(H\) with Lebesgue distribution}
Set \(\alpha=\sqrt2-1\). For \(m\ge0\) and \(0\le k<2^m\) consider the following pairs in the unit square. Braces denote the fractional part,

\JSdisplay{\begin{aligned}[c]
U&\sim\operatorname{Unif}[0,1],\\
\theta_{mk}&=\{\alpha+k2^{-m}\},\\
(X,Y)&=(U,\{\theta_{mk}-U\}).
\end{aligned}}
Each pair has two uniform marginals and satisfies \(X+Y\in\theta_{mk}+\mathbb Z\) almost surely. Mix their distributions with weight \(2^{-2m-1}\) per pair and denote the measure on the square by \(\nu\). The total weight of level \(m\) is \(2^{-m-1}\).

Every dyadic square \(S\) of side length \(h=2^{-j}\) satisfies \(\nu(S)\ge h^3/16\). At level \(j+1\) choose a phase whose circular distance from the sum of the two centre coordinates is at most \(h/4\). The corresponding line modulo one intersects \(S\) over a first-coordinate interval of length at least \(h/2\). Its weight in the mixture is \(h^2/8\). Uniform marginals ensure that the dyadic grid lines have measure zero.

Traverse the dyadic squares in Hilbert order \cite[Fig.~2]{sagan}. Assign each square \(S\) a time interval of length \(\nu(S)\), which its four children divide in the prescribed order. Nesting and the adjacency of consecutive squares give a continuous path \(t\mapsto(x(t),y(t))\). Integrals of continuous test functions are limits of the sums \(\sum_S\nu(S)f(z_S)\) with \(z_S\in S\). Thus the path pushes Lebesgue measure forward to \(\nu\). A time interval of length less than \(h^3/16\) meets at most two adjacent squares of this size, apart from endpoints. Choosing the dyadic scale gives the Hölder estimate with exponent \(1/3\). Start at \((0,0)\) and traverse the path forward and backward in half the time each. This preserves its distribution and gives the same corner at both endpoints.

\JSdisplay{\begin{gathered}[c]
H(t)=
\begin{pmatrix}
x(t)-\tfrac12&0\\
0&y(t)-\tfrac12
\end{pmatrix}\otimes1_3,\\
H(0)=H(1)=-\tfrac12\,1_6 .
\end{gathered}}
The two uniform marginals give the asserted spectral distribution of \(H\). Its \textbf{fibre trace} \(g(t)=(x(t)+y(t)-1)/2\) satisfies, for every \(M\ge0\),

\JSdisplay{\begin{aligned}[c]
E_M&=\left\{t:g(t)\in\tfrac12\bigl(\alpha+2^{-M}\mathbb Z\bigr)\right\},\\
\lambda(E_M^c)&\le 2^{-M-1}.
\end{aligned}}
Here and below \(\lambda\) is Lebesgue measure on \([0,1]\). Sum the weights in the mixture over \(m>M\) to get the estimate.

\smalltopic{The estimate for every homomorphism}
In each target fibre \(F\mapsto\Phi(F)(t)\) is a unital representation on \(\mathbb C^d\). It decomposes as a direct sum of evaluations at irreducible source fibres. Thus there is a discrete probability measure \(\kappa_t\) on \([0,1]\) such that

\JSdisplay{\begin{aligned}[c]
\operatorname{tr}_d\!\bigl(\Phi(F)(t)\bigr)
&=\int_0^1\operatorname{tr}_6\!\bigl(F(v)\bigr)\,d\kappa_t(v),\\
d\,\kappa_t(\{v\})&\in\mathbb Z\qquad(v\in[0,1]).
\end{aligned}}
The weights are the dimensions of the summands divided by \(d\). Evaluation on central functions shows that \(t\mapsto\kappa_t\) is weakly continuous. Every target trace \(\sigma\) is the integral of the normalized fibre traces against a probability measure \(\beta\) on \([0,1]\). This also follows from Section~\hyperlink{j9}{3.2} applied to \(F-\operatorname{tr}_d(F)1_d\) for self-adjoint \(F\). The trace condition on central source functions gives

\JSdisplay{\int_0^1\kappa_t\,d\beta(t)=\lambda .}
Choose \(M=\lceil\log_2 d\rceil\) and \(N=d2^M\). Whenever \(\kappa_t(E_M^c)>0\), this mass is at least \(1/d\). Consequently,

\JSdisplay{\beta\bigl(\{t:\kappa_t(E_M^c)>0\}\bigr)
\le d\,\lambda(E_M^c)\le\tfrac12 .}
In each remaining fibre the mean of \(g\) is the average of \(d\) numbers in \(\tfrac12(\alpha+2^{-M}\mathbb Z)\), counted with multiplicity. There,

\JSdisplay{\begin{aligned}[c]
\left\lvert \operatorname{tr}_d\!\bigl(\Phi(H)(t)\bigr)\right\rvert 
&\ge \frac{\operatorname{dist}(N\alpha,\mathbb Z)}{2N}\\
&\ge\frac{1}{8N^2}\ge\frac{1}{32d^4}.
\end{aligned}}
If \(b\) is the nearest integer to \(N\sqrt2\), then \(\left\lvert 2N^2-b^2\right\rvert \ge1\) and \(N\sqrt2+b\le4N\), giving the second inequality. For the last it suffices that \(2^M\le2d\). The normalized matrix trace has norm one and vanishes on every sum of matrix commutators. This proves the theorem.
\end{proof}

\runinheading{Consequence for the prescribed element.} Fix a trace-preserving embedding \(\iota:Z_{2,3}\hookrightarrow\mathcal Z\) as in \cite{rordam} and set \(h=\iota(H)\). In every unital dimension-drop subalgebra of \(\mathcal Z\) that contains \(\iota(Z_{2,3})\), the bound applies to \(h\). For an increasing sequence of such blocks \(B_k\) of matrix sizes \(d_k\), every equality \(h=[x,y]\) in \(\mathcal Z\) would thus imply, for all \(x_k,y_k\in B_k\),

\JSdisplay{\begin{aligned}[c]
&2\bigl(\left\lVert y\right\rVert \,\left\lVert x-x_k\right\rVert +\left\lVert x_k\right\rVert \,\left\lVert y-y_k\right\rVert \bigr)\\
&\quad{}\ge\ \frac{1}{32d_k^4}.
\end{aligned}}
This follows by subtracting \([x_k,y_k]\).

\hypertarget{j16}{}
\topic{Consequences of a single factorization for both factors}
Let \(H\) be the element of Section~\hyperlink{j12}{3.4}, take a trace-preserving \(\iota:Z_{2,3}\hookrightarrow\mathcal Z\) and put \(h=\iota(H)\). Set \(D=\iota(Z_{2,3})\). For every representation \(h=[x,y]\) in \(\mathcal Z\),

\JSdisplay{\operatorname{dist}(x,D)\,\operatorname{dist}(y,D)\ \ge\ \tfrac14 .}
If \(D\subseteq B\subseteq\mathcal Z\) is another unital dimension-drop block of matrix size \(d\), then

\JSdisplay{\begin{aligned}[c]
h&=[x,y]\quad\Longrightarrow\\
\operatorname{dist}(x,B)\operatorname{dist}(y,B)
&\ge \frac{1}{64d^4},\\
h&=\Gamma(z)\quad\Longrightarrow\\
\operatorname{dist}(z,B)&\ge \frac{1}{\sqrt{32}\,d^2}.
\end{aligned}}
Thus \emph{each} factor of a single commutator must lie outside every such block, even when the other factor may be chosen anywhere in \(\mathcal Z\).

\smalltopic{Distance to commutators with one factor in the building block}
For a unital inclusion \(B=Z_{p,q}\subseteq A\) and \(k=k^*\in B\) put

\JSdisplay{\begin{gathered}[c]
m_B(k)=\max_t\left\lvert \operatorname{tr}_{pq}(k(t))\right\rvert ,\\
\mathcal C=\operatorname{span}\{[b,a]:b\in B,\ a\in A\}.
\end{gathered}}
In fact,

\JSdisplay{\operatorname{dist}(k,\mathcal C)=m_B(k).}
By Arveson’s extension theorem \cite[Theorem~8.3]{paulsen-qit}, each fibre evaluation has a unital completely positive extension \(\Theta_t:A\to M_{pq}\). Its restriction to \(B\) is a homomorphism, so \(B\) lies in its multiplicative domain, and the state \(\varphi_t=\operatorname{tr}_{pq}\Theta_t\) satisfies \(\varphi_t([b,a])=0\). This gives the lower bound. Section~\hyperlink{j9}{3.2} gives the upper bound already with a self-commutator in \(B\).

If \(k=[x,y]\) and \(a,b\in B\), it follows that

\JSdisplay{\begin{gathered}[c]
\varphi_t(k)=\varphi_t([x-a,y-b]),\\
m_B(k)\le2\,\operatorname{dist}(x,B)\operatorname{dist}(y,B).
\end{gathered}}
For \(k=\Gamma(z)\) use the same approximating factor and its adjoint. The inequality \(\left\lVert \Gamma(z-a)\right\rVert \le\left\lVert z-a\right\rVert ^2\) gives \(m_B(k)\le\operatorname{dist}(z,B)^2\). Likewise every exact decomposition \(k=\sum_j\Gamma(z_j)\) satisfies \(m_B(k)\le\sum_j\operatorname{dist}(z_j,B)^2\).

At the initial stage \(m_D(h)=1/2\) since \(H(0)=-1_6/2\) and \(\left\lVert h\right\rVert =1/2\). At every later stage \(m_B(h)\ge1/(32d^4)\) by Section~\hyperlink{j12}{3.4}. This proves all three assertions.

\smalltopic{A necessary condition in the tracial GNS representation}
Write \(M=\pi_\tau(\mathcal Z)''\) and identify \(\mathcal Z\) with its faithful image. If \(h=[x,y]\) in \(M\), then \emph{neither} of the finite von Neumann algebras

\JSdisplay{N_x=W^*(D,x),\qquad N_y=W^*(D,y)}
has a nonzero type I direct summand.

\begin{proof}
 For \(N=N_x\) the trace-preserving conditional expectation \(E_N:M\to N\) gives \(h=[x,E_N(y)]\) by the bimodule property \cite[Theorem~9.1.2]{anantharaman-popa}. In particular the centre-valued trace of \(h\) vanishes in \(N\). Similarly, for \(N_y\) we have \(h=[E_{N_y}(x),y]\).

Suppose that a nonzero central part of \(N\) has type I. Since \(N\) is finite with separable predual, this part decomposes over its centre into finite matrix fibres. In almost every fibre, restriction to the separable \(D\) is a unital finite-dimensional representation. Its normalized trace on \(h\) is therefore a rationally weighted mean of the source fibre trace \(g\). For the source coordinate \(T=\iota(t\mapsto t1_6)\) put

\JSdisplay{E=\bigl\{t:g(t)\in(\sqrt2-1)/2+\mathbb Q\bigr\}.}
We have \(\lambda(E)=1\) by Section~\hyperlink{j12}{3.4}. Thus \(1_E(T)=1\) in \(M\) since the faithful normal trace of \(1_{E^c}(T)\) is zero. Borel functional calculus in the direct integral shows that almost everywhere all source evaluations in each matrix fibre belong to \(E\). The rational mean remains in \((\sqrt2-1)/2+\mathbb Q\) and is nonzero, contradicting the vanishing of the centre-valued trace.
\end{proof}

\subsection{Rank bounds in the building block}
\hypertarget{j5}{}
\phantomsection\label{ex5}
For a $C^*$-algebra $E$, write $\Delta_m^E$ for the simultaneous error in the two product equations with $m$ common factors.

For \(h=h^*\in E\) and \(v_1,\dots,v_m\in E\) set

\JSdisplay{\begin{aligned}[c]
\eta&=\left\lVert h_+-\sum_{j=1}^{m}v_jv_j^*\right\rVert,\\
\varepsilon&=\left\lVert h_--\sum_{j=1}^{m}v_j^*v_j\right\rVert .
\end{aligned}}
\JSdisplay{\Delta_m^E(h)=\inf_{v_1,\ldots,v_m}\max(\eta,\varepsilon).}
\begin{theorem}\leavevmode\label{r5x3}\hypertarget{r5x3}{}\ignorespaces
For every \(k\ge2\) there are a prime dimension-drop block \(D\subset\mathcal Z\) and a uniformly distributed \(h=[z,z^*]\in D\) with \(z^{k+1}=0\). In \(D\) the minimum number of common summands for \(h_+\) and \(h_-\) is precisely \(k\). Moreover,

\JSdisplay{\Delta_{k-1}^{D}(h)=\frac{1}{2k^2},\qquad
\Delta_1^{\mathcal Z}(h)=0 .}
\end{theorem}

\begin{corollary}\leavevmode\label{r5x5}\hypertarget{r5x5}{}\ignorespaces
For \(k=3\) the element is a self-commutator already in its matrix cone. Three common summands are necessary there. The smallest simultaneous norm error for two summands is \(1/18\).
\end{corollary}

The lower bound comes from endpoint evaluation in \(D\).

\runinheading{Construction.} Write \(n=k+1\), \(N=\operatorname{lcm}(2,n)\) and

\JSdisplay{\begin{aligned}[c]
&B=C_0((0,1],M_N)\ \hookrightarrow\
D\\
&\quad{}=Z_{N+1,N}\ \hookrightarrow\ \mathcal Z .
\end{aligned}}
The first map takes \(F(t)\) to \(1_{N+1}\otimes F(t)\) with \(F(0)=0\). The second embedding induces the Lebesgue tracial distribution \cite{rordam}. Amplify matrices of sizes \(2\) and \(n\) in \(M_N\) by identical copies. Put

\JSdisplay{\begin{gathered}[c]
c=\frac1{2k},\qquad r=\frac{k}{k+1},\\
\alpha=\frac{1}{(k+1)^2}.
\end{gathered}}
On \([0,r]\) let \(d\) be the polygonal path through the values

\JSdisplay{\begin{aligned}[c]
d(0)&=d(r)=0,\\
d(\alpha)&=d(r-\alpha)=c,\\
d(r/2)&=1/2.
\end{aligned}}
On \([0,1]\) take \(u\) piecewise affine with

\JSdisplay{\begin{gathered}[c]
u(0)=u(1/2)=0,\\
u(1/4)=-c,\qquad u(1)=c.
\end{gathered}}
With \(s=(t-r)/(1-r)\) on the right branch, the matrix function before amplification is

\JSdisplay{\begin{aligned}[c]
&H(t)\\
&\quad{}=
\begin{cases}
d(t)\operatorname{diag}(1,-1),&0\le t\le r,\\
u(s)\operatorname{diag}(1_k,-k),&r\le t\le1 .
\end{cases}
\end{aligned}}
Here \(\operatorname{diag}(1_k,-k)\) denotes the block with \(k\) entries equal to \(1\) and one equal to \(-k\). For the image \(h\) of \(H\) the exact factorization follows from

\JSdisplay{\begin{aligned}[c]
S_n&=\sum_{j=1}^{k}\sqrt j\,e_{j,j+1},\\
[S_n,S_n^*]&=\operatorname{diag}(1_k,-k).
\end{aligned}}
Take \(Z=\sqrt d\,e_{12}\) on the left and \(Z=\sqrt{u_+}\,S_n+\sqrt{u_-}\,S_n^*\) on the right. Then \(H=[Z,Z^*]\), \(Z^n=0\) and \(\left\lVert Z\right\rVert ^2=1/2\). For the exact decomposition with \(k\) summands take \(\sqrt{u_+}\,e_{j,n}+\sqrt{u_-}\,e_{n,j}\) on the right for \(1\le j\le k\). On the left \(\sqrt d\,e_{12}\) suffices as the first summand. All these functions are continuous at \(r\).

\smalltopic{Verification of the uniform distribution}
For uniformly distributed \(s\), the variable \(u(s)\) is uniform on \([-c,c]\). The right fibre has \(k\) eigenvalues equal to \(u\) and one equal to \(-ku\). Its conditional density is \((k^2+1)/(k+1)\) on \(\left\lvert v\right\rvert <c\) and \(1/(k+1)\) on \(c<\left\lvert v\right\rvert <1/2\). The right time fraction is \(1/(k+1)\). The left branch spends time \(2\alpha\) in the inner interval of absolute values. Its density there is \(\alpha/c=2k/(k+1)^2\) and its outer density is \((r-2\alpha)/(1-2c)\). On both intervals this gives

\JSdisplay{\begin{aligned}[c]
\frac{2k}{(k+1)^2}+\frac{k^2+1}{(k+1)^2}&=1,\\
\frac{r-2\alpha}{1-2c}+\frac{1}{(k+1)^2}&=1 .
\end{aligned}}
The slopes are nonzero on every subinterval.

\runinheading{Lower bound.} In the right endpoint fibre, with \(\ell=N/n\),

\JSdisplay{\begin{aligned}[c]
H(1)_+&=cP,\qquad &H(1)_-&=kcQ,\\
\operatorname{rank}P&=k\ell, &\operatorname{rank}Q&=\ell .
\end{aligned}}
Given \(m=k-1\) arbitrary matrices \(x_j\) in this fibre, there is a unit vector

\JSdisplay{\xi\in P\mathbb C^N,\qquad \xi\perp\sum_{j=1}^m x_jQ\mathbb C^N .}
Compressing the second error equation to \(1-Q\) gives \(\left\lVert x_j(1-Q)\right\rVert ^2\le\varepsilon\). Since \(Qx_j^*\xi=0\), the first error equation implies

\JSdisplay{c\le\eta+\sum_{j=1}^{m}\left\lVert x_j^*\xi\right\rVert ^2
\le\eta+m\varepsilon .}
Evaluation \(D\to M_N\) is contractive, so \(\max(\eta,\varepsilon)\ge c/k\) throughout the building block.

\smalltopic{A tuple attaining the bound}
For \(1\le j\le k-1\) set

\JSdisplay{R_j=\sqrt{1+1/k}\,e_{j,n}+k^{-1/2}e_{k,j}.}
The diagonal identities are

\JSdisplay{\begin{gathered}[c]
\begin{aligned}[c]
&\sum_j R_jR_j^*\\
&\quad{}=\operatorname{diag}\bigl((1+1/k)1_{k-1},\,1-1/k,\,0\bigr),
\end{aligned}\\
\begin{aligned}[c]
&\sum_j R_j^*R_j\\
&\quad{}=\operatorname{diag}\bigl(k^{-1}1_{k-1},\,0,\,k-1/k\bigr).
\end{aligned}
\end{gathered}}
Both deviations from the positive and negative parts of \(\operatorname{diag}(1_k,-k)\) have norm \(1/k\). Take \(\sqrt{u_+}\,R_j+\sqrt{u_-}\,R_j^*\) on the right and the exact one-term solution on the left. The larger error on \([0,1]\) equals \(c/k=1/(2k^2)\). Section~\hyperlink{j3}{3.6} gives \(\Delta_1^{\mathcal Z}(h)=0\).

\runinheading{Nilpotency index of a self-commutator factor in \(D\).} The value \(k+1\) is also optimal for representations \(h=[z,z^*]\) with nilpotent \(z\in D\). At the endpoint, \(Y=z(1)\) satisfies \([Y,Y^*]\le c1\). If \(Y^s=0\), let \(P_j\) be the orthogonal projection onto \(F_j=\ker Y^j\) and put \(F_0=\{0\}\). Since \(YF_j\subseteq F_{j-1}\), induction gives

\JSdisplay{\begin{gathered}[c]
\left\lVert YP_j\right\rVert ^2\le (j-1)c,\\
\left\lVert Y^*P_j\right\rVert ^2\le jc .
\end{gathered}}
For the first step at each level, test \(Y\xi\) against unit vectors in \(F_{j-1}\). The second step follows from \(\left\lVert Y^*\xi\right\rVert ^2\le\left\lVert Y\xi\right\rVert ^2+c\left\lVert \xi\right\rVert ^2\). At \(F_s=\mathbb C^N\) the negative endpoint peak gives \(kc=\left\lVert H(1)_-\right\rVert \le\left\lVert Y\right\rVert ^2\le(s-1)c\). Hence \(s\ge k+1\).

\subsection{Dense families with prescribed nilpotency index and distinct norm minima}
\hypertarget{j1}{}
\phantomsection\label{ex1}
\topic{Construction of the factors}
\begin{theorem*}
 There is an explicit family of such elements \(h_r\), \(2/5<r<1\), and elements \(z_r\in\mathcal Z\) satisfying

\JSdisplay{\begin{aligned}[c]
h_r&=[z_r,z_r^*],\qquad z_r^3=0,\\
\left\lVert z_r\right\rVert ^2&=\left\lVert h_r\right\rVert =\tfrac12 .
\end{aligned}}
For all but countably many \(r\), in the whole algebra \(\mathcal Z\),

\JSdisplay{\begin{gathered}[c]
[x,y]=h_r\quad\Longrightarrow\\
x^2\ne0\ \text{ and }\ y^2\ne0.
\end{gathered}}
Elements with minimum nilpotency index three are norm-dense among the uniformly distributed \(h\). Self-commutators with a square-zero factor are also norm-dense there.
\end{theorem*}

Fix a unital trace-preserving embedding as in \cite[Theorem~2.1]{rordam},

\JSdisplay{L=M_2\otimes1_3,\qquad R=1_2\otimes M_3,}
\JSdisplay{D=\left\{\begin{gathered}
F\in C([0,1],M_6)\,\bigm\vert\\
\begin{aligned}[c]F(0)&\in L\\ F(1)&\in R\end{aligned}
\end{gathered}\right\}.}
\JSdisplay{\begin{aligned}[c]
\iota&:D\hookrightarrow\mathcal Z,\\
\tau\bigl(\iota(F)\bigr)&=\int_0^1\operatorname{tr}_6\bigl(F(t)\bigr)\,dt .
\end{aligned}}
Put \(c=1/4\) and \(a_r=(2+r)/6\). Let \(d_r\) on \([0,r]\) and \(u\) on \([0,1]\) be the piecewise affine interpolants of the following values,

\JSdisplay{\begin{gathered}[c]
d_r(0)=2c,\\
d_r(a_r)=c,\qquad d_r(r)=0,
\end{gathered}}
\JSdisplay{\begin{gathered}[c]
u(0)=0,\quad u(\tfrac14)=-c,\\
u(\tfrac12)=0,\quad u(1)=c .
\end{gathered}}
With the matrix units of the respective algebras put

\JSdisplay{V_2=e_{12},\qquad V_3=e_{12}+\sqrt2\,e_{23}.}
\JSdisplay{\begin{aligned}[c]
[V_2,V_2^*]&=\operatorname{diag}(1,-1)=D_2,\\
[V_3,V_3^*]&=\operatorname{diag}(1,1,-2)=D_3.
\end{aligned}}
For \(t\ge r\) let \(s=(t-r)/(1-r)\). Write \(u_+=\max(u,0)\) and \(u_-=\max(-u,0)\). Put

\JSdisplay{B(s)=\sqrt{u_+(s)}\,V_3+\sqrt{u_-(s)}\,V_3^* .}
The required factor is \(z_r=\iota(Z_r)\), where

\JSdisplay{Z_r(t)=
\begin{cases}
\sqrt{d_r(t)}\,V_2\otimes1_3, & t\le r,\\
1_2\otimes B(s), & t\ge r .
\end{cases}}
Both branches vanish at \(r\) and satisfy the endpoint conditions of \(D\). Since \(u_+u_-=0\) and \(V_3^3=0\), we have \(Z_r^3=0\). Direct multiplication gives \(h_r=\iota(H_r)\) with

\JSdisplay{H_r(t)=
\begin{cases}
d_r(t)\,D_2\otimes1_3,&t\le r,\\
u(s)\,1_2\otimes D_3,&t\ge r .
\end{cases}}
The squared norm on each branch is \(2c=1/2\). This is optimal since \(-\left\lVert z\right\rVert ^2 1\le[z,z^*]\le\left\lVert z\right\rVert ^2 1\).

\runinheading{Tracial distribution.} For uniformly distributed \(s\in[0,1]\), the variable \(u(s)\) is uniform on \([-c,c]\). The normalized trace of the right branch averages the three values \(u,u,-2u\). Its conditional density is therefore \(5/3\) on \(\left\lvert v\right\rvert <c\) and \(1/3\) on \(c<\left\lvert v\right\rvert <2c\). On the left branch \(d_r\) crosses the two subintervals in times \(r-a_r\) and \(a_r\). The total densities on the inner and outer intervals respectively are

\JSdisplay{\begin{aligned}[c]
2(r-a_r)+\tfrac53(1-r)&=1,\\
2a_r+\tfrac13(1-r)&=1 .
\end{aligned}}
All branches have nonzero slope. In particular there are no atoms at the division points.

\hypertarget{j2}{}
\topic{Excluding a square-zero factor}
\begin{lemma}\leavevmode\label{r2x0}\hypertarget{r2x0}{}\ignorespaces
Let \(T=T^*=[X,Y]\) in \(B(\mathcal H)\), with \(X^2=0\). For each \(\lambda\ne0\),

\JSdisplay{\begin{gathered}[c]
\ker(T-\lambda)\ne0
\quad\Longleftrightarrow\\
\ker(T+\lambda)\ne0 .
\end{gathered}}
\end{lemma}

\begin{proof}
 Taking adjoints in \(XT+TX=[X^2,Y]=0\) gives \(X^*T+TX^*=0\). For \(T\xi=\lambda\xi\) the elements \(X\xi\) and \(X^*\xi\) lie in \(\ker(T+\lambda)\). If both vanish, then

\JSdisplay{\lambda\left\lVert \xi\right\rVert ^2
=\langle Y\xi,X^*\xi\rangle-\langle YX\xi,\xi\rangle=0 .}
Interchanging \(\lambda\) and \(-\lambda\) proves the converse. For \(Y^2=0\) apply the lemma to \(-T=[Y,X]\).
\end{proof}

\runinheading{Application in \(\mathcal Z\).} On \(\iota(D)\) choose the vector state of the first coordinate in the \(M_3\) fibre at \(t=1\) and extend it to a state on \(\mathcal Z\). Fix its separable cyclic GNS representation \((\pi,\mathcal H,\xi)\) for all \(r\). Put

\JSdisplay{q=\iota\bigl(t\mapsto t1_6\bigr),\qquad
S=\sigma_{\mathrm p}\bigl(\pi(q)\bigr).}
The set \(S\) is countable. At the right endpoint \(H_r(1)=c\,1_2\otimes D_3\), so \(\pi(h_r)\xi=c\xi\). The value \(-c\), in contrast, is a fibre eigenvalue at precisely the three points

\JSdisplay{E_r=\left\{\frac{2+r}{6},\frac{1+3r}{4},\frac{3+r}{4}\right\}}
Each point depends injectively on \(r\), so \(E_r\cap S\) is empty for all but countably many \(r\).

For such \(r\) put \(m_r(t)=\operatorname{dist}\bigl(-c,\sigma(H_r(t))\bigr)\). Then

\JSdisplay{\begin{gathered}[c]
m_r^{-1}(0)=E_r,\\
m_r(q)^2\le(h_r+c1)^2 .
\end{gathered}}
The spectral projection of \(\pi(q)\) for the finite set \(E_r\) vanishes. The inequality gives \(\ker(\pi(h_r)+c)=0\). For every factorization of \(h_r\) in \(\mathcal Z\) the lemma rules out both \(x^2=0\) and \(y^2=0\).

\hypertarget{j3}{}
\phantomsection\label{ex3}
\topic{Density and the given element}
A model of index two is \(w=\iota(W)\) with

\JSdisplay{\begin{gathered}[c]
W(t)=\sqrt{\min(t,1-t)}\,V_2\otimes1_3,\\
k=[w,w^*].
\end{gathered}}
Here \(w^2=0\) and the fibre eigenvalues of \(k\) are \(\pm\min(t,1-t)\) with equal multiplicities. Thus \(k\) is uniformly distributed. For each uniformly distributed \(h\), the assignment \(f\mapsto f(h)\) defines a unital embedding of \(C(I)\) into \(\mathcal Z\). Applying uniqueness for trace-preserving interval embeddings to \(C([0,1])=Z_{1,1}\) gives, for each admissible \(r\) \cite[Theorem~2.1(ii)]{rordam},

\JSdisplay{\begin{aligned}[c]
\inf_{v\in\mathcal U(\mathcal Z)}\left\lVert h-vkv^*\right\rVert &=0,\\
\inf_{v\in\mathcal U(\mathcal Z)}\left\lVert h-vh_rv^*\right\rVert &=0 .
\end{aligned}}
Taking \(r\) outside the countable exceptional set proves both density assertions. For this choice of \(h_r\) no sequence \(v_nwv_n^*\) whose self-commutators converge to \(h_r\) can have a norm-convergent subsequence. Its limit would be a square-zero factor.

\runinheading{Density even within \(C^*(1,h)\).} For each uniformly distributed \(h\) and each \(0<\delta<1\) there is a uniformly distributed \(k_\delta\in C^*(1,h)\) with \(\left\lVert h-k_\delta\right\rVert \le\delta\) for which no self-commutator factor has square zero.

\begin{proof}
 Put \(a=h+\tfrac12 1\). Extend evaluation at \(1\) on \(C^*(1,a)\) to a state on \(\mathcal Z\) with GNS representation \((\rho,\mathcal K,\eta)\). Then \(\rho(a)\eta=\eta\). Choose \(0<b<\delta\) outside the countable point spectrum of \(\rho(a)\). Let \(g\) be the piecewise affine function on \([0,1]\) with

\JSdisplay{\begin{gathered}[c]
g(0)=\delta,\qquad g(b)=0,\\
g(\delta)=\delta,\qquad g(1)=1 .
\end{gathered}}
The two inverse branches over \([0,\delta]\) have absolute slopes \(b/\delta\) and \((\delta-b)/\delta\). On \([\delta,1]\), \(g\) is the identity. Thus \(g\) preserves Lebesgue measure and \(\left\lVert g-\mathrm{id}\right\rVert _\infty\le\delta\). For \(k_\delta=g(a)-\tfrac12 1\), the number \(+1/2\) is an eigenvalue of \(\rho(k_\delta)\). By \(g^{-1}(0)=\{b\}\), \(-1/2\) is not an eigenvalue. The lemma again applies.
\end{proof}

\hypertarget{j74}{}
\topic{Explicit commutator pairs for the interval family}
\runinheading{The pair.} Use the element \(h_r=\iota(H_r)\) of Section~\hyperlink{j1}{3.6} for \(2/5<r<1\). The left branch is \(H_r=fD_2\) with \(f=d_r\) and the right branch is \(H_r=fD_3\) with \(f=u\) in the parametrization there. Insert the tensor factors of the two endpoint fibres as in Section~\hyperlink{j1}{3.6}. Let \(S_j\) be the cyclic shift \(e_i\mapsto e_{i+1}\), with indices read cyclically, and let

\JSdisplay{\begin{aligned}[c]
C_2&=\operatorname{diag}(1/2,-1/2),\\
C_3&=\operatorname{diag}(1,0,-1).
\end{aligned}}
Then \(C_j-S_j^*C_jS_j=D_j\) for \(D_2=\operatorname{diag}(1,-1)\) and \(D_3=\operatorname{diag}(1,1,-2)\). Write \(d_j=\left\lVert D_j\right\rVert\), \(R=1/2\) and \(m=d_j\left\lvert f\right\rvert /R\). For \(m>0\) set

\JSdisplay{P=\sqrt m\, S_j,\qquad
Q=\frac{f}{\sqrt m}\,S_j^*C_j .}
At \(m=0\) define both factors to be zero. Since \(\left\lVert C_j\right\rVert =d_j/2\), pointwise,

\JSdisplay{\begin{gathered}[c]
[P,Q]=fD_j,\qquad \left\lVert P\right\rVert =\sqrt m,\\
\left\lVert Q\right\rVert =(R/2)\sqrt m .
\end{gathered}}
The factors are continuous, vanish at the junction and satisfy the endpoint conditions of \(Z_{2,3}\). Since \(D_j\) is invertible, continuous cutoffs of \(\left\lvert H_r\right\rvert\) near zero approximate both factors in norm on either side. Their images lie in \(\operatorname{her}_{\mathcal Z}(\left\lvert h_r\right\rvert )\). At a fibre with \(\left\lVert H_r(t)\right\rVert =R\) we have \(m=1\), so the global norm product is \emph{exactly} \(1/4\). For this pair one also obtains

\JSdisplay{\left\lVert PQ+QP\right\rVert =\tfrac14 .}
The anticommutator vanishes on the left. On the right it equals \(u\operatorname{diag}(1,-1,0)\) with the multiplicity of the right endpoint fibre.

\runinheading{Exclusion and density.} Outside the countable exceptional set of Section~\hyperlink{j2}{3.6} there is no square-zero self-commutator factor for \(h_r\) in \(\mathcal Z\). By \hyperlink{r73x0}{Theorem~2.9} this excludes \(XY+YX=0\) in every exact representation. By Section~\hyperlink{j3}{3.6} the unitary orbit of such an \(h_r\) is norm-dense among the uniformly distributed elements, using approximate unitary equivalence of the corresponding trace-preserving interval embeddings \cite[Theorem~2.1(ii)]{rordam}. Both properties pass to unitary conjugates. For every such example \hyperlink{r73x0}{Theorem~2.9} therefore implies that neither factor in a bounded sequence of exact pairs whose anticommutators tend to zero can have a norm-convergent subsequence.

\hypertarget{j86}{}
\phantomsection\label{ex86}
\topic{Two attained minima and an unattained infimum for the same element}
\begin{theorem}\leavevmode\label{r86x0}\hypertarget{r86x0}{}\ignorespaces
The following family is norm-dense among elements of \(\mathcal Z\) uniformly distributed on \([-1/2,1/2]\). For each of its elements \(k\) the first two minima are attained in \(E_k=\operatorname{her}(\left\lvert k\right\rvert )\),

\JSdisplay{\begin{gathered}[c]
\min_{\Gamma(z)=k}\left\lVert z\right\rVert ^2=1/2,\\
\min_{[X,Y]=k}\left\lVert X\right\rVert \left\lVert Y\right\rVert =1/4 .
\end{gathered}}
The first factor \(z\) can even be chosen with \(z^3=0\). At the same time, for self-adjoint factors in the entire algebra \(\mathcal Z\),

\JSdisplay{\begin{gathered}[c]
k=\mathrm i[A,B]\quad\Longrightarrow\quad
\left\lVert A\right\rVert \left\lVert B\right\rVert >1/4,\\
\inf_{\substack{A,B\in(E_k)_{\mathrm{sa}}\\\mathrm i[A,B]=k}}
       \left\lVert A\right\rVert \left\lVert B\right\rVert =1/4 .
\end{gathered}}
\end{theorem}

\runinheading{The example.} Fix a trace-preserving unital embedding \(\iota:Z_{2,3}\to\mathcal Z\). Use \(2/5<r<1\), \(c=1/4\) and the matrices of Section~\hyperlink{j1}{3.6}. The two branches of \(H_r\) are \(d_rD_2\) and \(uD_3\), with

\JSdisplay{\begin{gathered}[c]
D_2=\operatorname{diag}(1,-1),\\
D_3=\operatorname{diag}(1,1,-2)
\end{gathered}}
in the respective tensor factors. Fold the left branch by

\JSdisplay{\phi_r(t)=
\begin{cases}
\left\lvert 2t-r\right\rvert ,&0\le t\le r,\\
t,&r\le t\le1 .
\end{cases}}
Put \(\widehat H_r=H_r\circ\phi_r\) and \(k_r=\iota(\widehat H_r)\). The inverse branches over \([0,r]\) both have absolute slope \(1/2\), so the tracial distribution remains uniform. Apply the same folding to the explicit factors \(Z_r\) of Section~\hyperlink{j1}{3.6} and to the ordinary pair of Section~\hyperlink{j74}{3.6}. All these matrix functions vanish at \(r\), so the folded functions satisfy the endpoint condition at \(0\). At \(1\) the original endpoint condition holds. Since \(\phi_r\) is surjective, the norms are preserved. As in Section~\hyperlink{j74}{3.6}, cutting off at small values of \(\left\lvert \widehat H_r\right\rvert\) shows that the factors belong to its hereditary subalgebra. This gives both minima.

\runinheading{The two endpoint eigenvalues.} On \(\iota(Z_{2,3})\) choose the vector state of the third coordinate in the right \(M_3\) fibre. Fix a state extension to \(\mathcal Z\) with separable GNS representation \((\pi,\mathcal H,\xi)\). Write \(q=\pi(\iota(t\mapsto t1_6))\). At the right endpoint \(u(1)=c\), so

\JSdisplay{\pi(k_r)\xi=-\tfrac12\xi .}
The positive value \(1/2\) occurs at exactly the following two fibre points,

\JSdisplay{F_r=\left\{\frac r2,\frac{1+3r}{4}\right\}.}
On the left \(d_r\) takes the value \(2c\) only at the original coordinate zero. On the right \(-2u=2c\) precisely at the normalized parameter \(1/4\). Each point in \(F_r\) depends injectively on \(r\). Since the point spectrum of \(q\) is countable, \(1_{F_r}(q)=0\) for all but countably many \(r\). For the continuous function \(b_r(t)=\operatorname{dist}(1/2,\sigma(\widehat H_r(t)))\) we have

\JSdisplay{b_r(q)^2\le\bigl(\pi(k_r)-\tfrac12 1\bigr)^2 .}
The positive endpoint eigenspace is therefore zero. By \hyperlink{r84x1}{Theorem~2.5} the self-adjoint minimum cannot be attained. The infimum follows from Section~\hyperlink{j80}{2.1}. This distinction holds for all unitary conjugates. By uniqueness of trace-preserving interval embeddings the orbit of any one such \(k_r\) is norm-dense among the uniformly distributed elements \cite[Theorem~2.1(ii)]{rordam}.

\runinheading{Value in the source block.} For \(\widehat H_r\) in the block \(Z_{2,3}\) the self-adjoint problem likewise admits an exact calculation,

\JSdisplay{\min_{\substack{A,B\in(Z_{2,3})_{\mathrm{sa}}\\
                 \mathrm i[A,B]=\widehat H_r}}
          \left\lVert A\right\rVert \left\lVert B\right\rVert =\frac38 .}
The extreme values at the right endpoint are \(c\) and \(-2c\). By \hyperlink{r85x0}{Theorem~2.6} the lower bound is \(2c-c/2=3/8\). For the upper bound put \(Z=Z_r\circ\phi_r\) and take \(A=(Z+Z^*)/\sqrt2\) and \(B=(Z^*-Z)/(\mathrm i\sqrt2)\). The squared norms of both factors equal \((d_r\circ\phi_r)/2\le1/4\) on the left and \(3\left\lvert u\right\rvert /2\le3/8\) on the right. Indeed the Hermitian matrix \(V_3+V_3^*\) associated with \(V_3=e_{12}+\sqrt2 e_{23}\) has eigenvalues \(0,\pm\sqrt3\). The same holds for \(\mathrm i(V_3-V_3^*)\) by diagonal unitary conjugation. Both factors attain the bound at \(t=1\).

In every ordinary minimizing pair for the \(k_r\) selected above, neither factor can be self-adjoint, even after multiplication by a phase. Indeed \(k_r=[X,Y]=k_r^*\) with \(X=X^*\) gives \(k_r=\mathrm i[X,\operatorname{Im}Y]\) and \(\left\lVert \operatorname{Im}Y\right\rVert \le\left\lVert Y\right\rVert\). A phase multiplying one factor can be offset by its inverse on the other.

\hypertarget{j87}{}
\topic{Nonattainment for embeddings of the original \(H\)}
Now fix \emph{precisely} the element \(H\in Z_{2,3}\) of Section~\hyperlink{j12}{3.4}. Take any unital trace-preserving embedding \(\iota_0\) and the space \(\mathcal P\) of continuous Lebesgue-measure-preserving self-maps of \([0,1]\) that fix both endpoints, with the supremum metric. Put

\JSdisplay{\iota_\phi(F)=\iota_0(F\circ\phi),\qquad h_\phi=\iota_\phi(H).}
\begin{theorem}\leavevmode\label{r87x2}\hypertarget{r87x2}{}\ignorespaces
On a dense \(G_\delta\) subset of \(\mathcal P\) the infimum \(1/4\) for \(h_\phi=\mathrm i[A,B]\) is unattained by self-adjoint pairs in \(\mathcal Z\). In particular such trace-preserving embeddings occur in every point-norm neighbourhood of \(\iota_0\).
\end{theorem}

\begin{proof}
 Extend a vector state of the left endpoint fibre of \(\iota_0(Z_{2,3})\) to \(\mathcal Z\). Let \((\pi,\mathcal H,\xi)\) be the separable GNS representation and put \(q=\pi(\iota_0(t\mapsto t1_6))\). Since \(\phi(0)=0\) and \(H(0)=-1/2\), for every \(\phi\) we have

\JSdisplay{\pi(h_\phi)\xi=-\tfrac12\xi .}
The two eigenvalue functions of \(H\) are \(x-1/2\) and \(y-1/2\). Let

\JSdisplay{K=\{t:x(t)=1\text{ or }y(t)=1\}.}
The set \(K\) is closed, misses both endpoints and has Lebesgue measure zero because \(x\) and \(y\) are individually uniform. Choose a finite measure \(\mu\) of maximal spectral type for \(q\), for example the sum with weights \(2^{-j}\) of the vector spectral measures of a dense sequence of unit vectors. Then

\JSdisplay{\begin{gathered}[c]
\mu(\phi^{-1}K)=0\\
\Longrightarrow\quad\ker\bigl(\pi(h_\phi)-\tfrac12 1\bigr)=0 .
\end{gathered}}
Indeed the square of the fibrewise distance of \(1/2\) to the spectrum of \(H\), evaluated at \(\phi(q)\), is bounded above by \((\pi(h_\phi)-1/2)^2\). Its kernel is the spectral subspace of \(q\) for \(\phi^{-1}K\).

The function \(\phi\mapsto(\phi_*\mu)(K)\) is upper semicontinuous by weak convergence of the image measures under uniform convergence of \(\phi\) and by closedness of \(K\). Its zero set is a \(G_\delta\). For density fix \(\phi_0\in\mathcal P\). Choose an arbitrarily fine finite partition with boundaries outside \(K\). In normalized coordinates on each cell use the piecewise affine function with vertices

\JSdisplay{(0,0),\; (a,1),\; ((1+a)/2,0),\; (1,1),}
with the same parameter \(1/4<a<1/3\) on all cells. The resulting continuous function \(\psi_a\) preserves Lebesgue measure since the lengths of the three inverse branches add to the cell length. For a fixed interior point \(u\) the possible values in normalized coordinates are

\JSdisplay{\frac ua,\quad 1-\frac{2(u-a)}{1-a},\quad
1-\frac{2(1-u)}{1-a}.}
On each applicable parameter interval the derivative with respect to \(a\) has constant sign and never vanishes. With uniform choice of \(a\) the image of an interior cell point therefore has an absolutely continuous distribution. The cell boundaries stay outside \(K\). Applying Fubini to the fixed measure \((\phi_0)_*\mu\) gives, for almost every \(a\),

\JSdisplay{\mu\bigl((\psi_a\circ\phi_0)^{-1}K\bigr)=0 .}
The distance between \(\psi_a\circ\phi_0\) and \(\phi_0\) is at most the mesh size. This proves density, and \hyperlink{r84x1}{Theorem~2.5} gives nonattainment. The infimum is still \(1/4\) by uniform distribution and Section~\hyperlink{j80}{2.1}.
\end{proof}

\runinheading{The prescribed copy.} By \hyperlink{r87x2}{Theorem~3.14} we may take \(\phi\) arbitrarily close to the identity. Whether the original choice \(\phi=\mathrm{id}\) for the given \(\iota_0\) admits a minimizing pair is open. It is also open whether a single self-commutator factor attains \(1/2\) there.

\subsection{Two prescribed norms in an endpoint fibre}
\hypertarget{j133}{}
\phantomsection\label{ex133}
\topic{Uniformly distributed examples requiring two factors with a prescribed split of squared norms}
\begin{theorem}\leavevmode\label{r133x0}\hypertarget{r133x0}{}\ignorespaces
Let \(0<c<R/2\). Every norm neighbourhood of the fixed \(h\) contains an element \(k\in\mathcal Z\) uniformly distributed on \([-R,R]\) that requires exactly two common factors. The same \(k\) admits every prescription \(c\le t\le R-c\) satisfying

\JSdisplay{\begin{gathered}[c]
k_+=vv^*+ww^*,\quad k_-=v^*v+w^*w,\\
\left\lVert v\right\rVert ^2=t,\qquad \left\lVert w\right\rVert ^2=R-t .
\end{gathered}}
In particular, for each single prescription \(0<t<R\) there are uniformly distributed examples with minimum factor number two arbitrarily close to \(h\).
\end{theorem}

\runinheading{A building-block model.} Use \(D=Z_{2,3}\) and a fixed trace-preserving embedding \(\iota:D\to\mathcal Z\) as in Section~\hyperlink{j1}{3.6}. Choose \(0<r<1\) with \(1-r<6c/(5R)\). On \((0,R)\) put

\JSdisplay{\begin{aligned}[c]
L_r(s)&=1/R-(1-r)\rho(s),\\
\rho(s)&=\frac{2}{3c}1_{(0,c)}(s)
               +\frac{1}{6c}1_{(0,2c)}(s).
\end{aligned}}
We have \(L_r>0\) and \(\int_0^R L_r=r\). Define \(d_r:[0,r]\to[0,R]\) as the decreasing inverse function of \(s\mapsto\int_s^R L_r(y)\,dy\). On \([0,1]\) let \(u_c\) interpolate affinely between the values

\JSdisplay{(0,0),\quad (1/4,-c),\quad (1/2,0),\quad (1,c).}
Write \(D_2=\operatorname{diag}(1,-1)\) and \(D_3=\operatorname{diag}(1,1,-2)\). On the left branch \(0\le s\le r\) and the right branch \(r\le s\le1\) let

\JSdisplay{\begin{aligned}[c]
H_r(s)&=d_r(s)D_2\otimes 1_3 &&(s\le r),\\
H_r(s)&=1_2\otimes u_c(q)D_3 &&(s\ge r),\\
q&=(s-r)/(1-r).
\end{aligned}}
Both branches meet at zero. The conditional tracial distribution on the right is symmetric, since \(u_c\) is uniform on \([-c,c]\). Its absolute value has density \(\rho\). The left branch is also symmetric and contributes \(L_r\) to the unnormalized density of the absolute value. Since \(L_r+(1-r)\rho=1/R\), the full tracial distribution of \(\iota(H_r)\) is uniform on \([-R,R]\).

\runinheading{The two factors.} Put \(\alpha=t/R\) and \(\beta=1-\alpha\). On the left branch take the two multiples of \(e_{12}\otimes 1_3\) with coefficients \(\sqrt{\alpha d_r}\) and \(\sqrt{\beta d_r}\). On the right, for \(j=1,2\), with left tensor factor \(1_2\) and \(U=u_c(q)\), take

\JSdisplay{X_j=\sqrt{U_+}\,e_{j3}+\sqrt{U_-}\,e_{3j}.}
At \(U>0\) the two final products are \(Ue_{11},Ue_{22}\) and both initial products are \(Ue_{33}\). At \(U<0\) the initial and final products interchange. All factors are continuous at the junction and satisfy the endpoint conditions of \(D\). On the right each squared norm is at most \(c\), while \(t\) and \(R-t\) are attained on the left. This realizes all the prescriptions in the theorem.

\runinheading{Excluding a single factor in the whole algebra.} As in Section~\hyperlink{j2}{3.6} extend the first vector state of the right endpoint fibre to a state with separable GNS representation \(\pi\). Let \(S\) be the countable point spectrum of the image coordinate \(s\mapsto s1_6\). For each \(r\), the number \(+c\) is an eigenvalue of \(\pi(\iota(H_r))\). The fibre eigenvalue \(-c\) occurs at precisely the following three parameter values,

\JSdisplay{\begin{gathered}[c]
\frac{R-c}{R}-\frac{1-r}{6},\\
\frac{1+3r}{4},\qquad \frac{3+r}{4}.
\end{gathered}}
The first value is \(\int_c^R L_r(y)\,dy\). On the right \(-c\) is attained precisely at \(U=-c\) and \(U=c/2\), respectively. All three parameter locations depend injectively on \(r\). Outside a countable exceptional set the three points therefore avoid \(S\). As in Section~\hyperlink{j2}{3.6} the continuous function \(s\mapsto\operatorname{dist}(-c,\operatorname{sp}(H_r(s)))\) then shows that \(-c\) is not an eigenvalue in this representation. A single common factor would identify the two eigenspaces unitarily by polar decomposition. The minimum number in \(\mathcal Z\) is therefore exactly two.

The unitary conjugates of such an \(\iota(H_r)\) are dense among the elements uniformly distributed on \([-R,R]\). Apply Rørdam’s Theorem 2.1(ii) \cite{rordam} to the associated embeddings of \(C([-R,R])\) into \(\mathcal Z\) with the same trace. Conjugation preserves both the factor number and the two norms.

\hypertarget{j134}{}
\phantomsection\label{ex134}
\topic{The exact error for unequal prescribed norms in an endpoint fibre}
For \(H=H_r\) of Section~\hyperlink{j133}{3.7} let \(a_D=H_+\), \(b_D=H_-\) and \(m=\min(t,R-t)\) at \(0\le t\le R\). For two factors in \(D\) with squared norms bounded by \(t,R-t\), let \(\Delta_D(t)\) be the infimum of the larger of the two errors

\JSdisplay{\begin{aligned}[c]
\eta&=\left\lVert a_D-xx^*-yy^*\right\rVert ,\\
\delta&=\left\lVert b_D-x^*x-y^*y\right\rVert .
\end{aligned}}
With the additional requirement \(x,y\in\overline{a_D D b_D}\) write \(\Delta_{\mathrm{dir}}(t)\). Both infima are minima and satisfy

\JSdisplay{\begin{aligned}[c]
\Delta_D(t)&=\tfrac12(c-m)_+,\\
\Delta_{\mathrm{dir}}(t)&=(c-m)_+ .
\end{aligned}}
Thus \([c,R-c]\) is precisely the interval of attainable splits \emph{in this building block}. Section~\hyperlink{j133}{3.7} proves existence for these splits in the full Jiang–Su algebra.

\runinheading{Lower bounds.} At the right endpoint we have \(a_D=cP\) and \(b_D=2cQ\) with \(P=e_{11}+e_{22}\) and \(Q=e_{33}\). Let \(y\) be the factor with the larger norm bound, \(\left\lVert x\right\rVert ^2\le m\). Choose a unit vector \(\xi\) in the range of \(P\) perpendicular to the range of \(yQ\). Then \(Qy^*\xi=0\). Compressing the second error equation to \(1-Q\) gives \(\left\lVert y(1-Q)\right\rVert ^2\le\delta\). Consequently,

\JSdisplay{c-\eta\le\left\lVert x^*\xi\right\rVert ^2+\left\lVert y^*\xi\right\rVert ^2\le m+\delta .}
For factors in the indicated corner one even has \(y^*\xi=0\). This gives both lower bounds.

\runinheading{Attainment.} For \(m\ge c\) apply Section~\hyperlink{j133}{3.7}. Assume therefore \(m<c\). On the left use the same two factors with bounds \(m,R-m\). On the right write \(s=\left\lvert U\right\rvert\) and \(d_s=(s-m)_+/2\). For \(U\ge0\) put, in the right matrix factor,

\JSdisplay{\begin{aligned}[c]
x&=\sqrt{\min(s,m)}\,e_{13},\\
y&=\sqrt{s+d_s}\,e_{23}+\sqrt{d_s}\,e_{11}.
\end{aligned}}
For \(U<0\) use the adjoints. Both formulas vanish at \(U=0\). For \(U\ge0\) both product sums are diagonal. At \(s>m\) the entries of the final sum differ from \((s,s,0)\) by \((-d_s,d_s,0)\), and those of the initial sum from \((0,0,2s)\) by \((d_s,0,-d_s)\). At \(s\le m\) the equations are exact. Moreover \(\left\lVert x\right\rVert ^2\le m\) and \(\left\lVert y\right\rVert ^2\le c+(c-m)/2\le R-m\) since \(2c<R\) and \(m<c\). At the endpoint the error is \((c-m)/2\).

For factors in \(\overline{a_D D b_D}\) omit the \(e_{11}\) entry and take \(y=\sqrt{s}\,e_{23}\) on the right, again taking adjoints for \(U<0\). Both maximal errors then equal \(c-m\). Membership in the corner follows by continuous cutoffs of \(\left\lvert H\right\rvert\) near zero, since there the factors vanish with \(\sqrt{\left\lvert U\right\rvert }\) and \(\sqrt{d_r}\), respectively. Interchanging the factors treats the reverse order of the norm bounds.

\clearpage\section{Spectral phases, square-zero factors and unitary partners}\label{th4}
A square-zero factor transports the positive spectral part to the negative one. The phases of this transport give criteria for exact factorization and obstructions for generic embeddings.

\subsection{A single factor between the sign supports and its norm closure}
\hypertarget{j4}{}
\topic{A sufficient condition for a single factor between the sign supports}
Put \(a=h_+\) and \(b=h_-\). For every uniformly distributed \(h\),

\JSdisplay{ab=0,\qquad \tau(a)=\tau(b)=\tfrac18 .}
The comparison theorem of Cuntz–Pedersen and Robert gives a sequence \((v_j)\) in \(\mathcal Z\) for which both series converge in norm \cite[Theorem~1(ii)]{robert},

\JSdisplay{a=\sum_{j=1}^{\infty}v_jv_j^*,\qquad
b=\sum_{j=1}^{\infty}v_j^*v_j .}
In the simple unital algebra \(\mathcal Z\), a lower semicontinuous trace finite on a nonzero positive element is finite on the unit, hence is a multiple of \(\tau\). All other lower semicontinuous traces take the same infinite value on \(a,b\).

\runinheading{One summand.} For every self-adjoint \(h\) in a unital \(C^*\)-algebra the following are equivalent,

\JSdisplay{\begin{aligned}[c]
&h=[x,y]\ \text{ with }x^2=0\\
&\quad\Longleftrightarrow\quad
\exists v:\ vv^*=h_+,\quad v^*v=h_- .
\end{aligned}}
\smalltopic{Proof of the equivalence}
From \(vv^*=h_+\) and \(v^*v=h_-\) we get \(v^2=0\) since \(h_+h_-=0\). For the converse put \(d=x+x^*\). Then

\JSdisplay{\begin{gathered}[c]
dh=-hd,\qquad d^2=xx^*+x^*x,\\
\left\lvert d\right\rvert h=h\left\lvert d\right\rvert  .
\end{gathered}}
At each point \((s,t)\) in the joint spectrum of \((\left\lvert d\right\rvert ,h)\), extend evaluation to a state. The cyclic unit vector \(\eta\) of its representation satisfies \(\left\lvert d\right\rvert \eta=s\eta\) and \(h\eta=t\eta\). Thus

\JSdisplay{\begin{aligned}[c]
\left\lvert t\right\rvert &\le\left\lVert y\right\rVert \bigl(\left\lVert x\eta\right\rVert +\left\lVert x^*\eta\right\rVert \bigr)\\
&\le\sqrt2\,\left\lVert y\right\rVert \,s .
\end{aligned}}
Hence \(\left\lvert h\right\rvert \le\sqrt2\,\left\lVert y\right\rVert \,\left\lvert d\right\rvert\). In the bidual let \(S=\operatorname{sgn}(d)\) with \(\operatorname{sgn}(0)=0\). Odd functional calculus gives \(Sh=-hS\). The estimate yields \(S^2h=h\) and norm convergence

\JSdisplay{h_+^{1/2}\,d\bigl(\left\lvert d\right\rvert +\varepsilon 1\bigr)^{-1}
\longrightarrow v=h_+^{1/2}S .}
Indeed the squared norm error is at most \(\sqrt2\,\left\lVert y\right\rVert \,\varepsilon/4\) since \(s\varepsilon^2/(s+\varepsilon)^2\le\varepsilon/4\). Thus \(v\) belongs to the algebra and satisfies \(vv^*=h_+\) and \(v^*v=h_-\).

\runinheading{Two summands suffice.} If the same two elements \(v_1,v_2\) satisfy both equations, then exactly

\JSdisplay{h=[v_1+v_2^*,\ v_1^*-v_2] .}
Indeed \(v_jv_j^*\le a\), \(v_j^*v_j\le b\) and \(ab=0\) imply \(v_iv_j=0\) for every \(i,j\), so all mixed terms vanish on expansion. For the family of Section~\hyperlink{j1}{3.6} the two summands can be chosen directly. On the left take \(\sqrt{d_r}\,e_{12}\) and zero. On the right, at \(u\ge0\) take \(\sqrt{u}\,e_{13}\) and \(\sqrt{u}\,e_{23}\), and at \(u<0\) take their adjoints with coefficient \(\sqrt{-u}\), in the respective tensor factors.

\hypertarget{j8}{}
\topic{The positive part of a prescribed \(h\)}
\begin{theorem}\leavevmode\label{r8x0}\hypertarget{r8x0}{}\ignorespaces
For each uniformly distributed \(h=h^*\in\mathcal Z\) there exist \(w_j\in\mathcal Z\) with

\JSdisplay{\begin{aligned}[c]
w_j^2&=0,\qquad w_jw_j^*=h_+,\\
\left\lVert w_j^*w_j-h_-\right\rVert &\longrightarrow0,\\
s(w_j^*w_j)&=s(h_-).
\end{aligned}}
Here \(s\) denotes the support projection in the bidual. Each self-commutator \([w_j,w_j^*]\) has the same tracial distribution as \(h\) and positive part exactly \(h_+\).
\end{theorem}

\begin{proof}
 Put \(a=h_+\), \(b=h_-\) and \(D_b=\overline{b\mathcal Z b}\). The uniform distributions of \(h\) and \(-h\) give approximate unitary equivalence by \cite[Theorem~2.1]{rordam}. Positive functional calculus gives the same conclusion for \(a,b\) and the corresponding spectral cuts.

The algebra \(\mathcal Z\) has stable rank one. Thus Cuntz equivalence of \(a,b\) induces Peligrad–Zsidó equivalence of their open support projections \cite[Section~6.2 and Proposition~4.3]{ortega-rordam-thiel}. There is a partial isometry \(V\in\mathcal Z^{**}\) with

\JSdisplay{\begin{gathered}[c]
V^*V=s(b),\qquad VV^*=s(a),\\
c=V^*aV\in D_b,\qquad s(c)=s(b).
\end{gathered}}
This equivalence gives \(a^{1/2}V\in\mathcal Z\). For \(s\ge0\) we have \((c-s)_+=V^*(a-s)_+V\). The corresponding positive cuts of \(c\) and \(b\) are therefore Cuntz equivalent in \(\mathcal Z\) and, by heredity, in \(D_b\). Since \(D_b\) also has stable rank one, classification of positive elements \cite[Introduction and Theorem~1]{robert-santiago} gives unitaries \(u_j\in\widetilde{D_b}\) with \(u_j c u_j^*\to b\). Put

\JSdisplay{w_j=a^{1/2}V u_j^* .}
Now \(w_jw_j^*=a\) and \(w_j^*w_j=u_jcu_j^*\). The supports \(s(a)\) and \(s(b)\) are orthogonal, so \(w_j^2=0\). For \(f(0)=0\) the traces of \(f(w_jw_j^*)\) and \(f(w_j^*w_j)\) agree. Orthogonality of the sign parts and the uniform distribution of \(h\) give the asserted tracial distribution.
\end{proof}

\runinheading{Why scalar averaging of the factors does not give the second equation.} Let \(b_i=w_i^*w_i\) with \(w_iw_i^*=a\). If \(b=\sum_i t_i b_i\), \(t_i>0\) and \(\sum_i t_i=1\), then

\JSdisplay{\begin{aligned}[c]
&\sum_i t_i\,\tau\bigl((b_i-b)^2\bigr)\\
&\quad{}=\tau(a^2)-\tau(b^2)=0 .
\end{aligned}}
Faithfulness of \(\tau\) forces \(b_i=b\) for each summand. A general exact two-term decomposition in \(\mathcal Z\) must therefore also split the positive part differently.

\hypertarget{j24}{}
\topic{Norm closure for a fixed square-zero factor}
Let \(A\) be a \(C^*\)-algebra and take \(x\in A\) with \(x^2=0\) and \(h=h^*\in A\). Put

\JSdisplay{\begin{aligned}[c]
\mathcal R_x&=\{xy-yx:y\in A\},\\
p&=xx^*+x^*x,\qquad
\operatorname{her}(p)=\overline{pAp}.
\end{aligned}}
\begin{theorem}\leavevmode\label{r24x2}\hypertarget{r24x2}{}\ignorespaces
The norm closure satisfies

\JSdisplay{h\in\overline{\mathcal R_x}
\quad\Longleftrightarrow\quad
\begin{cases}
xh+hx=0,\\
h\in\operatorname{her}(p).
\end{cases}}
Under these conditions there exists \(v\in\operatorname{her}(p)\) such that

\JSdisplay{\begin{gathered}[c]
v^2=0,\qquad vv^*=h_+,\quad v^*v=h_-,\\
h=vv^*-v^*v,\qquad \left\lVert v\right\rVert ^2=\left\lVert h\right\rVert .
\end{gathered}}
Thus norm convergence \([x,y_n]\to h\) with \(x\) fixed suffices, even if the norms of the \(y_n\) are unbounded. We construct the exact factor \(v\) from \(h\) and \(x\) below.
\end{theorem}

\smalltopic{Proof and distance formula for anticommuting elements}
Put \(e=1-s(p)\) in the bidual \(A^{**}\). From \(x^2=0\) we get, for each \(y\in A\),

\JSdisplay{\begin{aligned}[c]
x[x,y]+[x,y]x&=0,\\
ex=xe=0,\qquad e[x,y]e&=0 .
\end{aligned}}
Thus \(h\in\overline{\mathcal R_x}\) implies \(xh+hx=0\) and \(ehe=0\). Taking adjoints shows that \(h\) also anticommutes with \(x^*\). Hence it commutes with \(p\) and \(e\), and \(h\) lies in \(s(p)A^{**}s(p)\cap A=\operatorname{her}(p)\).

Conversely, if \(xh+hx=0\), then \(p\) commutes with \(h\) and \(x\). For \(\varepsilon>0\) set, taking inverses in the unitization,

\JSdisplay{\begin{aligned}[c]
y_\varepsilon&=x^*(p+\varepsilon 1)^{-1}h\in A,\\
[x,y_\varepsilon]&=p(p+\varepsilon 1)^{-1}h .
\end{aligned}}
For \(h\in\operatorname{her}(p)\) the second line converges in norm to \(h\). More generally, under \(xh+hx=0\) the exact distance is

\JSdisplay{\operatorname{dist}(h,\mathcal R_x)=\left\lVert ehe\right\rVert  .}
Compression by \(e\) gives the lower bound. For the upper bound \(\left\lVert \varepsilon(p+\varepsilon 1)^{-1}h\right\rVert\) converges to \(\left\lVert ehe\right\rVert\). On the joint spectrum of \((p,h)\) the limit is the maximum of \(\left\lvert t\right\rvert\) over points \((0,t)\), taken as zero if the set is empty. This follows by compactness and uniform convergence wherever the first coordinate satisfies \(\ge\delta>0\). The maximum equals \(\left\lVert ehe\right\rVert\) because every point evaluation in the joint functional calculus extends to a state.

To obtain an exact factor, let \(d=x+x^*\), so \(d^2=p\). With \(S=\operatorname{sgn}(d)\) in the bidual and \(\operatorname{sgn}(0)=0\) we have

\JSdisplay{S^2=s(p),\qquad Sh=-hS .}
For \(h\in\operatorname{her}(p)\) we obtain the norm limit

\JSdisplay{v=\lim_{\varepsilon\downarrow0}
h_+^{1/2}d(p+\varepsilon 1)^{-1/2}
=h_+^{1/2}S .}
Indeed \(p^{1/2}(p+\varepsilon 1)^{-1/2}\) approximates the identity on \(\operatorname{her}(p)\). Before passage to the limit the factors lie in \(\operatorname{her}(p)\). All assertions about \(v\) follow from \(S h_+ S=h_-\) and \(h_+h_-=0\).

\begin{corollary}\leavevmode\label{r24x21}\hypertarget{r24x21}{}\ignorespaces
Varying factors \(x_n\to x\) also suffice provided \(x^2=0\) and

\JSdisplay{\begin{aligned}[c]
[x_n,y_n]&\longrightarrow h,\\
\left\lVert x_n-x\right\rVert \,\left\lVert y_n\right\rVert &\longrightarrow0 .
\end{aligned}}
\end{corollary}

Indeed \(\left\lVert [x_n,y_n]-[x,y_n]\right\rVert \le 2\left\lVert x_n-x\right\rVert \,\left\lVert y_n\right\rVert\). In particular, if \(\left\lVert x_n^2\right\rVert \to0\) and the sequence \((y_n)\) is bounded, any norm-convergent subsequence of the \(x_n\) gives an exact representation of \(h\).

\begin{example}\leavevmode\label{r24x24}\hypertarget{r24x24}{}\ignorespaces
For the uniformly distributed \(k=[w,w^*]\) of Section~\hyperlink{j3}{3.6} we can calculate exactly how large the second factor must be when a different first factor is fixed. Put

\JSdisplay{\begin{aligned}[c]
x&=ww^*w,\qquad R=\tfrac12,\\
D(M)&=\inf_{\substack{y\in\mathcal Z\\\left\lVert y\right\rVert \le M}}\left\lVert k-[x,y]\right\rVert  .
\end{aligned}}
For \(M\ge0\) and \(M_0=2/(3\sqrt R)\),

\JSdisplay{D(M)=
\begin{cases}
R-MR^{3/2}, & M\le M_0,\\
4/(27M^2), & M\ge M_0 .
\end{cases}}
Here \(k\in\overline{\mathcal R_x}\) and \(k\notin\mathcal R_x\), although \(w\) is itself an exact factor.
\end{example}

\smalltopic{Computing the infimum over the entire Jiang–Su algebra}
In the block of Section~\hyperlink{j3}{3.6} put \(s(t)=\min(t,1-t)\) and \(u=e_{12}\otimes1_3\). There \(w(t)=\sqrt{s(t)}\,u\) and \(x(t)=s(t)^{3/2}u\). For each value \(0<s\le R\) extend the vector state of a first coordinate vector in a fibre satisfying \(s(t)=s\) to \(\mathcal Z\). In the corresponding representation its GNS vector \(\eta\) satisfies

\JSdisplay{k\eta=s\eta,\quad x\eta=0,\quad \left\lVert x^*\eta\right\rVert =s^{3/2}.}
Thus \(D(M)\ge\max_{0\le s\le R}(s-Ms^{3/2})_+\). For the converse use \(y_\varepsilon(t)=b_\varepsilon(s(t))u^*\) in the same block. Put \(b_\varepsilon(0)=0\) and, for \(s>0\),

\JSdisplay{b_\varepsilon(s)=
\min(M,s^{-1/2})\min(1,s/\varepsilon).}
The endpoint values vanish and \(\left\lVert y_\varepsilon\right\rVert \le M\). The error in norm is the maximum of \(s-s^{3/2}b_\varepsilon(s)\). For \(s\ge\varepsilon\) it equals \((s-Ms^{3/2})_+\), and for \(s\le\varepsilon\) it is at most \(\varepsilon\). This proves equality. The maximum is at \(R\) for \(M\le M_0\) and at \(4/(9M^2)\) for \(M\ge M_0\).

\hypertarget{j30}{}
\topic{When a factor in the tracial closure suffices}
\begin{theorem}\leavevmode\label{r30x0}\hypertarget{r30x0}{}\ignorespaces
Let \(A\subset B\) be unital \(C^*\)-algebras with common unit, and let \(x,h\in A\), \(x^2=0\) and \(h=h^*\). If

\JSdisplay{h\in\overline{\{[x,y]:y\in B\}}^{\,\left\lVert \cdot\right\rVert }}
then there is an \(v\in\operatorname{her}_A(p)\) satisfying

\JSdisplay{\begin{gathered}[c]
p=\left\lvert x+x^*\right\rvert ,\qquad v^2=0,\\
vv^*=h_+,\qquad v^*v=h_-,\\
h=\Gamma(v).
\end{gathered}}
The norm required with \(x\) fixed can be calculated exactly. If \(xh+hx=0\), set, for \(L\ge0\) and \(D=A,B\),

\JSdisplay{d_D(L)=\inf_{\substack{y\in D\\\left\lVert y\right\rVert \le L}}\left\lVert h-[x,y]\right\rVert .}
Then

\JSdisplay{d_A(L)=d_B(L)=\left\lVert\left(\lvert h\rvert-Lp\right)_+\right\rVert .}
\end{theorem}

\begin{corollary}\leavevmode\label{r30x8}\hypertarget{r30x8}{}\ignorespaces
For the prescribed \(h\in\mathcal Z\) an exact representation \(h=\Gamma(v)\) with \(v\in\mathcal Z\) and \(v^2=0\) is equivalent to the existence of \emph{one fixed} \(x\in\mathcal Z\) and a bounded sequence \(y_n\in M=\pi_\tau(\mathcal Z)''\) such that

\JSdisplay{x^2=0,\qquad \left\lVert [x,y_n]-h\right\rVert _{2,\tau}\longrightarrow0 .}
If \([U,x]=0\), one may also require \([U,v]=0\). For the dense set of embeddings of \hyperlink{r25x2}{Theorem~4.15} no such fixed \(x\) exists even with freely chosen bounded partners in the tracial closure.

For a given \(x\in\mathcal Z\) satisfying \(x^2=0\) and \(L\ge0\), an element \(y\in M\) with \(h=[x,y]\) and \(\left\lVert y\right\rVert \le L\) exists precisely under the following two conditions, both testable in \(\mathcal Z\),

\JSdisplay{xh+hx=0,\qquad \left\lvert h\right\rvert \le L\,\left\lvert x+x^*\right\rvert  .}
\end{corollary}

\smalltopic{Optimal error under a prescribed norm bound on the partner}
From \(xh+hx=0\) the same relation follows for \(x^*\). Thus \(h\) commutes with \(\left\lvert x\right\rvert\) and \(\left\lvert x^*\right\rvert\). These positive elements are orthogonal and sum to \(p\). Moreover \(x\) commutes with \(p\), by multiplication by \(p^2=xx^*+x^*x\) followed by square-root functional calculus.

For a point evaluation of the abelian algebra \(C^*(1,h,\left\lvert x\right\rvert ,\left\lvert x^*\right\rvert )\), let \(t,s_1,s_2\) be the respective values of \(h,\left\lvert x\right\rvert ,\left\lvert x^*\right\rvert\). They satisfy \(s_1s_2=0\). Extend the evaluation to a state on \(B\). For the cyclic unit vector \(\xi\) of its representation,

\JSdisplay{\begin{aligned}[c]
h\xi&=t\xi,\\
\left\lVert x\xi\right\rVert +\left\lVert x^*\xi\right\rVert &=s_1+s_2,\\
\left\lvert \langle[x,y]\xi,\xi\rangle\right\rvert &\le L(s_1+s_2)
\end{aligned}}
for \(\left\lVert y\right\rVert \le L\). Maximizing over the evaluations gives \(d_B(L)\ge\left\lVert (\left\lvert h\right\rvert -Lp)_+\right\rVert\).

Conversely, in the joint continuous functional calculus of \(p,h\), truncate \(t\) to the interval \([-Ls,Ls]\),

\JSdisplay{\begin{aligned}[c]
k(s,t)&=\operatorname{sgn}(t)\min(\left\lvert t\right\rvert ,Ls),\\
K&=k(p,h),\\
y_\varepsilon&=x^*(p+\varepsilon1)^{-2}K .
\end{aligned}}
We have \(\left\lVert y_\varepsilon\right\rVert \le L\) since \(\left\lvert K\right\rvert \le Lp\) and \(xx^*\le p^2\). As \(k(s,\cdot)\) is odd, \(K\) anticommutes with \(x\). Hence

\JSdisplay{[x,y_\varepsilon]=p^2(p+\varepsilon1)^{-2}K\longrightarrow K}
in norm. The error is at most \(2L\varepsilon\). Together \(\left\lVert h-K\right\rVert =\left\lVert (\left\lvert h\right\rvert -Lp)_+\right\rVert\) and \(y_\varepsilon\in A\) give the distance formula.

For each \(y\in B\), the element \([x,y]\) anticommutes with \(x\). A self-adjoint norm limit \(h\) therefore meets the hypothesis of the formula, which gives \(h\in\overline{[x,A]}\). By \hyperlink{r24x2}{Theorem~4.2}, the element \(h\) belongs to \(\operatorname{her}_A(p)\) and the desired factor is the following norm limit in \(A\),

\JSdisplay{v=\lim_{\varepsilon\downarrow0}
h_+^{1/2}(x+x^*)(p+\varepsilon1)^{-1}.}
This also follows directly from polar decomposition of \(x+x^*\) and the approximate identity \(p(p+\varepsilon1)^{-1}\) on \(\operatorname{her}_A(p)\). The formula preserves commutation with any unitary \(U\) commuting with \(x\) and \(h\).

For \hyperlink{r30x8}{Corollary~4.6} choose an ultraweakly convergent subnet of the bounded sequence, with limit \(y\in M\). Multiplication by the fixed \(x\) is ultraweakly continuous. Convergence in \(2\)-norm on this bounded set forces \(h=[x,y]\) in \(M\). Now apply the theorem with \(B=M\). Conversely, \(x=v\) and \(y_n=v^*\) suffice. For fixed \(x\) the distance formula gives necessity of the order inequality. Together with anticommutation it implies \(K=h\). An ultraweak cluster point of the \(y_\varepsilon\) constructed above gives an exact partner in \(M\) of norm at most \(L\).

\smalltopic{Why an exact factor in the C*-algebra may change}
Put \(A=C([0,1],M_2)\), take \(B=L^\infty([0,1],M_2)\) with respect to Lebesgue measure, and set \(x(t)=t e_{12}\). With \(b(t)=t\sin(1/t)\) for \(t>0\) and \(b(0)=0\) let

\JSdisplay{\begin{aligned}[c]
h(t)&=b(t)(e_{11}-e_{22}),\\
y(t)&=\sin(1/t)e_{21}\qquad(t>0).
\end{aligned}}
We have \(h=[x,y]\) in \(B\). For a continuous partner the entry \((2,1)\) on \((0,1]\) would have to equal \(\sin(1/t)\). An exact factorization in \(A\) is nevertheless given by the continuous factor

\JSdisplay{v=\sqrt{b_+}\,e_{12}+\sqrt{b_-}\,e_{21},\qquad v^2=0 .}
\runinheading{Ordinary commutators.} Let \(x_n,y_n\in M\) be norm bounded with \(x_n^2\to0\) and \([x_n,y_n]\to h\) in \(\left\lVert \cdot\right\rVert _{2,\tau}\). For the same fixed embedding,

\JSdisplay{\liminf_n\left\lVert [V,x_n]\right\rVert \,\left\lVert y_n\right\rVert \ \ge\ \tfrac12 .}
\smalltopic{Why the first factor of an ordinary commutator must also move the phase}
In the tracial ultrapower \(x^2=0\) and \([x,y]=h\). The state test of \hyperlink{r30x0}{Theorem~4.5} gives \(\left\lvert h\right\rvert \le\left\lVert y\right\rVert p\) for \(p=\left\lvert x+x^*\right\rvert\). The tracial distribution of \(h\) has no atom at zero, so \(1_{(0,\infty)}(p)=1\). Thus \(s=\operatorname{sgn}(x+x^*)\) is a self-adjoint unitary satisfying \(shs=-h\).

Take the projections of Section~\hyperlink{j29}{4.2} with \(s\) in place of \(w\), and a unit vector \(\xi\) in the range of \(R\) in a faithful Hilbert space representation. On \(\xi\) and \(s\xi\) the operator \(V\) has opposite eigenvalues. Since \(x+x^*=sp\),

\JSdisplay{\begin{aligned}[c]
\left\lvert \langle[V,sp]\xi,s\xi\rangle\right\rvert 
&=2\langle p\xi,\xi\rangle,\\
\left\lVert y\right\rVert \langle p\xi,\xi\rangle&\ge1/2-\delta .
\end{aligned}}
For unitary \(V\) we have \(\left\lVert [V,x^*]\right\rVert =\left\lVert [V,x]\right\rVert\), and hence \(\left\lVert [V,sp]\right\rVert \le2\left\lVert [V,x]\right\rVert\). Let \(\delta\downarrow0\) and use contractivity of the quotient map into the ultrapower. The ultrafilter can be chosen on any subsequence.

\subsection{The dyadic phase measure and its commutant}
\hypertarget{j26}{}
\topic{Functions of the fibre trace that can commute with the factor}
Fix a trace-preserving unital embedding \(\iota_0:Z_{2,3}\to\mathcal Z\) and the element \(H\) from Section~\hyperlink{j12}{3.4}. With \(\operatorname{tr}_6\) denoting the normalized matrix trace, put

\JSdisplay{\begin{aligned}[c]
h&=\iota_0(H),\qquad I=[-1/2,1/2],\\
g(t)&=\operatorname{tr}_6(H(t)),\\
G&=\iota_0\bigl(t\mapsto g(t)1_6\bigr),\\
V&=e^{2\pi iG},\qquad U=V^2 .
\end{aligned}}
\begin{theorem}\leavevmode\label{r26x2}\hypertarget{r26x2}{}\ignorespaces
Write \(\Gamma(v)=vv^*-v^*v\). For \(f\in C(I)\) there exists a sequence \(v_n\in\mathcal Z\) satisfying

\JSdisplay{\begin{gathered}[c]
v_n^2=0,\qquad \Gamma(v_n)\to h,\\
\left\lVert [f(G),v_n]\right\rVert \to0 ,
\end{gathered}}
if and only if \(f\) satisfies the following condition.

\JSdisplay{f(t)=f(t-1/2)\qquad(0\le t\le1/2).}
The corresponding elements of \(C^*(1,G)\) form exactly \(C^*(1,U)\). One sequence works for all these elements and may also be chosen so that, with \(k_n=h-\Gamma(v_n)\),

\JSdisplay{\begin{gathered}[c]
v_nv_n^*=h_+,\qquad \left\lVert v_n\right\rVert ^2=1/2,\\
\left\lVert k_n\right\rVert \to0,\qquad d_\tau(\left\lvert k_n\right\rvert )\to0 .
\end{gathered}}
For necessity it suffices to assume \(\left\lVert v_n^2\right\rVert \to0\), \(\left\lVert \Gamma(v_n)-h\right\rVert \to0\) and \(\left\lVert [f(G),v_n]\right\rVert _{2,\tau}\to0\), where \(\left\lVert a\right\rVert _{2,\tau}=\tau(a^*a)^{1/2}\).
\end{theorem}

\begin{corollary}\leavevmode\label{r26x9}\hypertarget{r26x9}{}\ignorespaces
In \(\mathcal Z\) there are exact decompositions

\JSdisplay{\begin{aligned}[c]
h&=\Gamma(z_n)+\Gamma(w_n),\quad w_n^2=0,\\
\left\lVert [U,z_n]\right\rVert &\to0,\quad \left\lVert w_n\right\rVert \to0 .
\end{aligned}}
\end{corollary}

Apply the block formula of Sections~\hyperlink{j15}{12.1} and \hyperlink{j17}{6.7} to \(k_n\) to obtain \(\left\lVert z_n-v_n\right\rVert +\left\lVert w_n\right\rVert \to0\).

\smalltopic{The joint distribution of the fibre trace and the eigenvalue}
Write \(\alpha=\sqrt2-1\) and \(S=\{\{\alpha+r\}:r\in\mathbb Z[1/2]\}\), where the inner braces denote fractional part. Group equal phases from Section~\hyperlink{j12}{3.4},

\JSdisplay{\begin{aligned}[c]
p_\theta&=\sum_{\theta_{mk}=\theta}2^{-2m-1},\\
r_\theta^-&=(\theta-1)/2,\qquad r_\theta^+=\theta/2 .
\end{aligned}}
We have \(p_\theta>0\) for \(\theta\in S\) and \(\sum_\theta p_\theta=1\). Sums over \(\theta\) below range over \(S\). Let \(\lambda_J\) denote unnormalized Lebesgue measure on \(J\). For the spectral value \(s\) of \(h+1/2\) the joint distribution of \((G,h+1/2)\) is

\JSdisplay{\begin{aligned}[c]
\sum_{\theta}p_\theta\bigl(&
\delta_{r_\theta^-}\otimes\lambda_{[0,\theta]}\\
&+\delta_{r_\theta^+}\otimes\lambda_{[\theta,1]}\bigr).
\end{aligned}}
Indeed at phase \(\theta\) the coordinates are \(x\) and \(\{\theta-x\}\). For \(0<x<\theta\) both are uniform on \([0,\theta]\) and sum to \(\theta\). For \(\theta<x<1\) both are uniform on \([\theta,1]\) and sum to \(1+\theta\). The normalized matrix trace weights the two coordinates equally.

Both values \(r_\theta^\pm\) have the same image \(e^{2\pi i\theta}\) under \(t\mapsto e^{4\pi it}\). Hence

\JSdisplay{\begin{aligned}[c]
\mu_{(U,h)}&=\mu_U\otimes\lambda_I,\\
\mu_U&=\sum_\theta p_\theta\,\delta_{e^{2\pi i\theta}} .
\end{aligned}}
Density of \(S\) and faithfulness of \(\tau\) give \(\sigma(G)=I\) and the joint spectrum \(\mathbb T\times I\) for \((U,h)\).

\smalltopic{Necessity of half-periodicity}
Write \(A_n=v_nv_n^*\), \(B_n=v_n^*v_n\) and \(b=f(G)\). As in the proof of \hyperlink{r25x2}{Theorem~4.15}, the sequence \((v_n)\) is bounded and

\JSdisplay{A_n\to h_+,\qquad B_n\to h_- .}
For each integer \(j\ge1\) cyclicity gives

\JSdisplay{\begin{gathered}[c]
\tau\bigl(b(A_n^j-B_n^j)\bigr)\\
=\tau\bigl([b,v_n]B_n^{j-1}v_n^*\bigr)\to0 .
\end{gathered}}
Thus \(\tau(bh^j)=0\) for every positive odd \(j\). The odd polynomials are dense in the odd continuous functions on \(I\). By the joint distribution above, the measure \(F\mapsto\tau(bF(h+1/2))\) on \([0,1]\) has bounded density

\JSdisplay{\begin{aligned}[c]
J_f(s)=\sum_\theta p_\theta\bigl(&
f(r_\theta^-)\,1_{(0,\theta)}(s)\\
&+f(r_\theta^+)\,1_{(\theta,1)}(s)\bigr)
\end{aligned}}
almost everywhere. The odd moments force \(J_f(s)=J_f(1-s)\) almost everywhere. On \((0,1)\) its distributional derivative is the finite complex measure

\JSdisplay{DJ_f=\sum_\theta p_\theta
\bigl(f(r_\theta^+)-f(r_\theta^-)\bigr)\delta_\theta .}
The derivative of the reflected density is concentrated on \(1-S\). From \(2\alpha\notin\mathbb Z[1/2]\) we obtain \(S\cap(1-S)=\varnothing\). The same measure is concentrated on two disjoint sets and hence vanishes. Each coefficient is zero. Density of \(S\) yields the asserted equality for all \(0\le t\le1/2\). This says precisely that \(f\) factors through the continuous quotient map \(t\mapsto e^{4\pi it}\).

\smalltopic{Constructing the factors for the fixed embedding}
Choose \(w\) from Section~\hyperlink{j3}{3.6} with \(w^2=0\) and uniformly distributed \(k=\Gamma(w)\). Using a unital isomorphism \(\Lambda:\mathcal Z\otimes\mathcal Z\to\mathcal Z\), put

\JSdisplay{\begin{aligned}[c]
G_0&=\Lambda(G\otimes1),\qquad U_0=e^{4\pi iG_0},\\
w_0&=\Lambda(1\otimes w),\qquad h_0=\Gamma(w_0).
\end{aligned}}
We have \([w_0,U_0]=0\). Under the product trace \((U_0,h_0)\) has the same joint distribution as \((U,h)\). Full support gives unital monomorphisms from \(C(\mathbb T\times I)\) to \(\mathcal Z\) for both pairs.

Apply Matui’s uniqueness theorem \cite[Lemma~3.1 and Theorem~6.6]{matui}. The target \(\mathcal Z\) is simple, unital, separable, exact and \(\mathcal Z\)-stable with a unique tracial state, as required. The paths \((e^{4\pi isG},sh)\) and \((e^{4\pi isG_0},sh_0)\) for \(0\le s\le1\) show that both monomorphisms are homotopic to evaluation at \((1,0)\). Their \(KL\) classes agree. The product formula identifies their trace maps. The circle generator generates \(K_1(C(\mathbb T\times I))\). Its relative determinant invariant vanishes since the path \(s\mapsto e^{-4\pi isG}e^{4\pi isG_0}\) has normalized trace integral \(2\tau(G_0-G)=0\).

There are therefore unitaries \(u_n\in\mathcal Z\) with \(u_nh_0u_n^*\to h\) and \(u_nU_0u_n^*\to U\). For \(z_n=u_nw_0u_n^*\) it follows that

\JSdisplay{\begin{gathered}[c]
z_n^2=0,\qquad \Gamma(z_n)\to h,\\
\begin{aligned}[c]
&\left\lVert [U,z_n]\right\rVert\\
&\quad{}\le 2\left\lVert w_0\right\rVert \,\left\lVert U-u_nU_0u_n^*\right\rVert \to0 .
\end{aligned}
\end{gathered}}
Since \(U\) is unitary, the same holds for \(U^*\) and thus for every continuous function of \(U\) along the same sequence.

\smalltopic{Exact positive part and small support trace of the error}
Put \(a=h_+\), \(b=h_-\), \(B=\operatorname{her}(b)\) and \(e_\delta(t)=t/(t+\delta)\). From \(z_nz_n^*\to a\) and \(z_n^*z_n\to b\) it follows for each sequence \(\delta_n\downarrow0\) that

\JSdisplay{\begin{gathered}[c]
y_n=e_{\delta_n}(a)z_ne_{\delta_n}(b),\\
\left\lVert y_n-z_n\right\rVert \to0 .
\end{gathered}}
For the left cut use \(\left\lVert (1-e_\delta(a))z_n\right\rVert ^2\le\left\lVert z_nz_n^*-a\right\rVert +\delta/4\) and for the right use the corresponding estimate for \(b\).

In the coordinates \(\operatorname{her}(\left\lvert h\right\rvert )\cong M_2(B)\) of Section~\hyperlink{j15}{12.1}, the elements \(h\) correspond to the diagonal \((c,-b)\) and \(y_n\) to the sole upper right entry \(s_n\). We have \(s_ns_n^*\to c\). Since \(B\) has stable rank one, there are unitaries \(l_n\in\widetilde B\) with

\JSdisplay{\left\lVert s_n-(s_ns_n^*)^{1/2}l_n\right\rVert \to0 .}
Approximate \(s_n\) in the unitization by invertibles and take their unitary polar factors. Replace \(s_n\) by \(c^{1/2}l_n\). The resulting factor \(v'_n\) satisfies \(v'_n(v'_n)^*=a\) and \((v'_n)^2=0\) exactly. It lies in \(\overline{a\mathcal Z b}\) and \(\left\lVert v'_n-z_n\right\rVert \to0\).

With \(\eta>0\) fixed, apply the inverse transformation at the end of Section~\hyperlink{j22}{12.3} to \(t_n=(v'_n)^*v'_n\to b\). This gives unitaries \(S_n\in\widetilde B\) with \(S_n\to1\). The factors \(v'_n S_n\) retain the positive part \(a\) and norm convergence of their commutators with \(U\). Their error annihilates on both sides a fixed hereditary subalgebra of support trace \(>1-\eta\). For each \(\eta=1/j\) take a sufficiently late term with both norm errors \(<1/j\) to obtain the assertion about \(d_\tau(\left\lvert k_n\right\rvert )\).

\hypertarget{j27}{}
\topic{The commutator with \(V\) reaches the maximum operator norm}
Keep the embedding of Section~\hyperlink{j26}{4.2} fixed. For every sequence in \(\mathcal Z\) satisfying

\JSdisplay{\begin{gathered}[c]
\left\lVert v_n^2\right\rVert \to0,\qquad \Gamma(v_n)\to h,\\
\left\lVert [U,v_n]\right\rVert \to0
\end{gathered}}
the following holds for \(V=e^{2\pi iG}\) in operator norm,

\JSdisplay{\lim_n\left\lVert [V,v_n]\right\rVert =\sqrt2 .}
For every \(f\in C(I)\), with \(\beta_\theta=p_\theta\theta(1-\theta)\), the exact limit in the tracial \(2\)-norm is

\JSdisplay{\begin{gathered}[c]
\lim_n\left\lVert [f(G),v_n]\right\rVert _{2,\tau}^2\\
=\tfrac12\sum_\theta\beta_\theta
  \left\lvert f(r_\theta^+)-f(r_\theta^-)\right\rvert ^2 .
\end{gathered}}
In particular the limit for \(G\) is independent of the chosen sequence,

\JSdisplay{\begin{aligned}[c]
\lim_n\left\lVert [G,v_n]\right\rVert _{2,\tau}^2
&=\tfrac12\,\tau(G^2)\\
&=\tfrac18\sum_\theta p_\theta\,\theta(1-\theta),\\
\lim_n\left\lVert [G,v_n]\right\rVert _{2,\tau}&=0.15954\ldots .
\end{aligned}}
\smalltopic{Proof by reflection of the spectral value of \(h\)}
By Section~\hyperlink{j25}{4.3}, we have \(v_n^*v_n\to h_-\) and \((v_n)\) is bounded. Since \(\Gamma(v_n)v_n+v_n\Gamma(v_n)=[v_n^2,v_n^*]\), it follows that \(\left\lVert hv_n+v_nh\right\rVert \to0\). For every continuous \(F\) on \(\mathbb T\times I\) polynomial approximation gives

\JSdisplay{\left\lVert F(U,h)v_n-v_nF(U,-h)\right\rVert \to0 .}
Write \(F^\sharp(u,t)=F(u,-t)\). We obtain

\JSdisplay{\begin{gathered}[c]
\lim_n\left\lVert [F(U,h),v_n]\right\rVert _{2,\tau}^2\\
=\tau\bigl(h_-\left\lvert (F^\sharp-F)(U,h)\right\rvert ^2\bigr).
\end{gathered}}
For a bounded Borel function \(F\) the joint measurable functional calculus in the tracial representation still gives

\JSdisplay{\left\lVert F(U,h)v_n-v_nF^\sharp(U,h)\right\rVert _{2,\tau}\to0 .}
Indeed continuous functions are dense in \(L^2(\mu_U\otimes\lambda_I)\), reflection preserves this measure, and \(\left\lVert v_n\right\rVert\) is uniformly bounded. The squared-limit formula thus holds for these \(F\) as well.

For phase \(\theta\) and spectral value \(t\) of \(h\), Section~\hyperlink{j26}{4.2} identifies \(f(G)\) with the Borel function taking value \(f(r_\theta^-)\) at \(t+1/2<\theta\) and \(f(r_\theta^+)\) at \(t+1/2>\theta\). The equality set is null. On the support of \(h_-\) write \(t=-s\) and \(0<s<1/2\). When passing to \(s\), the two values are interchanged exactly for \(s>\left\lvert \theta-1/2\right\rvert\). The contribution to the trace above is therefore

\JSdisplay{\left\lvert f(r_\theta^+)-f(r_\theta^-)\right\rvert ^2
\int_{\left\lvert \theta-1/2\right\rvert }^{1/2}s\,ds .}
The integral equals \(\theta(1-\theta)/2\). For \(f(t)=t\) the difference of the two values is \(1/2\). The branch weights \(\theta\) and \(1-\theta\) also give \(\tau(G^2)=\frac14\sum_\theta p_\theta\theta(1-\theta)\). Truncating the sum for \(\sum_\theta p_\theta\theta(1-\theta)\) after level \(m=L\) leaves a remainder of at most \(2^{-L-3}\).

\smalltopic{Why the operator norm limit is maximal}
Fix \(\theta\in S\) and \(0<\delta<\min(\theta,1-\theta)\). In the tracial representation let \(P\) be the joint spectral projection of the event

\JSdisplay{\begin{gathered}[c]
U=e^{2\pi i\theta},\\
-1/2\le h<-1/2+\delta .
\end{gathered}}
We have \(\tau(P)=p_\theta\delta>0\). For \(f(t)=e^{2\pi it}\) we have \(f(r_\theta^+)=-f(r_\theta^-)\). On \(P\) reflection interchanges precisely these values. Write \(V=F(U,h)\) as above. Right multiplication of the Borel estimate by \(P\) and the identity \(v_n^*v_n\to h_-\) give

\JSdisplay{\begin{aligned}[c]
\lim_n\left\lVert [V,v_n]P\right\rVert _{2,\tau}^2
&=4\tau(h_-P)\\
&\ge4(1/2-\delta)\tau(P).
\end{aligned}}
The left side is at most \(\tau(P)\liminf_n\left\lVert [V,v_n]\right\rVert ^2\). Now let \(\delta\downarrow0\). The upper bound follows from \(\left\lVert [V,v_n]\right\rVert \le2\left\lVert v_n\right\rVert\) and \(\left\lVert v_n\right\rVert ^2\to1/2\).

\hypertarget{j28}{}
\topic{An exact commutator in the tracial representation}
Let \(M=\pi_\tau(\mathcal Z)''\). Identify \(\mathcal Z\) with its image in \(M\). For \(f\in C(I)\) set

\JSdisplay{\begin{aligned}[c]
N_f&=W^*(f(G))'\cap M,\\
\nu_f^\pm&=\sum_\theta\beta_\theta\,\delta_{f(r_\theta^\pm)} .
\end{aligned}}
\begin{theorem}\leavevmode\label{r28x2}\hypertarget{r28x2}{}\ignorespaces
Then

\JSdisplay{\begin{gathered}[c]
h=[X,Y]\text{ for }X,Y\in N_f\\
\Longleftrightarrow\quad \nu_f^+=\nu_f^- .
\end{gathered}}
The criterion still holds if only one factor must lie in \(N_f\) and the other may lie in \(M\). In particular for the phase \(U=e^{4\pi iG}\),

\JSdisplay{h=[X,Y],\qquad X,Y\in\{U\}'\cap M .}
For the fibre trace \(G\) itself, \emph{every} exact representation \(h=[X,Y]\) in \(M\) satisfies

\JSdisplay{\begin{aligned}[c]
\left\lVert [G,X]\right\rVert _{2,\tau}\,\left\lVert Y\right\rVert _{2,\tau}&\ge\tau(G^2),\\
\left\lVert [G,Y]\right\rVert _{2,\tau}\,\left\lVert X\right\rVert _{2,\tau}&\ge\tau(G^2).
\end{aligned}}
The right side equals \(0.05090\ldots\). A factor commuting exactly with \(G\) or \(V\) forces the full norm distance. For \(B=G,V\),

\JSdisplay{\inf_{\substack{X,Y\in M\\ [B,X]=0}}
\left\lVert h-[X,Y]\right\rVert =\tfrac12 .}
These necessary bounds apply in particular to factors in \(\mathcal Z\).
\end{theorem}

\begin{corollary}\leavevmode\label{r28x11}\hypertarget{r28x11}{}\ignorespaces
For arbitrary norm-bounded sequences \(X_n,Y_n\in M\) one even has

\JSdisplay{\begin{gathered}[c]
\left\lVert [V,X_n]\right\rVert _{2,\tau}\longrightarrow0\\
\Longrightarrow\qquad
\liminf_n\left\lVert h-[X_n,Y_n]\right\rVert \ge\tfrac12 .
\end{gathered}}
The constant is \(\left\lVert h\right\rVert\) and is attained already with \(X_n=0\).
\end{corollary}

\smalltopic{The two discrete measures and the exact criterion}
The abelian von Neumann algebra \(W^*(f(G))\) is atomic in the tracial representation. For an atom \(z\) let \(P_z\) be its spectral projection. Since \(M\) is a finite factor,

\JSdisplay{\begin{aligned}[c]
N_f&=\prod_z P_z M P_z,\\
Z(N_f)&=W^*(f(G)).
\end{aligned}}
The joint distribution of Section~\hyperlink{j26}{4.2} gives

\JSdisplay{\tau(P_z h)=\tfrac12
\bigl(\nu_f^+(\{z\})-\nu_f^-(\{z\})\bigr).}
On each branch \(G=r_\theta^\pm\) the conditional mean of \(h\) is \(r_\theta^\pm\). Thus the centre-valued trace of \(h\) in \(N_f\) vanishes precisely when the two measures agree. Wang’s theorem on single commutators in finite von Neumann algebras \cite[Theorem~1.1]{wang} gives \(X,Y\in N_f\) with \([X,Y]=h\) and \(\left\lVert X\right\rVert \left\lVert Y\right\rVert \le K\left\lVert h\right\rVert\) for an absolute constant \(K\). The trace identity gives the converse. If initially only \(X\) lies in \(N_f\), then \(h=[X,E_{N_f}(Y)]\) for the trace-preserving conditional expectation. The same argument applies when the second factor belongs to \(N_f\).

For \(f(t)=e^{4\pi it}\) we have \(f(r_\theta^+)=f(r_\theta^-)\) at every phase. Finally the fibre trace gives \(\tau(Gh)=\tau(G^2)\). Cyclicity in \(\tau(G[X,Y])\) and the Cauchy–Schwarz inequality give the two bounds.

The trace-preserving expectation onto \(W^*(G)\) takes \(h\) to \(G\). It annihilates every commutator with one factor in \(W^*(G)'\cap M\), as testing against elements of \(W^*(G)\) under the trace shows. Contractivity gives the norm bound \(\left\lVert G\right\rVert =1/2\). Also \(W^*(V)=W^*(G)\), since \(t\mapsto e^{2\pi it}\) is injective on \((-1/2,1/2)\) and \(G\) assigns mass zero to both endpoints. The infimum is attained in the source block. With \(d(t)=(x(t)-y(t))/2\) and \(E_{ij}=e_{ij}\otimes1_3\) we have there

\JSdisplay{\begin{aligned}[c]
W(t)&=\sqrt{d_+(t)}\,E_{12}+\sqrt{d_-(t)}\,E_{21},\\
W^2&=0,\qquad h-G=\Gamma(\iota_0(W)).
\end{aligned}}
Both endpoint values of \(W\) vanish. Since \(G\) is scalar on each fibre of the source block, \(\iota_0(W)\) commutes with \(G\).

For the corollary fix an atom projection \(P=1_{\{r\}}(G)\), \(r=r_\theta^\pm\). Since \(P\in W^*(V)\), it can be approximated in \(2\)-norm by continuous functions of \(V\). For fixed continuous \(F\), approximation by Laurent polynomials gives \(\left\lVert [F(V),X_n]\right\rVert _{2,\tau}\to0\). Uniform norm boundedness of the \(X_n\) now implies \(\left\lVert [P,X_n]\right\rVert _{2,\tau}\to0\). Hence

\JSdisplay{\begin{aligned}[c]
\tau(P[X_n,Y_n])&=\tau([P,X_n]Y_n)\to0,\\
\tau(Ph)&=r\,\tau(P).
\end{aligned}}
The state \(a\mapsto\tau(Pa)/\tau(P)\) gives \(\liminf_n\left\lVert h-[X_n,Y_n]\right\rVert \ge\left\lvert r\right\rvert\). The atoms accumulate at both endpoints of \(I\).

\hypertarget{j29}{}
\topic{Every approximating factor reaches the maximal distance}
Fix the trace-preserving embedding \(\iota_0\) of Section~\hyperlink{j26}{4.2}. Write \(A=\mathcal Z\), \(M=\pi_\tau(A)''\), \(h=\iota_0(H)\) and \(\Gamma(v)=vv^*-v^*v\). For the image \(G\) of the normalized fibre trace put \(V=e^{2\pi iG}\) and \(U=V^2\).

\begin{theorem}\leavevmode\label{r29x1}\hypertarget{r29x1}{}\ignorespaces
Every sequence \(v_n\in M\) with \(\left\lVert v_n^2\right\rVert \to0\) and \(\left\lVert \Gamma(v_n)-h\right\rVert \to0\) satisfies

\JSdisplay{\begin{aligned}[c]
\lim_n\left\lVert [V,v_n]\right\rVert &=\sqrt2,\\
\lim_n\operatorname{dist}(v_n,\{V\}'\cap M)
&=1/\sqrt2 .
\end{aligned}}
For \(v_n\in A\) the distance to \(\{V\}'\cap A\) has the same limit. In particular the first limit in Section~\hyperlink{j27}{4.2} holds for each such sequence independently of \([U,v_n]\).

The obstruction has positive trace. For \(0<\delta<\min(\alpha,1-\alpha)\) and \(\alpha=\sqrt2-1\) put

\JSdisplay{\begin{aligned}[c]
c_\delta&=2\sqrt{1/2-\delta},\\
B_n&=\lvert[V,v_n]\rvert .
\end{aligned}}
Then

\JSdisplay{\liminf_n\tau\bigl(1_{(c_\delta,\infty)}(B_n)\bigr)
\ \ge\ \delta/3 .}
For the last estimate it suffices that the \(v_n\) be uniformly norm bounded and that \(v_n^2\to0\) and \(\Gamma(v_n)\to h\) hold in the tracial \(2\)-norm.
\end{theorem}

\smalltopic{The phase of weight two thirds}
At every level of the construction in Section~\hyperlink{j12}{3.4}, the phase \(\theta=\alpha\) occurs precisely at \(k=0\). For the two corresponding values of \(G\),

\JSdisplay{\begin{aligned}[c]
p_\alpha&=\tfrac12\sum_{m=0}^\infty 4^{-m}=\tfrac23,\\
r_-&=(\alpha-1)/2,\qquad r_+=\alpha/2,\\
e^{2\pi i r_+}&=-e^{2\pi i r_-}.
\end{aligned}}
Work in the tracial ultrapower \(M^\omega\) for an arbitrary free ultrafilter. It contains \(M\) trace-preservingly as constant sequences \cite[Section~5.4]{anantharaman-popa}. Under the norm hypotheses \((v_n)\) is bounded by Section~\hyperlink{j25}{4.3} and \(\left\lVert v_n\right\rVert ^2\to1/2\). Under the weaker hypotheses boundedness is assumed. In either case the class \(v\) satisfies exactly

\JSdisplay{\begin{gathered}[c]
v^2=0,\qquad vv^*=h_+,\qquad v^*v=h_- .
\end{gathered}}
Indeed the two positive products are orthogonal with difference \(h\). The polar factor \(w\) of \(v=w h_-^{1/2}\) satisfies \(w h_- w^*=h_+\). Let \(J=(1/2-\delta,1/2]\) and put

\JSdisplay{\begin{aligned}[c]
E_\pm&=1_J(h_\pm),\\
P&=E_-1_{\{r_-\}}(G),\\
Q&=E_+1_{\{r_+\}}(G).
\end{aligned}}
On \(E_-\) the spectral value of \(h+1/2\) is below \(\alpha\), and on \(E_+\) it is above. The joint distribution of Section~\hyperlink{j26}{4.2} gives

\JSdisplay{\begin{aligned}[c]
wE_-w^*&=E_+,\\
\tau(E_-)=\tau(E_+)&=\delta,\\
\tau(P)=\tau(Q)&=2\delta/3 .
\end{aligned}}
Both projections \(P,w^*Qw\) lie below \(E_-\). For their meet \(R=P\wedge w^*Qw\) the dimension formula \cite[Proposition~2.4.5]{anantharaman-popa} gives

\JSdisplay{\tau(R)\ge\tau(P)+\tau(Q)-\tau(E_-)=\delta/3 .}
Since \(Q\) commutes with \(h_+\), the elements \(w^*Qw\), \(P\) and \(R\) commute with \(h_-\). On \(R\) the operator \(V\) acts by \(e^{2\pi i r_-}\), and on \(wRw^*\) by \(e^{2\pi i r_+}\). For \(C=[V,v]\), applying \(C\) and then \(C^*\) to these spaces gives

\JSdisplay{\begin{aligned}[c]
CR&=(e^{2\pi i r_+}-e^{2\pi i r_-})vR,\\
C^*C R&=4h_-R .
\end{aligned}}
Hence \(R\le1_{(c_\delta,\infty)}(\left\lvert C\right\rvert )\). For any continuous function of the bounded positive operators \(B_n\) the ultrapower trace is the ultralimit of their traces. Continuous functions between zero and one increasing pointwise to the indicator of the open interval give the asserted \(\liminf\) bound. The ultrafilter is arbitrary, including along any subsequence.

With \(\delta\downarrow0\) this gives the lower norm limit \(\sqrt2\). The upper bound is \(2\left\lVert v_n\right\rVert \to\sqrt2\). For every \(b\) with \([V,b]=0\) one has \(2\left\lVert v_n-b\right\rVert \ge\left\lVert [V,v_n]\right\rVert\). The choice \(b=0\) gives the matching upper distance bound.

\begin{corollary}\leavevmode\label{r29x24}\hypertarget{r29x24}{}\ignorespaces
If \(s_n\in M\) is unitary and \(s_n h s_n^*\to-h\) in \(\left\lVert \cdot\right\rVert _{2,\tau}\), then \(\left\lVert [V,s_n]\right\rVert \to2\). Such sequences exist already in \(A\) with \(s_n h s_n^*\) converging in norm to \(-h\), since \(h\) and \(-h\) have the same atomless tracial distribution \cite[Theorem~2.1]{rordam}. In the proof the class of \(s_n\) replaces the polar factor \(w\). The commutator has absolute value two on \(R\).
\end{corollary}

\hypertarget{j31}{}
\topic{An irrational rotation on each phase}
Let \(U=e^{4\pi iG}\) and \(T=e^{2\pi i(h+1/2)}\). For the phases \(\theta\) of Section~\hyperlink{j26}{4.2} write

\JSdisplay{\begin{aligned}[c]
P_\theta&=1_{\{e^{2\pi i\theta}\}}(U),\\
M_\theta&=P_\theta M P_\theta,\qquad T_\theta=P_\theta T .
\end{aligned}}
\begin{theorem}\leavevmode\label{r31x2}\hypertarget{r31x2}{}\ignorespaces
There exists \(v\) in \(\{U\}'\cap M\) with \(v^2=0\) and \(\Gamma(v)=h\) if and only if for every phase \(\theta\) there is a unitary \(L_\theta\) in \(M_\theta\) satisfying

\JSdisplay{L_\theta T_\theta L_\theta^*=e^{2\pi i\theta}T_\theta .}
\end{theorem}

Thus one generator of the required copy of the irrational rotation algebra \(A_\theta\) is prescribed, namely \(T_\theta\). For ordinary commutators in \(\{U\}'\cap M\), existence for every embedding follows from \hyperlink{r28x2}{Theorem~4.9}.

\smalltopic{The second reflection is measurable in the source algebra}
Both endpoints of the source interval have trace measure zero, so \(\pi_\tau(\iota_0(Z_{2,3}))''\) contains the constant flip matrix \(J=(e_{12}+e_{21})\otimes1_3\). Indeed multiplying it by continuous scalar cutoffs at the two ends gives matrices converging in \(2\)-norm to \(J\). On the two diagonal coordinates of Section~\hyperlink{j12}{3.4},

\JSdisplay{\begin{gathered}[c]
J^2=1,\qquad JU=UJ,\\
JTJ=UT^* .
\end{gathered}}
Indeed \(T\) takes the values \(e^{2\pi ix(t)},e^{2\pi iy(t)}\) there and their product is \(U\). Given \(v\) as in the theorem, \(s=\operatorname{sgn}(v+v^*)\) is a self-adjoint unitary commuting with \(U\). Here \((v+v^*)^2=\left\lvert h\right\rvert\) and the support of \(\left\lvert h\right\rvert\) is one. From \(shs=-h\) we get \(sTs=T^*\). With \(L=sJ\) we have \(LTL^*=UT\), so \(L_\theta=P_\theta L\) give the required rotations.

Conversely the strong sum \(L=\sum_\theta L_\theta\) is unitary and commutes with \(U\). Put \(s=LJ\). Then \(sTs^*=T^*\). The endpoints of \([-1/2,1/2]\) have measure zero for \(h\), so measurable inverse functional calculus gives \(shs^*=-h\). Hence for \(v=h_+^{1/2}s\),

\JSdisplay{\begin{gathered}[c]
vv^*=h_+,\qquad v^*v=h_-,\\
[U,v]=0 .
\end{gathered}}
Orthogonality of \(h_+,h_-\) gives \(v^2=0\). All \(\theta\) are irrational. Simplicity of the universal rotation algebra \cite[Introduction]{rieffel-rotation} identifies \(C^*(L_\theta,T_\theta)\) in the corner with \(A_\theta\).

\runinheading{Finite sums of phases.} Let \(F\) be a finite subset of the phases and let \(P_F=\sum_{\theta\in F}P_\theta\). Every exact representation \(h=[X,Y]\) with \(X,Y\in\{U\}'\cap M\) satisfies

\JSdisplay{\left\lVert h-[P_F X,Y]\right\rVert =\left\lVert (1-P_F)h\right\rVert =\tfrac12 .}
Indeed the normalized distribution of \(h\) in each corner \(M_\theta\) is uniform on \([-1/2,1/2]\). For a possible square-zero factor from \hyperlink{r31x2}{Theorem~4.13} one even has

\JSdisplay{\begin{aligned}[c]
\left\lVert (1-P_F)v\right\rVert &=1/\sqrt2,\\
\left\lVert (1-P_F)v\right\rVert _{2,\tau}^2
&=\tfrac18\sum_{\theta\notin F}p_\theta .
\end{aligned}}
In \(A=\mathcal Z\) a relative square-zero factorization is attained precisely when the rotations can be chosen so that \(h_+^{1/2}LJ\in A\) belongs to the required algebra. In the forward direction \(s=\operatorname{sgn}(v+v^*)\) gives precisely the original factor \(v=h_+^{1/2}s\).

\subsection{Generic embeddings and anticommutation}
\hypertarget{j32}{}
\topic{Absence of anticommuting vectors on a dense \(G_\delta\) set}
Let \(D=Z_{2,3}\), \(A=\mathcal Z\), \(M=\pi_\tau(A)''\) and \(\mathcal H=L^2(M,\tau)\). Fix \(H\in D\) from Section~\hyperlink{j12}{3.4}. Equip the unital embeddings \(\iota:D\to A\) satisfying \(\tau\iota=\tau_{\mathrm L}\) with the point-norm topology. For \(h=\iota(H)\) let \(L_h\) and \(R_h\) denote left and right multiplication on \(\mathcal H\).

\begin{theorem}\leavevmode\label{r32x1}\hypertarget{r32x1}{}\ignorespaces
On a dense \(G_\delta\) set of these embeddings,

\JSdisplay{\begin{gathered}[c]
\xi\in L^2(M,\tau),\quad h\xi+\xi h=0\\
\Longrightarrow\quad \xi=0 .
\end{gathered}}
More precisely, let \(S=\{\{\sqrt2-1+r\}:r\in\mathbb Z[1/2]\}\) be the phase set of Section~\hyperlink{j26}{4.2}. On the same dense \(G_\delta\) set the full point spectra are

\JSdisplay{\begin{aligned}[c]
\sigma_{\mathrm p}(L_h+R_h)&=(S-1)\cup S,\\
\sigma_{\mathrm p}(L_h-R_h)&=\{0\}.
\end{aligned}}
In particular zero is an accumulation point of eigenvalues of \(L_h+R_h\) but is not itself an eigenvalue. Arbitrarily close to any prescribed embedding \(\iota_0\) one can choose embeddings as in the theorem of the form \(\iota(F)=\iota_0(F\circ\phi)\). Here \(\phi\) may be uniformly as close to the identity as desired, fixes both endpoints and preserves Lebesgue measure.
\end{theorem}

\smalltopic{The diagonal for an arbitrary embedding}
Denote the two real eigenvalue functions of \(H\) by \(a_1=x-1/2\) and \(a_2=y-1/2\). Put \(q=\iota(t\mapsto t1_6)\). The constants \(e_{ij}\otimes1_3\) give matrix units \(E_{ij}\) in the weak closure of \(\iota(D)\), obtained as \(2\)-norm limits using continuous cutoffs at both endpoints. The projections \(E_i=E_{ii}\) commute with \(q\) and \(h=\sum_i a_i(q)E_i\).

On \(E_i\mathcal H E_j\) the operator \(L_h\pm R_h\) acts in the joint spectral calculus of \(L_q,R_q\) by

\JSdisplay{F_{ij}^\pm(s,t)=a_i(s)\pm a_j(t).}
Both marginals of each vector spectral measure of \((L_q,R_q)\) are absolutely continuous with respect to Lebesgue measure \(\lambda\), since \(q\) has tracial distribution \(\lambda\) and both actions are normal. The same holds for the measures restricted to \(s=t\).

For \(s=t\) and \(i=j\) the difference is zero, while \(2a_i(s)\) has atomless distribution. For \(i\ne j\) the sum \(2g=x+y-1\) has precisely the atoms \(\theta-1,\theta\) for \(\theta\in S\). The difference \(x-y\) is atomless. Indeed for fixed phase \(\theta\) it has the distribution of

\JSdisplay{2u-\theta-1_{\{u>\theta\}},\qquad u\sim\operatorname{Unif}[0,1] .}
Every stated eigenvalue of the sum already occurs in \(M\). For \(c=\theta-1\) or \(c=\theta\) and the image \(G\) of the fibre trace,

\JSdisplay{\begin{aligned}[c]
z_c&=1_{\{c\}}(2G)E_{12}\ne0,\\
hz_c+z_ch&=c z_c .
\end{aligned}}
The two sets have positive measures \(p_\theta\theta\) and \(p_\theta(1-\theta)\) in the source coordinate. For the difference the vector \(1\) gives eigenvalue zero.

\smalltopic{Generic absence of atoms off the diagonal}
Let \(B_\iota=L_q-R_q\) and let \(K_\iota\) be one of the operators \(L_h\pm R_h\). Both are self-adjoint and commute. For \(\xi\in\mathcal H\) let \(\rho_{\iota,\xi}\) be the spectral measure of \(K_\iota\) at \(B_\iota\xi\). On the joint spectral space \(B_\iota\) acts as the function \(s-t\), so its range closure is precisely the off-diagonal space. For a dense sequence \(\xi_j\) it therefore suffices to show that all \(\rho_{\iota,\xi_j}\) are atomless for both signs.

Under point-norm convergence of embeddings, \(K_\iota\) and \(B_\iota\) converge in operator norm. Thus the measures \(\rho_{\iota,\xi}\) vary weakly continuously on a common compact interval. For each finite measure \(\rho\) on that interval, with \(\Delta\) the diagonal in its square,

\JSdisplay{b(\rho)=(\rho\otimes\rho)(\Delta)
=\sum_{c}\rho(\{c\})^2 .}
The sum ranges over atoms. Since \(\Delta\) is closed, \(b\) is upper semicontinuous. For fixed \(\xi\), \(m\ge1\) and sign, the condition \(b(\rho_{\iota,\xi})<1/m\) is therefore open.

For density start at any embedding. Let \(\eta_{ij}\) be the joint spectral measure of \(L_q,R_q\) at \(E_i\xi E_j\). Restrict it to \(s\ne t\) and call this restriction \(\eta_{ij}^{\,o}\). Put \(\eta^o=\sum_{ij}\eta_{ij}^{\,o}\). Under \(\eta^o\otimes\eta^o\) the four coordinates \(s,t,s',t'\) are pairwise distinct almost everywhere. Within a pair this follows from the restriction, and between pairs from the atomless marginals and the product measure.

Divide \([0,1]\) into equal intervals. Under \(\eta^o\otimes\eta^o\) the mass of quadruples having two coordinates in one cell tends to zero with the mesh. The cell boundaries are null. In each cell independently choose a parameter \(r\) uniformly in \((1/4,1/3)\). In cell coordinates normalized to \([0,1]\) let \(\psi\) be the piecewise affine path through

\JSdisplay{\begin{gathered}[c]
(0,0),\quad(r,1),\\
((1+r)/2,0),\quad(1,1).
\end{gathered}}
Each branch covers the cell and the three reciprocal absolute slopes sum to one. Thus every choice preserves Lebesgue measure and moves points by at most the mesh. For a fixed interior point \(u\) the three possible values of \(\psi(u)\) in cell coordinates are

\JSdisplay{\frac{u}{r},\quad 1-\frac{2(u-r)}{1-r},\quad
1-\frac{2(1-u)}{1-r}.}
On each applicable parameter interval the derivative with respect to \(r\) is nonzero. For four points in distinct open cells the joint distribution of their images under \(\psi\) is consequently absolutely continuous with respect to \(\lambda^4\).

For every \(i,j,k,l\) the following equality has \(\lambda^4\)-measure zero,

\JSdisplay{F_{ij}^\pm(u_1,u_2)=F_{kl}^\pm(u_3,u_4).}
With the last three variables fixed, this follows from the atomless distribution of \(a_i(u_1)\). By Fubini, for almost every parameter choice none of the finitely many equalities on quadruples in four distinct cells has positive product measure.

Since \(\psi\) fixes both endpoints and preserves Lebesgue measure, \(\iota_\psi(F)=\iota(F\circ\psi)\) is again a trace-preserving unital embedding. The measure \(\rho_{\iota_\psi,\xi}\) is the sum of the pushforwards under \(F_{ij}^\pm(\psi(s),\psi(t))\) of the measures

\JSdisplay{\left\lvert \psi(s)-\psi(t)\right\rvert ^2\,d\eta_{ij}^{\,o}(s,t).}
The weight is at most one and vanishes on the original diagonal. Thus \(b(\rho_{\iota_\psi,\xi})\) is at most the mass estimated above for quadruples with a repeated cell. This may be made less than \(1/m\) while making the perturbation of the embedding arbitrarily small on a given finite set.

Separability of \(D\) makes the space of unital trace-preserving homomorphisms completely metrizable in the point-norm topology. Faithfulness of \(\tau_{\mathrm L}\) makes each homomorphism injective. Baire’s theorem gives the common dense \(G_\delta\) set. The same proof applies to the complete supremum-metric space of continuous endpoint-fixing measure-preserving maps \(\phi:[0,1]\to[0,1]\). Near \(\phi_0\) start at \(\iota_0(F\circ\phi_0)\) and use \(\phi_0\circ\psi\). This proves the final assertion.

\runinheading{A criterion for a prescribed embedding.} For \(h\xi=-\xi h\) the only possible sets are the four

\JSdisplay{\{(s,t):s\ne t,\ a_i(s)+a_j(t)=0\}}
in their respective spaces \(E_i\mathcal H E_j\). The condition \(\ker(L_h+R_h)=0\) holds exactly when their joint spectral projections vanish there. In particular it suffices that the vector spectral measures off the diagonal be absolutely continuous with respect to \(\lambda^2\). This follows from the calculation for \(F_{ij}^+\) with the given embedding.

\hypertarget{j33}{}
\topic{Excluded factors and rotations}
Let \(\iota\) be an embedding of \hyperlink{r32x1}{Theorem~4.14} and let \(h=\iota(H)\). Every exact representation \(h=[X,Y]\) in \(M\) satisfies

\JSdisplay{[X^2,Y]\notin\mathbb C h,\qquad
[X,Y^2]\notin\mathbb C h .}
Indeed \([X^2,Y]=Xh+hX\). If \([X^2,Y]=c h\), then for \(b=X-(c/2)1\) one would have \(bh+hb=0\). By \hyperlink{r32x1}{Theorem~4.14} we would have \(b=0\) and thus \(h=0\). The same argument applies to \(Y\). Consequently neither factor satisfies a nonzero scalar polynomial of degree at most two. In particular a square-zero factor is impossible.

An exact self-commutator \(h=[z,z^*]\) in \(M\) exists by Wen, Fang and Yao \cite{wen-fang-yao}. A self-adjoint first factor of finite spectrum is also possible. Their compression theorem gives orthogonal projections \(e_1,\ldots,e_n\) summing to one with \(e_j h e_j=0\). Then

\JSdisplay{\begin{aligned}[c]
X&=\sum_{j=1}^n j e_j,\\
Y&=\sum_{i\ne j}(i-j)^{-1} e_i h e_j,\\
h&=[X,Y],\qquad Y^*=-Y .
\end{aligned}}
For the embeddings of \hyperlink{r32x1}{Theorem~4.14}, every self-adjoint first factor with finite spectrum has at least three spectral values.

\runinheading{The rotations of Section~\hyperlink{j31}{4.2}.} Write \(T=e^{2\pi i(h+1/2)}\), \(U=e^{4\pi iG}\) and \(P_\theta=1_{\{e^{2\pi i\theta}\}}(U)\). Conjugation by \(T\) on \(\mathcal H\) is \(e^{2\pi i(L_h-R_h)}\). Each point of the circle has finitely many preimages in the spectral interval \([-1,1]\) of the exponent \(L_h-R_h\). By \hyperlink{r32x1}{Theorem~4.14} the only eigenvalue of this conjugation is one. Hence for \emph{each} phase \(\theta\in S\) with \(T_\theta=P_\theta T\),

\JSdisplay{\begin{gathered}[c]
b\in P_\theta M P_\theta,\qquad
bT_\theta=e^{2\pi i\theta}T_\theta b\\
\Longrightarrow\quad b=0 .
\end{gathered}}
Any such \(b\) would otherwise be an eigenvector for \(e^{-2\pi i\theta}\ne1\). The ordinary factorization \(h=[X,Y]\) with \(X,Y\in\{U\}'\cap M\) from \hyperlink{r28x2}{Theorem~4.9} still holds.

\runinheading{Approximating factors.} Let \((v_n)\) be a norm-bounded sequence in \(M\) with \(v_n^2\to0\) and \(\Gamma(v_n)=[v_n,v_n^*]\to h\) in the tracial \(2\)-norm. Then

\JSdisplay{\begin{aligned}[c]
v_n&\rightharpoonup0\quad\text{in }L^2(M,\tau),\\
\lim_n\left\lVert v_n\right\rVert _2^2&=\tfrac18,\\
\lim_n\lim_m\left\lVert v_n-v_m\right\rVert _2&=\tfrac12 .
\end{aligned}}
By Section~\hyperlink{j26}{4.2} such sequences exist already in \(\mathcal Z\) with norm convergence of the self-commutators and \(v_n^2=0\) for each \(n\). For every fixed exact factor \(z\in M\) we have in operator norm

\JSdisplay{\begin{gathered}[c]
\Gamma(z)=h\quad\Longrightarrow\\
\liminf_n\left\lVert v_n-z\right\rVert \ge1 .
\end{gathered}}
\smalltopic{Weak convergence and the exact tracial distance}
The identity \(\Gamma(v)v+v\Gamma(v)=[v^2,v^*]\) gives \((L_h+R_h)v_n\to0\) in \(\mathcal H\). By \hyperlink{r32x1}{Theorem~4.14} the self-adjoint operator \(L_h+R_h\) has dense range. On that range all inner products with \(v_n\) tend to zero. Boundedness gives weak convergence throughout \(\mathcal H\).

Put \(a_n=v_nv_n^*\) and \(b_n=v_n^*v_n\). From \(b_na_n=v_n^*v_n^2v_n^*\) we get \(a_nb_n,b_na_n\to0\) in \(\left\lVert \cdot\right\rVert _2\). The squares of \(a_n+b_n\) and \(a_n-b_n\) differ by \(2(a_nb_n+b_na_n)\). Continuous functional calculus on norm-bounded self-adjoint sets preserves approximation in \(\left\lVert \cdot\right\rVert _2\), by polynomial approximation. Thus \(a_n+b_n\to\left\lvert h\right\rvert\) and hence \(b_n\to h_-\). Uniform distribution gives \(\tau(h_-)=1/8\). For each fixed \(\eta\in\mathcal H\),

\JSdisplay{\lim_n\left\lVert v_n-\eta\right\rVert _2^2=\tfrac18+\left\lVert \eta\right\rVert _2^2 .}
Substitute \(\eta=v_n\) into the inner limit over \(m\) and then use \(n\to\infty\) to obtain the asserted distance.

On norm-bounded sets weak convergence in \(L^2(M,\tau)\) implies ultraweak convergence in \(M\) since \(L^2\) is dense in \(L^1\). For fixed \(z\) we therefore have ultraweak convergence of \((v_n-z)^*(v_n-z)\) to \(h_-+z^*z\). If \(\Gamma(z)=h\), then with \(q=1_{(-\infty,0)}(h)\),

\JSdisplay{q(h_-+z^*z)q=2h_-+qzz^*q\ge2h_- .}
Lower semicontinuity of the operator norm gives a lower limit of at least \(\sqrt{2\left\lVert h_-\right\rVert }=1\).

\hypertarget{j25}{}
\phantomsection\label{ex25}
\topic{The same \(H\) under nearby embeddings}
Let \(H\in D=Z_{2,3}\) be the element of Section~\hyperlink{j12}{3.4}. For \emph{every} trace-preserving unital embedding \(\iota_0:D\to\mathcal Z\), finite set \(\mathcal F\subset D\) and \(\delta>0\) there exists a trace-preserving unital embedding \(\iota:D\to\mathcal Z\) with

\JSdisplay{\begin{aligned}[c]
\iota(D)&\subseteq\iota_0(D),\\
\left\lVert \iota(F)-\iota_0(F)\right\rVert &<\delta
\qquad(F\in\mathcal F).
\end{aligned}}
\begin{theorem}\leavevmode\label{r25x2}\hypertarget{r25x2}{}\ignorespaces
The embedding \(\iota\) can be chosen so that for \(h=\iota(H)\) and \(\mathcal R_x=[x,\mathcal Z]\),

\JSdisplay{\begin{gathered}[c]
\operatorname{dist}(h,\mathcal R_x)>0
\qquad(x\in\mathcal Z,\ x^2=0),\\
\inf_{x^2=0}\operatorname{dist}(h,\mathcal R_x)=0 .
\end{gathered}}
In fact every sequence \(v_n\in\mathcal Z\) satisfies

\JSdisplay{\begin{gathered}[c]
[v_n,v_n^*]\longrightarrow h,\quad \left\lVert v_n^2\right\rVert \longrightarrow0\\
\Longrightarrow\quad
\liminf_n\liminf_m\left\lVert v_n-v_m\right\rVert \ge1 .
\end{gathered}}
Both convergences are in norm. The bound also holds along every subsequence. The tracial distribution of \(h\) is still uniform. Every later finite stage containing \(\iota_0(D)\) satisfies the distance bound of Section~\hyperlink{j12}{3.4} since it also contains \(\iota(D)\).
\end{theorem}

\smalltopic{A trace-preserving change of parameter in the same block}
Write \(R=1/2\) and

\JSdisplay{E=\{t\in[0,1]:R\in\sigma(H(t))\}.}
The set \(E\) is closed and Lebesgue-null since the two eigenvalue functions of Section~\hyperlink{j12}{3.4} have atomless distributions. Both endpoint values of \(H\) equal \(-R1_6\), so \(0,1\) lie outside \(E\).

Extend a vector evaluation state of the zero fibre of \(\iota_0(D)\) to a state on \(\mathcal Z\). Let \((\pi,\mathcal H,\xi)\) be its GNS representation with cyclic unit vector. For the central coordinate in this separable representation,

\JSdisplay{q=\pi\bigl(\iota_0(t\mapsto t1_6)\bigr)}
choose a probability measure \(\nu\) on \([0,1]\) such that \(1_B(q)=0\) precisely for the Borel sets \(B\) satisfying \(\nu(B)=0\). Take the sum of the spectral measures of a dense sequence of unit vectors with weights \(2^{-j}\), \(j\ge1\).

Partition \([0,1]\) with nodes outside \(E\) and mesh small enough that the oscillation of each \(F\in\mathcal F\) on each subinterval is less than \(\delta\). For \(1/4<s<1/3\) define \(\phi_s\) on each subinterval in coordinates normalized to \([0,1]\) by the polygonal path

\JSdisplay{(0,0),\quad(s,1),\quad
\left(\frac{1+s}{2},0\right),\quad(1,1).}
Each branch covers the full subinterval and their relative widths sum to one. Thus \(\phi_s\) is continuous, fixes every node and preserves Lebesgue measure.

For every interior point \(t\) of a subinterval, \(s\mapsto\phi_s(t)\) has nonzero derivative on each of its at most three branches. In normalized coordinates \(0<u<1\) the three possible values are

\JSdisplay{\frac{u}{s},\quad
1-\frac{2(u-s)}{1-s},\quad
1-\frac{2(1-u)}{1-s}.}
Hence the set of parameters with \(\phi_s(t)\in E\) is Lebesgue-null, and at a node it is empty. By Fubini, for almost every \(s\) we have \(\nu(\phi_s^{-1}(E))=0\). Fix one such \(s\) and put \(\iota(F)=\iota_0(F\circ\phi_s)\). Surjectivity of \(\phi_s\), the fixed endpoints and preservation of measure give the asserted embedding properties.

For this \(h=\iota(H)\) we have

\JSdisplay{\begin{aligned}[c]
\pi(h)\xi&=-R\xi,\\
\ker(\pi(h)-R1)&=\{0\}.
\end{aligned}}
The first equality follows from endpoint evaluation. For the second set \(g(t)=R-\max\sigma(H(t))\). Then \(R1-\pi(h)\ge(g\circ\phi_s)(q)\ge0\). The operator on the right has kernel projection \(1_{\phi_s^{-1}(E)}(q)=0\).

\smalltopic{Distance for a fixed factor and norm separation along the sequence}
Write \(T=\pi(h)\). If \(x^2=0\) and \(xh+hx=0\), then \(\pi(x)\) and \(\pi(x)^*\) take \(\xi\) into \(\ker(T-R1)=\{0\}\). Thus the vector state of \(\xi\) vanishes on \(\mathcal R_x\) and takes value \(-R\) on \(h\). Hence \(\operatorname{dist}(h,\mathcal R_x)=R\). For \(xh+hx\ne0\), by \(x[x,y]+[x,y]x=0\), we get the lower bound

\JSdisplay{\operatorname{dist}(h,\mathcal R_x)
\ge \frac{\left\lVert xh+hx\right\rVert }{2\left\lVert x\right\rVert }>0 .}
By Section~\hyperlink{j8}{4.1} the infimum over \(x\) is zero.

For the assertion about sequences take \(A_n=v_nv_n^*\) and \(B_n=v_n^*v_n\). From \(B_nA_n=v_n^*v_n^2v_n^*\) and \(A_n^2=(A_n-B_n)A_n+B_nA_n\) it follows that

\JSdisplay{\left\lVert v_n\right\rVert ^2\le\left\lVert A_n-B_n\right\rVert +\left\lVert v_n^2\right\rVert .}
Thus \((v_n)\) is bounded and \(\left\lVert B_nA_n\right\rVert \to0\). The squares of \(A_n+B_n\) and \(A_n-B_n\) differ by \(2(A_nB_n+B_nA_n)\to0\). Continuous square-root functional calculus gives

\JSdisplay{A_n\longrightarrow h_+,\qquad B_n\longrightarrow h_- .}
Set \(\zeta_n=\pi(v_n)\xi\). Since \(A_nv_n=v_nB_n\) and \(\pi(h_-)\xi=R\xi\),

\JSdisplay{\begin{aligned}[c]
\left\lVert \zeta_n\right\rVert ^2&\longrightarrow R,\\
(\pi(h_+)-R1)\zeta_n&\longrightarrow0 .
\end{aligned}}
The self-adjoint operator \(\pi(h_+)-R1\) is injective and has dense range. Testing on that range gives \(\zeta_n\rightharpoonup0\). For each fixed \(n\),

\JSdisplay{\lim_m\left\lVert \zeta_n-\zeta_m\right\rVert ^2=\left\lVert \zeta_n\right\rVert ^2+R .}
By \(\left\lVert v_n-v_m\right\rVert \ge\left\lVert \zeta_n-\zeta_m\right\rVert\) the second limit yields the bound \(\sqrt{2R}=1\). If a fixed \(z\in\mathcal Z\) satisfies \(h=zz^*-z^*z\), one even has

\JSdisplay{\begin{aligned}[c]
\liminf_n\left\lVert v_n-z\right\rVert ^2
&\ge R+\left\lVert \pi(z)\xi\right\rVert ^2\\
&=2R+\left\lVert \pi(z)^*\xi\right\rVert ^2 .
\end{aligned}}
Evaluate \(h\) at the vector \(\xi\) to obtain the equality.

\begin{corollary}\leavevmode\label{r25x38}\hypertarget{r25x38}{}\ignorespaces
Let \(X_n,Y_n\in\mathcal Z\) be bounded sequences with \([X_n,Y_n]\to h\) and \(\left\lVert X_n^2\right\rVert \to0\). If \(\left\lVert Y_n\right\rVert \le M\) with \(M>0\), then for the embeddings of \hyperlink{r25x2}{Theorem~4.15} the following also holds for ordinary commutators,

\JSdisplay{\liminf_n\liminf_m\left\lVert X_n-X_m\right\rVert 
\ge\frac{1}{2\sqrt2\,M}.}
\end{corollary}

\smalltopic{Proof for ordinary commutators}
Put \(C_n=[X_n,Y_n]\). We have \(X_nC_n+C_nX_n=[X_n^2,Y_n]\). The hypotheses give \(\left\lVert X_nh+hX_n\right\rVert \to0\), and taking adjoints gives its counterpart for \(X_n^*\). Consider in \(\mathcal H\oplus\mathcal H\) the vectors

\JSdisplay{\omega_n=(\pi(X_n)\xi,\,\pi(X_n)^*\xi).}
Both components are bounded and their images under \(T-R1\) tend to zero in norm. Since \(T-R1\) has dense range, \(\omega_n\rightharpoonup0\). The vector state \(\varphi\) of \(\xi\) satisfies

\JSdisplay{\begin{aligned}[c]
\left\lvert \varphi(C_n)\right\rvert &\le \sqrt2\,M\left\lVert \omega_n\right\rVert ,\\
\left\lvert \varphi(C_n)\right\rvert &\longrightarrow R .
\end{aligned}}
Finally \(\left\lVert \omega_n-\omega_m\right\rVert \le\sqrt2\,\left\lVert X_n-X_m\right\rVert\). With \(n\) fixed, the mixed term in the square of the left side tends to zero. Taking the two lower limits gives a distance of at least \(\liminf_n\left\lVert \omega_n\right\rVert \ge R/(\sqrt2\,M)\) between the factors.

\runinheading{Consequence for the correction in Section~\hyperlink{j22}{12.3}.} For these embeddings one may arrange \(\left\lVert k_n\right\rVert \to0\) and \(d_\tau(\left\lvert k_n\right\rvert )\to0\) simultaneously for \(k_n=h-[v_n,v_n^*]\). For the corresponding factors with \(v_n^2=0\) the distance in \hyperlink{r25x2}{Theorem~4.15} persists. The same conclusion holds for a prescribed embedding \(\iota_0\) whenever there is a representation with both stated properties at \(\pm1/2\).

\subsection{Centre-valued traces and exact distances}
\hypertarget{j34}{}
\topic{Least error under exact anticommutation}
Fix \emph{any} trace-preserving embedding, \(h=\iota_0(H)\) and \(U=e^{4\pi iG}\). Put \(k=\left\lvert h\right\rvert\), \(p=1_{(0,\infty)}(h)\) and \(q=1_{(-\infty,0)}(h)\). Atomlessness gives \(p+q=1\). Without a side condition choose \(B=M\), and for exact commutation with \(U\) choose \(B=\{U\}'\cap M\). Put

\JSdisplay{\begin{aligned}[c]
N&=\{k\}'\cap B,\\
d&=E_{Z(N)}(p-q),\\
e&=1_{(0,\infty)}(\left\lvert d\right\rvert ),\\
\mathcal V&=\{v\in B:hv=-vh\},
\end{aligned}}
where \(E_{Z(N)}:N\to Z(N)\) is the normalized centre-valued trace.

\begin{theorem}\leavevmode\label{r34x3}\hypertarget{r34x3}{}\ignorespaces
For the operator norm and the \(2\)-norm,

\JSdisplay{\begin{aligned}[c]
\min_{v\in\mathcal V}\left\lVert h-\Gamma(v)\right\rVert &=\left\lVert ke\right\rVert ,\\
\min_{v\in\mathcal V}\left\lVert h-\Gamma(v)\right\rVert _2^2&=\tau(k^2\left\lvert d\right\rvert ).
\end{aligned}}
The same square-zero factor attains both minima. In particular,

\JSdisplay{\begin{gathered}[c]
\exists v\in B:\ v^2=0,\quad h=\Gamma(v)\\
\Longleftrightarrow\quad E_{Z(N)}(p)=\tfrac12\,1 .
\end{gathered}}
The criterion also holds for \(h=[x,y]\) with \(x^2=0\), \(x\in B\) and \(y\in M\). Trace-preserving expectation onto \(B\) gives \(h=[x,E_B(y)]\). Section~\hyperlink{j4}{4.1} then produces the square-zero factor of an exact self-commutator in \(B\).

The largest fraction of the full trace that a partial isometry \(w\in pNq\) can pair is

\JSdisplay{\max_w\tau(ww^*+w^*w)=1-\tau(\left\lvert d\right\rvert ).}
\end{theorem}

\smalltopic{Maximal comparison of the positive and negative spectral projections}
The operator \(k\) is central in \(N\). Every \(v\in\mathcal V\) commutes with \(h^2\) and hence with \(k\). Since \(hv=-vh\) interchanges the signs and \(h\) has trivial kernel, \(v=a+b\) decomposes with \(a=pvq\) and \(b=qvp\). Let \(p_0=s(aa^*)\) and \(q_0=s(a^*a)\) be the support projections. Polar decomposition of \(a\) gives \(p_0\sim q_0\) in \(N\). Consequently, for \(r_+=p-p_0\), \(r_-=q-q_0\) and \(r=r_++r_-\),

\JSdisplay{E_{Z(N)}(r)\ \ge\ \left\lvert d\right\rvert  .}
Indeed the common centre-valued trace of \(p_0,q_0\) is bounded by the smaller of the traces of \(p,q\). For \(D_v=h-\Gamma(v)\),

\JSdisplay{\begin{aligned}[c]
r_+D_vr_+&=kr_+ + r_+b^*b r_+,\\
-r_-D_vr_-&=kr_- + r_-bb^* r_- .
\end{aligned}}
The two orthogonal compressions give

\JSdisplay{\begin{aligned}[c]
\left\lVert D_v\right\rVert _2^2&\ge\tau(k^2r)\ge\tau(k^2\left\lvert d\right\rvert ),\\
\left\lVert D_v\right\rVert &\ge\left\lVert kr\right\rVert \ge\left\lVert ke\right\rVert  .
\end{aligned}}
For the second line the central support of \(r\) dominates \(e\) since it is the support of \(E_{Z(N)}(r)\). For central \(k\ge0\) the norm of \(kr\) equals that of the product of \(k\) with the central support of \(r\), by testing against the central spectral projections \(1_{(t,\infty)}(k)\).

By projection comparison using the centre-valued trace \cite[Proposition~9.1.8]{anantharaman-popa}, a partial isometry \(w\in pNq\) exists whose two supports both have trace

\JSdisplay{E_{Z(N)}(p)\wedge E_{Z(N)}(q)}
On the central part where \(E_{Z(N)}(p)\le E_{Z(N)}(q)\), take the entire final support \(p\), and on its complement take the entire initial support \(q\). For \(v_0=k^{1/2}w\) we have \(v_0^2=0\) and \(hv_0=-v_0h\). The remainder projections \(r_+=p-ww^*\) and \(r_-=q-w^*w\) now give exactly

\JSdisplay{\begin{aligned}[c]
h-\Gamma(v_0)&=k(r_+-r_-),\\
E_{Z(N)}(r_++r_-)&=\left\lvert d\right\rvert .
\end{aligned}}
Both the trace and norm formulas follow with equality. An exact square-zero factorization automatically anticommutes with \(h\). Since \(k\) has full support, the minimum vanishes exactly when \(d=0\).

\begin{theorem}\leavevmode\label{r34x23}\hypertarget{r34x23}{}\ignorespaces
For every prescribed embedding and every \(n\ge1\), there exist in \(B=\{U\}'\cap M\) a factor \(v_n\) and a unitary \(L_n\) with

\JSdisplay{\begin{aligned}[c]
v_n^2&=0,\qquad v_nv_n^*=h_+,\\
\left\lVert h-\Gamma(v_n)\right\rVert &\le\tfrac1{2n},\\
\left\lVert L_n T L_n^*-UT\right\rVert &\le\tfrac{\pi}{n}.
\end{aligned}}
The last bound holds simultaneously on all phases. For the embeddings of \hyperlink{r32x1}{Theorem~4.14} even a nonzero intertwiner implementing the exact rotation on any one phase is impossible.
\end{theorem}

\smalltopic{A common factor for all phases at a prescribed mesh size}
Partition \((0,1/2]\) into \(n\) right-closed intervals \(J_j\) of length \(1/(2n)\). In each factor corner \(P_\theta M P_\theta\) the two projections

\JSdisplay{P_\theta 1_{J_j}(h_-),\qquad P_\theta 1_{J_j}(h_+)}
have equal trace \(p_\theta/(2n)\) by Section~\hyperlink{j26}{4.2}. Choose a partial isometry from the first onto the second. Their strong sum over \(\theta,j\) gives a \(w_n\in B\) with initial support \(q\) and final support \(p\). On each initial block \(w_n^*h_+w_n\) and \(h_-\) lie between the same interval endpoints times the block projection. Hence

\JSdisplay{\left\lVert w_n^*h_+w_n-h_-\right\rVert \le\tfrac1{2n}.}
Put \(v_n=h_+^{1/2}w_n\) and \(s_n=w_n+w_n^*\). Both assertions about \(v_n\) follow. The two sign blocks show that the self-adjoint unitary \(s_n\) satisfies \(\left\lVert s_n h s_n+h\right\rVert \le1/(2n)\). For \(L_n=s_nJ\) with the flip matrix \(J\) from Section~\hyperlink{j31}{4.2} the last bound follows from \(JTJ=UT^*\) and \(\left\lVert e^{ia}-e^{ib}\right\rVert \le\left\lVert a-b\right\rVert\) for self-adjoint \(a,b\). Integrating the derivative of \(t\mapsto e^{i(1-t)a}e^{itb}\) gives the exponential estimate.

\begin{corollary}[The fixed embedding]\leavevmode\label{r34x32}\hypertarget{r34x32}{}\ignorespaces
 In the relative case let \(C=W^*(U,k)\). The product distribution of \((U,h)\) in Section~\hyperlink{j26}{4.2} and symmetry of Lebesgue measure give \(E_C(p)=1/2\). If \(Z(C'\cap M)=C\), then \hyperlink{r34x3}{Theorem~4.17} gives an exact square-zero factor in \(\{U\}'\cap M\). For the embeddings of \hyperlink{r32x1}{Theorem~4.14} the projection \(p\) itself belongs to \(Z(C'\cap M)\), since every element of \(pNq\) anticommutes with \(h\) and must vanish. In this case even

\JSdisplay{\begin{aligned}[c]
\operatorname{dist}_{2,\tau}(p,C)&=\tfrac12,\\
\min_{v\in\mathcal V}\left\lVert h-\Gamma(v)\right\rVert &=\tfrac12,\\
\min_{v\in\mathcal V}\left\lVert h-\Gamma(v)\right\rVert _2^2&=\tfrac1{12}.
\end{aligned}}
\end{corollary}

For an unspecified fixed embedding the value of the centre-valued trace remains open. An exact partial isometry \(w\in pNq\) with \(ww^*=p\) and \(w^*w=q\) gives a factor in \(\mathcal Z\) whenever \(k^{1/2}w\in\mathcal Z\) belongs to it.

\hypertarget{j35}{}
\topic{The phase commutant in the Jiang–Su algebra}
Let \(D=Z_{2,3}\), \(A=\mathcal Z\) and \(M=\pi_\tau(A)''\), and let \(\iota:D\to A\) be a unital embedding satisfying \(\tau\iota=\tau_{\mathrm L}\). Use the same \(H\) as in Section~\hyperlink{j12}{3.4}. For the source coordinate and scalar fibre trace write

\JSdisplay{\begin{aligned}[c]
q&=\iota(t\mapsto t1_6),\qquad h=\iota(H),\\
g(t)&=\operatorname{tr}_6(H(t)),\qquad G=g(q),\\
F(t)&=e^{4\pi i g(t)},\qquad U=F(q).
\end{aligned}}
For \(B=A,M\) put \(C_B(u)=\{b\in B:bu=ub\}\). The elements \(u\) considered here are self-adjoint or unitary. As in Section~\hyperlink{j26}{4.2}, denote the phases and their weights by \(S\) and \(p_\theta\),

\JSdisplay{\begin{aligned}[c]
S&=\bigl\{\{\sqrt2-1+r\}:r\in\mathbb Z[1/2]\bigr\},\\
p_\theta&=\tau(1_{\{e^{2\pi i\theta}\}}(U)).
\end{aligned}}
The inner braces in the first line denote fractional part.

\begin{theorem}\leavevmode\label{r35x5}\hypertarget{r35x5}{}\ignorespaces
On a dense \(G_\delta\) set of these embeddings in the point-norm topology,

\JSdisplay{C_A(U)=C_A(G)=C_A(q).}
For any such embedding and arbitrary \(m\ge1\), \(x_j\in C_A(U)\) and \(y_j\in M\),

\JSdisplay{\left\lVert h-\sum_{j=1}^m[x_j,y_j]\right\rVert
\ge \tfrac12 .}
The bound is sharp. In the tracial closure there are also \(X,Y\in C_M(U)\) with \(h=[X,Y]\). Both factors in every such representation lie outside \(A\). The density assertion and \hyperlink{r32x1}{Theorem~4.14} can be imposed simultaneously.
\end{theorem}

\smalltopic{A quantitative commutant equality}
For \(a\in A\) and unitary \(u\in A\) set

\JSdisplay{\begin{gathered}[c]
\omega_u(a)=\sup_{0\le f\le1}\left\lVert [f(u),a]\right\rVert ,\\
f\in C(\mathbb T).
\end{gathered}}
On a dense \(G_\delta\) set we show that

\JSdisplay{\left\lVert [q,a]\right\rVert _{2,\tau}\le\omega_U(a)
\qquad (a\in A).}
For \(a\in C_A(U)\) the right side vanishes. Faithfulness of the trace and \(U\in C^*(1,G)\subseteq C^*(1,q)\) give the claimed equalities.

First fix an embedding \(\iota_0\) with coordinate \(q_0\). Let \(\mathcal P\) be the complete supremum-metric space of continuous maps \(\phi:[0,1]\to[0,1]\) fixing both endpoints and preserving Lebesgue measure \(\lambda\). For

\JSdisplay{\begin{aligned}[c]
\iota_\phi(d)&=\iota_0(d\circ\phi),\\
q_\phi&=\phi(q_0),\qquad U_\phi=F(q_\phi)
\end{aligned}}
we prove both inequalities on a dense \(G_\delta\) set in \(\mathcal P\),

\JSdisplay{\begin{aligned}[c]
\left\lVert [q_0,a]\right\rVert _{2,\tau}&\le\omega_{U_\phi}(a),\\
\left\lVert [q_\phi,a]\right\rVert _{2,\tau}&\le\omega_{U_\phi}(a).
\end{aligned}}
\smalltopic{States detecting the trace and a single coordinate value}
Let \(K\) be the set of states \(\rho\) on \(A\) whose GNS triple \((\pi_\rho,\mathcal H_\rho,\xi_\rho)\) satisfies

\JSdisplay{\pi_\rho(q_0)\xi_\rho=t_\rho\xi_\rho,\qquad 0<t_\rho<1.}
For every \(b\in A_+\) we have \(\tau(b)\le\sup_{\rho\in K}\rho(b)\). Fix a compact interval \(J\subset(0,1)\) of positive length and put \(P_I=1_I(q_0)\in M\). For each mesh partition \(J\) into disjoint subintervals \(I\). Among the states

\JSdisplay{a\longmapsto\frac{\tau(P_IaP_I)}{\tau(P_I)}}
at least one takes a value \(\ge\tau(P_Jb)/\tau(P_J)\) on \(b\). Let the mesh tend to zero and take a subsequence such that the chosen intervals converge to a point \(t\in J\) and the states on \(A\) converge weak-*. The limit state satisfies \(\rho((q_0-t1)^2)=0\) and belongs to \(K\). With \(J\uparrow(0,1)\) the assertion follows since \(q_0\) has Lebesgue distribution.

Choose a countable weak-* dense sequence \((\rho_j)\) in \(K\), using separability of \(A\). Denote the corresponding representations, vectors and coordinate values by \(\pi_j,\xi_j,t_j\). On each separable representation space choose a finite measure \(\nu_j\) on \([0,1]\) satisfying

\JSdisplay{\nu_j(E)=0
\ \Longleftrightarrow\
1_E(\pi_j(q_0))=0 .}
A weighted sum of the spectral measures at a dense sequence of unit vectors suffices.

\smalltopic{Recovering a coordinate value from the phase}
Each open time interval of the path in Section~\hyperlink{j12}{3.4} contains the time interval of a complete dyadic square. For squares of side \(2^{-k}\) these intervals shrink uniformly in length, since the uniform first marginal bounds their mass by \(2^{-k}\). The image contains the whole corresponding square by full support. This holds on each half of the forward and return path. Thus \(F\) is constant on no open interval. By Section~\hyperlink{j26}{4.2} the measure \(F_*\lambda\) is nevertheless concentrated on the countable set

\JSdisplay{\{e^{2\pi i\theta}:\theta\in S\}}
Both properties persist for \(B_0=F\circ\phi_0\) for every \(\phi_0\in\mathcal P\), since a measure-preserving \(\phi_0\) is constant on no interval.

Fix \(j,m\ge1\). For \(\phi\in\mathcal P\) consider the compact set

\JSdisplay{\begin{gathered}[c]
I_{j,m}=\{s\in[0,1]:\left\lvert s-t_j\right\rvert \ge1/m\},\\
B=F\circ\phi,\\
E_{j,m}(\phi)=\{s\in I_{j,m}:B(s)=B(t_j)\}.
\end{gathered}}
The quantity \(\nu_j(E_{j,m}(\phi))\) is upper semicontinuous in \(\phi\). Under uniform convergence each cluster point of points of these sets belongs to the limiting set. We show that its measure is zero somewhere in every neighbourhood of \(\phi_0\).

Choose a partition of arbitrarily small mesh \(<1/m\) with \(t_j\) interior to a cell. In the coordinates \([0,1]\) of each cell fold along the polygonal path of Section~\hyperlink{j32}{4.3},

\JSdisplay{\begin{gathered}[c]
(0,0),\ (r,1),\ ((1+r)/2,0),\ (1,1),\\
\tfrac14<r<\tfrac13 .
\end{gathered}}
Every such \(\psi\) preserves \(\lambda\). For each interior cell point its possible images as \(r\) varies form a nondegenerate interval. With uniform \(r\) its image distribution is absolutely continuous, by the three derivative formulas of Section~\hyperlink{j32}{4.3}.

First choose the parameter in the \(t_j\) cell so that \(z=B_0(\psi(t_j))\) avoids both the countable set of atoms of \((B_0)_*\lambda\) and the finitely many \(B_0\) values at partition nodes. This is possible since \(B_0\) varies on the interval of possible images. Then \(B_0^{-1}(\{z\})\) has Lebesgue measure zero.

Choose the parameters in every other cell uniformly. At each interior point \(s\) of those cells the probability of \(B_0(\psi(s))=z\) is zero. At nodes equality is excluded. Fubini gives zero \(\nu_j\)-measure for the set of hits for almost every choice of parameters. The condition \(\left\lvert s-t_j\right\rvert \ge1/m\) excludes the entire \(t_j\) cell. Thus \(\phi=\phi_0\circ\psi\) has the required property and is arbitrarily close to \(\phi_0\) for a sufficiently fine partition.

Intersecting the open dense conditions \(\nu_j(E_{j,m}(\phi))<1/n\) over \(j,m,n\ge1\) yields, for each \(j\), the exact projection equality

\JSdisplay{\begin{aligned}[c]
z_j&=F(\phi(t_j)),\\
1_{\{z_j\}}(\pi_j(U_\phi))
 &=1_{\{t_j\}}(\pi_j(q_0))=:P_j .
\end{aligned}}
\smalltopic{From spectral projections to a dense \(G_\delta\) set of embeddings}
We have \(P_j\xi_j=\xi_j\). Choose continuous \(0\le f_n\le1\) on the circle with \(f_n(z_j)=1\) and \(f_n\downarrow 1_{\{z_j\}}\). Strong convergence in \(\pi_j\) gives

\JSdisplay{\left\lVert (1-P_j)\pi_j(a)\xi_j\right\rVert 
\le\omega_{U_\phi}(a).}
For \(b=q_0\) or \(b=q_\phi\) the operator \(\pi_j(b)\) on \(P_j\) equals a scalar \(s_j\in[0,1]\). Hence

\JSdisplay{\begin{aligned}[c]
\eta_j&=(1-P_j)\pi_j(a)\xi_j,\\
\pi_j([b,a])\xi_j&=(\pi_j(b)-s_j)\eta_j,\\
\left\lVert \pi_j([b,a])\xi_j\right\rVert &\le\omega_{U_\phi}(a).
\end{aligned}}
Apply the bound for \(\tau\) in the second step to \([b,a]^*[b,a]\) to obtain both inequalities. In particular these changes of parameter satisfy \(C_A(U_\phi)=C_A(q_0)\).

For fixed \(a\in A\) the supremum \(\omega_U(a)\) of continuous functions is lower semicontinuous in the embedding. The left side \(\left\lVert [q,a]\right\rVert _{2,\tau}\) is continuous. The conditions

\JSdisplay{\omega_U(a)>\left\lVert [q,a]\right\rVert _{2,\tau}-1/n}
are open, and dense by the approximation of each initial embedding just proved. Intersect over \(n\ge1\) and a norm-dense sequence in \(A\). Both sides are Lipschitz in \(a\), so the inequality holds throughout \(A\) and proves the commutant equality. The next section gives the distances.

\hypertarget{j36}{}
\topic{Exact distances in operator norm and tracial norms}
Write \(\left\lVert a\right\rVert _{p,\tau}=\tau(\left\lvert a\right\rvert ^p)^{1/p}\) for \(1\le p<\infty\) and \(\left\lVert a\right\rVert _{\infty,\tau}=\left\lVert a\right\rVert\). For an embedding from \hyperlink{r35x5}{Theorem~4.20} put \(C=C_A(U)\). For \emph{every} \(1\le p\le\infty\),

\JSdisplay{\begin{aligned}[c]
\inf_{k\in\operatorname{span}[C,M]}
     \left\lVert h-k\right\rVert _{p,\tau}&=\left\lVert G\right\rVert _{p,\tau},\\
\min_{w\in C,\ w^2=0}
     \left\lVert h-[w,w^*]\right\rVert _{p,\tau}&=\left\lVert G\right\rVert _{p,\tau}.
\end{aligned}}
Here \(\operatorname{span}[C,M]\) denotes finite sums of \([x,y]\) with \(x\in C\) and \(y\in M\). A single factor \(w\in\iota(D)\) attains every minimum. In particular,

\JSdisplay{\begin{aligned}[c]
\left\lVert G\right\rVert &=\tfrac12,\\
\left\lVert G\right\rVert _{2,\tau}^2
 &=\tfrac14\sum_{\theta\in S}p_\theta\theta(1-\theta)>0 .
\end{aligned}}
\smalltopic{Trace-preserving expectation and a common minimizer}
Let \(E:M\to W^*(q)\) be the trace-preserving conditional expectation. Testing against \(f(q)\) under \(\tau\) gives \(E(h)=G\) from the fibre trace of \(H\). By \(xq=qx\) and cyclicity, \(E([x,y])=0\) for each \(y\in M\). A trace-preserving expectation is contractive in all the indicated norms. Here this also follows from \(L^p\) duality by testing against functions of \(q\). This gives the lower bound. Write \(H=\operatorname{diag}(x-1/2,y-1/2)\otimes1_3\) as in Section~\hyperlink{j12}{3.4} and put \(d=(x-y)/2\). The factor

\JSdisplay{\begin{aligned}[c]
w&=\iota\bigl((\sqrt{d_+}\,e_{12}
            +\sqrt{d_-}\,e_{21})\otimes1_3\bigr),\\
w^2&=0,\qquad [w,w^*]=h-G
\end{aligned}}
vanishes at both endpoint fibres and belongs to \(C\). The formula for \(\left\lVert G\right\rVert _{2,\tau}^2\) follows from the branch weights \(p_\theta\theta\) and \(p_\theta(1-\theta)\) of Section~\hyperlink{j26}{4.2}, which also determined \(\sigma(G)=[-1/2,1/2]\).

In the larger \(C_M(U)\) the element \(h\) has zero centre-valued trace because it is uniform on each phase block. Wang’s theorem \cite[Theorem~1.1]{wang} gives an exact ordinary commutator in \(C_M(U)\). For arbitrary \(h=[X,Y]\) and \(X,Y\in M\), subtracting commutators with one factor in \(C\) also yields

\JSdisplay{\operatorname{dist}(X,C)\operatorname{dist}(Y,C)
\ge\tfrac14 .}
For \(h=[Z,Z^*]\) one even has \(\operatorname{dist}(Z,C)\ge1/\sqrt2\). Indeed, for each \(b\in C\) subtracting the mixed terms leaves \([Z-b,(Z-b)^*]\) with norm bound \(\left\lVert Z-b\right\rVert ^2\).

\begin{corollary}[The originally prescribed \(h\)]\leavevmode\label{r36x11}\hypertarget{r36x11}{}\ignorespaces
 Fix any embedding \(\iota_0\) with \(q_0,h,G,U\) as above. There are unitaries \(U_n\in C^*(1,q_0)\) with the same tracial distribution as \(U\) and

\JSdisplay{\begin{aligned}[c]
U_n&\longrightarrow U\quad\text{in norm},\\
C_A(U_n)&=C_A(q_0)\qquad(n\ge1).
\end{aligned}}
Thus for the \emph{same \(h=\iota_0(H)\)} and every \(n\),

\JSdisplay{\inf_{k\in\operatorname{span}[C_A(U_n),M]}
  \left\lVert h-k\right\rVert =\tfrac12 .}
The distances in operator norm for two factors from \(C_M(U_n)\) nevertheless tend to zero. For the original phase \(U\) exact equality is already possible in the tracial closure.
\end{corollary}

\smalltopic{Separation of the two distances for fixed \(h\)}
Take admissible \(\phi_n\) from the proof of \hyperlink{r35x5}{Theorem~4.20} with \(\phi_n\to\mathrm{id}\) uniformly and put

\JSdisplay{\begin{aligned}[c]
U_n&=F(\phi_n(q_0)),\\
h_n&=\iota_0(H\circ\phi_n).
\end{aligned}}
The \(\phi_n\) preserve \(\lambda\), so the \(U_n\) all have the same tracial distribution. The commutant equality and the calculation with \(q_0\) hold for the original \(h\) with the same minimizer for all \(n\) and all tracial norms. In \(C_M(U_n)\) we have \(h_n=[X_n,Y_n]\) by Section~\hyperlink{j28}{4.2}. Consequently,

\JSdisplay{\left\lVert h-[X_n,Y_n]\right\rVert =\left\lVert h-h_n\right\rVert \longrightarrow0 .}
\begin{corollary}[Approximating factors]\leavevmode\label{r36x21}\hypertarget{r36x21}{}\ignorespaces
 Fix any embedding and put \(Q=C_M(q)\). For every norm-bounded sequence \(v_n\in M\) with \(v_n^2=0\) and \(\Gamma(v_n)=[v_n,v_n^*]\to h\) in operator norm,

\JSdisplay{\operatorname{dist}_{2,\tau}(v_n,Q)
\longrightarrow \tfrac1{2\sqrt2}.}
For embeddings from \hyperlink{r35x5}{Theorem~4.20} one can choose \(v_n\in A\) simultaneously so that

\JSdisplay{\begin{aligned}[c]
\left\lVert [U,v_n]\right\rVert &\longrightarrow0,\\
\operatorname{dist}_{2,\tau}(v_n,C_M(U))&\longrightarrow0,\\
\operatorname{dist}_{2,\tau}(v_n,C_A(U))
 &\longrightarrow\tfrac1{2\sqrt2},\\
\operatorname{dist}(v_n,C_A(U))
 &\longrightarrow\tfrac1{\sqrt2}.
\end{aligned}}
The two positive limits equal the respective limits of \(\left\lVert v_n\right\rVert _{2,\tau}\) and \(\left\lVert v_n\right\rVert\).
\end{corollary}

\smalltopic{The component of a factor in the source coordinate’s commutant}
Let \(E_Q:M\to Q\) be the trace-preserving expectation. For every norm-bounded sequence \(b_n\in M\) we show

\JSdisplay{\begin{gathered}[c]
\left\lVert hb_n+b_nh\right\rVert _{2,\tau}\to0\\
\Longrightarrow\quad \left\lVert E_Q(b_n)\right\rVert _{2,\tau}\to0.
\end{gathered}}
Write \(h=a_1(q)E_1+a_2(q)E_2\) using the two eigenvalue functions and the orthogonal matrix projections in \(Q\) from Section~\hyperlink{j32}{4.3}. For \(c_{ij,n}=E_i E_Q(b_n)E_j\),

\JSdisplay{\begin{aligned}[c]
D_n&=E_Q(hb_n+b_nh),\\
(a_i+a_j)(q)c_{ij,n}&=E_iD_nE_j .
\end{aligned}}
For \(i=j\) the zero set of \(2a_i\) is Lebesgue-null by Section~\hyperlink{j12}{3.4}. For \(i\ne j\), the quantity \(a_i+a_j=2g\) is nonzero almost everywhere because all phases in \(S\) are irrational. Thus the trace of \(1_{[0,\delta]}(\left\lvert a_i+a_j\right\rvert (q))\) tends to zero as \(\delta\downarrow0\). On this projection uniform norm boundedness bounds the \(2\)-norm of \(c_{ij,n}\) by a constant times the square root of the support trace. On the complement division by \(a_i+a_j\) costs at most \(1/\delta\) in norm. First taking \(n\to\infty\) and then \(\delta\downarrow0\) gives \(c_{ij,n}\to0\) in \(2\)-norm.

If \(v_n^2=0\) then \(\Gamma(v_n)v_n+v_n\Gamma(v_n)=0\) and \(v_n^*v_n=(\Gamma(v_n))_-\). Hence

\JSdisplay{\begin{gathered}[c]
\left\lVert v_n\right\rVert _{2,\tau}^2\to\tau(h_-)=\tfrac18,\\
\operatorname{dist}_{2,\tau}(v_n,Q)^2\\
=\left\lVert v_n\right\rVert _{2,\tau}^2-\left\lVert E_Q(v_n)\right\rVert _{2,\tau}^2 .
\end{gathered}}
Take the factors of Section~\hyperlink{j26}{4.2} with \(\left\lVert v_n\right\rVert =1/\sqrt2\) and \(\left\lVert [U,v_n]\right\rVert \to0\). On finitely many atom projections \(P_\theta\) of \(U\) all blocks \(P_\theta v_nP_\eta\) with \(\theta\ne\eta\) tend to zero in norm, by dividing the corresponding block of \([U,v_n]\) by the difference of the phases. Together the blocks with an index in the remainder have \(2\)-norm at most \(2\sup_n\left\lVert v_n\right\rVert\) times the square root of the remaining trace. Exhausting the atoms gives

\JSdisplay{\left\lVert v_n-\sum_\theta P_\theta v_nP_\theta
\right\rVert_{2,\tau}\longrightarrow0 .}
The sum belongs to \(C_M(U)\). Distinct block positions are orthogonal for the \(L^2\) inner product. For embeddings from \hyperlink{r35x5}{Theorem~4.20} we have \(C_A(U)\subseteq Q\). The first claim gives the lower \(2\)-distance bound and comparison with zero gives the upper bound. In operator norm, subtracting the mixed commutator terms gives, for each \(z\in A\),

\JSdisplay{\operatorname{dist}(z,C_A(U))^2
   +\left\lVert h-\Gamma(z)\right\rVert \ge\tfrac12 .}
This yields the final limit.

\hypertarget{j37}{}
\topic{The original phase of the fixed embedding}
Retain the original \(h,G,U\) and set

\JSdisplay{C=C_A(U),\qquad W=W^*(C)\subseteq M.}
Let \(T_W\) denote the normalized centre-valued trace on \(W\). For \(\theta\in S\) let

\JSdisplay{\begin{aligned}[c]
P_\theta&=1_{\{e^{2\pi i\theta}\}}(U),\\
Q_\theta&=1_{\{(\theta-1)/2\}}(G).
\end{aligned}}
\begin{theorem}\leavevmode\label{r37x4}\hypertarget{r37x4}{}\ignorespaces
For each fixed embedding the following central element of \(W\) gives the exact error in every finite tracial norm,

\JSdisplay{\begin{aligned}[c]
b&=T_W(G)=T_W(h),\\
b&=\tfrac12\sum_{\theta\in S}
  \bigl(\theta P_\theta-T_W(Q_\theta)\bigr).
\end{aligned}}
The series converges strongly over orthogonal central blocks. For \(1\le p<\infty\),

\JSdisplay{\begin{aligned}[c]
\inf_{x,y\in C}\left\lVert h-[x,y]\right\rVert _{p,\tau}
  &=\left\lVert b\right\rVert _{p,\tau},\\
\inf_{k\in\operatorname{span}[C,M]}\left\lVert h-k\right\rVert _{p,\tau}
  &=\left\lVert b\right\rVert _{p,\tau}.
\end{aligned}}
The following three conditions are therefore equivalent.

\JSdisplay{\begin{gathered}[c]
T_W(Q_\theta)=\theta P_\theta\quad(\theta\in S),\\
h=[X,Y]\quad\text{for certain }X,Y\in W,\\
\exists\,(x_n),(y_n)\subset C:\\
\left\lVert [x_n,y_n]-h\right\rVert _{2,\tau}\to0,\\
\sup_n(\left\lVert x_n\right\rVert +\left\lVert y_n\right\rVert )<\infty .
\end{gathered}}
\end{theorem}

\smalltopic{Attaining or approximating the infimum with one commutator}
We have \(h,G\in C\) and \(h-G=[w,w^*]\) with \(w\in C\) from Section~\hyperlink{j36}{4.4} independently of \hyperlink{r35x5}{Theorem~4.20}. Thus \(T_W(h)=T_W(G)\). The \(P_\theta\) are central in \(W\), sum strongly to one in \(M\) and satisfy by Section~\hyperlink{j26}{4.2}

\JSdisplay{P_\theta G=\tfrac12(\theta P_\theta-Q_\theta).}
For the trace-preserving expectation \(E_W:M\to W\), the map \(T_W E_W\) is the trace-preserving expectation onto \(Z(W)\). It annihilates every \([x,y]\) with \(x\in W\) and \(y\in M\). Its contractivity gives all the lower bounds. Since \(T_W(h-b)=0\), by \cite[Theorem~1.1]{wang} we have \(h-b=[X,Y]\) for \(X,Y\in W\). Thus in \(W\) even for \(p=\infty\) a single commutator attains the distance \(\left\lVert b\right\rVert _{p,\tau}\).

By Kaplansky density there are uniformly norm-bounded sequences in \(C\) with \(x_n\to X\) and \(y_n\to Y\) strongly-* in the standard representation. Boundedness gives \([x_n,y_n]\to h-b\) in \(2\)-norm and hence in every finite tracial norm. For \(p>2\) take \(\left\lVert a\right\rVert _{p,\tau}^p\le\left\lVert a\right\rVert ^{p-2}\left\lVert a\right\rVert _{2,\tau}^2\). This proves the theorem.

In \(C_M(U)\) the centre-valued trace of \(Q_\theta\) always equals \(\theta P_\theta\). For embeddings from \hyperlink{r35x5}{Theorem~4.20} the element \(G\) belongs to the centre of \(W\), so \(b=G\). These values account for the different distances for the same phase.

\runinheading{Operator norm in \(A\).} For the linear span of commutators with one factor in \(C\) there is also an exact formula at the original phase. Set

\JSdisplay{\begin{aligned}[c]
\mathcal S_C=\{\rho\in S(A):\
 &\rho(xa)=\rho(ax)\\
 &\text{for }x\in C,\ a\in A\}.
\end{aligned}}
Then

\JSdisplay{\inf_{k\in\operatorname{span}[C,A]}\left\lVert h-k\right\rVert 
   =\max_{\rho\in\mathcal S_C}\left\lvert \rho(G)\right\rvert .}
\smalltopic{A state test in operator norm}
Every state in \(\mathcal S_C\) annihilates the stated span, and \(\rho(h)=\rho(G)\) since \(h-G=[w,w^*]\). Conversely, if the distance is positive, separate \(h\) from the closed linear span by Hahn–Banach. The span is self-adjoint and \(h\) is self-adjoint, so the separating functional may be taken Hermitian of norm one. It is invariant under conjugation by every unitary in \(C\). Uniqueness of the Jordan decomposition gives the same invariance for both positive parts. Each nonzero part, normalized, is a state in \(\mathcal S_C\) since \(C\) is spanned by its unitaries. Their norms sum to one, giving the upper bound as in the trace formula \cite[Proposition~1.1]{paulsen-traces}. Weak-* compactness and \(\tau\in\mathcal S_C\) give attainment.

One may restrict to states with a single phase value. The maximizers of the larger of the maxima for \(G\) and \(-G\) form a nonempty compact face of \(\mathcal S_C\). Choose an extreme point \(\rho\) of that face. It is extreme also in \(\mathcal S_C\). For \(0\le f\le1\) in \(C^*(1,U)\) decompose it into the positive functionals associated with \(f\) and \(1-f\),

\JSdisplay{a\longmapsto \rho(f^{1/2}af^{1/2}).}
By \(f\in Z(C)\) both are \(C\)-central and sum to \(\rho\). Each nonzero part must equal \(\rho\) after normalization. Thus \(\rho(f^2)=\rho(f)^2\) and the distribution of \(U\) is a point mass. The norm distance equals \(1/2\) if and only if for some \(\rho\in\mathcal S_C\) and \(\varepsilon\in\{-1,1\}\),

\JSdisplay{\rho\bigl((G-\tfrac{\varepsilon}{2}1_A)^2\bigr)=0 .}
Such a state cannot be represented normally in the tracial GNS representation. It gives the entire mass to the phase value \(1\), whereas the spectral projection of \(U\) for \(1\) vanishes in \(M\). The equivalence follows from \(-1/2\le G\le1/2\) and attainment by a state.

For the arbitrarily chosen initial embedding the branch weights in the centre of \(W\) remain to be evaluated.

\hypertarget{j38}{}
\topic{All powers of the phase}
\begin{theorem}\leavevmode\label{r38x0}\hypertarget{r38x0}{}\ignorespaces
The dense \(G_\delta\) set of \hyperlink{r35x5}{Theorem~4.20} may be chosen so that for every \(m\in\mathbb Z\setminus\{0\}\) simultaneously,

\JSdisplay{C_A(U^m)=C_A(q).}
The norm distance \(1/2\) of Section~\hyperlink{j36}{4.4} therefore holds for each power. Even allowing a different exponent \(m_j\ne0\) in each summand gives the same lower bound for the fixed \(h\) of this embedding.

For \emph{every} initial embedding, without a genericity assumption, put in the tracial closure

\JSdisplay{B_n=C_M(U^{2^n}),\qquad n\ge0 .}
Then

\JSdisplay{\begin{gathered}[c]
B_0\subsetneq B_1\subsetneq B_2\subsetneq\cdots,\\
\overline{\bigcup_{n\ge0} B_n}^{\,\mathrm{strong}}=M .
\end{gathered}}
Write \(\alpha=\sqrt2-1\) and \(\lambda_n=e^{2\pi i2^n\alpha}\). The exact rate at which the normalized powers approach the unit in \(2\)-norm is

\JSdisplay{\begin{aligned}[c]
\left\lVert \overline{\lambda_n}U^{2^n}-1\right\rVert _{2,\tau}
 &=2^{-n/2},\\
\left\lVert \overline{\lambda_n}U^{2^n}-1\right\rVert &=2 .
\end{aligned}}
\end{theorem}

\smalltopic{Commutants for several continuous phase functions}
The proof of \hyperlink{r35x5}{Theorem~4.20} requires only that the continuous \(F:[0,1]\to\mathbb T\) be nonconstant on every open subinterval. Its image measure enters only in choosing a value outside its atoms, of which every finite measure has at most countably many. Thus the proof works for every such function and, by intersecting the dense \(G_\delta\) sets, for any prescribed countable family. On the parameter space \(\mathcal P\) it also applies to every unital separable \(C^*\)-algebra with faithful normalized trace and each self-adjoint coordinate \(q_0\) having Lebesgue distribution on \([0,1]\).

Apply this to \(F_m(t)=e^{4\pi i m g(t)}\) for \(m\ne0\). If \(F_m\) were constant on an interval, the continuous function \(F\) would take only finitely many values there and would be constant. Consequently \hyperlink{r35x5}{Theorem~4.20} gives all the equalities simultaneously. For a fixed initial embedding the \(U_n\) of \hyperlink{r36x11}{Corollary~4.21} can likewise be chosen so that every nonzero power has the same commutant \(C_A(q_0)\).

\smalltopic{Dyadic phase blocks in the tracial closure}
The spectral projections \(P_\theta\) of \(U\) sum strongly to one. For \(\theta,\eta\in S\) the elements \(P_\theta\) and \(P_\eta\) belong to one spectral block of \(U^{2^n}\) exactly when \(2^n(\theta-\eta)\in\mathbb Z\). Thus for every finite set \(K\subset S\) some \(n\) satisfies

\JSdisplay{P_K M P_K\subseteq B_n,\qquad
P_K=\sum_{\theta\in K}P_\theta .}
For \(K\uparrow S\) we have \(P_K aP_K\) strongly converging to \(a\) for every \(a\in M\). The inclusion \(B_n\subseteq B_{n+1}\) is strict. For \(\theta\in S\) choose the phase \(\eta=\{\theta+2^{-n-1}\}\). In the factor \(M\) there is a nonzero operator in \(P_\theta M P_\eta\). It commutes with \(U^{2^{n+1}}\) and its commutator with \(U^{2^n}\) is a nonzero scalar multiple of itself.

In the distribution of Section~\hyperlink{j12}{3.4} each of the \(2^j\) phases at level \(j\) has weight \(2^{-2j-1}\). After multiplying the exponent by \(2^n\), the roots of unity sum to zero for \(j>n\). For \(j\le n\) all coincide at \(\lambda_n\). Hence

\JSdisplay{\begin{aligned}[c]
\overline{\lambda_n}\tau(U^{2^n})
 &=\sum_{j=0}^n2^{-j-1}\\
 &=1-2^{-n-1}.
\end{aligned}}
Expansion gives the \(2\)-norm formula. Since \(S\) is dense and every phase has positive trace, the spectrum of each power is the full unit circle. This gives operator norm two. The trace of the largest individual block is

\JSdisplay{\tau(1_{\{\lambda_n\}}(U^{2^n}))
 =1-\tfrac1{3\cdot2^n}.}
Indeed for \(j>n\) precisely \(2^n\) of the \(2^j\) phases give \(\lambda_n\). The remaining blocks together have at most one third of the total trace, so the stated block is the largest.

\hypertarget{j45}{}
\topic{A polynomial trace test for the fixed embedding}
For \(B=M\) or \(B=C_M(U)\) put

\JSdisplay{\begin{gathered}[c]
N=\{\left\lvert h\right\rvert \}'\cap B,\\
p=1_{(0,\infty)}(h),\qquad q=1-p.
\end{gathered}}
Let \((a_j)_{j\ge1}\) be norm-dense in the self-adjoint unit ball of \(A\). All inputs to the following recursion are in \(A\). Write \(D(x)=hx+xh\), \(C(x)=Ux-xU\) and \(C^\dagger(x)=U^*x-xU^*\). Define

\JSdisplay{\begin{aligned}[c]
K_M&=\mathrm{id}-D^2,\\
K_{C_M(U)}&=\mathrm{id}-(D^2+C^\dagger C)/5,\\
b_{nj}&=\tau\!\left(a_j K_B^n(a_j)\right).
\end{aligned}}
Here \(D^2=D\circ D\). Each value thus requires only finitely many mixed tracial moments. For each fixed \(j\) the numbers \(b_{nj}\) are nonincreasing and belong to \([0,1]\).

\begin{theorem}\leavevmode\label{r45x5}\hypertarget{r45x5}{}\ignorespaces
With \(T_N\) the normalized centre-valued trace of \(N\) we have

\JSdisplay{\begin{aligned}[c]
\Lambda_B(h)&=\sup_j\lim_{n\to\infty} b_{nj}\\
 &=1-\tau\!\left(\left\lvert 2T_N(p)-1\right\rvert \right).
\end{aligned}}
Hence two unitaries satisfying \(h=uv-vu\) exist in \(B\) precisely when \(\Lambda_B(h)=1\). Reversing the order gives, for \emph{every} embedding considered,

\JSdisplay{\lim_{n\to\infty}\sup_j b_{nj}=1 .}
For the embeddings of \hyperlink{r32x1}{Theorem~4.14}, however, \(\Lambda_B(h)=0\). The criterion expresses the answer for the initially prescribed trace-preserving embedding in terms of its own tracial moments. Section~\hyperlink{j12}{3.4} does not yet determine the numerical value of this limit.
\end{theorem}

\smalltopic{Projection onto the anticommuting vectors}
On \(L^2(M,\tau)\) the operator \(D\) is self-adjoint with \(\left\lVert D\right\rVert \le2\left\lVert h\right\rVert =1\). The Hilbert space adjoint of \(C\) is \(C^\dagger\), and \(\left\lVert C\right\rVert \le2\). Thus \(K_B\) is a positive Hilbert space contraction. Its powers converge strongly to the orthogonal projection \(\Pi_B\) onto the solutions of \(h\xi=-\xi h\) in \(L^2(B,\tau)\). In the relative case the positive form at eigenvalue one must satisfy both \(D\xi=0\) and \(C\xi=0\).

Anticommutation implies commutation with \(\left\lvert h\right\rvert\). Since \(h\) has trivial kernel in \(M\), the required vectors lie precisely in the two orthogonal corners

\JSdisplay{pL^2(N)q\ \oplus\ qL^2(N)p.}
For \(a\in M\) the trace-preserving expectation \(E_N:M\to N\) therefore gives

\JSdisplay{\Pi_B(a)=pE_N(a)q+qE_N(a)p.}
Taking the inner product with \(a\) gives \(\left\lVert \Pi_B(a)\right\rVert _2^2\) in the limit. For a contraction \(a=a^*\) the two corner terms are adjoints. The support traces of a contraction \(z\in pNq\) bound \(\tau(z^*z)\) by \(\tau(T_N(p)\wedge T_N(q))\). Projection comparison in \(N\) gives a partial isometry \(v\in pNq\) attaining the bound (Section~\hyperlink{j34}{4.4}). The self-adjoint contraction \(v+v^*\) attains twice that value. Kaplansky density and norm density of the \(a_j\) give the same supremum from \(A\). Since \(T_N(q)=1-T_N(p)\), the formula follows. By \hyperlink{r40x0}{Theorem~4.27} it is equivalent to the condition on two unitary factors.

For fixed \(n\) use the self-adjoint unitaries \(J_m\in C_M(U)\) from the proof of \hyperlink{r34x23}{Theorem~4.18}. They satisfy \(\left\lVert hJ_m+J_mh\right\rVert \to0\). From \(0\le1-t^n\le n(1-t)\) for \(0\le t\le1\) it follows that

\JSdisplay{0\le1-\langle K_B^n J_m,J_m\rangle
 \le n\left\lVert D J_m\right\rVert _2^2.}
First take \(m\to\infty\) and for fixed \(n\) approximate in \(2\)-norm by self-adjoint contractions from \(A\). Then already in each individual row \(\sup_j b_{nj}=1\).

\runinheading{Measurements confined to the source block.} For \(a\) from \(\iota_0(Z_{2,3})\) we have \(\Pi_B(a)=0\), more generally for every \(a\) in the commutant of the source coordinate \(\iota_0(t\mapsto t1_6)\) in \(M\). This space reduces \(D\). There the four blocks of \(D\) act by the functions \(a_i(t)+a_j(t)\) of Section~\hyperlink{j32}{4.3}. Their zero sets are Lebesgue-null. The relative solution space is contained in the absolute one. A test of the full tracial closure therefore also requires mixed moments with elements outside the source block.

\subsection{Unitary factors and sharp radii}
\hypertarget{j39}{}
\topic{Norm approximation by a commutator of two unitaries}
Let \(A=\mathcal Z\), \(M=\pi_\tau(A)''\), and let \(h=h^*\in A\) be uniformly distributed on \([-1/2,1/2]\) with respect to \(\tau\). In particular, we may fix \(h=\iota_0(H)\) from Section~\hyperlink{j12}{3.4} at the outset. Write \([x,y]=xy-yx\), \(\Gamma(w)=[w,w^*]\), and \(R=\left\lVert h\right\rVert =1/2\).

\begin{theorem}\leavevmode\label{r39x1}\hypertarget{r39x1}{}\ignorespaces
There exist unitaries \(u_n,v_n\in A\) whose additive commutators are self-adjoint and satisfy

\JSdisplay{\begin{aligned}[c]
[u_n,v_n]&\longrightarrow h\quad\text{in norm},\\
\left\lVert u_n-1\right\rVert ,\ \left\lVert v_n+\mathrm i1\right\rVert 
 &\le r_*=\sqrt{2-\sqrt3}.
\end{aligned}}
The common radius \(r_*\) is optimal. For the fixed example in Section~\hyperlink{j12}{3.4} we can also achieve \(\left\lVert [U,u_n]\right\rVert +\left\lVert [U,v_n]\right\rVert \to0\), where \(U=e^{4\pi\mathrm iG}\) is the phase from Section~\hyperlink{j26}{4.2}.
\end{theorem}

\runinheading{Exact distance.} For \(0\le r\le2\) set

\JSdisplay{m(r)=
\begin{cases}
r\sqrt{1-r^2/4}, &r\le\sqrt2,\\
1,&r\ge\sqrt2 .
\end{cases}}
Let \(d_p(r,s)\) be the infimum of \(\left\lVert h-[u,v]\right\rVert _{p,\tau}\) over all \(u,v\in\mathcal U(A)\) satisfying \(\left\lVert u-1\right\rVert \le r\) and \(\left\lVert v+\mathrm i1\right\rVert \le s\). Put \(c=2m(r)m(s)\). For the operator norm and for \(1\le p<\infty\) we have

\JSdisplay{\begin{aligned}[c]
d_\infty(r,s)&=(R-c)_+,\\
d_p(r,s)^p&=\frac{2}{p+1}(R-c)_+^{p+1}
.
\end{aligned}}
The same values hold if we also require \([u,v]=[u,v]^*\) or allow factors in \(M\).

\smalltopic{Two unitaries from a square-zero factor}
First let \(w\) be an element of a unital \(C^*\)-algebra satisfying \(w^2=0\), \(k=\Gamma(w)\), and \(K=\left\lVert w\right\rVert ^2>0\). The positive elements \(ww^*\) and \(w^*w\) are orthogonal. Multiplying out the expressions for the self-adjoint contractions

\JSdisplay{a=\frac{w+w^*}{\sqrt K},\qquad
b=\frac{\mathrm i(w-w^*)}{\sqrt K}}
gives

\JSdisplay{\begin{aligned}[c]
a^2=b^2&=\left\lvert k\right\rvert /K,\qquad ab=-ba,\\
[a,b]&=-2\mathrm i k/K .
\end{aligned}}
Both squares commute with \(a,b\). Hence for \(0\le\sigma,\delta\le1\) the following elements are unitary,

\JSdisplay{\begin{aligned}[c]
u_\sigma&=(1-\sigma^2 a^2)^{1/2}
                  +\mathrm i\sigma a,\\
v_\delta&=-\mathrm i(1-\delta^2 b^2)^{1/2}
                  +\delta b .
\end{aligned}}
and \(\left\lVert a\right\rVert =\left\lVert b\right\rVert =1\) gives the identities

\JSdisplay{\begin{aligned}[c]
[u_\sigma,v_\delta]&=(2\sigma\delta/K)k,\\
\left\lVert u_\sigma-1\right\rVert &=\ell(\sigma),\\
\left\lVert v_\delta+\mathrm i1\right\rVert &=\ell(\delta),\\
\ell(t)&=\sqrt{2-2\sqrt{1-t^2}} .
\end{aligned}}
For \(2\sigma\delta=K\) we recover \(k\) itself. For \(K=R=1/2\) we may take \(\sigma=\delta=1/2\) and \(\ell(1/2)=r_*\). For each fixed embedding, Section~\hyperlink{j26}{4.2} gives \(w_n^2=0\), \(w_nw_n^*=h_+\), and \(\Gamma(w_n)\to h\) with \(\left\lVert [U,w_n]\right\rVert \to0\). Continuous functional calculus on the common bounded spectral intervals preserves asymptotic commutation of both new factors with \(U\). For an arbitrary uniformly distributed \(h\) we may use the factors from Section~\hyperlink{j8}{4.1}.

\smalltopic{Lower bound and spectral truncation}
If a unitary \(u\) has distance at most \(r\le\sqrt2\) from \(1\), its spectrum lies on the arc of half-angle \(\theta=2\arcsin(r/2)\). The disk of radius \(\sin\theta=m(r)\) centered at \(\cos\theta\) contains this arc. For \(r\ge\sqrt2\) we take the closed unit disk. Rotation gives the same estimate for \(v\). Subtracting the two scalar centers gives, for every admissible pair,

\JSdisplay{\left\lVert [u,v]\right\rVert \le 2m(r)m(s)=c .}
The trace-preserving conditional expectation onto \(W^*(h)\) sends each operator of norm at most \(c\) to a function of absolute value at most \(c\). Contractivity in each tracial norm yields

\JSdisplay{\left\lVert h-[u,v]\right\rVert _{p,\tau}\ge\left\lVert (\left\lvert h\right\rvert -c)_+\right\rVert _{p,\tau}.}
For \(c>0\) put \(K=\min(R,c)\) and truncate the absolute value of the self-commutator at \(K\) for the factors \(w_n\) above. With \(k_n=\Gamma(w_n)\) we obtain

\JSdisplay{\begin{aligned}[c]
f(t)&=\sqrt{\min(t,K)/t}\quad(t>0),\\ f(0)&=1,\\
w'_n&=f(\left\lvert k_n\right\rvert )w_n,\\
\Gamma(w'_n)&=\operatorname{sgn}(k_n)\min(\left\lvert k_n\right\rvert ,K).
\end{aligned}}
We have \((w'_n)^2=0\) and \(\left\lVert w'_n\right\rVert ^2=K\). Choose \(\sigma\le m(r)\) and \(\delta\le m(s)\) with \(2\sigma\delta=K\). The unitaries just constructed satisfy the radius bounds. Their commutators converge to the continuous functional calculus of \(h\) truncated at \([-K,K]\). For \(c=0\) the zero commutator suffices. Integration against Lebesgue measure gives the two distance formulas. The smallest common radius satisfying \(d_\infty(r,r)=0\) is determined by \(2m(r)^2=1/2\).

\hypertarget{j40}{}
\topic{When two unitary factors suffice for exact representation}
\begin{theorem}\leavevmode\label{r40x0}\hypertarget{r40x0}{}\ignorespaces
Let \(B\) be a finite von Neumann algebra and let \(k=k^*\in B\) satisfy \(\left\lVert k\right\rVert \le2\). Then

\JSdisplay{\begin{gathered}[c]
k=[u,v]\quad\text{for }u,v\in\mathcal U(B)\\
\Longleftrightarrow\\
k=[w,w^*]\quad\text{for }w\in B,\ w^2=0 .
\end{gathered}}
\end{theorem}

For our fixed \(h\) take \(B=M\) or \(B=C_M(U)=\{U\}'\cap M\). Put \(N=\{\left\lvert h\right\rvert \}'\cap B\) and \(p=1_{(0,\infty)}(h)\). By \hyperlink{r34x3}{Theorem~4.17} the precise criterion for \textbf{two unitary factors in \(B\)} is

\JSdisplay{T_N(p)=\tfrac12\,1 ,}
where \(T_N\) is the normalized center-valued trace on \(N\). For the dense \(G_\delta\) set in \hyperlink{r32x1}{Theorem~4.14} there is no exact pair of unitary factors even in \(M\). The norm approximation in \(A\) still follows from \hyperlink{r39x1}{Theorem~4.26}.

\smalltopic{Reversing the sign on the kernel of the sum}
Given a square-zero \(w\), Section~\hyperlink{j39}{4.5} supplies the unitary pair when \(K=\left\lVert k\right\rVert \le2\). For \(k=0\) we may use scalar unitaries. Conversely, suppose \(k=[u,v]=k^*\) and put

\JSdisplay{P=uv,\qquad Q=vu=u^*Pu .}
The two unitaries have the same imaginary part \(b\) since \(P-Q\) is self-adjoint. The identities \(u^* b u=b\) and \(v=u^*P\) imply that \(b\) lies in the center of \(L=W^*(u,v)\). With \(a=\operatorname{Re}P\) and \(c=\operatorname{Re}Q\) we have

\JSdisplay{\begin{gathered}[c]
r=(1-b^2)^{1/2},\qquad a^2=c^2=r^2,\\
k=a-c .
\end{gathered}}
Write \(z=1_{(0,\infty)}(r)\). In \(zL\) the elements \(s=\operatorname{sgn}(a)\) and \(t=\operatorname{sgn}(c)\) are self-adjoint unitaries. We have \(t=u^*su\) and \(k=r(s-t)\). Set

\JSdisplay{\begin{gathered}[c]
d=s-t,\qquad j=s+t,\\
j^2=4z-d^2 .
\end{gathered}}
Then \(jd=-dj\). On \(p_0=1_{(0,\infty)}(\left\lvert j\right\rvert )\) the symmetry \(\operatorname{sgn}(j)\) reverses the sign of \(d\). This is the sum-and-difference calculation for two projections \cite{bottcher-simon-spitkovsky}. On restricting to \(e=z-p_0\) we have \(t=-s\). The projections \(e,p_0\) commute with \(s,t\) since \(j^2=2z+st+ts\) commutes with both.

Denote the center-valued trace on \(L\) by \(T_L\). Unitary conjugacy gives \(T_L(d)=0\). The sign reversal on \(p_0\) gives \(T_L(p_0d)=0\) and hence \(T_L(es)=0\). Thus the two projections

\JSdisplay{e_+=(e+es)/2,\qquad e_-=(e-es)/2}
have the same center-valued trace. They are equivalent in the finite algebra \(L\) \cite[Proposition~9.1.8]{anantharaman-popa}. Choose a partial isometry \(l\) with \(l^*l=e_-\) and \(ll^*=e_+\). Then

\JSdisplay{J=\operatorname{sgn}(j)+l+l^*+(1-z)}
is a self-adjoint unitary satisfying \(JkJ=-k\) since \(r\) is central in \(L\). We obtain \(w=k_+^{1/2}J\) with \(ww^*=k_+\) and \(w^*w=k_-\). Orthogonality of these two positive elements gives \(w^2=0\).

\begin{theorem}\leavevmode\label{r40x18}\hypertarget{r40x18}{}\ignorespaces
For the C*-algebra, let \(A_0\) be a unital \(C^*\)-algebra and let \(k=[u,v]=k^*\) satisfy \(u,v\in\mathcal U(A_0)\). If at least one factor has distance \(<1\) from \(\mathbb C1\), there is already some \(w\in A_0\) satisfying \(w^2=0\) and \(\Gamma(w)=k\).

In particular, for each fixed embedding into \(\mathcal Z\) we have

\JSdisplay{\begin{gathered}[c]
h=[u,v],\quad u,v\in\mathcal U(A),\\
\max(\left\lVert u-1\right\rVert ,\left\lVert v+\mathrm i1\right\rVert )\le r_*\\
\Longleftrightarrow\\
\exists\,w\in A:\ w^2=0,\quad h=\Gamma(w),
\end{gathered}}
\end{theorem}

Both sides assert the existence of the indicated factors. The equality \(T_N(p)=1/2\) in \hyperlink{r40x0}{Theorem~4.27} concerns the chosen von Neumann algebra \(B\). For a factor in \(A\) the criterion is the right-hand side of the last equivalence.

\smalltopic{Weighted sign reversal in the C*-algebra}
Take \(\kappa=\operatorname{dist}(u,\mathbb C1)<1\). The elements \(P,Q,a,c,r\) above belong to \(A_0\). Form \(s,t,z\) in the bidual and put \(f=(z+s)/2\) and \(g=u^*fu=(z+t)/2\). Relative to \(f\), only the two off-diagonal blocks of \([f,u]\) can be nonzero. Each has norm at most \(\left\lVert u-\lambda1\right\rVert\) for every \(\lambda\in\mathbb C\). Thus

\JSdisplay{\left\lVert s-t\right\rVert =2\left\lVert f-g\right\rVert \le2\kappa .}
With \(D=a+c\in A_0\) we deduce from \((s+t)^2=4z-(s-t)^2\) that

\JSdisplay{Dk=-kD,\qquad
\left\lvert k\right\rvert \le \frac{\kappa}{\sqrt{1-\kappa^2}}\,\left\lvert D\right\rvert  .}
the following limit exists in the norm of \(A_0\),

\JSdisplay{\begin{aligned}[c]
w&=\lim_{\varepsilon\downarrow0}
 k_+^{1/2}D(\left\lvert D\right\rvert +\varepsilon1)^{-1}\\
 &=k_+^{1/2}\operatorname{sgn}(D).
\end{aligned}}
The squared norm error is at most \(\kappa\varepsilon/(4\sqrt{1-\kappa^2})\). The sign reversal and the estimate again yield \(ww^*=k_+\) and \(w^*w=k_-\). If \(v\) satisfies the stated distance bound, apply the same calculation to \([v,u]=-k\) and take the adjoint of the resulting factor.

\smalltopic{Why stable rank one alone does not give a factor in the algebra}
There is an example of norm \(1/2\) in \(A_0=C([0,1/4],M_4)\). For \(t>0\) let \(L_t\) denote the real rotation matrix through angle \(1/t\) and put

\JSdisplay{\begin{aligned}[c]
a(t)&=\operatorname{diag}(1-t,1-2t),\\
b(t)&=L_t a(t)L_t^*,\\
D(t)&=\operatorname{diag}(a(t),-b(t)),\\
X(t)&=\sqrt{1-a(t)^2}\,L_t^*,\\
S(t)&=\begin{pmatrix}0&X(t)\\X(t)^*&0\end{pmatrix}.
\end{aligned}}
At zero, \(a,b\) extends continuously by \(1_2\), and \(S\) extends by zero. We have \(S^2=1-D^2\) and \(SD=-DS\). Thus \(s=S+D\) and \(t_0=S-D\) are continuous self-adjoint unitaries. Their positive spectral projections have constant rank two, as their matrix traces show. The range and kernel bundles over the interval are trivial. Hence there exists a continuous unitary \(u\) with \(t_0=u^*su\). The elements

\JSdisplay{P=\tfrac14 s+\tfrac{\sqrt{15}}4\mathrm i1,\qquad
v=u^*P}
are unitary and satisfy \([u,v]=D/2\).

A square-zero self-commutator factor for \(D/2\) could have only an upper right block. Since \(a,b\) are invertible everywhere, this block would have a continuous unitary polar factor \(W\) with \(WbW^*=a\). For \(t>0\) the projection onto \(L_t\mathbb C e_1\) would then equal \(W(t)^*e_{11}W(t)\). The left-hand side has no limit at zero, excluding such a factor. The algebra of continuous matrix-valued functions on an interval has stable rank one \cite{rieffel-rank}.

\hypertarget{j41}{}
\topic{A unitary first factor and a small exact correction}
\begin{theorem}\leavevmode\label{r41x0}\hypertarget{r41x0}{}\ignorespaces
Let \(h\) be as in Section~\hyperlink{j39}{4.5}. For every fixed \(0<r\le2\) there are exact representations in \(A\) of the form

\JSdisplay{\begin{aligned}[c]
h&=[u_n,y_n]+[e_n,e_n^*],\\
u_n&\in\mathcal U(A),\quad \left\lVert u_n-1\right\rVert \le r,\\
e_n^2&=0,\quad \left\lVert e_n\right\rVert \to0,\\
\left\lVert y_n-y_n^*\right\rVert &\to0,\quad
\left\lVert y_n\right\rVert \to R/(2m(r)).
\end{aligned}}
We have \(e_n\in\operatorname{her}(h_-)\). For \(r=\sqrt2\) the optimal limiting norm of the second factor is \(1/4\). For every such representation the lower bound follows directly from

\JSdisplay{R\le 2m(r)\left\lVert y_n\right\rVert +\left\lVert e_n\right\rVert ^2.}
\end{theorem}

\smalltopic{Polar decomposition after a scalar shift}
Sections~\hyperlink{j15}{12.1} and \hyperlink{j17}{6.7} give \(h=\Gamma(z_n)+\Gamma(e_n)\) as above and \(w_n^2=0\) satisfying

\JSdisplay{\left\lVert w_n\right\rVert ^2=R,\qquad \left\lVert z_n-w_n\right\rVert \to0 .}
Fix \(\lambda>0\). For one of these square-zero factors write \(w=w_n\), \(k=\Gamma(w)\), and \(D=\left\lvert k\right\rvert\). The unitary polar factor of \(\lambda1+w\) is

\JSdisplay{u_0=(2\lambda1+w-w^*)(4\lambda^2 1+D)^{-1/2}.}
Indeed, \(D=ww^*+w^*w\) commutes with \(w,w^*\), and \(u_0^*(\lambda1+w)\) is the product of \((4\lambda^2 1+D)^{-1/2}\) and the positive element \((\lambda1+w)^*(\lambda1+w)+\lambda^2 1\). The real part of \(u_0\) is \(2\lambda(4\lambda^2 1+D)^{-1/2}\). Set

\JSdisplay{\begin{aligned}[c]
\sigma&=\sqrt{R/(4\lambda^2+R)},\\
c_0&=\lambda^2 1+D/2,\\
g_0&=(\lambda1+w)^*(\lambda1+w)-c_0\\
   &=\lambda(w+w^*)-k/2 .
\end{aligned}}
Then \(\left\lVert u_0-1\right\rVert =\ell(\sigma)\). The element \(g_0\) anticommutes with \(w-w^*\) and commutes with \(D\). Hence \(g_0u_0^*\) is self-adjoint. From \(g_0^2=\lambda^2D+k^2/4\) we obtain \(\left\lVert g_0u_0^*\right\rVert =R/(2\sigma)\).

On the spectrum of \(\operatorname{Re}u_0\) we have \(c_0=f_\lambda(\operatorname{Re}u_0)\) with \(f_\lambda(s)=2\lambda^2/s^2-\lambda^2\). This spectrum is uniformly separated from zero by \(2\lambda/\sqrt{4\lambda^2+R}\). Extend the function continuously to \([-1,1]\) below this bound.

For all sufficiently large \(n\), the element \(B_n=\lambda1+z_n\) is invertible since \((\lambda1+w_n)^{-1}=\lambda^{-1}1-\lambda^{-2}w_n\) is uniformly bounded. The polar factor \(u_n\) of \(B_n\) is arbitrarily close in norm to the corresponding \(u_0\), by the uniform lower bound for \(B_n^*B_n\) and continuous functional calculus. With

\JSdisplay{y_n=\bigl(B_n^*B_n-f_\lambda(\operatorname{Re}u_n)\bigr)u_n^*}
we have the exact identity \([u_n,y_n]=\Gamma(z_n)\). Moreover, \(\left\lVert y_n-g_0u_0^*\right\rVert\) tends to zero. This gives the limits \(\ell(\sigma)\) and \(R/(2\sigma)\) for fixed \(0<\sigma<1\).

Now choose \(\sigma_j\uparrow m(r)\) with \(0<\sigma_j<m(r)\). Then \(\ell(\sigma_j)<r\). For the corresponding \(\lambda_j\) choose a term far enough along the sequence that \(\left\lVert u_n-1\right\rVert \le r\) and that all errors relative to the model are smaller than \(1/j\). This proves the theorem also for \(m(r)=1\).

\runinheading{Exact equation with a self-adjoint second factor.} Let \(A_0\subseteq B_0\) be unital \(C^*\)-algebras with the same unit, and let \(k=k^*\in A_0\). There exist \(u\in\mathcal U(A_0)\) and \(y=y^*\in B_0\) with \([u,y]=k\) if and only if there is some \(w\in A_0\) with \(w^2=0\) and \(\Gamma(w)=k\). Given the bound \(\left\lVert u-1\right\rVert \le r\), \(0<r\le2\), the smallest possible norm of the self-adjoint second factor in this case is

\JSdisplay{\frac{\left\lVert k\right\rVert }{2m(r)} .}
It is attained with both factors in \(A_0\). For the original \(h\), removing the requirement \(y=y^*\) gives the corresponding equivalence with an arbitrary self-commutator \(h=\Gamma(z)\). In this statement both factors with unrestricted second factor are taken in \(\mathcal Z\).

\smalltopic{Recovering the square-zero factor}
Write \(c=\operatorname{Re}u\) and \(s=\operatorname{Im}u\). Self-adjointness of \([u,y]\) and \(y=y^*\) gives \([c,y]=0\). Hence

\JSdisplay{\begin{gathered}[c]
k=\mathrm i[s,y],\qquad [s^2,y]=0,\\
sk=-ks,\qquad \left\lvert k\right\rvert \le 2\left\lVert y\right\rVert \,\left\lvert s\right\rvert  .
\end{gathered}}
For the inequality write \(s=\left\lvert s\right\rvert \operatorname{sgn}(s)\) in the bidual of \(B_0\). The element \(\left\lvert s\right\rvert\) commutes with \(y\). As in \hyperlink{r40x18}{Theorem~4.28}, the element \(k_+^{1/2}\operatorname{sgn}(s)\) belongs to \(A_0\) and gives the required factor. Conversely, take \(k=\Gamma(w)\ne0\) and \(a,b\) from Section~\hyperlink{j39}{4.5}. For \(\sigma=m(r)\) we have

\JSdisplay{\left[u_\sigma,\frac{\left\lVert k\right\rVert }{2\sigma}b\right]=k .}
This attains the lower bound from the disk estimate. For \(k=0\) take \(u=1\) and \(y=0\).

For an arbitrary second factor and \(k=[u,y]=k^*\) put \(a=\operatorname{Re}(yu)\). Then \(k=uau^*-a\). Adding \(\left\lVert a\right\rVert 1\) makes \(a+\left\lVert a\right\rVert 1\) positive and gives the same difference. Thus \(k\) is the self-commutator of \(u(a+\left\lVert a\right\rVert 1)^{1/2}\). Conversely, the shift \(z\mapsto z+\lambda1\) preserves the self-commutator. For large real \(\lambda\) the element \(z+\lambda1\) is invertible, and its polar factor gives the desired unitary first component. As \(\lambda\to\infty\), this polar factor even converges to the identity in norm.

\hypertarget{j92}{}
\topic{Two commutators of unitaries are necessary and sufficient for generic embeddings}
Again let \(h=\iota_0(H)\) be the element from Section~\hyperlink{j12}{3.4}. With the additive commutator \([U,V]=UV-VU\) there exist four unitaries in \(\mathcal Z\) satisfying

\JSdisplay{\begin{gathered}[c]
h=[U_1,V_1]+[U_2,V_2],\\
[U_j,V_j]^*=[U_j,V_j].
\end{gathered}}
Both \(\left\lVert U_2-1\right\rVert\) and \(\left\lVert V_2+\mathrm i1\right\rVert\) can be made arbitrarily small. The second commutator belongs to a hereditary subalgebra of arbitrarily small support trace. For the dense \(G_\delta\) set of embeddings from Section~\hyperlink{j32}{4.3} the minimum number of additive commutators of unitary pairs is \textbf{exactly two}. The same holds for the number of \(\Gamma(v_j)\) with \(v_j^2=0\).

\begin{proof}
 Choose a sequence \(\varepsilon,\eta\downarrow0\) in \hyperlink{r89x1}{Theorem~6.12}. For \(K_j=\left\lVert v_j\right\rVert ^2\) we have \(K_1\to1/2\) and \(K_2\to0\). If \(K_j\le2\), Section~\hyperlink{j39}{4.5} with \(\sigma=\delta=\sqrt{K_j/2}\) gives \([U_j,V_j]=\Gamma(v_j)\) and

\JSdisplay{\begin{gathered}[c]
\left\lVert U_j-1\right\rVert =\left\lVert V_j+\mathrm i1\right\rVert =\rho(K_j),\\
\rho(K)=\sqrt{2-2\sqrt{1-K/2}} .
\end{gathered}}
For \(K_j=0\) choose \(U_j=1\) and \(V_j=-\mathrm i1\). The distances tend to \(\sqrt{2-\sqrt3}\) for the first pair and to zero for the second. On the set from Section~\hyperlink{j32}{4.3} there is no nonzero vector \(\xi\) satisfying \(h\xi+\xi h=0\) even in the tracial closure. A factor \(v\) with \(v^2=0\) and \(\Gamma(v)=h\) would give such a vector. There \hyperlink{r40x0}{Theorem~4.27} also rules out a single unitary pair.
\end{proof}

\subsection{Normalizers, reflections, and matrix amplifications}
\hypertarget{j42}{}
\topic{Unitary normalizers for the fixed embedding}
Fix \(\iota_0\) and the concrete elements \(q,h,G,U\) from Section~\hyperlink{j35}{4.4}. Set \(D_0=C^*(1,q,h)\). For \(B=A\) or \(M\) let

\JSdisplay{\begin{aligned}[c]
&\mathcal N_B(D_0)\\
&\quad{}=
 \{u\in\mathcal U(B):uD_0u^*=D_0\}
\end{aligned}}
denote the unitary normalizer group of the indicated \(C^*\)-algebra.

\begin{theorem}\leavevmode\label{r42x3}\hypertarget{r42x3}{}\ignorespaces
For every such embedding, when \(u\in\mathcal N_M(D_0)\) we have

\JSdisplay{uqu^*\in\{q,1-q\},\qquad uGu^*=G .}
Consequently the operator-norm distance from \(h\) to the finite sums \([x_j,y_j]\) with \(y_j\in M\) and \(x_j\) from the von Neumann algebra generated by \(\mathcal N_M(D_0)\) is exactly \(1/2\). In particular this holds for all unitary normalizers in \(A\) itself. Each such unitary even satisfies \(\left\lVert uhu^*+h\right\rVert =1\).
\end{theorem}

\smalltopic{The two branches of the joint spectrum determine the coordinate}
Write \(a_1=x-1/2\) and \(a_2=y-1/2\) for the eigenvalue functions of \(H\) from Section~\hyperlink{j12}{3.4}. The spectrum of \(D_0\) is the compact space

\JSdisplay{X=\bigcup_{i=1,2}\{(t,a_i(t)):0\le t\le1\}.}
Its trace measure is the average of the two pushforwards of \(dt\) onto the graphs. Set \(E=\{t:a_1(t)=a_2(t)\}\). The set \(E\) is closed and Lebesgue null since each line distribution from Section~\hyperlink{j12}{3.4} assigns mass zero to the diagonal. Both endpoints are accumulation points of \(E\cap(0,1)\). Indeed, the first dyadic squares starting at \((0,0)\) contain interior diagonal points, and the path traverses each entire square over successively shorter time intervals. Reversing the path gives the same conclusion at the opposite endpoint.

The intersections of the graphs over \(E\cap(0,1)\) are precisely the points whose removal disconnects \(X\). To the left and right of such a point the graphs meet at the respective outer endpoint. Removing a point belonging to only one branch leaves the other branch as a connection. Removing an outer endpoint also leaves \(X\) connected.

Every trace-measure-preserving homeomorphism therefore preserves the intersections and their betweenness relation. On their \(t\)-coordinates it is strictly increasing or strictly decreasing. The two components obtained by removing the intersection over \(t\) have measures \(t\) and \(1-t\). Thus an increasing map fixes each such \(t\), and a decreasing map sends it to \(1-t\). Accumulation at the endpoints also determines their images.

Over a gap \((a,b)\) of \(E\) there are two open arcs. The homeomorphism permutes the arcs of the corresponding image gap. Each subarc between coordinates \(s,t\) has measure \(\left\lvert s-t\right\rvert /2\). Thus on each arc the homeomorphism acts by \(t\mapsto t\) or \(t\mapsto1-t\), with the same orientation as at the intersections. The map induced by \(u\) preserves the trace measure. Since \(g(1-t)=g(t)\) along the outward and return paths, \(uGu^*=G\) follows.

The trace-preserving expectation onto \(W^*(G)\) sends \(h\) to \(G\) and annihilates \([x,y]\) for \(xG=Gx\) and \(y\in M\). Since \(\left\lVert G\right\rVert =\left\lVert h\right\rVert =1/2\), the distance is exactly \(1/2\). For \(uhu^*+h\) the same expectation gives \(2G\), hence norm one.

\hypertarget{j43}{}
\topic{Reflection of the phase has maximal norm distance}
For \(m\in\mathbb Z\setminus\{0\}\) write \(\alpha=\sqrt2-1\), \(V=U^m\), \(\lambda=e^{2\pi\mathrm i m\alpha}\), and \(\widetilde V=\lambda^2V^*\). These two unitaries have the same trace measure. In \(M\) there is a self-adjoint unitary \(J\) with \(JVJ=\widetilde V\). For \textbf{every} fixed embedding we have in \(A=\mathcal Z\)

\JSdisplay{\begin{gathered}[c]
u\in\mathcal N_A(C^*(1,V))\\
\Longleftrightarrow\quad u\in\mathcal U(A),\quad uV=Vu .
\end{gathered}}
For every dyadic power \(m=2^n\), \(n\ge0\), we even obtain

\JSdisplay{\begin{gathered}[c]
\left\lVert uVu^*-\lambda^2V^*\right\rVert =2,\\
V=U^{2^n},\quad u\in\mathcal U(A).
\end{gathered}}
Thus reflection has maximal operator-norm distance, including for the powers from Section~\hyperlink{j38}{4.4} whose appropriate scalar multiples converge to the identity in \(2\)-norm.

\smalltopic{Circle symmetries preserving the trace measure}
Let \(a=v_2(\left\lvert m\right\rvert )\) be the exponent of \(2\) in \(\left\lvert m\right\rvert\). The trace measure of \(\bar\lambda V\) is a mixture of uniform distributions on finite groups of roots of unity. Level \(j\) has weight \(2^{-j-1}\), and its group has order \(2^{\max(j-a,0)}\). This follows directly from \(\theta_{jk}=\{\alpha+k2^{-j}\}\). The measure has full support and is invariant under complex conjugation. Its unique heaviest atom is \(1\) with mass \(1-1/(3\cdot2^a)\).

An orientation-preserving circle homeomorphism preserving the trace measure of \(V\) must first fix \(\lambda\). By full support, the measures of the positively oriented open arcs from \(\lambda\) to \(z\) determine each further point \(z\). Thus the homeomorphism is the identity. An orientation-reversing homeomorphism must be the reflection \(z\mapsto\lambda^2\bar z\) since its composition with this reflection preserves orientation and measure. In the finite factor \(M\) choose a partial isometry between the spectral projections for each pair of reflected atoms of equal trace. Together with their adjoints and the identity on the fixed atoms these give the required \(J\).

In view of \(V=e^{4\pi\mathrm i m G}\) and \(\tau(G)=\tau(h)=0\) we can compare the determinants directly. In \(A\) the de la Harpe–Skandalis determinant takes values in \(\mathbb R/\mathbb Z\) since \(\tau(K_0(A))=\mathbb Z\). It is invariant under unitary conjugation and satisfies \(\Delta_\tau(e^{2\pi\mathrm i b})=\tau(b)+\mathbb Z\) for \(b=b^*\) \cite{de-la-harpe-skandalis,matui}. We have

\JSdisplay{\begin{aligned}[c]
\Delta_\tau(V)&=0,\\
\Delta_\tau(\widetilde V)&=2m\alpha+\mathbb Z\ne0 .
\end{aligned}}
Thus a unitary normalizer in \(A\) cannot implement the reflection. Consequently the distance formulas in Section~\hyperlink{j37}{4.4} hold for every fixed embedding also when \(C\) is defined to be the \(C^*\)-algebra generated by the unitary normalizers of \(C^*(1,U)\).

\smalltopic{A lower bound from the trace mass of a circular arc}
Let \(x,y\) be unitaries with the same trace measure \(\mu\) in a unital \(C^*\)-algebra with tracial state \(\tau\), and suppose \(\left\lVert x-y\right\rVert <2\). There exists \(K=K^*\) with \(y=e^{2\pi\mathrm iK}x\) and \(\ell=\left\lVert K\right\rVert <1/2\). For each open arc \(I\) of normalized length \(>\ell\) we have

\JSdisplay{\left\lvert \tau(K)\right\rvert \le\mu(I).}
To prove this let \(x_t=e^{2\pi\mathrm itK}x\). Use angular coordinates \(s\in\mathbb R/\mathbb Z\). For a smooth nondecreasing function \(F\) with \(F(s+1)=F(s)+1\), the function \(f_t(s)=F(s-\ell t)-s\) is periodic. Write \(g_t(s)=F'(s-\ell t)\) and \(L(t)=\tau(f_t(x_t))+t\tau(K)\). Then

\JSdisplay{L'(t)=\tau\bigl((K-\ell1)g_t(x_t)\bigr)\le0 .}
For Fourier monomials the derivative formula follows from the product rule and cyclicity of the trace. Smooth periodic functions and their derivatives can be approximated in this calculation by their Fourier series. The sign follows from positivity of \(F'\) under the trace. Integration and equality of the endpoint measures give

\JSdisplay{\tau(K)\le\int \bigl(F(s)-F(s-\ell)\bigr)\,d\mu(s).}
Take \(F'\) to be a smooth nonnegative periodic density of integral one supported on a very short arc. Place this arc and its translates by \([0,\ell]\) inside \(I\). The integrand then lies between zero and one and vanishes outside \(I\). Interchanging \(x,y\) and using \(-K\) gives the other bound.

For the dyadic power \(m=2^n\) the open counterclockwise semicircle from \(\lambda\) to \(-\lambda\) has mass

\JSdisplay{\mu(I)=\frac1{12\cdot 2^n}.}
Indeed, the mass at \(-\lambda\) is \(1/(6\cdot2^n)\) since at each level \(j>n\) precisely \(2^n\) of the \(2^j\) branches take this value. After subtracting the two endpoint atoms, the two open semicircles share the remaining mass equally.

If the stated norm were less than two, applying the arc bound to \(x=uVu^*\) and \(y=\widetilde V\) would bound the distance from \(2m\alpha\) to \(\mathbb Z\) by \(\mu(I)\). Yet for \(l=2m\) and the integer \(p\) nearest to \(l\sqrt2\) we have

\JSdisplay{\begin{aligned}[c]
\left\lvert l\sqrt2-p\right\rvert 
 &=\frac{\left\lvert 2l^2-p^2\right\rvert }{l\sqrt2+p}\\
 &\ge\frac1{2l\sqrt2+1/2}
 >\frac1{6l}=\mu(I).
\end{aligned}}
The left-hand side is exactly the distance from \(2m\alpha\) to \(\mathbb Z\). This proves the norm equality.

This determines, for the originally fixed \(h\), the optimal norm approximation by a commutator of two unitaries and the criterion for exact representation in the tracial closure.

\hypertarget{j46}{}
\topic{Sign multiplicities under matrix amplification}
For integers \(m,n\ge0\) with \(d=m+n>0\) set

\JSdisplay{H_{m,n}=\operatorname{diag}
 \left(h1_m,-h1_n\right)\in M_d(A).}
Omit a block of size zero. For \(B\) as in Section~\hyperlink{j45}{4.4} write \(\Lambda=\Lambda_B(h)\).

\begin{theorem}\leavevmode\label{r46x3}\hypertarget{r46x3}{}\ignorespaces
In \(M_d(B)\) the element \(H_{m,n}\) is an additive commutator of two unitaries if and only if

\JSdisplay{m=n\quad\text{or}\quad \Lambda=1.}
For \(m=n\) the two unitary factors already belong to \(M_d(\mathcal Z)\), with the radii in \hyperlink{r39x1}{Theorem~4.26}. For the embeddings from \hyperlink{r32x1}{Theorem~4.14}, condition \(m=n\) is therefore necessary and sufficient \textbf{in the C*-algebra} as well.

In particular, \(\operatorname{diag}(h,-h)\) is an additive commutator of two unitaries in \(M_2(A)\) for every fixed embedding. By Section~\hyperlink{j19}{12.2}, \(\operatorname{diag}(h,h)\) is an ordinary commutator in \(M_2(\mathcal Z)\) for every fixed embedding. For the dense \(G_\delta\) set in Section~\hyperlink{j32}{4.3}, both factors cannot be chosen unitary for any positive number of identical copies of \(h\).
\end{theorem}

\smalltopic{The center-valued trace after amplification}
The commutant of \(\left\lvert H_{m,n}\right\rvert\) in \(M_d(B)\) is \(M_d(N)\) because \(\left\lvert H_{m,n}\right\rvert\) equals \(\left\lvert h\right\rvert\) in every diagonal block. The positive spectral projection \(P\) has \(m\) entries equal to \(p\) and \(n\) entries equal to \(q=1-p\). Identify the centers by \(z\mapsto z1_d\). Write \(T_d=T_{M_d(N)}\) for the normalized center-valued trace. Then

\JSdisplay{\begin{aligned}[c]
T_d(P)&=\frac{mT_N(p)+nT_N(q)}d,\\
2T_d(P)-1
 &=\frac{m-n}{d}\bigl(2T_N(p)-1\bigr).
\end{aligned}}
Since \(\left\lvert H_{m,n}\right\rvert\) has full support, projection comparison from Section~\hyperlink{j34}{4.4} together with \hyperlink{r40x0}{Theorem~4.27} gives the asserted equivalence.

For a pair of opposite signs put, directly in \(M_2(A)\),

\JSdisplay{W=\begin{pmatrix}
0&h_+^{1/2}\\h_-^{1/2}&0
\end{pmatrix}.}
We have \(W^2=0\) and \(WW^*-W^*W=\operatorname{diag}(h,-h)\). Direct sums and a coordinate permutation give \(m=n\). The formula in Section~\hyperlink{j39}{4.5} converts this single factor into two unitaries. The smallest norm product for an ordinary commutator is attained in the C*-algebra as well. For \(K=\operatorname{diag}(h,-h)\) and the flip matrix \(J\) we have \(JKJ=-K\), so

\JSdisplay{\left[J,\tfrac12 JK\right]=K,\qquad
\left\lVert J\right\rVert \,\left\lVert \tfrac12 JK\right\rVert =\tfrac14.}
\runinheading{Approximation error.} Let \(d_2(h)\) be the smallest \(2\)-norm distance from \(h\) to \(zz^*-z^*z\) subject to \(hz=-zh\) in \(B\). For \(H_{m,n}\) use the normalized matrix trace and the same condition in \(M_d(B)\). Combining \hyperlink{r34x3}{Theorem~4.17} with the trace formula gives

\JSdisplay{d_2(H_{m,n})^2=\frac{\left\lvert m-n\right\rvert }{m+n}\,d_2(h)^2.}
In operator norm the corresponding minimum distance is zero for \(m=n\) and equals the original distance for \(m\ne n\). Indeed, the central support projection of the trace defect is the same for every nonzero scalar multiple. Thus on the dense \(G_\delta\) set from \hyperlink{r32x1}{Theorem~4.14}, for example,

\JSdisplay{\begin{aligned}[c]
d_2(H_{n+1,n})&=\frac1{\sqrt{12(2n+1)}},\\
d_\infty(H_{n+1,n})&=\tfrac12 .
\end{aligned}}
Here \(\tau(h^2)=1/12\). The side condition is essential for these distances.

\subsection{Fixed unitary factors and local corrections}
\hypertarget{j50}{}
\topic{Distance for a fixed first unitary factor}
Let \(a=h_+\), \(b=h_-\), \(R=1/2\), and \(M=\pi_\tau(A)''\). Fix \textbf{one} \(w\) from Section~\hyperlink{j48}{6.7} and set \(c=w^*w\). For \(0<\sigma\le1\) the first unitary factor from Section~\hyperlink{j39}{4.5} is

\JSdisplay{\begin{aligned}[c]
S&=(w+w^*)/\sqrt R,\\
u_\sigma&=(1-\sigma^2 S^2)^{1/2}+\mathrm i\sigma S .
\end{aligned}}
\begin{theorem}\leavevmode\label{r50x2}\hypertarget{r50x2}{}\ignorespaces
For every second factor \(Y\in M\) we have in operator norm

\JSdisplay{\left\lVert h-[u_\sigma,Y]\right\rVert 
\ge 4\,\left\lVert c-b\right\rVert _{2,\tau}^{\,2}.}
For this fixed \(w\) the following assertions are equivalent.

\textup{(1)}\enspace \(h\) can be approximated by \([u_\sigma,Y]\) with \(Y\in M\) in the tracial norm \(\left\lVert \cdot\right\rVert _{1,\tau}\).

\textup{(2)}\enspace \(w^*w=h_-\).

\textup{(3)}\enspace There exists \(y=y^*\in\mathcal Z\) with \(h=[u_\sigma,y]\).

For every embedding from \hyperlink{r32x1}{Theorem~4.14} we have \(c\ne b\) for each such choice of \(w\). The distance is then positive for each fixed \(u_\sigma\). As \(w\) varies, the distances may tend to zero.
\end{theorem}

\smalltopic{A lower bound from the commutant}
Set \(K=RS^2=a+c\). It commutes with \(w,w^*\) and \(u_\sigma\). The positive elements \(a,b,c\) have the same trace measure, and \(a\) is orthogonal to \(b,c\). The trace measure of \(K\) is uniform on \([0,R]\). Hence

\JSdisplay{\begin{gathered}[c]
\tau(Kh)=\tau(a^2)-\tau(cb)\\
=\tfrac12\left\lVert c-b\right\rVert _{2,\tau}^{\,2},\\
\tau(h)=0,\qquad \tau(\left\lvert K-R/2\right\rvert )=R/4 .
\end{gathered}}
For each \(X\in M\) commuting with \(K\) we have \(\tau((K-R/2)[X,Y])=0\) for all \(Y\in M\). For \(1/p+1/q=1\) and \(C_q=(q+1)^{1/q}/R\), Hölder's inequality even gives

\JSdisplay{\left\lVert h-[X,Y]\right\rVert _{p,\tau}
\ge C_q\,\left\lVert c-b\right\rVert _{2,\tau}^{\,2}.}
Here \(C_\infty=1/R\). The same bound holds for every finite sum in which one factor in each term commutes with \(K\). At \(p=\infty\) it gives the constant \(4\), and at \(p=1\) the implication from (1) to (2). If \(c=b\), then \(h=\Gamma(w)\). With \(D=\mathrm i(w-w^*)/\sqrt R\), Section~\hyperlink{j39}{4.5} gives the self-adjoint second factor \(y=RD/(2\sigma)\). For \(\sigma=1/2\) the same section also gives a unitary second factor. The implication from (3) to (1) is immediate. For an embedding from \hyperlink{r32x1}{Theorem~4.14}, the equation \(h=\Gamma(w)\) with \(w^2=0\) is excluded by \hyperlink{r40x0}{Theorem~4.27}.

\runinheading{Exact distance in each finite tracial norm.} Put \(q_-=s(b)\) in \(M\), \(M_-=q_- M q_-\), and \(\tau_-=2\tau|_{M_-}\). Let \(E_c\) denote the trace-preserving conditional expectation from \(M_-\) onto \(\{c\}'\cap M_-\). For \(D=A,M\) let \(d_p(D)\) denote the distance from \(h\) to \([u_\sigma,D]\). Then for \(1\le p<\infty\)

\JSdisplay{\begin{aligned}[c]
d_p(D)&=\inf_{Y\in D}\left\lVert h-[u_\sigma,Y]\right\rVert _{p,\tau},\\
d_p(A)&=d_p(M)\\
&=\tfrac12\left\lVert c-E_c(b)\right\rVert _{p,\tau_-}.
\end{aligned}}
\smalltopic{Calculation in the two spectral corners}
Write \(\alpha=\operatorname{Ad}(u_\sigma)\) and \(A_Nt=N^{-1}\sum_{j=0}^{N-1}\alpha^j(t)\). We have \(h-A_Nh\in(\alpha-I)A=[u_\sigma,A]\) since each difference \(h-\alpha^j(h)\) is a telescoping sum. The Hilbert space mean ergodic theorem gives \(A_Nh\to E(h)\) in \(\left\lVert \cdot\right\rVert _{2,\tau}\), where \(E\) is the trace-preserving expectation onto \(\{u_\sigma\}'\cap M\). The fixed space on \(L^2(M,\tau)\) is the closure of this commutant, as is also seen by spectral truncation of an invariant measurable operator. The uniform operator-norm bound gives convergence in every finite \(L^p\). For the converse use \(E([u_\sigma,Y])=0\) and contractivity of \(E\).

The polar factor of \(w\) identifies \(M\) with \(M_2(M_-)\). Here we use \(s(a)+s(b)=1\) in the tracial closure, since \(\mu_h(\{0\})=0\). With \(s_0=(c/R)^{1/2}\) the matrices are

\JSdisplay{S=\begin{pmatrix}0&s_0\\s_0&0\end{pmatrix},
\qquad h=\begin{pmatrix}c&0\\0&-b\end{pmatrix}.}
The scalar change of basis to the vectors \((1,\pm1)/\sqrt2\) takes \(S\) to \(\operatorname{diag}(s_0,-s_0)\). In the lower corner \(s_0\) has full support. The two sign projections are therefore the diagonal projections. By \(\operatorname{Im}u_\sigma=\sigma S\) the elements \(S\) and \(u_\sigma\) have the same commutant. In the new basis this consists of two diagonal entries in \(\{c\}'\cap M_-\). Both diagonal entries of \(h\) equal \((c-b)/2\). Conditional expectation thus gives \((c-E_c(b))/2\) on both diagonals. The normalized matrix trace gives the asserted formula.

\runinheading{Exact distance in operator norm.} Write \(B=\operatorname{her}_A(b)\) and denote its unitization by \(\widetilde B\). Let \(\mathcal S_c\) be the set of states \(\omega\) on \(\widetilde B\) satisfying \(\omega(cx)=\omega(xc)\) for every \(x\in\widetilde B\). Then

\JSdisplay{\begin{aligned}[c]
d_\infty(A)&=d_\infty(M)\\
&=\tfrac12\max_{\omega\in\mathcal S_c}\left\lvert \omega(c-b)\right\rvert  .
\end{aligned}}
A maximizing state can be chosen so that \(\omega((c-t1)^2)=0\) for some \(t\in[0,R]\). For fixed \(w\) the distance depends only on \(b,c\) for all \(0<\sigma\le1\).

\smalltopic{Norm closure and states on the lower corner}
For every \(Y\in M\) we have \([u_\sigma,Y]=(\alpha-I)(Yu_\sigma)\) and hence \(\left\lVert A_N([u_\sigma,Y])\right\rVert \le2\left\lVert Y\right\rVert /N\). Thus \(\limsup_N\left\lVert A_Nh\right\rVert \le d_\infty(M)\). By \(h-A_N h\in[u_\sigma,A]\) we have \(d_\infty(A)\le\liminf_N\left\lVert A_Nh\right\rVert\). Since \(A\subset M\), all three values agree.

Under the same change of basis as above, \(u_\sigma\) becomes the diagonal multiplier with entries \(z,z^*\) for

\JSdisplay{z=(1-\sigma^2 c/R)^{1/2}+\mathrm i\sigma(c/R)^{1/2}.}
The diagonal entries of \(h\) both equal \(v=(c-b)/2\) and the off-diagonal entries both equal \(t_0=(c+b)/2\in B\). The off-diagonal averages converge to zero in norm. To see this, cut down \(t_0\) on both sides by a continuous function of \(c\) that vanishes on \([0,\delta]\) and equals one on \([2\delta,R]\). The cutdowns converge in norm to \(t_0\) since \(c\) is strictly positive in \(B\). In the corner \(1_{[\delta,R]}(c)\) the elements \(z\) and \(z^*\) have disjoint spectra. For the compressed entry \(t_\delta\) there is a bounded \(T\) with \(zT-Tz^*=t_\delta\), where \(z,z^*\) denote their compressions to the corner. Integrate \((\lambda-z)^{-1}t_\delta(\lambda-z^*)^{-1}\) along a positively oriented contour enclosing the first spectrum and excluding the second, and divide by \(2\pi\mathrm i\). Telescoping the terms \(z^j t_\delta z^j\) bounds their averages in norm by \(2\left\lVert T\right\rVert /N\). Taking adjoints treats the second off-diagonal entry.

The two diagonal averages of \(v\) under \(\operatorname{Ad}z\) and \(\operatorname{Ad}z^*\) have equal norms by conjugation with \(z^{N-1}\). Their common limit in norm value is \(\max_{\omega\in\mathcal S_c}\left\lvert \omega(v)\right\rvert\). Indeed, invariant states give the lower bound. Conversely, choose states attaining the absolute value on each average, average the states themselves, and pass to a weak-* accumulation point along a fixed sign. The limit state is invariant. Invariance under \(\operatorname{Ad}z\) is equivalent to centralizing \(z,z^*\) and hence \(c\) since \(C^*(1,z)=C^*(1,c)\).

Finally choose an extreme point of the maximizing face of fixed sign in \(\mathcal S_c\). If \(c\) had positive variance in this state, the weights \(c/R\) and \(1-c/R\) would decompose the state into two distinct states of \(\mathcal S_c\). Positivity of the weighted functionals follows from centralization, and positive variance distinguishes their values at \(c\). Conversely, by Cauchy–Schwarz every state of zero variance centralizes \(c\).

\hypertarget{j51}{}
\topic{Small remainders for a fixed unitary factor}
In the exact decomposition of Section~\hyperlink{j41}{4.5} the element \(u\) is the polar factor of \(\lambda1+z_n\). Fix an index and write

\JSdisplay{\begin{gathered}[c]
h=[u,y_0]+r,\\
r=\Gamma(e),\quad e^2=0 .
\end{gathered}}
Put \(\alpha=\operatorname{Ad}u\) and \(S_m(r)=\sum_{j=0}^{m-1}\alpha^j(r)\). Then for \textbf{this} first factor we have

\JSdisplay{\begin{gathered}[c]
h=[u,Y]\ \text{for some }Y\in M\\
\Longleftrightarrow\quad
\sup_{m\ge1}\left\lVert S_m(r)\right\rVert <\infty .
\end{gathered}}
In the bounded case the following limit exists in \(L^2(M,\tau)\) and belongs to \(M_{\mathrm{sa}}\),

\JSdisplay{a_0=\lim_{N\to\infty}-\frac1N\sum_{m=1}^N S_m(r).}
and with \(C_M(u)=\{u\}'\cap M\) we obtain in the original algebra

\JSdisplay{\begin{gathered}[c]
h=[u,Y]\ \text{for some }Y\in A\\
\Longleftrightarrow\quad
(a_0+C_M(u)_{\mathrm{sa}})\cap A_{\mathrm{sa}}\ne\varnothing .
\end{gathered}}
\smalltopic{Proof and finite corrections in the algebra}
For self-adjoint \(r\), condition \(r=[u,Y]\) is equivalent to \(r=(\alpha-I)a\) with \(a=a^*\) in the respective algebra. The two conversions are \(a=\operatorname{Re}(Yu)\) and \(Y=au^*\). For \(h\) apply this after subtracting \([u,y_0]\).

A solution \(a\) satisfies \(S_m(r)=\alpha^m(a)-a\). Conversely, suppose the sums are bounded. Then \(a_N=-N^{-1}\sum_{m=1}^N S_m(r)\) are bounded as well. We have

\JSdisplay{(\alpha-I)a_N
=r-\frac1N\sum_{m=1}^N\alpha^m(r).}
The last summand has norm at most \(\left\lVert S_N(r)\right\rVert /N\). Thus each weak-* accumulation point of \(a_N\) solves the equation in the tracial closure. For such a solution \(a\) the mean ergodic theorem gives \(a_N\to a-E(a)\) in \(L^2\), where \(E\) is the trace-preserving expectation onto \(C_M(u)\). The self-adjoint solutions are precisely \(a_0+C_M(u)_{\mathrm{sa}}\).

Without any boundedness assumption, for every \(N\) we can absorb the term \(r-A_Nr\) exactly into \([u,y_0]\) in \(A\), with \(A_Nr=N^{-1}S_N(r)\). Telescoping and subadditivity of the support trace bound the remaining term by

\JSdisplay{\begin{aligned}[c]
\left\lVert [u,A_Nr]\right\rVert &\le 2\left\lVert r\right\rVert /N,\\
d_\tau(\left\lvert A_Nr\right\rvert )&\le N\,d_\tau(\left\lvert r\right\rvert ).
\end{aligned}}
For the concrete polar factor from Section~\hyperlink{j41}{4.5}, boundedness of all \(S_m(r)\) remains open.

\begin{theorem}\leavevmode\label{r51x16}\hypertarget{r51x16}{}\ignorespaces
For every prescribed nonscalar \(u\in\mathcal U(\mathcal Z)\) and each \(\varepsilon,\eta>0\) there exists \(e\in A\) with \(e^2=0\). For \(r=\Gamma(e)\) we have simultaneously

\JSdisplay{\begin{gathered}[c]
0<\left\lVert r\right\rVert <\varepsilon,\qquad d_\tau(\left\lvert r\right\rvert )<\eta,\\
r=\lim_{n\to\infty}[u,Y_n]\quad\text{in norm},\\
Y_n\in A,\qquad \left\lVert Y_n\right\rVert \le1,\\
\min\{\left\lVert Y\right\rVert :Y\in M,\ [u,Y]=r\}=1,\\
r\notin[u,A].
\end{gathered}}
Thus the remainder has bounded approximate second factors in \(\mathcal Z\) and an exact second factor of norm one in the tracial closure. For the same first factor it has no exact second factor in \(\mathcal Z\). The theorem constructs such remainders for every \(u\). The condition above determines whether the particular remainder obtained from \(h\) belongs to this class.
\end{theorem}

\smalltopic{Construction using disjoint spectral arcs, with norm estimates}
The spectrum of \(u\) is connected since a nontrivial clopen subset would give a nontrivial projection in \(\mathcal Z\). As a nontrivial continuum it has an accumulation point \(\lambda\). Choose a punctured neighborhood \(O\) of \(\lambda\) in the unit circle with \(\mu_u(O)<\eta\) and \(\sup_{\zeta\in O}\left\lvert \zeta-\lambda\right\rvert <\varepsilon/3\). This is possible even for an atom at \(\lambda\) since the punctured neighborhoods decrease to the empty set.

In \(O\) choose pairwise disjoint open arcs \(I_j^+,I_j^-\) meeting the spectrum whose points approach \(\lambda\) uniformly. Let \(P_j=1_{I_j^+}(u)\) and \(Q_j=1_{I_j^-}(u)\) in \(M\). In both arcs choose continuous nonnegative cutoffs \(f_j^\pm\), each positive at a spectral point. Simplicity of \(A\) gives \(f_j^+(u)A f_j^-(u)\ne0\) since otherwise the ideal generated by \(f_j^+(u)\) would annihilate \(f_j^-(u)\). Hence there exists \(z_j\in A\) with

\JSdisplay{P_j z_j Q_j=z_j,\qquad \left\lVert z_j\right\rVert =1 .}
Choose a norm-dense sequence \(b_j\) in \(A_{\mathrm{sa}}\). For every \(j\) at least one of the numbers \(\left\lVert \pm z_j-P_j b_jQ_j\right\rVert\) is \(\ge1\) since the two possible first terms have distance two. Choose a corresponding sign \(\epsilon_j\). The series on orthogonal supports

\JSdisplay{x=\sum_{j\ge1}\epsilon_j(z_j+z_j^*)}
converges strongly in \(M\) and has norm one. For \(t\in C_M(u)\) we have \(P_jtQ_j=0\). Compressing the difference \(x-b_j-t\) gives the lower bound one independently of \(t\). Norm density of the sequence \(b_j\) and the choice of \(b=t=0\) give

\JSdisplay{\operatorname{dist}(x,A_{\mathrm{sa}}+C_M(u)_{\mathrm{sa}})=1 .}
Moreover, \(E(x)=0\) since the expectation onto \(C_M(u)\) is normal and bimodular over the spectral projections, and its values have no matrix entries between \(P_j\) and \(Q_j\).

Set \(\Delta_j=\alpha(z_j)-z_j\). We have \(P_j\Delta_jQ_j=\Delta_j\) and

\JSdisplay{\left\lVert \Delta_j\right\rVert 
\le2\sup_{\zeta\in I_j^+\cup I_j^-}\left\lvert \zeta-\lambda\right\rvert 
\longrightarrow0 .}
On the disjoint corners \(z=\sum_j\epsilon_j\Delta_j\) therefore converges in norm in \(A\), with \(z^2=0\). The element \(r=(\alpha-I)x=z+z^*\) has norm \(\sup_j\left\lVert \Delta_j\right\rVert <\varepsilon\) and support dominated by \(1_O(u)\). It is nonzero since otherwise \(x\in C_M(u)\). Multiplying the truncated sums for \(x\) on the right by \(u^*\) gives the stated contractions \(Y_n\). In \(M\) the element \(xu^*\) solves the equation. Every other solution \(Y\) satisfies \(\operatorname{Re}(Yu)\in x+C_M(u)_{\mathrm{sa}}\) and thus has norm at least one. The same distance formula excludes a solution in \(A\).

To realize \(r\) as a self-commutator put \(D=\mathrm i(z-z^*)\). Here \(D^2=r^2\) and \(Dr=-rD\). In the polar decomposition, \(\operatorname{sgn}(D)\) acts as a symmetry on the support of \(\left\lvert r\right\rvert\) and exchanges its sign corners. Then

\JSdisplay{\begin{aligned}[c]
e&=r_+^{1/2}\operatorname{sgn}(D)\\
 &=\lim_{\rho\downarrow0}r_+^{1/2}D(\left\lvert D\right\rvert +\rho)^{-1}\in A .
\end{aligned}}
The norm difference is bounded by \(\sup_{t\ge0}\sqrt t\,\rho/(t+\rho)=\sqrt\rho/2\). Hence \(ee^*=r_+\), \(e^*e=r_-\), and \(e^2=0\). The constructed remainder thus has the same algebraic form and arbitrarily small norm and support trace.

\clearpage\section{Norm and tracial minima in representations}\label{th5}
The representation of $\mathcal Z$ determines which limits factors in a von Neumann algebra can realize. In each statement we specify the representation and the associated trace.

\subsection{Realization in a finite factor}
\hypertarget{j96}{}
\topic{A uniform bound for small compressions in the factor}
Let \(N\) be a \(\mathrm{II}_1\) factor with normalized trace. We use the constants from Section~\hyperlink{j76}{1.3},

\JSdisplay{\begin{gathered}[c]
n=2048,\quad m=2n,\\
\rho=\frac1{16m},\quad \lambda=\frac1{4m}.
\end{gathered}}
\begin{lemma}\leavevmode\label{r96x2}\hypertarget{r96x2}{}\ignorespaces
Let \(S=S^*\in N\) have trace zero. Suppose that for some \(s>0\) there is a probability measure \(\nu\) with

\JSdisplay{\begin{gathered}[c]
d_\infty(\mu_S,\nu)\le s/n,\\
\operatorname{supp}(\nu)\subset[-s,s],\\
\nu\ge\tfrac14\operatorname{Unif}[-s,s].
\end{gathered}}
where \(d_\infty\) is the essential supremum distance between quantiles. Then there exist \(D=D^*\) and \(C=-C^*\) in \(N\) with

\JSdisplay{\begin{gathered}[c]
S=[D,C],\\
\left\lVert D\right\rVert <2,\qquad \left\lVert C\right\rVert \le K s ,
\end{gathered}}
where \(K=(16/3)m^2(1+1/n)\) is independent of \(N,S,s\).
\end{lemma}

\smalltopic{Measurable quantile branches, including for spectra with gaps}
Write \(q\) for the quantile of \(S\). The quantile of \(\nu\) is \(8s\)-Lipschitz (Section~\hyperlink{j76}{1.3}). Up to null sets, \(q\) has oscillation at most \(10s/n\) on each interval of length \(1/n\). Moreover,

\JSdisplay{\begin{gathered}[c]
\left\lVert S\right\rVert \le(1+1/n)s,\\
q(u)\le-s/2+s/n\quad (0<u<1/16),\\
q(u)\ge s/2-s/n\quad (15/16<u<1).
\end{gathered}}
Put \(L=1024\) and \(J=nL\). In a diffuse matrix corner take a positive coordinate \(x\) uniformly distributed on \([0,1]\). With equal weights the \(J\) measurable functions

\JSdisplay{f_j(t)=q\bigl((j-1+t)/J\bigr),\quad 0<t<1 ,}
give exactly the trace measure of \(S\). For each \(t\) arrange the \(J\) values into \(L\) rows as in Section~\hyperlink{j76}{1.3}. Assign to each row one value from each of the \(n\) successive groups of \(L\) values. Distribute the next group in reverse order of the current row sums, breaking ties by index. All assignments are Borel measurable.

Denote the means of the lower and upper halves of a row by \(l_g,u_g\) and the overall mean by \(b_g\). The row sums have diameter at most \(10s/n\). For every interior \(t\) the mean of the full list differs from \(\int_0^1q=0\) by at most \(2(1+1/n)s/J\), by the upper and lower Riemann sums of the monotone function \(q\). The outermost \(n/16\) pairs in each row differ by at least \((1-2/n)s\). Using \(s'=\rho s\) gives

\JSdisplay{\begin{gathered}[c]
\left\lvert b_g\right\rvert \le 10s/n^2+2(1+1/n)s/J,\\
u_g-l_g\ge (1-2/n)s/8,\\
2\left\lvert b_g\right\rvert <s'/2,\qquad l_g<-s'<s'<u_g .
\end{gathered}}
All branch assertions are required only almost everywhere.

\smalltopic{From the model rotation to the actual compression}
Use a matrix representation of \(N\) with \(m^2L\) equal diagonal corners. Projection comparison gives such matrix units and a diffuse coordinate in the first corner \cite[Chapter~9]{anantharaman-popa}. From each row form a double block of \(m=2n\) entries and repeat it \(m\) times. The resulting matrix over \(x\) has the trace measure of \(S\).

In each copy a Fourier matrix averages the lower and upper halves of each row separately on the diagonal. Set \(v(t)=s'(2t-1)\). Rotate a lower and an upper entry to give first diagonal entry \(v\) in the first copy and \(-v\) in the second. The rotation weight is \((\pm v-l_g)/(u_g-l_g)\). A rotation between the copies averages the two remaining diagonal entries \(2b_g-v\) and \(2b_g+v\). As in Section~\hyperlink{j77}{1.4} this produces quadruples with diagonal

\JSdisplay{v(t),\quad -v(t),\quad 2b_g(t),\quad 2b_g(t).}
Distribute the positions in the \(m\) repetitions cyclically among the coordinate corners \(Q_1,\ldots,Q_m\), one position per block in each corner. For the rotated matrix \(H\) each compression \(Q_iHQ_i\) has trace zero because every block position occurs equally often in each corner. The normalized corner measure is supported on \([-s',s']\) and contains \(\tfrac12\operatorname{Unif}[-s',s']\).

The entry between the first \(v\) position and one of the two averaged positions has absolute value \(\sqrt{(v-l_g)(u_g-v)/2}\). On \(1/4<t<3/4\) it is at least \(s'/(2\sqrt2)\). Numbering these positions consecutively gives \(V_i=Q_{i+1}H Q_i\ne0\) for \(i<m\).

Two self-adjoint elements of a finite factor with the same trace measure are approximately unitarily equivalent in norm. Pairing their spectral projections over a finite interval partition gives a unitary with norm error at most twice the mesh. This also applies to atoms. Thus we can conjugate \(S\) arbitrarily close to \(H\). The trace correction from Section~\hyperlink{j78}{1.4} applies verbatim in \(N\). The derivative of the corner traces under conjugation in the directions \(V_i-V_i^*\) has columns

\JSdisplay{2\tau(V_i^*V_i)(e_{i+1}-e_i),\qquad i<m ,}
where \(e_i\) is the standard basis of \(\mathbb R^m\). They span the hyperplane of vectors with sum zero. The implicit function theorem therefore makes all corner traces of the conjugate of \(S\) exactly zero while allowing norm distance \(<s'/n\) from \(H\). Pulling back the \(Q_i\) gives the hypothesis of the lemma for the actual compressions at radius \(s'\).

\runinheading{Completion of the recursion.} Each corner factor again has type \(\mathrm{II}_1\). At depth \(j\) the radius is \(\rho^j s\). The self-adjoint operator \(D\) from Section~\hyperlink{j79}{1.5} with digits \((i-1)/m\) and weights \(\lambda^j\) has norm \(<2\). On a corner between two distinct children the Neumann series there solves \([D,X]=S_{ij}\). Together the skew-adjoint solutions at one level have norm at most \(4m^2(1+1/n)s\,4^{-j}\). Their sum converges in norm to \(C\), and the remaining diagonal has norm at most \((1+1/n)\rho^j s\). This gives \([D,C]=S\) and the stated bound for \(C\).

\hypertarget{j95}{}
\topic{Two minima attained in the tracial closure of the fixed copy}
Let \(h=\iota_0(H)\) be as in Section~\hyperlink{j12}{3.4}, and let \(R=\left\lVert h\right\rVert =1/2\), \(M=\pi_\tau(\mathcal Z)''\), and \(U=\exp(4\pi\mathrm iG)\) be as in Section~\hyperlink{j26}{4.2}. Write \(\Gamma(z)=zz^*-z^*z\) and \(C_M(U)=\{U\}'\cap M\).

\begin{theorem}\leavevmode\label{r95x1}\hypertarget{r95x1}{}\ignorespaces
For each fixed trace-preserving embedding \(\iota_0\) the following two minima are attained both in \(N=C_M(U)\) and in \(N=M\).

\JSdisplay{\begin{aligned}[c]
\min_{\substack{z\in N\\\Gamma(z)=h}}\left\lVert z\right\rVert ^2
  &=\tfrac12,\\
\min_{\substack{A,B\in N_{\mathrm{sa}}\\
                 \mathrm i[A,B]=h}}
       \left\lVert A\right\rVert \left\lVert B\right\rVert &=\tfrac14 .
\end{aligned}}
The factors can be chosen simultaneously. For every \(\varepsilon>0\) there exist \(A,B,w\in C_M(U)\), \(A=A^*\), and \(B=B^*\) with

\JSdisplay{\begin{gathered}[c]
\left\lVert A\right\rVert =\left\lVert B\right\rVert =\tfrac12,\qquad h=\mathrm i[A,B],\\
z=(A-\mathrm iB)/\sqrt2,\qquad \Gamma(z)=h,\\
\left\lVert z\right\rVert ^2=\tfrac12,\qquad w^2=0,\quad \left\lVert z-w\right\rVert <\varepsilon .
\end{gathered}}
In particular, even \textbf{among the factors already minimizing the operator norm}, the infimum of \(\left\lVert z^2\right\rVert\) is zero. For the embeddings from Section~\hyperlink{j32}{4.3} this last infimum is unattained even in \(M\). For the embeddings from Section~\hyperlink{j87}{3.6} the self-adjoint pair in the tracial closure attains \(1/4\), whereas each pair in \(\mathcal Z\) has strictly larger norm product.
\end{theorem}

\runinheading{General form.} Let \(N\) be a type \(\mathrm{II}_1\) factor and let \(T=T^*\ne0\) have symmetric trace measure. The same existence and approximation statements hold with \(\left\lVert z\right\rVert ^2=\left\lVert T\right\rVert\) and \(\left\lVert A\right\rVert =\left\lVert B\right\rVert =\sqrt{\left\lVert T\right\rVert /2}\). Equality of the trace measure on positive Borel sets and their negative reflections is the only distributional assumption. Wen, Fang, and Yao proved existence of single self-commutators for trace-zero self-adjoint elements of a \(\mathrm{II}_1\) factor \cite{wen-fang-yao}. The norms in the present theorem follow from Section~\hyperlink{j96}{5.1}.

\hypertarget{j97}{}
\topic{Norm slack on open spectral intervals}
\begin{proof}[Proof of \hyperlink{r95x1}{Theorem~5.2}]
 Normalize \(T\) to \(\left\lVert T\right\rVert =1\). Partition \((0,1)\) into countably many disjoint Borel intervals with lower endpoint \(l>0\), upper endpoint \(r<1\), and \(r-l<\delta^2\). For instance, refine a partition whose endpoints tend to \(0\) and \(1\) at the two ends. In a cell \(I\) the projections \(1_I(T)\) and \(1_{-I}(T)\) have equal trace. Omit null cells. Their sum supports a matrix corner \(M_2(F)\), where \(F\) is a \(\mathrm{II}_1\) factor. Let \(\gamma\) denote the quantile of the conditional absolute value in this cell, evaluated at a uniform coordinate \(x\) in \(F\). We have \(l1\le\gamma\le r1\).

\runinheading{Two small diagonal blocks.} For \(0<s<l/2\) use the model

\JSdisplay{\begin{gathered}[c]
v=s(2x-1),\qquad g=(\gamma^2-v^2)^{1/2},\\
H_s=\begin{pmatrix}v&g\\g&-v\end{pmatrix}.
\end{gathered}}
Pointwise the eigenvalues are \(\pm\gamma\). Thus \(H_s\) has exactly the trace measure of the restriction of \(T\). The two diagonal blocks are uniformly distributed on \([-s,s]\). Since \(g\ge\sqrt{l^2-s^2}\,1\), the entry between the corners is nonzero. Unitary approximation and the one-dimensional trace correction from Section~\hyperlink{j96}{5.1} give \textbf{a conjugate \(T_s\) of the original restriction} with

\JSdisplay{\begin{gathered}[c]
\left\lVert T_s-H_s\right\rVert <s/n,\\
\tau_F((T_s)_{11})=\tau_F((T_s)_{22})=0 .
\end{gathered}}
The quantile estimate in Section~\hyperlink{j76}{1.3} shows that \hyperlink{r96x2}{Lemma~5.1} applies to both diagonal blocks. Write \((T_s)_{ii}=[D_i,C_i]\) with \(\left\lVert D_i\right\rVert <2\), \(\left\lVert C_i\right\rVert \le Ks\), \(D_i=D_i^*\), and \(C_i=-C_i^*\).

\runinheading{The off-diagonal entries.} Put \(J_0=\operatorname{diag}(1,-1)\) and

\JSdisplay{\begin{gathered}[c]
D_s=J_0+\sqrt s\,\operatorname{diag}(D_1,D_2),\\
C_s=\begin{pmatrix}
C_1/\sqrt s & X_s\\ -X_s^* & C_2/\sqrt s
\end{pmatrix}.
\end{gathered}}
For \(X_s\) the equation to solve is precisely

\JSdisplay{2X_s+\sqrt s\,(D_1 X_s-X_sD_2)=(T_s)_{12}}
and for \(4\sqrt s<2\) the Neumann series gives its solution. Taking adjoints gives the lower entry. Thus \([D_s,C_s]=T_s\) holds exactly. For \(s\downarrow0\) the norms in these model coordinates satisfy

\JSdisplay{\begin{gathered}[c]
D_s\longrightarrow J_0,\qquad X_s\longrightarrow\gamma/2,\\
-\mathrm iC_s\longrightarrow(\gamma/2)K_0,\\
K_0=\begin{pmatrix}0&-\mathrm i\\\mathrm i&0\end{pmatrix}.
\end{gathered}}
Indeed, \((T_s)_{12}\) converges in norm to \(\gamma\), and \(\left\lVert C_i/\sqrt s\right\rVert \le K\sqrt s\).

\runinheading{Choosing factors on the cell.} Put

\JSdisplay{\begin{gathered}[c]
A_s=\sqrt{r/2}\,D_s,\\
B_s=-\mathrm i\sqrt{2/r}\,C_s .
\end{gathered}}
Then \(\mathrm i[A_s,B_s]=T_s\). The limiting norms of both factors are at most \(\sqrt{r/2}<1/\sqrt2\). For \(z_s=(A_s-\mathrm iB_s)/\sqrt2\) the comparison element is

\JSdisplay{w_I=\tfrac12\sqrt\gamma\,(J_0-\mathrm iK_0),\qquad w_I^2=0 .}
by \(J_0K_0=-K_0J_0\) and \(J_0^2=K_0^2=1\). The limit of \(z_s\) is \((\sqrt r\,J_0-\mathrm i\gamma K_0/\sqrt r)/2\). Its distance from \(w_I\) is at most \(\sqrt{r-l}\) since for \(l\le t\le r\) we have

\JSdisplay{0\le\sqrt t-t/\sqrt r\le\sqrt r-\sqrt t\le\sqrt{r-l}.}
Choose \(s\) sufficiently small on each cell that \(\left\lVert A_s\right\rVert ,\left\lVert B_s\right\rVert <1/\sqrt2\) and \(\left\lVert z_s-w_I\right\rVert <2\delta\). Conjugate all factors back into the original cell. On \(\left\lvert T\right\rvert =1\) identify the two boundary projections by a partial isometry. The model there holds with \(\gamma=1\), \(A=J_0/\sqrt2\), and \(B=K_0/\sqrt2\) after a scalar rotation taking \(\operatorname{diag}(1,-1)\) to the off-diagonal. There \(w=z=(J_0-\mathrm iK_0)/2\). Take all factors zero on the kernel of \(T\).

The orthogonal sums converge strongly in \(N\). Their norms are the suprema of the cell norms. By \(1=\left\lVert T\right\rVert \le2\left\lVert A\right\rVert \left\lVert B\right\rVert\) both norms must equal \(1/\sqrt2\). For \(z=(A-\mathrm iB)/\sqrt2\) we obtain

\JSdisplay{\begin{gathered}[c]
\Gamma(z)=T,\\
1\le\left\lVert z\right\rVert ^2\le(\left\lVert A\right\rVert +\left\lVert B\right\rVert )^2/2=1,\\
w^2=0,\qquad \left\lVert z-w\right\rVert \le2\delta .
\end{gathered}}
Rescaling gives the general theorem. For \(h=\iota_0(H)\) the trace measure in \(M\) is uniform. By Section~\hyperlink{j26}{4.2} the element \(U\) is purely atomic in the tracial closure. On each of its countably many phase corners \(P_\theta M P_\theta\) the normalized trace measure of \(h\) is again uniform on \([-1/2,1/2]\). Apply the construction with the same error bound in every corner and take the orthogonal sum to obtain the factors in \(C_M(U)\).
\end{proof}

\hypertarget{j98}{}
\topic{Characterization in an arbitrary finite von Neumann algebra}
Let \(N\) be a finite von Neumann algebra with normalized center-valued trace \(\operatorname{Tr}_Z\), and let \(T=T^*\in N\) satisfy \(R=\left\lVert T\right\rVert >0\).

\begin{theorem}\leavevmode\label{r98x1}\hypertarget{r98x1}{}\ignorespaces
The following three conditions are equivalent.

\textup{(1)}\enspace For every continuous \(f\) on \([-R,R]\) we have \(\operatorname{Tr}_Z(f(T))=\operatorname{Tr}_Z(f(-T))\).

\textup{(2)}\enspace There exists a norm-bounded sequence \(z_j\in N\) with \(\Gamma(z_j)=T\) and \(\left\lVert z_j^2\right\rVert \to0\).

\textup{(3)}\enspace For every \(\varepsilon>0\) there exist \(A=A^*\), \(B=B^*\), and \(w\in N\) with

\JSdisplay{\begin{gathered}[c]
\mathrm i[A,B]=T,\qquad \left\lVert A\right\rVert =\left\lVert B\right\rVert =\sqrt{R/2},\\
z=(A-\mathrm iB)/\sqrt2,\qquad \left\lVert z\right\rVert ^2=R,\\
w^2=0,\qquad \left\lVert z-w\right\rVert <\varepsilon .
\end{gathered}}
\end{theorem}

\runinheading{Necessity.} Taking \(\left\lVert z^2\right\rVert \le(\left\lVert z\right\rVert +\left\lVert w\right\rVert )\left\lVert z-w\right\rVert\) shows that (3) implies (2). Assuming (2), put \(P_j=z_j^*z_j\) and \(Q_j=z_jz_j^*\). Then in operator norm

\JSdisplay{\begin{gathered}[c]
P_jQ_j=z_j^*z_j^2z_j^*\longrightarrow0,\\
(P_j+Q_j)^2-T^2=2(P_jQ_j+Q_jP_j).
\end{gathered}}
Taking square roots gives \(P_j+Q_j\to\left\lvert T\right\rvert\). From \(Q_j-P_j=T\) we deduce \(P_j\to T_-\) and \(Q_j\to T_+\). For every continuous function \(g\) with \(g(0)=0\), polar decomposition shows that \(g(P_j)\) and \(g(Q_j)\) have the same center-valued trace. In the limit this also holds for \(g(T_-)\) and \(g(T_+)\), giving (1).

\smalltopic{Passage from factors to an arbitrary finite algebra}
Condition (1) and normality of the center-valued trace give, for every rational \(t\ge0\), equivalence of the two projections

\JSdisplay{1_{(t,\infty)}(T)\ \sim\ 1_{(-\infty,-t)}(T).}
by the comparison theorem for projections \cite[Chapter~9]{anantharaman-popa}. For each of these countably many comparisons choose a partial isometry \(v_t\).

First suppose that \(N\) has a faithful normal tracial state \(\tau\). The von Neumann algebra \(N_0\) generated by \(T,1\) and the \(v_t\) has separable predual. In the Hilbert space of its faithful tracial representation the vectors obtained from polynomials in the countably many generators and their adjoints are dense. Decompose \(N_0\) over its center as a direct integral of finite factors \cite[Chapter~IV]{takesaki}. The comparison equations for rational \(t\) hold on every fiber outside a common null set. Hence \(T\) has symmetric trace measure on those fibers.

On the \(\mathrm{II}_1\) fibers Section~\hyperlink{j95}{5.1} gives (3) with the respective fiber norm. In a finite matrix fiber pair the eigenspaces for \(-t\) and \(t\), for \(t>0\), by partial isometries from the negative side to the positive. Their sum with weights \(\sqrt t\) is a factor \(w\) with \(w^2=0\) and \(\Gamma(w)=T\) on the fiber. Its self-adjoint factors \((w+w^*)/\sqrt2\) and \((w^*-w)/(\mathrm i\sqrt2)\) suffice. Take all factors zero on zero fibers.

For the measurable choice fix the global bounds \(\left\lVert A\right\rVert ,\left\lVert B\right\rVert \le\sqrt{R/2}\) and \(\left\lVert w\right\rVert \le\sqrt R\). The latter holds in the construction of Section~\hyperlink{j97}{5.1}. In a standard Borel model of bounded operator fields, membership in the fiber algebra, taking adjoints, and multiplication are Borel measurable \cite[Chapter~IV]{takesaki}. The fiber equations for \(A,B,w\) and the bound \(\left\lVert (A-\mathrm iB)/\sqrt2-w\right\rVert \le\varepsilon/2\) thus define a Borel set whose fibers are nonempty almost everywhere. The Jankov–von Neumann selection theorem \cite[Theorem~18.1]{kechris} gives a section measurable for the completed base measure. Its operator fields define elements of \(N_0\). The equation \(\mathrm i[A,B]=T\) forces global equality in both norm bounds for \(A,B\), and \(\Gamma(z)=T\) gives \(\left\lVert z\right\rVert ^2=R\).

In general, decompose \(1\) into central projections on each of which the center admits a faithful normal state. Take a maximal orthogonal family of supports of normal states on the center. Composing each state with the center-valued trace gives a faithful normal tracial state on its summand. The preceding proof applies there with the same global norm and error bounds. The bounded orthogonal sums in \(N\) satisfy (3).

\hypertarget{j44}{}
\topic{An exact commutator with minimum norm product}
Let \(A=\mathcal Z\), \(M=\pi_\tau(A)''\), \(h=\iota_0(H)\), and \(U=e^{4\pi\mathrm iG}\) be given by any fixed embedding from Section~\hyperlink{j12}{3.4}. Write \([X,Y]=XY-YX\) and \(C_M(U)=\{U\}'\cap M\).

\begin{theorem}\leavevmode\label{r44x1}\hypertarget{r44x1}{}\ignorespaces
For \(B=M\) and for \(B=C_M(U)\) we have

\JSdisplay{\min_{\substack{[X,Y]=h\\X,Y\in B}}
       \left\lVert X\right\rVert \,\left\lVert Y\right\rVert =\frac14 .}
More precisely, for every \(\varepsilon>0\) there exist contractions \(P,Q\in B\) and unitaries \(J,V\in B\) satisfying \(J=J^*\) and

\JSdisplay{\begin{gathered}[c]
[P,Q]=4h,\\
\left\lVert P-J\right\rVert +\left\lVert Q-V\right\rVert <\varepsilon .
\end{gathered}}
For \(\varepsilon<1\) the elements \(P,Q\) are invertible. The factors \(X=P\) and \(Y=Q/4\) attain the minimum. The lower bound follows from \(\left\lVert h\right\rVert =1/2\) and \(\left\lVert [X,Y]\right\rVert \le2\left\lVert X\right\rVert \left\lVert Y\right\rVert\).
\end{theorem}

\runinheading{General form.} Let \(B\) be a finite von Neumann algebra with normalized center-valued trace \(T_B\), and let \(k=k^*\in B\) with \(\left\lVert k\right\rVert =1\). Assume that for every Borel set \(I\subset(0,1]\)

\JSdisplay{T_B\!\left(1_I(k)\right)
   =T_B\!\left(1_{-I}(k)\right).}
Then the conclusions about \(P,Q,J,V\) hold with \([P,Q]=2k\). For the original \(k=2h\) the hypothesis in \(M\) is the symmetry of the uniform distribution. In \(C_M(U)\) it holds on each factor corner \(P_\theta M P_\theta\) since the normalized trace measure of \(h\) is uniform on every phase (Section~\hyperlink{j26}{4.2}).

\smalltopic{Spectral bands and correction of the diagonal blocks}
Set \(\eta=\min(1/8,\varepsilon/8)\). Partition \((0,1)\) into countably many intervals of width at most \(\eta\) and with upper endpoint \(r<1\). For instance, start at zero with endpoints \(1-2^{-j}\) and subdivide the resulting intervals further. Assign each interior boundary point to one adjacent cell. We treat the spectral parts \(\left\lvert k\right\rvert =0,1\) separately at the end.

Fix a cell \(I\) with lower endpoint \(l\) and upper endpoint \(r\). Write \(e_+=1_I(k)\) and \(e_-=1_{-I}(k)\). Projection comparison \cite[Proposition~9.1.8]{anantharaman-popa} gives \(e_+\sim e_-\). If the corner is nonzero, a partial isometry from \(e_-\) to \(e_+\) identifies the corner corresponding to \(e_++e_-\) with \(M_2(C)\) for \(C=e_-Be_-\). In these coordinates \(k\) corresponds to the matrix \(\operatorname{diag}(a,-b)\) with \(l1_C\le a,b\le r1_C\).

For \textbf{every} \(\delta>0\) one can choose this identification so that \(\left\lVert a-b\right\rVert \le\delta\). Partition \(I\) into subintervals of length at most \(\delta\), pair the two equivalent projections in each, and sum the partial isometries. In each subblock both absolute values lie between the same endpoints. Moreover, in any chosen identification, \(a,b\) are approximately unitarily equivalent in \(C\). The partial isometries from finer pairings differ from the chosen one by unitaries in \(C\). In particular, \(T_C(a-b)=0\).

After conjugation by the scalar Hadamard matrix, the corresponding block of \(2k\) becomes

\JSdisplay{\begin{gathered}[c]
\begin{pmatrix}s&2t\\2t&s\end{pmatrix},\\
s=a-b,\qquad t=(a+b)/2 .
\end{gathered}}
Wang's uniform commutator bound \cite[Theorem~1.1]{wang} gives \(x,y\in C\) with

\JSdisplay{[x,y]=s,\qquad
\left\lVert x\right\rVert ,\left\lVert y\right\rVert \le\sqrt{K\delta}.}
Here \(K\) is an absolute constant. Reciprocal rescaling gives the bounds for both individual norms. If \(s=0\), take \(x=y=0\).

Choose \(\alpha=\beta=1-\min(\eta,(1-r)/4)\). Then \(r<\alpha\beta\) and \(\alpha,\beta<1\). Put

\JSdisplay{\begin{aligned}[c]
J&=\operatorname{diag}(1,-1),\\
P&=x1_2+\alpha J,\\
\gamma&=\sqrt{\beta^2-(r/\alpha)^2}.
\end{aligned}}
An expression such as \(x1_2\) denotes \(\operatorname{diag}(x,x)\) over \(C\). With \(\operatorname{ad}_x(z)=xz-zx\) solve

\JSdisplay{\begin{aligned}[c]
(2\alpha+\operatorname{ad}_x)z_+&=2t,\\
(-2\alpha+\operatorname{ad}_x)z_-&=2t .
\end{aligned}}
For \(\left\lVert x\right\rVert <\alpha\) both inverses exist by the Neumann series. With

\JSdisplay{Q=(y+\gamma 1_C)1_2+
   \begin{pmatrix}0&z_+\\z_-&0\end{pmatrix}}
the commutator \([P,Q]\) is exactly the matrix above with diagonal \(s\).

\smalltopic{Why both factors are contractions and the minimum is attained}
Compare \(Q\) with the matrices

\JSdisplay{\begin{aligned}[c]
Q_0&=\gamma 1_2+
 \begin{pmatrix}0&t/\alpha\\-t/\alpha&0\end{pmatrix},\\
V&=\frac1\beta\!
 \begin{pmatrix}\gamma&r/\alpha\\-r/\alpha&\gamma\end{pmatrix}.
\end{aligned}}
We have \(V^*V=VV^*=1\), and \(Q_0^*Q_0\) is the diagonal matrix associated with \(\gamma^2 1_C+t^2/\alpha^2\). Thus

\JSdisplay{\begin{aligned}[c]
\left\lVert Q_0\right\rVert &\le\beta,\\
\left\lVert Q_0-V\right\rVert &\le (1-\beta)+(r-l)/\alpha,\\
\left\lVert Q-Q_0\right\rVert &\le \left\lVert y\right\rVert 
 +\frac{r\left\lVert x\right\rVert }{\alpha(\alpha-\left\lVert x\right\rVert )} .
\end{aligned}}
The last line follows by subtracting the solutions \(t/\alpha\) and \(-t/\alpha\) for \(x=0\). Choose \(\delta\) \textbf{for this cell} sufficiently small that \(\left\lVert x\right\rVert <1-\alpha\) and that the last bound is smaller than \(1-\beta\). Then \(P,Q\) are contractions. Moreover, \(\left\lVert P-J\right\rVert <2\eta\) and \(\left\lVert Q-V\right\rVert <4\eta\). These bounds hold on every cell.

On the part \(\left\lvert k\right\rvert =1\) pair the projections exactly. In Hadamard coordinates one can take

\JSdisplay{\begin{aligned}[c]
P=J&=\begin{pmatrix}1&0\\0&-1\end{pmatrix},\\
Q=V&=\begin{pmatrix}0&1\\-1&0\end{pmatrix}.
\end{aligned}}
On the kernel of \(k\) take both factors equal to the unit of the corner. Returning to the original coordinates and taking the strong orthogonal sums gives elements of \(B\). Their norms are the suprema of the block norms, hence \(\left\lVert P-J\right\rVert +\left\lVert Q-V\right\rVert \le6\eta<\varepsilon\). By \(\left\lVert [P,Q]\right\rVert =2\) both \(P,Q\) have norm one.

\runinheading{Distance from the commutant of the fiber trace.} For every individual optimal representation of the original \(h=[X,Y]\) in \(M\) we have, with \(C_M(G)=\{G\}'\cap M\),

\JSdisplay{\begin{aligned}[c]
\operatorname{dist}(X,C_M(G))&=\left\lVert X\right\rVert ,\\
\operatorname{dist}(Y,C_M(G))&=\left\lVert Y\right\rVert .
\end{aligned}}
Indeed, \(E_{W^*(G)}(h)=G\) and \(\left\lVert G\right\rVert =1/2\) by Section~\hyperlink{j42}{4.6}. The expectation vanishes on each commutator with one factor commuting with \(G\), as one sees by testing against bounded Borel functions of \(G\) under the trace. For \(a,b\in C_M(G)\) this gives

\JSdisplay{\begin{aligned}[c]
\tfrac12&=\left\lVert E_{W^*(G)}([X-a,Y-b])\right\rVert \\
&\le2\left\lVert X-a\right\rVert \,\left\lVert Y-b\right\rVert .
\end{aligned}}
Taking infima over \(a,b\) and using the attained norm product \(1/4\) gives the two equalities. Thus an optimal pair can commute exactly with \(U=e^{4\pi\mathrm iG}\) even though each factor has distance equal to its full norm from \(C_M(G)\).

\runinheading{Simultaneous minimum for all tracial norms.} For \(L,S\ge0\) let \(c=2LS\). Denote by \(\mathcal C_{L,S}\) the commutators \([X,Y]\) with \(X,Y\in B\), \(\left\lVert X\right\rVert \le L\), and \(\left\lVert Y\right\rVert \le S\). In the fixed example, for \(B=M\) or \(C_M(U)\) and \(1\le p\le\infty\) we have

\JSdisplay{\min_{g\in\mathcal C_{L,S}}\left\lVert h-g\right\rVert _{p,\tau}
   =\left\lVert (\left\lvert h\right\rvert -c)_+\right\rVert _{p,\tau}.}
A single pair attains the minima for all \(p\). The truncated operator \(\operatorname{sgn}(h)\min(\left\lvert h\right\rvert ,c)\) again has center-valued symmetric spectral distribution. After normalization the theorem gives this precise commutator within both norm bounds. For \(c=0\) the zero pair suffices. The reverse bound follows as in Section~\hyperlink{j39}{4.5} by applying the trace-preserving expectation onto \(W^*(h)\).

\subsection{Properly infinite summands and arbitrary representations}
\hypertarget{j109}{}
\topic{The optimal factor norm in every representation}
Let \(\pi:\mathcal Z\to B(\mathcal H)\) be any nonzero nondegenerate representation. Set

\JSdisplay{\begin{gathered}[c]
N=\pi(\mathcal Z)'',\qquad T=\pi(h)/R,\\
p_\pm=1_{\{\pm1\}}(T).
\end{gathered}}
\begin{theorem}\leavevmode\label{r109x2}\hypertarget{r109x2}{}\ignorespaces
For the prescribed \(h\) we have

\JSdisplay{\min_{\substack{z\in N\\\Gamma(z)=\pi(h)}}\left\lVert z\right\rVert ^2
=R=\tfrac12 .}
For every \(\varepsilon>0\) one can choose such a minimizer and an element \(y\in N\) with \(y^2=0\), \(\left\lVert y\right\rVert \le\sqrt R\), and \(\left\lVert z-y\right\rVert <\varepsilon\). In particular this holds in the enveloping von Neumann algebra \(\mathcal Z^{**}\).

Thus among the factors already minimizing the operator norm the infimum of \(w(z)\) equals \(\sqrt R/2\). In every chosen representation \textbf{attainment} of this value is characterized by

\JSdisplay{\begin{gathered}[c]
\exists z\in N:\ 
\begin{cases}
\Gamma(z)=\pi(h),\\
w(z)=\sqrt R/2
\end{cases}\\
\Longleftrightarrow\quad p_-\sim_N p_+ .
\end{gathered}}
The right-hand side means that \(N\) contains a partial isometry with initial projection \(p_-\) and final projection \(p_+\). Two zero projections satisfy the condition.
\end{theorem}

\runinheading{Necessity.} We have \(\left\lVert \Gamma(v)\right\rVert \le\left\lVert v\right\rVert ^2\le4w(v)^2\). Equality in the numerical radius bound thus makes \(v=z/\sqrt R\) a contraction with \(\Gamma(v)=T\). By \hyperlink{r103x0}{Lemma~2.13} the element \(v\) maps the negative endpoint eigenspace isometrically into the positive one. For \(v^*\) the reverse holds, and \(v^*v\) and \(vv^*\) act as the identity on the respective spaces. Thus \(vp_-\) is the desired partial isometry.

\runinheading{The finite summand.} Decompose \(N\) centrally into its finite and properly infinite parts. On a nonzero finite summand every normal tracial state restricts to the unique trace on \(\mathcal Z\). These normal traces agree by ultraweak density of the represented algebra and form a separating family \cite[Chapter~8]{kadison-ringrose}. Thus there is a unique faithful normal tracial state and the finite part is a factor. It has type \(\mathrm{II}_1\) since \(\mathcal Z\) is simple and infinite dimensional. The trace measure of \(\pi(h)\) is uniform there, so \(p_-=p_+=0\) holds on this summand. By \hyperlink{r95x1}{Theorem~5.2} one can choose norm-minimizing factors arbitrarily close to a square-zero element. For attainment of the numerical radius bound, Section~\hyperlink{j104}{2.5} gives the required map of \(M_2\).

\runinheading{Spectral projections in the properly infinite part.} Write \(1\) for the unit of this part. For every nonempty open interval \(I\subset(-1,1)\) we have

\JSdisplay{1_I(T)\sim_N1 .}
Choose a nonnegative continuous function \(f\) compactly supported in \(I\) and nonzero on the spectrum of \(h/R\). By simplicity of \(\mathcal Z\) the closed ideal generated by \(f(h/R)\) is all of \(\mathcal Z\). Thus there is a finite sum \(\sum_i a_i f(h/R)b_i\) that is invertible. The column with entries \(f(T)^{1/2}\pi(b_i)\) is left invertible. Its polar factor shows that \(1\precsim P^{\oplus m}\) for \(P=1_I(T)\) and some finite \(m\).

On no nonzero central part can \(P\) be finite, for then \(P^{\oplus m}\) and hence the corresponding unit would be finite there. Projection comparison \cite[Sections~6.2–6.3]{kadison-ringrose} shows that \(P\) is properly infinite. Thus \(P^{\oplus m}\precsim P\) and consequently \(P\sim_N1\). The same holds for every Borel subset of \([-1,1]\) containing such an interval. This argument requires no separability of \(\mathcal H\).

The following proof treats the properly infinite part. Central sums of the factors give the conclusions in \(N\). On a separable infinite-dimensional Hilbert space, Radjavi's criterion characterizes the existence of a self-commutator in terms of the essential spectrum \cite{sourour}.

\hypertarget{j110}{}
\topic{A construction with weighted unilateral shifts}
We work with \(\left\lVert T\right\rVert =1\) and the projection comparisons in Section~\hyperlink{j109}{5.2}. All spectral projections and partial isometries in the construction belong to \(N\). For fixed \(0<\eta<1\) we construct \(v,y\in N\) with

\JSdisplay{\begin{gathered}[c]
\Gamma(v)=T,\qquad \left\lVert v\right\rVert =1,\\
y^2=0,\qquad \left\lVert y\right\rVert \le1,\quad \left\lVert v-y\right\rVert <\eta .
\end{gathered}}
Whenever \(p_-\sim_Np_+\) holds we also attain \(w(v)=1/2\).

\runinheading{The equation on a sequence of spectral projections.} Let \(e_0,e_1,\ldots\) be pairwise orthogonal spectral projections, each equivalent to \(1\). Choose partial isometries \(u_j\) from \(e_0\) onto \(e_j\) with \(u_0=e_0\). In the initial corner put

\JSdisplay{\begin{aligned}[c]
T_j&=u_j^*Tu_j,\qquad B_{-1}=0,\\
B_j&=B_{j-1}-T_j \quad(j\ge0).
\end{aligned}}
If \(0\le B_j\le e_0\) for all \(j\), the strong sum defines a contraction \(v\) by

\JSdisplay{v=\sum_{j\ge0}u_{j+1}\sqrt{B_j}\,u_j^* .}
The strong sums for \(v\) and \(v^*\) exist by orthogonality of the initial and final spaces. On \(e_j\) the element \(\Gamma(v)\) equals \(u_j(B_{j-1}-B_j)u_j^*=Te_j\). For the reversed signs apply the same construction to \(-T\) and take the adjoint.

\smalltopic{Two large spectral blocks and a small continuation}
Choose \(0<d<\min(1/16,\eta^2/4)\). For the norm assertion alone use one main interval \((d,1]\) on the absolute-value axis with upper endpoint \(r=1\). For the additional radius assertion, first pair the endpoint projections by a partial isometry from \(p_-\) onto \(p_+\). On their sum this immediately gives a square-zero factor for \(T\). Then partition \((d,1)\) into countably many intervals with upper endpoint \(r<1\), for example with division points \(1-(1-d)2^{-j}\). Assign each division point only once.

Subdivide each main interval into \(4m\) equal cells of length \(\delta\). Choose \(\sqrt{3\delta}<\eta/2\). For the radius assertion also require

\JSdisplay{\sqrt{3\delta}<(1-\sqrt r)/2 .}
Number each four consecutive cells in descending order of absolute value as \(I_1,I_2,I_3,I_4\). Use the pairs \((I_1,I_3)\) and \((I_2,I_4)\). For each such pair \((I,J)\) form two sequences. Start the first with the projections for \(-I\) and \(+J\) and the second with \(+I\) and \(-J\). For the second use \(-T\). In both sequences \(B_0=-T_0\) is positive with norm at most \(r\). A whole cell separates the absolute values in the first and second blocks. Thus on the common initial corner we have

\JSdisplay{\delta e_0\le B_1=B_0-T_1\le3\delta e_0 .}
by the scalar interval bounds, also for noncommuting compressions. Append positive spectral intervals near zero to the first sequence and negative ones to the second, with sum of absolute upper bounds less than \(\delta/2\). In the respective sign coordinates we thus have

\JSdisplay{(\delta/2)e_0\le B_j\le3\delta e_0\qquad(j\ge1).}
Let \(y\) be just the first term of the shift, again taking its adjoint on the second sequence. Then \(y^2=0\). Orthogonality of the blocks gives \(\left\lVert y\right\rVert \le\sqrt r\) and \(\left\lVert v-y\right\rVert \le\sqrt{3\delta}\). Under the additional radius condition we obtain on this sequence

\JSdisplay{w(v)\le \sqrt r/2+\sqrt{3\delta}<1/2 .}
\smalltopic{Partition of all small spectral intervals}
Partition \((0,d]\) into bands with lower and upper endpoints \(d2^{-n-1}\) and \(d2^{-n}\), \(n\ge0\), each closed at the upper end. The index set is the disjoint union of the sequences

\JSdisplay{\begin{gathered}[c]
n_j(m)=4^jm-1,\\
m\ge1,\quad 4\nmid m .
\end{gathered}}
For each of the countably many large pairs choose a distinct \(m\) large enough that \(\sum_{j\ge0}d2^{-n_j(m)}<\delta/2\). The same absolute-value bands are available once with each sign, giving both sequences of the pair the required continuations.

For each unused \(m\), start two sequences at the two signs of the band \(n_0(m)\) instead. Append all subsequent bands with sign opposite to that of the initial band. Their upper endpoints sum to at most \(d2^{-n_0(m)-2}\) since \(n_1(m)-n_0(m)=3m\ge3\). The smallest absolute value in the initial band is \(d2^{-n_0(m)-1}\). Thus the weights \(B_j\) remain positive and at most \(d e_0\). On these sequences one may take \(y=0\). The resulting shift has norm at most \(\sqrt d<\min(\eta/2,1/2)\).

Each spectral projection for \(T\ne0\) has now been used exactly once. On the kernel put \(v=y=0\). The orthogonal sums satisfy \(\left\lVert v\right\rVert \le1\) and \(\left\lVert v-y\right\rVert \le\eta/2\). From \(\left\lVert \Gamma(v)\right\rVert =1\) we obtain \(\left\lVert v\right\rVert =1\). For equivalent endpoint projections the bound on each sequence gives \(w(v)\le1/2\) globally, and \(2w(v)\ge\left\lVert v\right\rVert\) forces equality. Rescaling by \(\sqrt R\) proves \hyperlink{r109x2}{Theorem~5.5}.

\runinheading{The limit of passage to \(\mathcal Z\).} On each large sequence all shift weights from the second edge onward have norm at least \(\sqrt{\delta/2}\). There the partial sums of the shift fail to converge in operator norm. The construction thus gives a factor in the weak closure.

\hypertarget{j111}{}
\topic{A representation test for sequences minimizing the numerical radius}
Let \(h=\Gamma(z)\) and \(\left\lVert h\right\rVert =R>0\) belong to a unital \(C^*\)-algebra. In a representation let \(\xi\) be a unit vector with \(h\xi=-R\xi\). Use the represented operators and set \(\eta=z\xi/\left\lVert z\xi\right\rVert\). For \textbf{every} exact factor we have

\JSdisplay{\begin{gathered}[c]
\left\lVert z\xi\right\rVert ^2\ge R,\\
\langle(R1-h)\eta,\eta\rangle
\le 4w(z)^2-R .
\end{gathered}}
\begin{proof}
 Write \(P=z^*z\) and \(Q=zz^*\). Since \(Q-P=h\), we have \(a=\langle P\xi,\xi\rangle=R+\langle Q\xi,\xi\rangle\ge R\). The definition of the numerical radius gives

\JSdisplay{\begin{aligned}[c]
P+Q&=2\bigl((\operatorname{Re}z)^2+
                 (\operatorname{Im}z)^2\bigr)\\
&\le 4w(z)^2 1 .
\end{aligned}}
Hence \(2Q\le4w(z)^2 1+h\). Since \(z^*Qz=P^2\) we obtain

\JSdisplay{\begin{gathered}[c]
L=\langle(R1-h)\eta,\eta\rangle,\\
L\le R+4w(z)^2-2\left\lVert P\xi\right\rVert ^2/a\\
\le R+4w(z)^2-2a .
\end{gathered}}
A sequence with \(w(z_j)\to\sqrt R/2\) also satisfies \(\left\lVert z_j\right\rVert ^2\to R\) since \(R\le\left\lVert z_j\right\rVert ^2\le4w(z_j)^2\).
\end{proof}

\runinheading{Consequence for the embeddings in Section~\hyperlink{j87}{3.6}.} In that representation \(h\) has eigenvalue \(-R\) but does not have eigenvalue \(+R\). Section~\hyperlink{j109}{5.2} nevertheless gives exact operator-norm-minimizing factors in this weak closure. Their numerical radii come arbitrarily close to \(\sqrt R/2\). For \textbf{every} sequence of exact factors \(z_j\) in the weak closure or in \(\mathcal Z\) minimizing the numerical radius, and for fixed \(j\), we have

\JSdisplay{\liminf_{m\to\infty}\left\lVert z_j-z_m\right\rVert 
\ge\sqrt{2R}=1 .}
Indeed, \((R1-h)^{1/2}\eta_m\) tends to zero in norm. Since \((R1-h)^{1/2}\) has dense range, \(\eta_m\rightharpoonup0\) follows. At the same time \(\left\lVert z_m\xi\right\rVert ^2\to R\). Squaring the Hilbert space norm therefore gives

\JSdisplay{\lim_m\left\lVert (z_j-z_m)\xi\right\rVert ^2=\left\lVert z_j\xi\right\rVert ^2+R .}
This requires no assumption about the powers \(z_j^2\). In this particular representation the optimal operator norm is attained while the optimal numerical radius is unattained.

\subsection{Spectral supports, metric projections, and relative factors}
\hypertarget{j94}{}
\topic{Minimal spectral supports and finite tracial norms of an exact factor}
Let \(h=\iota_0(H)\) with fixed \(\iota_0\), \(E=\operatorname{her}(\left\lvert h\right\rvert )\), and \(b=h_-\). For self-adjoint \(T\) write \(N_T(s)=\tau(1_{(s,\infty)}(T))\). For \(1\le p<\infty\) let \(\left\lVert z\right\rVert _{p,\tau}=\tau(\left\lvert z\right\rvert ^p)^{1/p}\). All infima below range over \(z\in E\) satisfying \(\Gamma(z)=h\).

\begin{theorem}\leavevmode\label{r94x1}\hypertarget{r94x1}{}\ignorespaces
For all \(s\ge0\) and \(1\le p<\infty\) we have

\JSdisplay{\begin{aligned}[c]
\inf_z N_{z^*z}(s)&=(\tfrac12-s)_+,\\
\inf_z\left\lVert z\right\rVert _{p,\tau}^2
   &=\frac{1}{2(p+2)^{2/p}} .
\end{aligned}}
In particular, \(1/2\) is the infimum of the support trace \(d_\tau(\left\lvert z\right\rvert )\) and \(1/8\) is the infimum of \(\tau(z^*z)\). A single sequence of exact factors approximates the first formula uniformly in \(s\) and the second for every finite \(p\). An exact factor attains the infimum for a finite \(p\) if and only if \(z^2=0\). It then attains all the finite infima. For the generic embeddings from Section~\hyperlink{j32}{4.3} none is attained.

For a general atomless symmetric trace measure the right-hand sides are \(N_b(s)\) and \(\tau(b^{p/2})^{2/p}\). By Section~\hyperlink{j91}{6.7} the formula for the finite tracial norms and its equality criterion hold also for symmetric trace measures with atoms.
\end{theorem}

\begin{proof}
 For every exact \(z\) we have \(z^*z\ge-h\). For \(s\ge0\) this gives \(N_{z^*z}(s)\ge N_{-h}(s)=N_b(s)\), using only monotonicity of the traces of the spectral cuts. The projections of \(-h\) onto \((s,\infty)\) and of \(z^*z\) onto \((-\infty,s]\) have zero intersection.

For the factors in Section~\hyperlink{j91}{6.7} the common error is even positive. In the same two-component coordinates,

\JSdisplay{\begin{gathered}[c]
zz^*=h_++D,\qquad z^*z=h_-+D,\\
D=\operatorname{diag}(d^*d,dd^*)\ge0,\\
\left\lVert D\right\rVert =\left\lVert d\right\rVert ^2,\qquad d_\tau(D)<\eta .
\end{gathered}}
and hence \textbf{all} thresholds satisfy simultaneously

\JSdisplay{0\le N_{z^*z}(s)-N_b(s)\le d_\tau(D).}
Indeed, the projections of \(b+D\) onto \((s,\infty)\), of \(b\) onto \((-\infty,s]\), and onto the kernel of \(D\) have zero common intersection. The dimension inequality for projections gives the upper bound. Uniform distribution of \(h\) gives \(N_b(s)=(1/2-s)_+\).

Set \(\alpha=p/2\). Integrating the lower bound for \(N_{z^*z}\) against \(\alpha s^{\alpha-1}\,ds\) gives \(\tau((z^*z)^\alpha)\ge\tau(b^\alpha)\). The upper bound for the infimum also follows directly from \(\left\lVert z^*z-b\right\rVert \to0\) and continuous functional calculus. For \(R=1/2\) we have

\JSdisplay{\tau(b^{p/2})=\int_0^{1/2}s^{p/2}\,ds
             =\frac{R^{p/2}}{p+2}.}
If a factor attains the lower bound at a finite \(p\), then \(N_{z^*z}\) and \(N_b\) agree almost everywhere on \((0,\infty)\). Integration without a weight gives \(\tau(z^*z)=\tau(b)\). In the tracial closure put \(e=1_{(-\infty,0)}(h)\), \(P=z^*z\), and \(Q=zz^*\). From \(b=e(P-Q)e\) we obtain

\JSdisplay{\begin{aligned}[c]
0&=\tau(P)-\tau(b)\\
 &=\tau((1-e)P(1-e))+\tau(eQe).
\end{aligned}}
By faithfulness of the trace, \(P=ePe\) and \(Q=(1-e)Q(1-e)\). The initial and final supports of \(z\) are orthogonal, hence \(z^2=0\). Conversely, \(z^2=0\) immediately gives \(z^*z=b\). The exclusion for the set in Section~\hyperlink{j32}{4.3} follows as in Section~\hyperlink{j92}{4.5}. 
\end{proof}
Attainment of the \textbf{operator norm} at the original embedding remains the question in Section~\hyperlink{j93}{2.4}.

\hypertarget{j107}{}
\topic{The least norm error for a prescribed factor norm}
Let \(A=\mathcal Z\) and \(h=\iota_0(H)\) be as in Section~\hyperlink{j12}{3.4}, and let \(R=\left\lVert h\right\rVert =1/2\), \(E=\operatorname{her}_A(\left\lvert h\right\rvert )\), and \(\Gamma(v)=vv^*-v^*v\). Keep the embedding fixed. Write \(a=h_+\) and \(b=h_-\).

\begin{theorem}\leavevmode\label{r107x1}\hypertarget{r107x1}{}\ignorespaces
For every \(0\le t<R\) we have in the original algebra

\JSdisplay{\min_{\substack{v\in E,\ v^2=0\\\left\lVert v\right\rVert ^2\le t}}
       \left\lVert h-\Gamma(v)\right\rVert =R-t .}
A minimizer can be chosen with \(\left\lVert v\right\rVert ^2=t\) and with the two order estimates

\JSdisplay{\begin{aligned}[c]
(t/R)a&\le vv^*\le a,\\
(t/R)b&\le v^*v\le b .
\end{aligned}}
Even allowing all factors in \(A\) leaves \(R-t\) as the minimum error. The same theorem holds for any nonzero \(h=h^*\in\mathcal Z\) with symmetric trace measure, with \(R=\left\lVert h\right\rVert\) in this case.
\end{theorem}

\runinheading{Approximation of the spectral cut.} Set \(f_t(s)=\min(s,t)\) for \(s\ge0\) and \(h_t=f_t(a)-f_t(b)\). For \textbf{fixed} \(0<t<R\) one can choose minimizers such that simultaneously in norm

\JSdisplay{v_jv_j^*\longrightarrow f_t(a),\qquad
v_j^*v_j\longrightarrow f_t(b).}
\smalltopic{The common lower spectral cut}
For \(t=0\) take \(v=0\). Suppose \(0<t<R\). Choose \(1<d<2\) so close to one that \(td^2\le R\). Take \(F_a=\overline{aA}\) as the common module and on it take \(W=a\). The cutdown modules of \(b\) and \(a\) have equal support traces at the same height. At distinct interior heights the traces are strictly ordered because the faithful trace has full support on the spectral interval. Apply the alternating embedding of cutdown modules from Section~\hyperlink{j62}{12.5} directly to \(b\) and \(W=a\) with the refined grid of Section~\hyperlink{j72}{12.5}. This gives a unitary identification \(\overline{bA}\to F_a\). For the image \(c_-\) of \(b\) and for \(c_+=a\) we have, with \(P_c(s)=1_{(s,\infty)}(c)\) at every \(s>0\),

\JSdisplay{P_W(d\,s)\le P_c(s)\le P_W(s/d).}
using in Section~\hyperlink{j62}{12.5} the refined grid of cuts from Section~\hyperlink{j72}{12.5} and rescaling to \([0,R]\). Integrating up to \(R\) and up to \(t\) gives for both \(c\)

\JSdisplay{\begin{aligned}[c]
W/d&\le c\le f_R(dW),\\
f_t(W/d)&\le f_t(c)\le f_t(dW).
\end{aligned}}
For \(k=f_t(W/d)\) we have \(\left\lVert k\right\rVert =t\) since \(R/d\ge t\). From \(td^2\le R\) we obtain pointwise on \([0,R]\)

\JSdisplay{(t/R)f_R(d\,s)\le f_t(s/d).}
Thus \((t/R)c\le k\le c\) holds for both signs. The second of the enclosed inequalities also gives

\JSdisplay{0\le f_t(c)-k\le t(1-d^{-2})1 .}
Indeed, \(t(1-d^{-2})\) is the maximum of \(f_t(ds)-f_t(s/d)\) for \(0\le s\le R\). The estimate uses spectral projections and requires no commutation of \(c\) and \(W\).

On the direct sum module, \(E\) is the algebra of compact module operators. In the chosen coordinates \(h\) and the desired factor are

\JSdisplay{h=\begin{pmatrix}c_+&0\\0&-c_-\end{pmatrix},
\qquad
v=\begin{pmatrix}0&\sqrt k\\0&0\end{pmatrix}.}
Since \(f_t(0)=0\) and since \(W\) is compact, transporting \(v\) back gives an element of \(E\). We have \(v^2=0\). On the two sign modules the remainders are \(c_+-k\) and \(-(c_--k)\) respectively. Both have norm at most \(R-t\). Conversely, for any \(z\) with \(\left\lVert z\right\rVert ^2\le t\),

\JSdisplay{\left\lVert h-\Gamma(z)\right\rVert \ge R-\left\lVert \Gamma(z)\right\rVert \ge R-t.}
proving minimality. Taking \(d\) to one with \(t\) fixed gives both norm limits for the products by the explicit estimate.

\runinheading{A second choice fixing the positive product.} Under the same norm bounds one may also fix \(v_jv_j^*=f_t(a)\) exactly for each \(j\). In the proof replace \(k\) by \(k'=f_t(W)=f_t(a)\). For the negative corner,

\JSdisplay{\begin{aligned}[c]
c_--k'&\le c_--k\le(R-t)1,\\
k'-c_-&\le k'-k\le t(1-d^{-1})1 .
\end{aligned}}
and the last bound is at most \(R-t\). The positive block attains the error \(R-t\). Since \(k'\) and \(f_t(c_-)\) both lie between \(f_t(W/d)\) and \(f_t(dW)\), here too \(\Gamma(v_j)\to h_t\) converges. Each \(\Gamma(v_j)\) obtained by the second choice even has exactly the same trace measure as \(h_t\). Its orthogonal sign parts \(v_jv_j^*\) and \(v_j^*v_j\) have identical positive spectral distributions, and the original parts \(a,b\) are uniformly distributed.

\runinheading{Behavior at the endpoint.} For each fixed embedding the infimum of the error is still zero at \(t=R\). For the embeddings of Section~\hyperlink{j32}{4.3} it is unattained for \(v^2=0\) even in the tracial closure. Dropping the square-zero condition, Section~\hyperlink{j99}{5.3} gives exact factors in \(E\) for every \(t>R\) with \(\left\lVert z\right\rVert ^2\le t\). Attainment at precisely \(t=R\) in \(A\) remains open.

\hypertarget{j108}{}
\topic{Minimum tracial norm error and uniqueness of the spectral cut}
Again let \(h\) be uniform on \([-R,R]\) and let \(0<t<R\). Write \(\left\lVert x\right\rVert _{p,\tau}=\tau(\left\lvert x\right\rvert ^p)^{1/p}\). For \(1\le p<\infty\) we have

\JSdisplay{\begin{gathered}[c]
\inf_{\substack{v\in E,\ v^2=0\\\left\lVert v\right\rVert ^2\le t}}
     \left\lVert h-\Gamma(v)\right\rVert _{p,\tau}\\
=\left(\frac{(R-t)^{p+1}}{R(p+1)}\right)^{1/p}.
\end{gathered}}
The same sequence from Section~\hyperlink{j107}{5.3} attains the operator-norm minimum \textbf{at each term} and approximates the above infima \textbf{for all} finite \(p\). For finite \(p\) equality holds precisely when \(\Gamma(v)=h_t\). For the embeddings of Section~\hyperlink{j32}{4.3} no such square-zero factor exists for any \(0<t<R\), even in \(M=\pi_\tau(A)''\).

\smalltopic{Uniqueness of the metric projection, including the case p equals one}
Let \(k=k^*\in M\) satisfy \(\left\lVert k\right\rVert \le t\). Put \(D=(\left\lvert h\right\rvert -t)_+\) and \(P_\pm=1_{(t,\infty)}(\pm h)\). For \(p=1\) let \(F=P_+-P_-\), and for \(p>1\) let \(F=(P_+-P_-)D^{p-1}\). Since \(-t1\le k\le t1\), we have

\JSdisplay{\tau(F(h-k))\ge\tau(D^p).}
The excess is the sum of the traces of the compressions of \(t1-k\) and \(t1+k\) to \(P_+\) and \(P_-\), weighted by \(\left\lvert F\right\rvert\). For \(p>1\) the element \(F\) has dual norm \(\left\lVert D\right\rVert _{p,\tau}^{p-1}\), and for \(p=1\) we have \(\left\lVert F\right\rVert \le1\). Hölder's inequality gives \(\left\lVert h-k\right\rVert _{p,\tau}\ge\left\lVert D\right\rVert _{p,\tau}\). At equality the two weighted traces vanish. Faithfulness of the trace gives \((t1\mp k)^{1/2}\left\lvert F\right\rvert ^{1/2}P_\pm=0\). Thus \(kP_\pm=\pm tP_\pm\). These two projections reduce \(k\) and \(h\). On their sum the contribution to the \(p\)th power of the error already equals \(\tau(D^p)\). On the complement we must therefore have \(k=h\). This says precisely \(k=h_t\). Substitution gives the converse.

Integration against the uniform distribution gives

\JSdisplay{\begin{aligned}[c]
\tau(D^p)&=R^{-1}\int_t^R(s-t)^p\,ds\\
&=\frac{(R-t)^{p+1}}{R(p+1)}.
\end{aligned}}
For the sequence \(v_j\) in Section~\hyperlink{j107}{5.3} we have \(\Gamma(v_j)\to h_t\) in norm. This gives the infima. Moreover, for \(p=2\) and every admissible \(k\) we have

\JSdisplay{\left\lVert h-k\right\rVert _{2,\tau}^2
\ge \left\lVert D\right\rVert _{2,\tau}^2+\left\lVert h_t-k\right\rVert _{2,\tau}^2 .}
by expanding the product, since \(\tau((h-h_t)(h_t-k))\ge0\) by the same order calculation.

\runinheading{When both product constraints can be met simultaneously.} If \(vv^*=f_t(a)\) and \(v^*v\le b\), then \(v^*v=f_t(b)\) already follows. Indeed, \(\tau(v^*v)=\tau(f_t(b))\), hence \(\left\lVert b-v^*v\right\rVert _{1,\tau}=\tau((b-t)_+)\). The uniqueness argument just given for the positive element \(b\) yields the equation. The disjoint sign supports then also give \(v^2=0\) and \(\Gamma(v)=h_t\).

\runinheading{Nonattainment.} From \(v^2=0\) and \(\Gamma(v)=h_t\) we obtain \(h_t v=-v h_t\), and \(v\) commutes with \(\left\lvert h_t\right\rvert\). For a nonzero continuous function \(f\) compactly supported in \((0,t)\), the element \(x=f(\left\lvert h_t\right\rvert )v\) is nonzero since \(vv^*=f_t(a)\). On this part of the spectrum \(h_t\) and \(h\) agree, hence \(hx=-xh\). By \hyperlink{r32x1}{Theorem~4.14} there is no such vector \(x\in L^2(M,\tau)\). Allowing arbitrary factors in \(M\), one attains the same tracial norm error for every embedding. Indeed, \(h_t\) has symmetric trace measure and norm \(t\), and Section~\hyperlink{j95}{5.1} gives \(h_t=\Gamma(z)\) with \(\left\lVert z\right\rVert ^2=t\).

\hypertarget{j99}{}
\topic{Exact factors in the Jiang–Su algebra that asymptotically commute with the phase}
Again let \(h=\iota_0(H)\), \(R=1/2\), \(a=h_+\), \(b=h_-\), and \(E=\operatorname{her}(\left\lvert h\right\rvert )\). There exists a sequence \(z_j\in E\) with

\JSdisplay{\begin{gathered}[c]
\Gamma(z_j)=h,\qquad \left\lVert z_j\right\rVert ^2\longrightarrow\tfrac12,\\
\left\lVert [U,z_j]\right\rVert \longrightarrow0,\qquad \left\lVert z_j^2\right\rVert \longrightarrow0,\\
z_jz_j^*=a+D_j,\qquad z_j^*z_j=b+D_j,\\
D_j\ge0,\qquad \left\lVert D_j\right\rVert +d_\tau(D_j)\longrightarrow0 .
\end{gathered}}
In particular, for each \(j\) we have exactly \(h\) equal to \(\mathrm i[A_j,B_j]\) with self-adjoint \(A_j,B_j\in E\), both asymptotically commuting in norm with \(U\) and with norms tending to \(1/2\).

\begin{proof}
 Fix a support trace bound \(\eta>0\). For the initial factors \(w'_t\) in Section~\hyperlink{j91}{6.7} choose a subsequence from Section~\hyperlink{j26}{4.2} with

\JSdisplay{\begin{gathered}[c]
\left\lVert [U,w'_t]\right\rVert <t,\quad \left\lVert (w'_t)^*w'_t-b\right\rVert <t^2,\\
d_\tau\bigl(\lvert(w'_t)^*w'_t-b\rvert\bigr)<\eta/4 .
\end{gathered}}
There \(w'_t(w'_t)^*=a\), and \((w'_t)^*w'_t\) has the same support as \(b\). The correction \(w_t=w'_t e^{-tJ}\) from Section~\hyperlink{j91}{6.7} satisfies \(\left\lVert w_t-w'_t\right\rVert \to0\) at fixed \(\eta\). In the coordinates of that proof the factors are

\JSdisplay{w_t=\begin{pmatrix}0&\sqrt{c_t}\\0&0\end{pmatrix},
\qquad
z_t=\begin{pmatrix}0&P_t\\d_t&0\end{pmatrix}.}
Since \(P_t^2=c_t+d_t^*d_t\) and \(\left\lVert d_t\right\rVert \to0\), we have \(\left\lVert P_t-\sqrt{c_t}\right\rVert \le\left\lVert d_t\right\rVert\). This gives \(\left\lVert z_t-w'_t\right\rVert \to0\). As \(\left\lVert w'_t\right\rVert ^2=R\) and \((w'_t)^2=0\), we obtain the norm limits and \(\left\lVert [U,z_t]\right\rVert \to0\). For \(D_t=\operatorname{diag}(d_t^*d_t,d_t d_t^*)\) the assertions follow from Section~\hyperlink{j94}{5.3}. Finally choose \(\eta=1/j\) and then \(t\) small enough for all norm errors. The two self-adjoint factors are \((z_j+z_j^*)/\sqrt2\) and \((z_j^*-z_j)/(\mathrm i\sqrt2)\). For \(w'_t\) the corresponding expressions have norm exactly \(\sqrt{R/2}\) by \((w'_t)^2=0\).
\end{proof}

\hypertarget{j100}{}
\topic{Functions of the fiber trace compatible with the optimal factors}
Fix \(I=[-1/2,1/2]\), \(f\in C(I)\), and \(1\le p<\infty\). Write

\JSdisplay{m_p=\frac{1}{2(p+2)^{2/p}} .}
\begin{theorem}\leavevmode\label{r100x2}\hypertarget{r100x2}{}\ignorespaces
The following three conditions are equivalent.

\textup{(1)}\enspace \(f(t)=f(t-1/2)\) for all \(0\le t\le1/2\).

\textup{(2)}\enspace There exists a norm-bounded sequence \(z_j\in E\) with \(\Gamma(z_j)=h\), \(\left\lVert z_j\right\rVert _{p,\tau}^2\to m_p\), and \(\left\lVert [f(G),z_j]\right\rVert _{2,\tau}\to0\).

\textup{(3)}\enspace There exist \(z_j\in M\) satisfying all the following equations for each \(j\). Moreover, \(\left\lVert z_j\right\rVert _{p,\tau}^2\to m_p\).

\JSdisplay{\begin{gathered}[c]
\Gamma(z_j)=h,\qquad \left\lVert z_j\right\rVert ^2=\tfrac12,\\
[f(G),z_j]=0 .
\end{gathered}}
Assuming (1), the same sequence from Section~\hyperlink{j99}{5.3} works in (2) for all finite \(p\) and all such \(f\). It even satisfies \(\left\lVert [f(G),z_j]\right\rVert \to0\). In (3) the same sequence from \(C_M(U)\) works for all \(p,f\). Consequently for the fixed \(h\), even with the additional requirement \(\left\lVert z\right\rVert ^2=1/2\) in \(C_M(U)\), we have

\JSdisplay{\inf_{\substack{\Gamma(z)=h\\ \left\lVert z\right\rVert ^2=1/2}}
       \left\lVert z\right\rVert _{p,\tau}^2=m_p,\qquad 1\le p<\infty .}
\end{theorem}

\runinheading{From (1) to the factors.} Condition (1) says precisely \(f(G)\in C^*(U)\). For the factors from Section~\hyperlink{j99}{5.3} the expression \(\left\lVert [U^*,z_j]\right\rVert\) also tends to zero since \(U\) is unitary. Approximation by Laurent polynomials gives (2). For (3) take the factors from Section~\hyperlink{j95}{5.1} for \(\varepsilon_j\downarrow0\). From \(\left\lVert z_j-w_j\right\rVert \to0\), \(w_j^2=0\), and \(\Gamma(z_j)=h\) we obtain

\JSdisplay{\begin{gathered}[c]
w_j^*w_j=(\Gamma(w_j))_-\longrightarrow b,\\
z_j^*z_j\longrightarrow b
\end{gathered}}
in norm. Continuous functional calculus gives the conclusion for each finite \(p\). The lower bound from Section~\hyperlink{j94}{5.3} also holds in \(M\) by the same proof.

\runinheading{The fourth tracial norm.} Every exact factor \(z\in M\) satisfies

\JSdisplay{\left\lVert z\right\rVert _{4,\tau}^4=\tfrac1{24}+\left\lVert z^2\right\rVert _{2,\tau}^2 .}
Indeed, with \(P=z^*z\) and \(Q=zz^*\) the expression \(\tau(h^2)\) equals \(2\tau(P^2)-2\tau(PQ)\), and \(\tau(PQ)=\left\lVert z^2\right\rVert _{2,\tau}^2\). Here \(\tau(h^2)=1/12\).

\runinheading{Necessity for each finite \(p\).} Let \((z_j)\) be as in (2) or (3). Choose a common norm bound \(K>0\). Put \(\alpha=p/2\) and

\JSdisplay{\begin{gathered}[c]
P_j=z_j^*z_j,\quad Q_j=z_jz_j^*,\\
\Delta_j(s)=N_{P_j}(s)-N_b(s)\ge0 .
\end{gathered}}
By Section~\hyperlink{j94}{5.3} we have \(0\le\Delta_j\le1\), and \(\Delta_j\) vanishes for \(s>K^2\) since \(R=\left\lVert h\right\rVert \le\left\lVert z_j\right\rVert ^2\). Convergence to the minimal \(p\)-norm means

\JSdisplay{\alpha\int_0^{K^2}s^{\alpha-1}\Delta_j(s)\,ds\longrightarrow0 .}
On \([\delta,K^2]\) the weight is bounded away from zero for each \(0<\delta<K^2\). The unweighted contribution of \([0,\delta]\) is at most \(\delta\). Thus \(L_j=\tau(P_j)-\tau(b)\to0\). Let \(e=1_{(-\infty,0)}(h)\). The calculation in Section~\hyperlink{j94}{5.3} gives exactly

\JSdisplay{\begin{gathered}[c]
L_j=\left\lVert z_j(1-e)\right\rVert _{2,\tau}^2+\left\lVert e z_j\right\rVert _{2,\tau}^2,\\
\left\lVert z_j^2\right\rVert _{2,\tau}\le K\sqrt{2L_j}.
\end{gathered}}
The estimate follows by inserting \(1=(1-e)+e\) into \(z_j^2\). Now \(P_jQ_j=z_j^* z_j^2 z_j^*\) and therefore

\JSdisplay{\left\lVert (P_j+Q_j)^2-h^2\right\rVert _{2,\tau}\longrightarrow0 .}
Polynomial approximation of the square root on a common bounded interval gives \(P_j+Q_j\to\left\lvert h\right\rvert\) in \(2\)-norm. Together with \(Q_j-P_j=h\) this implies \(P_j\to b\) and \(Q_j\to a\) in that norm.

Set \(F=f(G)\). For every positive odd \(k\), cyclicity now gives

\JSdisplay{\begin{aligned}[c]
\tau(Fh^k)
 &=\lim_j\tau\bigl(F(Q_j^k-P_j^k)\bigr)\\
 &=\lim_j\tau\bigl([F,z_j]P_j^{k-1}z_j^*\bigr)=0 .
\end{aligned}}
The last equality follows from the \(2\)-norm condition and the uniform operator-norm bound. By the joint distribution formula in Section~\hyperlink{j26}{4.2} the vanishing of all these odd moments is precisely (1). This proves the converses from both (2) and (3).

\runinheading{Distance from the commutant of \(G\).} Every exact operator-norm-minimizing factor \(z\in M\) satisfies

\JSdisplay{\operatorname{dist}(z,C_M(G))=\left\lVert z\right\rVert =1/\sqrt2 .}
Let \(c\in C_M(G)\). The trace-preserving expectation onto \(W^*(G)\) sends \(h\) to \(G\) and, by Section~\hyperlink{j28}{4.2}, annihilates each commutator with one factor in the commutant of \(G\). The difference \(\Gamma(z)-\Gamma(z-c)\) is a sum of such commutators. Hence \(1/2=\left\lVert G\right\rVert \le\left\lVert \Gamma(z-c)\right\rVert \le\left\lVert z-c\right\rVert ^2\). Equality holds for \(c=0\).

\runinheading{The fixed embedding.} In \(M\) the bound \(1/2\) is attained even with exact commutation with \(U\). For the generic embeddings from Section~\hyperlink{j35}{4.4} no such exact factor can belong to the Jiang–Su algebra since there \(C_{\mathcal Z}(U)\) belongs to \(C_M(G)\). Each of these minimizers then also has distance \(1/\sqrt2\) from \(C_{\mathcal Z}(U)\). In \(\mathcal Z\) Section~\hyperlink{j99}{5.3} gives exact factors with asymptotic commutation for every embedding.

\clearpage\section{Positive decompositions with common source and target}\label{th6}
Here the initial and final products are prescribed separately. In addition to the least sum of squared norms, the number of factors determines whether a given allocation is attained in the algebra.

\subsection{The minimum sum of squared norms and its attainment}
\hypertarget{j113}{}
\topic{Two positive elements of equal trace}
\emph{Concerning \hyperlink{kern113}{Theorem D}.}\par
\runinheading{One step.} Write \(s>0\) and \(c\in\{a,b\}\). There exist \(t>0\) and \(x\in A\) with

\JSdisplay{\begin{aligned}[c]
\left\lVert x\right\rVert ^2&=t,\\
0\le a-xx^*&\le(s-t)1,\\
0\le b-x^*x&\le(s-t)1 .
\end{aligned}}
The maximum of the two remainder norms is then exactly \(s-t\) since at least one of the elements \(a,b\) has norm \(s\). The same \(t\) works for all nearby pairs of equal trace with their respective maximum norm.

\runinheading{Spectral cuts.} Use spectral projections in the tracial representation and the normal extension of \(\tau\). Put

\JSdisplay{\begin{aligned}[c]
N_c(u)&=\tau\bigl(1_{(u,\infty)}(c)\bigr),\\
m&=\tau(a)=\tau(b).
\end{aligned}}
In the case \(a=b=s1\) one can use \(x=\sqrt{s/4}\,1\) for all pairs \((a',b')\) in a neighborhood. Now suppose \((a,b)\ne(s1,s1)\). Faithfulness of the trace gives \(0<m<s\). The spectrum of each \(c\) is an interval in \([0,s]\) since \(A\) has no nontrivial projections. It meets \((0,s)\) even if \(c\) is scalar. Thus the trace measure gives positive mass to \((0,s)\). Integrating \(c/s\) gives for both \(c\)

\JSdisplay{\tau\bigl(1_{\{s\}}(c)\bigr)<m/s<N_c(0).}
The one-sided limits of the distribution functions give \(0<t<s/8\) with

\JSdisplay{\max_c N_c(s-4t)<\min_c N_c(3t).}
This strict inequality allows perturbations. From \(\left\lVert c'-c\right\rVert <\epsilon\) we obtain \(N_{c'}(u)\le N_c(u-\epsilon)\) for \(u>\epsilon\), since the ranges of \(1_{(u,\infty)}(c')\) and \(1_{[0,u-\epsilon]}(c)\) have zero intersection. The dimension formula for projections in the finite tracial representation gives the inequality. Interchanging \(c,c'\) gives the reverse estimate with shifted bound. Perturbing both components of a pair by less than \(t/3\) changes \(s\) by less than \(t/3\). Thus for each such pair, again denoted by \((a,b)\), with its own \(s>4t\), we have

\JSdisplay{\begin{aligned}[c]
U&=\max_c N_c(s-2t),\\
L&=\min_c N_c(2t),\qquad U<L .
\end{aligned}}
\runinheading{A common positive element.} Choose \(U<\rho_1<\rho_2<\rho_3<L\). Fix in \(A\) an element \(d\) with uniform trace measure on \([0,1]\), for example \(d=\iota_0(H)+\tfrac12 1\). Set \(u_i=1-\rho_i\). On \([0,1]\) let \(g\) increase linearly from \(0\) at \(u_3\) to \(1\) at \(u_2\), and let \(y\) increase linearly from \(0\) at \(u_2\) to \(1\) at \(u_1\). Extend both functions by zero to the left and one to the right. Put \(k(\lambda)=(\lambda-u_1)_+\). The associated elements in \(C^*(1,d)\) satisfy

\JSdisplay{\begin{gathered}[c]
gy=y,\qquad yk=k,\qquad \left\lVert y\right\rVert =1,\\
N_g(0)=\rho_3,\quad N_k(0)=\rho_1 .
\end{gathered}}
For \(c=a,b\) write \(B_c=\operatorname{her}_A((c-2t)_+)\). Strict comparison in \(A\) gives \(g\precsim(c-2t)_+\) since \(\rho_3<L\). By \cite[Proposition~4.1]{rordam-winter} unitary conjugation by some \(u_c\in A\) takes \((g-\tfrac12)_+\) into \(B_c\). Since \(g\) equals one on the supports of \(y\) and \(k\), the elements \(u_c y u_c^*\) and \(u_c k u_c^*\) also belong there.

Moreover, \(w_c=(c-(s-2t)1)_+\) belongs to \(B_c\). Since \(N_{w_c}(0)\le U<\rho_1\), we have \(w_c\precsim u_c k u_c^*\) in \(B_c\) by strict comparison in \(A\) \cite{bassi,rordam} and inheritance of Cuntz comparison by hereditary subalgebras. The algebra \(B_c\) also has stable rank one. By \cite[Proposition~4.1]{rordam-winter} there is a unitary \(\ell_c\) in the unitization of \(B_c\) with

\JSdisplay{\ell_c(w_c-t1)_+\ell_c^*
       \in\operatorname{her}_A(u_c k u_c^*) .}
Write \(V_c=\ell_c^*u_c\) and \(e_c=V_c yV_c^*\). Then \(e_c\) belongs to \(B_c\) and acts as the identity on \((c-(s-t)1)_+\) by \(yk=k\). In the bidual \(e_c\) is supported on \(1_{(2t,\infty)}(c)\) and equals one on \(1_{(s-t,\infty)}(c)\). Consequently

\JSdisplay{0\le c-te_c\le(s-t)1 .}
For the lower bound use \(te_c\le t1_{(2t,\infty)}(c)\le c\). For the upper bound split at the second spectral projection. There \(c-te_c=c-t1\), and on the complement \(c\le(s-t)1\). Hence the factor

\JSdisplay{\begin{gathered}[c]
x=\sqrt t\, V_a y^{1/2}V_b^*,\\
xx^*=te_a,\qquad x^*x=te_b
\end{gathered}}
gives the asserted step, including \(\left\lVert x\right\rVert ^2=t\).

\hypertarget{j114}{}
\topic{Norm convergence and saturation of the norm bound}
\begin{proof}[Proof of \hyperlink{r113x0}{Theorem~D}]
 Start with \((a_0,b_0)=(a,b)\). Let \(s_n\) denote the maximum of the norms of \(a_n,b_n\). For a nonzero pair let \(T_n\) be the supremum of all \(t\in(0,s_n]\) for which the step in Section~\hyperlink{j113}{6.1} is possible. Choose such a step with \(t_{n+1}>T_n/2\) and put

\JSdisplay{\begin{aligned}[c]
a_{n+1}&=a_n-x_{n+1}x_{n+1}^*,\\
b_{n+1}&=b_n-x_{n+1}^*x_{n+1},\\
s_{n+1}&=s_n-t_{n+1}.
\end{aligned}}
The positive remainders have equal trace. The construction stops if \(s_n=0\). Otherwise,

\JSdisplay{\sum_{j=1}^n t_j=s_0-s_n\le s_0 .}
so both series of products converge absolutely in norm. The positive limiting remainders \(a_\infty,b_\infty\) have equal trace. If their maximum norm were positive, Section~\hyperlink{j113}{6.1} would give a fixed \(t_*>0\) admissible for all sufficiently late pairs. Then \(t_{n+1}>t_*/2\) for all sufficiently large \(n\), contradicting summability. Thus both limiting remainders vanish. Hence \(\sum_j\left\lVert x_j\right\rVert ^2=s_0\). For every other representation the sum is at least \(s_0\) by the triangle inequality for \(a\) and for \(b\).

From \(x_jx_j^*\le a\) and \(x_j^*x_j\le b\) we obtain \(x_j\in\overline{aAb}\). More precisely, \(f_\epsilon(a)x_j f_\epsilon(b)\to x_j\) for \(f_\epsilon(\lambda)=\lambda/(\lambda+\epsilon)\) since both one-sided norm errors are at most \(\sup_{\lambda\ge0}\sqrt\lambda(1-f_\epsilon(\lambda))\). For \(a=h_+\) and \(b=h_-\) all products \(x_ix_j\) vanish by \(ba=0\). This also proves \hyperlink{r112x1}{Theorem~6.1}.
\end{proof}

\runinheading{Optimal error after each partial step.} Put \(S_0=0\), \(t_j=\left\lVert v_j\right\rVert ^2\), and \(S_n=\sum_{j=1}^n t_j\). For \(0\le\alpha\le1\) and \(t=S_{n-1}+\alpha t_n\) set

\JSdisplay{\begin{aligned}[c]
K(t)&=\sum_{j<n}\Gamma(v_j)+\alpha\Gamma(v_n),\\
K(R)&=h .
\end{aligned}}
The last summand is \(\Gamma(\sqrt\alpha\,v_n)\). The norm of each difference along the path is bounded by the sum of the lengths traversed. Since \(\left\lVert K(R)-K(0)\right\rVert =R\), we have for all \(0\le s\le t\le R\)

\JSdisplay{\begin{aligned}[c]
\left\lVert K(t)-K(s)\right\rVert &=t-s,\\
\left\lVert h-K(t)\right\rVert &=R-t .
\end{aligned}}
For \(t<R\) finitely many factors in \(K(t)\) suffice with sum of squared norms \(t\). Every other choice under the same norm bound has error at least \(R-t\). For the fixed uniformly distributed \(h\) even the positive and negative parts of \(h-K(t)\) both have norm \(R-t\) since both original parts have norm \(R\) and at most \(t\) in norm has been removed on each side.

\hypertarget{j112}{}
\topic{The minimum norm sum for a series of self-commutators}
Let \(A=\mathcal Z\) have normalized trace \(\tau\). For \(h=h^*\in A\) with \(\tau(h)=0\) put \(a=h_+\), \(b=h_-\), \(R=\left\lVert h\right\rVert\), and \(\Gamma(v)=vv^*-v^*v\).

\begin{theorem}\leavevmode\label{r112x1}\hypertarget{r112x1}{}\ignorespaces
There exists a finite or countable family \(v_j\in\overline{aAb}\) with

\JSdisplay{\begin{aligned}[c]
a&=\sum_j v_jv_j^*,\\
b&=\sum_j v_j^*v_j,\\
\sum_j\left\lVert v_j\right\rVert ^2&=R .
\end{aligned}}
All series converge absolutely in norm. In particular, \(h=\sum_j\Gamma(v_j)\) and \(v_i v_j=0\) for \textbf{all} \(i,j\). The factors belong to \(\operatorname{her}_A(\left\lvert h\right\rvert )\). For every representation of \(h\) as a series of self-commutators we have the reverse bound

\JSdisplay{\left\lVert h\right\rVert \le\sum_j\left\lVert v_j\right\rVert ^2 .}
since \(-\left\lVert v\right\rVert ^2 1\le\Gamma(v)\le\left\lVert v\right\rVert ^2 1\). For \(h=\iota_0(H)\) from Section~\hyperlink{j12}{3.4} the attained minimum is exactly \(1/2\).
\end{theorem}

\runinheading{Prescribing the first factor.} For the fixed \(h\) choose \(0<t<R\) and a minimizer \(v\) from Section~\hyperlink{j107}{5.3} with \(vv^*\le a\) and \(v^*v\le b\). Then we can prescribe \(v_1=v\) in \hyperlink{r112x1}{Theorem~6.1}. The remaining factors satisfy exactly

\JSdisplay{\sum_{j\ge2}\left\lVert v_j\right\rVert ^2=R-t .}
Indeed, \(r=h-\Gamma(v)\) has trace zero and norm \(R-t\). Its positive and negative parts are \(a-vv^*\) and \(b-v^*v\). Apply \hyperlink{r112x1}{Theorem~6.1} to \(r\). By \(ab=0\) the new factors also belong to \(\overline{aAb}\).

\hypertarget{j115}{}
\topic{Consequences of norm equality in a representation}
Consider a representation of \(A\), use the same symbols for the represented operators, and suppose \(h\xi=-R\xi\) for a unit vector \(\xi\). Every optimal series from \hyperlink{r112x1}{Theorem~6.1} satisfies term by term

\JSdisplay{\begin{gathered}[c]
v_j^*v_j\xi=t_j\xi,\qquad v_j^*\xi=0,\\
t_j=\left\lVert v_j\right\rVert _A^2 .
\end{gathered}}
since the nonnegative numbers \(t_j-\left\lVert v_j\xi\right\rVert ^2+\left\lVert v_j^*\xi\right\rVert ^2\) sum to zero. For \(t_i>0\) the vector \(\eta_i=v_i\xi/\sqrt{t_i}\) thus has norm one and \(v_i v_i^*\eta_i=t_i\eta_i\). By \(v_jv_i=0\), for every \(j\) we also have \(v_j\eta_i=0\).

In the representation of Section~\hyperlink{j87}{3.6} the element \(h\) has no eigenvalue \(+R\). Thus for \textbf{each} \(i\) with \(t_i>0\) we have

\JSdisplay{\begin{aligned}[c]
0&<R-\langle h\eta_i,\eta_i\rangle\\
 &=\sum_{j\ne i}\bigl(t_j-\left\lVert v_j^*\eta_i\right\rVert ^2\bigr).
\end{aligned}}
Hence at least one other summand fails to attain its norm at \(\eta_i\). In particular the vectors \(\eta_j\) with \(t_j>0\) cannot all span the same line. The series in Section~\hyperlink{j112}{6.1} remains optimal for these embeddings.

\hypertarget{j116}{}
\topic{A projection criterion for attainment of the minimum}
\begin{theorem}\leavevmode\label{r116x0}\hypertarget{r116x0}{}\ignorespaces
Let \(A\) be a simple unital exact \(\mathcal Z\)-stable \(C^*\)-algebra with a unique tracial state \(\tau\). The following are equivalent.

\textup{(1)}\enspace For all \(a,b\in A_+\) of equal trace there is a Cuntz–Pedersen decomposition as in \hyperlink{r113x0}{Theorem~D} with \(\sum_j\left\lVert x_j\right\rVert ^2=\max\{\left\lVert a\right\rVert ,\left\lVert b\right\rVert \}\).

\textup{(2)}\enspace Any two projections \(p,q\in A\) with \(\tau(p)=\tau(q)\) are Murray–von Neumann equivalent in \(A\).

In particular, the theorem holds for every such algebra whose only projections are \(0\) and \(1\).
\end{theorem}

\runinheading{Necessity.} Apply (1) to two nonzero projections \(p,q\) of equal trace. By \(\sum_j t_j=1\) and \(x_j\in pAq\),

\JSdisplay{\begin{aligned}[c]
\sum_j(t_jp-x_jx_j^*)&=0,\\
\sum_j(t_jq-x_j^*x_j)&=0 .
\end{aligned}}
and each summand is positive. Thus each \(x_j/\sqrt{t_j}\) with \(t_j>0\) is a partial isometry from \(q\) to \(p\).

\runinheading{Sufficiency.} The trace is faithful. The algebra has strict comparison and stable rank one \cite[Corollary~4.6 and Theorem~6.7]{rordam}. Via \(A\cong A\otimes\mathcal Z\) it contains a unital copy of \(\mathcal Z\). The element \(d\) from Section~\hyperlink{j113}{6.1} has the same trace distribution in this copy. It therefore suffices to establish the locally uniform step of Section~\hyperlink{j113}{6.1} for every pair with \(s=\max\{\left\lVert a\right\rVert ,\left\lVert b\right\rVert \}>0\).

If neither element is \(s\) times a projection, both spectra meet \((0,s)\). The strict inequality on either side of \(m/s\) in Section~\hyperlink{j113}{6.1} holds and the proof there applies verbatim.

Now suppose one element equals \(sp\) for a projection \(p\). Choose \(0<t<s/8\), decreasing it if necessary in the next paragraph. For any sufficiently small perturbation \(c'\) of \(sp\), the value \(s/2\) lies in a spectral gap. The projection

\JSdisplay{P_{c'}=1_{(s/2,\infty)}(c')\in A}
is unitarily equivalent to \(p\). A continuous spectral cut in the gap gives \(\left\lVert P_{c'}-p\right\rVert <1\) for all sufficiently small perturbations. On its range \(c'\ge(s/2)P_{c'}\). On the complement \(c'\) has norm at most \(\left\lVert c'-sp\right\rVert\). For the perturbed maximum norm \(s'\) this gives

\JSdisplay{0\le c'-tP_{c'}\le(s'-t)1 .}
If the other original element \(c\) is not \(s\) times a projection, its trace measure has positive mass in \((0,s)\). From \(\tau(c)/s=\tau(p)\) we obtain, for sufficiently small \(t\),

\JSdisplay{N_c(s-4t)<\tau(p)<N_c(3t).}
so that \(N_{c'}(s'-2t)<\tau(p)<N_{c'}(2t)\) for all nearby pairs, as in Section~\hyperlink{j113}{6.1}. In the two comparisons of Section~\hyperlink{j113}{6.1} one can now take \(g=y=k=p\). The first unitary transport takes \(p\) into \(\operatorname{her}((c'-2t)_+)\). The second gives there a projection \(P_{c'}\) unitarily equivalent to \(p\) that acts as the identity on \((c'-(s'-t)1)_+\). The same remainder estimate thus holds for this \(c'\).

If the original elements are both of the form \(sp,sq\), then \(p,q\) are equivalent by hypothesis. The high spectral projections of the perturbed elements remain equivalent. Thus in every case with at least one such original element, the neighboring pair \((a',b')\) admits a partial isometry \(w\in A\) with

\JSdisplay{ww^*=P_{a'},\qquad w^*w=P_{b'} .}
The factor \(\sqrt t\,w\) realizes the step for fixed \(t\). Iterating as in Section~\hyperlink{j114}{6.1} proves (1).

\subsection{The Hopf bundle and sharp bounds on the number of factors}
\hypertarget{j117}{}
\phantomsection\label{hopf}
\topic{The Hopf bundle and the number of factors}
\emph{Concerning \hyperlink{kern117}{Theorem E}.}\par
\hypertarget{j123}{}
\phantomsection\label{ex123}
\topic{A sharp lower bound on the number of factors}
For \(a,b\in A_+\) put \(d_\tau(c)=\tau(s(c))\). Let \(a=\sum_{i=1}^m x_ix_i^*\) and \(b=\sum_{i=1}^m x_i^*x_i\). In the tracial representation polar decomposition and subadditivity of the support trace give

\JSdisplay{\begin{aligned}[c]
d_\tau(a)&\le m\,d_\tau(b),\\
d_\tau(b)&\le m\,d_\tau(a).
\end{aligned}}
since \(x_i^*x_i\le b\) and the supports of \(x_ix_i^*\) and \(x_i^*x_i\) have equal trace. If the norm sum is optimal and equals \(R>0\), we also have

\JSdisplay{\begin{aligned}[c]
d_\tau(R1-a)&\le m\,d_\tau(R1-b),\\
d_\tau(R1-b)&\le m\,d_\tau(R1-a).
\end{aligned}}
Indeed, \(R1-a=\sum_i(t_i1-x_ix_i^*)\) and \(R1-b=\sum_i(t_i1-x_i^*x_i)\) with \(t_i=\left\lVert x_i\right\rVert ^2\). The two positive summands at a given index have the same spectral distribution for the finite trace and hence the same support trace.

\begin{example}\leavevmode\label{r123x5}\hypertarget{r123x5}{}\ignorespaces
In the full Jiang–Su algebra, for each integer \(m\ge1\) use an embedding of the matrix cone \(C_0((0,1],M_{m+1})\hookrightarrow\mathcal Z\) as in Section~\hyperlink{j5}{3.5}. For the coordinate \(t\) on \((0,1]\) put

\JSdisplay{\begin{aligned}[c]
H_m(t)&=t\,\operatorname{diag}(1,\ldots,1,-m),\\
x_i(t)&=\sqrt t\,e_{i,m+1}\qquad(1\le i\le m).
\end{aligned}}
These factors decompose the two sign parts exactly. Their squared norms sum to \(m=\left\lVert H_m\right\rVert\). Each of the \(m\) positive diagonal supports has the same nonzero trace as the single negative support. Hence

\JSdisplay{d_\tau((H_m)_+)=m\,d_\tau((H_m)_-).}
Even in the full algebra at least \(m\) common factors are necessary. These examples have asymmetric trace measure for \(m>1\). For the uniformly distributed \(h\) the two support traces agree, and \hyperlink{r127x1}{Theorem~6.5} gives the uniform upper bound three.
\end{example}

\subsection{Two factors in every von Neumann closure}
\hypertarget{j124}{}
\topic{Two common factors with prescribed norms}
\emph{Concerning \hyperlink{kern124}{Theorem G}.}\par
\begin{proof}
 Put \(\alpha=t/R\) and \(\beta=1-\alpha\) and consider first \(\pi(h)/R\). By Section~\hyperlink{j109}{5.2} the algebra \(N\) splits into finite and properly infinite central summands. On both summands the constructions in Section~\hyperlink{j125}{6.3} give the product equations for the scaled operator and the norm bounds \(\sqrt\alpha,\sqrt\beta\). Take the central direct sum. By simplicity of \(\mathcal Z\) the representation \(\pi\) is faithful. The inequality

\JSdisplay{\begin{aligned}[c]
1=\left\lVert \pi(a/R)\right\rVert &\le\left\lVert v\right\rVert ^2+\left\lVert w\right\rVert ^2\\
&\le\alpha+\beta=1
\end{aligned}}
gives equality in both individual bounds for the normalized factors. Multiplication by \(\sqrt R\) gives the conclusion.
\end{proof}

\begin{corollary}\leavevmode\label{r124x7}\hypertarget{r124x7}{}\ignorespaces
For the ordinary commutator in \(N\) we have

\JSdisplay{\min_{[X,Y]=\pi(h)}\left\lVert X\right\rVert \,\left\lVert Y\right\rVert =R/2=1/4 .}
\end{corollary}

Choose \(t=R/2\) and set \(X=v+w^*\) and \(Y=v^*-w\). The two summands of each factor have orthogonal initial and final spaces. Hence \(\left\lVert X\right\rVert =\left\lVert Y\right\rVert =\sqrt{R/2}\). Multiplying out gives

\JSdisplay{\begin{aligned}[c]
XY&=vv^*-w^*w,\\
YX&=v^*v-ww^*,\\
[X,Y]&=\pi(h).
\end{aligned}}
The lower bound follows from \(\left\lVert [X,Y]\right\rVert \le2\left\lVert X\right\rVert \left\lVert Y\right\rVert\). The corollary also holds in the representations from Section~\hyperlink{j87}{3.6} in which the two endpoint eigenspaces have different dimensions. There Section~\hyperlink{j84}{2.2} excludes a norm-minimizing self-adjoint pair for \(\mathrm i[A,B]=\pi(h)\).

\hypertarget{j125}{}
\topic{Balancing a spectral slice in the finite factor}
By Section~\hyperlink{j109}{5.2} we work on the finite summand in a \(\mathrm{II}_1\) factor with normalized trace. The scaled operator \(T=\pi(h)/R\) is uniform on \([-1,1]\). In this section \(a'=T_+\) and \(b'=T_-\).

Up to countably many boundary points, partition \((0,1)\) into disjoint intervals \(I\) with endpoints \(0<l<u<1\). The boundary points and \(\pm1\) have zero spectral projection. Put \(\Delta=u-l\), \(e=1_I(a')\), \(f=1_I(b')\), and \(W=b'f\). The normalized distribution of \(W\) in \(fNf\) is uniform on \([l,u]\). There is a partial isometry \(J\) from \(e\) onto \(f\) such that \(p=Ja'eJ^*\) satisfies

\JSdisplay{\left\lVert p-((l+u)f-W)\right\rVert <\Delta/2048}
To see this, divide \(I\) into equal cells of length less than \(\Delta/2048\). Pair the projections of \(a'\) with those of the reflected cells of \(b'\) in reverse order. Paired projections have equal trace. On each common block the images of \(a'\) and \((l+u)f-W\) lie between the same cell endpoints.

\runinheading{A small self-commutator.} For \(S=p-W\) we have \(\tau(S)=0\). In the corner \((l+u)f-2W\) has uniform distribution on \([-\Delta,\Delta]\) and distance less than \(\Delta/2048\) from \(S\). The quantile estimate in Section~\hyperlink{j76}{1.3} and \hyperlink{r96x2}{Lemma~5.1} give

\JSdisplay{\begin{gathered}[c]
S=[D,C],\quad D=D^*,\quad C=-C^*,\\
\left\lVert D\right\rVert <2,\qquad \left\lVert C\right\rVert \le K\Delta .
\end{gathered}}
For \(A=D\) and \(B=-\mathrm i C\) we have \(S=\mathrm i[A,B]\). Rescale \(A,B\) reciprocally to common norm \(\sqrt{\left\lVert D\right\rVert \left\lVert C\right\rVert }\) and denote the pair by \(A',B'\). For \(d=(A'-\mathrm iB')/\sqrt2\) we obtain with \(L=4K\)

\JSdisplay{\Gamma(d)=p-W,\qquad \left\lVert d\right\rVert ^2\le L\Delta .}
If \(S=0\), take \(d=0\). At the outset choose the interval partition fine enough that, with \(c=\min(\sqrt{\alpha/\beta},\sqrt{\beta/\alpha})\), we always have

\JSdisplay{L\Delta<l,\qquad \sqrt{L\Delta}\le c(1-\sqrt u)}
To do so, first divide \((0,1)\) into compact subintervals accumulating only at \(0,1\), and subdivide each finitely many times. Now

\JSdisplay{\begin{gathered}[c]
P=W-d^*d=p-dd^*\ge0,\\
\left\lVert P\right\rVert \le u .
\end{gathered}}
A scalar rotation gives the required factors in the common corner,

\JSdisplay{\begin{aligned}[c]
x&=\sqrt\alpha\,P^{1/2}+\sqrt\beta\,d,\\
y&=\sqrt\beta\,P^{1/2}-\sqrt\alpha\,d .
\end{aligned}}
and then \(xx^*+yy^*=p\) and \(x^*x+y^*y=W\). The choice of mesh gives \(\left\lVert x\right\rVert \le\sqrt\alpha\) and \(\left\lVert y\right\rVert \le\sqrt\beta\). The strong orthogonal sums of \(J^*x\) and \(J^*y\) respectively over \(I\) give the factors on the finite summand.

\runinheading{Additional conclusion in the tracial factor.} For every \(\varepsilon>0\) the same factors and \(U\) from Section~\hyperlink{j26}{4.2} can also satisfy

\JSdisplay{\begin{gathered}[c]
[v,\pi_\tau(U)]=[w,\pi_\tau(U)]=0,\\
\left\lVert v/\sqrt\alpha-w/\sqrt\beta\right\rVert <\varepsilon .
\end{gathered}}
By Section~\hyperlink{j26}{4.2} the countably many spectral corners of \(\pi_\tau(U)\) sum to the identity. On each, the conditional trace measure of \(T\) is again uniform on \([-1,1]\). Carry out the construction there with the additional bound \(\sqrt{RL\Delta}\le\varepsilon\sqrt{\alpha\beta}/2\). In each common corner \(x/\sqrt\alpha-y/\sqrt\beta=d/\sqrt{\alpha\beta}\). Rescaling and orthogonal summation give both conclusions.

\hypertarget{j126}{}
\topic{Two factors on the properly infinite summand}
Let \(T=\pi(h)/R\) on this summand. By Section~\hyperlink{j109}{5.2} the spectral projection of \(T\) for each Borel set containing an open interval in \((-1,1)\) is equivalent to the unit. This allows identification of positive and negative spectral blocks in the same absolute-value range by partial isometries.

\runinheading{Partition of an interval.} Put \(m=\max(\alpha,\beta)\) and fix \(m<s<1\). On the absolute-value axis use the disjoint intervals

\JSdisplay{I=(l,u]=(s^{k+1},s^k],\qquad k\ge0 .}
For fixed \(I\) choose a point \(r\) with

\JSdisplay{l<r<\min(u,1-m+ml).}
which is possible since \(l<1\). For both weights \(\gamma\in\{\alpha,\beta\}\) we have \(\gamma u<l\) and \(r-\gamma l<1-\gamma\). Choose \(\eta>0\) small enough that for both \(\gamma\) we have

\JSdisplay{\begin{gathered}[c]
8\eta<\min(u-r,r-l,\gamma l),\\
8\eta<r-\gamma u,\\
8\eta<1-\gamma-r+\gamma l .
\end{gathered}}
Use one positive and one negative \textbf{initial block}. At each start two infinite sequences of blocks, one with initial weight \(\alpha\) and the other with initial weight \(\beta\). Signs alternate at each step. For their levels \(j\ge1\) assign the four sequences mutually disjoint open subintervals \(I_j\) of \(I\). On each sequence, with \(r_1=r+\eta\) and \(r_j=r\), require for \(j\ge2\) that

\JSdisplay{\sum_{j\ge1}\ \sup_{\lambda\in I_j}\left\lvert \lambda-r_j\right\rvert 
<\eta/4 .}
Choose the first four intervals near \(r+\eta\). For each level \(j\ge2\) choose four small disjoint intervals in successively narrower, disjoint annular neighborhoods to the right of \(r\), with distance and length, for example, less than \(2^{-j-4}\eta\). Leave an open interval near \(u\) available. Assign to each level the projection \(1_{I_j}(T_+)\) or \(1_{I_j}(T_-)\) of its sign. For each sign the entire remainder of \(1_I(T_\pm)\) forms the initial block. The spectral set of each block thus contains an open spectral interval, so all block projections are equivalent to the unit. In particular the endpoint eigenspaces at \(u=1\) are fully assigned.

\runinheading{Operator weights.} Consider one of the two initial blocks \(e_0\). Identify each block \(e_j\) in its two sequences with \(e_0\) by a partial isometry \(u_j\) from \(e_0\) onto \(e_j\). Here \(j\) denotes the level on the sequence in question, with \(u_0=e_0\). Set

\JSdisplay{\begin{gathered}[c]
H_j=u_j^*\left\lvert T\right\rvert u_j,\quad l e_0\le H_0\le u e_0,\\
B_0=\gamma H_0,\\
B_j=H_j-B_{j-1}\quad(j\ge1).
\end{gathered}}
The weight \(B_j\) belongs to the edge between levels \(j\) and \(j+1\). Color the edges alternately with two colors. The first edges at the same initial block have different colors with bounds \(\alpha,\beta\). At \(\alpha=\beta\) the colors remain different.

The difference of \(B_j\) and the weight for the scalar values \(H_j=r_j e_0\) (\(j\ge1\)) is an alternating sum of errors with norm less than \(\eta/4\). The scalar comparison weights for odd \(j\) and even \(j\ge2\), respectively, are

\JSdisplay{(r+\eta)e_0-\gamma H_0,\qquad
\gamma H_0-\eta e_0 .}
The three bounds for \(\eta\) give, including the initial edge,

\JSdisplay{\begin{aligned}[c]
0&\le B_{2k}\le\gamma e_0,\\
0&\le B_{2k+1}\le(1-\gamma)e_0 .
\end{aligned}}
using only operator order against scalar multiples of \(e_0\). The two initial edges together carry weight \(H_0\). At level \(j\ge1\) we have \(B_{j-1}+B_j=H_j\).

\runinheading{Transport back.} For an edge with positive block \(e_i\), negative block \(e_j\), and weight \(B\) use the operator

\JSdisplay{u_i B^{1/2}u_j^* .}
Sum over the edges of the first color, then over those of the second, in each case for all initial blocks and intervals. Exactly one edge of each color meets each block. Hence the initial and final spaces in each sum are pairwise orthogonal. The sums and their adjoints converge strongly with norm at most \(\sqrt\alpha\) and \(\sqrt\beta\) respectively. Both vanish on the kernel of \(T\). The weight equations at each block give exactly the two product equations in \hyperlink{r124x1}{Theorem~G}.

\subsection{Three factors with local control and critical norm sum}
\hypertarget{j127}{}
\topic{The third factor in the Jiang–Su algebra can be arbitrarily small}
Let \(0\ne h=h^*\in A=\mathcal Z\) have trace measure symmetric about zero. Write \(R=\left\lVert h\right\rVert\), \(a=h_+\), and \(b=h_-\). Given \(0<\lambda<R\) put \(g_\lambda(s)=s(\lambda-s)_+\) for \(s\ge0\).

\begin{theorem}\leavevmode\label{r127x1}\hypertarget{r127x1}{}\ignorespaces
For every \(\varepsilon>0\) and \(0<\delta<1\) there are three common factors \(v_0,v_1,w\in\overline{aAb}\) with

\JSdisplay{\begin{aligned}[c]
a&=v_0v_0^*+v_1v_1^*+ww^*,\\
b&=v_0^*v_0+v_1^*v_1+w^*w,\\
w&\in\overline{g_\lambda(a)A g_\lambda(b)},\\
\left\lVert v_1\right\rVert ^2+\left\lVert w\right\rVert ^2&<\varepsilon .
\end{aligned}}
Moreover, \(v_0v_0^*\ge(1-\delta)a\) and \(v_0^*v_0\ge(1-\delta)b\). In particular, three factors also suffice for a symmetric trace measure with atoms or with a singular continuous part.

For the fixed uniformly distributed \(h=\iota_0(H)\) and \(k=\Gamma(v_0)+\Gamma(v_1)\) this gives

\JSdisplay{\begin{gathered}[c]
0\le k_\pm\le h_\pm,\qquad \left\lVert k\right\rVert =\left\lVert h\right\rVert ,\\
\left\lVert h-k\right\rVert =\left\lVert w\right\rVert ^2<\varepsilon ,\\
d_\tau(\left\lvert h-k\right\rvert )\le\lambda/R .
\end{gathered}}
In every representation \(h\) and \(k\) agree on the entire spectral subspace \(\left\lvert h\right\rvert \ge\lambda\), which reduces both operators. Indeed, \(h-k=ww^*-w^*w\) is supported on both sides by the spectral subspace \(0<\left\lvert h\right\rvert <\lambda\). For the uniform distribution this space has trace \(\lambda/R\). The spectrum of \(h\) reaches \(R\) above the cutoff, while \(k_\pm\le h_\pm\) and \(k_+k_-=0\) give the upper norm bound.
\end{theorem}

\begin{proof}\textit{Choice of spectral functions.} 
 Rescale \(h\) and \(\lambda\) by the same factor to \(R=1\). Put \(F=\overline{bA}\), \(B=\mathcal K(F)=\operatorname{her}(b)\), and \(W=b\) on \(F\) and write \(\sigma\) for the trace normalized on \(s(W)\). Fix \(0<r<\min(1/8,\lambda/8)\) and \(r_n=r2^{-n}\). As in Section~\hyperlink{j119}{6.4} let \(L\) be zero on \([0,3/4]\), one on \([1,\infty)\), and affine in between. Define \(f_0\) and, for \(n\ge1\), the functions \(f_n\) by

\JSdisplay{\begin{aligned}[c]
f_0(s)&=sL(s/r),\\
f_n(s)&=s\bigl(L(s/r_n)-L(s/r_{n-1})\bigr).
\end{aligned}}
Then \(\sum f_n(s)=s\) uniformly on \([0,1]\). Here \(f_0\) covers the \textbf{entire} spectrum above \(r\). For the remaining functions the support estimate from Section~\hyperlink{j119}{6.4} holds. Use the projections

\JSdisplay{\begin{aligned}[c]
E_0&=1_{[2r/3,1]}(W),\\
E_n&=1_{[2r_n/3,\,21r_n/10]}(W)\quad(n\ge1).
\end{aligned}}
which are pairwise orthogonal at each parity. For each \(n\) put \(q_n=\sigma(E_n)>0\).

\runinheading{Independent error bounds on the spectral intervals.} For arbitrary \(e_n>0\) and fixed \(d=1.01\) there is a unitary module map \(J:\overline{aA}\to F\). For \(p_0=JaJ^*\), \(P_X(s)=1_{(s,\infty)}(X)\), and \(T_n^0=f_n(p_0)-f_n(W)\) we have

\JSdisplay{\begin{gathered}[c]
P_W(ds)\le P_{p_0}(s)\le P_W(s/d),\\
T_n^0=E_nT_n^0E_n,\qquad \left\lVert T_n^0\right\rVert \le e_n .
\end{gathered}}
Embed the cutdown modules of \(a,W\) alternately into one another as in Sections~\hyperlink{j62}{12.5} and \hyperlink{j119}{6.4}. This requires equality of the positive distributions and positive mass on every open interior interval. The latter follows from faithfulness of the trace and connectedness of the spectrum in the projectionless algebra. Refine the grid so that each five neighboring steps together have ratio less than \(d\). On the support of \(f_n'\) also require their combined length to be less than \(e_n/30\). This can be done simultaneously for all \(n\) since only finitely many supports of \(f_n'\) meet any dyadic subinterval and its two neighbors. Use the minimum of the finitely many bounds there.

For such a choice of \(s\) the projections \(P_{p_0}(s)\) and \(P_W(s)\) lie between the same neighboring cuts of \(W\) (Section~\hyperlink{j62}{12.5}). These are within \([s-e_n/30,s+e_n/30]\) and \([s/d,ds]\), truncated at the spectral boundary. Integrate their difference against \(f_n'(s)\). At a fixed spectral value of \(W\) the positive order bound for the integrand can be nonzero only on a set of \(s\) values of length at most \(2e_n/30\). Since \(\left\lvert f_n'\right\rvert \le13\) we obtain \(\left\lVert T_n^0\right\rVert \le e_n\). The multiplicative cuts give the support assertion. For \(n=0\) the set \(E_0\) includes the upper endpoint. The traces of \(f_n(p_0)\) and \(f_n(W)\) agree.

\hypertarget{j119}{}
\topic{Finitely many factors for symmetric trace measure}
Normalize \(R=1\). Let \(F=\overline{bA}\), \(B=\mathcal K(F)=\operatorname{her}(b)\), and let \(W=b\) act on \(F\). Work in the tracial closure on the support of \(B\). With \(P_X(s)=1_{(s,\infty)}(X)\) the cutdown module construction of Sections~\hyperlink{j62}{12.5} and \hyperlink{j107}{5.3} gives a unitary module map \(J\colon\overline{aA}\to F\) for each \(1<d<1.02\). For \(p_0=JaJ^*\) and \(s>0\) we have

\JSdisplay{P_W(ds)\le P_{p_0}(s)\le P_W(s/d).}
Here the single module \(F\) suffices as the common model in Section~\hyperlink{j62}{12.5}. Choose the grid for the alternating embeddings so fine that the product of five neighboring grid ratios is at most \(d\). Both elements have the same trace distribution on \(F\).

\runinheading{Decomposition by spectral height.} Let \(L\) be zero on \([0,3/4]\), one on \([1,\infty)\), and affine in between. For \(n\ge0\) put

\JSdisplay{\begin{aligned}[c]
r_n&=\tfrac45\,2^{-n},\\
f_n(s)&=s\left(L(s/r_n)-L(s/(2r_n))\right).
\end{aligned}}
On \([0,1]\) telescoping gives \(\sum_n f_n(s)=s\), and the series converges uniformly. The support of \(f_n\) lies in \([3r_n/4,2r_n]\), and \(\left\lvert f'_n\right\rvert \le13\) almost everywhere. Set

\JSdisplay{\begin{aligned}[c]
E_n&=1_{[2r_n/3,\,21r_n/10]}(W),\\
T_n^0&=f_n(p_0)-f_n(W).
\end{aligned}}
Then \(\tau(T_n^0)=0\) and

\JSdisplay{\begin{aligned}[c]
T_n^0&=E_n T_n^0 E_n,\\
\left\lVert T_n^0\right\rVert &\le70(d-1)r_n .
\end{aligned}}
Indeed, \(P_{p_0}(s)-P_W(s)\) lies in operator order between \(-D(s)\) and \(D(s)\), where \(D(s)=P_W(s/d)-P_W(ds)\). Integrate against \(f'_n(s)\). The two order bounds for \(T_n^0\) are the positive integral of \(\left\lvert f'_n\right\rvert D\) and its negative. At a fixed spectral value \(y\) of \(W\) only \(y/d\le s\le dy\) contributes. A contribution requires \(y\le2dr_n\), so the interval has length at most \(2d(d-d^{-1})r_n\). This gives the norm bound and the stated location of the support. The projections \(E_n\) and \(E_m\) for distinct indices of the same parity are orthogonal.

\runinheading{Five factors.} By Section~\hyperlink{j14}{12.1} there exist \(z_{n,1},z_{n,2}\in\operatorname{her}(\left\lvert T_n^0\right\rvert )\) with

\JSdisplay{\begin{aligned}[c]
T_n^0&=\Gamma(z_{n,1})+\Gamma(z_{n,2}),\\
\sum_{\ell=1}^{2}\left\lVert z_{n,\ell}\right\rVert ^2&\le C\left\lVert T_n^0\right\rVert  .
\end{aligned}}
The four series \(D_{j,\ell}=\sum_{n\equiv j\ (2)}z_{n,\ell}\) converge in norm since the supports in each series are orthogonal and the norms tend to zero. Denote the four resulting elements by \(D_i\). With \(M=70C\) we obtain

\JSdisplay{\begin{gathered}[c]
p_0-W=\sum_i\Gamma(D_i),\\
0\le\sum_i D_i^*D_i
 \le3M(d-1)W .
\end{gathered}}
since \(r_n E_n\le(3/2)W E_n\) and \(\sum_n E_n\le2\,1\). Choose \(d\) so close to one that \(3M(d-1)<1\). The common remainder is then positive,

\JSdisplay{\begin{aligned}[c]
G&=W-\sum_iD_i^*D_i\\
 &=p_0-\sum_iD_iD_i^*\ge0 .
\end{aligned}}
and the five elements \(G^{1/2},D_i\) have product sums \(\sum XX^*=p_0\) and \(\sum X^*X=W\). The squared norm of each \(D_i\) is at most \(M(d-1)r_0\). For each of these five elements \(X\in\mathcal K(F)\) the expression \(J^*X\) gives a compact module operator from \(F\) to \(\overline{aA}\). The identification \(\theta_{\xi,\zeta}\mapsto\xi\zeta^*\) takes it into \(\overline{aAb}\subset A\). Rescaling gives the five-factor assertion of Section~\hyperlink{j127}{6.4}.

\hypertarget{j120}{}
\topic{A single correction factor per spectral interval}
For the uniform distribution, with trace \(\sigma\) normalized on \(F\), we have for every interval \(I\subset(0,1]\)

\JSdisplay{\sigma\bigl(1_I(W)\bigr)=\left\lvert I\right\rvert .}
We modify \(J\) by a single unitary rotation of the module \(F\). Its size \(\theta>0\) can be freely chosen. The following constants are independent of \(n\) and \(\theta\).

\runinheading{Two subintervals.} Write \(r=r_n\) and choose

\JSdisplay{\begin{aligned}[c]
J_n&=r(1.06,1.21),\\
I_-&=r(1.07,1.09),\\
I_+&=r(1.16,1.20).
\end{aligned}}
All intervals \(J_n\) lie in \((0,1)\). On \(J_n\) we have \(f_n(s)=s\) and all other \(f_m\) vanish. There is a contraction \(y_n\in B\) with

\JSdisplay{\begin{gathered}[c]
y_n=1_{I_+}(W)y_n1_{I_-}(W),\\
\sigma(y_n^*y_n)\ge r/100 .
\end{gathered}}
To obtain it, choose a continuous function \(0\le g\le1\) supported in \(I_-\) and equal to one on an interval of length \(r/100\). A continuous positive function \(k\) with positivity set \(I_+\) has larger support trace than \(g\). Thus their values at \(W\) satisfy \(g(W)\precsim k(W)\) by \cite{bassi,rordam}. By \cite[Proposition~4.1]{rordam-winter} there is a unitary \(u\in\widetilde B\) conjugating \(G_n=(2g(W)-1)_+\) into \(\operatorname{her}(k(W))\). Set \(y_n=uG_n^{1/2}\).

\runinheading{Lower tracial norm bound.} For \(K_n=y_n-y_n^*\) we have \(K_n^*=-K_n\) and \(\left\lVert K_n\right\rVert \le1\) by \(y_n^2=0\). Disjoint supports and traciality give

\JSdisplay{\begin{aligned}[c]
\sigma(y_n^*[K_n,W])
&=\sigma(y_n^*y_n W)\\
&\quad-\sigma(y_n^* W y_n)\\
&\le-0.07r\,\sigma(y_n^*y_n).
\end{aligned}}
Thus \(\sigma(\left\lvert [K_n,W]\right\rvert )\ge c_0 r^2\) with \(c_0=7/10000\). Write \(Q_n=1_{J_n}(W)\). The operator

\JSdisplay{S_n=e^{\theta K_n}W e^{-\theta K_n}-W}
is supported on \(Q_n\). For \(0<\theta\le1\), differentiating the unitary conjugation twice gives

\JSdisplay{\begin{aligned}[c]
\left\lVert S_n\right\rVert &\le 2.5\theta r,\\
\left\lVert S_n-\theta[K_n,W]\right\rVert &\le2.5\theta^2 r .
\end{aligned}}
Here \(\left\lVert WQ_n\right\rVert \le1.21r\). Since \(\sigma(Q_n)\le r\), for sufficiently small \(\theta\) independently of \(n\) we have

\JSdisplay{\sigma(\left\lvert S_n\right\rvert )\ge(c_0/2)\theta r^2 .}
\runinheading{One rotation on all intervals.} The series \(K=\sum_n K_n\) converges strictly in \(\mathcal M(B)\) and \(\left\lVert K\right\rVert \le1\). The summands have orthogonal supports. Multiplication by \(W\) sends the tails to zero in norm, and \(W\) is strictly positive in \(B\). Set \(U=e^{\theta K}\), \(p=Up_0U^*\), and

\JSdisplay{T_n=f_n(p)-f_n(W)
    =U T_n^0 U^*+S_n .}
For the last equality we used \(f_n(W)=W\) on \(J_n\) and \(f_n(W)=0\) on the other \(J_m\). The projection \(E_n\) from Section~\hyperlink{j119}{6.4} contains \(Q_n\) and is orthogonal to all \(Q_m\) with \(m\ne n\). Consequently \(U\) commutes with \(E_n\) and \(T_n=E_n T_n E_n\). The original \(p_0\) and \(W\) have the same distribution, so \(\sigma(T_n)=0\).

We have \(\sigma(E_n)\le2.1r_n\). By Section~\hyperlink{j119}{6.4} the contribution of \(UT_n^0U^*\) has tracial norm at most \(147(d-1)r_n^2\). First choose \(\theta\) and then \(d\) with \(0<d-1\le c_0\theta/1000\). We thus have simultaneously

\JSdisplay{\begin{gathered}[c]
\left\lVert T_n\right\rVert \le3\theta r_n,\\
\sigma(\left\lvert T_n\right\rvert )\ge(c_0/4)\theta r_n^2 .
\end{gathered}}
On the support \(s_n\) of \(\left\lvert T_n\right\rvert\) the normalized trace is \(\sigma_n=\sigma/\sigma(s_n)\). Since \(\sigma(s_n)\le2.1r_n\), using \(\beta=c_0/26\) gives the same bound on every interval,

\JSdisplay{\sigma_n(\left\lvert T_n\right\rvert )\ge\beta\,\left\lVert T_n\right\rVert  .}
and \hyperlink{r90x0}{Lemma~1.2} now provides \textbf{one} factor \(z_n\in\operatorname{her}(\left\lvert T_n\right\rvert )\) for each \(n\) satisfying

\JSdisplay{T_n=\Gamma(z_n),\qquad
\left\lVert z_n\right\rVert ^2\le M\theta r_n ,}
where \(M=3C_\beta\) is independent of the desired accuracy.

\hypertarget{j121}{}
\topic{Assembling the three factors}
In \(B\) form the two norm-convergent series

\JSdisplay{D_0=\sum_{k\ge0}z_{2k},\qquad
D_1=\sum_{k\ge0}z_{2k+1}.}
Disjointness of the supports within each series gives

\JSdisplay{\begin{aligned}[c]
\Gamma(D_0)+\Gamma(D_1)&=p-W,\\
D_0^*D_0+D_1^*D_1&\le3M\theta W .
\end{aligned}}
The first equation uses \(\sum_n f_n(p)=p\) and \(\sum_n f_n(W)=W\). Choose \(3M\theta<1\). Then

\JSdisplay{\begin{aligned}[c]
G&=W-D_0^*D_0-D_1^*D_1\\
 &=p-D_0D_0^*-D_1D_1^*\ge0 .
\end{aligned}}
With \(V=UJ\) the compact module operators

\JSdisplay{\begin{gathered}[c]
v_0=V^*G^{1/2},\\
v_1=V^*D_0,\qquad v_2=V^*D_1
\end{gathered}}
give precisely the two sums in \hyperlink{r127x1}{Theorem~6.5} on the original sign corners. Before rescaling we have

\JSdisplay{\left\lVert v_1\right\rVert ^2+\left\lVert v_2\right\rVert ^2\le 2M\theta r_0 .}
\runinheading{Relative estimate for the main factor.} The same support argument gives \(D_0D_0^*+D_1D_1^*\le3M\theta W\). Integrating the lower projection inequality of Section~\hyperlink{j119}{6.4} gives \(p_0\ge W/d\). Each rotation preserves \(Q_n\) and acts as the identity on the common complement. On \(Q_n\) the spectral values of \(W\) lie between \(1.06r_n\) and \(1.21r_n\). Hence \(UWU^*\ge(1.06/1.21)W\), so \(p\ge(4/5)W\). In the two product equations for \(G\) this gives

\JSdisplay{\begin{aligned}[c]
(1-3M\theta)W&\le G\le W,\\
(1-4M\theta)p&\le G\le p .
\end{aligned}}
Require also \(4M\theta<\delta\). Transporting back the second line gives the order estimate for \(a\), and the first line gives it for \(b\).

For arbitrary \(R>0\) first replace \(h\) by \(h/R\) and at the end multiply each factor by \(\sqrt R\). The choice of \(\theta\) gives the arbitrary bound \(\varepsilon\). For uniformly distributed \(h\) the calculation gives in particular the simultaneous extremal values

\JSdisplay{\begin{gathered}[c]
\sum_j\tau(v_j^*v_j)=R/4,\\
\inf\sum_j\left\lVert v_j\right\rVert ^2=R .
\end{gathered}}
The infimum in the second line already holds over the three common factors in the first.

\hypertarget{j128}{}
\topic{Local rotation angles and transport back in norm}
\runinheading{Before choosing \(J\).} As in Section~\hyperlink{j120}{6.4} put

\JSdisplay{\begin{aligned}[c]
J_n&=r_n(1.06,1.21),\\
I_n^-&=r_n(1.07,1.09),\\
I_n^+&=r_n(1.16,1.20).
\end{aligned}}
On \(J_n\) we have \(f_n(s)=s\) and all other \(f_j\) vanish. In \(B\) there exists \(y_n\) of norm one with left and right supports in \(1_{I_n^+}(W)\) and \(1_{I_n^-}(W)\) respectively. To see this, choose two nonzero positive continuous functions of \(W\) supported in the indicated intervals. Since \(B\) is simple, the linear space obtained by inserting \(B\) between the two functions is nonzero. Normalize an element of this space. Put

\JSdisplay{\begin{gathered}[c]
m_n=\sigma(y_n^*y_n)>0,\\
\beta_n=m_n/(100q_n),\\
K_n=y_n-y_n^*,\qquad \left\lVert K_n\right\rVert \le1 .
\end{gathered}}
Then \(m_n\le q_n\). For \(U_n=\exp(\theta_nK_n)\) and \(S_n=U_n W U_n^*-W\) the calculation from Section~\hyperlink{j120}{6.4} gives

\JSdisplay{\begin{aligned}[c]
\sigma(\left\lvert [K_n,W]\right\rvert )&\ge0.07m_n r_n,\\
\left\lVert S_n\right\rVert &\le2.5\theta_n r_n,\\
\left\lVert S_n-\theta_n[K_n,W]\right\rVert &\le2.5\theta_n^2r_n .
\end{aligned}}
The first line follows by pairing with \(y_n^*\) and using the distance between \(I_n^-\) and \(I_n^+\). In the last two lines all errors are supported on \(1_{J_n}(W)\le E_n\). For \(0<\theta_n\le m_n/(200q_n)\) we obtain

\JSdisplay{\sigma(\left\lvert S_n\right\rvert )\ge(m_n/20)\theta_n r_n .}
Now prescribe arbitrarily small target values \(b_n>0\) for the squared factor norms. The constant \(C_{\beta_n}\) from \hyperlink{r90x0}{Lemma~1.2} is fixed \textbf{before} choosing \(\theta_n\) and \(J\). Decrease \(\theta_n\) to ensure also that

\JSdisplay{3C_{\beta_n}\theta_n r_n\le b_n,\qquad \theta_n\le2^{-n}.}
Only now choose \(e_n\le\beta_n\theta_n r_n\) and \(J\) from Section~\hyperlink{j127}{6.4}. The orthogonally supported \(\theta_n K_n\) sum in norm in \(B\). The exponential \(U\) of the sum belongs to the unitization of \(B\) and commutes with all \(E_n\). On \(J_n\) only \(U_n\) acts. Put \(p=Up_0U^*\) and \(T_n=f_n(p)-f_n(W)\). Then

\JSdisplay{\begin{gathered}[c]
T_n=U T_n^0 U^*+S_n=E_nT_n E_n,\\
\left\lVert T_n\right\rVert \le3\theta_n r_n,\qquad \sigma(T_n)=0,\\
\sigma(\left\lvert T_n\right\rvert )\ge(m_n/25)\theta_n r_n .
\end{gathered}}
since \(\sigma(\left\lvert T_n^0\right\rvert )\le q_n e_n\le(m_n/100)\theta_n r_n\). By \(\sigma(s(\left\lvert T_n\right\rvert ))\le q_n\) the support-normalized trace of \(\left\lvert T_n\right\rvert\) is at least \(\beta_n\left\lVert T_n\right\rVert\). Applying \hyperlink{r90x0}{Lemma~1.2} gives

\JSdisplay{\begin{gathered}[c]
T_n=\Gamma(z_n),\qquad z_n\in\operatorname{her}(\left\lvert T_n\right\rvert ),\\
\left\lVert z_n\right\rVert ^2\le b_n .
\end{gathered}}
\runinheading{Three factors and the support of the third.} Choose \(b_n\le\min(\delta r_n/8,\varepsilon/4,2^{-n})\). The series \(D_j=\sum_{n\equiv j\ (2)}z_n\) for \(j=0,1\) converge in norm. For both product sums, with \(c=3\delta/8\),

\JSdisplay{\begin{gathered}[c]
\sum_j D_j^*D_j\le cW,\\
\sum_j D_jD_j^*\le cW,\\
\sum_j\Gamma(D_j)=p-W .
\end{gathered}}
Here \(r_n E_n\le(3/2)WE_n\) and \(\sum_n E_n\le2\,1\). By Section~\hyperlink{j121}{6.4} the estimate \(p\ge(4/5)W\) holds also for the different angles, since \(p_0\ge W/d\) and each rotation acts only at spectral values between \(1.06r_n\) and \(1.21r_n\). With \(V=UJ\) put

\JSdisplay{\begin{aligned}[c]
G&=W-\sum_jD_j^*D_j\\
 &=p-\sum_jD_jD_j^*,\\
v_0&=V^*G^{1/2},\\
v_1&=V^*D_0,\qquad w=V^*D_1 .
\end{aligned}}
Then \(G\ge(1-\delta)W\) and \(G\ge(1-\delta)p\). All three compact module operators belong to \(\overline{aAb}\), and multiplication gives both product equations. Orthogonality within each series gives \(\left\lVert v_1\right\rVert ^2+\left\lVert w\right\rVert ^2\le\varepsilon/2\).

All odd-indexed \(E_n\) lie in \(Q=1_{(0,\,1.05r]}(W)\). Thus \(D_1=QD_1Q\). Each rotation is entirely inside or outside this cut, so \(UQ=QU\). The upper cut inequality from Section~\hyperlink{j127}{6.4} gives

\JSdisplay{\begin{gathered}[c]
P_p(\lambda/2)\le U P_W(\lambda/(2d))U^*,\\
Q P_p(\lambda/2)=0 .
\end{gathered}}
Thus \(w=V^*D_1\) is supported on both sides at spectral heights at most \(\lambda/2\). Choose a continuous function \(g\) equal to one up to \(\lambda/2\) and vanishing from some point below \(\lambda\) onward. In the faithful tracial representation, and hence in \(A\), we have \(w=g(a)wg(b)\). At the same time \(w\in\overline{aAb}\). On \([0,R]\) the function \(s g(s)\) is a continuous multiple of \(g_\lambda(s)\) since \(g\) vanishes before \(\lambda\). Approximating \(w\) by elements of \(aAb\) gives the asserted membership in \(\overline{g_\lambda(a)Ag_\lambda(b)}\). Rescaling completes the proof.
\end{proof}

The main factors constructed here depend on \(\lambda\).

\hypertarget{j135}{}
\topic{Three factors attain the critical norm sum}
\emph{Concerning \hyperlink{kern135}{Theorem F}.}\par
\hypertarget{j136}{}
\topic{Transport of the upper spectral range}
\runinheading{Normalization.} In the proof replace \(a,b,t_i\) by \(a/R,b/R,t_i/R\). On the module \(F=\overline{bA}\) let \(B=\mathcal K(F)=\operatorname{her}(b)\), \(W=b\), and let \(\sigma\) be the trace normalized on \(s(W)\). The unit denotes the identity on \(F\). Initially interpret spectral projections in the faithful tracial representation. Put

\JSdisplay{\begin{gathered}[c]
\beta=t_3,\quad \alpha=t_1+t_2=1-\beta,\\
\kappa=t_1/\alpha,\qquad \lambda=t_2/\alpha .
\end{gathered}}
Choose \(0<s<\min(\alpha,\beta)/8\) and \(f(x)=\min(\beta,(x-s)_+)\). Then \(W-f(W)\ge sW\). First choose \(s+\beta<m_1<m_2<1\) and then \(m_2<b_0<c_0<c_1<c_2<c_3<1\) with

\JSdisplay{\begin{aligned}[c]
M&=1_{(m_1,m_2)}(W),\\
\sigma(1_{(b_0,1]}(W))&<\sigma(M),\\
Q&=1_{[c_0,1]}(W).
\end{aligned}}
Every open interior interval has positive trace mass. The trace mass of \((b_0,1]\) tends to zero as \(b_0\uparrow1\). One can choose \(c_0\) sufficiently close to one and then \(1<d<1.01\) sufficiently close to one that

\JSdisplay{\begin{gathered}[c]
dc_3<1,\qquad c_2/d^2>c_1,\\
L=1-c_0/d<\tfrac12\min(\beta,1-m_2).
\end{gathered}}
\runinheading{A unitary rotation in \(\widetilde B\).} Fix \(b_0<b'<c_0\). Let \(e,g\) be continuous with values in \([0,1]\), with \(e\) increasing from zero to one between \(b_0,b'\) and \(g\) between \(b',c_0\). Let \(\phi\) be continuous, positive precisely on \((m_1,m_2)\), and zero elsewhere. Strict comparison gives \(e(W)\precsim\phi(W)\) in \(B\). By stable rank one there exists \(u\in\mathcal U(\widetilde B)\) with

\JSdisplay{u(e(W)-1/2)_+u^*\in\operatorname{her}(\phi(W)).}
Here we use \cite[Proposition~4.1]{rordam-winter}. For \(y=ug(W)\) the left support lies in \(M\) and the right support in \(1_{(b',1]}(W)\). On \(Q\) the function \(g(W)\) equals one. Hence, with \(S=\exp(\pi(y-y^*)/2)\),

\JSdisplay{\begin{gathered}[c]
SQ=uQ,\qquad SuQ=-Q,\\
SQS^*\le M,\qquad S^2Q=-Q,\\
Sf(W)=f(W)S .
\end{gathered}}
The first two equations follow by exponentiating on the orthogonal spaces \(Q\) and \(uQu^*\). On both supports of \(y\) we have \(f(W)=\beta\). On \(1_{(0,s]}(W)\) the element \(S\) is the identity.

\runinheading{Two positive operators.} For the module unitary \(V:\overline{aA}\to F\) in Section~\hyperlink{j137}{6.4} put \(p=VaV^*\) and \(T=p-W\). At every upper cut level \(x\) used here we have

\JSdisplay{\begin{gathered}[c]
1_{[x,1]}(W)\le1_{[x/d,1]}(p),\\
1_{[x,1]}(p)\le1_{[x/d,1]}(W).
\end{gathered}}
Let \(\chi=\chi(W)\), where \(\chi(x)\) increases linearly from zero to one between \(c_0,c_1\). Let \(j(x)=\delta\) up to \(c_2\), zero from \(c_3\) onward, and affine in between, with \(0<\delta<1-dc_3\). For \(J_0=j(W)\) in \(\mathcal M(B)\) we have

\JSdisplay{0\le J_0\le 1-W,\qquad J_0\le1-p .}
For the second bound use \(1_{(0,c_3]}(W)\le1_{(0,dc_3]}(p)\). Put

\JSdisplay{\begin{aligned}[c]
K_W&=\chi(1-W-J_0)\chi,\\
K_p&=\chi(1-p-J_0)\chi,\\
X&=f(W)-K_W-S K_p S^*,\\
Y&=W-X .
\end{aligned}}
Both \(K\) are positive, supported on \(Q\), and of norm at most \(L\). The two subtracted terms in \(X\) act on the orthogonal spaces \(Q,M\). There \(f(W)=\beta\) and \(L<\beta\). It follows that

\JSdisplay{\begin{gathered}[c]
0\le X\le f(W)\le\beta,\qquad Y\ge sW,\\
X1_{(0,s]}(W)=0 .
\end{gathered}}
On \(Q\) the element \(Y\) is given by

\JSdisplay{Y=\alpha-(1-\chi^2)(1-W)-\chi^2 J_0 .}
On \(M\) we have \(Y\le m_2-\beta+L\), and outside \(Q+M\) we have \(Y=W-f(W)\le\max(s,c_0-\beta)\). Thus \(E=1_{(0,c_2]}(W)\) reduces \(Y\), and for some fixed number \(\eta>0\) we have

\JSdisplay{0\le Y\le\alpha,\qquad YE\le(\alpha-\eta)E .}
For \(\eta\) take the minimum of \(\alpha-s\), \(1-c_0\), \(1-c_2\), \(\delta\), and \(1-m_2-L\). In particular, the gap \(\eta\) depends only on the spectral cuts and prescribed norms.

\runinheading{Identity for transport.} Since \(S^2Q=-Q\), we have \(S^2K_p(S^*)^2=K_p\). Subtracting the two formulas for \(K_W,K_p\) gives

\JSdisplay{SXS^*-X=\chi T\chi-S\chi T\chi S^* .}
For \(H\in B\) define

\JSdisplay{\mathcal L(H)=H-\chi H\chi+S\chi H\chi S^* .}
Then \(\left\lVert \mathcal L\right\rVert \le3\), \(\sigma(\mathcal L(H))=\sigma(H)\), and \(T=(SXS^*-X)+\mathcal L(T)\). The part \(\chi T\chi\) is moved into the interior interval \((m_1,m_2)\), where \(Y\) has the gap from \(\alpha\) proved above.

\hypertarget{j137}{}
\topic{Two self-commutators below the upper cut}
\begin{lemma}\leavevmode\label{r137x0}\hypertarget{r137x0}{}\ignorespaces
With the quantities in Section~\hyperlink{j136}{6.4} fixed, choose \(0<r<s/8\). For every \(\rho>0\) there exist \(V\) as in Section~\hyperlink{j136}{6.4} and \(D,C\in B\) with

\JSdisplay{\begin{gathered}[c]
\mathcal L(p-W)=\Gamma(D)+\Gamma(C),\\
D=EDE,\qquad C=E'CE',\\
E'=1_{(0,\,1.05r]}(W),\\
\max(\left\lVert D\right\rVert ^2,\left\lVert C\right\rVert ^2)\le\rho r,\\
D^*D+C^*C\le3\rho W .
\end{gathered}}
\end{lemma}

\begin{proof}
 Set \(r_n=2^{-n}r\). Let \(\ell\) be zero up to \(3/4\), one from \(1\) onward, and affine in between. The functions from Section~\hyperlink{j127}{6.4} are

\JSdisplay{\begin{aligned}[c]
\ell_n(x)&=\ell(x/r_n),\\
\psi_0(x)&=x\ell_0(x),\\
\psi_n(x)&=x(\ell_n(x)-\ell_{n-1}(x))\\
(n&\ge1).
\end{aligned}}
Their sum converges uniformly to \(x\). For arbitrary \(e_n>0\) the grid choice in Section~\hyperlink{j127}{6.4} gives a unitary module map \(J:\overline{aA}\to F\). For \(p_0=JaJ^*\) and \(P_v(x)=1_{(x,\infty)}(v)\) we have

\JSdisplay{\begin{gathered}[c]
P_W(dx)\le P_{p_0}(x)\le P_W(x/d),\\
\left\lVert \psi_n(p_0)-\psi_n(W)\right\rVert \le e_n .
\end{gathered}}
Use the grid with \(d\) fixed in Section~\hyperlink{j136}{6.4} and prescribed local distances \(e_n/30\). Section~\hyperlink{j127}{6.4} uses only finitely many distance constraints on each compact subinterval of \((0,1]\).

As in Section~\hyperlink{j128}{6.4} choose skew-adjoint \(K_n\in B\) of norm at most one on the pairwise disjoint intervals \(r_n(1.06,1.21)\) with \([K_n,W]\ne0\). There \(\psi_n(W)=W\) while every other \(\psi_j(W)\) vanishes. For \(0<\theta_n\le2^{-n}\) put

\JSdisplay{\begin{gathered}[c]
U=\exp\left(\sum_{n\ge0}\theta_nK_n\right),\\
V=UJ,\qquad p=Up_0U^*,\\
T_n=\psi_n(p)-\psi_n(W).
\end{gathered}}
Above \(s\) the operator \(U\) acts as the identity. Thus the high cut inequalities used in the preceding section follow from those for \(p_0\) and their one-sided limits. As in Section~\hyperlink{j127}{6.4}, the element \(T_n\) has trace zero and is supported on both sides by \(E_n\), with

\JSdisplay{\begin{aligned}[c]
E_0&=1_{[2r/3,\,1]}(W),\\
E_n&=1_{[2r_n/3,\,2.1r_n]}(W)\quad(n\ge1).
\end{aligned}}
The \(E_n\) of a given parity are pairwise orthogonal. For \(n\ge1\) they lie below \(s\), so \(\mathcal L(T_n)=T_n\). Choosing the targets \(b_n=\rho r_n\) in Section~\hyperlink{j128}{6.4}, we obtain from the construction for \(n\ge1\)

\JSdisplay{\begin{gathered}[c]
\Gamma(d_n)=T_n,\qquad
d_n\in\operatorname{her}(\left\lvert T_n\right\rvert ),\\
\left\lVert d_n\right\rVert ^2\le\rho r_n .
\end{gathered}}
\runinheading{The upper slice.} Put \(H_0=\mathcal L(T_0)\) and \(P=1_{[c_2,1]}(W)\). Since

\JSdisplay{P\le1_{[c_2/d,1]}(p)\le1_{[c_2/d^2,1]}(W)}
the range of \(\psi_0(p)P\) lies where \(\chi=1\) holds. The same applies to \(\psi_0(W)P\). Hence \((T_0-\chi T_0\chi)P=0\). The remaining term \(S\chi T_0\chi S^*\) is supported on \(M\). At the lower end all contributions are still in \(E_0\). Thus

\JSdisplay{\begin{gathered}[c]
\widehat E_0=1_{[2r/3,\,c_2]}(W),\\
H_0=\widehat E_0 H_0\widehat E_0,\qquad \sigma(H_0)=0 .
\end{gathered}}
It remains to factor this modified term with the stated control. Fix \(K_0\) before choosing the angles, and put \(A_0=[K_0,W]\ne0\) and \(U_0=\exp(\theta_0K_0)\). We have

\JSdisplay{\begin{aligned}[c]
T_0={}&U(\psi_0(p_0)-\psi_0(W))U^*\\
      &+U_0 W U_0^*-W .
\end{aligned}}
The second line is supported on \(r(1.06,1.21)\) and fixed by \(\mathcal L\). Choose \(e_0\le\theta_0^2\). Since \(\left\lVert \mathcal L\right\rVert \le3\), in norm and uniformly in the remaining angles and the choice of module we obtain

\JSdisplay{H_0/\theta_0\ \longrightarrow\ A_0\qquad(\theta_0\downarrow0).}
Put \(\gamma=\sigma(\left\lvert A_0\right\rvert )/(2\left\lVert A_0\right\rVert )>0\). For all sufficiently small \(\theta_0\) we have \(\sigma(\left\lvert H_0\right\rvert )\ge\gamma\left\lVert H_0\right\rVert\). Normalizing the trace on the support of \(\left\lvert H_0\right\rvert\) preserves this bound. Hence \hyperlink{r90x0}{Lemma~1.2} gives

\JSdisplay{\begin{gathered}[c]
H_0=\Gamma(d_0),\quad d_0\in\operatorname{her}(\left\lvert H_0\right\rvert ),\\
\left\lVert d_0\right\rVert ^2\le C_\gamma\left\lVert H_0\right\rVert \le\rho r .
\end{gathered}}
For the last inequality first choose \(\theta_0\) sufficiently small, then \(e_0\) and finally \(J\) to meet all tolerances simultaneously. The constraints on \(n\ge1\) come independently from Section~\hyperlink{j128}{6.4}.

\runinheading{Norm-convergent summation.} Set

\JSdisplay{D=\sum_{k\ge0}d_{2k},\qquad C=\sum_{k\ge0}d_{2k+1}.}
Within each series the supports are orthogonal, and \(\left\lVert d_n\right\rVert \to0\). This gives the norm and support bounds of the lemma. For the relative estimate use \(r_n E_n\le(3/2)W E_n\) and \(\sum E_n\le2\), obtaining \(D^*D+C^*C\le3\rho W\) and likewise on the other side. Since \(\sum T_n=p-W\) in norm and \(\mathcal L\) is linear, we obtain the asserted commutator equation.
\end{proof}

\hypertarget{j138}{}
\topic{Exact norms and both product equations}
\begin{proof}[Proof of \hyperlink{r135x1}{Theorem~F}]
 Set \(q=\min(\sqrt{\kappa/\lambda},\sqrt{\lambda/\kappa})\). Choose \(\rho>0\) in \hyperlink{r137x0}{Lemma~6.6} so small that

\JSdisplay{\begin{gathered}[c]
3\rho<s,\qquad \rho r<\beta,\\
\sqrt{\rho r}<q(\sqrt\alpha-\sqrt{\alpha-\eta}).
\end{gathered}}
The positive operator \(G=Y-D^*D-C^*C\) satisfies

\JSdisplay{(s-3\rho)W\le G\le Y .}
The projection \(E\) reduces \(G\). In \(B\) define

\JSdisplay{\begin{aligned}[c]
x_1&=\sqrt\kappa\,G^{1/2}+\sqrt\lambda\,D,\\
x_2&=\sqrt\lambda\,G^{1/2}-\sqrt\kappa\,D,\\
x_3&=S X^{1/2}+C .
\end{aligned}}
On \(E\) we have \(\left\lVert G^{1/2}E\right\rVert \le\sqrt{\alpha-\eta}\) and \(\left\lVert D\right\rVert \le\sqrt{\rho r}\). The choice of \(\rho\) gives simultaneously

\JSdisplay{\begin{gathered}[c]
\left\lVert x_1 E\right\rVert \le\sqrt{\kappa\alpha},\\
\left\lVert x_2 E\right\rVert \le\sqrt{\lambda\alpha}.
\end{gathered}}
On \(1-E\) we have \(D=0\) and \(G\le\alpha\). Thus the same bounds hold on the entire module. The initial and final supports of \(S X^{1/2}\) are orthogonal to those of \(C\) because \(X\) vanishes on \((0,s]\) and \(S\) fixes that space. Hence \(\left\lVert x_3\right\rVert ^2=\max(\left\lVert X\right\rVert ,\left\lVert C\right\rVert ^2)\le\beta\).

The cross terms of \(x_1,x_2\) cancel. The two product sums are

\JSdisplay{\begin{aligned}[c]
\sum_i x_i^*x_i&=G+D^*D+X+C^*C\\
               &=W,\\
\sum_i x_i x_i^*&=G+DD^*+SXS^*+CC^*\\
               &=W+(SXS^*-X)+\mathcal L(T)\\
               &=p .
\end{aligned}}
Since \(\left\lVert W\right\rVert =1\) and the three upper norm bounds sum to one, each is attained. The compact module operators \(V^*x_i:F\to\overline{aA}\) correspond to elements of \(\overline{aAb}\). After rescaling by \(v_i=\sqrt R\,V^*x_i\) the two identities give both equations in \hyperlink{r135x1}{Theorem~F}. Finally, \(ba=0\) and consequently \(v_iv_j=0\).
\end{proof}

For \(N\ge3\) the same statement holds with arbitrarily prescribed \(t_1,\dots,t_N>0\) of sum \(R\). Combine the last \(N-2\) prescribed values into the value \(u\) and replace the associated factor \(v\) by \(\sqrt{t_j/u}\,v\) for \(3\le j\le N\). Both product sums are preserved.

\hypertarget{j139}{}
\topic{What two factors can attain}
\begin{corollary}\leavevmode\label{r139x0}\hypertarget{r139x0}{}\ignorespaces
Fix \(s,t>0\) and \(s+t<R\). There are two directed factors \(v,w\) with \(\left\lVert v\right\rVert ^2=s\) and \(\left\lVert w\right\rVert ^2=t\) such that both remainders are positive and have the least possible norm. More precisely, there exists \(y\in\overline{aAb}\) with

\JSdisplay{\begin{aligned}[c]
a-vv^*-ww^*&=yy^*,\\
b-v^*v-w^*w&=y^*y,\\
\left\lVert yy^*\right\rVert =\left\lVert y^*y\right\rVert &=R-s-t .
\end{aligned}}
\end{corollary}

Apply \hyperlink{r135x1}{Theorem~F} with \(t_3=R-s-t\). For any other pair with these prescribed norms the triangle inequality on either side already gives the lower bound \(R-s-t\). Orthogonality of the sign supports also gives

\JSdisplay{\left\lVert h-\Gamma(v)-\Gamma(w)\right\rVert =R-s-t .}
\begin{corollary}\leavevmode\label{r139x4}\hypertarget{r139x4}{}\ignorespaces
Fix \(0<t<R\). There exists \(c<1\) depending only on \(t/R\) and the trace measure such that for every \(\varepsilon>0\) there exist \(v,w\in\overline{aAb}\) and \(z\in\operatorname{her}(a)\) satisfying

\JSdisplay{\begin{aligned}[c]
b&=v^*v+w^*w,\\
a&=vv^*+ww^*+\Gamma(z),\\
\left\lVert v\right\rVert ^2&=t,\qquad\left\lVert w\right\rVert ^2=R-t,\\
\left\lVert z\right\rVert ^2&<\varepsilon,\\
z&=1_{(0,cR]}(a)\,z\,1_{(0,cR]}(a).
\end{aligned}}
This eliminates the error at the upper endpoint remaining in Section~\hyperlink{j130}{12.7}. For every \(c<c_*<1\) one can simultaneously ensure that \(h\) and \(k=\Gamma(v)+\Gamma(w)\) have identical functional calculi for all bounded Borel functions \(g\) supported in \([c_*R,R]\), that is, \(g(k)=g(h)\) in \(A^{**}\).
\end{corollary}

\begin{proof}
 Set \(\alpha=t/R\) and \(\beta=1-\alpha\) and then normalize to \(R=1\). Use these parameters in Section~\hyperlink{j136}{6.4}. In \(B\) put

\JSdisplay{\begin{aligned}[c]
u&=(Y-C^*C)^{1/2},\\
w_0&=S X^{1/2}+C .
\end{aligned}}
We have \(C^*C\le3\rho W\le Y\). Orthogonality and the transport identity give

\JSdisplay{\begin{aligned}[c]
u^*u+w_0^*w_0&=W,\\
uu^*+w_0 w_0^*&=p-\Gamma(D).
\end{aligned}}
The squared norms have upper bounds \(\alpha,\beta\). As these sum to \(\left\lVert W\right\rVert\), both are equalities. Put \(v=V^*u\), \(w=V^*w_0\), and \(z=V^*DV\) and rescale the three elements by \(\sqrt R\). By \(D=EDE\) and \(E\le1_{(0,dc_2]}(p)\) it suffices to take \(c=dc_2<1\). At fixed \(c\) the bound \(R\rho r\) for \(\left\lVert z\right\rVert ^2\) can be arbitrarily decreased.

The support assertion passes from the faithful tracial representation to the bidual. Multiplication on the left and right by any continuous function vanishing on \([0,cR]\) gives the zero identity for \(z\) already in \(A\). Moreover, \(z\) belongs to \(\operatorname{her}(a)\). For the Borel calculus choose \(\left\lVert z\right\rVert ^2<(c_*-c)R\). On \(0<a\le cR\) the element \(k_+=a-\Gamma(z)\) then has norm less than \(c_*R\). On its complement \(k\) and \(h\) agree. Both spaces are reducing.
\end{proof}

\runinheading{Constants for an equal split.} For \(t=R/2\), \(\alpha=\beta=1/2\), and uniform trace measure we may take

\JSdisplay{\begin{gathered}[c]
s=1/32,\quad m_1=2/3,\quad m_2=3/4,\\
b_0=0.94,\quad c_0=0.96,\quad c_1=0.97,\\
c_2=0.98,\quad c_3=0.99,\quad d=1.001 .
\end{gathered}}
The conditional mass of the upper interval is \(0.06<1/12=\sigma(M)\). It follows that \(c=0.98098\). Thus for the original \(R=1/2\) all spectral projections on \([0.495,0.5]\) agree exactly, with \(\left\lVert v\right\rVert ^2=\left\lVert w\right\rVert ^2=1/4\) and arbitrarily small remainder norm.

Attainment of this norm sum by three factors follows from \hyperlink{r135x1}{Theorem~F}.

\subsection{Directed decompositions into two factors in the algebra}
\hypertarget{j146}{}
\topic{Two directed factors for the prescribed element}
Let \(A=\mathcal Z\) and \(h=\iota_0(H)\) be as in Section~\hyperlink{j12}{3.4}, and let \(a=h_+\), \(b=h_-\), and \(R=\left\lVert h\right\rVert =1/2\). The trace distribution of \(h\) is uniform on \([-R,R]\). Write \(\Gamma(x)=xx^*-x^*x\).

\begin{theorem}\leavevmode\label{r146x1}\hypertarget{r146x1}{}\ignorespaces
For every \(0<t<R\) and every \(\varepsilon>0\) there exist \(v,w\in\overline{aAb}\) with

\JSdisplay{\begin{aligned}[c]
a&=vv^*+ww^*,\\
b&=v^*v+w^*w,\\
\left\lVert v\right\rVert ^2&=t,\\
R-t&\le\left\lVert w\right\rVert ^2<R-t+\varepsilon .
\end{aligned}}
The original \(h\) satisfies \(h=\Gamma(v)+\Gamma(w)\), and all products \(v^2,vw,wv,w^2\) vanish. For every embedding from Section~\hyperlink{j32}{4.3}, \textbf{two is the minimum number} of common factors. Indeed, a single directed factor \(u\) would satisfy \(au=ub\) and hence \(hu+uh=0\).

For every fixed embedding and every prescribed first norm we consequently have

\JSdisplay{\inf_{\left\lVert v\right\rVert ^2=t}\bigl(\left\lVert v\right\rVert ^2+\left\lVert w\right\rVert ^2\bigr)=R .}
The infimum ranges over pairs satisfying both product equations exactly. 
\end{theorem}
The lower bound follows from \(\left\lVert b\right\rVert =R\). Whether two factors also attain \(\left\lVert w\right\rVert ^2=R-t\) remains open. With three factors every critical split is realized by Section~\hyperlink{j135}{6.4}.

The proof applies also to any \(0\ne h=h^*\in\mathcal Z\) with trace measure symmetric about zero. Beyond symmetry, the only property of the uniform distribution needed is positive mass on every open interior spectral interval. This follows in general from faithfulness of the trace and the interval spectrum in \(\mathcal Z\).

\hypertarget{j147}{}
\topic{Three Hilbert modules with prescribed first and second moments}
Normalize \(a,b\) to norm one in the proof. Put \(F=\overline{bA}\), \(B=\mathcal K(F)=\operatorname{her}(b)\), and \(W=b\) on \(F\). The trace \(\sigma\) is normalized on \(s(W)\). Fix an integer \(k\ge1\). For \hyperlink{r146x1}{Theorem~6.9} take \(k=1\).

\runinheading{Weighted comparison.} There exist unitary module maps \(J_n:\overline{aA}\to F\) whose images \(p_n=J_n a J_n^*\) satisfy

\JSdisplay{\begin{gathered}[c]
p_n-W=W^{k+1} Z_n W^{k+1},\\
Z_n=Z_n^*\in B,\qquad \left\lVert Z_n\right\rVert \longrightarrow0 .
\end{gathered}}
Use the nested grid of cuts from Sections~\hyperlink{j62}{12.5} and \hyperlink{j127}{6.4} for \(a\) and \(W\). In addition to the fixed multiplicative comparison with \(1<d<1.001\), require grid width at \(u>0\) to satisfy the bound \(\eta_n u^{2k+3}\) with \(\eta_n\downarrow0\), including the five neighboring steps. A finite subdivision on each dyadic segment suffices. Integrating the sandwiched spectral projections from Section~\hyperlink{j62}{12.5} gives, with a fixed constant \(C_k\),

\JSdisplay{\begin{gathered}[c]
B_n=C_k\eta_n W^{2k+3},\\
-B_n\le p_n-W\le B_n .
\end{gathered}}
The associated bounded form on the range of \(W^{k+3/2}\) gives \(p_n-W=W^{k+3/2} T_n W^{k+3/2}\) with \(\left\lVert T_n\right\rVert \le C_k\eta_n\). Put \(Z_n=W^{1/2}T_n W^{1/2}\). For a continuous cutoff \(e=e(W)\) vanishing near zero we have \(eZ_ne=(eW^{-k-1})(p_n-W)(W^{-k-1}e)\in B\). The outer factors \(W^{1/2}\) ensure that these cutoffs converge in norm to \(Z_n\in B\). The grid inequalities also show in the faithful tracial representation that each spectral band of either operator lies in the band of the other enlarged by the factor \(d\).

\runinheading{Fixed higher spectral subspaces.} Choose

\JSdisplay{\begin{gathered}[c]
(m_1,m_2,m_3)=(1/3,1/2,2/3),\\
c=1/100 .
\end{gathered}}
For every \(j\) the moment construction in Section~\hyperlink{j21}{12.3} gives a fixed \(z_j\ne0\) in \(B\). Its left support lies in \((m_j-2c,m_j+2c)\) for \(W\). We have

\JSdisplay{\begin{aligned}[c]
z_j^*(W-m_j)z_j&=0,\\
z_j^*(W-m_j)^2 z_j&=c^2 z_j^*z_j .
\end{aligned}}
At the same time there are unitaries \(u_n\in\widetilde B\) with \(u_n\to1\) such that \(p=u_n^*p_nu_n\) satisfies \(p z_j=W z_j\) for all three \(j\). Here and below \(p\) depends on the accuracy index \(n\).

In applying Section~\hyperlink{j21}{12.3} take, for each \(j\), four small intervals on either side of \(m_j\). Place the inner pair near \(0<\left\lvert x-m_j\right\rvert <c\) and the outer pair near \(c<\left\lvert x-m_j\right\rvert <2c\). All four have positive trace mass. The construction balancing the two forms for \(W-m_j\) and \((W-m_j)^2-c^2\) gives the displayed equations. Its final continuous cut gives the same \(z_j\) for all sufficiently large \(n\). The unitary polar extension used there matches the two columns \(z_j\) and \((W-m_j)z_j\) with those for \(p_n\). The unitary is the identity outside \((m_j-3c,m_j+3c)\) for \(W\) since the grid inequalities put all left supports of the columns for \(W\) and \(p_n\) in that region. The three enlarged intervals are disjoint, so the product of the three unitaries gives the simultaneous assertion.

\runinheading{The module at zero.} Choose \(0<2s<1/10\) small enough that the module

\JSdisplay{\begin{gathered}[c]
E=\overline{g(W)A},\qquad g(t)=t(2s-t)_+,\\
x=W|_E,\qquad i:E\longrightarrow F
\end{gathered}}
has support trace smaller than that of each \(\overline{\left\lvert z_j\right\rvert A}\), which is possible since \(\sigma(1_{(0,2s)}(W))\to0\). Denote the inclusion by \(i\). Strict comparison and the module theorem of Coward, Elliott, and Ivanescu \cite{bassi,coward-elliott-ivanescu} give isometric embeddings into all three modules. Compose with the polar isometries of \(z_j\), that is, the extensions of \(\left\lvert z_j\right\rvert \xi\mapsto z_j\xi\). For the resulting \(L_j:E\to F\), with \(\nu_j=m_j^2+c^2\) in the bidual, we have

\JSdisplay{\begin{aligned}[c]
L_i^*L_j&=\delta_{ij}1_E,\\
L_i^*W L_j&=\delta_{ij}m_j1_E,\\
L_i^*W^2 L_j&=\delta_{ij}\nu_j1_E,\\
p L_j&=W L_j .
\end{aligned}}
The moment equations pass from \(z_j\) to its polar isometry since \(\left\lvert z_j\right\rvert\) has dense range on its module. All \(L_j\) and the number \(s\) are fixed before the accuracy is chosen. As in Section~\hyperlink{j141}{12.7}, interpret adjoints of a possibly nonadjointable embedding on the bidual module spaces. For compact module maps \(K\), the maps \(L_j K\) and the corresponding adjoint products are again compact, first for rank operators and then by norm closure.

\hypertarget{j148}{}
\topic{A fixed column on which the difference vanishes exactly}
Let \(0\le f=f(x)\le1\) be continuous, equal to one up to \(s\) and zero from \(3s/2\) onward. The map \(if:E\to F\) is adjointable with adjoint \(f(W):F\to E\) since the cutoff ranges lie in \(E\) and \(W\) is strictly positive on \(F\). For \(\ell=1,2\) we have \(p^\ell if=p_n^\ell if\). Indeed, applying cut comparison twice puts \(p_n^\ell if\) below \(2d^2s\) for \(W\), and \(u_n\) is the identity on this range.

\runinheading{Balancing the moments.} For \(\ell=1,2\) define self-adjoint \(C_\ell\in\mathcal K(E)\) by

\JSdisplay{\begin{gathered}[c]
(if)^*(W^\ell-p^\ell)(if)=x^k C_\ell x^k,\\
C_0=0,\qquad \left\lVert C_1\right\rVert +\left\lVert C_2\right\rVert \longrightarrow0 .
\end{gathered}}
To see this representation, write \(p_n^\ell-W^\ell=W^{k+1}Z_{n,\ell}W^{k+1}\). For \(\ell=1\) this is Section~\hyperlink{j147}{6.5}. For \(\ell=2\) set

\JSdisplay{Z_{n,2}=WZ_n+Z_nW+Z_n W^{2k+2}Z_n .}
Thus \(C_\ell=-(i x f)^*Z_{n,\ell}(i x f)\). The function \(xf\) vanishes at both ends of the source interval and belongs to \(\mathcal K(E)\).

Put \(m_{0j}=1\), \(m_{1j}=m_j\), and \(m_{2j}=\nu_j\). Solve the three linear equations in \(\mathcal K(E)_{\mathrm{sa}}\)

\JSdisplay{\sum_{j=1}^3 m_{\ell j}K_j=C_\ell
                    \qquad(0\le\ell\le2).}
Subtracting \(c^2\) times the first row from the third gives a Vandermonde coefficient matrix. Consequently \(\left\lVert K_j\right\rVert \to0\) and, for large \(n\),

\JSdisplay{\begin{gathered}[c]
H_j=(1_E+K_j)^{1/2},\\
H_j-1_E\in\mathcal K(E).
\end{gathered}}
Consider the module maps

\JSdisplay{\begin{aligned}[c]
X&=if+\sum_j L_j x^k,\\
Y&=if+\sum_j L_j H_j x^k .
\end{aligned}}
The first column \(X\) is fixed. The separated spectral supports, \(pL_j=WL_j\), and the scalar compressions of Section~\hyperlink{j147}{6.5} give

\JSdisplay{Y^*p^\ell Y=X^*W^\ell X\qquad(0\le\ell\le2).}
since the higher contributions differ by \(x^k\sum_j m_{\ell j}K_j x^k\), exactly balancing the difference of the contributions from \(if\). For \(\ell=2\) the mixed terms vanish since \(p\,if\) lies low in the spectrum and \(pL_j=WL_j\) lies in the respective higher band.

\runinheading{The second column.} On the dense range of \(x^k\) put

\JSdisplay{\begin{aligned}[c]
B_X&=(WX-Xx)x^{-k},\\
B_Y&=(pY-Yx)x^{-k}.
\end{aligned}}
Both expressions extend to bounded module maps \(E\to F\), explicitly

\JSdisplay{\begin{aligned}[c]
B_X&=\sum_j(WL_j-L_j x),\\
B_Y&=Z_0+\sum_j(WL_jH_j-L_jH_jx),\\
Z_0&=W^{k+1}Z_n\,i x f .
\end{aligned}}
Here \(Z_0=(p-W)if x^{-k}\) is compact and its norm tends to zero. The moment equations give the row maps \(R_X=(X,B_X)\) and \(R_Y=(Y,B_Y)\) the common Gram matrix

\JSdisplay{R_X^*R_X=R_Y^*R_Y=G\in\mathcal L(E^{\oplus2}).}
first on the dense domain by multiplication using \(x^k\), and then by continuity. The entries of \(G\) are continuous functions of \(x\). For scalar spectral parameter \(u\in[0,2s]\) and \((\xi,\eta)\in\mathbb C^2\) its quadratic form is

\JSdisplay{\begin{aligned}[c]
&f(u)^2\left\lvert \xi\right\rvert ^2+3c^2\left\lvert \eta\right\rvert ^2\\
&\quad+\sum_{j=1}^3
        \left\lvert u^k\xi+(m_j-u)\eta\right\rvert ^2 .
\end{aligned}}
If this form vanishes, first \(\eta=0\). For \(u>0\) the summands then give \(\xi=0\), and at \(u=0\) this follows from \(f(0)=1\). Compactness of the parameter interval gives \(G\ge c_0 1\) with \(c_0>0\) independently of \(n\).

\runinheading{Extension to a unitary on \(F\).} Put \(I=R_XG^{-1/2}\) and \(J=R_YG^{-1/2}\). These are isometric embeddings \(E^{\oplus2}\to F\). We have

\JSdisplay{\begin{gathered}[c]
J-I\in\mathcal K(E^{\oplus2},F),\\
\left\lVert J-I\right\rVert \to0,\\
I^*(J-I)\in\mathcal K(E^{\oplus2}).
\end{gathered}}
The first line follows from \(Z_0\) and \(H_j-1_E\), which are compact and tend to zero. For the second, inspect the mixed products before Gram normalization. The low column \(if\) is adjointable. The range support of \(Z_0\) lies low since \(Z_0 x^k=(p-W)if\) lies low and \(x^k E\) is dense. The remaining left factors are \(L_i^*\) or \(L_i^*W\) up to factors from \(\mathcal L(E)\). With the higher right factors only \(L_i^*W^\ell L_j\) occur for \(\ell=0,1,2\). These are scalar multipliers, each adjacent to the compact factor \(H_j-1_E\). Thus the second line holds even without adjointability of \(L_j:E\to F\).

In the bidual put \(P_I=II^*\) and \(P_J=JJ^*\) and form

\JSdisplay{M=JI^*+(1-P_J)(1-P_I).}
The passage back to \(B\) follows from the identity

\JSdisplay{\begin{aligned}[c]
M-1={}&(J-I)I^*-J(J-I)^*\\
      &+J(J^*I-1)I^* .
\end{aligned}}
All three terms are compact endomorphisms of \(F\), as can be checked on rank operators. Moreover, \(\left\lVert M-1\right\rVert \le3\left\lVert J-I\right\rVert\). Thus for large \(n\) the unitary polar factor \(U=M(M^*M)^{-1/2}\) lies in \(\widetilde B\) and converges in norm to the identity. From \(MI=J\) and \(M^*J=I\) we obtain \(UI=J\). Hence \(UX=Y\) and \(UB_X=B_Y\). Multiplying the second equation on the right by \(x^k\) and using the first gives the exact identity

\JSdisplay{\begin{gathered}[c]
UWX=pY,\\
(U^*pU-W)X=0 .
\end{gathered}}
At the same time \(\left\lVert U^*pU-W\right\rVert \to0\) still holds. Agreement on the same column \(X\) holds for every sufficiently large \(n\).

\hypertarget{j149}{}
\topic{The order bound at zero}
\begin{lemma}\leavevmode\label{r149x0}\hypertarget{r149x0}{}\ignorespaces
For every prescribed \(\delta>0\) there exist a unitary module identification \(V:\overline{aA}\to F\) and an element \(D\in B\) with

\JSdisplay{\begin{gathered}[c]
VaV^*-W=\Gamma(D),\\
D^*D\le\delta W^{2k},\qquad
DD^*\le\delta W^{2k}.
\end{gathered}}
Here and in Section~\hyperlink{j147}{6.5} the elements \(a,b\) are scaled to norm one. The choice of \(V\) may depend on \(\delta\).
\end{lemma}

\begin{proof}
 Choose an open interval with closure in \((0.80,0.90)\). As in Section~\hyperlink{j131}{12.7} there exists a skew-adjoint \(K\in B\) satisfying \([K,W]\ne0\) and supported on both sides in this interval. A nonzero entry between two separated subintervals together with its negative adjoint suffices. By the choice of the three higher intervals, \(KX=KWX=0\).

Given \(\theta\downarrow0\) choose \(n\) large enough that \(p'=U^*pU\) satisfies the bound \(\left\lVert p'-W\right\rVert \le\theta^2\). With \(p_\theta=e^{\theta K}p'e^{-\theta K}\) and \(T=p_\theta-W\) we obtain

\JSdisplay{\begin{gathered}[c]
TX=0,\qquad \sigma(T)=0,\\
T/\theta\longrightarrow[K,W]\ne0 .
\end{gathered}}
The trace equation uses equality of the positive distributions of \(a,b\) and unitary module transport, which preserves the trace on compact rank operators.

\runinheading{The support of \(T\).} Let \(P=s(\left\lvert T\right\rvert )\) in the faithful tracial representation of \(B\). From \(TX=0\) we obtain \(X^*P=0\). Using \(e=1_{(0,s]}(W)\) and the expression for \(X\) in Section~\hyperlink{j148}{6.5} gives

\JSdisplay{\begin{aligned}[c]
f i^*P&=-x^k\sum_j L_j^*P,\\
\left\lVert W^{-k}eP\right\rVert &\le3,\\
\left\lVert W^{-k}(1-e)P\right\rVert &\le s^{-k}.
\end{aligned}}
The second line follows by restricting the first equation to \((0,s]\), where \(f=1\) and \(x=W|_E\). The third follows from the spectral theorem. Thus \(N=W^{-k}P\) is bounded and \(W^k N=P\). This gives the positive order bound

\JSdisplay{P=W^k NN^* W^k\le(3+s^{-k})^2 W^{2k}.}
The constant works for every \(\theta\).

\runinheading{Factorization.} Faithfulness of the normalized trace and the nonzero norm limit of \(T/\theta\) give, for small \(\theta\), a fixed \(\gamma>0\) with \(\sigma(\left\lvert T\right\rvert )\ge\gamma\left\lVert T\right\rVert\). Normalizing on the support of \(\left\lvert T\right\rvert\) preserves the lower bound. By \hyperlink{r90x0}{Lemma~1.2},

\JSdisplay{\begin{gathered}[c]
\Gamma(D)=T,\quad D\in\operatorname{her}(\left\lvert T\right\rvert ),\\
\left\lVert D\right\rVert ^2\le C_\gamma\left\lVert T\right\rVert  .
\end{gathered}}
Since \(PDP=D\), both \(D^*D\) and \(DD^*\) are at most \(\left\lVert D\right\rVert ^2P\). For any prescribed \(\delta>0\) the order inequality just proved gives the two bounds of the lemma upon choosing \(\theta\). The final inequalities hold for elements of \(B\) because the representation is faithful. The required module identification is \(V=e^{\theta K}U^*u_n^*J_n\).
\end{proof}

\hypertarget{j150}{}
\topic{Exact product equations and the remaining norm question}
\begin{proof}[Proof of \hyperlink{r146x1}{Theorem~6.9}]
 In \hyperlink{r149x0}{Lemma~6.10} choose \(k=1\) and \(0<\delta<1\). Since \(0\le W\le1\), we have \(D^*D\le\delta W^2\le W\). Thus \(G=(W-D^*D)^{1/2}\) belongs to \(B\), and

\JSdisplay{\begin{aligned}[c]
G^2+D^*D&=W,\\
G^2+DD^*&=VaV^* .
\end{aligned}}
Already \(\sqrt R\,V^*G\) and \(\sqrt R\,V^*D\) give two directed factors in \(A\) for the original sign parts. The second can be arbitrarily small. Indeed, \(\left\lVert D\right\rVert \le\sqrt\delta\). The first attains on each side at least the fraction \(1-o(1)\) of the corresponding positive operator in order. On the right this follows from \(D^*D\le\delta W\), and on the left from \(DD^*\le\delta W\) and \(VaV^*\ge G^2\ge(1-\delta)W\).

\runinheading{Prescribing one norm exactly.} For \(0\le u\le1\) put

\JSdisplay{\begin{aligned}[c]
x_u&=\sqrt u\,G+\sqrt{1-u}\,D,\\
y_u&=\sqrt{1-u}\,G-\sqrt u\,D .
\end{aligned}}
The orthogonal coefficient matrix preserves both product sums. By \(\left\lVert G\right\rVert \le1\) and \(\left\lVert D\right\rVert <1\) we have

\JSdisplay{\begin{aligned}[c]
\left\lVert x_u\right\rVert ^2&\le u+3\left\lVert D\right\rVert ,\\
\left\lVert y_u\right\rVert ^2&\le1-u+3\left\lVert D\right\rVert ,\\
1&\le\left\lVert x_u\right\rVert ^2+\left\lVert y_u\right\rVert ^2\le1+6\left\lVert D\right\rVert .
\end{aligned}}
Let \(\alpha=t/R\). For sufficiently small \(\delta\) we have \(\left\lVert x_0\right\rVert ^2=\left\lVert D\right\rVert ^2<\alpha\) and \(\left\lVert x_1\right\rVert ^2=\left\lVert G\right\rVert ^2\ge1-\left\lVert D\right\rVert ^2>\alpha\). Continuity gives \(u\) with \(\left\lVert x_u\right\rVert ^2=\alpha\). Also choose \(6R\left\lVert D\right\rVert <\varepsilon\). Transporting back by

\JSdisplay{v=\sqrt R\,V^*x_u,\qquad w=\sqrt R\,V^*y_u}
gives all four lines in \hyperlink{r146x1}{Theorem~6.9}. Membership in the directed corner follows from \(\mathcal K(\overline{bA},\overline{aA})=\overline{aAb}\). For the fixed \(h\) the two factors simultaneously attain the tracial minimum \(\tau(v^*v)+\tau(w^*w)=\tau(b)=1/8\).

\runinheading{Exactly equal norms.} One can also achieve \(\left\lVert v\right\rVert =\left\lVert w\right\rVert\) exactly with norm sum arbitrarily close to \(R\). Indeed, the difference \(\left\lVert x_u\right\rVert ^2-\left\lVert y_u\right\rVert ^2\) has opposite signs at \(u=0\) and \(u=1\). Thus for the fixed \(h\) there are two directed factors of equal norm with

\JSdisplay{\tfrac14\le\left\lVert v\right\rVert ^2=\left\lVert w\right\rVert ^2<\tfrac14+\varepsilon .}
For \(X=v+w^*\) and \(Y=v^*-w\) this gives \([X,Y]=h\) and \(\left\lVert X\right\rVert \,\left\lVert Y\right\rVert =\left\lVert v\right\rVert ^2\). The exact two-factor representation therefore comes arbitrarily close to the known infimum \(1/4\) also under the equal-norm requirement.
\end{proof}

\runinheading{The upper norm bound for a concrete pair.} Again put \(R=1\) and \(\beta=1-\alpha\). In the construction above \(D\) can be replaced by \(\zeta D\) for \(\left\lvert \zeta\right\rvert =1\). Now use the prescribed rotation parameter \(u=\alpha\). Write

\JSdisplay{\begin{aligned}[c]
H_\zeta={}&(\beta-\alpha)D^*D\\
&+\sqrt{\alpha\beta}\,
  (\zeta GD+\overline\zeta D^*G).
\end{aligned}}
Multiplying out gives \(x_\alpha^*x_\alpha=\alpha W+H_\zeta\) and \(y_\alpha^*y_\alpha=\beta W-H_\zeta\) for this phase choice. Thus this rotation attains the two critical norms precisely when

\JSdisplay{-\beta(1-W)\ \le H_\zeta\le\alpha(1-W).}
The right product equation forces equality in the two resulting upper norm bounds. On the cut \(W\le1-\lambda\) the compressions already satisfy these inequalities for \(\left\lVert H_\zeta\right\rVert \le\min(\alpha,\beta)\lambda\). The full order inequality also requires control of the upper spectral endpoint. There we obtain in particular \(H_\zeta 1_{\{1\}}(W)=0\) in the bidual. For the original fixed \(h\) attainment of the critical norm sum by two factors remains open.

\subsection{An order test and finite-dimensional coefficient tests}
\hypertarget{j129}{}
\topic{Two exact criteria for the remaining question in the algebra}
\runinheading{An equation in the hereditary subalgebra.} Put \(E=\operatorname{her}(\left\lvert h\right\rvert )\), \(e=s(h_+)\), \(f=s(h_-)\), and \(J=e-f\). The projections \(e,f\) belong to \(\mathcal M(E)\), since multiplication takes \(\left\lvert h\right\rvert\) to \(h_+\) and \(h_-\) respectively, so two-sided multiplication preserves membership of the dense subspace \(\left\lvert h\right\rvert A\left\lvert h\right\rvert\) in \(E\). In \(\mathcal M(E)\) we have \(e+f=1\).

There exist two common factors for \(h_+\) and \(h_-\) in \(A\) if and only if there exists \(X\in E\) with

\JSdisplay{JX=-XJ,\qquad X^*X+XX^*=\left\lvert h\right\rvert}
Indeed, \(v,w\in eEf\) gives \(X=v+w^*\). Conversely, the first equation gives \(X=eXf+fXe\). Put \(v=eXf\) and \(w=eX^*f\) and compress the second equation by \(e\) and by \(f\). This gives the two required product equations. Here \(eEf=\overline{h_+Ah_-}\), as approximation by a functional calculus approximate unit for \(\left\lvert h\right\rvert\) shows. For \(Y=X^*J\in E\) we have \([X,Y]=h\) and \(\left\lVert X\right\rVert =\left\lVert Y\right\rVert =\max(\left\lVert v\right\rVert ,\left\lVert w\right\rVert )\). The additional bound \(\left\lVert X\right\rVert ^2\le R/2\) corresponds precisely to a two-factor decomposition with \(\left\lVert v\right\rVert ^2=\left\lVert w\right\rVert ^2=R/2\).

\runinheading{Two linear combinations of a given triple.} Let \(u_0,u_1,u_2\) be any three common factors in \(A\). On the real vector space of Hermitian \(3\times3\) matrices define

\JSdisplay{\begin{aligned}[c]
P(H)&=\sum_{i,j=0}^2 H_{ij}u_i u_j^*,\\
Q(H)&=\sum_{i,j=0}^2 H_{ij}u_j^* u_i .
\end{aligned}}
There are two common factors in the complex linear span of \(u_0,u_1,u_2\) if and only if

\JSdisplay{\ker P\cap\ker Q\ne\{0\}.}
Indeed, for \(x=\sum c_i u_i\) we have \(xx^*=P(cc^*)\) and \(x^*x=Q(cc^*)\). Two linear combinations thus give a positive matrix \(H\) of rank at most two with \(P(H)=a\) and \(Q(H)=b\). Then \(I_3-H\ne0\) belongs to the common kernel. Conversely, if \(K\ne0\) belongs to this kernel, choose the sign of \(K\) so that \(\lambda_{\max}(K)>0\). Put

\JSdisplay{H=I_3-K/\lambda_{\max}(K).}
This matrix is positive and singular and has the same two images as \(I_3\). Decomposition into at most two positive rank-one matrices gives the coefficients of the required factors.

For every real basis \(H_1,\ldots,H_9\) of the Hermitian matrices the criterion can be expressed using nine pairs \(P_i=P(H_i),Q_i=Q(H_i)\),

\JSdisplay{\begin{gathered}[c]
G_{ij}=\tau(P_iP_j)+\tau(Q_iQ_j),\\
\det G=0 .
\end{gathered}}
whose entries are real. Faithfulness of \(\tau\) identifies the kernel of this Gram matrix with the required kernel in basis coordinates. The test concerns the linear span of the three chosen elements. Singularity for a suitable family from Section~\hyperlink{j127}{6.4} remains to be proved.

\hypertarget{j122}{}
\topic{A finite test for the critical norm sum}
Fix a concrete triple from Section~\hyperlink{j127}{6.4}. For a unit vector \(c\in\mathbb C^3\) put

\JSdisplay{x(c)=\sum_{i=0}^{2}c_i v_i,\qquad
F(c)=\left\lVert x(c)\right\rVert ^2 .}
All families \(\sqrt{\lambda_j}\,x(c_j)\) with \(\lambda_j\ge0\) and \(\sum_j\lambda_j c_jc_j^*=I_3\) have the same two product sums \(a,b\), by direct multiplication. For now we allow countable families.

\begin{theorem}\leavevmode\label{r122x3}\hypertarget{r122x3}{}\ignorespaces
Among these mixtures, at most \textbf{nine} factors attain the minimum sum of squared norms. Choose a state \(\varphi\) on \(A\) with \(\varphi(b)=R\) and form the scalar Gram matrix and the set of unit vectors

\JSdisplay{\begin{aligned}[c]
G_{ik}&=\varphi(v_i^*v_k),\\
S&=\{c:\left\lVert c\right\rVert _2=1,\ c^*Gc=F(c)\}.
\end{aligned}}
For the chosen triple the minimum equals \(R\) if and only if

\JSdisplay{I_3/3\ \in\
\operatorname{conv}\{cc^*:c\in S\}.}
\end{theorem}

\begin{proof}
 Extend a state from \(C^*(1,b)\) to obtain a state satisfying \(\varphi(b)=\left\lVert b\right\rVert\). We have \(G\ge0\), \(\operatorname{Tr}G=R\), and \(c^*Gc\le F(c)\). Taking traces in the mixing condition gives \(\sum_j\lambda_j=3\). Thus the norm sum is at least \(R\), and at equality every \(c_j\) of positive weight belongs to \(S\). The set \(S\) is compact. The convex hull of its rank-one projections is compact in the finite-dimensional space of Hermitian matrices. This gives the converse also for countable mixtures.

For the general minimization take the compact convex hull of the pairs \((cc^*,F(c))\) on the unit sphere. Its section at first coordinate \(I_3/3\) has a least last coordinate, equal to one third of the desired norm sum. Every countable mixture lies in this section. Carathéodory's theorem initially gives at most ten points since the first coordinate has trace one. If ten weights are positive, the corresponding ten projections are linearly dependent in the nine-dimensional real space of Hermitian matrices. Varying the weights along this dependence fixes both the first coordinate and the sum of the weights. At a minimum the last coordinate cannot decrease in either direction and hence stays constant until one weight vanishes. Thus nine points suffice.
\end{proof}

The criterion concerns mixtures of the \textbf{fixed} triple. In Section~\hyperlink{j121}{6.4} the family may vary with \(\theta\). The limiting argument there alone cannot decide the convex hull condition for any fixed family.

\subsection{Square-zero factors, small supports, and equality in tracial norm}
\hypertarget{j89}{}
\topic{Two square-zero factors for the prescribed element}
Let \(h=h^*\ne0\) in \(\mathcal Z\) have atomless trace measure symmetric about zero. Put \(R=\left\lVert h\right\rVert\), \(E=\operatorname{her}(\left\lvert h\right\rvert )\), and \(\Gamma(v)=vv^*-v^*v\). For \(g\ge0\) let \(d_\tau(g)\) denote the trace of the support projection of \(g\) in the tracial closure.

\begin{theorem}\leavevmode\label{r89x1}\hypertarget{r89x1}{}\ignorespaces
For every \(\varepsilon,\eta>0\) there exist \(v_1,v_2\in E\) and \(g\in E_+\) with

\JSdisplay{\begin{gathered}[c]
h=\Gamma(v_1)+\Gamma(v_2),\\
v_1^2=v_2^2=0,\\
R\le\left\lVert v_1\right\rVert ^2\le\left\lVert v_1\right\rVert ^2+\left\lVert v_2\right\rVert ^2
<R+\varepsilon,\\
v_2\in\operatorname{her}(g),\qquad d_\tau(g)<\eta .
\end{gathered}}
This holds for the original \(h=\iota_0(H)\) at \textbf{every fixed} trace-preserving embedding from Section~\hyperlink{j12}{3.4}, with \(R=1/2\).
\end{theorem}

\runinheading{A single factor.} For the same choice, \(z=v_1+v_2\in E\) satisfies the equations and bounds

\JSdisplay{\begin{gathered}[c]
\Gamma(z)=h,\qquad R\le\left\lVert z\right\rVert ^2<R+\varepsilon,\\
\left\lVert z^2\right\rVert \le\sqrt{(R+\varepsilon)\varepsilon},\qquad
d_\tau(\left\lvert z^2\right\rvert )<\eta .
\end{gathered}}
In particular, \(R\) is the infimum of \(\left\lVert v_1\right\rVert ^2+\left\lVert v_2\right\rVert ^2\) over the exact decompositions of the theorem. For the lower bound use \(\left\lVert \Gamma(v)\right\rVert \le\left\lVert v\right\rVert ^2\). The following proofs control norm and support trace simultaneously.

\hypertarget{j48}{}
\topic{Correction factors in the matrix model and five square-zero summands}
Write \(a=h_+\), \(b=h_-\), and \(B=\operatorname{her}_A(b)\). By Section~\hyperlink{j22}{12.3} there exists \(w\in A\) satisfying \(w^2=0\), \(ww^*=a\), \(c=w^*w\), and \(s(c)=s(b)\) with both \(\left\lVert c-b\right\rVert\) and \(d_\tau(\left\lvert c-b\right\rvert )\) arbitrarily small. The module identification in Section~\hyperlink{j15}{12.1} gives

\JSdisplay{\begin{gathered}[c]
\operatorname{her}_A(\left\lvert h\right\rvert )\cong M_2(B),\\
h\longleftrightarrow\begin{pmatrix}c&0\\0&-b\end{pmatrix}.
\end{gathered}}
Set \(k=c-b\). Section~\hyperlink{j17}{6.7} gives \(d,e\in\operatorname{her}_A(\left\lvert k\right\rvert )\) with

\JSdisplay{\begin{gathered}[c]
k=\Gamma(d)+\Gamma(e),\qquad e^2=0,\\
\left\lVert d\right\rVert ^2+\left\lVert e\right\rVert ^2\le C_0\left\lVert k\right\rVert .
\end{gathered}}
\runinheading{Without uniform distribution.} Every \(s=s^*\in\mathcal Z\) with \(\tau(s)=0\) is the sum of at most five self-commutators of square-zero factors in \(\operatorname{her}_A(\left\lvert s\right\rvert )\). Their squared norms sum to at most \((2+2C_0)\left\lVert s\right\rVert\).

For \(s\ne0\) the Hilbert module decomposition of Section~\hyperlink{j17}{6.7} puts the element in the form \(T=\left(\begin{smallmatrix}a_0&t\\t^*&b_0\end{smallmatrix}\right)\) over a hereditary subalgebra \(C\subset A\). Set \(m=(a_0+b_0)/2\) and \(l=(a_0-b_0)/2\). The trace extension in Section~\hyperlink{j14}{12.1} gives \(\tau(m)=0\). Section~\hyperlink{j17}{6.7} gives \(m=\Gamma(x)+\Gamma(y)\) with \(x,y\in C\), \(y^2=0\), and norm sum \(\left\lVert x\right\rVert ^2+\left\lVert y\right\rVert ^2\le C_0\left\lVert m\right\rVert\).

The two matrices with single entry \(x\) in positions \((1,2)\) and \((2,1)\) together give \(\operatorname{diag}(\Gamma(x),\Gamma(x))\). The third factor is \(\operatorname{diag}(y,y)\). The matrix with upper off-diagonal entry \(l_+^{1/2}\) and lower entry \(l_-^{1/2}\) gives \(\operatorname{diag}(l,-l)\) and also squares to zero. For the remaining self-adjoint off-diagonal part \(F\) and the multiplier \(J=\operatorname{diag}(1,-1)\) we have \(JFJ=-F\). Thus \(F_+^{1/2}J\in M_2(C)\) is a fifth square-zero factor with self-commutator \(F\). The last two squared norms are \(\left\lVert l\right\rVert\) and \(\left\lVert t\right\rVert\), both at most \(\left\lVert T\right\rVert\).

\hypertarget{j91}{}
\topic{Moving the error within a small spectral corner}
\begin{proof}[Proof of \hyperlink{r89x1}{Theorem~6.12}]
 Write \(a=h_+\), \(b=h_-\), and \(B=\operatorname{her}(b)\). For every \(0<t<1\) choose by Section~\hyperlink{j22}{12.3} a factor \(w'_t\) with

\JSdisplay{\begin{gathered}[c]
(w'_t)^2=0,\qquad w'_t(w'_t)^*=a,\\
c'_t=(w'_t)^*w'_t\in B,\qquad s(c'_t)=s(b),\\
\left\lVert c'_t-b\right\rVert <t^2,\qquad d_\tau(\left\lvert c'_t-b\right\rvert )<\eta/4 .
\end{gathered}}
The supports agree in the bidual because the modifications in Section~\hyperlink{j22}{12.3} use unitaries in the unitization of \(B\). One can choose \(0<\ell<R\) such that for \(Q=1_{(\ell,R]}(b)\) in the tracial closure we have \(0<\tau(Q)<\eta/4\), using atomlessness and full interval support. Set \(B_\ell=\operatorname{her}((b-\ell)_+)\). There exists \(J=-J^*\in B_\ell\) with \(T_0=[J,b]\ne0\). Indeed, choose two nonzero positive functions of \(b\) with disjoint compact supports in \((\ell,R)\). Simplicity of \(B\) gives a nonzero entry \(x\) between these supports. A continuous function separating the supports shows \([x,b]\ne0\). For \(J=x-x^*\) the two contributions to \([J,b]\) lie in opposite matrix corners.

Put \(U_t=e^{tJ}\), \(w_t=w'_t U_t^*\), and

\JSdisplay{\begin{aligned}[c]
c_t&=w_t^*w_t=U_t c'_t U_t^*,\\
k_t&=c_t-b,\qquad \tau(k_t)=0 .
\end{aligned}}
Then \(k_t/t\to T_0\) in norm. Indeed, the contribution of \(c'_t-b\) after division by \(t\) is less than \(t\), and the derivative of \(U_tbU_t^*\) at zero is \([J,b]\). Since \(U_t-1\) is supported on \(Q\) and \(Q\) commutes with \(b\), the element \(U_tbU_t^*-b\) is also supported on \(Q\). Subadditivity of the support trace gives

\JSdisplay{\begin{gathered}[c]
d_\tau(\left\lvert k_t\right\rvert )\le d_\tau(\left\lvert c'_t-b\right\rvert )+\tau(Q)<\eta/2,\\
\frac{\tau(\left\lvert k_t\right\rvert )}{\left\lVert k_t\right\rVert }
   \longrightarrow \frac{\tau(\left\lvert T_0\right\rvert )}{\left\lVert T_0\right\rVert }>0 .
\end{gathered}}
The normalized trace on \(\operatorname{her}(\left\lvert k_t\right\rvert )\) takes the value \(\tau(\left\lvert k_t\right\rvert )/d_\tau(\left\lvert k_t\right\rvert )\) at \(\left\lvert k_t\right\rvert\). Thus for fixed \(\eta\), with the same \(\beta>0\) for all sufficiently small \(t\), we obtain from \hyperlink{r90x0}{Lemma~1.2}

\JSdisplay{\begin{gathered}[c]
k_t=\Gamma(d_t),\qquad
d_t\in\operatorname{her}(\left\lvert k_t\right\rvert )\subset B,\\
\left\lVert d_t\right\rVert ^2\le C_\beta\left\lVert k_t\right\rVert \longrightarrow0 .
\end{gathered}}
\runinheading{The two factors.} For such \(t\) write \(c=c_t\), \(d=d_t\), and \(k=k_t\). The polar factor of \(w_t\) identifies the Hilbert modules \(\overline{b\mathcal Z}\) and \(\overline{a\mathcal Z}\). As in Section~\hyperlink{j15}{12.1}, in the resulting coordinates we have

\JSdisplay{E\cong M_2(B),\qquad h=\begin{pmatrix}c&0\\0&-b\end{pmatrix}.}
Since \(\Gamma(d)=c-b\), we can set

\JSdisplay{\begin{gathered}[c]
P=(c+d^*d)^{1/2}=(b+dd^*)^{1/2},\\
v_1=\begin{pmatrix}0&P\\0&0\end{pmatrix},\qquad
v_2=\begin{pmatrix}0&0\\d&0\end{pmatrix}.
\end{gathered}}
The sum of their self-commutators has diagonal entries \(P^2-d^*d=c\) and \(dd^*-P^2=-b\). We have \(R=\left\lVert c\right\rVert \le\left\lVert P\right\rVert ^2\le R+\left\lVert d\right\rVert ^2\). Choose \(2\left\lVert d\right\rVert ^2<\varepsilon\). For \(g=\operatorname{diag}(\left\lvert k\right\rvert ,\left\lvert k\right\rvert )\) we have \(v_2\in\operatorname{her}(g)\) and \(d_\tau(g)=2d_\tau(\left\lvert k\right\rvert )<\eta\). Both diagonal corners carry the same original trace.

For \(z=v_1+v_2\) the mixed products in \(\Gamma(z)\) vanish. Moreover,

\JSdisplay{\begin{gathered}[c]
\left\lVert z\right\rVert ^2=\left\lVert P\right\rVert ^2,\quad z^2=\operatorname{diag}(Pd,dP),\\
\left\lVert z^2\right\rVert \le\left\lVert P\right\rVert \left\lVert d\right\rVert ,\\
d_\tau(\left\lvert z^2\right\rvert )\le2d_\tau(\left\lvert k\right\rvert ).
\end{gathered}}
where \(\left\lVert d\right\rVert ^2\le\left\lVert P\right\rVert ^2\) follows from \(d^*d\le P^2\). In the product \(Pd\) the right support is dominated by \(s(\left\lvert k\right\rvert )\) and in \(dP\) the left support is dominated by the same projection. An operator's two supports have equal trace. This also proves the assertion about \(z^2\).

\runinheading{The trace bound in Section~\hyperlink{j55}{6.7}.} For \(h=\iota_0(H)\) we have with the original trace

\JSdisplay{\sum_{j=1}^2\tau(v_j^*v_j)=\tfrac18+2\tau(d^*d).}
since \(\tau(c)=\tau(h_+)=1/8\). For every exact decomposition with \(v_j^2=0\) the triangle inequality gives \(\tau(\left\lvert h\right\rvert )\le2\sum_j\tau(v_j^*v_j)\). Thus \(1/8\) is the infimum even when precisely two summands are allowed. For the factors constructed here equality holds exactly when \(d=0\).
\end{proof}

\runinheading{Symmetric trace measures with atoms.} The same two-term decomposition and norm bounds hold for each such \(h\ne0\). It suffices to have \(c'_t\to b\) with error \(<t^2\) and equality of the full supports. The proof in Section~\hyperlink{j8}{4.1} gives this because the spectral cuts of \(a,b\) have equal Cuntz classes for symmetric trace measure \cite{bassi,coward-elliott-ivanescu,robert-santiago}. Choose \(J\) in any open spectral corner of \(b\) having two separated subintervals and apply \hyperlink{r90x0}{Lemma~1.2} as above. The additional support trace estimate in \hyperlink{r89x1}{Theorem~6.12} uses Section~\hyperlink{j23}{12.3} for atomless measures.

\hypertarget{j55}{}
\topic{Two summands in the tracial closure and tracial norm equality in the algebra}
\begin{theorem}\leavevmode\label{r55x8}\hypertarget{r55x8}{}\ignorespaces
Now let \(h=\Gamma(v_1)+\Gamma(v_2)\) be an exact representation with \(v_1,v_2\in\mathcal Z\) and \(v_j^2=0\). If the normalized trace satisfies

\JSdisplay{\left\lVert v_1\right\rVert _{2,\tau}^2+\left\lVert v_2\right\rVert _{2,\tau}^2=\tfrac18 ,}
then \(h\) is a single ordinary commutator \textbf{in \(\mathcal Z\)}. Explicitly, for

\JSdisplay{X=v_1+v_2^*,\qquad Y=v_1^*-v_2}
we have the equation \(h=[X,Y]\) and the norm bound \(\left\lVert X\right\rVert \left\lVert Y\right\rVert \le1/2\).
\end{theorem}

\smalltopic{Characterization of equality and an error bound}
Put \(P_+=s(h_+)\) and \(P_-=s(h_-)\) in \(M\). Atomlessness of the trace measure gives \(P_++P_-=1\). For the defect in equality in the triangle inequality in \(L^1\) we have, with \(S=P_+-P_-\),

\JSdisplay{\begin{aligned}[c]
\Delta&=\sum_{j=1}^2\left\lVert \Gamma(v_j)\right\rVert _{1,\tau}
             -\left\lVert h\right\rVert _{1,\tau}\\
&=2\sum_{j=1}^2\bigl(\left\lVert P_-v_j\right\rVert _{2,\tau}^2
                  +\left\lVert v_jP_+\right\rVert _{2,\tau}^2\bigr).
\end{aligned}}
Indeed, \(\left\lvert \Gamma(v)\right\rvert =vv^*+v^*v\) for \(v^2=0\), and \(\left\lVert h\right\rVert _{1,\tau}=\tau(Sh)=1/4\). The condition in the theorem is therefore precisely \(\Delta=0\). By faithfulness of the trace this is equivalent to \(v_j=P_+v_jP_-\) for both indices. We obtain \(v_iv_j=0\) for all \(i,j\) and

\JSdisplay{h_+=\sum_jv_jv_j^*,\qquad h_-=\sum_jv_j^*v_j .}
Multiplication gives \([X,Y]=h\) as in the two-factor argument of Section~\hyperlink{j6}{3.1}. With these supports, \(X\) and \(Y\) both have norm \(\max_j\left\lVert v_j\right\rVert \le1/\sqrt2\).

The calculation also gives a quantitative result for \(\Delta>0\). Put \(K=\max_j\left\lVert v_j\right\rVert\) and \(C=[v_1,v_2]\). Then

\JSdisplay{\begin{aligned}[c]
[X,Y]-h&=C^*-C,\\
\left\lVert [X,Y]-h\right\rVert _{2,\tau}&\le 2K\sqrt{2\Delta}.
\end{aligned}}
Insert the identity \(P_++P_-\) into each product \(v_iv_j\) and use Cauchy–Schwarz for the four error norms.

\hypertarget{j17}{}
\topic{The small correction factor squares to zero}
\begin{theorem}\leavevmode\label{r17x0}\hypertarget{r17x0}{}\ignorespaces
Let \(h=h^*\in\mathcal Z\) be uniformly distributed on \([-1/2,1/2]\) with respect to \(\tau\). For every \(\varepsilon>0\) there exist \(z,w\in\operatorname{her}(\left\lvert h\right\rvert )\) with

\JSdisplay{\begin{aligned}[c]
h&=\Gamma(z)+\Gamma(w),\\
w^2&=0,\qquad w\in\operatorname{her}(h_-),\\
\left\lVert w\right\rVert ^2&<\varepsilon,\qquad
\left\lVert z\right\rVert ^2+\left\lVert w\right\rVert ^2<\tfrac12+\varepsilon .
\end{aligned}}
This prescribes both sign parts of the remainder \(r=h-\Gamma(z)\) exactly by

\JSdisplay{\begin{gathered}[c]
r_+=ww^*,\qquad r_-=w^*w,\\
\left\lVert r\right\rVert =\left\lVert w\right\rVert ^2 .
\end{gathered}}
The norm bound of Section~\hyperlink{j15}{12.1} remains sharp under \(w^2=0\).
\end{theorem}

\smalltopic{Decomposition for arbitrary self-adjoint elements of trace zero}
We first show, with a fixed constant \(C_0\), that for every \(k=k^*\in\mathcal Z\) with \(\tau(k)=0\),

\JSdisplay{\begin{aligned}[c]
k&=\Gamma(d)+\Gamma(e),\\
d,e&\in\operatorname{her}(\left\lvert k\right\rvert ),\qquad e^2=0,\\
\left\lVert d\right\rVert ^2+\left\lVert e\right\rVert ^2&\le C_0\left\lVert k\right\rVert .
\end{aligned}}
For \(k\ne0\) the module decomposition from Section~\hyperlink{j14}{12.1} with two equal summands gives

\JSdisplay{\begin{aligned}[c]
\operatorname{her}(\left\lvert k\right\rvert )&\cong M_2(B),\\
B&=\operatorname{her}(b)\subset\mathcal Z .
\end{aligned}}
Let \(T\) be the image of \(k\) and set \(a=T_{11}+T_{22}\). As in Section~\hyperlink{j14}{12.1} the trace \(\operatorname{Tr}_2\otimes\tau|_B\) pulls back to a multiple of \(\tau\). Hence \(\tau(a)=0\). Applying Section~\hyperlink{j14}{12.1} to \(a\in\mathcal Z\) gives

\JSdisplay{\begin{aligned}[c]
a&=\Gamma(u_1)+\Gamma(u_2),\\
u_j&\in\operatorname{her}(\left\lvert a\right\rvert )\subseteq B,\\
\sum_j\left\lVert u_j\right\rVert ^2&\le C\left\lVert a\right\rVert .
\end{aligned}}
Each summand is of the form \(i[p_j,q_j]\) with \(p_j=\sqrt2\,\operatorname{Re}u_j\) and \(q_j=-\sqrt2\,\operatorname{Im}u_j\). In the matrix lemma from Section~\hyperlink{j14}{12.1} we now have \(n=2\). For \(s=T_{11}-\Gamma(u_1)\) the first factor is

\JSdisplay{\begin{aligned}[c]
V&=
\begin{pmatrix}
0&(s_+)^{1/2}\\
(s_-)^{1/2}&0
\end{pmatrix},\\[3pt]
\Gamma(V)&=
\begin{pmatrix}s&0\\0&-s\end{pmatrix}.
\end{aligned}}
Since \(s_+s_-=0\), we have \(V^2=0\). The matrix lemma represents \(T-\Gamma(V)=\Gamma(W)\) in \(M_2(B)\). For \(\left\lVert T\right\rVert =1\) the elements \(\left\lVert a\right\rVert \le2\) and the four individual norms of \(p_j,q_j\) are uniformly bounded. The estimate in that lemma and rescaling give \(C_0\). The preimages of \(W,V\) are \(d,e\). In the case \(k=0\) take \(d=e=0\).

For uniformly distributed \(h\) choose the identification with \(h\leftrightarrow\operatorname{diag}(c,-b)\) in Section~\hyperlink{j15}{12.1} so that \(C_0\left\lVert c-b\right\rVert <\varepsilon\). Apply the decomposition just proved to \(k=c-b\). In the formulas of that section we obtain

\JSdisplay{\begin{aligned}[c]
z&=\begin{pmatrix}0&(c+d^*d)^{1/2}\\d&0\end{pmatrix},\\[3pt]
w&=\begin{pmatrix}0&0\\0&e\end{pmatrix}.
\end{aligned}}
Thus \(w^2=0\) with the same norm bounds. The products \(ww^*\) and \(w^*w\) are orthogonal, giving the formulas for \(r\). The lower bound \(\left\lVert z\right\rVert ^2+\left\lVert w\right\rVert ^2\ge\left\lVert h\right\rVert\) holds for every decomposition.

\clearpage\section{Norm splitting and moment regions}\label{th7}
When the norm sum exceeds $R$ there is freedom to distribute the trace. We determine the open interval for the first trace share and treat several prescribed moments using continuous families of profiles.

\subsection{Admissible norms, trace, and para\-metrized profiles}
\hypertarget{j175}{}
\topic{Attainable pairs of norms and traces for the fixed element}
\emph{Concerning \hyperlink{kern175}{Theorem H}.}\par
\hypertarget{j176}{}
\topic{The sharp trace bounds}
Put \(B=v^*v\) and \(E=1_{[0,p]}(b)\) in the faithful tracial representation. The product equations give \(0\le B\le b\) and \(B\le p1\). Compression to \(E\) and \(1-E\) gives

\JSdisplay{\begin{aligned}[c]
\tau(B)
&\le\tau(bE)+p\tau(1-E)\\
&=\tau\bigl(\min(b,p)\bigr)=m_+(p).
\end{aligned}}
In the last step \(b\) has density one on \((0,R]\) and an atom of mass \(1/2\) at zero. By faithfulness of the trace equality forces \((b-B)^{1/2}E=0\) and \((p1-B)^{1/2}(1-E)=0\). Thus

\JSdisplay{\begin{aligned}[c]
v^*v&=\min(b,p),\\
w^*w&=(b-p)_+ .
\end{aligned}}
This would give \(q=R-p\). For \(w\) the same calculation at \(p+q>R\) gives the strict lower bound

\JSdisplay{\tau(v^*v)>\tau(b)-m_+(q)=m_-(q).}
On the critical line the weak bounds hold. At the upper trace bound the same compression on the left also gives \(vv^*=\min(a,p)\) and \(ww^*=(a-p)_+\). At the lower trace bound the interchanged formulas hold.

\runinheading{Exclusion of both endpoints for the embeddings from Section~\hyperlink{j32}{4.3}.} At the upper trace bound each \(0\ne g\in C_c((0,p))\) gives an element \(z=v g(b)\ne0\), since \(z^*z=b\left\lvert g(b)\right\rvert ^2\ne0\). By functional calculus \(\min(a,p)v=v\min(b,p)\) implies \(z=g(a)v\), hence

\JSdisplay{az=zb,\qquad hz+zh=0 .}
contradicting \hyperlink{r32x1}{Theorem~4.14}. At the lower trace bound use \(w\) and \(0\ne g\in C_c((0,q))\). Thus for these embeddings even a possible critical two-factor decomposition must have trace share strictly between the two bounds.

\hypertarget{j177}{}
\topic{Preserving both product sums while controlling the individual products}
\begin{lemma}\leavevmode\label{r177x0}\hypertarget{r177x0}{}\ignorespaces
Let \(\Lambda\) be a compact metric space and let \((z,s)\mapsto F_z(s)\) be continuous on \(\Lambda\times[0,R]\) with \(0\le F_z(s)\le s\). For every \(\varepsilon>0\) there exist norm-continuous \(v_z,w_z\in\overline{aAb}\) satisfying both product equations from Section~\hyperlink{j175}{7.1} and simultaneously

\JSdisplay{\begin{aligned}[c]
\left\lVert v_z^*v_z-F_z(b)\right\rVert &<\varepsilon,\\
\left\lVert v_zv_z^*-F_z(a)\right\rVert &<\varepsilon .
\end{aligned}}
For \(w_z\) the same bounds hold with \(s-F_z(s)\). In particular both squared norms are determined uniformly to within \(\varepsilon\) by \(\max_s F_z(s)\) and \(\max_s(s-F_z(s))\), since \(a,b\) have spectrum \([0,R]\).
\end{lemma}

\begin{proof}
 Before the scalar rotation in Section~\hyperlink{j150}{6.5} we obtain \(u_n,d_n\in\overline{aAb}\) with \(\left\lVert d_n\right\rVert \to0\) and

\JSdisplay{\begin{aligned}[c]
u_n^*u_n+d_n^*d_n&=b,\\
u_nu_n^*+d_nd_n^*&=a.
\end{aligned}}
Choose \(0<\rho<R\). For \(0\le s\le2R\) put \(l(s)=\min(R,\max(s,\rho))\) and

\JSdisplay{\begin{aligned}[c]
r_z(s)&=F_z(l(s))/l(s),\\
e_z(s)&=2r_z(s)-1\\
 &\quad+2\mathrm i\sqrt{r_z(s)(1-r_z(s))}.
\end{aligned}}
Then \(\left\lvert e_z\right\rvert =1\). The functions \(s r_z(s)\) and \(F_z(s)\) agree on \([\rho,R]\) and differ by at most \(\rho\) below \(\rho\).

Write \(x=(u_n+d_n)/\sqrt2\) and \(y=(u_n-d_n)/\sqrt2\). This first rotation preserves both sums. Set

\JSdisplay{\begin{aligned}[c]
y_z&=y\,e_z(2y^*y),\\
v_z&=(x+y_z)/\sqrt2,\\
w_z&=(x-y_z)/\sqrt2 .
\end{aligned}}
The spectral function is unitary and commutes with \(y^*y\). Hence \(y_z^*y_z=y^*y\) and \(y_z y_z^*=yy^*\). The second rotation also preserves both sums. For the directed corner use \(y_z=e_z(2yy^*)y\) as well, first for polynomials and then by approximation.

For fixed \(\rho\) the functions \(e_z\) form a compact family of continuous functions on \([0,2R]\). Norm convergence \(2y^*y\to b\) and \(2yy^*\to a\) gives uniform convergence of the corresponding function values by a finite net and continuous functional calculus. With \(k_z=(1+e_z)/2\) this gives the two approximations

\JSdisplay{\begin{aligned}[c]
v_z-u_n k_z(b)&\longrightarrow0,\\
v_z-k_z(a)u_n&\longrightarrow0 .
\end{aligned}}
By \(u_n^*u_n\to b\), \(u_nu_n^*\to a\), and \(\left\lvert k_z\right\rvert ^2=r_z\) the two products approximate \(b r_z(b)\) and \(a r_z(a)\) uniformly. Choosing \(\rho<\varepsilon/2\) and then large \(n\) proves the lemma. Continuity in \(z\) holds for this one choice of \(n\).
\end{proof}

\hypertarget{j178}{}
\topic{Attaining two maxima and one integral simultaneously}
\begin{proof}[Proof of \hyperlink{r175x2}{Theorem~H}]
 On \([0,R]\) let \(L_y(s)=(s-y)_+\) and \(U_x(s)=\min(s,x)\). Choose a small closed rectangle \(K\) about \((p,q)\) lying entirely in the region \(0<x,y<R\), \(x+y>R\). Then \(L_y\le U_x\). After shrinking \(K\) we have everywhere, with fixed positive margin,

\JSdisplay{\int_0^R L_y(s)\,ds<m<\int_0^R U_x(s)\,ds .}
Choose two disjoint short intervals between \(\max_{K}\max(x,y)\) and \(R\). Let \(\chi_1,\chi_2\) be continuous functions with values between zero and one, compactly supported in these intervals and attaining one. For \(0\le z\le1\) put

\JSdisplay{\begin{aligned}[c]
B&=(1-z)L_y+zU_x,\\
F&=(1-\chi_1-\chi_2)B\\
 &\quad+\chi_1 U_x+\chi_2 L_y .
\end{aligned}}
We have \(L_y\le F\le U_x\). Where \(\chi_1=1\), the function \(F\) equals \(x\). Where \(\chi_2=1\), the function \(s-F(s)\) equals \(y\). For sufficiently short intervals the integrals on the two \(z\) faces remain uniformly separated,

\JSdisplay{\begin{aligned}[c]
\int_0^R F_{x,y,0}(s)\,ds&<m,\\
\int_0^R F_{x,y,1}(s)\,ds&>m .
\end{aligned}}
since on each face the integral of the relevant endpoint profile changes by at most \(R\) times the length of the corresponding interval. For the trace we have \(\tau(F(b))=\int_0^R F(s)\,ds\) by \(F(0)=0\).

Apply \hyperlink{r177x0}{Lemma~7.1} to this three-parameter family. For sufficiently small tolerance the continuous functions

\JSdisplay{\begin{aligned}[c]
\left\lVert v_{x,y,z}\right\rVert ^2-p,\qquad
\left\lVert w_{x,y,z}\right\rVert ^2-q,\\
\tau(v_{x,y,z}^*v_{x,y,z})-m
\end{aligned}}
have opposite strict signs on their respective pairs of opposing faces. The Poincaré–Miranda theorem on the box gives a common zero \cite[Theorem~1.1]{lopez-galvan}, attaining the three prescribed values with both product equations exact.
\end{proof}

\hypertarget{j179}{}
\topic{Approaching the critical line with a prescribed spectral split}
Fix \(0<t<R\), put \(q_0=R-t\), and let \(F\) be continuous with \(L_{q_0}\le F\le U_t\). Then \(F(R)=t\). Let \(\delta_n\downarrow0\) satisfy \(0<\delta_n<t\). For the fixed \(h\) and each \(n\) there exists an exact pair \(v_n,w_n\in\overline{aAb}\) with

\JSdisplay{\begin{aligned}[c]
\left\lVert v_n\right\rVert ^2&=t,\qquad\left\lVert w_n\right\rVert ^2=q_0+\delta_n,\\
v_n^*v_n&\longrightarrow F(b),\\
v_n v_n^*&\longrightarrow F(a)
\end{aligned}}
where both limits are in operator norm. The products of \(w_n\) converge to \(b-F(b)\) and \(a-F(a)\). If also

\JSdisplay{m_-(q_0)<m=\int_0^R F(s)\,ds<m_+(t),}
one can require \(\tau(v_n^*v_n)=m\) \textbf{exactly for every \(n\)}.

\begin{proof}
 About \((t,q_0+\delta_n)\) choose a rectangle of radius \(d_n<\delta_n/3\) entirely in the open region of Section~\hyperlink{j175}{7.1}. For the two norm conditions, truncate \(F\) pointwise to the interval \([L_y,U_x]\) and insert the two cutoffs \(\chi_1,\chi_2\) of Section~\hyperlink{j178}{7.1} near \(R\). Truncation changes \(F\) by at most \(\delta_n+d_n\). On the supports approaching \(R\) the functions \(L_y,U_x,F\) converge uniformly to \(t\). Thus all the resulting profiles converge uniformly to \(F\). Applying \hyperlink{r177x0}{Lemma~7.1} with error less than \(d_n/2\) and the two-dimensional Poincaré–Miranda theorem attains both norms.

For the third prescribed value choose \(\gamma_n\downarrow0\) with \(\delta_n/\gamma_n\to0\). For \(-1\le z\le0\) use as initial profile the convex combination of \(F\) and \(L_{q_0}\) with weight \(\gamma_n \left\lvert z\right\rvert\) on the second term. For \(0\le z\le1\) take \(U_t\) accordingly. Here we may choose \(\gamma_n<1\). Before truncation the integrals on the endpoint faces are

\JSdisplay{\begin{aligned}[c]
m-\gamma_n\bigl(m-m_-(q_0)\bigr),\\
m+\gamma_n\bigl(m_+(t)-m\bigr).
\end{aligned}}
Subsequent truncation changes the integral by at most \(R(\delta_n+d_n)\). Choose the combined length of the two cutoffs to be \(o(\gamma_n)\). The strict signs are then preserved for all large \(n\). The profiles still converge uniformly to \(F\). Applying \hyperlink{r177x0}{Lemma~7.1} with smaller tolerance and using the three pairs of faces from Section~\hyperlink{j178}{7.1} gives the required factors. For the finitely many earlier \(n\) we have \hyperlink{r175x2}{Theorem~H} since \(m_-(q_0+\delta_n)<m_-(q_0)<m\).
\end{proof}

\runinheading{Equal trace shares for a nonlinear split.} With \(x=s/R\) set

\JSdisplay{F(s)=R\left(\frac{x}{2}+\frac{x(1-x)(2x-1)}4\right).}
Both \(F\) and \(s-F(s)\) are strictly increasing since \(1/4\le F'(s)\le5/8\). Both end at \(R/2\), and \(\int_0^R F(s)\,ds=R^2/4=1/16\). Thus the example from Section~\hyperlink{j175}{7.1} holds along every sequence \(\delta_n\downarrow0\) with precisely these four product limits.

\subsection{Strictly increasing profiles and forced spectral transport}
\hypertarget{j180}{}
\topic{When the limit products already give a single factor}
\begin{theorem}\leavevmode\label{r180x0}\hypertarget{r180x0}{}\ignorespaces
Let \(F\) be as in Section~\hyperlink{j179}{7.1} and strictly increasing. There exists \(v\in\overline{aAb}\) with \(v^*v=F(b)\) and \(vv^*=F(a)\) if and only if there exists \(u\in\overline{aAb}\) with \(u^*u=b\) and \(uu^*=a\). A norm-convergent subsequence of the first factors from Section~\hyperlink{j179}{7.1} would already give such an \(u\).
\end{theorem}

In the bidual write \(v=V F(b)^{1/2}\). By \(F(0)=0\) and \(F(s)>0\) for \(s>0\), the element \(F(b)\) has the same support as \(b\). Polar decomposition and the inverse of \(F\) on its range give \(V b V^*=a\) and \(V^*V=s(b)\). Set \(u=Vb^{1/2}\). For continuous cutoffs \(e_\eta\) with values in the unit interval, zero up to \(\eta/2\) and one from \(\eta\) onward, we have in norm

\JSdisplay{u=\lim_{\eta\downarrow0}
      v\,e_\eta(b)\sqrt{b/F(b)} .}
Extend the product of the two scalar functions on the right by zero below \(\eta/2\). The error is at most \(\sqrt\eta\). This gives membership in the corner and both products. Conversely, the polar factor \(V\) of such an \(u\) gives the factors \(V F(b)^{1/2}\) and \(V(b-F(b))^{1/2}\). The same cutoff at zero puts them in the corner, and they realize all four profiles exactly.

\runinheading{Consequence for the embeddings in Section~\hyperlink{j32}{4.3}.} If \(F\) and \(s-F(s)\) are strictly increasing, both factors in every sequence from Section~\hyperlink{j179}{7.1} for these embeddings converge weakly to zero in \(L^2(A,\tau)\). For \(m=\int_0^R F(s)\,ds\) their Hilbert space norms tend to \(\sqrt m\) and \(\sqrt{1/8-m}\). In the example both norms equal \(1/4\) at every term. Neither sequence of factors has a subsequence converging in \(2\)-norm.

Indeed, \((v_n v_n^*)v_n=v_n(v_n^*v_n)\) and the product limits give

\JSdisplay{F(a)v_n-v_n F(b)\longrightarrow0 .}
Approximating the continuous inverse function by polynomials gives \(av_n-v_n b\to0\) in operator norm. This expression equals \(hv_n+v_n h\) by membership in the directed corner. For \(w_n\) use the inverse of \(s-F(s)\). On the set of embeddings from Section~\hyperlink{j32}{4.3} the self-adjoint operator \(L_h+R_h\) on \(L^2(A,\tau)\) has zero kernel and hence dense range. Testing against this range and using the uniform norm bounds of the factors gives weak convergence to zero. The positive limits of the Hilbert space norms rule out strong convergence. For any fixed \(\iota_0\) the equivalence in the first paragraph holds independently of this additional property.

\hypertarget{j181}{}
\topic{A single prescribed spectral profile forces the other side}
\begin{theorem}\leavevmode\label{r181x0}\hypertarget{r181x0}{}\ignorespaces
Let \(v,w\) be any two directed factors satisfying both product equations exactly for the fixed \(h\). Write \(B=v^*v\) and \(C=vv^*\). For each continuous nondecreasing function \(0\le F(s)\le s\) on \([0,R]\) we have

\JSdisplay{B=F(b)\quad\Longleftrightarrow\quad C=F(a).}
If \(F\) is strictly increasing, prescribing \(v^*v\) alone would already give the single directed factor from Section~\hyperlink{j180}{7.2}. For the embeddings of Section~\hyperlink{j32}{4.3} such a split is excluded for an exact pair. This applies in particular to the proportional split \(F(s)=ts/R\).
\end{theorem}

\begin{proof}
 The pairs \(a,b\) and \(C,B\) have equal trace distributions, as do \(a-C=ww^*\) and \(b-B=w^*w\). For pairs of positive products this follows by cyclicity, first for all powers and then for continuous functions. The second moments give

\JSdisplay{\tau(aC)=\tau(bB).}
If \(B=F(b)\), then \(C\) has the same distribution as \(F(a)\) and \(\tau(aC)=\tau(aF(a))\). For \(0<y<F(R)\) put in the tracial representation

\JSdisplay{\begin{aligned}[c]
r&=\max\{s:F(s)\le y\},\\
P&=1_{(y,\infty)}(C),\\
Q&=1_{(y,\infty)}(F(a))=1_{(r,\infty)}(a).
\end{aligned}}
We have \(\tau(P)=\tau(Q)\). Decomposing \(a-r1\) into its sign parts gives

\JSdisplay{\begin{aligned}[c]
\tau(a(Q-P))
 &=\tau\bigl((a-r)_+(1-P)\bigr)\\
 &\quad+\tau\bigl((r-a)_+P\bigr)\ge0 .
\end{aligned}}
The integral of the left-hand side over \(y\) is \(\tau(aF(a))-\tau(aC)=0\). Thus the first positive trace term vanishes for almost every \(y\). This gives \(Q\le P\) and hence \(Q=P\) by equality of the traces. Integrating the spectral cuts gives \(C=F(a)\). For \(F(R)=0\) this follows already from faithfulness of the trace. Interchanging the two sides proves the converse.
\end{proof}

\runinheading{Quantitative form.} If the slopes of all secants of \(F\) lie between \(l\) and \(L\), with \(0<l\le L\), put \(e_a=\left\lVert C-F(a)\right\rVert _{2,\tau}\) and \(e_b=\left\lVert B-F(b)\right\rVert _{2,\tau}\). Then every exact pair satisfies

\JSdisplay{\sqrt{l/L}\,e_b\ \le\ e_a\ \le\ \sqrt{L/l}\,e_b .}
In particular for \(F(s)=\alpha s\), \(0<\alpha<1\), the deviations on the two sides have exactly the same \(2\)-norm.

Extend \(F\) affinely outside \([0,R]\) with slope \(l\). Let \(J\) be the primitive of \(F^{-1}\) with \(J(0)=0\). For real \(x,y\) put

\JSdisplay{\begin{aligned}[c]
D(x,y)&=J(y)-J(F(x))\\
 &\quad-x(y-F(x)).
\end{aligned}}
Integrating \(F^{-1}(u)-F^{-1}(F(x))\) between \(F(x)\) and \(y\) gives

\JSdisplay{\begin{aligned}[c]
&\frac{(y-F(x))^2}{2L}\le D(x,y)\\
&\quad{}\le\frac{(y-F(x))^2}{2l}.
\end{aligned}}
Integrate against the joint spectral measure of left multiplication by \(a\) and right multiplication by \(C\) at the vector \(1\) in \(L^2(A,\tau)\). The numerator integrates to \(e_a^2\). The integral of \(D\) is the same for \((a,C)\) and \((b,B)\) because the marginals and the mixed moments \(\tau(aC),\tau(bB)\) agree. The two estimates for this same integral give the conclusion.

\subsection{Two moments, relative interior points, and boundary values}
\hypertarget{j184}{}
\topic{The region of possible trace moments}
Now let \(0<p,q<R\) and \(p+q\ge R\). On \([0,R]\) set

\JSdisplay{\begin{gathered}[c]
L(s)=(s-q)_+,\\
U(s)=\min(s,p).
\end{gathered}}
For finitely many real bounded Borel functions \(g_1,\ldots,g_d\) write \(g=(g_1,\ldots,g_d)\) and

\JSdisplay{\begin{aligned}[c]
T(F)&=\int_0^R g(s)F(s)\,ds,\\
K&=\{T(F):L\le F\le U\}.
\end{aligned}}
In the definition of \(K\), the function \(F\) is measurable. The prescribed values are \(c_i=\tau(g_i(b)v^*v)\). Every pair satisfying the right product equation and norm bounds \(p,q\) satisfies \(c\in K\) since the measure in Section~\hyperlink{j183}{7.3} now has a density between \(L\) and \(U\). This follows by taking traces on each spectral cut in \(0\le B\le b\), \(B\le p1\), and \(b-B\le q1\).

\begin{theorem}\leavevmode\label{r184x5}\hypertarget{r184x5}{}\ignorespaces
Each point of the relative interior of \(K\) is realized exactly with \(\left\lVert v\right\rVert ^2=p\), \(\left\lVert w\right\rVert ^2=q\), and all prescribed \(c_i\).

\textbullet\enspace For \(p+q>R\) both product equations for the fixed \(h\) hold in \(A\).

\textbullet\enspace For \(p+q=R\) both product equations for the fixed \(h\) hold in \(M\).

\textbullet\enspace For \(p+q=R\) both equations of Section~\hyperlink{j182}{7.3} hold in \(A\) with arbitrarily small upper remainder. A common remainder suffices on any prescribed compact subset of the relative interior.

Given a specific continuous \(F\) with \(L\le F\le U\) and \(T(F)=c\), in the critical case we can simultaneously require \(v^*v\) and \(vv^*\) to be arbitrarily close in operator norm to \(F(b)\) and \(F(a)\).
\end{theorem}

\runinheading{Finite-dimensional reduction.} The set \(K\) is compact and convex. In \(F=L+(U-L)z\) the function \(0\le z\le1\) ranges over a weak-* compact subset of \(L^\infty(0,R)\). Continuous profiles give a dense subset of the moment values by approximating \(z\) in \(L^1\) and truncating to \([0,1]\). Delete almost everywhere linear dependencies among the functions \(g_i\). Since \(U-L>0\) on \((0,R)\), the resulting set has nonempty interior. Indeed, each nontrivial linear combination of coordinates has positive range of variation on \(K\).

Place a small cube \(c+[-d_0,d_0]^d\) about an interior point \(c\) in \(K\). Approximate each vertex by the moment vector of a continuous profile with coordinate error less than \(d_0/4\). Multilinear interpolation gives a compact continuous family of profiles whose moment map has strictly opposite signs relative to \(c\) on opposite faces. By Poincaré–Miranda \cite[Theorem~1.1]{lopez-galvan} any sufficiently accurate continuous realization of this family attains \(c\). The same family works on a neighborhood of \(c\), and a finite cover handles compact subsets. For a prescribed \(F\) first mix all profiles with \(F\), giving the variable family an arbitrarily small positive weight. The face margins are multiplied by this weight and remain positive.

\runinheading{The case \(p+q>R\).} Add to the cube two parameters \((x,y)\) ranging over a small rectangle about \((p,q)\) with \(x+y>R\). Truncate each profile pointwise to \([(s-y)_+,\min(s,x)]\). The resulting uniform change in moments can be arbitrarily small. As in Section~\hyperlink{j178}{7.1} apply two continuous cutoffs on disjoint short intervals above all \(x,y\) so that the profile equals \(x\) and \(s-y\) respectively at one point of each. Boundedness of \(g_i\) makes the change in moments arbitrarily small. The two scalar maxima now equal \(x,y\) exactly. By \hyperlink{r177x0}{Lemma~7.1} both product sums are preserved in \(A\). With sufficiently small tolerance all \(d+2\) face conditions persist, including those for the two prescribed norms. A common zero proves the first assertion.

\hypertarget{j185}{}
\topic{Exact realization on the critical line in the tracial factor}
To prove the remaining two assertions let \(p+q=R\), \(\alpha=p/R\), and \(\beta=q/R\). Normalize the spectral variable to \([0,1]\) in the construction. Every critical profile \(f(s)=F(Rs)/R\) satisfies

\JSdisplay{(s-\beta)_+\le f(s)\le\min(s,\alpha).}
The following constructions approximate every compact continuously parametrized family \(f_z\) uniformly while keeping both norms exact. First replace \(f_z\) by \((1-\lambda)f_z+\lambda\alpha s\) with small \(0<\lambda<1\). The resulting profile \(j_z\) satisfies

\JSdisplay{\begin{aligned}[c]
\alpha-j_z(s)&\ge\lambda\alpha(1-s),\\
\beta-s+j_z(s)&\ge\lambda\beta(1-s).
\end{aligned}}
\runinheading{Splitting the spectral cuts.} As in Section~\hyperlink{j125}{6.3} partition \((0,1)\), up to trace-zero endpoints, into intervals \(I\) with \(0<l<u<1\). Write \(\Delta=u-l\) and choose \(s_I\in(l,u)\). In the negative spectral cut of the interval, Section~\hyperlink{j125}{6.3} gives a positive operator \(G\), an element \(D\), and a partial isometry \(J\) from the positive cut onto the negative one. There, with \(W=b/R\) restricted to the cut and \(P=J(a/R)J^*\), we have

\JSdisplay{\begin{aligned}[c]
G^2+D^*D&=W,\\
G^2+DD^*&=P,\\
\left\lVert D\right\rVert ^2&\le C\Delta .
\end{aligned}}
The constant \(C\) is independent of the interval. Put \(\gamma=j_z(s_I)/s_I\) and \(0\le\gamma\le1\) and rotate by

\JSdisplay{\begin{aligned}[c]
x&=\sqrt\gamma\,G+\sqrt{1-\gamma}\,D,\\
y&=\sqrt{1-\gamma}\,G-\sqrt\gamma\,D .
\end{aligned}}
Both sums remain exact. The squared first norm is at most \(\gamma u+2\sqrt{C\Delta}+C\Delta\), and \(\gamma u\le j_z(s_I)+\Delta\). For the second norm the same holds with \(1-\gamma\) and \(s_I-j_z(s_I)\). With \(\mu=\lambda\min(\alpha,\beta)\) require on every interval

\JSdisplay{\begin{aligned}[c]
\Delta+2\sqrt{C\Delta}+C\Delta
  &<\mu(1-u),\\
C\Delta&<l .
\end{aligned}}
A finite subdivision of each compact subinterval of \((0,1)\) suffices. Both norm bounds \(\sqrt\alpha,\sqrt\beta\) now hold. On the cut, \(x^*x,xx^*\) differ from the scalar \(j_z(s_I)\) by at most \(\Delta+2\sqrt{C\Delta}+2C\Delta\). Uniform continuity of the family and an arbitrarily fine global mesh give the required approximation to the functions of \(b/R\) and \(a/R\).

Sum \(J^*x,J^*y\) strongly over the orthogonal initial and final spaces and rescale by \(\sqrt R\). The exact right equation and \(p+q=R\) give both norm equalities. The factor pairs are norm-continuous in \(z\). Above each fixed \(s>0\) the coefficients \(\gamma\) are uniformly continuous in \(z\). On low cuts the right product sum already bounds the individual factor norms by \(\sqrt u\) before rescaling. Continuity therefore holds over all cuts together. The face argument of Section~\hyperlink{j184}{7.3} gives the exact moments for the original \(h\) in the tracial factor.

\hypertarget{j186}{}
\topic{Both critical norms, exact moments, and a single remainder in the algebra}
Take the profile family from Section~\hyperlink{j184}{7.3} and prescribe tolerances for the profiles, the remainder norm, and its support trace. As in Section~\hyperlink{j169}{8.3} choose, with sufficiently small \(r>0\),

\JSdisplay{J=R(1-r,1-r/3),\qquad \ell=1-r .}
The construction in Section~\hyperlink{j171}{8.3} gives in the module \(W=b/R\), \(P=V(a/R)V^*\), and \(E=1_{(0,e_2]}(W)\) with \(\ell<e_2<1\). On \(E\) the two factors obtained so far are given by the scalar rotation

\JSdisplay{\begin{aligned}[c]
x_0&=\sqrt\alpha\,G+\sqrt\beta\,D,\\
y_0&=\sqrt\beta\,G-\sqrt\alpha\,D,\\
G&=(W-D^*D)^{1/2},\qquad D=EDE .
\end{aligned}}
For fixed \(r\) the quantities \(\left\lVert D\right\rVert\) and \(\left\lVert P-W\right\rVert\) can be arbitrarily small. On \(1-E\) the upper factors from Section~\hyperlink{j171}{8.3} act. Both factors reduce \(E\) before transport back.

\runinheading{Replacement on \(E\).} On \([1-2r,\ell]\) interpolate continuously from the profile \(j_z\) of Section~\hyperlink{j185}{7.3} to the line \(\alpha s\) and keep this line from \(\ell\) onward. Denote the result by \(k_z\). On the modified region the error is at most \(2r\) since every admissible profile lies between \(\alpha-(1-s)\) and \(\alpha\). The two margins from Section~\hyperlink{j185}{7.3} also hold for \(k_z\).

Apply the two rotations of Section~\hyperlink{j177}{7.1} to the full pair \((G,D)\) and the profile \(k_z\). Explicitly put \(X=(G+D)/\sqrt2\), \(Y=(G-D)/\sqrt2\), and

\JSdisplay{\begin{aligned}[c]
Y_z&=Y e_z(2Y^*Y),\\
u_z&=(X+Y_z)/\sqrt2,\\
w_z'&=(X-Y_z)/\sqrt2 .
\end{aligned}}
The phase \(e_z\) is obtained as in Section~\hyperlink{j177}{7.1} from \(k_z(s)/s\) using a continuous cutoff near zero and a constant extension above one. Both product sums on the entire module remain those of \((G,D)\). For small \(\left\lVert D\right\rVert\) the two products of \(u_z\) are uniformly close to \(k_z(W)\) and those of \(w_z'\) are close to \(W-k_z(W)\). Here \(G\) is close in norm to \(W^{1/2}\), and the cutoff near zero allows arbitrary accuracy.

On \(1-E\) we have \(D=0\) and \(e_z(W)\) has constant value \(e_\alpha=2\alpha-1+2\mathrm i\sqrt{\alpha\beta}\). There \(u_z,w_z'\) are the multiples \((1+e_\alpha)/2\) and \((1-e_\alpha)/2\) respectively of \(W^{1/2}\). Multiply each factor by a fixed scalar phase so that its coefficient there is as given by \(\sqrt\alpha,\sqrt\beta\). Then \(u_z-x_0,w_z'-y_0\) are compact module operators supported on both sides in \(E\). Add these two differences to the factors from Section~\hyperlink{j171}{8.3}. This gives the new pair on \(E\) and leaves the upper factors on \(1-E\). Both product sums agree exactly with their values before replacement.

Choose the lower product approximation more accurate than \(\lambda\min(\alpha,\beta)(1-e_2)/2\). Both critical norm bounds then hold also on \(E\) and already hold above. The right sum \(W\) again forces equality. On \(1-E\) the initial products are \(Y_\beta,X_\beta\) from Section~\hyperlink{j171}{8.3}. The two positive differences from \(\alpha,\beta\) there sum to \(1-W\) and thus individually have norm at most \(1-e_2\). The same bounds hold for the final products after the separate upper unitary conjugations.

The upper modification of the second factor in Section~\hyperlink{j172}{8.3} and the final common left multiplication can be kept fixed for all \(z\). The first is supported above \(E\), and the second conjugates the same preceding final sum for all \(z\). Thus transport back gives the same \(H\) for the entire family. When comparing the individual final products with \(F_z(a)\) use \(\left\lVert P-W\right\rVert \to0\) in choosing the lower data. The common final unitary equals the identity outside the \(a\)-interval \(J\). There \(\left\lvert F_z(s)-p\right\rvert \le Rr\), so its conjugation changes \(F_z(a)\) by at most \(2Rr\). First choosing small \(\lambda,r\) and then a sufficiently accurate lower replacement gives the desired profile accuracy. The face conditions from Section~\hyperlink{j184}{7.3} now attain the moments at both critical norms.

In particular, we can choose \(H=\Gamma(d)\) with \(d\in\operatorname{her}(\left\lvert H\right\rvert )\) and arbitrarily small \(\left\lVert d\right\rVert ^2\). As in Section~\hyperlink{j169}{8.3} one can make \(d_\tau(\left\lvert H\right\rvert )\) smaller than any prescribed positive fraction of \(\tau(1_J(a))\). Finitely many prescribed analytic trace tests for \(h-H\) are preserved as well since the lower replacement preserves the final sum exactly.

\hypertarget{j187}{}
\topic{Two explicit bounds for an arbitrary norm split}
In Section~\hyperlink{j184}{7.3} choose the two functions \(1,s\). Put \(D(s)=U(s)-L(s)\), \(m_L=\int_0^R L(s)\,ds\), \(m_U=\int_0^R U(s)\,ds\), and \(m_L<m<m_U\). There are unique points \(c_-,c_+\in(0,R)\) with

\JSdisplay{\begin{aligned}[c]
\int_0^{c_-}D(s)\,ds&=m-m_L,\\
\int_{c_+}^R D(s)\,ds&=m-m_L .
\end{aligned}}
The smallest and largest possible second moments for scalar profiles with integral \(m\) are

\JSdisplay{\begin{aligned}[c]
n_L&=\int_0^R sL(s)\,ds,\\
n_{\min}(m)&=n_L+\int_0^{c_-}sD(s)\,ds,\\
n_{\max}(m)&=n_L+\int_{c_+}^R sD(s)\,ds .
\end{aligned}}
The maximizing profile is \(L+D1_{(c_+,R]}\) and the minimizing profile is \(L+D1_{(0,c_-)}\). For the maximum, multiply the difference between the maximizing profile and any other by \(s-c_+\). The product is nonnegative, and the unweighted integrals coincide. Equality determines the profile almost everywhere. For the minimum use \(c_--s\). All strict intermediate values are interior points of the two-dimensional region at this \(m\) since both bounding curves are continuous by the integral formulas.

\runinheading{Consequence for \(A\).} The exact right product sum alone excludes both moment bounds for \(m_L<m<m_U\) in \(A\). Indeed, equality also forces the actual initial product \(B=F(b)\). On each part where \(F(s)\) equals \(0,s,p\) or \(s-q\) this follows by faithfulness of the trace applied to the corresponding positive difference \(B,b-B,p1-B\) or \(q1-b+B\). For the maximizing profile \(F\) jumps at \(c_+\) from \(L(c_+)\) to \(U(c_+)>L(c_+)\). Both branches are nondecreasing. Thus the spectrum of \(B\) has a genuine gap there with spectrum on both sides. For the minimizing profile \(s-F(s)\) has such a gap, and one takes \(w^*w\). Both contradict projectionlessness. For \(p+q>R\) in the original \(A\), the entire open interval \((n_{\min}(m),n_{\max}(m))\) is therefore precisely the attainable interval with \textbf{both product equations exact}.

For \(p=q=R/2\) and \(m=t^2\), symmetry gives \(c_-=c_+=t\). The maximizing products require \(B=t1_{(t,R]}(b)\) and the minimizing products require the same for \(w\). This gives the values in Section~\hyperlink{j182}{7.3} and the realization there of all interior values.

\hypertarget{j188}{}
\topic{When the tracial factor attains the bounds}
\runinheading{The first trace share.} For every \(0<p<R\), \(q=R-p\), all \(m_-(q)<m<m_+(p)\) are attained in \(M\) with both product equations exact and both norms critical. The bounds in Section~\hyperlink{j175}{7.1} are also attainable if and only if there exists \(u\in s(a)M s(b)\) with \(u^*u=b\) and \(uu^*=a\).

At the upper bound Section~\hyperlink{j176}{7.1} forces the profile \(\min(s,p)\) on both sides and \((s-p)_+\) for \(w\). The polar factor of \(v\) identifies the cuts \(0<b<p\) and \(0<a<p\) and intertwines \(b,a\) there. On the cuts \(b>p\) and \(a>p\) the polar factor of \(w\) does so. There is no trace mass at \(p\). Summing the two restricted partial isometries and multiplying on the right by \(b^{1/2}\) gives \(u\). For the lower bound interchange the factors. Conversely, the polar factor of \(u\) transports arbitrary complementary profiles, including the two extremal ones. For the embeddings from Section~\hyperlink{j32}{4.3} there is no nontrivial intertwining vector, excluding both bounds.

\runinheading{The second moment for an equal split.} Write \(E_a=1_{(t,R]}(a)\), \(E_b=1_{(t,R]}(b)\), and

\JSdisplay{K_a=a-tE_a,\qquad K_b=b-tE_b .}
At \(m=1/16\) the bounds \(7/384\) and \(9/384\) in \(M\) are either both attainable or both excluded. They are attainable if and only if there exists \(w\in s(a)M s(b)\) with \(w^*w=K_b\) and \(ww^*=K_a\).

Indeed, at the upper extremum \(v^*v=tE_b\). For each exact pair the second moments give \(\tau(avv^*)=\tau(bv^*v)\) (Section~\hyperlink{j181}{7.2}). The calculation from Section~\hyperlink{j183}{7.3} on the left therefore gives \(vv^*=tE_a\). The remaining products are \(K_b,K_a\). Conversely, \(E_a,E_b\) have the same finite trace and are equivalent in the factor. A partial isometry between them multiplied by \(\sqrt t\) gives \(v\). Interchanging gives the other extremum.

For the embeddings from Section~\hyperlink{j32}{4.3} this second criterion also fails. Such a factor \(w\) satisfies \(K_aw=wK_b\). Decompose \(w\) into four blocks at the high and remaining positive supports on both sides. For each block \(z\),

\JSdisplay{hz+zh=(i-j)t z,\qquad i,j\in\{0,1\}.}
and at least one block is nonzero. By \hyperlink{r32x1}{Theorem~4.14} the numbers \(0,\pm1/4\) lie outside the point spectrum of \(L_h+R_h\) since the eigenvalues listed there are irrational. Thus for these embeddings the open interval in Section~\hyperlink{j182}{7.3} also gives the full answer in the tracial factor.

\hypertarget{j182}{}
\topic{Equal norm splitting at a fixed trace share}
Let \(A=\mathcal Z\) and \(h=\iota_0(H)\) be as in Section~\hyperlink{j12}{3.4}, and let \(a=h_+\), \(b=h_-\), \(R=1/2\), and \(t=R/2=1/4\). Denote the tracial factor by \(M=\pi_\tau(A)''\). For a factor \(v\) consider the two numbers

\JSdisplay{m=\tau(v^*v),\qquad n=\tau(bv^*v).}
\begin{theorem}\leavevmode\label{r182x2}\hypertarget{r182x2}{}\ignorespaces
Let \(m=1/16\). For every \(n\) with

\JSdisplay{\frac{7}{384}<n<\frac{9}{384}}
there exist \(v,w\in s(a)M s(b)\) in the tracial factor satisfying

\JSdisplay{\begin{aligned}[c]
a&=vv^*+ww^*,\\
b&=v^*v+w^*w,\\
\left\lVert v\right\rVert ^2&=\left\lVert w\right\rVert ^2=\tfrac14,\\
\tau(v^*v)&=\tau(w^*w)=\tfrac1{16},\\
\tau(bv^*v)&=\tau(avv^*)=n .
\end{aligned}}
In \(A\) itself one can attain the same \textbf{exact norms and the same two numbers \(m,n\)}, with the right sum exact and the left sum exact outside a single upper spectral interval. More precisely, for each \(\varepsilon,\delta>0\) there exist \(J\subset(R-\delta,R)\), \(H=1_J(a)H1_J(a)\), and \(v,w\in\overline{aAb}\) with

\JSdisplay{\begin{aligned}[c]
b&=v^*v+w^*w,\\
a-H&=vv^*+ww^*,\qquad \left\lVert H\right\rVert <\varepsilon .
\end{aligned}}
On any compact subinterval of the indicated \(n\) we may choose the same \(H\). Its other properties are given in Section~\hyperlink{j186}{7.3}.
\end{theorem}

\runinheading{Both interval endpoints are excluded in \(A\).} This already follows from the right equation and the norms. At the upper bound \(n=9/384\) both product equations remain exactly solvable for the original \(h\) if the \textbf{first} squared norm is increased to \(1/4+\delta\), with the same \(\left\lVert w\right\rVert ^2=1/4\) and any \(0<\delta<1/4\) (Section~\hyperlink{j190}{7.3}). In \(M\) equivalence of two explicit positive operators determines attainment at both endpoints (Section~\hyperlink{j188}{7.3}).

\hypertarget{j183}{}
\topic{Why a projection occurs at either endpoint}
Put \(B=v^*v\), so \(0\le B\le b\), \(B\le t1\), and \(b-B\le t1\). Let \(E=1_{(t,R]}(b)\) in \(M\). The trace measure of \(b\) has density one on \((0,R]\). Hence

\JSdisplay{\begin{aligned}[c]
t\tau(E)&=t^2=m,\\
n_{\max}&=t\tau(bE)=\tfrac9{384}.
\end{aligned}}
Since \(\tau(tE-B)=0\), for \(\Delta=n_{\max}-n\) we have

\JSdisplay{\begin{aligned}[c]
\Delta={}&\tau\bigl((b-t)_+(t1-B)\bigr)\\
 &+\tau\bigl((t-b)_+B\bigr)\ge0 .
\end{aligned}}
Each summand is the trace of a positive operator after cyclic permutation. Equality gives \((t1-B)E=0\) and \(B1_{[0,t)}(b)=0\). At \(t\) the element \(b\) has no trace mass. Thus \(B=tE\). The counterpart follows with \(w\) from

\JSdisplay{\begin{aligned}[c]
\tau(b^2)&=\tfrac1{24},\\
n_{\min}&=\tfrac1{24}-n_{\max}=\tfrac7{384}.
\end{aligned}}
At the lower bound we would have \(w^*w=tE\). Since \(\tau(E)=1/4\), either equation in \(A\) contradicts projectionlessness.

\runinheading{How closely a factor can approach the bound.} Write \(\left\lVert X\right\rVert _2=\tau(X^*X)^{1/2}\). For each such pair,

\JSdisplay{\left\lVert B-tE\right\rVert _2^4\le4t^3\Delta .}
and in \(A\) we simultaneously have \(\left\lVert B-tE\right\rVert \ge t/2=1/8\). Indeed, \(0,t\in\sigma(B)\) by \(B\le b\) and \(\left\lVert B\right\rVert =t\). In the projectionless algebra the spectrum is an interval and therefore contains \(t/2\). Its distance from \(\sigma(tE)=\{0,t\}\) yields the norm bound in the faithful representation.

For the \(2\)-norm put \(k=\tau((1-E)B)=\tau(E(t1-B))\). On \((0,R)\) the measure \(D\mapsto\tau(1_D(b)B)\) has density \(f\) with \(0\le f\le t\) and no mass at zero. On \((0,t)\) the functions \(f(t-u)\) and \(t-f(t+u)\) each have integral \(k\). For every function \(j\) with \(0\le j\le t\) and integral \(k\) we have

\JSdisplay{\int_0^t u j(u)\,du\ge\frac{k^2}{2t}.}
by integrating \((u-k/t)(j(u)-t1_{(0,k/t)}(u))\ge0\). The two contributions to \(\Delta\) sum to \(\Delta\ge k^2/t\). From \(B^2\le tB\) we obtain \(\left\lVert B-tE\right\rVert _2^2\le2tk\). Section~\hyperlink{j189}{7.3} attains the norm distance \(1/8\) in the limit with \(\Delta\to0\).

\hypertarget{j189}{}
\topic{Norm distance on approaching the boundary}
Retain \(t=1/4\). For \(0<d<t/2\) define a continuous profile \(F_d\) equal to zero up to \(t-d\), increasing affinely on \([t-d,t+d]\), and equal to \(t\) from \(t+d\) onward. We have \(L\le F_d\le U\) and \(F_d(2t-s)=t-F_d(s)\). Direct integration gives

\JSdisplay{\begin{aligned}[c]
\int_0^R F_d(s)\,ds&=t^2,\\
\int_0^R sF_d(s)\,ds&=n_{\max}-td^2/6,\\
\left\lVert F_d(b)-tE_b\right\rVert &=t/2 .
\end{aligned}}
For the second identity the loss relative to the jump profile is \(2\int_0^d u(t/2)(1-u/d)\,du\). Each resulting moment vector lies in the interior. Apply Section~\hyperlink{j184}{7.3} with prescribed \(F_d\) and profile tolerance tending to zero. At \(d\downarrow0\) we obtain actual pairs in \(A\) with both critical norms, \(m=1/16\), exact right sum, and \(\left\lVert H_d\right\rVert \to0\). For \(B_d=v_d^*v_d\) we simultaneously have

\JSdisplay{\begin{aligned}[c]
\tau(bB_d)&\longrightarrow 9/384,\\
\left\lVert B_d-tE_b\right\rVert _2&\longrightarrow0,\\
\left\lVert B_d-tE_b\right\rVert &\longrightarrow1/8 .
\end{aligned}}
Thus the norm bound of Section~\hyperlink{j183}{7.3} is sharp in the limit. Strong approximation of the initial product at the extremal moment cannot give a norm limit factor in \(A\) here. In the tracial factor the same three limits hold with \(H_d=0\) for each \(d\).

\hypertarget{j190}{}
\phantomsection\label{ex190}
\topic{An unattained infimum for the original element}
For any fixed embedding retain \(t=1/4\), \(m=t^2=1/16\), and \(n_*=9/384\). In \(A\) consider the set \(\mathcal S\) of all \(v,w\in\overline{aAb}\) with

\JSdisplay{\begin{aligned}[c]
a&=vv^*+ww^*,\\
b&=v^*v+w^*w,\\
\left\lVert w\right\rVert ^2&=t,\qquad \tau(v^*v)=m,\\
\tau(bv^*v)&=n_* .
\end{aligned}}
\begin{theorem}\leavevmode\label{r190x2}\hypertarget{r190x2}{}\ignorespaces
The values of the first squared norm attainable below \(R\) are exactly

\JSdisplay{\{\left\lVert v\right\rVert ^2:(v,w)\in\mathcal S\}\cap[0,R)=(t,R).}
In particular, the infimum is \(1/4\) and is unattained in \(A\). At the value \(7/384\) the interchanged assertion holds. At \(9/384\) the condition \(\left\lVert v\right\rVert ^2\le t\) is impossible even with the norm of \(w\) unrestricted.
\end{theorem}

\begin{proof}
 At the upper bound the calculation in Section~\hyperlink{j183}{7.3} requires only \(B=v^*v\le t1\), \(B\le b\), and the two moments. These would give \(B=tE_b\), which after division by \(t\) would be an impossible projection.

Conversely, let \(p=t+\delta\), \(q=t\), and \(0<\delta<t\). The profile \(F_*(s)=t1_{(t,R]}(s)\) satisfies the new bounds \(L\le F_*\le U\) and has the prescribed moments. The profile \(s/2\) has the same integral and a smaller second moment. For a larger value move some mass from a compact interval \(I_1\subset(t,R)\) to an interval \(I_2\subset(t,R)\) of the same length farther to the right. On \(I_1\) we have \(t-L>0\) and on \(I_2\) we have \(U-t>0\). The transfer preserves \(m\) and strictly increases \(n\). Moreover, \(m\) lies strictly between the two scalar integral bounds. Thus \((m,n_*)\) is an interior point from Section~\hyperlink{j187}{7.3}. By \hyperlink{r184x5}{Theorem~7.4} both product equations and all four constraints are attained exactly in \(A\). The interchanged assertion follows from \(\tau(bw^*w)=1/24-n_*\) and \(\tau(w^*w)=m\).
\end{proof}

\runinheading{Every minimizing sequence.} Write \(B_j=v_j^*v_j\) and \(C_j=v_jv_j^*\) for pairs from \(\mathcal S\) with \(\left\lVert v_j\right\rVert ^2\to t\). Necessarily

\JSdisplay{\begin{aligned}[c]
\left\lVert B_j-tE_b\right\rVert _2&\longrightarrow0,\\
\left\lVert C_j-tE_a\right\rVert _2&\longrightarrow0 .
\end{aligned}}
Every ultraweak accumulation point \(B\) in \(M\) satisfies \(B\le b\), \(0\le B\le t1\), and the two exact moment equations. By Section~\hyperlink{j183}{7.3} it follows that \(B=tE_b\). This gives ultraweak convergence. From \(B_j^2\le\left\lVert v_j\right\rVert ^2 B_j\) we obtain \(\limsup_j\tau(B_j^2)\le t^3=\tau((tE_b)^2)\). Expanding the squared \(2\)-distance gives the first assertion. The same hypotheses hold on the left by \(\tau(aC_j)=\tau(bB_j)\) from Section~\hyperlink{j181}{7.2}.

In operator norm both distances are at least \(t/2\) for every \(j\) since \(\sigma(B_j)\) and \(\sigma(C_j)\) also contain \(0\) and \(\left\lVert v_j\right\rVert ^2>t\), hence \(t/2\). Thus no such sequence of first factors has a norm-convergent subsequence in \(A\).

\runinheading{The norm distance \(1/8\) is sharp also for these exact pairs.} On \(I_1,I_2\) choose two nonnegative compactly supported continuous functions of the same positive integral. To obtain \(\psi\) subtract the left function from the right. Then \(\int\psi=0\) and \(k=\int s\psi(s)\,ds>0\). In Section~\hyperlink{j189}{7.3} pass to \(d=\delta\downarrow0\) and put

\JSdisplay{\widetilde F_\delta=F_d+\frac{t d^2}{6k}\,\psi .}
For small \(\delta\) we have \(F_d=t\) on both supports. There the correction is \(O(\delta^2)\), and on \(I_2\) the available increase is exactly \(\delta\) for small \(\delta\). Thus the profile stays between \(L\) and \(U\) and has precisely the moments \((m,n_*)\).

In the proof of Section~\hyperlink{j184}{7.3} first mix the variable profiles with \(\widetilde F_\delta\) with weight so small that the supremum distance is less than \(\delta\). The faces remain strictly separated. Then choose the norm rectangle sufficiently small. Place the two norm cutoffs in arbitrarily short intervals with \(R-s<\delta\) and \(s>\max(x,y)\). There the admissible band has width \(x+y-s<3\delta\) if the rectangle is small enough. Independently of this, take the interval lengths small enough to preserve all moment signs. Applying \hyperlink{r177x0}{Lemma~7.1} and taking a common zero now gives pairs in \(\mathcal S\) with \(\left\lVert v_\delta\right\rVert ^2=t+\delta\) for which \(v_\delta^*v_\delta\) and \(v_\delta v_\delta^*\) differ in norm by \(O(\delta)\) from \(\widetilde F_\delta(b)\) and \(\widetilde F_\delta(a)\) respectively. Since \(F_d\) is at norm distance exactly \(t/2\) from the jump profiles on both sides, it follows that

\JSdisplay{\begin{aligned}[c]
\left\lVert v_\delta^*v_\delta-tE_b\right\rVert &\longrightarrow1/8,\\
\left\lVert v_\delta v_\delta^*-tE_a\right\rVert &\longrightarrow1/8 .
\end{aligned}}
Both product equations for the fixed \(h\) hold for every \(\delta\).

\subsection{Analytic tests and the distance at jumps}
\hypertarget{j191}{}
\topic{Attainable analytic trace moments}
Let \(h=\iota_0(H)\) be the fixed element from Section~\hyperlink{j12}{3.4} and let \(A=\mathcal Z\), \(M=\pi_\tau(A)''\), \(a=h_+\), \(b=h_-\), and \(R=1/2\). For \(v,w\in\overline{aAb}\) write

\JSdisplay{\begin{aligned}[c]
B&=v^*v, & C&=vv^*,\\
b&=B+w^*w, & a&=C+ww^* .
\end{aligned}}
The spectral measure of \(b\) with respect to \(\tau\) is Lebesgue measure on \((0,R]\) with an atom of mass \(1/2\) at zero. For \(0<p,q<R\) with \(p+q\ge R\) put

\JSdisplay{\begin{aligned}[c]
L(s)&=(s-q)_+,\\
U(s)&=\min(s,p),\\
D(s)&=U(s)-L(s).
\end{aligned}}
Let \(g_1,\ldots,g_d\) be real analytic on a neighborhood of \([0,R]\), with \(g=(g_1,\ldots,g_d)\). For measurable \(F\) let

\JSdisplay{\begin{aligned}[c]
T(F)&=\int_0^R g(s)F(s)\,ds,\\
K&=\{T(F):L\le F\le U\}.
\end{aligned}}
\begin{theorem}\leavevmode\label{r191x6}\hypertarget{r191x6}{}\ignorespaces
For \(p+q>R\) the relative interior of \(K\) is exactly the set of attainable moment vectors for the original \(h\),

\JSdisplay{\begin{gathered}[c]
\left(\tau(g_i(b)v^*v)\right)_{i=1}^d\in\operatorname{ri}K,\\
\left\lVert v\right\rVert ^2=p,\qquad \left\lVert w\right\rVert ^2=q .
\end{gathered}}
and every interior vector is attained with both product equations. The right equation alone excludes all other vectors. For \(p+q=R\) each boundary point with a supporting linear combination of the \(g_i\) that changes sign is likewise excluded.
\end{theorem}

\begin{proof}
 The right equation gives four positive differences,

\JSdisplay{\begin{gathered}[c]
B,\qquad b-B,\\
p1-B,\qquad q1-b+B.
\end{gathered}}
so the measure \(S\mapsto\tau(1_S(b)B)\) has on \((0,R)\) a density \(f\) with \(L\le f\le U\) and no mass at zero. Thus the moment vector belongs to \(K\). At a relative boundary point choose a supporting linear form nonconstant on \(K\). Write its weight function as \(k=\sum_i\lambda_i g_i\) with sign chosen for a maximum.

Except at the finitely many zeros of \(k\), equality of the integrals forces the profile

\JSdisplay{F_k(s)=
 \begin{cases}
 U(s) & k(s)>0,\\
 L(s) & k(s)<0 .
 \end{cases}}
It also forces \(B=F_k(b)\) in \(M\). On each region where \(F_k\) equals \(0,s,p\) or \(s-q\) the compression of the corresponding positive difference has trace zero. For the associated spectral cut \(P\) of \(b\) and the difference \(X\) we have

\JSdisplay{\begin{gathered}[c]
\tau(PXP)=0\quad\Longrightarrow\\
X^{1/2}P=0
 \quad\Longrightarrow\quad XP=0 .
\end{gathered}}
Here \(\tau\) is faithful. On the kernel of \(b\) the element \(B\) vanishes by \(B\le b\). The interior zeros of \(k\) carry no trace mass.

If \(k\) changes sign at \(c\in(0,R)\), the function \(F_k\) jumps by \(D(c)>0\). By \hyperlink{r192x0}{Theorem~7.8} we then have

\JSdisplay{\operatorname{dist}\left(F_k(b),A\right)\ \ge\ D(c)/2>0 .}
If \(k\) has fixed sign, we are left with \(F_k=U\) or \(F_k=L\). In the first case \(\left\lVert w\right\rVert ^2=R-p\), in the second \(\left\lVert v\right\rVert ^2=R-q\). For \(p+q>R\) each contradicts the prescribed norm. Realization of the full relative interior with both equations follows from \hyperlink{r184x5}{Theorem~7.4}.
\end{proof}

\hypertarget{j192}{}
\topic{Exact norm distance at a jump}
\begin{theorem}\leavevmode\label{r192x0}\hypertarget{r192x0}{}\ignorespaces
Let \(f\) be real-valued on \([0,R]\) and continuous except at finitely many interior jumps \(c_j\), with each branch extending continuously to its endpoints. At \(0\) and \(R\) take the one-sided limits. Put \(d_j=f(c_j+)-f(c_j-)\). In the tracial representation,

\JSdisplay{\begin{aligned}[c]
\operatorname{dist}\left(f(b),\mathcal Z\right)
 &=\min_{y\in C^*(1,b)}\left\lVert f(b)-y\right\rVert \\
 &=\tfrac12\max_j \left|d_j\right|.
\end{aligned}}
For continuous \(f\) the distance is zero. At interior jump points the individual function values are arbitrary.
\end{theorem}

\runinheading{Lower bound.} For \(0<c<R\) the element \(P=1_{(c,R]}(b)\) is a projection with \(\tau(P)=R-c\in(0,1)\). Every self-adjoint operator \(Z\in A\) at distance less than \(1/2\) from \(P\) would have a spectral gap at \(1/2\) and spectrum on both sides. Its upper spectral cut would be a nontrivial projection in \(\mathcal Z\), contradicting projectionlessness \cite{jiang-su}. Consequently

\JSdisplay{\operatorname{dist}(P,A)=\tfrac12 .}
The upper bound is given by \(1/2\) times the unit. For the lower bound it suffices to take real parts.

Now let \(d=f(c+)-f(c-)\ne0\). Choose \(0\le\chi\le1\) continuous, equal to one near \(c\), and supported on an interval so small that on either side \(f\) differs by at most \(\eta\) from its respective one-sided limit. The function \(\psi=(1-\chi)1_{(c,R]}\) is continuous. For \(Y=Y^*\in A\) put

\JSdisplay{\begin{aligned}[c]
 Q&=\chi(b)^{1/2},\\
 Z_Y&=\psi(b)+Q\frac{Y-f(c-)1}{d}Q\ \in A .
\end{aligned}}
Replacing \(Y\) by the operator \(f(b)\) gives distance at most \(\eta/\left|d\right|\) from \(P\). Since \(\left\lVert \chi(b)\right\rVert \le1\) we obtain

\JSdisplay{\tfrac12\le\left\lVert Z_Y-P\right\rVert 
 \le\frac{\left\lVert Y-f(b)\right\rVert +\eta}{\left|d\right|}.}
Let \(\eta\) tend to zero and choose a jump of maximal absolute size.

\runinheading{Best continuous approximation.} Choose continuous \(0\le\chi_j\le1\) with disjoint supports and \(\chi_j(c_j)=1\). Away from the jumps set

\JSdisplay{\begin{aligned}[c]
&f_0(s)\\
&\quad{}=f(s)-\tfrac12\sum_j d_j\chi_j(s)\operatorname{sgn}(s-c_j).
\end{aligned}}
The limits to the left and right of \(c_j\) now equal the same mean. The continuous extension satisfies \(\left\lVert f(b)-f_0(b)\right\rVert \le\max_j\left|d_j\right|/2\) and attains the minimum.

\subsection{Cosine tests on both sides}
\hypertarget{j193}{}
\phantomsection\label{ex193}
\topic{A sharp cosine test at two fixed moments}
Let \(t=1/4\) and \(k\ge1\) be integers and put

\JSdisplay{\begin{aligned}[c]
 g_k(s)&=\cos(2\pi k s/t)=\cos(8\pi k s),\\
 m&=\tau(B),\qquad n=\tau(bB),\\
 r_k&=\tau(g_k(b)B).
\end{aligned}}
\begin{theorem}\leavevmode\label{r193x2}\hypertarget{r193x2}{}\ignorespaces
Under the exact right product equation and \(\left\lVert v\right\rVert ^2=\left\lVert w\right\rVert ^2=t\) we always have in \(\mathcal Z\)

\JSdisplay{-\frac{1}{16\pi}<r_k<\frac{1}{16\pi}.}
Both bounds remain sharp with \(m=1/16\) and \(n=1/48\) simultaneously fixed. Each strict intermediate value is attained at these moments in the tracial factor with both equations exact. In \(\mathcal Z\) the right equation holds exactly, and in the left equation the remainder \(H\) from Section~\hyperlink{j182}{7.3} can have arbitrarily small norm and lie in an arbitrarily short upper spectral interval.

At \textbf{both endpoints}, for every \(0<\delta<t\) there are factors in \(\mathcal Z\) satisfying

\JSdisplay{\begin{gathered}[c]
a=vv^*+ww^*, \qquad  b=v^*v+w^*w,\\
\left\lVert v\right\rVert ^2=t+\delta, \qquad  \left\lVert w\right\rVert ^2=t,\\
m=\tfrac1{16}, \qquad  n=\tfrac1{48},\\
r_k=\pm\tfrac1{16\pi}.
\end{gathered}}
Thus at fixed \(\left\lVert w\right\rVert ^2=t\) the unattained infimum for \(\left\lVert v\right\rVert ^2\) is \(t\) at either endpoint.
\end{theorem}

\runinheading{Calculation.} For \(\sigma\in\{1,-1\}\) let \(F_\sigma\) be the maximizing profile for the weight \(\sigma g_k\) at \(p=q=t\). For \(0<u<t\) write \(I(u)=1_{\{\sigma g_k(u)>0\}}\). The two spectral halves give almost everywhere

\JSdisplay{\begin{aligned}[c]
 F_\sigma(u)&=uI(u),\\
 F_\sigma(t+u)&=u+(t-u)I(u).
\end{aligned}}
Hence for the unweighted integral and the integral with weight \(s\) the two sums are \(u+tI(u)\) and \(u(t+u)+t^2I(u)\). With

\JSdisplay{\begin{aligned}[c]
 \int_0^t I(u)\,du&=t/2,\\
 \int_0^t u g_k(u)\,du&=0,\\
 \int_0^t g_k(u)I(u)\,du&=\sigma t/\pi
\end{aligned}}
we obtain for both profiles

\JSdisplay{(m,n,r_k)=\left(t^2,\,4t^3/3,\,\sigma t^2/\pi\right).}
\runinheading{Spectrum and norm distance.} The full trace measure of \(F_\sigma(b)\) is the same for every \(k\) and both signs,

\JSdisplay{\tfrac58\delta_0+1_{(0,t)}(s)\,ds+\tfrac18\delta_t .}
since at each \(u\) precisely one half gives the value \(u\), and the other gives \(0\) or \(t\). The element \(b-F_\sigma(b)=F_{-\sigma}(b)\) also has this measure. Both spectra are the full interval \([0,t]\).

At an interior zero \(c\) of \(g_k\) the jump height is \(\min(c,2t-c)\). The two zeros closest to \(t\) are \(t\pm t/(4k)\). Thus despite the connected individual spectra \hyperlink{r192x0}{Theorem~7.8} gives

\JSdisplay{\operatorname{dist}\left(F_\sigma(b),\mathcal Z\right)
 =\frac18-\frac{1}{32k}.}
\runinheading{Realization.} Every strict convex combination of \(F_+\) and \(F_-\) lies almost everywhere in the open band \((L,U)\). Its vector for \((1,s,g_k)\) is interior to \(K\) since no nontrivial linear combination of the three weights could attain a maximum there. Applying \hyperlink{r184x5}{Theorem~7.4} gives the assertions for strict intermediate values.

Now increase only \(p\) to \(t+\delta\). On every open subinterval of \((t,2t)\) with \(\sigma g_k>0\) we have

\JSdisplay{(s-t)_+<F_\sigma(s)=t<\min(s,t+\delta).}
A supporting linear combination of \(1,s,g_k\) at the former extremal vector would vanish identically there, contrary to analyticity and linear independence. The vector is therefore in the interior of the new moment region. By \hyperlink{r191x6}{Theorem~7.7} all three moments are attained exactly for the original \(h\). For \(\left\lVert v\right\rVert ^2<t\) the pair is already excluded by \(\left\lVert b\right\rVert \le\left\lVert v\right\rVert ^2+t\).

\hypertarget{j194}{}
\topic{Simultaneous endpoints on both sides}
\begin{theorem}\leavevmode\label{r194x0}\hypertarget{r194x0}{}\ignorespaces
Fix \(k\ge1\) and a sign \(\sigma\). Write \(s(x)=1_{(0,\infty)}(x)\) for the support of a positive operator. In the tracial factor \(M\) the following conditions are equivalent.

\textup{(1)}\enspace There exist \(v,w\in s(a)M s(b)\) satisfying both product equations, \(\left\lVert v\right\rVert ^2=\left\lVert w\right\rVert ^2=t\), and \(\tau(g_k(b)v^*v)=\tau(g_k(a)vv^*)=\frac{\sigma}{16\pi}.\)

\textup{(2)}\enspace There is a single directed factor \(z\in s(a)M s(b)\) with \(z^*z=b,\qquad zz^*=a.\)
\end{theorem}

\begin{proof}
 By Section~\hyperlink{j191}{7.4} equality in the weighted integral determines both products,

\JSdisplay{\begin{aligned}[c]
 v^*v&=F_\sigma(b), & vv^*&=F_\sigma(a),\\
 w^*w&=F_{-\sigma}(b), & ww^*&=F_{-\sigma}(a).
\end{aligned}}
and for \(x=a,b\) let \(P_1(x)\) denote the spectral cut corresponding to \((0,t)\) for \(F_\sigma(x)\), and \(P_2(x)\) the corresponding cut for \(F_{-\sigma}(x)\). The formulas of Section~\hyperlink{j193}{7.5} give

\JSdisplay{\begin{gathered}[c]
P_1(x)P_2(x)=0,\\
P_1(x)+P_2(x)=s(x).
\end{gathered}}
On each of the two cuts the product value \(u\in(0,t)\) recovers the original spectral value,

\JSdisplay{\begin{aligned}[c]
 \phi_1(u)&=u+t\,1_{\{\sigma g_k(u)<0\}},\\
 \phi_2(u)&=u+t\,1_{\{\sigma g_k(u)>0\}}.
\end{aligned}}
and the finitely many exceptional values have zero trace measure on the variable spectral parts. The polar factors \(V_v,V_w\) identify the corresponding cuts for \(b\) and \(a\). Borel functional calculus with \(\phi_1,\phi_2\) gives for

\JSdisplay{J=V_vP_1(b)+V_wP_2(b)}
the equations \(J^*J=s(b)\), \(JJ^*=s(a)\), and \(JbJ^*=a\). Set \(z=Jb^{1/2}\). Conversely, the polar factor \(J\) of a single such \(z\) gives the two factors

\JSdisplay{v=J F_\sigma(b)^{1/2},\qquad
 w=J F_{-\sigma}(b)^{1/2}.\qedhere}
\end{proof}

For the embeddings from \hyperlink{r32x1}{Theorem~4.14} simultaneous attainment of the endpoints is thus excluded even in \(M\) since such an \(z\ne0\) would satisfy \(hz+zh=0\).

\hypertarget{j195}{}
\topic{Two independently prescribed cosine moments}
Let \(h=\iota_0(H)\) be as in Section~\hyperlink{j12}{3.4}, and let \(M=\pi_\tau(\mathcal Z)''\), \(a=h_+\), and \(b=h_-\). On \((0,1/2)\) both \(a\) and \(b\) have density one with respect to \(\tau\). Fix an integer \(k\ge1\) and put

\JSdisplay{\begin{aligned}[c]
t&=1/4,\qquad \rho=t^2/\pi,\\
g(s)&=\cos(2\pi k s/t).
\end{aligned}}
\begin{theorem}\leavevmode\label{r195x2}\hypertarget{r195x2}{}\ignorespaces
For every pair \(-\rho<r_b,r_a<\rho\) there exist \(v,w\in s(a)M s(b)\) with

\JSdisplay{\begin{gathered}[c]
b=v^*v+w^*w, \qquad  a=vv^*+ww^*,\\
\left\lVert v\right\rVert ^2=t, \qquad  \left\lVert w\right\rVert ^2=t .
\end{gathered}}
For \(B=v^*v\) and \(C=vv^*\) we have simultaneously

\JSdisplay{\begin{aligned}[c]
\tau(g(b)B)&=r_b, \qquad  \tau(g(a)C)=r_a,\\
\tau(B)&=\tau(C)=1/16,\\
\tau(bB)&=\tau(aC)=1/48 .
\end{aligned}}
The closure of the attainable pairs is exactly \([-\rho,\rho]^2\). On each side the upper and lower bounds follow from the scalar integral in Section~\hyperlink{j193}{7.5}. For instance, for every \(0<\eta<1\) one can choose \(r_b=(1-\eta)\rho\) and \(r_a=0\) exactly. The value \(r_a=-(1-\eta)\rho\) is likewise possible with the same \(r_b\).
\end{theorem}

In the proof \(s(x)\) denotes the support projection. We use only the positive and negative support corners. The same calculation holds in any \(\mathrm{II}_1\) factor with the specified spectral measures.

\hypertarget{j196}{}
\topic{Exact products on one or two spectral intervals}
\begin{lemma}\leavevmode\label{r196x0}\hypertarget{r196x0}{}\ignorespaces
Consider \(m=1\) or \(m=2\) disjoint source intervals for \(b\) and as many disjoint target intervals for \(a\), all of the same length \(d\), with midpoints \(s_i\) and \(z_i\). The first factor is to take source interval \(i\) to target interval \(i\) and the second to target interval \(i+1\), with cyclic indices. Prescribe numbers \(\beta_i,\gamma_i\) with

\JSdisplay{\begin{aligned}[c]
\beta_i+\gamma_i&=s_i,\\
\beta_i+\gamma_{i-1}&=z_i,\\
\eta\le\beta_i,\gamma_i&\le t-\eta .
\end{aligned}}
If \(d\) is sufficiently small relative to \(\eta\), both product equations hold exactly on these corners. The initial products differ from their respective scalar values \(\beta_i,\gamma_i\) by at most \(C_0d\) for an absolute constant \(C_0\). The same estimate holds for the final products on the corresponding target intervals. One may then add the same scalar \(\lambda\) to all first products of the group and subtract it from the second products, provided the products stay in \([0,t]\).
\end{lemma}

\begin{proof}
 All projections involved have trace \(d\). Identify the corners by partial isometries with a factor \(N\) with normalized trace, and denote the transported compressions by \(b_i,a_i\). Let \(X\) in \(N\) be uniform on \([-d/2,d/2]\). For each corner separately the identifications can be chosen so that

\JSdisplay{\begin{aligned}[c]
\left\lVert b_i-(s_i1+X)\right\rVert &<d/8192,\\
\left\lVert a_i-(z_i1-X)\right\rVert &<d/8192 .
\end{aligned}}
by pairing spectral projections of equal size over a sufficiently fine interval partition. The midpoint sums agree. Thus

\JSdisplay{T=\sum_{i=1}^m(a_i-b_i)}
has trace zero and distance less than \(md/4096\) from \(-2mX\). The quantiles differ by at most the norm distance. The comparison measure is uniform on \([-md,md]\). Hence \hyperlink{r96x2}{Lemma~5.1} and the scaling in Section~\hyperlink{j125}{6.3} give

\JSdisplay{T=zz^*-z^*z,\qquad \left\lVert z\right\rVert ^2\le C_1md .}
The norm bound is essential here. Put \(H=z^*z\). In the finite factor corner the polar factor of \(z\) extends to a unitary \(U\), so \(UHU^*-H=T\).

Write \(B_i,D_i\) for the two initial products. Begin with

\JSdisplay{\begin{aligned}[c]
D_m&=\gamma_m1+H,\\
B_m&=b_m-D_m .
\end{aligned}}
For \(i=m,m-1,\ldots,2\) proceed backward over \(B_{i-1}=B_i+b_{i-1}-a_i\) and set \(D_i=b_i-B_i\) for all \(i\). Thus

\JSdisplay{\begin{aligned}[c]
a_i&=B_i+D_{i-1}\quad (2\le i\le m),\\
a_1&=B_1+UD_mU^* .
\end{aligned}}
The last identity follows by summing \(UD_mU^*-D_m=T\). By \(m\le2\) the midpoint equations and the bound on \(H\) give the stated error \(C_0d\). For \(C_0d<\eta\) all products lie in \([0,t]\). Take \(B_i^{1/2}\) on the first arrows, \(D_i^{1/2}\) on the second arrows, and \(UD_m^{1/2}\) on the last second arrow. Transport back gives factors in \(M\). The substitutions \(B_i\mapsto B_i+\lambda1\) and \(D_i\mapsto D_i-\lambda1\) preserve each displayed sum.
\end{proof}

\hypertarget{j197}{}
\topic{Different source and target profiles}
For a set \(I\subset(0,t)\) of length \(t/2\) define on the two spectral halves

\JSdisplay{\begin{aligned}[c]
F_I(u)&=u1_I(u),\\
F_I(t+u)&=u+(t-u)1_I(u)\\
(0&<u<t).
\end{aligned}}
As in Section~\hyperlink{j193}{7.5} the integrals of \(F_I\) and \(s/2\) agree against both \(1\) and \(s\). For \(I_\theta=\{u\in(0,t):\cos(2\pi k u/t-\theta)>0\}\) integration over \(k\) full periods gives

\JSdisplay{\begin{aligned}[c]
&\int_0^{2t}g(s)F_{I_\theta}(s)\,ds\\
&\quad{}=t\int_{I_\theta}g(u)\,du=\rho\cos\theta .
\end{aligned}}
\runinheading{Distance from the norm bounds.} Choose \(0<\epsilon<t/k\) and put

\JSdisplay{\alpha=1-\epsilon/t,\qquad l(s)=\epsilon+\alpha s .}
The interval \([0,2t]\) is mapped onto \([\epsilon,2t-\epsilon]\). On it use the first scalar profile

\JSdisplay{G_I(l(s))=\epsilon/2+\alpha F_I(s).}
with complementary profile \(\epsilon/2+\alpha(s-F_I(s))\). Both lie between \(\epsilon/2\) and \(t-\epsilon/2\). On the two outer intervals take \(G_I(s)=s/2\). After this change the integrals against \(1,s\) still agree with those of \(s/2\) by affine substitution and the two vanishing integrals of \(F_I(s)-s/2\).

The cosine moment of the modified profile is

\JSdisplay{\begin{aligned}[c]
&R_\epsilon(I)\\
&\quad{}=\alpha^2
 \int_0^{2t}g(l(s))\left(F_I(s)-s/2\right)\,ds .
\end{aligned}}
Here \(g(s)s/2\) integrates to zero over the entire spectrum. For \(I=I_\theta\) the quantity \(R_\epsilon\) is continuous in \(\theta\) and converges uniformly to \(\rho\cos\theta\) since \(g\circ l\to g\) uniformly. Choose \(\epsilon\) so small that \(R_\epsilon(I_0)\) lies above both target values and \(R_\epsilon(I_\pi)\) below both. There are then angles

\JSdisplay{\begin{aligned}[c]
0<\theta_b<\pi<\theta_a<2\pi,\\
I=I_{\theta_b},\qquad J=I_{\theta_a},\\
R_\epsilon(I)=r_b,\qquad R_\epsilon(J)=r_a .
\end{aligned}}
This ensures even for \(r_b=r_a\) that \(I\setminus J\) and \(J\setminus I\) have equal positive lengths.

\runinheading{Assignment of intervals.} Where \(1_I=1_J\) use on each spectral half a single source and target interval in the same position. Pair the subintervals of \(I\setminus J\) and \(J\setminus I\) by piecewise translations of equal lengths, subdividing their finitely many components. Endpoints have trace measure zero. Write \(x\in I\setminus J\) and \(y\in J\setminus I\) for a pair of matched values. Before applying \(l\) to both, the two assignments needed are

\JSdisplay{\begin{aligned}[c]
(x,t+y)&\longrightarrow(t+x,y),\\
(t+x,y)&\longrightarrow(t+y,x).
\end{aligned}}
In each row the first factor goes straight across and the second crosses. In the first row the first factor transports the product values \(x,y\) and the second the values \(0,t\). In the second row the first transports \(t,0\) and the second \(x,y\). The source shares are exactly \(F_I\) and \(s-F_I\), and the target shares \(F_J\) and \(s-F_J\). The affine change of both shares preserves these equations.

The translations carry midpoints to midpoints and preserve lengths of corresponding subintervals. After arbitrarily fine common subdivision, \hyperlink{r196x0}{Lemma~7.12} therefore applies with scalar shares at the midpoints. On the outer intervals with profile \(s/2\) an assignment with a single interval suffices. First subdivide there into countably many intervals at positive distance from \(0,2t\), then subdivide according to the positive norm margin in each. The mesh can be arbitrarily small everywhere.

The strong sums of the factors belong to \(s(a)Ms(b)\). Within each color both the initial and target intervals are disjoint. Both product equations hold exactly. Since each profile is affine on each individual cell with slope between zero and one, refinement makes

\JSdisplay{\max\left(\left\lVert B-G_I(b)\right\rVert ,\,\left\lVert C-G_J(a)\right\rVert \right)}
arbitrarily small. Both bounds \(\left\lVert v\right\rVert ^2,\left\lVert w\right\rVert ^2\le t\) are equalities by \(\left\lVert b\right\rVert =2t\).

\hypertarget{j198}{}
\topic{Attaining four traces exactly}
Consider the four coordinates

\JSdisplay{\left(\tau(B),\,\tau(bB),\,\tau(g(b)B),\,\tau(g(a)C)\right).}
Applying the scalar change of \hyperlink{r196x0}{Lemma~7.12} with the same \(\lambda\) on a group of fully matched cells adds \(\lambda\) times the vector

\JSdisplay{\left(\tau(P),\,\tau(bP),\,\tau(g(b)P),\,\tau(g(a)Q)\right).}
where \(P\) and \(Q\) are the sums of the source and target cuts of the group, respectively.

\runinheading{The first three directions.} Choose three disjoint short windows with closure in the interior of the lower outer interval \((0,\epsilon)\). The assignment is the identity there. The last two coordinates of each vector agree. The first three column entries are the integrals of \(1,s,g(s)\) over the corresponding window. The windows can be chosen to give an invertible \(3\times3\) matrix since \(1,s,g(s)\) are linearly independent on every open interval. First choose three independent point evaluations, then take small windows around them.

\runinheading{The fourth direction.} On \((0,t)\) put

\JSdisplay{j(u)=g(l(t+u))-g(l(u)).}
This function is analytic and nonconstant. The cosine terms have phase difference \(2\pi k\alpha\), and \(0<k\epsilon/t<1\). Thus there are equal-length subintervals about points \(x\in I\setminus J\) and \(y\in J\setminus I\) on which the difference \(j(x)-j(y)\) under translation has a fixed strict sign. Pair these two intervals first and the rest afterward. For the fourth change use only the first of the two rows in Section~\hyperlink{j197}{7.5} on this part. The sum of its cuts then satisfies

\JSdisplay{\begin{aligned}[c]
&\tau(g(a)Q)-\tau(g(b)P)\\
&\quad{}=\alpha\int_{I_0}\left(j(u)-j(u+c)\right)\,du\ne0 .
\end{aligned}}
where \(I_0\) is the small interval about \(x\) and \(u\mapsto u+c\) the translation to the interval about \(y\). The four directions are therefore linearly independent.

Fix these four groups before any further refinement. Their direction vectors stay exactly the same. All four have a fixed positive margin for changes of either sign. In the middle region this follows from \(\epsilon/2\), and in the three outer windows from their positive distance to the boundary. The four trace errors tend to zero by Section~\hyperlink{j197}{7.5}. Solving the fixed real \(4\times4\) system once gives four changes tending to zero with the error. For sufficiently fine cells they lie within the margin and attain all four targets exactly.

The trace of \(C\) equals that of \(B\). From \(\tau(a^2)=\tau(b^2)\), \(\tau(C^2)=\tau(B^2)\), and \(\tau((a-C)^2)=\tau((b-B)^2)\) we obtain \(\tau(aC)=\tau(bB)\). This proves \hyperlink{r195x2}{Theorem~7.11}.

\hypertarget{j199}{}
\topic{What a one-sided endpoint forces}
Suppose both product equations and both critical norms hold exactly in the tracial factor. Suppose the right side satisfies \(r_b=\sigma\rho\) with \(\sigma\in\{1,-1\}\). By Section~\hyperlink{j193}{7.5} we have \(B=F_\sigma(b)\), where \(F_\sigma=F_I\) for \(I=\{u:\sigma g(u)>0\}\). Set

\JSdisplay{\begin{aligned}[c]
e&=s(a),\qquad E=1_{(t,2t]}(a),\\
L&=e-E,\\
C&=vv^*,\qquad D=ww^*,\\
Z&=ECL,\\
C_0&=LCL,\qquad D_0=LDL,\\
C_1&=tE-ECE,\\
D_1&=tE-EDE .
\end{aligned}}
\begin{theorem}\leavevmode\label{r199x2}\hypertarget{r199x2}{}\ignorespaces
We have the exact identity

\JSdisplay{\tau(C_0D_0)+\tau(C_1D_1)=2\left\lVert Z\right\rVert _{2,\tau}^2 .}
If \(Z=0\), then \(C,D\) commute with \(a\). Moreover, there exists a partial isometry \(J\) from \(s(b)\) onto \(s(a)\) with

\JSdisplay{\begin{gathered}[c]
K_aJ=JK_b,\\
K_x=x-t\,1_{(t,2t]}(x).
\end{gathered}}
Hence for the embeddings from \hyperlink{r32x1}{Theorem~4.14} every factor extremal on the right must couple the lower and upper left spectral intervals, \(Evv^*L\ne0\).
\end{theorem}

\begin{proof}
 Pointwise we have \(F_\sigma(s)(s-F_\sigma(s))=t(s-t)_+\). Taking traces of the squares of the two sums gives \(\tau(CD)=\tau(B(b-B))\). Uniform distribution of \(a,b\) then yields

\JSdisplay{\tau(CD)=t\,\tau((a-t)_+)=t^3/2 .}
In the block decomposition \(L+E\) we have \(EDL=-Z\). Both off-diagonal contributions to the trace of \(CD\) are therefore \(-\left\lVert Z\right\rVert _2^2\). In the upper block the diagonal product has trace \(\tau(C_1D_1)+t\,\tau((a-t)_+)\), giving the identity.

If \(Z=0\), then \(\tau(C_iD_i)=\left\lVert C_i^{1/2}D_i^{1/2}\right\rVert _{2,\tau}^2=0\) for \(i=0,1\). Faithfulness gives \(C_0D_0=C_1D_1=0\). Thus the positive products are orthogonal below, and their differences from \(tE\) are orthogonal above. In particular, \(C,D\) commute. On the respective supports of their product values in \((0,t)\) they agree with \(K_a\). These supports are orthogonal and sum to \(s(a)\) since \(a\) has no atoms at \(t\) or \(2t\). On the right the same holds for \(B,b-B\) and \(K_b\) by the formula for \(F_\sigma\). Summing the polar factors of \(v,w\) restricted to the two variable source cuts gives the asserted \(J\).

Cutting \(J\) on both sides at level \(t\) gives four blocks, each \(T\) satisfying an equation \(hT+Th=\lambda T\) with \(\lambda\in\{0,t,-t\}\). For the embeddings in \hyperlink{r32x1}{Theorem~4.14} all three eigenvalues are excluded. This proves the assertion.
\end{proof}

\runinheading{Criterion for \(Z=0\).} Write \(e_x=s(x)\), \(E_x=1_{(t,2t]}(x)\), and \(P_b=1_{(0,t)}(F_\sigma(b))\). A pair extremal on the right with \(Z=0\) exists if and only if there is a partial isometry \(J\) with

\JSdisplay{\begin{aligned}[c]
J^*J&=e_b,\qquad JJ^*=e_a,\\
K_aJ&=JK_b,\\
P&=JP_bJ^*,\qquad PE_a=E_aP,\\
\tau(E_aP)&=t/2 .
\end{aligned}}
For necessity the preceding proof gives \(P=1_{(0,t)}(C)\) and

\JSdisplay{\begin{aligned}[c]
C&=K_aP+tE_a(e_a-P),\\
D&=K_a(e_a-P)+tE_aP.
\end{aligned}}
The \(t\) spectral projections of \(D\) and \(w^*w\) have equal trace, which for the latter is \(\tau(E_bP_b)=t/2\) by Section~\hyperlink{j193}{7.5}. Conversely, choose partial isometries between the following equal-trace projections,

\JSdisplay{\begin{aligned}[c]
S_v&:\ E_b(e_b-P_b)\longrightarrow E_a(e_a-P),\\
S_w&:\ E_bP_b\longrightarrow E_aP.
\end{aligned}}
and then the elements

\JSdisplay{\begin{aligned}[c]
v&=J K_b^{1/2}P_b+\sqrt t\,S_v,\\
w&=J K_b^{1/2}(e_b-P_b)+\sqrt t\,S_w
\end{aligned}}
satisfy both product equations. In each row both initial and final projections are orthogonal. This gives \(v^*v=F_\sigma(b)\) and precisely the displayed final products \(C,D\).

\hypertarget{j200}{}
\topic{Opposite endpoint values}
Define the Borel function \(\Theta\) by

\JSdisplay{\begin{aligned}[c]
\Theta(u)&=t+u,\\
\Theta(t+u)&=u \qquad(0<u<t),\\
\Theta(0)&=0 .
\end{aligned}}
Its values at \(t,2t\) are arbitrary since these points have zero trace mass.

\begin{theorem}\leavevmode\label{r200x3}\hypertarget{r200x3}{}\ignorespaces
Let \(\sigma\in\{1,-1\}\). For the fixed \(h\) the following are equivalent.

\textup{(1)}\enspace There exists a pair in the tracial factor satisfying both product equations exactly, with both squared norms \(t\) and with \((r_b,r_a)=(\sigma\rho,-\sigma\rho)\).

\textup{(2)}\enspace There exists a partial isometry \(J\) with \(J^*J=s(b),\qquad JJ^*=s(a),\qquad aJ=J\Theta(b).\)

The criterion is independent of \(k\) and \(\sigma\).
\end{theorem}

\begin{proof}
 The endpoint values force \(B=F_\sigma(b)\) and \(C=F_{-\sigma}(a)\). In particular \(E_a C(e_a-E_a)=0\). On the variable part of the first product with value \(u\in(0,t)\) the corresponding spectral values of \(b\) and \(a\) are respectively

\JSdisplay{\begin{aligned}[c]
\phi_\sigma(u)&=u+t\,1_{\{\sigma g(u)<0\}},\\
\phi_{-\sigma}(u)&=u+t\,1_{\{\sigma g(u)>0\}}=\Theta(\phi_\sigma(u))
\end{aligned}}
almost everywhere. For the second product the signs are interchanged. The sum of the two restricted polar factors of Section~\hyperlink{j199}{7.5} therefore satisfies \(aJ=J\Theta(b)\).

Conversely, such an \(J\) takes the cut \(P_b\) to \(P=1_{(0,t)}(F_{-\sigma}(a))\). Interchanging the two spectral halves exchanges the two variable branches and preserves the folded coordinate, \(K_aJ=JK_b\). Moreover, \(P\) commutes with \(E_a\), and \(\tau(E_aP)=t/2\). The construction in Section~\hyperlink{j199}{7.5} gives \(B=F_\sigma(b)\) and

\JSdisplay{C=K_aP+tE_a(e_a-P)=F_{-\sigma}(a).}
so both moments have the indicated endpoint values.
\end{proof}

\begin{corollary}\leavevmode\label{r200x13}\hypertarget{r200x13}{}\ignorespaces
For every embedding from \hyperlink{r32x1}{Theorem~4.14} none of the four corners is attained although all four lie in the closure. For equal signs the criterion in Section~\hyperlink{j194}{7.5} applies. For opposite signs the restriction of \(J\) to the lower source half satisfies \(hT+Th=tT\) and the restriction to the upper half satisfies \(hT+Th=-tT\). Both eigenvalues are absent by \hyperlink{r32x1}{Theorem~4.14}.
\end{corollary}

\hypertarget{j201}{}
\topic{Sharp approximation to the boundary profile in the Jiang–Su algebra}
Put \(\left\lVert X\right\rVert _{2,\tau}=\tau(X^*X)^{1/2}\). How close must \(v^*v\) be to the forced boundary profile if its cosine moment differs from the extremum by \(\Delta\)?

\begin{theorem}\leavevmode\label{r201x1}\hypertarget{r201x1}{}\ignorespaces
Only the right equation \(b=v^*v+w^*w\) and the norm bounds \(\left\lVert v\right\rVert ^2,\left\lVert w\right\rVert ^2\le t\) are needed. For either sign, in \(M\) with \(B=v^*v\) and \(\Delta=\rho-\sigma\tau(g(b)B)\) we have the estimate

\JSdisplay{\left\lVert B-F_\sigma(b)\right\rVert _{2,\tau}\le 2^{3/4}t\,\Delta^{1/4}.}
The exponent \(1/4\) is optimal for fixed \(k\), \(\tau(B)=1/16\), and \(\tau(bB)=1/48\), even for directed pairs in \(\mathcal Z\) with exact right sum and arbitrarily small left remainder. In operator norm, for every such \(B\in\mathcal Z\) we simultaneously have by Section~\hyperlink{j193}{7.5}

\JSdisplay{\left\lVert B-F_\sigma(b)\right\rVert \ \ge\ \frac18-\frac{1}{32k}.}
\end{theorem}

\runinheading{Estimate.} Let \(f\) be the density of the measure \(S\mapsto\tau(1_S(b)B)\) on \((0,2t)\). On the four spectral regions where \(F_\sigma(s)\) equals \(0,s,t,s-t\) let \(P\) denote the corresponding cut. There \((B-F_\sigma(b))P\) equals, up to sign, \(XP\) for

\JSdisplay{\begin{gathered}[c]
X=B,\quad b-B,\\
t1-B,\quad t1-(b-B)
\end{gathered}}
respectively. Since \(0\le X\le t1\), we have \(\left\lVert XP\right\rVert _{2,\tau}^2\le t\,\tau(PX)\). Summation gives

\JSdisplay{\begin{gathered}[c]
\begin{aligned}[c]
&\left\lVert B-F_\sigma(b)\right\rVert _{2,\tau}^2\\
&\quad{}\le t\int_0^{2t}\left|f(s)-F_\sigma(s)\right|\,ds,
\end{aligned}\\
\Delta=\int_0^{2t}\left|g(s)\right|\,\left|f(s)-F_\sigma(s)\right|\,ds .
\end{gathered}}
For \(0<\eta\le1\) the set \(\{s\in(0,2t):\left|g(s)\right|<\eta\}\) has length \((4t/\pi)\arcsin\eta\). With \(\left|f-F_\sigma\right|\le t\) and \(\arcsin\eta\le\pi\eta/2\) this gives

\JSdisplay{\left\lVert B-F_\sigma(b)\right\rVert _{2,\tau}^2
   \le t\Delta/\eta+2t^3\eta .}
Choose \(\eta=\sqrt{\Delta/(2t^2)}\) for \(\Delta>0\), as allowed by \(\Delta\le2\rho\). For \(\Delta=0\) we have \(B=F_\sigma(b)\) by Section~\hyperlink{j193}{7.5}.

\runinheading{Optimality.} First take \(\sigma=1\) and small \(\theta>0\). The shifted cuts \(I_\theta\) of Section~\hyperlink{j197}{7.5} satisfy

\JSdisplay{\begin{gathered}[c]
\left|I_\theta\mathbin{\triangle}I_0\right|=t\theta/\pi,\\
\begin{aligned}[c]
&\int_0^{2t}\left|F_{I_\theta}-F_+\right|^2\,ds\\
&\quad{}=\int_{I_\theta\mathbin{\triangle}I_0}\left(u^2+(t-u)^2\right)\,du\\
&\quad{}\ge\ \frac{t^3\theta}{2\pi}.
\end{aligned}
\end{gathered}}
With \(\delta=\theta^2\) form the continuous profile

\JSdisplay{\widetilde F_\theta(s)=\frac1{2\delta}
\int_{\theta-\delta}^{\theta+\delta}F_{I_\phi}(s)\,d\phi .}
The smoothed indicator is \(t\)-periodic in the spectral coordinate, so both branches fit together at \(s=t\). Relative to \(F_{I_\theta}\) the profile changes only on subsets of \((0,t)\) of combined length at most \(2t\delta/\pi\) and their translates by \(t\). Thus the error in \(L^2(0,2t)\) is \(O(\sqrt{\delta})=O(\theta)\). The first two moments remain exact. The loss in the cosine moment is

\JSdisplay{\Delta_\theta
=\rho\left(1-\cos\theta\,\frac{\sin\delta}{\delta}\right)
\ \sim\ \rho\theta^2/2 .}
By Section~\hyperlink{j193}{7.5} this moment vector is interior for the three weights \(1,s,g\). Applying \hyperlink{r184x5}{Theorem~7.4} gives directed pairs in \(\mathcal Z\) with these three exact moments, both squared norms \(t\), and

\JSdisplay{\begin{gathered}[c]
\left\lVert B_\theta-\widetilde F_\theta(b)\right\rVert <\theta,\\
\left\lVert a-v_\theta v_\theta^*-w_\theta w_\theta^*\right\rVert <\theta .
\end{gathered}}
The right sum is exact. In the tracial factor the left sum can also be chosen exact. For small \(\theta\) and a fixed \(c>0\) the triangle inequality gives

\JSdisplay{\left\lVert B_\theta-F_+(b)\right\rVert _{2,\tau}\ge c\sqrt{\theta}
\ \ge\ c'\Delta_\theta^{1/4}.}
Interchanging \(v_\theta,w_\theta\) treats \(\sigma=-1\) since \(\tau(g(b)b)=0\) and \(F_-(b)=b-F_+(b)\).

\runinheading{One-sided endpoint.} For an arbitrary fixed embedding it remains open whether the tracial factor attains a single endpoint when the opposite moment is unrestricted. In \(\mathcal Z\), Section~\hyperlink{j193}{7.5} already excludes one-sided attainment.

\clearpage\section{Local realization at two critical norms}\label{th8}
Both norms are now critical and the initial product equation is exact. We control the location and size of the remainder in the final product equation, its action in representations, and the trace moments of the corrected element.

\subsection{A remainder in a prescribed spectral interval}
\hypertarget{j239}{}
\topic{An arbitrarily small remainder in a single prescribed interval}
\emph{Concerning \hyperlink{kern239}{Theorem I}.}\par
\runinheading{Construction.} Restrict the upper rotation of Section~\hyperlink{j171}{8.3} to a smaller Hilbert module. This requires two positive operators \(K_W,K_p\) with common small support trace, an exact formula for \(K_W-K_p\), and the order bound \(K_W\le1-W\). Section~\hyperlink{j241}{8.1} gives all three properties. The proof uses the local equation from Section~\hyperlink{j22}{12.3} and the lower factorization from Section~\hyperlink{j171}{8.3}.

\hypertarget{j240}{}
\topic{Matching on a large part of the upper spectral module}
Work on \(\mathcal F=\overline{bA}\) with \(\mathcal B=\mathcal K(\mathcal F)\), \(W=b/R\), and the trace \(\sigma\) normalized on \(s(b)\). The trace measure of \(W\) is uniform on \([0,1]\). For the receiving interval \(J=(j_-,j_+)\) choose the normalized cut levels inside the target interval as follows,

\JSdisplay{\begin{gathered}[c]
\begin{aligned}[c]
&s<l<e_0<e_1<e_2\\
&\quad{}<m_{\mathrm f}<j_-<j_+,
\end{aligned}\\
\begin{aligned}[c]
&j_+<\ell_{00}<\ell_0<\ell<k_0\\
&\quad{}<\min(1,s+\rho/R),
\end{aligned}\\
\ell-\ell_{00}<\tfrac14\operatorname{len}(J).
\end{gathered}}
Let \(\phi(v)=v\) up to \(e_0\), continuous with \(\phi(v)=0\) from \(e_1\) onward as in Section~\hyperlink{j171}{8.3}, and let \(\psi(v)=v-\phi(v)\). Choose \(\ell<c_n<c'_n<k_0\) with \(c'_n\downarrow\ell\). For continuous \(\omega_n\), zero up to \(c_n\), one from \(c'_n\) onward, and affine in between, set

\JSdisplay{\begin{aligned}[c]
&y=(W-\ell)_+,\qquad g_n(v)\\
&\quad{}=(v-\ell)_+\omega_n(v),\qquad
\mathcal D=\operatorname{her}(y).
\end{aligned}}
For each \(n\) choose the comparison grid in Sections~\hyperlink{j147}{6.5}, \hyperlink{j152}{12.7}, and \hyperlink{j171}{8.3} according to these cuts. We obtain module unitaries \(V_n:\overline{aA}\to\mathcal F\), \(p_n^0=V_n(a/R)V_n^*\), and \(D_n\in\mathcal B\) with

\JSdisplay{\begin{gathered}[c]
\left\lVert p_n^0-W\right\rVert \longrightarrow0,\\
[D_n,D_n^*]=\phi(p_n^0)-\phi(W),\\
D_n=E D_n E,\qquad E=1_{(0,e_2]}(W),\\
\left\lVert D_n\right\rVert \longrightarrow0,\\
D_n^*D_n\le\gamma_n W^2,\quad \gamma_n\to0 .
\end{gathered}}
To do so, let the small rotation below \(s\) in Section~\hyperlink{j171}{8.3} tend to the identity and then refine the grid. The fixed lower changes of basis used there cross none of these cut levels. In particular we can also achieve

\JSdisplay{\begin{aligned}[c]
1_{[c_n,1]}(p_n^0)&\le 1_{(\ell,1]}(W),\\
1_{[0,l]}(p_n^0)&\le 1_{[0,e_0]}(W),\\
1_J(W)&\le 1_{(l,k_0)}(p_n^0),\\
1_{[0,e_1]}(p_n^0)&\perp 1_{(\ell,1]}(W).
\end{aligned}}
The first inclusion maintains a positive distance from \(\ell\). As in Section~\hyperlink{j211}{12.8}, continuous intermediate cutoffs turn the grid inclusions into product identities in the algebra and hence also in the universal bidual. Thus \(y_n'=g_n(p_n^0)\in\mathcal D\) and

\JSdisplay{\begin{aligned}[c]
&\left\lVert y_n'-y\right\rVert \le c'_n-\ell\\
&\quad{}+
\left\lVert (p_n^0-\ell)_+-(W-\ell)_+\right\rVert \longrightarrow0 .
\end{aligned}}
\runinheading{Application of Section~\hyperlink{j22}{12.3}.} Fix \(0<\zeta<\operatorname{len}(J)/10\). There is a positive contraction \(e\in\mathcal D\) and there are unitaries \(U_n\in1+\mathcal D\) for all sufficiently large \(n\) satisfying

\JSdisplay{\begin{aligned}[c]
\sigma^{**}(s(e))&>1-\ell-\zeta,\\
\left\lVert U_n-1\right\rVert &\to0,\\
(U_n^*y_n'U_n-y)e&=0 .
\end{aligned}}
Indeed, \(y\) is strictly positive in \(\mathcal D\). After normalization its trace measure on this module is uniform on \([0,1-\ell]\). Thus the local equation from the proof of Section~\hyperlink{j22}{12.3} applies just as in Section~\hyperlink{j161}{8.4}. In that matrix model the fixed corner annihilated has relative trace share \((1-1/m)(1-\delta)\). First choose large \(m\) and then small \(\delta\). The local continuous choice of unitary at \(y\) gives \(U_n\to1\).

For the rest of the proof write \(p=U_n^*p_n^0U_n\) and \(\widehat V=U_n^*V_n\). Then \(g_n(p)=U_n^*y'_n U_n\) and \(\left\lVert p-W\right\rVert \to0\). The unitary acts as the identity on \(1-1_{(\ell,1]}(W)\). Hence the displayed outer cut inclusions hold also for \(p\), and \(\phi(p)=\phi(p_n^0)\).

\hypertarget{j241}{}
\topic{Two positive operators with a large common part}
Let \(v_0\) be continuous, zero up to \(\ell_0\) and one from \(\ell\) onward, with \(0\le v_0\le1\). In \(\mathcal B\) put

\JSdisplay{\begin{aligned}[c]
B&=(1-\ell)v_0(W)-y,\\
C&=(1-\ell)v_0(W)-g_n(p),\\
B-C&=g_n(p)-y,\qquad Be=Ce .
\end{aligned}}
On \(1_{(\ell,1]}(W)\) we have \(B=1-W\) and \(0\le g_n(p)\le(1-\ell)1\). Below this cut both operators equal \((1-\ell)v_0(W)\). In particular,

\JSdisplay{\begin{gathered}[c]
0\le B\le 1-W,\\
0\le B,C\le(1-\ell)1 .
\end{gathered}}
\begin{lemma}\leavevmode\label{r241x4}\hypertarget{r241x4}{}\ignorespaces
there exist \(0\le M\le B,C\) and a positive contraction \(h_0\in\mathcal B\) with

\JSdisplay{\begin{gathered}[c]
K_W=B-M,\qquad K_p=C-M,\\
h_0K_W=K_W,\qquad h_0K_p=K_p,\\
s(h_0)\le1_{(\ell_{00},1]}(W),\\
\sigma^{**}(s(h_0))<\operatorname{len}(J).
\end{gathered}}
\end{lemma}

\begin{proof}
 Set \(N=eBe=eCe\). Choose a bounded continuous function \(f_\kappa\ge0\) on \([0,\left\lVert N\right\rVert ]\) with \(0\le u f_\kappa(u)\le1\) and with \(u f_\kappa(u)=1\) for \(u\ge\kappa>0\). Then

\JSdisplay{M=Be f_\kappa(N)eB=Ce f_\kappa(N)eC .}
For \(X=B^{1/2}e\) we have \(X^*X=N\), so \(X f_\kappa(N)X^*\) is a positive contraction. Multiplication on both sides by \(B^{1/2}\) gives \(0\le M\le B\). The same calculation with \(C\) gives \(M\le C\).

In the tracial representation \(1-W\) is injective on \(1_{(\ell,1]}(W)\) since \(W\) has no trace atom at \(1\). Thus \(N\) and \(e\) have equal support trace. Choose \(\kappa\) so small that \(1_{[2\kappa,\infty)}(N)\) has trace greater than \(1-\ell-2\zeta\). Let \(g\) be continuous, zero up to \(\kappa\) and one from \(2\kappa\) onward. For \(w=e\,g(N)\) we have

\JSdisplay{\begin{gathered}[c]
K_Ww=K_pw=0,\\
\sigma^{**}(s(ww^*))>1-\ell-2\zeta .
\end{gathered}}
The annihilation follows from \(N f_\kappa(N)g(N)=g(N)\). For the trace use \(N\le(1-\ell)e^2\). Hence on \(1_{[2\kappa,\infty)}(N)\) the operator \(e\) is bounded below and \(w=e\).

Choose a continuous positive cutoff \(q=q(ww^*)\) with \(q(0)=0\), \(q\le1\), and \(\sigma^{**}(1_{\{1\}}(q))>1-\ell-3\zeta\). Then \(qK_W=qK_p=0\). Let \(v\) be continuous, zero up to \(\ell_{00}\) and one from \(\ell_0\) onward, with \(0\le v\le1\). The choice

\JSdisplay{h_0=v(W)(1-q)v(W)}
acts as the identity on both remainders since \(v(W)B=B\), \(v(W)C=C\), and \(v(W)M=M\). By \(q\in\mathcal D\) we also have \(v(W)q=q\). Thus \(h_0\) annihilates the spectral projection of \(q\) at one, giving

\JSdisplay{\begin{aligned}[c]
&\sigma^{**}(s(h_0))
\le (1-\ell_{00})-\sigma^{**}(1_{\{1\}}(q))\\
&\quad{}<\ell-\ell_{00}+3\zeta<\operatorname{len}(J).
\end{aligned}\qedhere}
\end{proof}

For fixed \(\ell,J\) the support trace of \(h_0\) can be arbitrarily decreased by choosing \(\ell-\ell_{00}\) and \(\zeta\). The trace is used for comparison of sizes. The equations \(h_0K_i=K_i\) hold in \(\mathcal B\) even if \(1_{\{1\}}(W)\) is nonzero in the universal bidual.

\hypertarget{j242}{}
\topic{Replacement preserves both critical norms}
As in Section~\hyperlink{j208}{12.8}, strict comparison in \(\mathcal Z\) and stable rank one give, for a continuous function \(f_J\ge0\) positive precisely on \(J\), an isometric module embedding

\JSdisplay{I:\overline{h_0\mathcal F}\longrightarrow\overline{f_J(W)\mathcal F}.}
Here we use the order of Cuntz classes as inclusion of Hilbert modules (Coward–Elliott–Ivanescu, Theorem 3).

The source and target supports are orthogonal. The operator \(Ih_0\) is compact, first for rank operators on the source module and then by norm closure. For the unitary

\JSdisplay{S=\exp\left(\frac{\pi}{2}\left(Ih_0-(Ih_0)^*\right)\right)\in1+\mathcal B}
both positive remainders \(K=K_W,K_p\) satisfy \(S K S^*=I K I^*\) and \(S^2 K(S^*)^2=K\). Indeed, \(h_0=1\) on \(s(K)\), and the rotation takes \(\xi\) to \(I\xi\) and then to \(-\xi\).

Write \(\alpha=r/R\) and \(\beta=1-\alpha\). As in Section~\hyperlink{j171}{8.3} let \(f_\beta(u)=\beta u\) up to \(e_2\), equal to \(\beta\) from \(m_{\mathrm f}\) onward, and affine in between. We have \(\beta u\le f_\beta(u)\le\min(u,\beta)\). Both rotation regions lie above \(m_{\mathrm f}\), so \(S\) commutes with \(f_\beta(W)\). Put

\JSdisplay{\begin{gathered}[c]
X=f_\beta(W)-K_W-SK_pS^*,\\
Y=W-X .
\end{gathered}}
The subtracted terms are orthogonal with norms at most \(1-\ell<\beta\). Hence \(0\le X\le\beta1\) and \(Y\ge0\). On the upper region we have \(Y=W-\beta1+K_W\le\alpha1\) since \(K_W\le1-W\). In the receiving interval,

\JSdisplay{Y\le(\sup J-\beta+1-\ell)1<\alpha1 .}
and both regions reduce \(X,Y\). On the remaining space \(Y=W-f_\beta(W)\le\alpha1\). The double rotation now gives exactly

\JSdisplay{\begin{aligned}[c]
&SXS^*-X\\
&\quad{}=(K_W-K_p)-S(K_W-K_p)S^* .
\end{aligned}}
Set \(Z_0=(W-D_n^*D_n)^{1/2}-W^{1/2}\). With the lower factor from Section~\hyperlink{j240}{8.1} take

\JSdisplay{\begin{aligned}[c]
x_r&=Y^{1/2}+\sqrt\alpha\,Z_0+\sqrt\beta\,D_n,\\
y_r&=S X^{1/2}+\sqrt\beta\,Z_0-\sqrt\alpha\,D_n .
\end{aligned}}
On \(E\) these are the two scalar linear combinations of \((W-D_n^*D_n)^{1/2}\) and \(D_n\) from Section~\hyperlink{j171}{8.3}. The first operator has norm at most \(\sqrt{e_2}<1\) there. Since \(\left\lVert D_n\right\rVert \to0\) and \(\alpha,\beta\in[1/4,3/4]\), the norm bounds hold uniformly there. On \(1-E\) use the bounds for \(Y,X\) just proved. Multiplication gives

\JSdisplay{\begin{gathered}[c]
x_r^*x_r+y_r^*y_r=W,\\
\begin{aligned}[c]
&L=x_rx_r^*+y_ry_r^*\\
&\quad{}=W+[D_n,D_n^*]+SXS^*-X .
\end{aligned}
\end{gathered}}
By \(\left\lVert W\right\rVert =1=\alpha+\beta\) both norm bounds are equalities. The square roots depend norm-continuously on \(r\).

\hypertarget{j243}{}
\topic{Norm convergence and exact spectral support}
For \(B-C=g_n(p)-y\) from Section~\hyperlink{j241}{8.1} the entire normalized remainder is

\JSdisplay{\begin{aligned}[c]
&p-L=\psi(p)-\psi(W)\\
&\quad{}-(B-C)+S(B-C)S^* .
\end{aligned}}
All terms on the right are independent of \(r\). We have

\JSdisplay{\begin{aligned}[c]
&\left\lVert p-L\right\rVert \le\left\lVert \psi(p)-\psi(W)\right\rVert\\
&\quad{}+2\left\lVert g_n(p)-y\right\rVert \longrightarrow0 .
\end{aligned}}
For the support write the first three terms of the remainder formula as \(F_n(p)-F(W)\) with

\JSdisplay{\begin{gathered}[c]
F_n(v)=\psi(v)-g_n(v),\\
F(v)=\psi(v)-(v-\ell)_+ .
\end{gathered}}
Both functions vanish up to \(e_0\). From \(\ell\) onward \(F\) equals \(\ell\), and from \(c'_n\) onward \(F_n\) equals \(\ell\). Hence on \(1_{[0,l]}(p)\) both operators vanish by Section~\hyperlink{j240}{8.1}. On \(1_{[k_0,1]}(p)\) both act as \(\ell1\) since the cut lies in \(1_{(\ell,1]}(W)\). The last term \(S(B-C)S^*\) lies in the receiving interval \(J\) for \(W\) and hence in \((l,k_0)\) for \(p\). Altogether in the universal bidual,

\JSdisplay{p-L=1_{(l,k_0)}(p)(p-L)1_{(l,k_0)}(p).}
and transport back gives \(v_r=\sqrt R\,\widehat V^*x_r\), \(w_r=\sqrt R\,\widehat V^*y_r\), and \(H=R\,\widehat V^*(p-L)\widehat V\). The remainder lies in the fixed compact spectral interval \(R[l,k_0]\subset I_\rho\). For the interval fixed its norm can be arbitrarily small. The two product sums and \(\tau(a)=\tau(b)\) give \(\tau(H)=0\).

For \(k=h-H\) the projection \(1_{R[l,k_0]}(a)\) reduces both operators. They agree on its complement. Choose \(\left\lVert H\right\rVert\) less than the distance from \(R[l,k_0]\) to the boundary of \(I_\rho\). Then both compressed spectra lie in \(I_\rho\). Thus \(g(k)=g(h)\) for every bounded Borel function with \(g=0\) on \(I_\rho\), including all spectral projections for Borel sets outside the interval.

\hypertarget{j244}{}
\topic{A small self-commutator factor in the same interval}
Choose another open subinterval \(J'\Subset I_\rho\) at positive distance from \(R[l,k_0]\). As in Section~\hyperlink{j131}{12.7} there exists a skew-adjoint \(K\) in \(\operatorname{her}(f_{J'}(a))\) with \([K,a]\ne0\). Connect two separated nonzero spectral cuts in \(J'\) by a nonzero entry of the simple algebra and subtract its adjoint.

Given \(\theta\downarrow0\) choose in Section~\hyperlink{j243}{8.1} the remainder \(H_\theta\) with \(\left\lVert H_\theta\right\rVert <\theta^2\). Multiply both factors on the left by \(U_\theta=\exp(\theta K)\). The new remainder satisfies

\JSdisplay{\begin{aligned}[c]
H'_\theta&=H_\theta+a-U_\theta a U_\theta^*,\\
H'_\theta/\theta&\longrightarrow-[K,a]\ne0 .
\end{aligned}}
Its support lies in \(R[l,k_0]\cup\overline{J'}\Subset I_\rho\) and its trace is zero. Faithfulness of \(\tau\) and the nonzero norm limit give for small \(\theta\) a fixed bound \(\tau(\lvert H'_\theta\rvert)\ge c\left\lVert H'_\theta\right\rVert\) with \(c>0\). Thus \hyperlink{r90x0}{Lemma~1.2} yields

\JSdisplay{\begin{gathered}[c]
H'_\theta=[z_\theta,z_\theta^*],\qquad
z_\theta\in\operatorname{her}(\lvert H'_\theta\rvert),\\
\left\lVert z_\theta\right\rVert ^2\le C_c\left\lVert H'_\theta\right\rVert \longrightarrow0 .
\end{gathered}}
The Borel calculus in Section~\hyperlink{j243}{8.1} still applies with the union of the two compact intervals. This proves \hyperlink{r239x1}{Theorem~I}.

\subsection{Finitely many representations and exact vector equations}
\hypertarget{j245}{}
\topic{Exact equality on prescribed vectors}
Let \(A=\mathcal Z\) and \(h=\iota_0(H)\) be as in Section~\hyperlink{j12}{3.4}, and let \(a=h_+\), \(b=h_-\), and \(R=1/2\). Write \(c=83/200\), \(I_\rho=(c,c+\rho)\), \(P_\rho=1_{I_\rho}(a)\), and \(\Gamma(v)=vv^*-v^*v\).

\begin{theorem}\leavevmode\label{r245x1}\hypertarget{r245x1}{}\ignorespaces
Choose finitely many irreducible representations \(\pi_j:A\to\mathcal B(\mathcal H_j)\), finite-dimensional subspaces \(E_j\subset\mathcal H_j\), and a finite set \(\mathcal G\) of bounded complex Borel functions on \([-R,R]\). For all \(\rho,\varepsilon>0\) there exist a self-adjoint remainder \(H\) and norm-continuous factors \(v_r,w_r\in\overline{aAb}\) for \(1/8\le r\le3/8\) with

\JSdisplay{\begin{aligned}[c]
v_r^*v_r+w_r^*w_r&=b,\\
v_rv_r^*+w_rw_r^*&=a-H,\\
\left\lVert v_r\right\rVert ^2&=r,\qquad \left\lVert w_r\right\rVert ^2=R-r .
\end{aligned}}
The same operator \(k=h-H=\Gamma(v_r)+\Gamma(w_r)\) satisfies

\JSdisplay{\begin{aligned}[c]
g(\pi_j(k))\xi&=g(\pi_j(h))\xi,\\
\xi&\in E_j,\quad g\in\mathcal G\cup\{1,\mathrm{id}\},\\
H&=P_\rho H P_\rho,\qquad \left\lVert H\right\rVert <\varepsilon .
\end{aligned}}
In particular, for arbitrary prescribed Borel sets \(S_1,\ldots,S_q\) the vectors \(1_{S_i}(\pi_j(h))\xi\) can be matched exactly, even for \(S_i\subset I_\rho\). Outside \(I_\rho\) we still have \(g(k)=g(h)\) in \(A^{**}\) for every bounded Borel function with \(g=0\) on \(I_\rho\). We can require in addition that

\JSdisplay{\begin{gathered}[c]
0\ne H=\Gamma(z),\qquad z\in\operatorname{her}(\lvert H\rvert),\\
\left\lVert z\right\rVert ^2<\varepsilon,\\
\pi_j(z)E_j=\pi_j(z^*)E_j=0 .
\end{gathered}}
\end{theorem}

\hypertarget{j246}{}
\topic{A spectral weight preserving Gram matrices}
Adjoin \(1,\mathrm{id}\) to \(\mathcal G\). Unitarily transport and combine the subspaces of equivalent representations. Put \(h_j=\pi_j(h)\) and choose \(J=(c,c+\gamma)\) with \(0<\gamma<\min(\rho,R-c)\). Let \(Q_j\) be the orthogonal projection onto the following finite-dimensional space and put

\JSdisplay{\begin{aligned}[c]
L_j&=\operatorname{span}\{g(h_j)\xi:g\in\mathcal G,\ \xi\in E_j\},\\
\Lambda(f)&=\bigoplus_j Q_j f(h_j)Q_j .
\end{aligned}}
Choose real \(u_1,\ldots,u_d\in C_c(J)\) whose images form a basis of \(\Lambda(C_c(J,\mathbb R))\). For \(d=0\) omit the sums. Let \(\delta_n\downarrow0\) and \(\delta_n<\gamma\). By Section~\hyperlink{j239}{8.1} there are initial pairs with remainder \(H_n^0\) and compact intervals \(K_n\) such that

\JSdisplay{\begin{aligned}[c]
K_n&\Subset(c,c+\delta_n),\qquad \left\lVert H_n^0\right\rVert <1/n,\\
H_n^0&=1_{K_n}(a)H_n^0 1_{K_n}(a).
\end{aligned}}
It suffices to use the construction in Section~\hyperlink{j243}{8.1} before the additional rotation of Section~\hyperlink{j244}{8.1}. Its choice of norm also gives agreement of the Borel calculi outside \(I_{\delta_n}\).

Choose \(0\le\chi_n\le1\) continuous, equal to one on \(K_n\) and compactly supported in \(I_{\delta_n}\). The projections \(1_{I_{\delta_n}}(h_j)\) decrease strongly to zero, even for an eigenvalue \(c\). Their compressions to each \(L_j\) converge in norm. Hence the real basis coefficients \(t_{\nu,n}\) tend to zero, where

\JSdisplay{\Lambda(\chi_n)=\sum_{\nu=1}^d t_{\nu,n}\Lambda(u_\nu).}
For large \(n\) the supports of all \(u_\nu\) are separated from \(I_{\delta_n}\), and the correction sum has supremum norm less than \(1/2\). Thus

\JSdisplay{\begin{aligned}[c]
d_n&=1-\chi_n+\sum_{\nu=1}^d t_{\nu,n}u_\nu\ \ge0,\\
d_n&=0\ \text{on }K_n,\qquad \Lambda(d_n-1)=0 .
\end{aligned}}
With \(q_n=\sqrt{d_n}\), the operator \(\zeta\mapsto q_n(h_j)\zeta\) preserves all inner products on \(L_j\). Choose an open interval \(O\Subset J\) containing the supports of \(\chi_n,u_1,\ldots,u_d\). Outside \(O\) we have \(q_n=1\). For \(P_j=1_O(h_j)\) subtract the contribution of \(1-P_j\) to obtain

\JSdisplay{\left\lVert q_n(h_j)P_j\zeta\right\rVert =\left\lVert P_j\zeta\right\rVert 
\qquad(\zeta\in L_j).}
\hypertarget{j247}{}
\topic{A common unitary for all prescribed columns}
Let \(f_O\ge0\) be continuous and positive precisely on \(O\). Put \(D=\operatorname{her}(f_O(a))\). There is a single unitary \(U\in1+D\) with

\JSdisplay{\pi_j(U)q_n(h_j)\zeta=\zeta
\qquad(\zeta\in L_j,\ \text{all }j).}
\runinheading{Local transitivity.} On \(P_j\mathcal H_j\) extend the isometry \(q_n(h_j)P_j\zeta\mapsto P_j\zeta\) to a unitary on the finite-dimensional sum of the two spaces. There choose a self-adjoint logarithm with convention \(U=e^{iT}\) and set \(T\) equal to zero on the orthogonal complement. One element of \(D\) can realize the self-adjoint prescriptions simultaneously on these finite-dimensional spaces. For an irreducible representation this is the Glimm–Kadison unitary transitivity theorem \cite[Theorem~1]{glimm-kadison}.

For the simultaneous assertion write \(\pi=\bigoplus_j\pi_j\). By Schur's lemma \(\pi(A)''=\bigoplus_j\mathcal B(\mathcal H_j)\). Compression by the support projection of \(\pi(f_O(a))\) gives \(\bigoplus_j\mathcal B(P_j\mathcal H_j)\) as the strong closure of \(\pi(D)\) on the active space, by strong approximation with \(f_O(a)^{1/m}\) on both sides. Let \(P\) be the block sum of the projections onto the finite-dimensional prescribed spaces. For each blockwise self-adjoint \(T\ne0\), Kaplansky density gives an element \(B=B^*\in D\) satisfying the following bounds \cite[Theorem~4.3.3]{murphy}.

\JSdisplay{\begin{aligned}[c]
\left\lVert B\right\rVert &\le\left\lVert T\right\rVert ,\\
\left\lVert (T-\pi(B))P\right\rVert &<\left\lVert T\right\rVert /6 .
\end{aligned}}
For \(C=T-\pi(B)\) the element \(T'=CP+PC-PCP\) is self-adjoint, \(T'P=CP\), and \(\left\lVert T'\right\rVert \le3\left\lVert CP\right\rVert\). Iterating and summing the corrections in norm gives \(B_\infty\in D_{\mathrm{sa}}\) with \(\pi(B_\infty)P=TP\). The prescribed spaces are invariant under the chosen logarithm. Hence \(U=\exp(iB_\infty)\) gives the desired unitary. On the complements of \(P_j\) it acts as the identity.

\runinheading{Substitution in the factors.} Multiply both initial factors on the left by \(U\), preserving both initial products and norms. With \(k_n^0=h-H_n^0\) the new operator is \(k=Uk_n^0U^*\) since \(U\) commutes with \(b\). On the complement of \(1_{K_n}(a)\) the operators \(k_n^0\) and \(h\) agree, and \(q_n\) vanishes on \(K_n\). Hence for \(\xi\in E_j\) we have

\JSdisplay{\begin{aligned}[c]
g(\pi_j(k))\xi
 &=\pi_j(U)g(\pi_j(k_n^0))q_n(h_j)\xi\\
 &=\pi_j(U)q_n(h_j)g(h_j)\xi\\
 &=g(h_j)\xi .
\end{aligned}}
where the last equality uses \(g(h_j)\xi\in L_j\). The new remainder is supported on \(1_O(a)\). On this space \(a\) and \(UaU^*\) lie between \(\inf O\) and \(\sup O\). Thus

\JSdisplay{\left\lVert h-k\right\rVert \le\left\lVert H_n^0\right\rVert +\operatorname{len}(O)<1/n+\gamma .}
First \(\gamma\) and then \(1/n\) can be taken arbitrarily small. If \(g\) vanishes on \(I_\rho\), then \(g(k_n^0)=g(h)\) by Section~\hyperlink{j239}{8.1}. Since \(O\subset I_\rho\), the element \(U\) commutes with \(g(h)\). This also proves the global assertion outside the interval.

\hypertarget{j248}{}
\topic{Pure states and the faithful trace}
In particular, for finitely many prescribed pure states \(\omega_1,\ldots,\omega_m\) their GNS vectors give

\JSdisplay{\begin{aligned}[c]
\omega_j(H^2)&=0\qquad(1\le j\le m),\\
\tau(H^2)&>0 .
\end{aligned}}
We prove the strict inequality together with the norm bound for \(z\). Fix beforehand an open interval \(J'\Subset I_\rho\cap(c,R)\) at positive distance from \(c\). The intervals \(J\) from Section~\hyperlink{j246}{8.2} can all be chosen below \(J'\). In \(D'=\operatorname{her}(f_{J'}(a))\) there exists \(B=B^*\) with

\JSdisplay{\pi_j(B)L_j=0\quad(\text{all }j),\qquad [B,a]\ne0 .}
Here \(f_{J'}\) is again positive precisely on \(J'\). In one representation choose two unit vectors \(e,f\) in separated interior spectral intervals of \(J'\) orthogonal to \(1_{J'}(h_j)L_j\). If the list is empty, add any irreducible representation. Each such spectral subspace is infinite dimensional. Otherwise the faithful image of \(A\) would contain a nonzero compact operator. Its intersection with the compact operators would be a nonzero ideal, hence the whole unital image, giving a finite-dimensional representation of \(\mathcal Z\). By simultaneous transitivity from Section~\hyperlink{j247}{8.2} one can prescribe \(\pi_j(B)e=f\) and \(\pi_j(B)f=e\) in addition to zero on the test vectors. Then

\JSdisplay{\begin{aligned}[c]
&\langle[\pi_j(B),h_j]e,f\rangle\\
&\qquad=\langle h_j e,e\rangle-\langle h_j f,f\rangle\ne0 .
\end{aligned}}
In Section~\hyperlink{j247}{8.2} choose for \(\theta\downarrow0\) a remainder \(H^0_\theta\) with \(\left\lVert H^0_\theta\right\rVert <\theta^2\). Multiply the two factors together on the left by \(V_\theta=\exp(i\theta B)\). In every representation this unitary fixes both \(\xi\in E_j\) and \(g(h_j)\xi\). All column equations therefore persist. The supports in \(J\) and \(J'\) are separated. For the final remainder we obtain

\JSdisplay{\begin{aligned}[c]
H_\theta&=H^0_\theta+a-V_\theta aV_\theta^*,\\
H_\theta/\theta&\longrightarrow-i[B,a]\ne0,\\
\tau(H_\theta)&=0 .
\end{aligned}}
The trace equation follows from the product sums. Faithfulness of \(\tau\) gives a fixed \(d>0\) for small \(\theta\) with \(\tau(\lvert H_\theta\rvert)\ge d\left\lVert H_\theta\right\rVert\). Normalizing on the support preserves the lower bound. By \hyperlink{r90x0}{Lemma~1.2} there exists \(H_\theta=\Gamma(z_\theta)\) with \(z_\theta\in\operatorname{her}(\lvert H_\theta\rvert)\) and \(\left\lVert z_\theta\right\rVert ^2\le C_d\left\lVert H_\theta\right\rVert \to0\). From \(\pi_j(H_\theta)E_j=0\) we see that \(z_\theta,z_\theta^*\) also annihilate these vectors. This proves \hyperlink{r245x1}{Theorem~8.2}.

Equality even on this one vector would be equivalent to \(H=0\) in \(A\). For two factors with squared norms \(1/4\) this is still open.

\subsection{Analytic moments, support traces, and a common remainder}
\hypertarget{j155}{}
\phantomsection\label{ex155}
\topic{Example. Power moments and resolvents}
Taking $f_j$ in the following localization theorem to be powers and resolvent functions gives the following explicit values for $k=h-H$.

\runinheading{Moments and resolvents.} For any prescribed \(N\) the same \(k\) can satisfy for all exponents up to \(N\)

\JSdisplay{\begin{aligned}[c]
\tau(k^{2j+1})&=0,\\
\tau(k^{2j})&=\frac{R^{2j}}{2j+1}.
\end{aligned}}
At the same time for each point \(q>R\) in a prescribed finite list,

\JSdisplay{\tau\left((q1-k)^{-1}\right)
=\frac{1}{2R}\log\left(\frac{q+R}{q-R}\right).}
where the right-hand sides are the integrals for the uniform distribution on \([-R,R]\). For example, for \(N\ge4\) we have exactly \(\tau(k^2)=1/12\) and \(\tau(k^4)=1/80\).

\hypertarget{j169}{}
\topic{The left remainder can be eliminated completely}
Let \(A=\mathcal Z\), \(h=\iota_0(H)\), \(a=h_+\), \(b=h_-\), and \(R=1/2\). Fix \(0<c<R/2\) and \(0<r<c/(100R)\) as in Section~\hyperlink{j164}{12.7}. For the single open interval

\JSdisplay{\begin{aligned}[c]
J&=R(1-r,\,1-r/3),\\
P_J&=1_J(a),
\end{aligned}}
and \(c\le t\le R-c\) the left product equation holds on the entire complement of \(P_J\).

\begin{theorem}\leavevmode\label{r169x3}\hypertarget{r169x3}{}\ignorespaces
More generally we may prescribe \(J=R(\ell,u)\) provided that

\JSdisplay{\begin{gathered}[c]
\max(4/5,\,1-c/R)<\ell<u<1,\\
1-u<u-\ell .
\end{gathered}}
Let \(\varepsilon>0\), \(0<\eta<1\), and finitely many real analytic functions \(f_j\) on an open interval containing \([-R,R]\) be given. There is a single \(H=\Gamma(z)\) independent of \(t\) and there are factors \(v_t,w_t\in\overline{aAb}\) depending norm-continuously on \(t\) with

\JSdisplay{\begin{aligned}[c]
a&=v_tv_t^*+w_tw_t^*+H,\\
b&=v_t^*v_t+w_t^*w_t,\\
\left\lVert v_t\right\rVert ^2&=t,\qquad\left\lVert w_t\right\rVert ^2=R-t,\\
H&=P_J H P_J .
\end{aligned}}
Here \(z\in\operatorname{her}(\left\lvert H\right\rvert )\), \(\left\lVert z\right\rVert ^2<\varepsilon\), and

\JSdisplay{\begin{aligned}[c]
d_\tau(\left\lvert H\right\rvert )&<\eta\,\tau^{**}(P_J),\\
\tau^{**}(P_J)&=R(u-\ell).
\end{aligned}}
For \(k=h-H\) we have \(\tau(f_j(k))=\tau(f_j(h))\) for all \(j\). For every bounded Borel function \(g\) with \(g|_J=0\) we even have \(g(k)=g(h)\) in \(A^{**}\).

For the interval chosen at the outset the width is \(2Rr/3\) and the distance from \(R\) is \(Rr/3\). At prescribed distance \(Rs\) one can also attain width \((1+\xi)Rs\) for each \(\xi>0\) once \(\ell=1-(2+\xi)s\) satisfies the above lower bound. 
\end{theorem}
Section~\hyperlink{j174}{8.3} explains the strict width condition for the unitary rotation used here.

\hypertarget{j170}{}
\topic{Direct replacement of the lower factors}
In the normalized coordinates of Section~\hyperlink{j166}{12.7} let \(W=b/R\) and \(p=V(a/R)V^*\) be given, and let \(f_{\mathrm l}\) be the left part of \(\psi_1-\psi\). Put

\JSdisplay{\begin{aligned}[c]
\Phi&=\psi_0+\psi+f_{\mathrm l},\\
T&=\Phi(p)-\Phi(W).
\end{aligned}}
Below \(J_1\) and on \(J_1\) we have \(\Phi(s)=s\). Above \(\operatorname{supp}\psi\) and \(J_1\) we have \(\Phi=0\). The grid distances from Section~\hyperlink{j166}{12.7} give \(T=ETE\) with \(E=1_{(0,1-8r]}(W)\). Multiplying out gives

\JSdisplay{T=T_0+T_{\mathrm m}
       +f_{\mathrm l}(p)-f_{\mathrm l}(W).}
By the construction of Sections~\hyperlink{j147}{6.5} and \hyperlink{j151}{12.7} the operator \(T\) annihilates the fixed column of Section~\hyperlink{j148}{6.5}, has trace zero, and satisfies \(T/\theta\to[K_0+K_1,W]\ne0\) on a sufficiently fine grid. Thus the calculation of Section~\hyperlink{j152}{12.7} gives \textbf{one} factorization \(T=\Gamma(D)\) with \(D=EDE\) and \(D^*D\le\rho W^2\), \(\left\lVert D\right\rVert ^2=O(\theta)\), for arbitrarily small prescribed \(\rho>0\).

On \(E\) take the scalar rotation of \(((W-D^*D)^{1/2},D)\) from Section~\hyperlink{j153}{12.7} and on \(1-E\) take the previous factors. The differences of square roots and the inserted corrections lie in \(\mathcal K(\overline{bA})\), as in \hyperlink{r165x3}{Lemma~12.16}. In the folded model of Section~\hyperlink{j167}{8.4} this replaces the entire previous contribution \(T_0+T_{\mathrm m}+F_x\) by \(T\). Thus the change of the left sum is exactly

\JSdisplay{L_{\mathrm{new}}-L_{\mathrm{old}}
  =f_{\mathrm l}(p)-f_{\mathrm l}(W)-F_x .}
Without folding put \(F_x=0\). The right sum is \(W\), and the gap \(1-\sqrt{1-8r}>0\) gives both norm constraints as in Section~\hyperlink{j153}{12.7}. If Section~\hyperlink{j168}{12.7} has already been applied, use only its common conjugation on the right-hand side of \(J_*\) when transporting back. The new total error for the fixed \(h\) is then exactly the previous right error \(H_{\mathrm r}\). In particular, the spectral projection at the earlier perturbed value \(\lambda\) from Section~\hyperlink{j167}{8.4} again agrees with that of \(a\). The following sections choose the data to satisfy the prescribed trace tests simultaneously.

\hypertarget{j171}{}
\topic{Locating the final error}
\begin{proof}[Proof of \hyperlink{r169x3}{Theorem~8.3}]
 In the normalized module let \(\alpha=t/R\) and \(\beta=1-\alpha\). From \(1-u<u-\ell\) we obtain numbers ordered as follows,

\JSdisplay{\begin{gathered}[c]
\ell<e_0<e_1<e_2<m_1<m_2,\\
m_2<b_0<q_0<q_1<q_2<u,\\
1-b_0<m_2-m_1 .
\end{gathered}}
first moving \(m_1\) close to \(\ell\) and \(m_2,b_0\) close to \(u\). By the strict inequalities we may choose the grid factor \(d>1\) sufficiently close to one that

\JSdisplay{\begin{gathered}[c]
de_1<e_2,\quad e_0/d^2>\ell,\quad dq_2<u,\\
q_2/d^2>q_1,\qquad q_0/d>m_2 .
\end{gathered}}
Put \(M=1_{(m_1,m_2)}(W)\) and \(Q=1_{[q_0,1]}(W)\). For \(W\) the normalized module trace \(\sigma\) gives uniform distribution on \([0,1]\). The upper open cut above \(b_0\) has smaller trace than \(M\). As in Section~\hyperlink{j136}{6.4} strict comparison and unitary extension of an inner cut give a unitary \(S\) with

\JSdisplay{SQS^*\le M,\qquad S^2Q=-Q .}
The rotation is the identity outside the target interval and the upper source interval. We use the extension in \cite[Proposition~4.1]{rordam-winter}.

\runinheading{Lower factorization.} Choose a continuous function \(\phi\) with \(\phi(s)=s\) up to \(e_0\) and \(\phi(s)=0\) from \(e_1\) onward. Put \(\psi(s)=s-\phi(s)\) and

\JSdisplay{\begin{aligned}[c]
T_0&=\phi(p)-\phi(W),\\
T_1&=\psi(p)-\psi(W).
\end{aligned}}
For the module identification take \(p=e^{\theta K}p_n'e^{-\theta K}\) with \(p_n'\) from Section~\hyperlink{j147}{6.5} and skew-adjoint \(K\) from \((0.78,0.80)\) satisfying \([K,W]\ne0\). The column \(X\) from Section~\hyperlink{j148}{6.5} satisfies \(pX=WX\) and lies below \(e_0\) for \(p,W\). For \(E=1_{(0,e_2]}(W)\) the cut comparisons give

\JSdisplay{\begin{gathered}[c]
T_0X=0,\qquad T_0=ET_0E,\\
\sigma(T_0)=0 .
\end{gathered}}
For fixed small \(\theta>0\) and \(n\to\infty\) we have \(T_0\) converging in norm to \(e^{\theta K}We^{-\theta K}-W\). In turn, \(T_1\) tends to zero in norm since \(K\) commutes with \(\psi(W)\). The first limit divided by \(\theta\) tends to \([K,W]\ne0\) as \(\theta\downarrow0\). For small \(\theta\) and then sufficiently large \(n\) the calculation in Section~\hyperlink{j152}{12.7} gives

\JSdisplay{\begin{gathered}[c]
T_0=\Gamma(D),\qquad D=EDE,\\
\left\lVert D\right\rVert ^2\le C\theta,\qquad D^*D\le C'\theta W^2 .
\end{gathered}}
Here \(T_0X=0\) first gives \(s(\left\lvert T_0\right\rvert )\le C_0 W^2\) in the tracial representation. By \hyperlink{r90x0}{Lemma~1.2} we obtain \(D\in\operatorname{her}(\left\lvert T_0\right\rvert )\) since \(\sigma(\left\lvert T_0\right\rvert )/\left\lVert T_0\right\rVert\) is bounded below. The resulting order bound on \(D^*D\) holds in the algebra.

\runinheading{Upper sum.} Let \(\chi=\chi(W)\) be zero up to \(q_0\), one from \(q_1\) onward, and affine in between. With \(C_1=\chi(p-W)\chi=\chi T_1\chi\) put

\JSdisplay{\begin{aligned}[c]
A_1&=\chi(1-W)\chi,\quad B_1=\chi(1-p)\chi,\\
X_\beta&=f_\beta(W)-A_1-SB_1S^*,\\
Y_\beta&=W-X_\beta .
\end{aligned}}
Here \(f_\beta(s)=\beta s\) up to \(e_2\), equal to \(\beta\) from \(m_1\) onward, and affine in between. Since \(m_1>\beta\), we have \(\beta s\le f_\beta(s)\le\min(s,\beta)\). The two subtracted terms act in orthogonal regions \(Q,M\) and have norms at most \(1-q_0/d<\min(\beta,1-m_2)\). Hence \(0\le X_\beta\le\beta\). On \(Q\) we have \(Y_\beta=\alpha-(1-\chi^2)(1-W)\), and on \(M\) we have \(Y_\beta\le m_2-\beta+1-q_0/d<\alpha\). Outside \(Q+M\) we have \(Y_\beta=W-f_\beta(W)\le\alpha\). Altogether \(0\le Y_\beta\le\alpha\).

Form \(G=(W-D^*D)^{1/2}\), \(Z=G-W^{1/2}\), and in the module algebra

\JSdisplay{\begin{aligned}[c]
x_t&=Y_\beta^{1/2}+\sqrt\alpha\,Z+\sqrt\beta\,D,\\
y_t&=SX_\beta^{1/2}+\sqrt\beta\,Z-\sqrt\alpha\,D .
\end{aligned}}
On \(E\) this is again the rotation of \((G,D)\). For \(\left\lVert D\right\rVert <\sqrt{c/(R-c)}(1-\sqrt{e_2})\) both norm bounds hold. On \(1-E\) they follow from \(X_\beta,Y_\beta\). With \(L=x_tx_t^*+y_ty_t^*\), multiplication as in Section~\hyperlink{j153}{12.7} gives

\JSdisplay{\begin{aligned}[c]
x_t^*x_t+y_t^*y_t&=W,\\
p-L&=T_1-C_1+SC_1S^* .
\end{aligned}}
The right sum has norm one, forcing both norm equalities. All factors depend norm-continuously on \(t\). The remainder has trace zero and norm at most \(3\left\lVert T_1\right\rVert\).

The remainder vanishes below \(e_0/d\) and on the \(W\) cut from \(q_2\) upward. This cut lies in the \(p\) cut from \(q_2/d\) upward, which in turn lies in the \(W\) cut from \(q_2/d^2>q_1\) upward. There \(\chi\) also acts as the identity on the ranges of \(T_1\). Thus after transport back the remainder is supported on the fixed compact interval

\JSdisplay{R[e_0/d^2,\,dq_2]\ \subset\ J}
for \(a\). As in Section~\hyperlink{j166}{12.7} the strict gaps give the support assertions also in the universal bidual.

\hypertarget{j172}{}
\topic{Trace tests and a small self-commutator in the same interval}
On \(M\) the final product of the second factor is \(\beta M-T\) with \(T=SA_1S^*\). Choose \(S\) inside the target interval as in Section~\hyperlink{j156}{12.7} so that for real continuous \(g\), condition \([T,g(W)]=0\) already implies constancy of \(g\) on \((m_1,m_2)\). The choice there uses only the open target interval and \(0\ne T\) in the associated hereditary subalgebra. Multiplying the second factor on the left by the unitary \(U(s)\) from Section~\hyperlink{j157}{12.7} gives

\JSdisplay{L(s)=L+T-U(s)TU(s)^* .}
For fixed small \(\theta\) the common limit of \(p,L\) as \(n\to\infty\) is \(p_\theta=e^{\theta K}We^{-\theta K}\). Its restriction to \(M\) is \(W\). After removing affine dependencies, the derivative of the prescribed traces has there the same invertible Gram matrix as in Section~\hyperlink{j157}{12.7}. The inverse function theorem in the contraction form used there gives \(s\to0\) satisfying all required trace equalities. The change lies in \(M\). Transporting back from \(\sqrt R\,x_t,\sqrt R\,U(s)y_t\) to \(\overline{aAb}\) gives the factors, with remainder in \(J\) of arbitrarily small norm.

Inside \(J\) choose an open interval around the compact error support with closure still in \(J\). By \hyperlink{r161x2}{Lemma~8.6} common unitary left multiplication there reduces the support trace of the error below \(\eta\tau^{**}(P_J)/2\). In a separate subinterval of \(J\) with trace less than \(\eta\tau^{**}(P_J)/2\) insert the common rotation \(e^{-\rho K'}\) from Section~\hyperlink{j162}{12.7}. For \(\rho\downarrow0\) the first error can already be chosen smaller than \(\rho^2\). Hence the total error \(H\) satisfies \(H/\rho\to[K',a]\ne0\) in norm and \(\tau(H)=0\). Applying \hyperlink{r90x0}{Lemma~1.2} gives \(H=\Gamma(z)\) with \(z\in\operatorname{her}(\left\lvert H\right\rvert )\) and \(\left\lVert z\right\rVert ^2<\varepsilon\). Both rotations are supported in the interior of \(J\). For sufficiently small errors the compressed spectra also stay in \(J\). On the complement \(k=h\), giving the Borel calculus in \hyperlink{r169x3}{Theorem~8.3}.
\end{proof}

\hypertarget{j173}{}
\topic{Changes possible below the final error}
\begin{theorem}\leavevmode\label{r173x0}\hypertarget{r173x0}{}\ignorespaces
Fix also a compact interval \(K'\subset(4R/5,R\ell)\) with nonempty interior and \(\zeta>0\). The base factors \(v_t,w_t\) and upper remainder \(H\) in \hyperlink{r169x3}{Theorem~8.3} can be chosen so that there is some \(\delta>0\) with the following property. For every \(C=C^*\in A\) with

\JSdisplay{\begin{gathered}[c]
P=1_{K'}(a),\qquad C=PCP,\\
\left\lVert C\right\rVert <\delta
\end{gathered}}
the condition \(\tau(C)=0\) is necessary and sufficient for the following change. With the same \(H\) there exist \(v=v_{t,C}\) and \(w=w_{t,C}\) in \(\overline{aAb}\) depending norm-continuously on \(t\) such that

\JSdisplay{\begin{aligned}[c]
vv^*+ww^*&=a-H+C,\\
v^*v+w^*w&=b,\\
\left\lVert v\right\rVert ^2&=t,\qquad \left\lVert w\right\rVert ^2=R-t .
\end{aligned}}
Each new factor has distance less than \(\zeta\) from its base factor uniformly in \(t\).
\end{theorem}

\begin{proof}
 Necessity follows by taking traces of both product sums. For the converse replace \(T_0\) in the coordinates of Section~\hyperlink{j171}{8.3} by

\JSdisplay{T_C=T_0+VCV^*/R .}
For a sufficiently fine grid the additional term is supported on \(E\). Moreover, \(T_C X=0\) since the \(p\) spectral support of the addition lies above \(4/5\) and that of \(X\) below it. For fixed small \(\theta\) choose \(n\) large and then \(\delta\) sufficiently small relative to \(R\theta\) that \(\sigma(\left\lvert T_C\right\rvert )/\left\lVert T_C\right\rVert\) is uniformly bounded away from zero. This follows from \(\sigma(\left\lvert T_0\right\rvert )\ge c_0\theta\), \(\left\lVert T_0\right\rVert =O(\theta)\), and the triangle inequality for the tracial norm. Since \(\sigma(T_C)=0\), the calculation of Section~\hyperlink{j171}{8.3} gives

\JSdisplay{\begin{gathered}[c]
\Gamma(D_C)=T_C,\quad D_C=ED_CE,\\
D_C^*D_C\le C_2\theta W^2,\\
\left\lVert D_C\right\rVert \le C_3\sqrt\theta .
\end{gathered}}
with the same constants for every indicated \(C\). Substitute \(D_C\) into the formulas for \(x_t,y_t\). This changes the left sum by exactly \(VCV^*/R\). The adjustments of Section~\hyperlink{j172}{8.3} can be the same for all \(C\) because the change lies below their support. The corrections \(D_C,D\) differ by at most \(2C_3\sqrt\theta\). For the two square roots,

\JSdisplay{\left\lVert G_C-G\right\rVert \le\left\lVert D_C^*D_C-D^*D\right\rVert ^{1/2}.}
so the distance between factors after rescaling is also \(O(\sqrt{R\theta})\). Choosing \(\theta\) gives the required proximity. The trace tests of Section~\hyperlink{j169}{8.3} are chosen for the base pair. For a prescribed \(C\) the trace distribution on \(K'\) is given by the actual sum \(a+C\) inserted there.
\end{proof}

\runinheading{Eigenvalue test.} On an arbitrarily short subinterval of \(K'\) we may replace \(a\) by a Lebesgue-measure-preserving fold \(g(a)\) from Section~\hyperlink{j167}{8.4}. For \(C=g(a)-a\) we have \(\tau(C)=0\) and \(\left\lVert C\right\rVert <\delta\). The two models with \(C\) and \(0\) then even have identical full trace measures. Choose a fixed separable representation with eigenvectors for a countable dense set of values of \(a\) in \(K'\) by state extensions as in Section~\hyperlink{j167}{8.4}. The fold can create an interior eigenvalue \(\lambda\) outside the countable point spectrum of \(\pi(a)\) even for arbitrarily small \(\delta\). Returning to the base factors removes this eigenvalue exactly. Both pairs have the same norms, right sum, and upper remainder.

\runinheading{A norm-continuous path removes the additional eigenvalue.} For this fold the two factor pairs are connected by a path norm-continuous in \((s,t)\). The right product equation, both norm constraints, and the finite list of trace equalities with \(h\) hold throughout the path. The endpoint models have the same full trace measure.

For \(0\le s\le1\) insert \(D_s=(1-s)D+sD_C\) in the lower cut. The bounds \(D_s^*D_s\le C_2\theta W^2\) and \(\left\lVert D_s\right\rVert \le C_3\sqrt\theta\) follow from the triangle inequality on vectors. The left sum interpolates according to the identity

\JSdisplay{\begin{aligned}[c]
\Gamma(D_s)&=(1-s)\Gamma(D)+s\Gamma(D_C)\\
           &\quad-s(1-s)\Gamma(D_C-D)
\end{aligned}}
Before matching traces its distance from linear interpolation of the two endpoint sums is therefore \(O(\theta)\) in normalized coordinates. On \(M\) the final product of the second factor satisfies \(\beta M-T\) throughout. The local inverse function theorem of Section~\hyperlink{j172}{8.3} thus gives continuous trace corrections on \(M\) uniformly small for small \(\theta\) and large \(n\). At both ends of the path the same correction is admissible. Indeed, each upper rotation gives the same full trace measure at both ends since the fold is below it. Uniqueness of the small solution gives the same parameter there. After the common unitaries of Section~\hyperlink{j172}{8.3} the path therefore joins precisely the stated pairs. Taking \(\theta\) sufficiently small keeps the entire factor path within the prescribed distance \(\zeta\) from the base pair.

\hypertarget{j174}{}
\topic{Moving the final interval to the boundary}
The width condition \(1-u<u-\ell\) is sharp for the transport with interior margins used in Section~\hyperlink{j171}{8.3}. If \(S\) carries the entire cut \(Q=1_{[q_0,1]}(W)\) with \(q_0<u\) into an interior subinterval \(M\) of \((\ell,u)\), taking traces gives

\JSdisplay{\begin{aligned}[c]
1-u&<\sigma(Q)=1-q_0,\\
\sigma(Q)&\le\sigma(M)<u-\ell .
\end{aligned}}
The converse choice of intervals is in Section~\hyperlink{j171}{8.3}. The necessity concerns this rotation.

\runinheading{Distance between the actual factors.} Let \(Q_b=1_{\{R\}}(b)\) in the universal bidual. This projection is nonzero, as is seen by extending evaluation at \(R\) to a state on \(A\). The second factor in the construction satisfies

\JSdisplay{\begin{gathered}[c]
w_t Q_b=P_J w_t Q_b,\\
Q_b w_t^*w_t Q_b=(R-t)Q_b .
\end{gathered}}
since in Section~\hyperlink{j171}{8.3} we have \(X_\beta Q_b=\beta Q_b\), the lower correction factor vanishes there, and \(SQ_bS^*\le M\). The module modification of Section~\hyperlink{j172}{8.3} preserves \(M\). After transport back, \(M\) lies in the \(a\) spectral subspace for \(J\), also preserved by the final common unitaries. The two equations persist after the change in Section~\hyperlink{j173}{8.3}.

For two disjoint admissible intervals \(J_1,J_2\) and their factors \(w_t^{(1)},w_t^{(2)}\) we therefore have in the original \(A^{**}\)

\JSdisplay{\left\lVert (w_t^{(1)}-w_t^{(2)})Q_b\right\rVert 
      =\sqrt{2(R-t)} .}
The cross products vanish by orthogonality of the ranges. If the intervals approach \(R\) arbitrarily closely and all lie strictly below it, each fixed interval is disjoint from all sufficiently late intervals. For fixed \(0<t<R\) in the chosen parameter range the resulting sequence of second factors has no norm-convergent subsequence even when the remainder norms tend to zero.

\hypertarget{j163}{}
\topic{A fixed support for the entire sequence and its powers}
\begin{corollary}\leavevmode\label{r163x0}\hypertarget{r163x0}{}\ignorespaces
Fix the same \(c,r,\eta\) together with a sequence of admissible analytic functions \(f_j\) and real numbers \(\lambda_j>R\). There are models \(k_n=h-\Gamma(z_n)\) from \hyperlink{r169x3}{Theorem~8.3} with \(\left\lVert z_n\right\rVert ^2<2^{-n}\) and \textbf{a single} \(e\in\operatorname{her}(a)_+\). For \(D=\operatorname{her}(e)\) and \(p_e=s(e)\) we have

\JSdisplay{\begin{gathered}[c]
p_e\le P_r,\qquad d_\tau(e)<\eta m_r,\\
z_n\in D,\qquad k_n^j-h^j\in D\\
(1\le j\le n).
\end{gathered}}
and also, for \(1\le j\le n\) with \(G_j(x)=(\lambda_j1-x)^{-1}\),

\JSdisplay{\begin{aligned}[c]
G_j(k_n)-G_j(h)&\in D,\\
\tau(f_j(k_n))&=\tau(f_j(h)).
\end{aligned}}
On the range of the fixed projection \(E=1-p_e\) in \(A^{**}\) we have for \(1\le j\le n\) the exact equality

\JSdisplay{\begin{aligned}[c]
k_n^j E&=h^j E,\\
E k_n^j&=E h^j .
\end{aligned}}
\end{corollary}

\begin{proof}
 Put \(\eta_n=\eta 2^{-n}/(4n)\) and apply \hyperlink{r169x3}{Theorem~8.3} for \(f_1,\ldots,f_n\). Write \(H_n=h-k_n\). For each \(n\) use the following at most \(2n\) self-adjoint coefficients,

\JSdisplay{\begin{aligned}[c]
\mathcal B_n={}&\{1,h,\ldots,h^{n-1}\}\\
 &{}\cup\{G_i(h):1\le i\le n\}.
\end{aligned}}
and enumerate all positive elements \(Y=B H_n^2 B\) for \(B\in\mathcal B_n\) as \(Y_1,Y_2,\ldots\). Their norm-convergent weighted average

\JSdisplay{e=\sum_{m\ge1}2^{-m}\frac{Y_m}{1+\left\lVert Y_m\right\rVert }}
has support equal to the supremum of their supports in \(A^{**}\). Each \(B\) commutes with \(P_r\). Polar decomposition of \(H_nB\) gives \(d_\tau(Y)\le d_\tau(\left\lvert H_n\right\rvert )\) since its left support is dominated by \(s(\left\lvert H_n\right\rvert )\). Hence

\JSdisplay{d_\tau(e)\le m_r\sum_{n\ge1}2n\eta_n<\eta m_r .}
From \(Y E=0\) we obtain \(H_n B E=0\). Using \(B=1\) gives \(\operatorname{her}(\left\lvert H_n\right\rvert )\subset D\) and hence \(z_n\in D\). For \(j\le n\) the telescoping sum gives

\JSdisplay{\begin{aligned}[c]
&(k_n^j-h^j)E\\
&\quad{}=-\sum_{i=0}^{j-1} k_n^{j-1-i}H_n h^i E=0 .
\end{aligned}}
and the resolvent identity similarly gives

\JSdisplay{\begin{aligned}[c]
&(G_j(k_n)-G_j(h))E\\
&\quad=-G_j(k_n)H_n G_j(h)E=0 .
\end{aligned}}
Since the differences are self-adjoint, they belong to \(A\cap p_e A^{**}p_e=D\). For the two factors \(v_{n,t},w_{n,t}\) of model number \(n\), condition \(H_nE=0\) alone gives, for every \(n,t\), the exact equation

\JSdisplay{(v_{n,t}v_{n,t}^*+w_{n,t}w_{n,t}^*)E=aE .\qedhere}
\end{proof}

\subsection{Additional spectral constraints and an eigenvalue example}
\hypertarget{j158}{}
\topic{The remaining scalar equation}
\runinheading{An exact test for the original element.} Fix \(0<t<R\). Consider all \(k\) with \(k_-=h_-\) for which two directed factors with squared norms \(t,R-t\) represent both sign parts and \(\tau(k^2)=\tau(h^2)\). On this class,

\JSdisplay{\begin{aligned}[c]
\left\lVert k-h\right\rVert _{2,\tau}^2
   &=2\bigl(\tfrac1{12}-\tau(hk)\bigr),\\
\sup_k\tau(hk)&=\tfrac1{12}.
\end{aligned}}
where the identity follows by multiplication, and \hyperlink{r169x3}{Theorem~8.3} gives \(k\to h\) in norm within this class. By faithfulness of the trace the supremum is attained exactly when the two factors with these norms represent the original \(h\) exactly.

The parameter from Section~\hyperlink{j157}{12.7} also shows which two trace constraints occur together here. For the test function \(f(x)=x^2\) and every \(\eta\in[0,1]\) we obtain a model \(k_\eta\) with the same norm constraints and

\JSdisplay{\tau(h(k_\eta-h))
   =-\frac{\eta}{2}\left\lVert k_\eta-h\right\rVert _{2,\tau}^2 .}
At \(\eta=0\) we attain \(\tau(hk_0)=\tau(h^2)\) exactly and at \(\eta=1\) we attain \(\tau(k_1^2)=\tau(h^2)\) exactly. Both equations for \textbf{the same} model would give \(k=h\).

\runinheading{Limit of the local change.} In normalized coordinates let \(P_1=1_{(1-9r,1-8r)}(W)\). Every unitary \(u\) with \(u-1\in D_M\) satisfies \(P_1(p-L(u))P_1=P_1 H P_1\) since the intervals of \(P_1\) and \(M\) are disjoint. With \(A_1'=[K_1,W]\ne0\), for the chosen initial construction,

\JSdisplay{\begin{aligned}[c]
\left\lVert P_1 H P_1\right\rVert &=\theta\left\lVert A_1'\right\rVert +O(\theta^2),\\
\inf_{u-1\in D_M}\left\lVert p-L(u)\right\rVert 
 &=\theta\left\lVert A_1'\right\rVert +O(\theta^2).
\end{aligned}}
where the infimum ranges over the stated unitaries. The upper bound comes from \(u=1\). Thus this local change can attain all prescribed traces while the leading part of the operator error persists.

\runinheading{Error for other spectral functions.} If the test list contains every power up to \(N\) let \(P\) be any polynomial of degree at most \(N\). For every function \(g\) continuous on \([-R,R]\) we have, with \(e_P=\sup_{u\in\overline O_r}\left\lvert g(u)-P(u)\right\rvert\),

\JSdisplay{\begin{aligned}[c]
\left\lvert \tau(g(k))-\tau(g(h))\right\rvert 
 &\le 2\tau(P_r)e_P,\\
\tau(P_r)&=47r/6 .
\end{aligned}}
since contributions cancel on \(1-P_r\). On \(P_r\) the polynomial compressions also have the same trace, and the norms of the two differences with \(P\) are bounded by the supremum on \(\overline O_r\).

\hypertarget{j159}{}
\topic{Best local error in \(2\)-norm}
Fix all initial data from Section~\hyperlink{j156}{12.7} including \(H=p-L_0\). Allow the unitaries \(u\) to vary arbitrarily in the group \(u-1\in D_M\). In the faithful tracial representation put

\JSdisplay{\begin{aligned}[c]
H_\perp&=H-MHM,\\
B_0&=T-MHM,\qquad \sigma(M)=3r .
\end{aligned}}
For a self-adjoint operator \(Y\) in the finite factor corner \(M\pi_\sigma(B)''M\) denote by \(q_Y\) the increasing quantile function of its spectral distribution with respect to \(\sigma_M=\sigma|_{M\pi_\sigma(B)''M}/(3r)\). The attainable distance has the exact formula

\JSdisplay{\begin{aligned}[c]
&\inf_u \left\lVert p-L(u)\right\rVert _{2,\sigma}^2\\
&\quad=\left\lVert H_\perp\right\rVert _{2,\sigma}^2\\
&\qquad+3r\int_0^1 \left\lvert q_T(s)-q_{B_0}(s)\right\rvert ^2\,ds .
\end{aligned}}
Indeed, \(p-L(u)=H_\perp+(uTu^*-B_0)\). The two summands are orthogonal in the tracial Hilbert space. The compressions of the admissible unitaries are dense in the unitary group of the factor corner for the \(2\)-norm since \(D_M\) is strongly dense in this corner. For a unitary in the corner use Kaplansky density to approximate a bounded self-adjoint logarithm strongly by uniformly bounded self-adjoint elements of \(D_M\), then exponentiate.

For the remaining distance in the factor corner use the quantile formula for unitary orbits \cite{hiai-nakamura}. In the present \(L^2\) case it follows directly. After a common scalar shift both operators are positive. Their spectral projections \(P,Q\) satisfy \(\sigma_M(PQ)\le\min(\sigma_M(P),\sigma_M(Q))\). Integrating the upper spectral cuts twice bounds the trace of the product by the integral of the similarly ordered quantiles. Conversely, split both spectra into ordered quantile pieces of trace \(2^{-n}\), splitting atomic spectral projections in the diffuse factor corner when necessary. A unitary pairs corresponding projections. The piecewise quantile means approximate both operators in \(2\)-norm. Expanding the squared distance gives the formula.

Thus the local change has infimum zero precisely when \(H=MHM\) and \(T,B_0\) have the same spectral distribution in the corner. Exact removal by such a change requires \(B_0=uTu^*\) for an admissible unitary and \(H=MHM\). For the fixed test in Section~\hyperlink{j152}{12.7} the quantity \(P_1H_\perp P_1\) is already nonzero to first order in \(\theta\).

\hypertarget{j161}{}
\topic{A local unitary adjustment with small error support}
For an open interval \(L\) write \(D_L=\operatorname{her}(\phi_L(a))\), where \(\phi_L\ge0\) is continuous and positive precisely on \(L\). Let \(J\subset(\ell,u)\) be a compact interval with \(0<\ell<u<R\). Write \(D=D_{(\ell,u)}\), \(p=1_{(\ell,u)}(a)\), and \(\mu=\tau^{**}(p)\). Let \(a'\in A_+\) satisfy

\JSdisplay{\begin{aligned}[c]
B&=a'-a=P_J B P_J,\\
P_J&=1_J(a).
\end{aligned}}
\begin{lemma}\leavevmode\label{r161x2}\hypertarget{r161x2}{}\ignorespaces
For each \(0<\gamma<1\) and all sufficiently small \(\left\lVert B\right\rVert\) there is a unitary \(U\in1+D\) satisfying \(U\to1\) for \(\left\lVert B\right\rVert \to0\). For \(H_0=a-U^*a'U\) we have

\JSdisplay{H_0=pH_0p,\qquad d_\tau(\left\lvert H_0\right\rvert )<\gamma\mu .}
\end{lemma}

\begin{proof}
 Choose \(\max J<v<u\) with \(\tau^{**}(1_{(v,u)}(a))<\gamma\mu/4\). Let \(g\) vanish outside \((\ell,u)\), equal \(t-\ell\) on \([\ell,v]\), and decrease affinely on \([v,u]\), with \(g(u)=0\). Put \(y=g(a)\) and \(y'=g(a')\). For \(\left\lVert B\right\rVert\) smaller than the distance from \(J\) to the complement of \((\ell,v)\), both compressed spectra on \(P_J\) stay in \((\ell,v)\). On \(1-P_J\) the operators agree. Thus

\JSdisplay{y'-y=B,\qquad y,y'\in D .}
Here \(B\) belongs to \(D\) since a continuous cutoff in \((\ell,u)\) equals one on \(J\). For the normalized trace on \(p\) the distribution of \(y\) is uniform on \([0,v-\ell]\). Both affine branches map the lengths \(v-\ell\) and \(u-v\) linearly onto the same interval.

The local equation in Section~\hyperlink{j22}{12.3} gives a fixed \(d\in D_+\) and unitaries \(U=U(y')\in1+D\) with

\JSdisplay{\begin{gathered}[c]
U\longrightarrow1,\qquad d_\tau(d)>(1-\gamma/2)\mu,\\
(U^*y'U-y)d=0 .
\end{gathered}}
To apply Section~\hyperlink{j22}{12.3} put \(L_0=v-\ell\), \(N=m^2\), and \(x=N(y/L_0-(1-1/N)1)_+\). Then \(d_\tau(x)=\mu/N\), the normalized distribution of \(x\) on its support is uniform, and \(D\cong M_N(\operatorname{her}(x))\) by Sections~\hyperlink{j14}{12.1} and \hyperlink{j22}{12.3} \cite{bassi,coward-elliott-ivanescu}. The diagonal operator there with spectrum on \([0,L_0]\) has the same positive spectral cut classes as \(y\). By \cite{robert-santiago} a fixed unitary change of basis moves \(y\) into the neighborhood of the local equation. The support of \(d\) constructed there has trace \(\mu(1-1/m)(1-\delta)\). Taking large \(m\) and small \(\delta>0\) gives the assertion for \(y,y'\).

To return to the original coordinate put \(F=1_{(v,u)}(a)\) and, in \(pA^{**}p\),

\JSdisplay{C=(a-\ell 1)p-y,\qquad C=FCF .}
The same equation for \(a',y'\) has the same \(C\) on the right since \(y'-y=a'-a\). Hence on \(p\),

\JSdisplay{\begin{aligned}[c]
U^*a'U-a
  &=(U^*y'U-y)\\
  &\quad+U^* C U-C .
\end{aligned}}
The first summand annihilates \(d\) on both sides and has support trace less than \(\gamma\mu/2\). Each of the next two terms has support trace at most \(\tau^{**}(F)\). The support trace of a sum of self-adjoint operators is at most the sum of their support traces. On \(1-p\) the difference vanishes. This proves the lemma.
\end{proof}

\hypertarget{j167}{}
\phantomsection\label{ex167}
\topic{Equal full trace measures and different eigenvalues}
The second interval \(J'=(1-10r,1-9r)\) contains a fixed open subinterval \(J_{\mathrm{f}}\) with closure in \(J'\) on which the factors are still the two multiples of \(W^{1/2}\). Choose it at positive distance from \(1-9r\) and take the grid factor in Section~\hyperlink{j166}{12.7} sufficiently close to one. The cut supports neither \(d_{\mathrm{m}}\) nor the change on \(M\). First let \(s_0\) lie in the interior of \(J_{\mathrm{f}}\).

Choose a length \(\delta>0\) small enough that all intervals below lie in the chosen subinterval. For \(1/12\le x\le1/6\) put \(q_x=s_0-\delta x\). On \([q_x,q_x+\delta]\) define a continuous function by

\JSdisplay{g_x(q_x+\delta y)=q_x+\delta\,g_0(y).}
and outside that interval take \(g_x\) to be the identity. The graph of \(g_0\) is the polygonal line through

\JSdisplay{(0,0),\quad(1/3,1),\quad(2/3,0),\quad(1,1).}
Each branch maps its third linearly onto \([0,1]\). Thus \(g_x\) preserves Lebesgue measure. For \(F_x=g_x(W)-W\) direct integration and \(g_x(s_0)=s_0+2\delta x\) give

\JSdisplay{\begin{aligned}[c]
\sigma(F_x)&=0,\qquad \left\lVert F_x\right\rVert =2\delta/3,\\
\sigma_{s(\left\lvert F_x\right\rvert )}(\left\lvert F_x\right\rvert )&=\delta/3 .
\end{aligned}}
In the last line the trace is normalized on the support. By \hyperlink{r90x0}{Lemma~1.2} there exists \(\Gamma(d_x)=F_x\) with \(d_x\in\operatorname{her}(\left\lvert F_x\right\rvert )\) and \(\left\lVert d_x\right\rVert ^2\le 2C_{1/2}\delta/3\). For small \(\delta\), applying \hyperlink{r165x3}{Lemma~12.16} gives the left sum \(L_x=L+F_x\) with the same critical norms and the same right sum \(W\) for all \(t\). On the interval in question precisely \(W\) is replaced by \(g_x(W)\). In particular,

\JSdisplay{\sigma(f(L_x))=\sigma(f(L))}
for every bounded Borel function \(f\) with the trace on the module support. The new term \(-F_x\) in the left error has trace zero and stays at positive distance from \(J_*/R\). Take for example \(\delta\le\theta^2\). The same initial value of \(L\) and the same length \(\delta\) then work for the whole family.

\runinheading{Keeping the representation and eigenvalue fixed.} Choose a countable dense set \(S_0\) in \(J_{\mathrm{f}}\). For each \(s\in S_0\) extend evaluation at \(s\) on \(C^*(1,b/R)\) to a state on \(A\). In the corresponding GNS representation the cyclic unit vector is an eigenvector of \(b/R\) at \(s\) since the state vanishes on \((b/R-s1)^2\). The direct sum \(\pi\) of these representations is separable. Choose a nonempty open \(J_{\mathrm{e}}\Subset J_{\mathrm{f}}\). Except for the countable set of eigenvalues of \(\pi(a)\) any value \(\lambda\in R J_{\mathrm{e}}\) can be prescribed.

For each sufficiently small \(\delta>0\) choose \(s_0\in S_0\) and \(x\) with

\JSdisplay{\begin{gathered}[c]
\lambda/R-\delta/3<s_0<\lambda/R-\delta/6,\\
x=(\lambda/R-s_0)/(2\delta).
\end{gathered}}
We have \(1/12<x<1/6\) and \(R g_x(s_0)=\lambda\). By the distance of \(J_{\mathrm{e}}\) to the boundary of \(J_{\mathrm{f}}\) the same upper bound for \(\delta\) works at all these values. Let \(\xi\) be the unit vector for the chosen \(s_0\). Extending the module unitary in the bidual makes \(\pi^{**}(V^*)\xi\) a unit vector. For the transported left sum \(a_\lambda=R V^*L_x V\) its eigenvalue is \(\lambda\).

A common unitary modification of both factors conjugates the left sum. With \(E_\lambda(y)=1_{\{\lambda\}}(y)\) the following sharp bound holds for every unitary \(U\in A^{**}\),

\JSdisplay{\left\lVert E_\lambda(Ua_\lambda U^*)-E_\lambda(a)\right\rVert =1 .}
since in \(\pi\) the first projection maps to a nonzero projection and the second to zero. The difference of two projections has norm at most one. Each unitary equivalence class among the \(a_\lambda\) contains at most countably many parameters since their images in the fixed representation have the same point spectrum. Thus there are continuum many distinct classes. If needed, retain the representative for a prescribed \(\lambda\) when choosing classes.

\hypertarget{j144}{}
\phantomsection\label{ex144}
\topic{Two models determine the functional calculus of the original element}
\begin{corollary}\leavevmode\label{r144x0}\hypertarget{r144x0}{}\ignorespaces
For fixed \(t\) there are two elements \(k_1,k_2\) from \hyperlink{r169x3}{Theorem~8.3}, both arbitrarily close to \(h\), and a continuous function \(0\le\zeta\le1\) on \([-R,R]\) such that for every continuous \(g\)

\JSdisplay{\begin{aligned}[c]
g(h)={}&((1-\zeta)g)(k_1)\\
       &+(\zeta g)(k_2).
\end{aligned}}
Both summands are functions of \(h\) and commute. The same formula holds in the bidual for every bounded Borel function \(g\). In particular, \(g(x)=x\) and the two elements \(k_i\), each represented exactly by two factors, recover the prescribed \(h\).
\end{corollary}

\begin{proof}
 Use the windows of §~\hyperlink{j140}{12.7} with \(r_1=r\) and \(r_2=r/100\). The two window sets \(O^{(1)},O^{(2)}\) have disjoint closures because \(17/100<1/4\). Choose \(\zeta=1\) on the first closed set and \(\zeta=0\) on the second, with continuous transitions. Each of the two functions on the right vanishes on the error window of the element to which it is applied. Thus \hyperlink{r169x3}{Theorem~8.3} identifies the two summands exactly with \(((1-\zeta)g)(h)\) and \((\zeta g)(h)\).
\end{proof}

\runinheading{A sequence with disjoint errors in every representation.} Choose \(r_n=r\,100^{1-n}\) and arbitrary \(\varepsilon_n\downarrow0\). By \hyperlink{r169x3}{Theorem~8.3} we have \(k_n\to h\) in norm. For every nondegenerate representation \(\pi\) on a Hilbert space the projections

\JSdisplay{P_n=1_{O^{(n)}}(\pi(h))=1_{O^{(n)}}(\pi(k_n))}
are pairwise orthogonal. For \(\Delta_n(g)=g(\pi(k_n))-g(\pi(h))\) and every vector \(\xi\) it follows that

\JSdisplay{\begin{gathered}[c]
\Delta_n(g)=P_n\Delta_n(g)P_n,\\
\sup_{\left\lVert g\right\rVert _\infty\le1}\left\lVert \Delta_n(g)\xi\right\rVert \le2\left\lVert P_n\xi\right\rVert ,\\
\sum_n\sup_{\left\lVert g\right\rVert _\infty\le1}\left\lVert \Delta_n(g)\xi\right\rVert ^2
\le4\left\lVert \xi\right\rVert ^2 .
\end{gathered}}
The suprema range over all bounded Borel functions. The first equation follows by Borel calculus on the common complement, and equality of the projections follows by using the indicator of the complement. Thus even the full bounded Borel calculus converges on every vector uniformly over the unit ball of functions. For the vector state of a unit vector the total variation distances between spectral measures are summable since each individual distance is at most \(2\left\lVert P_n\xi\right\rVert ^2\).

\subsection{Replacement on two supports and estimates in the original norm}
\hypertarget{j203}{}
\topic{A correction on two coupled regions}
On the upper region of Section~\hyperlink{j171}{8.3} the factors are \(x=Y^{1/2}\) and \(y=SX^{1/2}\). On the lower cut \(E=1_{(0,e_2]}(W)\), Section~\hyperlink{j171}{8.3} uses its separate construction. The projection \(E\) reduces \(X,Y,S\) and is orthogonal to \(P+P'\). On the upper region we have

\JSdisplay{\begin{aligned}[c]
A_1&=\chi(1-W)\chi,\\
B_1&=\chi(1-p)\chi,\\
X&=f_\beta(W)-A_1-SB_1S^*,\\
Y&=W-X .
\end{aligned}}
The element \(f_\beta\) equals \(\beta\) on both \(M\) and \(Q\). On \(P\) we have \(YP=\alpha P\). On \(M\) the element \(Y\) stays away from both bounds \(0,\alpha\). Indeed,

\JSdisplay{\begin{aligned}[c]
&(m_1-\beta)M\le MYM\\
&\quad{}\le(m_2-\beta+\left\lVert B_1\right\rVert )M<\alpha M .
\end{aligned}}
The element \(X\) also admits small changes on both cuts. For some \(\mu>0\) we have in operator order

\JSdisplay{\begin{gathered}[c]
X\ge \mu(P+P'),\\
\beta 1-X\ge \mu(P+P'),\\
Y\ge \mu(P+P'),\qquad 
\alpha 1-Y\ge \mu P'.
\end{gathered}}
For the second inequality \(1-W\) on \(P\) gives at least \(1-\sup I\). Grid comparison gives \(P\le 1_{[0,d\sup I]}(p)\) and hence \(B_1\ge(1-d\sup I)P\) since \(\chi P=P\). Thus \(SB_1S^*\) also dominates a positive multiple of \(P'\). For the lower bounds use \(X\ge(\beta-\max(\left\lVert A_1\right\rVert ,\left\lVert B_1\right\rVert ))(Q+M)\) on these reducing regions and the above bound for \(Y\). These arguments require no commutation of \(P'\) and \(W\).

\begin{lemma}\leavevmode\label{r203x7}\hypertarget{r203x7}{}\ignorespaces
Let \(T=T^*\) and \(B=B^*\) in \(\mathcal B\) both be supported on a compact subcut of \(I\) for \(W\). Suppose the desired change in the upper final sum is of the form

\JSdisplay{T+SBS^* .}
Assume \(T+B=zz^*-z^*z\), where \(z\) is also supported on this subcut. For sufficiently small \(z\) and \(B\) the desired change can be made exactly, preserving the initial sum and both critical norms.
\end{lemma}

\begin{proof}
 Let \(\psi=\psi(W)\) be a continuous positive cutoff bounded by one, supported in \(I\) and equal to one on the compact subcut. For \(\left\lVert z\right\rVert <1/2\) form in the unitization of \(\mathcal B\)

\JSdisplay{\begin{aligned}[c]
D&=1+z^*,\qquad U=D(D^*D)^{-1/2},\\
c&=2\left\lVert z\right\rVert +\left\lVert z\right\rVert ^2,\\
K_1&=D^*D-1+c\psi,\\
K_2&=K_1-B .
\end{aligned}}
The polar decomposition of the invertible \(D\) gives a unitary. Since \(U-1\) is supported on the subcut, \(U\) commutes with \(\psi\). By \(\left\lVert D^*D-1\right\rVert \le c\) and \(\psi=1\) on this subcut we have

\JSdisplay{\begin{gathered}[c]
0\le K_1\le 2cP,\\
\begin{aligned}[c]
&K_1-UK_1U^*\\
&\quad{}=D^*D-DD^*=T+B .
\end{aligned}
\end{gathered}}
Positivity of \(K_1\) is needed at the saturated bound \(YP=\alpha P\). Set

\JSdisplay{\begin{gathered}[c]
K=K_1+SK_2S^*,\\
x'=U(Y-K)^{1/2},\\
y'=S(X+K)^{1/2}
\end{gathered}}
on the upper region, retaining the previous factors below. From \(2c+\left\lVert B\right\rVert <\mu\) and the four order estimates we obtain

\JSdisplay{\begin{gathered}[c]
0\le X+K\le\beta1,\\
0\le Y-K\le\alpha1.
\end{gathered}}
The pieces define elements of \(\mathcal B\) by adding the global differences \(U(Y-K)^{1/2}-Y^{1/2}\) and \(S((X+K)^{1/2}-X^{1/2})\) to the previous compact factors. Both differences vanish on \(E\). The initial sum is again \(W\), and \(\left\lVert W\right\rVert =1\) forces both norm equalities.

From \(UYU^*=Y\), \(S^2P=-P\), and \(UP'=P'\) we obtain for the final sum \(L'=x'x'^*+y'y'^*\)

\JSdisplay{\begin{gathered}[c]
L'-L
=SKS^*-UKU^*\\
=(K_2-UK_1U^*)+S(K_1-K_2)S^*\\
=T+SBS^* .
\end{gathered}\qedhere}
\end{proof}

The polar decomposition argument also appears in Blackadar \cite[Proposition~I.1.6.46]{blackadar}.

\runinheading{In particular.} For such fixed \(T,B\) the condition \(\sigma(T+B)=0\) is necessary and sufficient to produce the changes \(s(T+SBS^*)\) for every sufficiently small real \(s\). Necessity follows from equality of the traces of the two product sums. Conversely, \hyperlink{r75x0}{Theorem~A} gives a factor \(z\in\operatorname{her}(\left|T+B\right|)\). For \(s>0\) use \(\sqrt{s}\,z\) and for \(s<0\) use \(\sqrt{-s}\,z^*\). In the special case \(B=-T\) it suffices to take \(U=1\), \(K_1=0\), and \(K_2=T\). Thus two opposite changes, each of nonzero trace, can also be made.

\hypertarget{j206}{}
\topic{Vanishing of the entire column on the transported cut}
\begin{theorem}\leavevmode\label{r206x0}\hypertarget{r206x0}{}\ignorespaces
For the originally prescribed \(h\) the data of Section~\hyperlink{j171}{8.3} can be chosen so that the factors from \hyperlink{r202x8}{Theorem~12.17} also satisfy

\JSdisplay{\begin{aligned}[c]
H_A'F&=FH_A'=0,\\
F&=V^*SF_0S^*V,\\
\tau^{**}(F)&=\tfrac12\left|I_0\right|>0 .
\end{aligned}}
After choosing the upper rotation any compact interval \(I_0\) with nonempty interior in \((q_2,1)\) is admissible on a sufficiently fine grid. For each \(0<\eta<1\) one can choose \(\left|I_0\right|=(1-\eta)(1-q_2)\). With the entire transported final interval this gives

\JSdisplay{\begin{aligned}[c]
F_{\mathrm{upper}}&=V^*S1_{(q_2,1]}(W)S^*V,\\
F&\le F_{\mathrm{upper}},\\
\tau^{**}(F)&=(1-\eta)\,\tau^{**}(F_{\mathrm{upper}}).
\end{aligned}}
This share is relative to \(F_{\mathrm{upper}}\). The original remainder and the remainder after correction can both have arbitrarily small norm. The accuracy may depend on \(\eta\). The estimates and the two values on \(E_b\) from \hyperlink{r202x8}{Theorem~12.17} continue to hold.
\end{theorem}

\runinheading{A range in \(M\) on which the coordinates agree.} First choose the middle interval \((m_1,m_2)\) and the cuts below it from Section~\hyperlink{j171}{8.3}. Inside this interval choose a midpoint \(m\) and \(c>0\) sufficiently small that \([m-3c,m+3c]\subset(m_1,m_2)\). The local construction of Sections~\hyperlink{j21}{12.3} and \hyperlink{j147}{6.5} gives a fixed \(z_0\in\mathcal B\) with

\JSdisplay{0\ne D_0=z_0z_0^*,\qquad s(D_0)\le M .}
For the operators \(p_n\) first constructed on successively finer grids it also gives unitaries \(u_n\to1\) with

\JSdisplay{\begin{gathered}[c]
u_n-1=M(u_n-1)M,\\
(u_n^*p_nu_n-W)z_0=0 .
\end{gathered}}
Four small functional cutoffs suffice, two below and two above \(m\) with distances from \(m\) on either side of \(c\). They have positive \(W\) support traces. The construction of Section~\hyperlink{j21}{12.3} chooses \(z_0\) using only these functions of \(W\). For \(p_n\) the same function values are close in norm to those of \(W\). Indeed, for fixed lower rotation angle the upper function values in Section~\hyperlink{j171}{8.3} tend to those of \(W\) since the lower rotation is outside \(M\). The grid places their supports entirely in \(M\). The two columns of Section~\hyperlink{j21}{12.3} match the first two moments. After a common cutoff they have equal Gram matrices. The unitary polar extension there maps the columns onto one another and is the identity outside \(M\). This is the same local application as for each of the three midpoints in Section~\hyperlink{j147}{6.5}.

\runinheading{Choosing the upper rotation.} The value \(\sigma(s(D_0))\) is positive and already fixed. Now choose

\JSdisplay{\begin{gathered}[c]
m_2<b_0<q_0<q_1<q_2<u<1,\\
1-b_0<\min\left(\sigma(s(D_0)),m_2-m_1\right)
\end{gathered}}
and the gaps from Section~\hyperlink{j171}{8.3}. In strict comparison of the upper open cut use \(\operatorname{her}(D_0)\) as target. More precisely, the unitary extension from Section~\hyperlink{j136}{6.4} moves an inner cut of a continuous function supported in \((b_0,1]\) into \(\operatorname{her}(D_0)\). This inner cut can equal one on \([q_0,1]\). The rotation there therefore gives

\JSdisplay{\begin{gathered}[c]
SQS^*\le s(D_0)\le M,\\
S^2Q=-Q .
\end{gathered}}
Both \(S\) and \(z_0\) are fixed before the accuracy index is chosen. Now replace \(p_n\) by \(p=u_n^*p_nu_n\) and hence the module identification \(V_n\) by \(u_n^*V_n\). The new operator satisfies \((p-W)s(D_0)=0\). The lower factorization data remain valid since \(\phi(p_n)M=0\) and \(u_n\) acts only on \(M\). The upper expression \(\chi(p_n-W)\chi\) also stays the same. The grid comparisons near \(I_0\) remain valid since the spectral cuts of \(p_n\) used there are all orthogonal to \(M\). The additional error \(p-p_n\) is supported on the enlarged middle interval \([m_1/d^2,d^2m_2]\) for \(W\). This follows from

\JSdisplay{p-p_n=(u_n^*-1)p_nu_n+p_n(u_n-1)}
and the cut inclusion for the range of \(p_n M\). For sufficiently small \(d-1\) the transported enlarged interval is still inside \(J\). The strict intervals between cut levels allow continuous intermediate cutoffs throughout. Their product equations hold in \(\mathcal B\) and hence in the universal bidual.

Now \((p-W)F_1=0\). The last formula in Section~\hyperlink{j205}{12.8} gives \(H'F_1=0\). Taking adjoints and transporting back proves the theorem. The trace formula follows from \(\tau^{**}(s(b))=1/2\) and uniform distribution of \(W\) relative to \(\sigma\). If \(f\ge0\) is continuous and supported in \(I_0\), the left product equation consequently holds on the entire hereditary subalgebra

\JSdisplay{\operatorname{her}\left(V^*S f(W)S^*V\right)\subseteq\operatorname{her}(a).}
\hypertarget{j214}{}
\topic{Replacing a prescribed final product}
We describe the local step in \(\mathcal B\). Let \(x^*x+y^*y=W\), \(\left\lVert x\right\rVert ^2\le\alpha\), and \(\left\lVert y\right\rVert ^2\le\beta\). Let \(L_1=xx^*\) be the first final operator. Suppose the spectral projection \(1_{I_h}(W)\) of an open upper interval reduces \(L_1\). Assume that \(L_1=F(W)\) there, with \(F\) real and continuous. Choose a second disjoint region \(I_s\) for \(W\) whose spectral projection reduces both factors and on which they are positive functions of \(W\). Write

\JSdisplay{\begin{gathered}[c]
\mathcal E_h=\overline{f_h(W)A},\\
I:\mathcal E_h\longrightarrow\overline{f_s(W)A},
\end{gathered}}
where \(f_h,f_s\) are positive precisely on \(I_h,I_s\) and \(I\) is an isometric module embedding. We suppress the natural inclusion of \(\mathcal E_h\) into \(\mathcal F\) in products in the bidual. Let \(\Delta=\Delta^*\) be compact and supported on a closed subinterval of \(I_h\).

\begin{lemma}\leavevmode\label{r214x3}\hypertarget{r214x3}{}\ignorespaces
Suppose that for a fixed number \(c\) we have on \(\mathcal E_h\)

\JSdisplay{\begin{aligned}[c]
c1&\le F(W)\le\alpha1,\\
c1&\le F(W)+\Delta\le\alpha1,\\
c&\ge\max(0,\sup I_s-\beta),\\
\alpha&<\inf I_s .
\end{aligned}}
Then the factors can be changed while preserving their initial sum and their norm bounds. The final sum satisfies

\JSdisplay{L_{\mathrm{new}}-L_{\mathrm{old}}=\Delta-I\Delta I^* .}
No trace constraint on \(\Delta\) is needed.
\end{lemma}

\begin{proof}
 Choose continuous positive cutoffs \(d_0,k_0\) bounded by one and compactly supported in \(I_h\). Require \(d_0=1\) on the support interval of \(\Delta\), and \(k_0=1\) on \(\operatorname{supp}d_0\). The range of \(I\) should lie in a smaller open subinterval with compact closure in \(I_s\). The strict trace inequality allows this to be arranged when \(f_s\) is chosen.

On this smaller interval initially take the first square to be \(\alpha1\) and the second to be \(W-\alpha1\). On a strip at the outer boundary of \(I_s\) interpolate continuously with the original two squares. The admissible order interval for the first square is convex. Add to the first square, and subtract from the second, the compact operator

\JSdisplay{I k_0\left(F(W)+\Delta-\alpha1\right)k_0 I^*}
displayed above. On the inner region the new first square lies between \(c1\) and \(\alpha1\). Thus the second lies between zero and \(\beta1\), even if the inserted square does not commute with \(W\). Taking positive square roots gives the same initial and final sum \(W\) there. The differences from the old factors are supported by continuous cutoffs in \(I_s\) and belong to \(\mathcal B\). Compactness of \(Ik_0(\cdots)k_0I^*\) follows as in §~\hyperlink{j208}{12.8} by approximation with finite-rank operators.

Now multiply only the first factor on the left by

\JSdisplay{\begin{aligned}[c]
&S_0=\exp\left(\pi(Id_0-(Id_0)^*)/2\right)\\
&\quad{}\in1+\mathcal B .
\end{aligned}}
Without the summand \(I\Delta I^*\), the prepared first final product commutes with \(Id_0\) and its adjoint. Indeed it acts by the same operator \(F(W)\) on both parts connected by \(d_0\), and \(d_0(W)\) commutes with \(F(W)\). In formulas, \(L_1^{\,0}Id_0=Id_0L_1^{\,0}\). On the support of \(\Delta\) the rotation is complete. Hence

\JSdisplay{S_0 I\Delta I^* S_0^*=\Delta .}
Subtraction proves the assertion, including the mixed entries in both transition regions of \(d_0\). The left multiplication preserves each of the two initial products just constructed.
\end{proof}

In particular, \(\Delta\) may be positive on an interior subinterval and have positive trace. If \(F(W)\) is at distance \(\kappa>0\) from both order bounds there, any self-adjoint modification supported there with \(\left\lVert \Delta\right\rVert <\kappa\) is admissible. The lower region absorbs exactly the opposite trace.

\hypertarget{j223}{}
\topic{A cubic additional remainder for the same initial error}
Let \(A=\mathcal Z\), let \(h=\iota_0(H)\) be as in §~\hyperlink{j12}{3.4}, and write \(a=h_+\), \(b=h_-\), \(R=1/2\) and \(s=0.83\). The upper rotation of §~\hyperlink{j212}{12.8} starts at a fixed \(t\in(s,1)\). For each half-width \(\rho>0\) choose the auxiliary intervals of §~\hyperlink{j215}{12.8} with the interior gaps of §~\hyperlink{j226}{8.5}. Write

\JSdisplay{\begin{aligned}[c]
I_s&=(Rs,Rs+\rho),\qquad P_s=1_{I_s}(a),\\
\ell&=t-\tfrac35\eta .
\end{aligned}}
\begin{theorem}\leavevmode\label{r223x2}\hypertarget{r223x2}{}\ignorespaces
Let \(m=R\left\lVert D_t\right\rVert\) be the norm of the upper remainder from §~\hyperlink{j215}{12.8} in the original scaling. With the chosen intervals fixed, \(m\) can be arbitrarily small. For sufficiently small \(m\) there are a norm-continuous family \(v_r,w_r\in\overline{aAb}\), \(1/8\le r\le3/8\), and two self-adjoint operators \(H_s,E\in\operatorname{her}(a)\) independent of \(r\) such that

\JSdisplay{\begin{gathered}[c]
v_r^*v_r+w_r^*w_r=b,\\
\left\lVert v_r\right\rVert ^2=r,\qquad \left\lVert w_r\right\rVert ^2=R-r,\\
a-v_rv_r^*-w_rw_r^*=H_s+E,\\
H_s=P_sH_sP_s,\\
\left\lVert H_s\right\rVert \le C_\rho m,\qquad \left\lVert E\right\rVert \le C_\rho m^3 .
\end{gathered}}
Both summands have trace zero. With \(\Gamma(z)=zz^*-z^*z\) one may also arrange

\JSdisplay{\begin{aligned}[c]
H_s&=\Gamma(z_s),&\quad \left\lVert z_s\right\rVert ^2&\le C_\rho m,\\
E&=\Gamma(z_E),& \left\lVert z_E\right\rVert ^2&\le C_\rho m^3 .
\end{aligned}}
For \(k_r=v_rv_r^*+w_rw_r^*-b\) and each bounded Borel function \(g\) the following holds in \(A^{**}\).

\JSdisplay{\begin{gathered}[c]
g=0\ \text{on }(Rs,R\ell)\\
\Longrightarrow\quad g(k_r)=g(h).
\end{gathered}}
In the comparison with §~\hyperlink{j217}{12.8} the grid data and the operators \(D_s,D_t\) are kept fixed. We change the realization of the middle correction in §~\hyperlink{j211}{12.8}. In particular, the cubic bound uses the norm of the same \(D_t\).
\end{theorem}

\hypertarget{j224}{}
\topic{The scalar shift in the middle self-commutator}
In \(\mathcal B=\mathcal K(\overline{bA})\) let \(T_{\mathrm m}=\Gamma(z)\) be the middle correction term of §~\hyperlink{j210}{12.8}. Before its insertion we have \(e=\left\lVert \widehat p-L\right\rVert\), and \(u=\left\lVert z\right\rVert\) satisfies \(u^2\le C_\rho e\). As in §~\hyperlink{j211}{12.8}, we have \(\theta z=z\theta=z\), \(S\theta=\theta S=\theta\) and \(X\theta=\theta X=\beta\theta\). For \(e=0\) the remainder is zero. Otherwise the trace test in §~\hyperlink{j210}{12.8} also gives \(u>0\).

\begin{lemma}\leavevmode\label{r224x1}\hypertarget{r224x1}{}\ignorespaces
For \(\lambda>u\) put, in the unitization,

\JSdisplay{\begin{aligned}[c]
D_\lambda&=\lambda1+z,\\
B_\lambda&=D_\lambda(D_\lambda^*D_\lambda)^{-1/2},\\
c_\lambda&=2\lambda u+u^2,\\
K_\lambda&=D_\lambda^*D_\lambda-\lambda^2 1-c_\lambda\theta .
\end{aligned}}
Then the following hold.

\JSdisplay{\begin{aligned}[c]
-2c_\lambda\theta&\le K_\lambda\le0,\\
B_\lambda K_\lambda B_\lambda^*-K_\lambda&=T_{\mathrm m},\\
\left\lVert B_\lambda-1\right\rVert &\le \frac{2u}{\lambda-u}.
\end{aligned}}
\end{lemma}

\begin{proof}
 The Neumann series makes \(D_\lambda\) invertible, and \(B_\lambda\) is its unitary polar factor \cite[Proposition~17.1.6]{erdman}. The operator \(D_\lambda^*D_\lambda-\lambda^2 1\) has norm at most \(c_\lambda\) and is supported in the corner on which \(\theta=1\) acts. This gives the order bounds. The element \(B_\lambda-1\) lies in the nonunital subalgebra generated by \(z\) and commutes with \(\theta\). The scalar and linear terms in \(D_\lambda D_\lambda^*-D_\lambda^*D_\lambda\) cancel. Finally, the spectrum of \(\lvert D_\lambda\rvert\) lies between \(\lambda-u\) and \(\lambda+u\). The formula \(B_\lambda-1=(D_\lambda-\lvert D_\lambda\rvert)\lvert D_\lambda\rvert^{-1}\) gives the last bound.

Now choose \(\lambda=2u\). Then

\JSdisplay{\left\lVert K_{2u}\right\rVert \le10u^2\le C_\rho e .}
On the middle and upper regions of §~\hyperlink{j211}{12.8} put \(x=(Y-K_\lambda)^{1/2}\) and \(y=B_\lambda S(X+K_\lambda)^{1/2}\). On the lower cut-down use the factors of §~\hyperlink{j171}{8.3}. We have \(SK_\lambda S^*=K_\lambda\), and \(B_\lambda\) commutes with \(SXS^*\) because the latter product acts as \(\beta1\) on the supports of \(B_\lambda-1\) and its adjoint. The initial sum is \(W\). The final sum changes by exactly \(T_{\mathrm m}\). The order margins of §~\hyperlink{j211}{12.8} apply for small \(e\).

For \(2u\le\lambda\le1\) this even gives a norm-continuous path from the new preparation to the previous one. Along it \(\left\lVert K_\lambda\right\rVert \le 4u+2u^2\), and both sums of products are fixed. The upper exchange of §~\hyperlink{j215}{12.8} is supported in the regions \(I_h\) and \(J_1\) separated from \(K_\lambda\) and \(B_\lambda-1\). The initial factors there remain the same. Hence §~\hyperlink{j215}{12.8} gives the same \(D_s,D_t\) and the same final sum \(L_0\) along the entire path.

The size of the unitary change can be prescribed. For fixed \(q\in(0,1]\) the choice \(\lambda=(1+2/q)u\) gives both \(\left\lVert B_\lambda-1\right\rVert \le q\) and \(\left\lVert K_\lambda\right\rVert \le (6+8/q)u^2\). The dependence on \(q\) has an algebraic explanation. Since \(-\left\lVert K_\lambda\right\rVert 1\le K_\lambda\le0\), centering at \(-\left\lVert K_\lambda\right\rVert 1/2\) gives

\JSdisplay{c_\rho e\le\left\lVert T_{\mathrm m}\right\rVert 
\le\left\lVert K_\lambda\right\rVert \,\left\lVert B_\lambda-1\right\rVert .}
The lower bound follows from the separately supported test function \(N_t\) in §~\hyperlink{j210}{12.8}.
\end{proof}

\hypertarget{j225}{}
\topic{The leading term of the lower remainder}
Henceforth use the normalized module coordinates \(W=b/R\), \(p=\widehat V(a/R)\widehat V^*\) and \(m_0=\left\lVert D_t\right\rVert\). By §~\hyperlink{j215}{12.8} we have \(e\le m_0\le C_\rho e\). Take \(\lambda=2u\). For the first final operator \(A_\beta=xx^*+\beta1\) of the pair after §~\hyperlink{j215}{12.8} and its reference operator from §~\hyperlink{j218}{12.8} we obtain

\JSdisplay{\begin{aligned}[c]
A_\beta^0&=A_\beta+K_{2u}-\Delta,\\
\left\lVert A_\beta-A_\beta^0\right\rVert &\le \left\lVert K_{2u}\right\rVert +\left\lVert \Delta\right\rVert \le C_\rho e .
\end{aligned}}
Here \(\Delta\) is the same exchange as in §~\hyperlink{j215}{12.8}. The reference operator is the one from §~\hyperlink{j218}{12.8} because outside the two exchange regions the first final operator changes by exactly the change in \(-K_\lambda\). For the smooth cutoffs \(g,d\) of that section we have \(d(A_\beta^0)g(p)=g(p)\). The Fourier estimate there gives

\JSdisplay{\begin{gathered}[c]
G=g(p),\qquad d_1=d(A_\beta),\\
\left\lVert (1-d_1)G\right\rVert \le C_\rho e,\\
M=1+G(d_1-1),\quad Z=d_1M^{-1},\\
P=1_{[t-0.55\eta,\,t-0.023\eta]}(p),\\
ZP=P+N,\qquad \kappa=\left\lVert N\right\rVert \le C_\rho m_0 .
\end{gathered}}
For the last line use \(GP=P\), the adjoint of the first estimate and the Neumann series for \(M^{-1}\). The strict trace inequality for the source module of \(d_1\) and the embedding \(I\) into \(J_2'\) from §~\hyperlink{j218}{12.8} hold with the same positive margin for sufficiently small \(e\).

Let \(T_*\) be the solution \(T_*=D_t-J_+(T_*)\) of §~\hyperlink{j220}{12.8}, and \(U_*\) the corresponding common left rotation in the convention \(U_*^*L(T_*)U_*\). The \textbf{actual} block changes then satisfy

\JSdisplay{\begin{gathered}[c]
\left\lVert T_*\right\rVert \le 2m_0,\qquad \left\lVert U_*-1\right\rVert \le C_\rho m_0^2,\\
\left\lVert T_*-D_t\right\rVert +\left\lVert J_-(T_*)\right\rVert \le C_\rho\kappa^2m_0^2\\
\le C_\rho m_0^4 .
\end{gathered}}
In the exact formula of §~\hyperlink{j221}{12.8} put \(J(T_*)=I ZT_*Z^* I^*\). Before balancing the traces one obtains

\JSdisplay{\begin{gathered}[c]
p-U_*^*L(T_*)U_* = D_s+J(T_*)+E_0,\\
E_0=-ND_tN^*+F_4,\\
\left\lVert F_4\right\rVert \le C_\rho m_0^4,\qquad \left\lVert E_0\right\rVert \le C_\rho m_0^3 .
\end{gathered}}
Indeed \(F_4=-N(T_*-D_t)N^*-J_-(T_*)\). Also \(ND_tN^*=(Z-1)D_t(Z-1)^*\) lies in \(\mathcal B\). The lower insertion \(J(T_*)\) has norm at most \(\left\lVert Z\right\rVert ^2\,2m_0\). Hence \(D_s+J(T_*)\) has norm \(O_\rho(m_0)\). As in §~\hyperlink{j221}{12.8}, dependence on \(r\) drops out of the block equation. From the outset \(T_{\mathrm m}\), \(z\) and the scalar shift may be chosen the same for all \(r\). The positive square roots in both factors depend norm continuously on \(r\).

\hypertarget{j226}{}
\topic{Exact spectral projections below and above the middle region}
Choose the normalized lower width \(0<\delta<\rho/R\) small enough that the intervals around \(s\) remain separated from \(M_*\). In §~\hyperlink{j208}{12.8} all four lower transition values may lie to the \textbf{right} of \(s\). Choose

\JSdisplay{\begin{aligned}[c]
&s+\delta/20<e_0<e_1<e_2\\
&\quad{}<m_{\mathrm f}<s+\delta/10 .
\end{aligned}}
The lower test and receiving intervals remain in the strip \((s+\delta/8,s+\delta/5)\). Put \(c=s+\delta/40\) and choose the grid factor \(d_{\mathrm G}>1\) sufficiently close to one that \(d_{\mathrm G}^4 c<e_0\). The strict gaps in the grid comparison give

\JSdisplay{1_{[0,c]}(p)\le 1_{[0,m_{\mathrm f})}(W).}
The supports of the local basis changes from §§~\hyperlink{j171}{8.3} and \hyperlink{j208}{12.8} each lie on one side of the cut at \(m_{\mathrm f}\). Hence they preserve the projection on the right. Continuous intermediate cutoffs give the inclusion in the universal bidual as in §~\hyperlink{j211}{12.8}. The right cut-down reduces \(A_\beta\), whose spectrum there lies below the support of \(d\) by §~\hyperlink{j218}{12.8}. Thus \(1_{[0,c]}(p)d_1=0\). From \(N=(d_1M^{-1}-1)P\) we obtain \(1_{[0,c]}(p)N=0\).

At the upper boundary put \(c'=t-13\eta/20\) and choose \(g=1\) on \([c',t-0.020\eta]\). This is possible within the previous support \((t-0.70\eta,t-0.010\eta)\). For the projection \(Q'\) of this interval on which the cutoff is one we have \(Q'M=Q'd_1\), hence \(Q'Z=Q'\). The reducing cut-down of §~\hyperlink{j218}{12.8} from \(t-\eta/45\) onwards also annihilates \(N\). Together the cuts cover \([c',1]\). For

\JSdisplay{\Pi=1_{(c,c')}(p),\qquad S_s=1_{(s,s+\delta)}(p)}
this gives \(N=\Pi NP\). The actual supports of \(D_s,J(T_*)\) lie in the common interior of the two intervals \((c,c')\) and \((s,s+\delta)\). For \(D_s\) use the lower \(W\)-boundary \(e_0/d_{\mathrm G}\) from §~\hyperlink{j210}{12.8} and transport back as in §~\hyperlink{j215}{12.8}. For \(J(T_*)\) the inner receiving interval \(J_2'\) suffices.

Thus \(P+\Pi\) reduces the entire block matrix of §~\hyperlink{j219}{12.8}. On its complement \(L(T_*)=p\). The canonical diagonalization is the identity there and the adjusted upper block is exactly \(pP\). Hence \(E_0=\Pi E_0\Pi\).

\runinheading{Transport back.} Multiply the final operators by \(R\) and transport them back by \(\widehat V^*\). Denote the images of \(D_s+J(T_*)\) and \(E_0\) initially by \(H^0,E^0\). Their sum has trace zero. For a positive function \(l(a)\) with \(\tau(l(a))=1\) and compact support in \(R(c,s+\delta)\) put

\JSdisplay{\begin{aligned}[c]
H^1&=H^0-\tau(H^0)l(a),\\
E^1&=E^0+\tau(H^0)l(a).
\end{aligned}}
Since \(\lvert\tau(H^0)\rvert\le\left\lVert E^0\right\rVert\), we have \(\left\lVert E^1\right\rVert \le C_\rho m^3\). For the self-commutators of §~\hyperlink{j223}{8.5} choose a fixed traceless function \(n(a)\) on the same interval with \(\tau(\lvert n(a)\rvert)>0\). Add to \(E^1\) and subtract from \(H^1\) the term \(b_1\left\lVert E^1\right\rVert n(a)\), with \(b_1\tau(\lvert n(a)\rvert)\ge2\). Then \(\tau(\lvert E\rvert)\ge\left\lVert E^1\right\rVert\). For \(H_s\) the support of the test function \(N_s\) from §~\hyperlink{j215}{12.8} still gives \(\tau(\lvert H_s\rvert)\ge c_\rho m\) for \(m>0\). It is separated from \(J_2'\), and the last changes have norm \(O_\rho(m^3)\). Now \hyperlink{r90x0}{Lemma~1.2} gives the two factors in their respective hereditary subalgebras. For a vanishing term take the factor to be zero.

On the complement of \(1_{(Rc,Rc')}(a)\) we have \(k_r=h\). On the projection itself the spectra of both restrictions lie strictly in \((Rs,R\ell)\) for small \(m\). Indeed \(c>s\), \(c'<\ell\) and the entire perturbation has norm at most \(C_\rho m\). The Borel calculus on the two reducing spaces gives \hyperlink{r223x2}{Theorem~8.11} including the spectral projections at \(Rs\) and \(R\ell\).

\hypertarget{j227}{}
\topic{A bound for the remainder outside the lower interval}
Put \(P_-=1_{[0,c')}(p)\) and \(S_s=1_{(s,s+\delta)}(p)\le P_-\). The part of the operator \(N\) with range outside the lower target interval has norm

\JSdisplay{\kappa_{\mathrm a}=\left\lVert (P_--S_s)N\right\rVert .}
\begin{corollary}\leavevmode\label{r227x2}\hypertarget{r227x2}{}\ignorespaces
The corrected final sum \(L_*=U_*^*L(T_*)U_*\) satisfies

\JSdisplay{\left\lVert (p-L_*)(1-S_s)\right\rVert \le C_\rho m_0\,\kappa\,\kappa_{\mathrm a}.}
In particular \(\kappa_{\mathrm a}=0\) suffices for exact localization in \(I_s\), even when \(\kappa>0\). A second sufficient condition is \(ND_t=0\). Then \(T_*=D_t\) already solves the equation of §~\hyperlink{j220}{12.8}, the mixed blocks vanish and \(E_0=0\).
\end{corollary}

\begin{proof}[Proof of the estimate]
 Keep \(T=T_*\) and the operator \(J(T)\) supported in \(S_s\) fixed. In the two-block space \(P\oplus P_-\) replace \(N\) in the block matrix, for comparison only, by

\JSdisplay{\begin{gathered}[c]
N_v=S_sN+v(P_--S_s)N,\\
0\le v\le1 .
\end{gathered}}
The upper diagonal block stays fixed. The lower block and the mixed entry are

\JSdisplay{\begin{aligned}[c]
C_v&=pP_--D_s-J(T)+N_vTN_v^*,\\
B_v&=N_vT .
\end{aligned}}
We have \(\left\lVert N_v\right\rVert \le\kappa\), \(\left\lVert \dot B_v\right\rVert \le\kappa_{\mathrm a}\left\lVert T\right\rVert\) and \(\left\lVert \dot C_v\right\rVert \le2\kappa\kappa_{\mathrm a}\left\lVert T\right\rVert\). The spectral gap of §~\hyperlink{j220}{12.8} stays uniformly open. Let \(\Phi(C,B)\) denote the change of the lower diagonal block under canonical unitary diagonalization with the upper block fixed. We have \(\Phi(C,0)=0\), and conjugation by \(\operatorname{diag}(1,-1)\) gives \(\Phi(C,B)=\Phi(C,-B)\). Thus the entire first derivative vanishes at \((C,0)\). The resolvent formula and the polar series of §~\hyperlink{j220}{12.8} give a uniformly bounded second derivative throughout the region considered. For \(\Phi_v=\Phi(C_v,B_v)\) we obtain

\JSdisplay{\begin{aligned}[c]
\left\lVert D\Phi(C_v,B_v)\right\rVert &\le C_\rho\left\lVert B_v\right\rVert ,\\
\left\lVert \Phi_1-\Phi_0\right\rVert &\le C_\rho\kappa\kappa_{\mathrm a}\left\lVert T\right\rVert ^2 .
\end{aligned}}
At \(v=0\) the projection \(P_--S_s\) reduces the matrix and the canonical unitary is the identity there. Hence \(\Phi(C_0,B_0)\) annihilates this projection. The remaining contribution from \(NTN^*\) on its columns is at most \(\kappa\kappa_{\mathrm a}\left\lVert T\right\rVert\). For \(T=T_*\) the upper columns are already exact. Together with \(\left\lVert T\right\rVert \le2m_0\) this proves the assertion. The comparison for \(v<1\) takes place only in the bidual. For \(v=1\) the factors are those constructed in the algebra.
\end{proof}

\runinheading{A two-dimensional test.} In §~\hyperlink{j222}{8.5} keep the gap \(g>0\) fixed, set the slope to \(n=d\) and let the upper error tend to zero as \(d\downarrow0\). The lower eigenvalue shifts by exactly

\JSdisplay{d_{\mathrm{low}}=d^3\,\frac{g-d}{g+d^3},
\qquad \frac{d_{\mathrm{low}}}{d^3}\longrightarrow1 .}
Thus cubic order can occur in the block calculation.

\hypertarget{j222}{}
\phantomsection\label{ex222}
\topic{A quadratic remainder in a two-by-two matrix}
The following example concerns the correction formula of §~\hyperlink{j219}{12.8}. Let \(a_0>b_0\), \(g=a_0-b_0\), \(0<d<g\) and \(n>0\). On an upper and a lower direction, with a receiving space separated from them, suppose the matrix is

\JSdisplay{M(u)=
\begin{pmatrix}
a_0-d+u & nu\\
nu & b_0+n^2u
\end{pmatrix}.}
The original upper error is \(d\). For the prescribed upper eigenvalue \(a_0\) the equation \(\det(M(u)-a_0 1)=0\) gives exactly

\JSdisplay{u=\frac{g d}{g+n^2d}.}
The second eigenvalue is \(b_0+d_{\mathrm{low}}\). Taking the matrix trace gives

\JSdisplay{d_{\mathrm{low}}
=-d+(1+n^2)u
=\frac{n^2d(g-d)}{g+n^2d}.}
For \(n^2=d\) this gives \(d_{\mathrm{low}}/d^2\longrightarrow1\) as \(d\downarrow0\). A second block with opposite upper error and the same \(n\) makes the original upper remainder traceless. The first block retains the displayed lower eigenvalue. Quadratic order therefore occurs for this exchange followed by unitary diagonalization.

\subsection{Limiting behavior of the exchange and matrix tests}
\hypertarget{j231}{}
\topic{The common rotation and the size of the remainder}
Now rotate both factors on the left by the same unitary. Put

\JSdisplay{\begin{aligned}[c]
G&=I d(p),\\
S_2&=\exp\left(\frac{\pi}{2}(G-G^*)\right)\in1+\mathcal B,\\
x_2&=S_2S_1\widetilde x,\qquad y_2=S_2\widetilde y,\\
L_2&=S_2 L_1 S_2^* .
\end{aligned}}
For \(B=L_1+D_t=p-D_s+C\) the terms \(D_s,C\) are supported in \(S\), while \(d(p)S=0\). Hence \(d(p)B=d(p)p\). Moreover \(D_t I=0\). The column identity of §~\hyperlink{j230}{12.9} gives

\JSdisplay{BG=B I d(p)=I p\,d(p)=GB .}
Since \(B=B^*\), the adjoint \(G^*\) also commutes with \(B\). The unitary \(S_2\) fixes \(B\). On \(P\) we have \(d(p)=1\), hence \(S_2P=IP\). From \(D_t=PD_tP\) we obtain, without an error term,

\JSdisplay{\begin{gathered}[c]
L_2=L_1+D_t-I D_t I^*,\\
\begin{aligned}[c]
&p-L_2=D_s-C+I D_t I^*\\
&\quad{}=S(p-L_2)S .
\end{aligned}
\end{gathered}}
The embedding and both rotations are independent of \(r\). All modified square roots depend norm continuously on \(r\). The right sum remains \(W\). From \(\left\lVert W\right\rVert =1=\alpha+\beta\) and the individual upper bounds we get the equalities \(\left\lVert x_2\right\rVert ^2=\alpha\) and \(\left\lVert y_2\right\rVert ^2=\beta\). Transport back by

\JSdisplay{\begin{gathered}[c]
v_r=\sqrt R\,\widehat V^*x_2,\qquad
w_r=\sqrt R\,\widehat V^*y_2,\\
H_\rho=R\,\widehat V^*(p-L_2)\widehat V
\end{gathered}}
gives \hyperlink{r239x1}{Theorem~I}, including the trace formula by \(\tau(a)=\tau(b)\). In fact \(H_\rho\) is supported in \(R(s+\delta/40,s+\delta)\).

\runinheading{Estimate for these factors.} The upper cut-down \(P\) has positive trace. For every unit vector \(\xi\) in its range in the universal representation, \(I\xi\) is a unit vector in \(S\) and

\JSdisplay{L_2 I\xi=I(p-D_t)\xi .}
Indeed, \(P\) reduces the final sum \(L_1\) with \(L_1P=(p-D_t)P\), and on \(P\) the unitary \(S_2\) acts by \(I\). Thus the expectation of \(L_2\) at \(I\xi\) is at least \(t-0.55\eta-m_0\), whereas that of \(p\) is at most \(s+\delta\). Together with \(\left\lVert C\right\rVert \le t-\gamma<t-s\) this gives

\JSdisplay{\begin{gathered}[c]
R(t-0.55\eta-m_0-s-\delta)
\le \left\lVert H_\rho\right\rVert\\
\le R(t-s+\left\lVert D_s\right\rVert +m_0).
\end{gathered}}
\hypertarget{j232}{}
\topic{Shrinking intervals and the bounded Borel calculus}
Let \(\rho_n\downarrow0\). In the preceding construction choose \(R\delta_n<\rho_n\) and \(\delta_{n+1}<\delta_n/50\), then \(\eta_n\to0\). For fixed \(n\) refine the grid until \(\left\lVert D_{s,n}\right\rVert +\left\lVert D_{t,n}\right\rVert \to0\). Write \(H_n\) for the remainders and

\JSdisplay{P_n=1_{(R(s+\delta_n/40),\,R(s+\delta_n))}(a).}
\begin{corollary}\leavevmode\label{r232x2}\hypertarget{r232x2}{}\ignorespaces
The projections \(P_n\) are pairwise orthogonal. For every vector \(\xi\) in the universal representation and every \(1\le q<\infty\) we have

\JSdisplay{\begin{aligned}[c]
\left\lVert H_n\right\rVert &\longrightarrow R(t-s)>0,\\
\left\lVert H_n\xi\right\rVert &\le R\left\lVert P_n\xi\right\rVert \longrightarrow0,\\
\left\lVert H_n\right\rVert _{q,\tau}&\le R(R\delta_n)^{1/q}\longrightarrow0 .
\end{aligned}}
\end{corollary}

The first line follows from §~\hyperlink{j231}{8.6}. For the others it suffices to use \(H_n=P_nH_nP_n\). As the difference of two operators between \(0\) and \(R1\), the operator \(H_n\) has norm at most \(R\). Uniform distribution of \(h\) gives \(\tau^{**}(P_n)\le R\delta_n\). Orthogonality yields \(P_n\xi\to0\), and \(H_n=H_n^*\) gives strong-* convergence.

Put \(k_n=[v_{n,r},v_{n,r}^*]+[w_{n,r},w_{n,r}^*]=h-H_n\). The projection \(P_n\) reduces \(h\) and \(k_n\). Their restrictions agree on \(1-P_n\). Hence for each bounded complex-valued Borel function \(g\),

\JSdisplay{g(k_n)-g(h)=P_n\left(g(k_n)-g(h)\right)P_n .}
In particular, all spectral projections converge in the strong-* topology, uniformly over Borel sets. More generally,

\JSdisplay{\begin{aligned}[c]
\sup_{\left\lVert g\right\rVert _\infty\le1}\left\lVert (g(k_n)-g(h))\xi\right\rVert &\le 2\left\lVert P_n\xi\right\rVert ,\\
\sup_{\left\lVert g\right\rVert _\infty\le1}\left\lVert g(k_n)-g(h)\right\rVert _{q,\tau}&\le2(R\delta_n)^{1/q}.
\end{aligned}}
The operator norm can remain maximal even for a \textbf{fixed} spectral cut-down. For each fixed \(s<\lambda<t\) and all sufficiently large \(n\),

\JSdisplay{\left\lVert 1_{[R\lambda,\infty)}(k_n)-1_{[R\lambda,\infty)}(h)\right\rVert =1 .}
Indeed \(s+\delta_n<\lambda<t-0.55\eta_n-m_{0,n}\). After transport back, the nonzero range of \(IP\) lies in \(P_n\), where the indicated spectral projection of \(h\) vanishes. This range reduces \(k_n\) by §~\hyperlink{j231}{8.6}, and on it \(k_n\ge R(t-0.55\eta_n-m_{0,n})1\). Thus the two projections differ there by the identity.

\hypertarget{j233}{}
\topic{The off-diagonal part before the last correction}
For the two-stage construction in Section~\hyperlink{j234}{12.9} let $H=a-v_rv_r^*-w_rw_r^*$ and $P_\rho$ denote the remainder and the projection onto the target interval, respectively. Before the last correction we also have the following compression formula.

Let \(h=\iota_0(H)\) be as in §~\hyperlink{j12}{3.4} and put \(A=\mathcal Z\), \(a=h_+\), \(b=h_-\), \(R=1/2\) and \(s=0.83\). The interval \(I_\rho=(Rs,Rs+\rho)\) determines the projections

\JSdisplay{\begin{gathered}[c]
P_\rho=1_{I_\rho}(a),\\
Q_\rho=1-P_\rho\quad\text{in }A^{**}.
\end{gathered}}
With \(Z=s(\lvert H Q_\rho\rvert)\), the support projection of the modulus in the bidual, we also have

\JSdisplay{\begin{aligned}[c]
Z&\le Q_\rho,\qquad \tau^{**}(Z)<\nu,\\
H&=(P_\rho+Z)H(P_\rho+Z),\\
ZHZ&=0 .
\end{aligned}}
Thus full localization for this pair depends only on \(P_\rho H Q_\rho\). Section~\hyperlink{j235}{8.6} gives its norm in a single formula. The operator \(H\) and the projection \(Z\) are independent of \(r\).

\hypertarget{j235}{}
\topic{The mixed corner as a compression of the first final product}
In module coordinates let \(Q=1-1_{(s,\,s+\rho/R)}(p)\) denote the outer complement. Put

\JSdisplay{\begin{gathered}[c]
j=\sin\left(\frac{\pi d}{2}\right),\qquad
c=\cos\left(\frac{\pi d}{2}\right),\\
T_\rho=j(A_\beta-p)cQ .
\end{gathered}}
\begin{lemma}\leavevmode\label{r235x2}\hypertarget{r235x2}{}\ignorespaces
The following identities hold exactly.

\JSdisplay{\begin{aligned}[c]
D_\zeta Q&=\zeta(I+JI)T_\rho,\\
\left\lVert P_\rho H_\zeta Q_\rho\right\rVert &=R\sqrt2\,\left\lVert T_\rho\right\rVert ,\\
H_\zeta=P_\rho H_\zeta P_\rho&\quad\Longleftrightarrow\quad T_\rho=0 .
\end{aligned}}
\end{lemma}

For the proof it suffices to consider the upper and lower columns of \(U_\zeta\). Since \(1_O(p)\) and the range support of \(I\) are orthogonal,

\JSdisplay{\begin{aligned}[c]
&U_\zeta=1+(c-1)\\
&\quad{}+I(c-1)I^*+\zeta(Ij-jI^*) .
\end{aligned}}
The projection \(F_1\) reduces \(E\). The equation \(F_1 I d=I(p-\beta1)d\) also holds with \(j\) and \(c-1\) in place of \(d\). Both functions are continuous multiples of \(d\). From \(EQ=0\), \(I^*Q=0\) and \(Qp=pQ\) we obtain

\JSdisplay{\begin{gathered}[c]
U_\zeta^*Q=cQ-\zeta IjQ,\\
\begin{aligned}[c]
&E U_\zeta F_1 U_\zeta^*Q\\
&\quad{}=\zeta Ij F_1cQ-\zeta Ic(p-\beta1)jQ
\end{aligned}\\
=\zeta Ij(A_\beta-p)cQ .
\end{gathered}}
By \(EF_1Q=0\) this is \(E M_\zeta Q\). In §~\hyperlink{j234}{12.9} we have \(D_sQ=0\), \(I^*Q=0\) and \(S_1Q=Q\). Moreover \(S_1^*I=-JI\). Thus the first formula follows from \(D_\zeta Q=(1-S_1^*)E M_\zeta Q\). The ranges of \(I\) and \(JI\) are orthogonal, so \((I+JI)/\sqrt2\) is an isometry on the source module. After transport back, \(H_\zeta\) also vanishes on the complement of the support of \(a\). This proves the other two formulas.

After the reverse rotation, \(D_\zeta P=0\) already holds on the entire upper core \(P=1_K(p)\). The same column calculation applies with \(P\) in place of \(Q\), and \(cP=0\).

\hypertarget{j236}{}
\topic{Arbitrarily small support trace and two opposite signs}
The left support projection of \(T_\rho\) lies below \(1_O(p)\) and the right one below \(Q\). They have the same trace by polar decomposition. For the trace \(\sigma\) normalized on the module support and the original trace \(\tau\) we therefore have

\JSdisplay{\begin{aligned}[c]
\sigma^{**}(s(\lvert T_\rho\rvert))
&\le \sigma^{**}(1_O(p))=\operatorname{len}(O),\\
\tau^{**}(Z)&\le R\operatorname{len}(O)=0.59R\eta .
\end{aligned}}
In the second line \(\tau^{**}(s(a))=R\) because \(h\) is uniformly distributed on \([-1/2,1/2]\). The isometry of §~\hyperlink{j235}{8.6} preserves the right support. Choose the lower intervals first, then \(\eta\) with \(0.59R\eta<\nu\) and finally \(m_0\) small enough that \(RC'_{\delta,\eta}m_0<\varepsilon\). This proves \hyperlink{r239x1}{Theorem~I}. In particular \(H_\zeta\) vanishes columnwise on \(Q_\rho-Z\).

\begin{corollary}\leavevmode\label{r236x3}\hypertarget{r236x3}{}\ignorespaces
For the same two initial products there are two pairs of factors with remainders \(H_+,H_-\) such that

\JSdisplay{\begin{aligned}[c]
H_+Q_\rho&=-H_-Q_\rho,\\
\overline H&=\tfrac12(H_++H_-)=P_\rho\overline H P_\rho,\\
\left\lVert \overline H\right\rVert &<\varepsilon .
\end{aligned}}
\end{corollary}

The first equation is the sign formula of §~\hyperlink{j235}{8.6}. Taking adjoints gives the second. The operator \(\overline H\) is the remainder of the arithmetic mean of the two final sums. Multiplying each of the four factors by \(1/\sqrt2\) gives one factorization of that mean with initial sum \(b\). For either pair individually full localization still requires \(T_\rho=0\).

For \(k_\zeta=h-H_\zeta\) the second moment already measures the mixed corner. From \(hQ_\rho=Q_\rho h\) and \(Q_\rho H_\zeta Q_\rho=0\) we obtain

\JSdisplay{\begin{gathered}[c]
\begin{aligned}[c]
&Q_\rho(k_\zeta^2-h^2)Q_\rho\\
&\quad{}=(H_\zeta Q_\rho)^*(H_\zeta Q_\rho)\ge0,
\end{aligned}\\
\left\lVert Q_\rho(k_\zeta^2-h^2)Q_\rho\right\rVert 
=2R^2\left\lVert T_\rho\right\rVert ^2 .
\end{gathered}}
Thus for these pairs the product equation holds columnwise on the whole complement if and only if the compressions of the squares also agree there.

\hypertarget{j237}{}
\phantomsection\label{ex237}
\topic{A matrix test for the remaining condition}
In a finite model \(T_\rho\) can stay linear in \(m_0\) even for arbitrarily small \(m_0\). Use two dimensions each for the upper core \(P\) and the two lower intervals \(U,V\), and one each for a middle vector \(\omega\) outside the target interval and for the eigenvalue \(1\). Let \(W\) be diagonal with two distinct entries in \(K\) on \(P\), one value from \(U,V\) on each corresponding lower block and a value between \(s+\delta\) and \(\inf O\) on \(\omega\). For this test choose \(\rho\) sufficiently small that the middle value lies above \(s+\rho/R\). Set \(p=W\) outside \(P\). On \(P\) conjugate \(W\) by a plane rotation of angle \(\theta\). Then

\JSdisplay{\begin{gathered}[c]
D_s=0,\qquad D_t=p-W,\\
m_0=\left\lVert D_t\right\rVert >0,\\
m_0\longrightarrow0\quad(\theta\downarrow0).
\end{gathered}}
Identify the three two-dimensional spaces using \(I,J\). Take \(d=P\) and let the other cutoffs equal one on the blocks used. For a unit vector \(\xi\in P\mathbb C^8\) let \(B\) be the rank-one projection onto \((\xi+\omega)/\sqrt2\). The positive initial factors are the square roots of

\JSdisplay{\begin{gathered}[c]
F_0=W-\beta1+m_0 B,\\
W-F_0=\beta1-m_0B .
\end{gathered}}
For small \(m_0\) their squares satisfy the bounds \(0,\alpha1\) and \(0,\beta1\), respectively, where \(\alpha=1-\beta\). On the support of \(B\) the operator \(W\) stays at positive distance from \(1\), and throughout the model \(W>\beta1\). The endpoint \(W=1\) forces the two critical norms. The initial and final sums both equal \(W\). With \(j=P\), \(c=1-P\) and \(Q\omega=\omega\) we have exactly

\JSdisplay{\begin{aligned}[c]
T_\rho&=\frac{m_0}{2}\,\xi\omega^*,\\
\left\lVert D_\zeta Q\right\rVert &=\frac{m_0}{\sqrt2}.
\end{aligned}}
If, with the same \(p,W\), we omit the term \(m_0 B\) from the first square and adjust the second accordingly, then \(T_\rho=0\) for the same \(D_t\ne0\). This test identifies the information on the first final product needed in addition to the norm of the upper remainder.

\hypertarget{j238}{}
\topic{Two real parameters for the remaining corner}
For fixed \(T_{\mathrm m}=[z,z^*]\) from §~\hyperlink{j210}{12.8} the first final product can be changed without choosing \(D_s,D_t\) anew. Let \(u=\left\lVert z\right\rVert >0\) and let \(\theta\) be the cutoff of §~\hyperlink{j211}{12.8}, with \(\theta z=z\theta=z\). For \(b_0=x+iy\) with \(2\le\lvert b_0\rvert\le3\) put

\JSdisplay{\begin{gathered}[c]
D(b_0)=u\overline{b_0}1+z,\\
\begin{aligned}[c]
&B(b_0)\\
&\quad{}=\frac{b_0}{\lvert b_0\rvert}D(b_0)
       \left(D(b_0)^*D(b_0)\right)^{-1/2},
\end{aligned}\\
K(b_0)=z^*z+u\left(b_0z+\overline{b_0}z^*\right)-7u^2\theta .
\end{gathered}}
The element \(D(b_0)\) is invertible. The prefactor in \(B(b_0)\) normalizes its scalar part to one. The sum of the first two terms of \(K(b_0)\) has norm at most \(7u^2\) and is supported where \(\theta=1\). As in §~\hyperlink{j224}{8.5} it follows that

\JSdisplay{\begin{gathered}[c]
-14u^2\theta\le K(b_0)\le0,\\
B(b_0)K(b_0)B(b_0)^*-K(b_0)=T_{\mathrm m}.
\end{gathered}}
For small \(e\) the order margins of §~\hyperlink{j211}{12.8} suffice uniformly on the whole annulus. The exchange of §~\hyperlink{j215}{12.8} lies outside the support of this change. Thus §§~\hyperlink{j233}{8.6} and \hyperlink{j234}{12.9} apply to each of these preparations with the same \(p,D_s,D_t,d,I,J\). The first final product on the source region now contains \(-K(b_0)\).

\begin{corollary}\leavevmode\label{r238x5}\hypertarget{r238x5}{}\ignorespaces
For the fixed data define

\JSdisplay{\begin{aligned}[c]
B_0&=j(W-p+\Delta-z^*z+7u^2\theta)cQ,\\
B_1&=u\,j(z+z^*)cQ,\\
B_2&=iu\,j(z-z^*)cQ .
\end{aligned}}
Then full localization in the prescribed interval for one of the preparations on this annulus is equivalent to solvability of

\JSdisplay{\begin{gathered}[c]
B_0=xB_1+yB_2,\\
4\le x^2+y^2\le9 .
\end{gathered}}
\end{corollary}

Indeed the adjoint column formula of §~\hyperlink{j234}{12.9} gives \(j(A_\beta-p)=j(W-p+\Delta-K(b_0))\). Substitution in §~\hyperlink{j235}{8.6} gives \(T_\rho(b_0)=B_0-xB_1-yB_2\).

For fixed data a real Gram matrix test suffices. In the universal representation choose at most three unit vectors \(\xi_k\) in the range of \(Q\) such that simultaneous evaluation on them is injective on the real span of \(B_0,B_1,B_2\). To do so, at each step choose a vector on which some operator in the current kernel acts nontrivially. The real dimension of the kernel decreases at each step. For

\JSdisplay{\begin{gathered}[c]
G_{ij}=\sum_k\operatorname{Re}\langle B_i\xi_k,B_j\xi_k\rangle,\\
0\le i,j\le2 ,
\end{gathered}}
the first condition is precisely \(G(1,-x,-y)^{\mathsf T}=0\). If the span is zero the condition holds automatically.

\clearpage\section{Linear spans and coefficient algebras}\label{th9}
We restrict the factors to a fixed two-dimensional complex space. Gram matrices, tracial states on the coefficient algebra, and finite spectral tests determine which decompositions this space admits.

\subsection{Exact triples in a two-dimensional space}
\hypertarget{j249}{}
\phantomsection\label{ex249}
\topic{Three linearly dependent factors and a fixed gap for every pair}
Let \(A=\mathcal Z\) and \(h=\iota_0(H)\) be as in Section~\hyperlink{j12}{3.4}, and let \(a=h_+\), \(b=h_-\), and \(R=\left\lVert h\right\rVert =1/2\). Write \(\Gamma(x)=xx^*-x^*x\). For factors in \(\overline{aAb}\) the equation \(h=\sum_j\Gamma(x_j)\) is equivalent to both product equations for \(a,b\) because their supports are orthogonal.

\begin{theorem}\leavevmode\label{r249x1}\hypertarget{r249x1}{}\ignorespaces
For every \(\varepsilon>0\) there is a two-dimensional complex space \(L\subset\overline{aAb}\) containing an exact pair for \(a,b\). The same \(L\) contains \(z_0,z_1,z_2\) with

\JSdisplay{\begin{aligned}[c]
\sum_{j=0}^2 z_j^*z_j&=b,\qquad \sum_{j=0}^2 z_jz_j^*=a,\\
\left\lvert\left\lVert z_j\right\rVert ^2-\tfrac16\right\rvert&<\varepsilon/3,\\
\tfrac12\ \le\ \sum_{j=0}^2\left\lVert z_j\right\rVert ^2&<\tfrac12+\varepsilon .
\end{aligned}}
For \textbf{every} pair \(x,y\in L\) we have

\JSdisplay{\begin{gathered}[c]
x^*x+y^*y=b\\
\Longrightarrow\qquad
\left\lVert x\right\rVert ^2+\left\lVert y\right\rVert ^2\ge\frac{21}{40}.
\end{gathered}}
At \(\left\lVert x\right\rVert ^2+\left\lVert y\right\rVert ^2\le1/2\) even the operator-norm error is at least \(1/960\). Both constants are independent of \(\varepsilon\).
\end{theorem}

\hypertarget{j250}{}
\topic{Two spectral phases with exact initial and final products}
By Section~\hyperlink{j149}{6.5} there exist \(u_n,d_n\in\overline{aAb}\) with

\JSdisplay{\begin{aligned}[c]
u_n^*u_n+d_n^*d_n&=b,\\
u_nu_n^*+d_nd_n^*&=a,\qquad \left\lVert d_n\right\rVert \to0 .
\end{aligned}}
Let \(\theta:[0,2R]\to[0,\pi/2]\) be continuous and fix \(\lambda\in\mathbb R\). Suppress the index \(n\) in the following factors. Put

\JSdisplay{\begin{aligned}[c]
S&=\tfrac1{\sqrt2}\begin{pmatrix}1&1\\1&-1\end{pmatrix},\\
\binom{x}{y}&=S\binom{u_n}{d_n},\\
e&=\exp\left(i\theta(2y^*y)\right),\\
\binom{v^0}{w^0}&=S\binom{x}{ye},\\
v&=v^0\exp(-i\lambda(v^0)^*v^0),\\
w&=i w^0\exp(i\lambda(w^0)^*w^0).
\end{aligned}}
Every scalar unitary mixing preserves both sums. For a continuous function \(q\) with \(\lvert q\rvert=1\) the elements \(y\) and \(yq(y^*y)\) have the same initial and final products. Since \(q(y^*y)-q(0)1\in\overline{bAb}\), the element \(yq(y^*y)\) remains in \(\overline{aAb}\). Thus for each \(n\) we have exactly

\JSdisplay{v^*v+w^*w=b,\qquad vv^*+ww^*=a .}
For \(s\in[0,R]\) write \(c_s=\cos(\theta(s)/2)\), \(d_s=\sin(\theta(s)/2)\), and

\JSdisplay{\begin{aligned}[c]
F(s)&=s c_s^2,\qquad G(s)=s d_s^2,\\
C(s)&=e^{i\theta(s)/2}
\begin{pmatrix}e^{-i\lambda F(s)}c_s\\ e^{i\lambda G(s)}d_s\end{pmatrix}.
\end{aligned}}
For \(V_1=v\) and \(V_2=w\) we have \(\left\lVert V_i-u_n C_i(b)\right\rVert \to0\). Indeed, \(2y^*y\) converges in norm to \(b\). Before applying the last two phases the scalar coefficients are therefore \((1+e^{i\theta})/2\) and \((1-e^{i\theta})/2\), each with vanishing operator-norm error after multiplication by \(u_n\). Both initial products converge to \(F(b),G(b)\). Continuous functional calculus gives the asserted coefficients after inserting the phases. Their relative angle is \(\lambda s\) since \(F(s)+G(s)=s\).

For Hermitian \(2\times2\) matrices \(K\) define

\JSdisplay{\begin{gathered}[c]
Q_n(K)=\sum_{i,j=1}^2 K_{ij}V_i^*V_j,\\
q_K(s)=s\, C(s)^*K C(s),\\
\eta_n=\sup_{\left\lVert K\right\rVert \le1}\left\lVert Q_n(K)-q_K(b)\right\rVert \to0 .
\end{gathered}}
Convergence is uniform since only four products occur and \(u_n^*u_n\to b\). By \(\operatorname{sp}(b)=[0,R]\) we have \(\left\lVert q_K(b)\right\rVert =\max_s\lvert q_K(s)\rvert\).

\hypertarget{j251}{}
\topic{Three spectral values and three exact linear combinations}
For \(\nu=(\nu_1,\nu_2,\nu_3)\in\mathbb S^2\) parametrize the rank-one projections by

\JSdisplay{P(\nu)=\frac12
\begin{pmatrix}
1+\nu_3&\nu_1-i \nu_2\\
\nu_1+i \nu_2&1-\nu_3
\end{pmatrix}.}
The antipodal point gives \(P(-\nu)=1-P(\nu)\). Let \(e(\varphi)=(\cos\varphi,\sin\varphi,0)\) and \(e_z=(0,0,1)\). For the column \(C(s)\) from Section~\hyperlink{j250}{9.1} direct multiplication gives

\JSdisplay{\begin{aligned}[c]
m(s)&=\sin\theta(s)\,e(\lambda s)+\cos\theta(s)\,e_z,\\
q_{P(\nu)}(s)&=\tfrac s2\left(1+m(s)\cdot \nu\right).
\end{aligned}}
Choose \(t=13/20\), \(N=2000\), \(\lambda=2\pi N/R\), and \(\Delta=R/(1000N)\). For \(j=0,1,2\) let

\JSdisplay{\begin{aligned}[c]
\alpha_j&=2\pi j/3,\qquad e_j=e(\alpha_j),\\
s_j&=R\left(t+\frac{1/2+j/3}{N}\right).
\end{aligned}}
On each interval \((s_j-\Delta,s_j+\Delta)\) let \(\theta\) increase affinely from zero to \(\pi/2\) at \(s_j\), then decrease affinely to zero. Elsewhere let \(\theta=0\). Since \(Nt\) is an integer the four values are exactly

\JSdisplay{m(R)=e_z,\qquad m(s_j)=-e_j .}
On all three intervals \(s<0.651R\) and, for every \(i\), also \(m(s)\cdot e_i\le0.51\). Indeed, the horizontal angle differs by at most \(2\pi/1000<0.01\) from that of \(-e_j\), and \(\max_i(-e_j\cdot e_i)=1/2\). Hence \(s(1+m(s)\cdot e_i)<R\) remains valid. Outside these intervals the inner product vanishes. The value at \(s=R\) gives

\JSdisplay{\max_s q_{P(e_j)}(s)=R/2\qquad (j=0,1,2).}
Choose the sequence index in Section~\hyperlink{j250}{9.1} large enough that \(\eta_n<\min(R/1000,\varepsilon/2)\) and fix the resulting pair \(v,w\). With \(\omega=e^{2\pi i/3}\) put

\JSdisplay{z_j=\frac{v+\omega^{-j}w}{\sqrt3},
\qquad \sum_{j=0}^2\omega^{-j}z_j=0 .}
By \(1+\omega+\omega^2=0\) both product sums hold exactly. Moreover, \(z_j^*z_j=(2/3)Q_n(P(e_j))\). Thus \(\left\lVert z_j\right\rVert ^2\) differs from \(R/3\) by at most \(2\eta_n/3\). The lower bound on the sum gives \(\left\lVert b\right\rVert =R\).

\hypertarget{j252}{}
\topic{The norm bound for every pair in the same span}
\runinheading{Admissible coefficients.} For \(K=K^*\) there exist unique \(\alpha\in\mathbb R\) and \(d\in\mathbb R^3\) with

\JSdisplay{\begin{aligned}[c]
\operatorname{Tr}(KP(\nu))&=\alpha+d\cdot \nu,\\
\left\lVert K\right\rVert &=\lvert\alpha\rvert+\left\lVert d\right\rVert _2 .
\end{aligned}}
Here \(\operatorname{Tr}\) is the unnormalized matrix trace. The first identity follows by inserting the four real coefficients of \(K\) in the formula for \(P(\nu)\). The extrema on the unit sphere are the two eigenvalues of \(K\). Put

\JSdisplay{B=\max\!\left(\lvert\alpha+d_3\rvert,
\max_j\!\lvert\alpha-d\cdot e_j\rvert\right).}
The three numbers \(\alpha-d\cdot e_j\) have mean \(\alpha\), and their squares have mean \(\alpha^2+(d_1^2+d_2^2)/2\). Thus \(\lvert\alpha\rvert\le B\), \(\lvert d_3\rvert\le2B\), and \(d_1^2+d_2^2\le2B^2\), hence \(\left\lVert K\right\rVert \le(1+\sqrt6)B\). At the four spectral values from Section~\hyperlink{j251}{9.1}, using \(s_j\ge tR\), we obtain

\JSdisplay{\begin{aligned}[c]
\left\lVert Q_n(K)\right\rVert &\ge tR B-\eta_n\left\lVert K\right\rVert \\
&\ge (R/6)\left\lVert K\right\rVert  .
\end{aligned}}
A relation \(r_1v+r_2w=0\) would also give \(Q_n(r^*r)=0\) for the row \(r=(r_1,r_2)\). Thus \(v,w\) are linearly independent. For \(V=(v,w)^{\mathsf T}\) the space \(L=\operatorname{span}_{\mathbb C}\{v,w\}\) has dimension two. Write any pair in \(L\) as \((x,y)^{\mathsf T}=MV\). Its initial sum is \(Q_n(M^*M)\), and \(Q_n(1)=b\). Hence

\JSdisplay{x^*x+y^*y=b\quad\Longleftrightarrow\quad M^*M=1 .}
Every such \(2\times2\) matrix is unitary and also preserves the final sum. Its rows correspond to the projections \(P(l)\) and \(P(-l)\) for some \(l\in\mathbb S^2\).

\runinheading{Lower bound for both rows.} Write \(F_*(l)=\max_s q_{P(l)}(s)\) and \(S_l=F_*(l)+F_*(-l)\). The values at \(R\) give \(R(1\pm l_3)/2\) as the respective lower bounds for \(F_*(\pm l)\). At \(s_j\) the lower bounds are \(tR(1\mp l\cdot e_j)/2\). For each \(j\) comparison of the two signs with their respective endpoint values gives

\JSdisplay{\begin{aligned}[c]
D_l&=\max_j\lvert l_3+t\, l\cdot e_j\rvert,\\
S_l&\ge R+\tfrac R2\left(D_l-(1-t)\right)_+ .
\end{aligned}}
The three equally spaced angles give

\JSdisplay{\begin{aligned}[c]
D_l^2&\ge\tfrac13\sum_{j=0}^2(l_3+t\,l\cdot e_j)^2\\
&=l_3^2+\tfrac{t^2}{2}(1-l_3^2)\ge t^2/2 .
\end{aligned}}
Each actual squared norm differs from its scalar maximum by at most \(\eta_n\). For \(t=13/20\) we have \(c_t=(t/\sqrt2-1+t)/2>0.054\). With \(\eta_n<R/1000\) this gives

\JSdisplay{\begin{aligned}[c]
\left\lVert x\right\rVert ^2+\left\lVert y\right\rVert ^2&\ge S_l-2\eta_n\\
&\ge R(1+c_t)-2\eta_n\\
&\ge 21R/20=21/40 .
\end{aligned}}
\hypertarget{j253}{}
\topic{A positive error also for approximate pairs}
Let \(x,y\in L\) satisfy \(\left\lVert x\right\rVert ^2+\left\lVert y\right\rVert ^2\le R\) and \((x,y)^{\mathsf T}=MV\). For \(d=\left\lVert b-x^*x-y^*y\right\rVert\) the estimate from Section~\hyperlink{j252}{9.1} gives

\JSdisplay{\left\lVert M^*M-1\right\rVert \le6d/R .}
If \(d<R/6\), then \(M\) is invertible. Its unitary polar factor \(U\) satisfies \(\left\lVert M-U\right\rVert \le\left\lVert M^*M-1\right\rVert\) since \(\lvert s-1\rvert\le\lvert s^2-1\rvert\) for \(s\ge0\). By \(V^*V=b\) the exact pair \((x',y')^{\mathsf T}=UV\) satisfies

\JSdisplay{\max(\left\lVert x'-x\right\rVert ,\left\lVert y'-y\right\rVert )\le6d/\sqrt R .}
All four norms are at most \(\sqrt R\). By Section~\hyperlink{j252}{9.1} the difference of the two sums of squared norms is at least \(R/20\) and by the last estimate it is at most \(24d\). Thus \(d\ge R/480\), also in the case \(d\ge R/6\). Compression to the support of \(b\) now gives

\JSdisplay{\left\lVert h-\Gamma(x)-\Gamma(y)\right\rVert \ge R/480=1/960 .}
\begin{corollary}\leavevmode\label{r253x6}\hypertarget{r253x6}{}\ignorespaces
For the fixed \(h\), Section~\hyperlink{j146}{6.5} gives exact pairs in the full algebra with norm sum arbitrarily close to \(1/2\), and Section~\hyperlink{j135}{6.4} gives three factors attaining precisely this sum. In the spaces constructed here even linear dependence of the third factor is insufficient to remove it at the critical norm sum.
\end{corollary}

\subsection{Descent for tracial coefficients and a counterexample}
\hypertarget{j254}{}
\topic{The bound for matrices of arbitrary size}
Let \(A=\mathcal Z\) and \(h=\iota_0(H)\) be as in Section~\hyperlink{j12}{3.4}, and let \(a=h_+\), \(b=h_-\), and \(R=1/2\). For a complex space \(L=\operatorname{span}\{v_1,v_2\}\subset\overline{aAb}\) and a nonzero unital \(C^*\)-algebra \(D\) use the minimal tensor product. Write

\JSdisplay{L\otimes D=
\left\{\sum_{j=1}^2v_j\otimes d_j:\ d_j\in D\right\}.}
Here a pair \(X_1,X_2\) is called exact if

\JSdisplay{\begin{aligned}[c]
\sum_{i=1}^2 X_i^*X_i&=b\otimes1,\\
\sum_{i=1}^2 X_iX_i^*&=a\otimes1.
\end{aligned}}
For \(X_i\in L\otimes D\) each equation follows from the common commutator equation by compression to the respective sign support.

\begin{theorem}\leavevmode\label{r254x5}\hypertarget{r254x5}{}\ignorespaces
For every \(\varepsilon>0\) we can choose \(L\) in \hyperlink{r249x1}{Theorem~9.1} so that for every such algebra \(D\) and every exact pair \(X_1,X_2\in L\otimes D\) there is an exact scalar pair \(x_1,x_2\in L\) with

\JSdisplay{\begin{aligned}[c]
\left\lVert x_i\right\rVert &\le\left\lVert X_i\right\rVert \qquad(i=1,2),\\
\left\lVert X_1\right\rVert ^2+\left\lVert X_2\right\rVert ^2&\ge\tfrac{21}{40}.
\end{aligned}}
In particular, for each \(D\) the minimum norm sum in \(L\otimes D\) is the same as in \(L\). Also \(L\) contains the three exact factors of Section~\hyperlink{j251}{9.1} with norm sum less than \(1/2+\varepsilon\). For \(D=M_k(\mathbb C)\) identify \(L\otimes D\) with \(M_k(L)\), and for \(D=\mathcal Z\) the factors belong to \(\mathcal Z\otimes\mathcal Z\).
\end{theorem}

\hypertarget{j255}{}
\topic{Obtaining a scalar pair from both product equations}
\runinheading{Descent theorem.} Let \(A\) be any \(C^*\)-algebra. For \(v_1,v_2\in A\) set \(b=\sum_jv_j^*v_j\) and \(a=\sum_jv_jv_j^*\). Suppose the two families

\JSdisplay{\left(v_j^*v_k\right)_{j,k=1}^2,\qquad
\left(v_jv_k^*\right)_{j,k=1}^2}
are each linearly independent over \(\mathbb C\). For every exact pair \(X_1,X_2\) in \(L\otimes D\) there exists a scalar unitary matrix \(W=(w_{ij})\in U(2)\) with

\JSdisplay{\begin{aligned}[c]
x_i&=\sum_{j=1}^2 w_{ij}v_j,\\
\left\lVert x_i\right\rVert &\le\left\lVert X_i\right\rVert \qquad(i=1,2).
\end{aligned}}
\runinheading{Two unitary matrices.} Write \(X_i=\sum_j v_j\otimes c_{ij}\), \(U=(c_{ij})\), and \(\bar U=(c_{ij}^*)\). Multiplication and comparison of the four coefficients on each side give

\JSdisplay{\begin{aligned}[c]
\sum_i c_{ij}^*c_{ik}&=\delta_{jk}1,\\
\sum_i c_{ij}c_{ik}^*&=\delta_{jk}1 .
\end{aligned}}
Compare coefficients by applying the four coordinate functionals extended to \(A\) by Hahn–Banach. Thus \(U,\bar U\) are isometries in \(M_2(D)\). For the positive matrix \(1-UU^*\),

\JSdisplay{\sum_i(1-UU^*)_{ii}
=2\,1-\sum_{i,j}c_{ij}c_{ij}^*=0.}
and both diagonal entries are positive and therefore zero. A positive matrix with zero diagonal vanishes, as seen by taking its square root. The same argument for \(\bar U\) gives \(UU^*=\bar U\bar U^*=1\). These two unitarity relations are also the defining matrix relations of the free unitary quantum group for \(F=1\) \cite[Section~2.1]{das-franz-kula-skalski}.

\runinheading{A commutative subalgebra.} For the first row of \(U\) form

\JSdisplay{\begin{aligned}[c]
P&=U^*\begin{pmatrix}1&0\\0&0\end{pmatrix}U
=\begin{pmatrix}T&S\\S^*&1-T\end{pmatrix},\\
T&=c_{11}^*c_{11},\qquad S=c_{11}^*c_{12}.
\end{aligned}}
The lower right entry follows from \((\bar U\bar U^*)_{11}=1\). Comparing the diagonal and upper off-diagonal entries in \(P^2=P\) gives

\JSdisplay{SS^*=S^*S=T-T^2,\qquad TS=ST .}
Hence \(E=C^*(1,T,S)\subset D\) is commutative. For every character \(\chi\) of \(E\), the matrix \(\chi(P)\) is a scalar projection of matrix trace one. Choose a unit row \(r_1\) with \(r_1^*r_1=\chi(P)\) and an orthogonal unit row \(r_2\). For \(P_1=P\) and \(P_2=1-P\) we have

\JSdisplay{\begin{aligned}[c]
X_i^*X_i&=\sum_{j,k}v_j^*v_k\otimes(P_i)_{jk},\\
x_i^*x_i&=(\mathrm{id}\otimes\chi)(X_i^*X_i),\\
x_i&=\sum_j(r_i)_jv_j .
\end{aligned}}
Evaluation on \(A\otimes E\) is contractive. The matrix with rows \(r_1,r_2\) is unitary and preserves both product sums. Conversely, each scalar pair gives the same norms via \(x_i\mapsto x_i\otimes1\). Coefficient comparison forces a unitary matrix for an exact scalar pair, so compactness of \(U(2)\) ensures attainment of the scalar minimum.

\hypertarget{j256}{}
\topic{Independence of products on both sides}
For the pair \(V_1,V_2\) from Section~\hyperlink{j250}{9.1} with sequence index \(n\) define on \(M_2(\mathbb C)\)

\JSdisplay{\begin{aligned}[c]
G_n^-(K)&=\sum_{j,k}K_{jk}V_j^*V_k,\\
G_n^+(K)&=\sum_{j,k}K_{jk}V_jV_k^* .
\end{aligned}}
\begin{lemma}\leavevmode\label{r256x2}\hypertarget{r256x2}{}\ignorespaces
For all sufficiently large \(n\) the following holds on both sides for every complex matrix \(K\),

\JSdisplay{\left\lVert G_n^\pm(K)\right\rVert \ge(R/12)\left\lVert K\right\rVert .}
\end{lemma}

For Hermitian \(K\) the initial side with \(R/6\) is already Section~\hyperlink{j252}{9.1}. On the final side use \(\left\lVert V_j-u_nC_j(b)\right\rVert \to0\) from Section~\hyperlink{j250}{9.1}. Write \(f_K(s)=C(s)^*K^{\mathsf T}C(s)\). Uniformly on the unit ball,

\JSdisplay{\left\lVert G_n^+(K)-u_n f_K(b)u_n^*\right\rVert \longrightarrow0 .}
and polar decomposition of \(u_n\) in the bidual gives for every \(f=f_K(b)\)

\JSdisplay{\left\lVert u_n f u_n^*\right\rVert =\left\lVert \left|u_n\right| f \left|u_n\right|\right\rVert  .}
Since \(\left|u_n\right|\to b^{1/2}\) and \(\left\lVert f\right\rVert \le\left\lVert K\right\rVert\), the right-hand side converges uniformly to \(\max_{0\le s\le R} s\,\left|f_K(s)\right|\). For Hermitian matrices the four spectral values from Section~\hyperlink{j251}{9.1} give the same lower bound as there, now for \(K^{\mathsf T}\). Before the approximation error this is at least \(tR\left\lVert K\right\rVert /(1+\sqrt6)\) with \(t=13/20\). For large \(n\) the bound \(R\left\lVert K\right\rVert /6\) remains. Both maps preserve adjoints. For a general \(K\) at least one of its two Hermitian parts \(\operatorname{Re}K,\operatorname{Im}K\) has norm at least \(\left\lVert K\right\rVert /2\). This proves the assertion.

Choose \(n\) sufficiently large for \hyperlink{r256x2}{Lemma~9.4} and the \(\varepsilon\) requirement in Section~\hyperlink{j251}{9.1} to hold simultaneously. The descent theorem and the scalar bound of Section~\hyperlink{j252}{9.1} give \hyperlink{r254x5}{Theorem~9.3}.

\hypertarget{j259}{}
\topic{Matrix pairs in an arbitrary two-dimensional space}
\emph{Concerning \hyperlink{kern259}{Theorem J}.}\par
\hypertarget{j257}{}
\topic{Scalar Gram matrices}
For linearly independent families of initial and final products the descent below has a direct form. Let $e_1,e_2$ be a basis of $L$, and let $D$ be unital with a tracial state.

Write \(X_i=\sum_j e_j\otimes c_{ij}\). Comparing on the initial side gives scalars \(B_{jk}\) and on the final side scalars \(A_{jk}\) such that

\JSdisplay{\begin{aligned}[c]
\sum_i c_{ij}^*c_{ik}&=B_{jk}1,\\
\sum_i c_{ij}c_{ik}^*&=A_{jk}1 .
\end{aligned}}
Here \(b,a\) belong to the respective spans of the four products, as applying \(\mathrm{id}\otimes\tau\) shows. The trace gives \(A_{jk}=B_{kj}\), and \(B=(B_{jk})\) is positive. Put

\JSdisplay{v_\ell=\sum_j (B^{1/2})_{\ell j}e_j .}
Then \(\sum_\ell v_\ell^*v_\ell=b\) and \(\sum_\ell v_\ell v_\ell^*=a\). If \(B\) is invertible this is a change of basis. Both product families remain independent and Section~\hyperlink{j255}{9.2} gives the norm bounds.

If \(B\) has rank one, diagonalize \(B\) by a scalar unitary change of basis. The second coefficient column vanishes since the sum of its two positive squares is zero. After scaling the factors are \(X_i=v\otimes d_i\) with \(\sum_i d_i^*d_i=\sum_i d_i d_i^*=1\). Thus the elements

\JSdisplay{x_i=\sqrt{\tau(d_i^*d_i)}\,v}
give both product sums and the required individual bounds. At \(B=0\) both factors are zero.

\hypertarget{j260}{}
\topic{The determinant measures the difference of the traces of the squares}
\begin{lemma}\leavevmode\label{r260x0}\hypertarget{r260x0}{}\ignorespaces
Let \(A\) be a \(C^*\)-algebra with faithful tracial state \(\tau\). For arbitrary \(v_1,v_2\in A\) and \(K\in M_2(\mathbb C)\) put

\JSdisplay{\begin{aligned}[c]
Q(K)&=\sum_{j,k}K_{jk}v_j^*v_k,\\
P(K)&=\sum_{j,k}K_{kj}v_jv_k^*,\\
b&=Q(1),\qquad c=P(1).
\end{aligned}}
For Hermitian \(K\) we have, with \(\Delta=\tau(b^2)-\tau(c^2)\),

\JSdisplay{\left\lVert Q(K)\right\rVert _{2,\tau}^2-\left\lVert P(K)\right\rVert _{2,\tau}^2
=\det(K)\,\Delta .}
\end{lemma}

Diagonalize \(K=U^*\operatorname{diag}(\lambda,\mu)U\) and write \((x,y)^{\mathsf T}=U(v_1,v_2)^{\mathsf T}\). For \(Q(K)\) the coefficients \(\lambda,\mu\) multiply \(x^*x,y^*y\), and for \(P(K)\) they multiply \(xx^*,yy^*\). The terms involving \(\lambda^2\) and \(\mu^2\) cancel individually under the trace. The remaining difference is \(\lambda\mu\) times that for \(\lambda=\mu=1\) and hence equals \(\det(K)\Delta\).

For \(\Delta=0\) it follows that for every complex \(K\),

\JSdisplay{\begin{aligned}[c]
\left\lVert Q(K)\right\rVert _{2,\tau}&=\left\lVert P(K)\right\rVert _{2,\tau},\\
\ker Q&=\ker P.
\end{aligned}}
by splitting \(K\) into real and imaginary parts. Both maps preserve adjoints, and in the squared \(2\)-norm the mixed commutator has trace zero. Equality of the kernels uses faithfulness of \(\tau\).

\runinheading{One side suffices.} Each finite family \(y_\ell=\sum_j r_{\ell j}v_j\) has initial sum \(Q(K)\) and final sum \(P(K)\) for \(K=r^*r\). Hence for \(\Delta=0\) we have

\JSdisplay{\sum_\ell y_\ell^*y_\ell=b
\quad\Longleftrightarrow\quad
\sum_\ell y_\ell y_\ell^*=c .}
If \(b\ne0\), then \(\ker Q\ne0\) if and only if the span contains a factor \(u\) with \(u^*u=b\) and \(uu^*=c\). Choose a Hermitian \(J\ne0\) in the common kernel and its sign so that \(\lambda_{\max}(J)>0\). The matrix

\JSdisplay{M=1-J/\lambda_{\max}(J)}
is positive and singular, satisfies \(Q(M)=b\) and \(P(M)=c\), and has rank one. Write \(M=r^*r\) and put \(u=\sum_jr_jv_j\). Conversely, each such factor gives the kernel matrix \(1-r^*r\ne0\).

For the embeddings from Section~\hyperlink{j32}{4.3} no such factor can exist at \(c=a\) since \(au=ub\) and the directed corner give \(hu+uh=0\). Thus for \textbf{every} exact pair at these embeddings both the four initial products and the four final products are linearly independent.

\runinheading{Test for a critical split.} Now let \(c=a\) for the fixed \(h\) and \(0<t<R\). For nontrivial kernel scalar splitting of \(u\) realizes each prescribed \(t,R-t\). At \(\ker Q=0\) the squared norms \(t,R-t\) are attainable in this span precisely when a rank-one projection \(P_0\in M_2(\mathbb C)\) satisfies both order bounds

\JSdisplay{b-(R-t)1\ \le\ Q(P_0)\ \le\ t1 .}
Indeed, the coefficient matrix \(U\) of every exact pair satisfies \(Q(U^*U)=Q(1)\) and is therefore unitary. Its first row determines \(P_0\) and its second \(1-P_0\). Conversely the orthogonal rows give the product equations, and \(\left\lVert b\right\rVert =R\) forces equality in both norm bounds. The test ranges over the matrices

\JSdisplay{\begin{gathered}[c]
P_0=\begin{pmatrix}s&z\\ \bar z&1-s\end{pmatrix},\\
0\le s\le1,\qquad \left|z\right|^2=s(1-s).
\end{gathered}}
\hypertarget{j261}{}
\topic{The tracial state gives the initial scalar pair}
\begin{proof}[Proof of \hyperlink{r259x2}{Theorem~J}]
 Write \(X_i=\sum_j e_j\otimes d_{ij}\) in a basis of \(L\) with at most two vectors. Let \(\sigma\) be a tracial state on \(D\). The positive scalar matrix

\JSdisplay{B_{jk}=\sum_i\sigma(d_{ij}^*d_{ik})}
determines both sums since \(\sigma(d_{ij}d_{ik}^*)=\sigma(d_{ik}^*d_{ij})\). Applying \(\mathrm{id}\otimes\sigma\) gives

\JSdisplay{\begin{aligned}[c]
b&=\sum_{j,k}B_{jk}e_j^*e_k,\\
a&=\sum_{j,k}B_{kj}e_je_k^*.
\end{aligned}}
A decomposition \(B=S^*S\) with \(\operatorname{rank}B\) rows gives the scalar factors \(v_\ell=\sum_j S_{\ell j}e_j\). Rank one already gives a single factor \(u\). At rank two \(v_1,v_2\) form a basis of \(L\). For these \hyperlink{r260x0}{Lemma~9.5} holds with \(c=a\) and \(\Delta=0\).

If \(\ker Q=0\), both product families are independent. Section~\hyperlink{j255}{9.2} gives a scalar unitary change of basis with the required individual bounds. If \(\ker Q\ne0\), Section~\hyperlink{j260}{9.2} again gives a single factor \(u\).

In the single-factor case \(\left\lVert u\right\rVert ^2=\left\lVert a\right\rVert =\left\lVert b\right\rVert\). Denote this value by \(R\). Choose \(s_1,s_2\ge0\) with

\JSdisplay{s_1+s_2=R,\qquad s_i\le\left\lVert X_i\right\rVert ^2 .}
which is possible by \(R\le\sum_i\left\lVert X_i\right\rVert ^2\). The factors \(x_i=\sqrt{s_i/R}\,u\) give both product sums and the required norms.
\end{proof}

If \(L\) already contains an exact scalar pair for \(a,b\), descent holds for every nonzero unital coefficient algebra. The initial pair gives either a single factor or a basis to which Sections~\hyperlink{j260}{9.2} and \hyperlink{j255}{9.2} apply. Equality of the second trace moments already suffices for this conclusion.

\hypertarget{j262}{}
\topic{A limit for increasing matrix sizes}
\begin{corollary}\leavevmode\label{r262x0}\hypertarget{r262x0}{}\ignorespaces
Fix \(L\) from Section~\hyperlink{j259}{9.2}. For each \(m\) let \(D_m\) be a unital \(C^*\)-algebra with tracial state and let \(X_{1,m},X_{2,m}\in L\otimes D_m\). Suppose both product errors tend to zero in operator norm. If \(\limsup_m\left\lVert X_{i,m}\right\rVert ^2\le s_i<\infty\), there is an exact scalar pair in \(L\) with \(\left\lVert x_i\right\rVert ^2\le s_i\).
\end{corollary}

Choose a free ultrafilter \(\omega\). In the fixed basis of \(L\) all coefficient sequences are bounded, by applying the coordinate functionals extended to \(A\) by Hahn–Banach. Thus the norm ultraproduct \(D_\omega\) contains a pair \(X_{i,\omega}\in L\otimes D_\omega\). The state

\JSdisplay{\sigma_\omega([(d_m)])=\lim_\omega\sigma_m(d_m)}
is tracial. For every finite sum with fixed \(f_j\in A\) and bounded \(d_{j,m}\in D_m\) we have

\JSdisplay{\begin{aligned}[c]
&\left\lVert \sum_j f_j\otimes[(d_{j,m})]\right\rVert\\
&\quad{}\le\lim_\omega\left\lVert \sum_j f_j\otimes d_{j,m}\right\rVert .
\end{aligned}}
In \(A\otimes_{\min}\prod_mD_m\) the norm of the sum is the supremum of the coordinate norms, by the direct sum of faithful representations. For every set in \(\omega\) we may set coefficients outside it to zero before taking the quotient. The infimum of the resulting upper bounds gives the formula. Applied to factors and product errors it gives an exact pair in \(L\otimes D_\omega\) with the prescribed norm bounds. Applying \hyperlink{r259x2}{Theorem~J} yields the scalar pair.

This remains true for two-dimensional spaces \(L_m\) with bases \(e_{j,m}\to e_j\) converging in operator norm, provided \(e_1,e_2\) are linearly independent. The coordinate functionals for these bases are then uniformly bounded, since the basis maps from \(\mathbb C^2\) converge in norm to a map bounded below. The replacement \(e_{j,m}\mapsto e_j\) changes each factor and hence both product sums by a term tending to zero in norm.

\hypertarget{j263}{}
\phantomsection\label{ex263}
\topic{A coefficient algebra without a trace}
The trace hypothesis in \hyperlink{r259x2}{Theorem~J} has a concrete role for freely prescribed \(L\). In \(M_4(\mathbb C)\) with matrix units \(e_{ij}\) consider

\JSdisplay{\begin{aligned}[c]
b&=(2e_{11}+e_{22})/4,\\
a&=(e_{33}+2e_{44})/4,\\
L&=\operatorname{span}\{e_{31},e_{42}\}.
\end{aligned}}
The two positive operators have the same eigenvalues. In \(D=\mathcal B(\ell^2(\mathbb N_0))\) let \(s_1,s_2\) be the isometries onto the even and odd basis vectors respectively. We have \(s_i^*s_i=1\) and \(\sum_i s_i s_i^*=1\). Thus

\JSdisplay{X_i=\tfrac12(e_{31}\otimes s_i+e_{42}\otimes s_i^*)}
form an exact pair for \(a\otimes1,b\otimes1\) with both squared norms \(1/4\). In every scalar family from \(L\) the initial sum at entry \((1,1)\) has the same value as the final sum at entry \((3,3)\). The prescribed values there are \(1/2\) and \(1/4\). The least common error, measured by the maximum of the two operator-norm errors, is \(1/8\), attained by \(\sqrt{3/8}\,e_{31},\sqrt{3/8}\,e_{42}\). This illustrates the general descent statement for symmetric spectral data.

\hypertarget{j258}{}
\topic{A common positive error bound for a small norm sum}
Choose \(n_0\) large enough that Section~\hyperlink{j252}{9.1} and \hyperlink{r256x2}{Lemma~9.4} apply for all \(n\ge n_0\). Let \(L_n=\operatorname{span}\{V_{1,n},V_{2,n}\}\). For \(X_i\in L_n\otimes D\) put

\JSdisplay{\begin{aligned}[c]
E_-&=\left\lVert b\otimes1-\sum_i X_i^*X_i\right\rVert ,\\
E_+&=\left\lVert a\otimes1-\sum_i X_iX_i^*\right\rVert ,\\
E&=\max(E_-,E_+).
\end{aligned}}
By orthogonality of the supports of \(a,b\), the quantity \(E\) is exactly the norm error in the commutator equation for \(h\otimes1\).

\begin{theorem}\leavevmode\label{r258x3}\hypertarget{r258x3}{}\ignorespaces
For every \(B_0<21/40\) there exists \(\delta(B_0)>0\) common to all \(n\ge n_0\) and all nonzero unital \(D\) such that

\JSdisplay{\begin{gathered}[c]
\left\lVert X_1\right\rVert ^2+\left\lVert X_2\right\rVert ^2\le B_0\\
\Longrightarrow\qquad E\ge\delta(B_0).
\end{gathered}}
In particular this holds at the critical value \(B_0=1/2\) and also at \(B_0=41/80\).
\end{theorem}

\begin{proof}
 Suppose a sequence \(n_m,D_m,X_{i,m}\) satisfied the specified norm bound and \(E_m\to0\). Write \(X_{i,m}=\sum_j V_{j,n_m}\otimes c_{ij,m}\) and \(\gamma=R/12\). For each scalar row \(r\) we obtain from \hyperlink{r256x2}{Lemma~9.4}

\JSdisplay{\begin{aligned}[c]
&\left\lVert \sum_j r_jV_{j,n_m}\right\rVert ^2\\
&\quad{}=\left\lVert G_{n_m}^-(r^*r)\right\rVert \ge\gamma\left\lVert r\right\rVert _2^2 .
\end{aligned}}
Hence the coordinate functionals for \(V_{j,n_m}\) have norm at most \(\gamma^{-1/2}\) and those for each product family have norm at most \(\gamma^{-1}\). Applying their Hahn–Banach extensions to the first tensor factor gives uniformly bounded \(c_{ij,m}\). Applied to the two product errors they bound the defect in each relation of Section~\hyperlink{j255}{9.2} by \(E_m/\gamma\) in norm.

Choose a free ultrafilter \(\omega\) on \(\mathbb N\). In the norm ultraproduct \(D_\omega\) of the \(D_m\), every bounded sequence with \(\lim_\omega\left\lVert d_m\right\rVert =0\) vanishes. The classes \(c_{ij}=[(c_{ij,m})]\) satisfy both relations of Section~\hyperlink{j255}{9.2} exactly. Hence there are the same projections \(P_1,P_2\) over a commutative subalgebra, a character \(\chi\), and two orthogonal scalar unit rows \(r_1,r_2\).

These \textbf{fixed} rows give an exact scalar pair \(x_{i,m}=\sum_j(r_i)_j V_{j,n_m}\) for each \(m\). To compare their norms choose for each \(i,m\) a state \(\varphi_{i,m}\) on \(A\) attaining the norm of \(x_{i,m}^*x_{i,m}\). Let \(Z_i\in D_\omega\) be the class of the positive elements

\JSdisplay{(\varphi_{i,m}\otimes\mathrm{id})(X_{i,m}^*X_{i,m}).}
Multiplying out gives \(Z_i\) as the sum of the entries \((P_i)_{jk}\) with scalar coefficients \(\lim_\omega\varphi_{i,m}(V_{j,n_m}^*V_{k,n_m})\). Hence \(Z_i\) belongs to the domain of \(\chi\), and

\JSdisplay{\begin{aligned}[c]
\lim_\omega\left\lVert x_{i,m}\right\rVert ^2&=\chi(Z_i)\\
&\le\lim_\omega\left\lVert X_{i,m}\right\rVert ^2 .
\end{aligned}}
Summing gives \(21/40\le B_0\) by Section~\hyperlink{j252}{9.1}. This contradiction proves existence of \(\delta(B_0)\).
\end{proof}

\begin{corollary}\leavevmode\label{r258x15}\hypertarget{r258x15}{}\ignorespaces
For the fixed element an exact pair after tensoring with \(\mathcal Z\) would already give a solution in \(\mathcal Z\) if its first-side coefficients lie in a space as in \hyperlink{r259x2}{Theorem~J}. In the spaces \(L_n\), the critical norm split is excluded by \hyperlink{r254x5}{Theorem~9.3}.
\end{corollary}

\hypertarget{j264}{}
\topic{The exact remaining error for the fixed Jiang–Su element}
\begin{theorem}\leavevmode\label{r264x0}\hypertarget{r264x0}{}\ignorespaces
For every \(\eta>0\) there exist \(v_1,v_2\in\overline{aAb}\) with

\JSdisplay{\begin{aligned}[c]
\sum_i v_i^*v_i&=b,\qquad \left\lVert v_i\right\rVert ^2=\tfrac14,\\
c&=\sum_i v_iv_i^*,\qquad H=a-c,\\
0<\left\lVert H\right\rVert &<\eta,\qquad \tau(c^2)=\tau(b^2).
\end{aligned}}
In \(L=\operatorname{span}\{v_1,v_2\}\) the number \(\left\lVert H\right\rVert\) is the \textbf{minimum possible final error} at exact initial sum. This holds for any finite number of factors and also for \(L\otimes D\) whenever \(D\) has a tracial state.
\end{theorem}

\runinheading{Construction.} In Section~\hyperlink{j155}{8.3} choose the test \(f(s)=s^2\) and the split \(t=1/4\). There \(k=c-b\) with \(cb=0\), so \(\tau(k^2)=\tau(h^2)\) gives precisely \(\tau(c^2)=\tau(a^2)\). Section~\hyperlink{j157}{12.7} gives \(H\ne0\) at arbitrarily small norm since the remainder there before unitary transport back, divided by the rotation angle, tends to \([K_1,W]\ne0\). The factors can be chosen linearly independent. Proportional factors would give \(v_2^*v_2=b/2\). Then replace \(v_2\) by \(v_2e^{ib}\), preserving both products and precluding proportionality by \(\operatorname{sp}(b)=[0,1/2]\).

\runinheading{Sharp bound.} For arbitrary \(Y_1,\ldots,Y_m\in L\otimes D\) put \(S_-=\sum_\ell Y_\ell^*Y_\ell\) and \(S_+=\sum_\ell Y_\ell Y_\ell^*\). For a tracial state \(\sigma\) on \(D\) let \(B_Y,C_Y\) denote the images of \(S_-,S_+\) under \(\mathrm{id}\otimes\sigma\). The calculation of Section~\hyperlink{j261}{9.2} gives a positive \(2\times2\) matrix \(K\) with \(B_Y=Q(K)\) and \(C_Y=P(K)\) for the present \(v_i\). Applying \hyperlink{r260x0}{Lemma~9.5} yields

\JSdisplay{\left\lVert C_Y-c\right\rVert _{2,\tau}=\left\lVert B_Y-b\right\rVert _{2,\tau}.}
Hence at exact initial sum \(C_Y=c\). Contractivity of \(\mathrm{id}\otimes\sigma\) gives the lower bound and the pair \(v_i\otimes1\) gives equality. Allowing \(m\) to vary, the result is

\JSdisplay{\begin{gathered}[c]
\min_{S_-=b\otimes1}
\left\lVert a\otimes1-S_+\right\rVert 
=\left\lVert H\right\rVert >0,\\
Y_\ell\in L\otimes D,\qquad 1\le m<\infty .
\end{gathered}}
If both sides have operator-norm errors \(E_-,E_+\), the same identity and the triangle inequality give \(\left\lVert H\right\rVert _{2,\tau}\le E_-+E_+\). The span may change on passing to \(\eta\downarrow0\).

\subsection{Finite spectral tests and polynomial coefficients}
\hypertarget{j265}{}
\topic{Norm error with finitely many prescribed spectral values}
Let \(A=\mathcal Z\), let \(h=\iota_0(H)\) be the fixed element from Section~\hyperlink{j12}{3.4}, and put

\JSdisplay{\begin{gathered}[c]
a=h_+,\quad b=h_-,\quad R=\left\lVert h\right\rVert =\tfrac12,\\
E=\overline{aAb},\qquad \Gamma(x)=xx^*-x^*x .
\end{gathered}}
For a linear subspace \(S\subset E\) and \(s,t\ge0\) denote by \(d_S(s,t)\) the infimum of \(\left\lVert h-\Gamma(x)-\Gamma(y)\right\rVert\) over \(x,y\in S\) with \(\left\lVert x\right\rVert ^2\le s\) and \(\left\lVert y\right\rVert ^2\le t\). By orthogonality of the sign supports this error is the maximum of the errors in the two positive product equations.

\begin{theorem}\leavevmode\label{r265x3}\hypertarget{r265x3}{}\ignorespaces
For \(0<\delta<R/2\) and \(0<\rho<R\) there exist a finite set \(F\subset(R-\rho,R)\) and an exact pair \(V_1,V_2\in E\). With the spectral projection \(P=1_F(b)\) in the universal bidual \(A^{**}\) put

\JSdisplay{\begin{aligned}[c]
D&=\operatorname{span}_{\mathbb C}\{V_1P,V_2P\},\\
L&=\{x\in E:xP\in D\}.
\end{aligned}}
The space \(L\) is closed in operator norm, and its operator-norm unit ball is dense in the unit ball of \(E\) for the tracial \(2\)-norm. For \textbf{all} \(s,t\ge0\) we have, with \(m=\min(s,t)\),

\JSdisplay{\begin{gathered}[c]
d_E(s,t)=(R-s-t)_+,\\
\begin{aligned}[c]
&(R-m-\delta)_+\le d_L(s,t)\\
&\quad{}\le(R-m)_+ .
\end{aligned}
\end{gathered}}
where \(u_+=\max(u,0)\) for real \(u\). The upper bound for \(d_L\) applies to every linear space containing an exact pair. The construction approaches it within \(\delta\) simultaneously for all prescribed norms.
\end{theorem}

\begin{example}\leavevmode\label{r265x8}\hypertarget{r265x8}{}\ignorespaces
At \(\delta=1/100\) every exact pair in \(L\) requires a squared norm of at least \(0.49\) for \textbf{each} factor. If both values are bounded by \(0.25\), the error lies between \(0.24\) and \(0.25\). By Section~\hyperlink{j150}{6.5} the same \(h\) has exact pairs in \(E\) with both values arbitrarily close to \(0.25\).
\end{example}

\hypertarget{j266}{}
\topic{Finitely many spectral values determine the coefficient norm}
\begin{lemma}\leavevmode\label{r266x0}\hypertarget{r266x0}{}\ignorespaces
The set \(F\) and the exact pair can be chosen so that for every Hermitian \(2\times2\) matrix \(K\),

\JSdisplay{\begin{gathered}[c]
Q(K)=\sum_{j,k=1}^2 K_{jk}V_j^*V_k,\\
\left\lVert P Q(K)P\right\rVert \ \ge\ (R-\delta)\left\lVert K\right\rVert .
\end{gathered}}
\end{lemma}

\begin{proof}
 Section~\hyperlink{j146}{6.5} gives exact pairs \(u_n,d_n\) for \(a,b\) with \(\left\lVert d_n\right\rVert \to0\) by letting the first prescribed norm tend to zero and calling the small factor \(d_n\). Hence

\JSdisplay{\begin{gathered}[c]
u_n^*u_n\longrightarrow b,\qquad u_nu_n^*\longrightarrow a,\\
\left\lVert u_n\right\rVert ^2\le R .
\end{gathered}}
Use the two scalar changes of basis and the spectral phases of Section~\hyperlink{j250}{9.1}. For a continuous function \(\theta:[0,2R]\to[0,\pi]\) and a parameter \(\lambda>0\) we obtain exact pairs \(V_{1,n},V_{2,n}\) whose maps \(Q_n\) satisfy

\JSdisplay{\begin{gathered}[c]
c(s)=
\begin{pmatrix}
\cos(\theta(s)/2)\\
e^{i\lambda s}\sin(\theta(s)/2)
\end{pmatrix},\\
f_K(s)=s\,c(s)^*Kc(s),\\
\sup_{\left\lVert K\right\rVert \le1}\left\lVert Q_n(K)-f_K(b)\right\rVert \longrightarrow0 .
\end{gathered}}
The calculation holds on the entire indicated angle interval. First mix \(u_n,d_n\) to obtain \(x_n=(u_n+d_n)/\sqrt2\) and \(y_n=(u_n-d_n)/\sqrt2\). Replace \(y_n\) by \(y_n\exp(i\theta(2y_n^*y_n))\) and apply the same mixing again. Denote the new factors by \(z_1,z_2\) and set

\JSdisplay{\begin{aligned}[c]
V_{1,n}&=z_1 e^{-i\lambda z_1^*z_1},\\
V_{2,n}&=i z_2 e^{i\lambda z_2^*z_2}.
\end{aligned}}
Each step preserves both product sums. Since \(2y_n^*y_n\to b\), the coefficients before the final phases are the functions \((1+e^{i\theta})/2\) and \((1-e^{i\theta})/2\) evaluated at \(b\), up to a norm error vanishing after multiplication by \(u_n\). Thus the initial products of \(z_1,z_2\) converge to \(b\cos^2(\theta(b)/2)\) and \(b\sin^2(\theta(b)/2)\). After the final phases the coefficient column is precisely \(c\) up to a common scalar phase function. In \(Q_n\) this common phase cancels in the limit. The four product convergences give uniformity on the unit ball.

Choose \(0<\rho_0<\min(\rho,\delta/4)\) and a finite net of rank-one projections \(p_j\) in \(M_2(\mathbb C)\) with mesh less than \(\delta/(4R)\) in the matrix trace norm \(\left\lVert \cdot\right\rVert _1\) (unnormalized matrix trace). Thus for every Hermitian matrix \(K\) there exists \(p_j\) with

\JSdisplay{\lvert\operatorname{Tr}(Kp_j)\rvert
\ge (1-\delta/(4R))\left\lVert K\right\rVert .}
by approximating an eigenprojection for an eigenvalue of absolute value \(\left\lVert K\right\rVert\) and using duality of the two matrix norms. For each \(p_j\) write a unit vector in the form \((\cos(\theta_j/2),e^{i\phi_j}\sin(\theta_j/2))^{\mathsf T}\). Split \((R-\rho_0,R)\) into that many disjoint open subintervals. Choose \(\lambda\) large enough that each subinterval has length greater than \(2\pi/\lambda\). In subinterval number \(j\) choose \(s_j\) with \(e^{i\lambda s_j}=e^{i\phi_j}\). Linear interpolation gives \(\theta(s_j)=\theta_j\). Thus \(c(s_j)c(s_j)^*=p_j\).

Set \(F=\{s_j\}\) and \(P=1_F(b)\). Each spectral value has a nonzero eigenprojection in the universal bidual by state extension of point evaluation on \(C^*(1,b)\). Hence

\JSdisplay{\begin{aligned}[c]
\left\lVert P f_K(b)P\right\rVert &=\max_j s_j\lvert\operatorname{Tr}(Kp_j)\rvert\\
&\ge (R-\delta/2)\left\lVert K\right\rVert .
\end{aligned}}
Fix \(n\) with uniform approximation error less than \(\delta/2\) and put \(V_j=V_{j,n}\). Compressing the difference by \(P\) proves the lemma.
\end{proof}

\hypertarget{j267}{}
\topic{The lower bound for two factors and for arbitrary finite families}
Put \(c=R-\delta\). For \(x\in L\) there is a unique row \(r\in M_{1,2}(\mathbb C)\) with \(xP=(r_1V_1+r_2V_2)P\). By \hyperlink{r266x0}{Lemma~9.12},

\JSdisplay{\left\lVert xP\right\rVert ^2=\left\lVert P Q(r^*r)P\right\rVert \ge c\left\lVert r\right\rVert _2^2 .}
and for \(x_1,\ldots,x_k\in L\) let \(r_i\) denote the corresponding rows. Set \(K=\sum_i r_i^*r_i\) and

\JSdisplay{e_P=\left\lVert P\left(b-\sum_i x_i^*x_i\right)P\right\rVert .}
Since \(Q(1)=b\), we have \(e_P=\left\lVert P Q(1-K)P\right\rVert \ge c\left\lVert 1-K\right\rVert\). An exact initial sum therefore gives \(K=1\). For two rows their coefficient matrix is then unitary and both squared norms are at least \(c\).

For two rows \(\lambda_{\min}(K)\le\min_i\left\lVert r_i\right\rVert _2^2\), since \(K=M^*M\) and \(MM^*\) have the same eigenvalues for the square matrix \(M\) with rows \(r_i\). The diagonal entries of \(MM^*\) are \(\left\lVert r_i\right\rVert _2^2\). Thus \(\left\lVert x_1\right\rVert ^2\le s\) and \(\left\lVert x_2\right\rVert ^2\le t\) give

\JSdisplay{\begin{aligned}[c]
e_P&\ge c(1-\lambda_{\min}(K))_+\\
&\ge(c-\min(s,t))_+ .
\end{aligned}}
For any finite number of rows addition gives

\JSdisplay{\sum_{i=1}^k\left\lVert x_i\right\rVert ^2+2 e_P\ \ge\ 2(R-\delta).}
since the norm sum is at least \(c\operatorname{Tr}K\) and \(\operatorname{Tr}K\ge2-2\left\lVert 1-K\right\rVert\). In particular with total budget \(R\) the error is at least \(R/2-\delta\) even with an unrestricted number of factors. Compression to \(P\) alone yields all the lower bounds.

\hypertarget{j268}{}
\topic{Sharpness and approximation in tracial norms}
\runinheading{Upper bound in \(L\).} Multiply the two exact factors \(V_1,V_2\) by \(\sqrt{\min(1,m/R)}\), where \(m=\min(s,t)\). Both squared norms of the initial pair are at most \(R\). The scaled pair therefore satisfies the prescribed bounds and has error \((R-m)_+\).

\runinheading{The entire corner.} For all factors satisfying the bounds \(s,t\) the initial error is at least \((R-s-t)_+\). For the reverse inequality choose \(0\le s'\le s\) and \(0\le t'\le t\) with \(s'+t'=\min(s+t,R)\). The two factors

\JSdisplay{\sqrt{s'/R}\,u_n,\qquad \sqrt{t'/R}\,u_n}
satisfy the bounds. By \(\Gamma(u_n)\to h\) their error tends to \((R-s-t)_+\), also for \(s=0\) or \(t=0\).

\runinheading{Density at fixed norm bounds.} The map \(x\mapsto xP\) is norm-continuous and \(D\) is finite dimensional. Thus \(L\) is norm closed. For each \(x\in E\) and each natural number \(j\) put

\JSdisplay{\begin{gathered}[c]
g_j(s)=\min(1,j\,\operatorname{dist}(s,F)),\\
x_j=x g_j(b)\in E,\\
x_jP=0,\qquad \left\lVert x_j\right\rVert \le\left\lVert x\right\rVert .
\end{gathered}}
The trace measure of \(b\) has no atoms at the positive points of \(F\). Thus dominated convergence gives

\JSdisplay{\begin{aligned}[c]
&\left\lVert x-x_j\right\rVert _{2,\tau}^2\\
&\quad{}\le\left\lVert x\right\rVert ^2\tau((1-g_j(b))^2)\longrightarrow0 .
\end{aligned}}
On norm-bounded sets we likewise obtain convergence in every tracial norm \(\left\lVert \cdot\right\rVert _{p,\tau}\) with \(1\le p<\infty\). For \(p>2\) use \(\tau(\lvert z\rvert^p)\le\left\lVert z\right\rVert ^{p-2}\tau(\lvert z\rvert^2)\), and for \(p<2\) use monotonicity of the norms under a normalized trace.

In particular, \textbf{the same \(L\)} contains a sequence of pairs with both squared norms at most \(1/4\) whose commutator sums converge to \(h\) in every finite tracial norm. First choose in \(E\) the pairs described above for \(s=t=R/2\), and for each pair cut both factors down on the right by the same \(g_j(b)\). On this bounded set multiplication and taking adjoints are continuous in \(2\)-norm. Choose \(j\) large enough that the additional \(2\)-norm error is less than \(1/n\). For all these pairs the operator-norm bound in Section~\hyperlink{j267}{9.3} applies.

\hypertarget{j269}{}
\topic{Deviation of an exact pair at the selected spectral values}
Let \(F,P,D\) be as in Section~\hyperlink{j265}{9.3} and let \(c=R-\delta\). Suppose \(y_1,y_2\in E\) with \(\sum_i y_i^*y_i=b\) and \(\left\lVert y_i\right\rVert ^2\le s<c\). Membership in \(L\) is unrestricted. Already on the finitely many selected spectral values we have

\JSdisplay{\max_{i=1,2}\operatorname{dist}(y_iP,D)
\ \ge\ \sqrt{\frac{c+2s}{3}}-\sqrt{s}.}
\begin{proof}
 Let \(d\) exceed the maximum of the two distances. Choose \(Z_i\in D\) with \(\left\lVert Z_i-y_iP\right\rVert <d\). Then \(\left\lVert Z_i\right\rVert \le\sqrt{s}+d\). Write \(Z_i=(r_{i1}V_1+r_{i2}V_2)P\) and \(K=\sum_i r_i^*r_i\). The two product differences give

\JSdisplay{\begin{aligned}[c]
c\left\lVert 1-K\right\rVert 
&\le\left\lVert P bP-\sum_i Z_i^*Z_i\right\rVert \\
&\le 2(2\sqrt{s}+d)d .
\end{aligned}}
As in Section~\hyperlink{j267}{9.3} we have \(c\lambda_{\min}(K)\le(\sqrt{s}+d)^2\). Adding \(c(1-\lambda_{\min}(K))\le c\left\lVert 1-K\right\rVert\) gives \(c\le s+6\sqrt{s}\,d+3d^2\). Completing the square and passing to the limit in \(d\) proves the assertion.
\end{proof}

\runinheading{For the fixed \(h\).} At \(\delta=0.01\) and \(s=0.26\) the right-hand side exceeds \(0.07\). Exact pairs satisfying these norm bounds exist by Section~\hyperlink{j150}{6.5}. On the selected spectral values at least one of their factors differs by more than \(0.07\) from any prescribed linear combination of the two comparison factors.

\hypertarget{j270}{}
\topic{Polynomially constrained and freely chosen coefficients}
Let \(h=\iota_0(H)\) be as in Section~\hyperlink{j12}{3.4}, let \(A=\mathcal Z\), and put

\JSdisplay{\begin{gathered}[c]
a=h_+,\quad b=h_-,\quad E=\overline{aAb},\\
R=\left\lVert a\right\rVert =\left\lVert b\right\rVert =\tfrac12,\\
\Gamma(x)=xx^*-x^*x .
\end{gathered}}
Two comparison factors \(V_1,V_2\in E\) are called exact if \(\sum_jV_j^*V_j=b\) and \(\sum_j V_jV_j^*=a\). For a finite set \(F\subset(0,R)\) let \(P_\lambda=1_{\{\lambda\}}(b)\) in the universal bidual \(A^{**}\). Let \(B\) be a nonzero unital \(C^*\)-algebra. All tensor products carry the minimal norm.

For \(m\ge0\) let \(L_m(B)\) consist of all \(X\in E\otimes_{\min}B\) for which there are two \(B\)-valued polynomials \(q_1,q_2\) of degree at most \(m\) satisfying

\JSdisplay{\begin{gathered}[c]
X(P_\lambda\otimes1)=\sum_{j=1}^2 V_jP_\lambda\otimes q_j(\lambda),\\
\lambda\in F .
\end{gathered}}
Here \(E\otimes_{\min}B\) is the closure of the algebraic tensor product in \(A\otimes_{\min}B\). Each \(X\) has its own two polynomials. Outside \(F\) the definition prescribes no values. For \(N=\#F\), Lagrange interpolation allows all pointwise choices of coefficients in \(L_{N-1}(B)\). Since the trace has no atoms at \(F\), the spectral cutoff in Section~\hyperlink{j268}{9.3} again shows that the unit ball of \(L_m(\mathbb C)\) is dense in the unit ball of \(E\) for the \(2\)-norm.

Denote by \(d_m^B(s,t)\) the infimum of the operator-norm error \(\left\lVert h\otimes1-\Gamma(X)-\Gamma(Y)\right\rVert\) for \(X,Y\in L_m(B)\) with \(\left\lVert X\right\rVert ^2\le s\) and \(\left\lVert Y\right\rVert ^2\le t\).

\begin{theorem}\leavevmode\label{r270x7}\hypertarget{r270x7}{}\ignorespaces
Let \(m\in\mathbb N_0\), \(0<\delta<R/2\), and \(0<\rho<R\). There exists a finite set \(F\subset(R-\rho,R)\). For each \(\varepsilon>0\) there is, for this same \(F\), an exact pair \(V_1,V_2\) satisfying the following estimates for all \(s,t\ge0\).

\JSdisplay{\begin{aligned}[c]
(R-r-\delta)_+&\le d_m^B(s,t)\le(R-r)_+,\\
r&=\min(s,t).
\end{aligned}}
The lower bound holds for every algebra \(B\) with a tracial state, in particular for \(M_k(\mathbb C)\) with arbitrary \(k\). Even a unital \(*\)-homomorphism from \(B\) to a nonzero finite unital \(C^*\)-algebra suffices. For all unital \(B\ne0\), free pointwise choice gives

\JSdisplay{\begin{gathered}[c]
(R-s-t)_+\ \le\ d_{N-1}^B(s,t)\\
\le\ (R-s-t)_++\varepsilon .
\end{gathered}}
\end{theorem}

The upper bound already follows from scalar factors in \(E\) tensored with \(1_B\). At \(s=t=1/4\), \(\delta=1/100\), and \(\varepsilon=1/1000\) the error at degree \(m\) is at least \(0.24\). Under free choice it is less than \(0.001\). Both spaces contain the exact comparison factors themselves.

\hypertarget{j271}{}
\topic{Choosing the spectral values and comparison factors}
Parametrize a short interval below \(R\) by

\JSdisplay{\begin{gathered}[c]
\lambda(u)=R-\ell+\ell u/2,\qquad 0\le u\le1,\\
0<\ell<\min(\rho,\delta/4,R/4).
\end{gathered}}
The affine change of parameter preserves polynomial degree. Thus write \(q_j(u)\) for the polynomials in the new parameter. Choose \(m+1\) distinct nodes in each of the groups \(G_1\subset(0,1/3)\) and \(G_2\subset(2/3,1)\). For the Lagrange basis polynomials \(\ell_{jg}\) of group \(G_j\) put

\JSdisplay{\begin{aligned}[c]
\Lambda&=\max_{j,u}\sum_{g\in G_j}\lvert\ell_{jg}(u)\rvert,\\
D&=\max_{j,u}\sum_{g\in G_j}\lvert\ell'_{jg}(u)\rvert,\qquad H=4\Lambda .
\end{aligned}}
where the maxima run over \(j=1,2\) and \(u\in[0,1]\). These constants are finite and \(\Lambda\ge1\). Write \(\kappa=\sqrt{\delta/(4R)}\). Choose \(\eta>0\) and \(0<w<1/6\) so small that

\JSdisplay{\begin{gathered}[c]
(1+\sqrt2 H)\eta<\kappa/3,\\
2HDw<\kappa/3 .
\end{gathered}}
In the interval \((1/2-w,1/2+w)\) choose a further finite group \(G\). Over its points the directions of a unit vector function \(C\) are to form an \(\eta\)-net of the complex lines in \(\mathbb C^2\). Use \(\min_{\lvert z\rvert=1}\left\lVert c-zc'\right\rVert _2\) as distance for unit vectors. Over \(G_1\) prescribe direction \(\mathbb C e_1\) and over \(G_2\) prescribe \(\mathbb C e_2\).

\runinheading{Realization.} As in Section~\hyperlink{j266}{9.3} use the directions

\JSdisplay{c(x)=\begin{pmatrix}
\cos(\theta(x)/2)\\
e^{i\omega x}\sin(\theta(x)/2)
\end{pmatrix}.}
Choose a finite \(\eta\)-net and a distinct open subinterval of the middle interval for each net point. For sufficiently large \(\omega\), the angle \(e^{i\omega\lambda(u)}\) traverses the circle on each subinterval. There choose \(u\) with the required longitude. These points \(u\) form \(G\). At \(G\) the polar angles and at \(G_1\) the angles \(0\) and at \(G_2\) the angles \(\pi\) can be interpolated to a continuous function \(\theta\) of the spectral parameter on \([0,2R]\). Thus \(F=\lambda(G_1\cup G_2\cup G)\) is fixed before choosing \(\varepsilon\).

Now fix \(\varepsilon>0\). Choose \(0<\gamma<1\) with

\JSdisplay{\begin{gathered}[c]
\gamma<1/(8\Lambda),\qquad 2H\gamma<\kappa/3,\\
8R\gamma<\varepsilon .
\end{gathered}}
Sections~\hyperlink{j146}{6.5} and \hyperlink{j266}{9.3} give an exact pair \(u_0,d\in E\) and the exact pair \(V_1,V_2\) obtained by the two rotations of Section~\hyperlink{j266}{9.3} with

\JSdisplay{\begin{aligned}[c]
\left\lVert d\right\rVert ^2&<\min(R/4,\varepsilon/2),\\
\left\lVert V_j-u_0 C_j(b)\right\rVert &<\gamma\sqrt R\qquad(j=1,2).
\end{aligned}}
In the second line retain the common phase. The proof of Section~\hyperlink{j266}{9.3} explicitly gives

\JSdisplay{\begin{gathered}[c]
C(x)=e^{i\psi(x)}c(x),\\
\psi(x)=\theta(x)/2-\omega x\cos^2(\theta(x)/2).
\end{gathered}}
We have \(\left\lVert C(x)\right\rVert _2=1\). Exactness gives \(u_0^*u_0=b-d^*d\), \(u_0u_0^*=a-dd^*\), and \(\left\lVert u_0\right\rVert \le\sqrt R\). In the universal representation of \(A\) each \(\lambda\in F\) has a unit vector \(\xi\) with \(b\xi=\lambda\xi\) by state extension of point evaluation. Every such vector satisfies \(\left\lVert u_0\xi\right\rVert \ge\sqrt{R/2}\).

\hypertarget{j272}{}
\topic{A matrix pencil and the coefficient norm}
\begin{lemma}\leavevmode\label{r272x0}\hypertarget{r272x0}{}\ignorespaces
Let \(A_1,A_2\) be elements of a finite unital \(C^*\)-algebra faithfully and unitally represented on a Hilbert space. There is a unit vector \(z\in\mathbb C^2\) such that for every \(\alpha>0\) some unit vector \(\zeta\) in the representation space satisfies

\JSdisplay{\left\lVert (z_1 A_1+z_2 A_2)\zeta\right\rVert <\alpha}
For complex square matrices the value zero is attained.
\end{lemma}

\begin{proof}
 In a finite unital \(C^*\)-algebra every isometry is unitary. If an element \(T\) is bounded below on the Hilbert space, then \(T^*T\) is invertible and \(T(T^*T)^{-1/2}\) is an isometry. Hence \(T\) is invertible. If \(A_1\) is singular, take \(z=e_1\). Otherwise choose a spectral value \(\beta\) of \(A_1^{-1}A_2\). Then \(A_2-\beta A_1\) is singular, and the normalized row \((-\beta,1)\) gives the assertion. For matrices the singular combination has a kernel vector. The finite-dimensional assertion also follows from the dimension bound for subspaces of \(\mathbb C^2\otimes\mathbb C^k\) containing no product vector (Parthasarathy \cite[Theorem~1.5]{parthasarathy}).

If \(B\) admits a tracial state \(\sigma\), its quotient by the closed two-sided ideal \(\{x:\sigma(x^*x)=0\}\) has a faithful trace. For every isometry \(v\) in this quotient \(\sigma(1-vv^*)=0\), so \(vv^*=1\). This provides the required finite algebra.
\end{proof}

\runinheading{Interpolation for operator-valued coefficients.} Let \(X,Y\in L_m(B)\), \(P=\sum_{\lambda\in F}P_\lambda\), and \(P_B=P\otimes1\). Write

\JSdisplay{e_F=\left\lVert P_B(b\otimes1-X^*X-Y^*Y)P_B\right\rVert .}
For \(e_F<R\) we have \(\left\lVert XP_B\right\rVert ,\left\lVert YP_B\right\rVert \le\sqrt{2R}\). Fix one of the two rows, say \(X\), with polynomials \(q_1,q_2\). Put \(M=\max_j\sup_{[0,1]}\left\lVert q_j\right\rVert\). At \(g\in G_j\) the vector \(C(\lambda(g))\) points in direction \(e_j\). Test on \(\xi\otimes\zeta\) with \(b\xi=\lambda(g)\xi\) in the universal representation and an arbitrary unit vector \(\zeta\) of a faithful representation of \(B\). The approximation in Section~\hyperlink{j271}{9.3} gives

\JSdisplay{\sqrt{R/2}\,\left\lVert q_j(g)\right\rVert 
\le\sqrt{2R}+2\gamma\sqrt R\,M .}
Lagrange interpolation on \(G_j\) gives \(M\le\Lambda(2+2\sqrt2\,\gamma M)\). With \(\gamma\) as chosen, independently of \(B\) and its representation dimension,

\JSdisplay{\left\lVert q_j\right\rVert _\infty\le H,\qquad \left\lVert q_j'\right\rVert _\infty\le DH .}
For the derivative differentiate the finite interpolation formula. At \(m=0\) we have \(D=0\).

\hypertarget{j273}{}
\topic{A lower bound uniform in matrix size}
Suppose \(\left\lVert X\right\rVert ^2\le s\), \(\left\lVert Y\right\rVert ^2\le t\), and, after interchanging, \(t=\min(s,t)\). At \(e_F\ge R\) the lower bound is immediate. Suppose \(e_F<R\). Apply \hyperlink{r272x0}{Lemma~9.14} to the images of \(q_1(1/2),q_2(1/2)\) in the finite algebra. Denote by \(\pi\) its representation composed with the given homomorphism from \(B\). There exists \(z,\zeta\) with \(\left\lVert \sum_j z_j\pi(q_j(1/2))\zeta\right\rVert <\eta\).

Choose \(g\in G\) so that up to a phase \(C(\lambda(g))\) has distance at most \(\eta\) from \(z\). The two coefficients each change by at most \(DHw\) from \(1/2\) to \(g\). Cauchy–Schwarz and Section~\hyperlink{j272}{9.3} give

\JSdisplay{\begin{aligned}[c]
&\left\lVert\sum_j C_j(\lambda(g))\pi(q_j(g))\zeta\right\rVert\\
&\hspace{1em}\le L_0,\\
&L_0=(1+\sqrt2 H)\eta+2DHw .
\end{aligned}}
For a unit vector \(\xi\) at spectral value \(\lambda(g)\), Section~\hyperlink{j271}{9.3} gives in the tensor product representation

\JSdisplay{\begin{aligned}[c]
&\left\lVert X(\xi\otimes\zeta)\right\rVert\\
&\quad{}\le\sqrt R(L_0+2\gamma H)<\sqrt R\,\kappa .
\end{aligned}}
Here \(X\) denotes its represented image. The vector lies in the range of \(P_B\), and \(\left\lVert Y(\xi\otimes\zeta)\right\rVert ^2\le t\). Evaluating the initial error gives

\JSdisplay{e_F\ge R-\ell-R\kappa^2-t\ge R-\delta-t .}
The full commutator error is at least \(e_F\) since compression by \(P_B\) annihilates the final products. For the upper bound in Section~\hyperlink{j270}{9.3} scale \(V_1\otimes1,V_2\otimes1\) by \(\sqrt{\min(1,t/R)}\). Their commutator error is \((R-t)_+\).

\runinheading{Consequence for exact pairs in the full corner.} The proof uses only the norm of the second factor on \(P_B\). Interchanging the rows therefore gives for all \(X,Y\in L_m(B)\)

\JSdisplay{e_F+\min(\left\lVert X P_B\right\rVert ^2,\left\lVert Y P_B\right\rVert ^2)\ge R-\delta .}
Let \(Y_1,Y_2\) be arbitrary directed factors with exact initial sum \(b\otimes1\) and \(\left\lVert Y_i\right\rVert ^2\le v<R-\delta\). Let \(d_*\) be the maximum of their two distances on \(P_B\) from \(L_m(B)\), measured by \(\inf_{X\in L_m(B)}\left\lVert (Y_i-X)P_B\right\rVert\). For every \(d>d_*\) there are two approximants with compressed norms at most \(\sqrt v+d\). By the triangle inequality their compressed initial error is at most \(2(2\sqrt v+d)d\). Substituting into the last formula gives as in Section~\hyperlink{j269}{9.3}

\JSdisplay{d_*\ge\sqrt{\frac{R-\delta+2v}{3}}-\sqrt v .}
For \(\delta=0.01\) and \(v=0.26\) we have \(d_*>0.07\) for all matrix sizes. Exact pairs within these norm bounds already exist before amplification by Section~\hyperlink{j150}{6.5}.

\runinheading{Scope of the one-sided estimate.} In \(B=\mathcal B(\ell^2(\mathbb N_0))\) let \(S_1e_n=e_{3n}\) and \(S_2e_n=e_{3n+1}\). The single factor

\JSdisplay{Z=V_1\otimes S_1+V_2\otimes S_2\in L_0(B)}
already satisfies \(Z^*Z=b\otimes1\). Thus two copies of \(Z/\sqrt2\) have both squared norms \(R/2\) and zero initial error. On the basis vectors \(e_{3n+2}\) the final sum \(ZZ^*\) vanishes. The final error equals \(R\) since \(0\le ZZ^*\le R1\) also holds.

\hypertarget{j274}{}
\topic{Recovering a single factor with scalar coefficients}
For the two continuous components of \(C\) from Section~\hyperlink{j271}{9.3} form the unitary matrix

\JSdisplay{U(b)=\begin{pmatrix}
\overline{C_1}(b)&-C_2(b)\\
\overline{C_2}(b)& C_1(b)
\end{pmatrix}.}
Define \((T,S)=(V_1,V_2)U(b)\). Both factors lie in \(E\). At the points of \(F\) a scalar polynomial of degree at most \(N-1\) interpolates the values of each coefficient function. Thus \(T\) and \(S\) belong to \(L_{N-1}(\mathbb C)\).

\runinheading{The final sum is exact.} By \(U(b)U(b)^*=1\),

\JSdisplay{TT^*+SS^*=a,\qquad \left\lVert T\right\rVert ^2\le R .}
and replacing \(V_j\) by \(u_0 C_j(b)\) in both columns gives \(u_0\) in the first column and zero in the second. Section~\hyperlink{j271}{9.3} gives \(\left\lVert T-u_0\right\rVert ,\left\lVert S\right\rVert \le2\gamma\sqrt R\). Hence

\JSdisplay{\begin{aligned}[c]
\left\lVert a-TT^*\right\rVert &\le4R\gamma^2,\\
\left\lVert b-T^*T\right\rVert &\le\left\lVert d\right\rVert ^2+4R\gamma,\\
\left\lVert h-\Gamma(T)\right\rVert &<\varepsilon .
\end{aligned}}
The second line uses \(\left\lVert T\right\rVert ,\left\lVert u_0\right\rVert \le\sqrt R\), and the last follows from orthogonality of the sign supports. Now choose \(0\le s'\le s\) and \(0\le t'\le t\) with \(s'+t'=\min(s+t,R)\) and put

\JSdisplay{\begin{aligned}[c]
X&=\sqrt{s'/R}\,T\otimes1,\\
Y&=\sqrt{t'/R}\,T\otimes1 .
\end{aligned}}
With \(\alpha=(s'+t')/R\) this pair has error at most \((1-\alpha)R+\alpha\varepsilon\). Any initial sum under the bounds \(s,t\) has distance at least \((R-s-t)_+\) from \(b\otimes1\). This completes the proof. For \(s=t=R/2\) the value \(X=Y=T/\sqrt2\) is already possible in the original algebra.

\runinheading{Polynomials on the entire spectrum.} The actual right multipliers can also be chosen polynomial with column norm at most one throughout \([0,R]\). The Bernstein polynomials of the continuous column \(\overline C\) are, at \(x=Ru\), \(0\le u\le1\),

\JSdisplay{\begin{aligned}[c]
p_n(Ru)&=\sum_{k=0}^n w_{n,k}(u)\overline{C(Rk/n)},\\
w_{n,k}(u)&=\binom nk u^k(1-u)^{n-k}.
\end{aligned}}
The weights give a convex combination, so \(\left\lVert p_n(x)\right\rVert _2\le1\). Uniform continuity and the variance \(u(1-u)/n\) of the normalized binomial distribution give \(p_n\to\overline C\) uniformly. Hence \(\sum_j V_j(p_n)_j(b)\) converges in norm to \(T\). Its norm is at most \(\sqrt R\) since the row \((V_1,V_2)\) has this norm. By the strict error bound for \(T\) a finite degree suffices for the prescribed accuracy.

\runinheading{For the fixed element.} The set \(F\) depends on the degree, location, and lower error bound. The comparison factors also depend on \(\varepsilon\).

\hypertarget{j275}{}
\topic{Inverting the construction of the polynomial comparison factors}
Let \(A=\mathcal Z\) and \(h=\iota_0(H)\) be as in Section~\hyperlink{j12}{3.4} and put

\JSdisplay{\begin{gathered}[c]
a=h_+,\qquad b=h_-,\qquad E=\overline{aAb},\\
R=\left\lVert a\right\rVert =\left\lVert b\right\rVert =\tfrac12 .
\end{gathered}}
Here a pair \(V_1,V_2\in E\) is called exact if

\JSdisplay{\sum_{j=1}^2 V_j^*V_j=b,\qquad
\sum_{j=1}^2 V_jV_j^*=a .}
For each pair constructed in Section~\hyperlink{j271}{9.3} write \(g_j=V_j^*V_j\). With the frequency \(\omega\) chosen there put

\JSdisplay{\begin{aligned}[c]
W_1&=V_1 e^{i\omega g_1},\\
W_2&=-iV_2 e^{-i\omega g_2},\\
T_\pm&=(W_1\pm W_2)/\sqrt2 .
\end{aligned}}
This undoes exactly the last two phases from Section~\hyperlink{j266}{9.3}. In its notation \(T_+=x\) and \(T_-=y\exp(i\theta(2y^*y))\), with \(x=(u+d)/\sqrt2\) and \(y=(u-d)/\sqrt2\). Both product sums of \(T_+,T_-\) are exact. Since \(u^*u+d^*d=b\) we have

\JSdisplay{\begin{aligned}[c]
T_\pm^*T_\pm
   &=\tfrac12\left(b\pm(u^*d+d^*u)\right),\\
\left\lvert\,\left\lVert T_\pm\right\rVert ^2-R/2\,\right\rvert
   &\le\sqrt R\,\left\lVert d\right\rVert  .
\end{aligned}}
This calculation uses the existing factors from Section~\hyperlink{j270}{9.3}. In the following sections we choose the phases during construction so that a single reverse rotation suffices and both final norms are exactly equal.

\subsection{Spectral angles, exact paths, and the limiting scalar phase}
\hypertarget{j276}{}
\topic{A bounded angle and finitely many spectral values}
Fix a degree \(m\in\mathbb N_0\), \(0<\delta<R/2\), and \(0<\rho<R\). As in Section~\hyperlink{j271}{9.3} use \(\lambda(v)=R-\ell+\ell v/2\) on \([0,1]\) with \(0<\ell<\min(\rho,\delta/4,R/4)\). Taking smaller \(\ell\) places the entire interval arbitrarily close to \(R\). We seek continuous real functions

\JSdisplay{\begin{aligned}[c]
\theta\colon[0,2R]&\longrightarrow[0,\pi],\\
\chi\colon[0,R]&\longrightarrow[-\pi,\pi],\\
k(s)&=s\sin^2(\theta(s)/2)\\
(0&\le s\le R).
\end{aligned}}
whose associated unit column on \([0,R]\) is

\JSdisplay{\begin{aligned}[c]
&C(s)=e^{i\theta(s)/2}\\
&\quad\begin{pmatrix}
\cos(\theta(s)/2)\\
-i e^{i\chi(k(s))}\sin(\theta(s)/2)
\end{pmatrix}.
\end{aligned}}
On the two grids of \(m+1\) points each from Section~\hyperlink{j271}{9.3} prescribe \(\theta=0\) and \(\theta=\pi\) respectively. In the narrow middle group require the directions of \(C\) again to attain the specified finite net of complex lines in \(\mathbb C^2\). At \(m+2\) additional points also require

\JSdisplay{\begin{aligned}[c]
s_0&<\cdots<s_{m+1},\\
\theta(s_j)&=\pi,\qquad e^{i\chi(s_j)}=(-1)^j,\\
C(s_j)&=(0,(-1)^j)^{\mathsf T}.
\end{aligned}}
\runinheading{Existence.} First choose the additional points away from the grids and the middle interval. For each net direction with polar angle \(0<\vartheta<\pi\) and longitude \(\varphi\) choose a point \(s\) in a distinct open subinterval of the middle group. Choose the numbers \(s\sin^2(\vartheta/2)\) distinct from one another and from all \(s_j\), since each step excludes only finitely many values. There prescribe

\JSdisplay{\theta(s)=\vartheta,\qquad
e^{i\chi(s\sin^2(\vartheta/2))}=i e^{i\varphi}}
At the poles it suffices to prescribe \(\theta\). For each prescribed angle of \(\chi\) choose a representative in \([-\pi,\pi]\) and interpolate both real functions piecewise affinely, keeping them constant at the outer ends. Let \(F\) be the union of all selected spectral values and let \(P=1_F(b)\) in \(A^{**}\). Thus \(F,\theta,\chi\) are fixed before the accuracy of the factor norms is chosen.

\hypertarget{j277}{}
\topic{A path with both product equations exact}
\begin{theorem}\leavevmode\label{r277x0}\hypertarget{r277x0}{}\ignorespaces
For the data of Section~\hyperlink{j276}{9.4} there are exact pairs \(V_{1,n},V_{2,n}\in E\). Set \(g_n=V_{2,n}^*V_{2,n}\) and, for \(0\le t\le1\),

\JSdisplay{\begin{aligned}[c]
U_n(t)&=e^{-it\chi(g_n)},\\
Y_{\pm,n}(t)&=\frac{V_{1,n}\pm V_{2,n}U_n(t)}{\sqrt2}.
\end{aligned}}
For every \(t\) the pair \(Y_{+,n}(t),Y_{-,n}(t)\) is exact. At the start, for sufficiently large \(n\) and both signs,

\JSdisplay{\left\lVert Y_{\pm,n}(0)P\right\rVert ^2\ge R-\delta .}
and at the end, for a common number \(c_n\),

\JSdisplay{\begin{gathered}[c]
\left\lVert Y_{+,n}(1)\right\rVert ^2=\left\lVert Y_{-,n}(1)\right\rVert ^2=c_n,\\
c_n\ge R/2,\qquad c_n\longrightarrow R/2 .
\end{gathered}}
\end{theorem}

\begin{proof}
 Section~\hyperlink{j146}{6.5} gives exact pairs \(u_n,d_n\in E\) with \(\left\lVert d_n\right\rVert \to0\). The function \(\varphi\mapsto\left\lVert u_n+e^{i\varphi}d_n\right\rVert -\left\lVert u_n-e^{i\varphi}d_n\right\rVert\) is continuous and changes sign under \(\varphi\mapsto\varphi+\pi\). Replace \(d_n\) by the rotation at a zero. For now suppress the index \(n\) and put

\JSdisplay{\begin{aligned}[c]
x&=(u+d)/\sqrt2,\quad y=(u-d)/\sqrt2,\\
y'&=y e^{i\theta(2y^*y)},\\
z_1&=(x+y')/\sqrt2,\\
z_2&=(x-y')/\sqrt2,\\
g&=z_2^*z_2,\quad V_1=z_1,\quad V_2=z_2 e^{i\chi(g)} .
\end{aligned}}
Taking the sum and difference with factor \(1/\sqrt2\) preserves both product sums. For each unitary function \(U\) of \(g\) we have

\JSdisplay{\begin{aligned}[c]
(z_2U)(z_2U)^*&=z_2z_2^*,\\
(z_2U)^*(z_2U)&=g .
\end{aligned}}
The same applies to the rotation of \(y\). All factors lie in \(E\) since \(\overline{aAb}\,(\mathbb C1+\overline{bAb})\subseteq E\). In particular \(V_2^*V_2=g\). At the endpoint the second mixing gives \(Y_+(1)=x\) and \(Y_-(1)=y'\). The phase choice for \(d\) and the calculation of Section~\hyperlink{j275}{9.3} give

\JSdisplay{R/2\le c_n\le R/2+\sqrt R\,\left\lVert d_n\right\rVert  .}
Summing the initial products gives the lower bound. For both signs the path also satisfies

\JSdisplay{\left\lVert Y_{\pm,n}(t)-Y_{\pm,n}(r)\right\rVert 
\le\pi\sqrt{R/2}\,\lvert t-r\rvert .}
For the initial point we need the profile from Section~\hyperlink{j276}{9.4}. We have \(2y_n^*y_n\to b\) in norm. Continuous functional calculus and the definition of \(z_j\) give, with \(c=\cos(\theta(b)/2)\), \(s=\sin(\theta(b)/2)\), and \(D=e^{i\theta(b)/2}\),

\JSdisplay{\begin{aligned}[c]
z_{1,n}-u_nDc&\longrightarrow0,\\
z_{2,n}+iu_nDs&\longrightarrow0,\\
g_n&\longrightarrow k(b),\\
e_n:=\max_j\left\lVert V_{j,n}-u_n C_j(b)\right\rVert &\longrightarrow0 .
\end{aligned}}
The third line follows from \(u_n^*u_n=b-d_n^*d_n\). This realizes the two grid values, the net of directions, and the uniform approximation from Section~\hyperlink{j271}{9.3}. The proof there applies on the subset consisting of the grids and net and hence also on the set \(F\) enlarged by the \(s_j\). The factors \(Y_{\pm,n}(0)\) have constant coefficients in \(V_{1,n},V_{2,n}\) and their initial sum is \(b\). Thus the compressed bound from Section~\hyperlink{j273}{9.3} gives \(\min_\pm\left\lVert Y_{\pm,n}(0)P\right\rVert ^2\ge R-\delta\). The same subset suffices for the lower error estimate from \hyperlink{r270x7}{Theorem~9.13}. For the upper bound of Section~\hyperlink{j274}{9.3} interpolate on all of \(F\).
\end{proof}

\hypertarget{j278}{}
\topic{Each final factor has distance close to its full norm}
For a nonzero unital \(C^*\)-algebra \(B\) denote by \(L_{m,n}(B)\) the space of Section~\hyperlink{j270}{9.3} for \(F,V_{1,n},V_{2,n}\). An element \(X\in E\otimes_{\min}B\) belongs to it if there exist two \(B\)-valued polynomials \(q_1,q_2\) of degree at most \(m\) satisfying on \(F\) the equations

\JSdisplay{\begin{gathered}[c]
X(P_s\otimes1)=\sum_{j=1}^2 V_{j,n}P_s\otimes q_j(s),\\
P_s=1_{\{s\}}(b)
\end{gathered}}
Write \(Y_{\pm,n}=Y_{\pm,n}(1)\) and \(P_B=P\otimes1\). For \(Z\in E\otimes_{\min}B\) and \(Y\in E\) put

\JSdisplay{\begin{aligned}[c]
D_n^B(Z)&=\inf_{X\in L_{m,n}(B)}\left\lVert (Z-X)P_B\right\rVert ,\\
d_n^B(Y)&=D_n^B(Y\otimes1).
\end{aligned}}
\begin{theorem}\leavevmode\label{r278x4}\hypertarget{r278x4}{}\ignorespaces
With \(s_0=\min_j s_j\) from Section~\hyperlink{j276}{9.4} we have for either sign

\JSdisplay{\begin{aligned}[c]
\sqrt{s_0/2}
&\le\liminf_n d_n^B(Y_{\pm,n})\\
&\le\limsup_n d_n^B(Y_{\pm,n})\le\sqrt{R/2}.
\end{aligned}}
For each \(n\) these distances equal the scalar distances. Thus the assertion is uniform over all matrix sizes and all the above \(B\). For every \(m\) and every \(\eta>0\) we can choose \(F\) such that for all sufficiently large \(n\) we have simultaneously

\JSdisplay{\begin{gathered}[c]
d_n^B(Y_{+,n})>\tfrac12-\eta,\\
d_n^B(Y_{-,n})>\tfrac12-\eta,\\
\tfrac14\le c_n<\tfrac14+\eta .
\end{gathered}}
\end{theorem}

\begin{proof}[Proof for scalar coefficients]
 It suffices to consider \(X\) with \(\left\lVert (Y_{\pm,n}-X)P\right\rVert \le\sqrt R\). Then \(\left\lVert XP\right\rVert \le2\sqrt R\). Set \(M=\max_j\sup_{0\le v\le1}\lvert q_j(\lambda(v))\rvert\). At a grid point of group \(j\) the vector \(C\) is a multiple of \(e_j\) by a scalar of absolute value one. For each unit eigenvector \(\xi\) of \(b\) at this spectral value \(\lambda\) and large \(n\) we have

\JSdisplay{\begin{gathered}[c]
\left\lVert u_n\xi\right\rVert \ge\sqrt{\lambda-\left\lVert d_n\right\rVert ^2}\ge\sqrt{R/2},\\
\sqrt{R/2}\,\lvert q_j(\lambda)\rvert
   \le 2\sqrt R+2e_nM .
\end{gathered}}
Here we use the universal representation as in Section~\hyperlink{j271}{9.3}. Lagrange interpolation on each grid with its constant \(\Lambda\) from Section~\hyperlink{j271}{9.3} gives the uniform bound \(M\le M_0=4\sqrt2\,\Lambda\) for large \(n\).

At the \(m+2\) additional points we have \(C(s_j)=(0,(-1)^j)^{\mathsf T}\). There, up to a norm error \(r_n\to0\), the element \(Y_{+,n}\) has value \(u_n/\sqrt2\) and \(Y_{-,n}\) has value \(-u_n/\sqrt2\), by \(Y_{+,n}=x_n\), \(Y_{-,n}=y_n'\), and \(\theta(s_j)=\pi\). For the chosen sign \(\sigma\in\{1,-1\}\) there exists \(j\) with

\JSdisplay{\sigma(-1)^j\operatorname{Re} q_2(s_j)\le0.}
Otherwise the real polynomial \(\operatorname{Re}q_2\) would have strictly alternating signs at consecutive points and at least \(m+1\) distinct zeros. At the selected point \(\lvert\sigma/\sqrt2-(-1)^j q_2(s_j)\rvert\ge1/\sqrt2\). Testing on a unit eigenvector at \(s_j\) gives

\JSdisplay{\begin{aligned}[c]
\left\lVert (Y_{\sigma,n}-X)P\right\rVert 
&\ge \sqrt{(s_0-\left\lVert d_n\right\rVert ^2)/2}\\
&\quad{}-r_n-2M_0 e_n .
\end{aligned}}
Take \(X=0\) for the upper bound. By \(s_0>R-\ell\) the lower bound can be made arbitrarily close to \(\sqrt{R/2}=1/2\) by choosing \(\ell\).
\end{proof}

\runinheading{Exact distance formula for coefficients in \(B\).} For \(Y\in E\) and \(T\in B\) we have

\JSdisplay{D_n^B(Y\otimes T)=\left\lVert T\right\rVert \,d_n^{\mathbb C}(Y).}
For the upper bound use \(X_0\otimes T\) with \(X_0\in L_{m,n}(\mathbb C)\). For the lower bound represent \(B\) faithfully on a Hilbert space. For unit vectors \(\xi,\zeta\) let \(\omega(S)=\langle\zeta,S\xi\rangle\) and \(I_\xi v=v\otimes\xi\), with inner product linear in the second variable. The map \(X\mapsto I_\zeta^*XI_\xi\) is contractive, intertwines right compressions by \(P_B\) and \(P\), and for \(X\in L_{m,n}(B)\) gives the scalar coefficients \(\omega(q_j)\). On the target tensor it gives \(\omega(T)Y\). The supremum of \(\lvert\omega(T)\rvert\) over both unit vectors is \(\left\lVert T\right\rVert\). This proves in particular the asserted equality of distances for \(T=1_B\). For the norm of the map \(\mathrm{id}\otimes\omega\) see De Ro \cite[Appendix~B, Theorem~B.5]{de-ro}.

For every time \(t\) along the exact path and arbitrary \(C_+,C_-\in B\) we even have

\JSdisplay{\begin{aligned}[c]
Z_t&=\sum_{\sigma=\pm}Y_{\sigma,n}(t)\otimes C_\sigma,\\
D_n^B(Z_t)&=\left\lVert C_+-C_-\right\rVert \,d_n^{\mathbb C}(Y_{+,n}(t)).
\end{aligned}}
since \(Y_{+,n}(t)+Y_{-,n}(t)=\sqrt2\,V_{1,n}\in L_{m,n}(\mathbb C)\). Thus at every time both factors have exactly the same distance. It depends continuously on \(t\), starts at zero, and also attains \(r\) for each prescribed \(0<r<1/2\) once \(\ell\) is sufficiently small and \(n\) sufficiently large.

\hypertarget{j279}{}
\topic{The limiting scalar phase and the exact threshold 1/4}
A fixed function of \(b\) approximates the exact path uniformly in \(t\). For \(W(t)=\exp(-it\chi(k(b)))\) we have

\JSdisplay{\begin{gathered}[c]
\sup_{0\le t\le1}\left\lVert U_n(t)-W(t)\right\rVert \\
\le \left\lVert \chi(g_n)-\chi(k(b))\right\rVert \longrightarrow0 .
\end{gathered}}
Differentiate the product \(e^{-i(t-r)H}e^{-irK}\) with respect to \(r\) and integrate to obtain the exponential estimate. Replacing \(U_n(t)\) by \(W(t)\) preserves the exact final sum. The error in the initial sum is

\JSdisplay{\begin{aligned}[c]
J_n(t)&=W(t)^*g_nW(t)-g_n,\\
\left\lVert J_n(t)\right\rVert &\le2\left\lVert g_n-k(b)\right\rVert \longrightarrow0,\\
P_s J_n(t)P_s&=0\qquad(s\in F).
\end{aligned}}
The second line uses commutation of \(W(t)\) with \(k(b)\). In the third, \(W(t)\) acts as a scalar on \(P_s\). Both equations are exact precisely when \([W(t),g_n]=0\).

\runinheading{The remaining condition for the exact norm.} Fix \(n\), write \(V_j=V_{j,n}\), and let \(U\) be a unitary in \(\mathbb C1+\overline{bAb}\) with \([U,g_n]=0\). For \(Y_\pm=(V_1\pm V_2U)/\sqrt2\) put

\JSdisplay{\begin{aligned}[c]
K_U&=V_1^*V_2U+U^*V_2^*V_1,\\
2Y_\pm^*Y_\pm&=b\pm K_U .
\end{aligned}}
Both product sums are exact. Hence \(\left\lVert Y_+\right\rVert ^2=\left\lVert Y_-\right\rVert ^2=R/2\) precisely when

\JSdisplay{-(R\,1_A-b)\ \le K_U\le\ R\,1_A-b .}
At the constructed endpoint we have \(K_{U_n(1)}=u_n^*d_n+d_n^*u_n\to0\) in norm. Since \(R\in\sigma(b)\), the element \(R\,1_A-b\) has no strictly positive lower bound.

\clearpage\section{A fixed second factor}\label{th10}
With the second factor $w$ fixed, the positive remainders $b-w^*w$ and $a-ww^*$ determine whether the pair can be completed. Their quantiles give the exact error. Power moments and examples with different eigenspaces show the limits of purely tracial tests.

\subsection{The exact error formula in the directed corner}
\hypertarget{j286}{}
\topic{The least possible error with a fixed second factor}
\emph{Concerning \hyperlink{kern286}{Theorem K}.}\par
\hypertarget{j287}{}
\topic{The quantile formula in the directed corner}
For \(c=a,b\) let \(p_c\) be the support projection in the tracial closure and let \(\tau_c=2\tau\) on \(p_c\pi_\tau(A)''p_c\). Both supports have trace \(1/2\). For \(D\in\operatorname{her}(c)_+\) let \(Q_D(u)\) be the smallest \(r\ge0\) with \(\tau_c(1_{[0,r]}(D))\ge u\) for \(0<u<1\), taking the spectral projection in the corner. Put \(Q_D(0)=0\) and \(Q_D(1)=\left\lVert D\right\rVert\).

The quantiles are continuous. For \(D\ne0\) a spectral gap in the interior of \([0,\left\lVert D\right\rVert ]\) would give a nontrivial projection in \(A\) by the upper spectral cut. A gap immediately above zero would also give such a projection since \(D\) lies in a proper hereditary subalgebra. Thus the faithful trace gives positive measure to each open interior spectral interval, ruling out a jump of the quantile. For \(D=0\) the quantile is zero. Projection comparison from Section~\hyperlink{j85}{2.2} gives in the same corner

\JSdisplay{\left\lVert Q_D-Q_{D'}\right\rVert _\infty\le\left\lVert D-D'\right\rVert .}
The two products \(x^*x,xx^*\) of an element \(x\in E\) have the same distribution in their respective corners. For positive spectral values this follows from polar decomposition, and the equal traces of \(p_a,p_b\) give equality at zero. This proves all three necessary bounds in Section~\hyperlink{j286}{10.1}.

\runinheading{Alignment in the hereditary subalgebras.} Let \(B=\operatorname{her}(c)\). Two positive elements \(D,D'\) of \(B\) with the same conditional distribution can be conjugated arbitrarily close by unitaries of \(\widetilde B\). They have the same distribution in the full algebra since both acquire the same extra mass at zero outside \(p_c\). After normalization both have spectrum \([0,1]\) unless both vanish. Theorem 5.2 of Jacelon, Strung, and Toms gives unitaries \(u_j\in A\) with \(u_j D u_j^*\to D'\). See Jacelon, Strung and Toms \cite[Theorem~5.2]{jacelon-strung-toms}.

For passage to \(B\) consider \(Y_j=(D')^{1/2}u_jD^{1/2}\in B\). We have \(Y_j-u_jD\to0\) and hence \(\lvert Y_j\rvert\to D\). Stable rank one of \(B\) gives \(v_j\in\mathcal U(\widetilde B)\) with \(v_j\lvert Y_j\rvert-Y_j\to0\) by approximating \(Y_j\) by invertibles in the unitization and taking their polar factors. Consequently \((v_j-u_j)D\to0\) and \(v_jDv_j^*\to D'\).

Fix a unitary module map \(J:\overline{bA}\to\overline{aA}\) from Section~\hyperlink{j147}{6.5}. The coordinates \(u=b/R\) and \(JuJ^*\) are uniform on \([0,1]\) on their respective supports. Module transport preserves the trace, as also seen from its partial isometry between the two supports in the bidual. Unitary conjugation in the respective unitizations therefore brings \(Q_S(u)\) arbitrarily close to \(S\) and \(JQ_T(u)J^*\) arbitrarily close to \(T\). Denote the corresponding unitaries by \(V_b,V_a\).

For admissible error bounds define pointwise on \([0,1]\)

\JSdisplay{\begin{aligned}[c]
l&=\max(0,Q_S-e_b,Q_T-e_a),\\
k&=\min(t,Q_S+e_b,Q_T+e_a),\\
m(v)&=\min\left(k(v),\max(l(v),tv)\right).
\end{aligned}}
The three bounds from Section~\hyperlink{j286}{10.1} give \(l\le k\), \(m(0)=0\), and \(m(1)=t\). The continuous function \(m\) differs from \(Q_S\) by at most \(e_b\) and from \(Q_T\) by at most \(e_a\). The compact module operator

\JSdisplay{x=V_a J\,m(u)^{1/2} V_b^*\in E}
has exactly the required norm and approximates both products within the asserted errors. For an exact initial product instead use directly

\JSdisplay{x=V_a J V_b^* S^{1/2}.}
Then \(x^*x=S\) and the final error is at most \(g\) plus the two conjugation errors. Taking adjoints interchanges the sides. This also proves the assertions concerning the infima.

\subsection{Positive remainders at critical norms and their location}
\hypertarget{j280}{}
\topic{Two critical norms and a directed remainder factor}
Let \(A=\mathcal Z\) and \(h=\iota_0(H)\) be as in Section~\hyperlink{j12}{3.4}, let \(\tau\) be the tracial state, and put

\JSdisplay{\begin{gathered}[c]
a=h_+,\qquad b=h_-,\qquad E=\overline{aAb},\\
R=\left\lVert a\right\rVert =\left\lVert b\right\rVert =\tfrac12 .
\end{gathered}}
\begin{theorem}\leavevmode\label{r280x2}\hypertarget{r280x2}{}\ignorespaces
Choose \(0<t<R\), put \(s=R-t\), and fix \(0<\Delta<t\). For \(0<\ell<s\) define on \([0,R]\)

\JSdisplay{\begin{aligned}[c]
\omega&=\frac{\ell\Delta}{\ell+\Delta},\\
f(x)&=\frac{\Delta}{\omega}\left(x-(R-\omega)\right)_+ .
\end{aligned}}
There exist sequences \(v_n,w_n,z_n\in E\) with

\JSdisplay{\begin{aligned}[c]
b&=v_n^*v_n+w_n^*w_n+z_n^*z_n,\\
a&=v_nv_n^*+w_nw_n^*+z_nz_n^* .
\end{aligned}}
For every \(n\) the exact norms are

\JSdisplay{\left\lVert v_n\right\rVert ^2=t,\quad \left\lVert w_n\right\rVert ^2=s,\quad \left\lVert z_n\right\rVert ^2=\Delta.}
The two remainder products satisfy in operator norm

\JSdisplay{z_n^*z_n\longrightarrow f(b),\qquad
z_nz_n^*\longrightarrow f(a).}
The height \(f(R)=\Delta\) stays fixed as the width \(\omega\) shrinks. If \(\Delta\) is also small, the norm error is small. For \(k_n=v_nv_n^*+w_nw_n^*-v_n^*v_n-w_n^*w_n\) we have \(\left\lVert h-k_n\right\rVert =\Delta\) since the two positive errors have orthogonal supports.
\end{theorem}

\hypertarget{j281}{}
\topic{Prescribing two norms with a piecewise affine profile}
Set \(L=R-\ell\). For parameters \((p,q)\) in a small closed rectangle about \((t,s+\Delta)\) let \(F_{p,q}\) be affine on each of \([0,L]\) and \([L,R]\) with

\JSdisplay{\begin{aligned}[c]
F_{p,q}(0)&=0,\qquad F_{p,q}(L)=p,\\
F_{p,q}(R)&=R-q,\\
G_{p,q}(x)&=x-F_{p,q}(x).
\end{aligned}}
The rectangle can be chosen so that \(0<R-q<p<L\) and \(q<R\). Both functions are therefore nonnegative, \(F_{p,q}\) attains its maximum \(p\) at \(L\), and \(G_{p,q}\) increases strictly to its maximum \(q\) at \(R\).

Applying \hyperlink{r177x0}{Lemma~7.1} to the whole rectangle gives a norm-continuous family of exact pairs \(v,W\in E\). Their initial and final products approximate \(F_{p,q}(b),F_{p,q}(a)\) and \(G_{p,q}(b),G_{p,q}(a)\) respectively with arbitrarily small uniform error \(e>0\). Since \(\sigma(a)=\sigma(b)=[0,R]\), in particular

\JSdisplay{\left\lvert\left\lVert v\right\rVert ^2-p\right\rvert<e,\qquad
\left\lvert\left\lVert W\right\rVert ^2-q\right\rvert<e .}
Choose \(e\) smaller than both half side lengths of the rectangle. Then \(\left\lVert v\right\rVert ^2-t\) and \(\left\lVert W\right\rVert ^2-(s+\Delta)\) have opposite signs on their respective opposite sides. The two-dimensional intermediate value theorem gives a common zero. There \(p,q\) differ from their targets by at most \(e\). At fixed nodes the two affine profiles thus change by at most \(e\) in supremum norm. See Kulpa \cite{kulpa}.

Let \(e\downarrow0\). Write \(F=F_{t,s+\Delta}\), \(G(x)=x-F(x)\), and \(B_n=W_n^*W_n\), \(C_n=W_nW_n^*\). The chosen exact pairs satisfy

\JSdisplay{\begin{aligned}[c]
\left\lVert v_n\right\rVert ^2&=t,\qquad \left\lVert W_n\right\rVert ^2=s+\Delta,\\
B_n&\longrightarrow G(b),\qquad C_n\longrightarrow G(a).
\end{aligned}}
We have \(G(L)=s-\ell\) and \(G(R)=s+\Delta\). The last line has slope \((\ell+\Delta)/\ell\) and meets height \(s\) at \(R-\omega\). This gives \((G-s)_+=f\) from \hyperlink{r280x2}{Theorem~10.1}.

\hypertarget{j282}{}
\topic{Modifying the second factor minimizes both errors}
Fix an index and suppress it. Let \(W=J B^{1/2}\) denote the polar decomposition in the bidual. With \(m_s(x)=\min(x,s)\) define

\JSdisplay{\begin{gathered}[c]
w=J\,m_s(B)^{1/2},\\
z=J\,(B-s)_+^{1/2}.
\end{gathered}}
Both elements belong to \(E\). Indeed, each is \(W\) times a continuous function of \(B\) with respective values \(\sqrt{m_s(x)/x}\) and \(\sqrt{(x-s)_+/x}\) for \(x>0\). At zero take \(1\) and \(0\) respectively. Polar decomposition gives

\JSdisplay{\begin{aligned}[c]
w^*w&=m_s(B),& ww^*&=m_s(C),\\
z^*z&=(B-s)_+,& zz^*&=(C-s)_+ .
\end{aligned}}
Adding gives both equations from Section~\hyperlink{j280}{10.2}. Since \(\left\lVert B\right\rVert =s+\Delta\), the equalities \(\left\lVert w\right\rVert ^2=s\) and \(\left\lVert z\right\rVert ^2=\Delta\) hold exactly. Continuous functional calculus in Section~\hyperlink{j281}{10.2} gives the two norm limits. On the support of \(z^*z\) the element \(w\) already equals \(\sqrt{s}\) times the polar isometry of \(z\). In particular,

\JSdisplay{\begin{aligned}[c]
w^*z&=\sqrt s\,(z^*z)^{1/2},\\
wz^*&=\sqrt s\,(zz^*)^{1/2}.
\end{aligned}}
\runinheading{Optimality at fixed \(v\).} For every \(y\in E\) satisfying \(\left\lVert y\right\rVert ^2\le s\) the two errors are \(B-y^*y\) and \(C-yy^*\). Each has norm at least \(\Delta\). The choice \(y=w\) attains both minima. It also minimizes the norm distance from \(W\) with

\JSdisplay{\left\lVert W-w\right\rVert =\sqrt{s+\Delta}-\sqrt s .}
Even the entire distribution of the positive errors is minimal. For \(D=D^*\) and \(u\ge0\) put \(N_D(u)=\tau(1_{(u,\infty)}(D))\) in the tracial closure. Then

\JSdisplay{\begin{aligned}[c]
N_{B-y^*y}(u)&\ge N_B(s+u),\\
N_{C-yy^*}(u)&\ge N_C(s+u).
\end{aligned}}
For \(y=w\) equality holds throughout since \(B-y^*y\ge B-s1_A\) and \(C-yy^*\ge C-s1_A\). The trace of upper spectral projections is monotone under operator order by the projection comparison in Section~\hyperlink{j85}{2.2}.

\hypertarget{j283}{}
\phantomsection\label{ex283}
\topic{Location and trace of the remainder}
For \(0\le u\le\Delta\) the sequences of Section~\hyperlink{j280}{10.2} satisfy

\JSdisplay{\begin{aligned}[c]
\lim_n N_{z_n^*z_n}(u)
&=\lim_n N_{z_nz_n^*}(u)\\
&=\frac{\omega}{2R}\left(1-\frac{u}{\Delta}\right).
\end{aligned}}
For \(u=0\) this is the support trace. Use \(N_{z_n^*z_n}(u)=N_{B_n}(s+u)\). The spectral distributions of \(B_n\) converge weakly to that of \(G(b)\). None of the values \(s+u\) is an atom since \(s>0\), the function \(G\) is strictly increasing, and the positive trace measure of \(b\) on \((0,R]\) has density \(1/(2R)\). The part of \([0,R]\) satisfying \(G(x)>s+u\) has length \(\omega(1-u/\Delta)\). The calculation also holds at \(a\). Integration gives for each \(p>0\)

\JSdisplay{\lim_n\tau\left((z_n^*z_n)^p\right)
=\frac{\omega\Delta^p}{2R(p+1)} .}
\runinheading{Operator-norm control.} Let \(\omega<\rho<R\), \(Q_n=1_{(0,\infty)}(z_n^*z_n)\), and \(P=1_{(R-\rho,R]}(b)\) in the universal bidual. Then

\JSdisplay{\left\lVert (1-P)Q_n\right\rVert \longrightarrow0 .}
since \(G(R-\rho)<s\). Choose a continuous function \(0\le j\le1\) equal to zero up to \(G(R-\rho)\) and one from \(s\) onward. Then \(j(B_n)Q_n=Q_n\) and \((1-P)j(G(b))=0\). The assertion follows from \(\left\lVert j(B_n)-j(G(b))\right\rVert \to0\). On the left the same statement holds with \(z_nz_n^*\) and \(a\). For finite \(n\) the support projections may have a part outside the indicated spectral band.

For \(R=1/2\), \(t=s=1/4\), \(\Delta=1/100\), and \(\ell=1/900\) we obtain

\JSdisplay{\begin{gathered}[c]
\omega=1/1000,\qquad \left\lVert z_n\right\rVert =1/10,\\
\tau(Q_n)\longrightarrow 1/1000,\\
\tau(z_n^*z_n)\longrightarrow 1/200000 .
\end{gathered}}
\runinheading{A limit for the factors.} For each fixed width \(\omega>0\) we have

\JSdisplay{\begin{aligned}[c]
\left\lVert h z_n+z_n h\right\rVert &\longrightarrow0,\\
\left\lVert z_n\right\rVert _{2,\tau}^2&\longrightarrow\frac{\omega\Delta}{4R}>0 .
\end{aligned}}
To prove this put \(c=R-\omega\). From \((z_nz_n^*)z_n=z_n(z_n^*z_n)\) and the two product limits we obtain \(f(a)z_n-z_n f(b)\to0\). Also \((c-a)_+z_n\to0\), since the square of its norm is the norm of \((c-a)_+z_nz_n^*(c-a)_+\) and \((c-a)_+ f(a)=0\). Similarly \(z_n(c-b)_+\to0\). With \(f(x)=(\Delta/\omega)(x-c)_+\) this gives \(az_n-z_nb\to0\), which is exactly \(h z_n+z_nh\) by \(z_n\in E\).

For the embeddings from Section~\hyperlink{j32}{4.3} the operator \(L_h+R_h\) on \(L^2(A,\tau)\) has zero kernel and hence dense range. Testing against this range gives \(z_n\rightharpoonup0\), while the second line gives a positive limit. At these embeddings the sequence has no subsequence converging in \(2\)-norm even at fixed height and width.

\hypertarget{j284}{}
\topic{Replacing the first factor with the second fixed}
A replacement for \(v_n\) would have to yield the two positive operators

\JSdisplay{\begin{aligned}[c]
S_n&=b-w_n^*w_n=v_n^*v_n+z_n^*z_n,\\
T_n&=a-w_nw_n^*=v_nv_n^*+z_nz_n^*.
\end{aligned}}
Put \(H(x)=x-m_s(G(x))\). From \(H(x)=\max(F(x),x-s)\) we obtain \(0\le H\le t\) and \(H(L)=H(R)=t\). By Section~\hyperlink{j281}{10.2},

\JSdisplay{S_n\longrightarrow H(b),\qquad T_n\longrightarrow H(a).}
\begin{theorem}\leavevmode\label{r284x4}\hypertarget{r284x4}{}\ignorespaces
there exist \(x_n\in E\) with \(\left\lVert x_n\right\rVert ^2=t\) for exactly the same \(w_n\) as in Section~\hyperlink{j280}{10.2} such that

\JSdisplay{\begin{gathered}[c]
b-x_n^*x_n-w_n^*w_n=(S_n-t)_+\longrightarrow0,\\
\left\lVert a-x_nx_n^*-w_nw_n^*\right\rVert \longrightarrow0 .
\end{gathered}}
The first error is positive and for each \(n\) has the least possible norm among replacement factors of squared norm at most \(t\). With \(v_n\) both errors had norm \(\Delta\) for each \(n\). Thus for any prescribed tolerance one can choose a single \(w_n\) for which both assertions hold simultaneously.
\end{theorem}

\begin{proof}
 The module comparison of Section~\hyperlink{j147}{6.5} gives unitary module maps \(J_n:\overline{bA}\to\overline{aA}\) with \(J_n b J_n^*\to a\) in norm. The reverse direction follows by taking the adjoint of the module identification and conjugating the difference. Set

\JSdisplay{D_n=m_t(S_n),\qquad x_n=J_n D_n^{1/2}.}
Since \(D_n\in\operatorname{her}(b)\), the compact module map \(x_n\) belongs to \(E\). From \(S_n\ge v_n^*v_n\) we obtain \(\left\lVert S_n\right\rVert \ge t\) and hence \(\left\lVert D_n\right\rVert =t\). Continuous functional calculus gives \(D_n\to H(b)\) and \(J_n D_n J_n^*\to H(a)\). The error formulas follow from \(x_n^*x_n=D_n\) and \(x_nx_n^*=J_nD_nJ_n^*\). The lower bound for the first error norm is \(\left\lVert S_n\right\rVert -t\), attained by \(D_n\).
\end{proof}

If we require the exact initial sum at the same \(w_n\), the choice \(\widehat x_n=J_nS_n^{1/2}\) also gives it. The necessary squared norm of the replacement factor is then exactly \(\left\lVert S_n\right\rVert\), and the final error still tends to zero. For exact absorption within both norm bounds, \(S_n,T_n\) must be the initial and final products of a single element of \(E\) of squared norm \(t\).

\hypertarget{j285}{}
\phantomsection\label{ex285}
\topic{The mixed matrix entry at the norm bound}
For fixed \(h\) and an index \(n\) put \(P=1_{(s,\infty)}(B_n)\) and \(Q=1-P\). The diagonal blocks of \(t1_A-S_n\) are positive and are given by

\JSdisplay{\begin{aligned}[c]
A_0&=P(R1_A-b)P,\\
A_1&=Q(t1_A-v_n^*v_n)Q .
\end{aligned}}
The entry from \(Q\) to \(P\) is \(-P b Q\). Therefore \(\left\lVert S_n\right\rVert \le t\) precisely when for all \(\xi\in P\mathcal H\) and \(\eta\in Q\mathcal H\) in the universal representation

\JSdisplay{\lvert\langle\xi,b\eta\rangle\rvert^2
\le\langle\xi,A_0\xi\rangle\,\langle\eta,A_1\eta\rangle .}
as follows by testing the quadratic form on all linear combinations of \(\xi,\eta\). In particular,

\JSdisplay{0\le\left\lVert S_n\right\rVert -t\le\left\lVert P b Q\right\rVert  .}
since the self-adjoint operator with the two mixed entries and zero diagonal has norm \(\left\lVert P b Q\right\rVert\). For our sequence this bound tends to zero. The continuous inverse of \(G\) gives \(G^{-1}(B_n)\to b\), and \(P\) commutes with \(G^{-1}(B_n)\). The same assertions hold for \(T_n\) with \(a,C_n,v_nv_n^*\) in place of \(b,B_n,v_n^*v_n\).

\begin{example}\leavevmode\label{r285x7}\hypertarget{r285x7}{}\ignorespaces
Put \(t=s=R/2\), \(0<3d<t\), and, in \(M_2(\mathbb C)\),

\JSdisplay{\begin{gathered}[c]
M=\begin{pmatrix}2&\sqrt2\\\sqrt2&1\end{pmatrix},\\
D=\begin{pmatrix}1&0\\0&-1\end{pmatrix}.
\end{gathered}}
The matrices \(M\) and \(M-D\) are positive with eigenvalues \(0,3\). Hence

\JSdisplay{\begin{aligned}[c]
p&=tI-dM,\quad B=sI+dD,\\
C&=p+B=RI-d(M-D)
\end{aligned}}
are positive with norms \(t,s+d,R\). Set \(h_0=\operatorname{diag}(C,-C)\in M_4(\mathbb C)\). The directed factors with upper right blocks \(p^{1/2}\) and \(B^{1/2}\) and zero elsewhere form an exact pair. Truncating the second block as in Section~\hyperlink{j282}{10.2} leaves remainder \(d e_{11}\) on both sides.

To absorb this entire remainder the first factor must have initial product \(S=p+d e_{11}\) on the source block. We have

\JSdisplay{\begin{aligned}[c]
tI-S&=d\begin{pmatrix}1&\sqrt2\\\sqrt2&1\end{pmatrix},\\
\left\lVert S\right\rVert &=t+(\sqrt2-1)d .
\end{aligned}}
Both diagonal entries of \(tI-S\) are positive. The mixed entry forces a norm excess linear in \(d\) for arbitrarily small \(d>0\). The example also admits an exact critical two-factor representation. Replace the two upper right blocks by \((C-sI)^{1/2}\) and \(\sqrt{s}\,I\). Their squares sum to \(C\) and their squared norms are \(t\) and \(s\). Thus the exclusion concerns the specific truncated factor of the example.
\end{example}

\hypertarget{j288}{}
\topic{Correction with a fixed second factor}
Use the exact pairs \(v_n,W_n\), the truncated factors \(w_n\), and the remainders \(z_n\) from Section~\hyperlink{j280}{10.2}. For the functions there put

\JSdisplay{\begin{aligned}[c]
K(x)&=\min(G(x),s),\\
f(x)&=G(x)-K(x),\\
H(x)&=x-K(x)=F(x)+f(x).
\end{aligned}}
We have \(\left\lVert K\right\rVert _\infty=s\) and \(\left\lVert H\right\rVert _\infty=t\), and \(G\) is strictly increasing. There are unitary module maps \(L_n:\overline{bA}\to\overline{aA}\) with

\JSdisplay{\left\lVert W_n-L_n\lvert W_n\rvert\right\rVert \longrightarrow0 .}
Transport \(W_n\) into \(\operatorname{her}(b)\) by a fixed module unitary and use the polar approximation of Section~\hyperlink{j287}{10.1}. From \(W_n^*W_n\to G(b)\) and \(W_nW_n^*\to G(a)\) we obtain \(L_n G(b)L_n^*\to G(a)\). The continuous inverse of \(G\) gives \(L_nbL_n^*\to a\).

At each index put

\JSdisplay{\begin{aligned}[c]
\widetilde w_n&=L_n K(b)^{1/2},&
\widetilde z_n&=L_n f(b)^{1/2},\\
\widetilde x_n&=L_n H(b)^{1/2},&
\widetilde v_n&=L_n F(b)^{1/2}.
\end{aligned}}
Then \(\left\lVert \widetilde w_n-w_n\right\rVert\) and \(\left\lVert \widetilde z_n-z_n\right\rVert\) tend to zero. In the truncation formulas of Section~\hyperlink{j282}{10.2} first replace \(W_n\) by \(L_n\lvert W_n\rvert\) since both right multipliers have norm at most one. Continuous functional calculus then suffices. The replacement factor of Section~\hyperlink{j284}{10.2} can also be chosen as \(x_n=L_nm_t(S_n)^{1/2}\). Since \(m_t(S_n)\to H(b)\), we have \(\left\lVert \widetilde x_n-x_n\right\rVert \to0\).

For the corrected pair and every \(n\) we now have

\JSdisplay{\begin{aligned}[c]
\widetilde x_n^*\widetilde x_n+\widetilde w_n^*\widetilde w_n&=b,\\
\widetilde x_n\widetilde x_n^*+\widetilde w_n\widetilde w_n^*&=L_nbL_n^*\longrightarrow a,\\
\left\lVert \widetilde x_n\right\rVert ^2&=t,\qquad \left\lVert \widetilde w_n\right\rVert ^2=s .
\end{aligned}}
The initial product of the remainder factor is exactly \(f(b)\). On passing from \(\widetilde v_n\) to \(\widetilde x_n\) the following identities describe absorption of the remainder into both products.

\JSdisplay{\begin{aligned}[c]
\widetilde x_n^*\widetilde x_n-\widetilde v_n^*\widetilde v_n&=f(b),\\
\widetilde x_n\widetilde x_n^*-\widetilde v_n\widetilde v_n^*&=L_n f(b)L_n^* .
\end{aligned}}
The common final error is \(a-L_nbL_n^*\) and has trace zero. In the numerical example of Section~\hyperlink{j283}{10.2} the supports of both products of \(\widetilde z_n\) already have trace \(1/1000\) at every index.

For the original \(w_n\) the squared norm necessary for an exact initial sum is \(\left\lVert S_n\right\rVert\). If some \(y\) with \(\left\lVert y\right\rVert ^2\le s\) attains that equation together with a first factor of squared norm \(t\), then

\JSdisplay{2\sqrt{s}\,\left\lVert w_n-y\right\rVert \ge (\left\lVert S_n\right\rVert -t)_+ .}
by subtraction of \(b-y^*y\) and \(S_n=b-w_n^*w_n\).

\subsection{A prescribed minimum error and the folded spectral coordinate}
\hypertarget{j289}{}
\phantomsection\label{ex289}
\topic{A single second factor with prescribed minimum error}
\begin{theorem}\leavevmode\label{r289x0}\hypertarget{r289x0}{}\ignorespaces
For the original \(h\), \(t=s=1/4\), and every \(0<r<1/80\) there is a fixed factor \(w\in E\) with

\JSdisplay{\begin{gathered}[c]
\left\lVert w\right\rVert ^2=\left\lVert S\right\rVert =\left\lVert T\right\rVert =1/4,\\
S,T\ge0,\\
\left\lVert Q_S-Q_T\right\rVert _\infty=r .
\end{gathered}}
For exact initial sum the least possible final error as an infimum is therefore \(r\). For exact final sum the same holds for the initial error. Allowing both errors gives infimum \(r/2\) for their maximum. All three assertions concern the same single factor \(w\) and first factors of squared norm \(1/4\). At \(r=1/100\) this gives the errors \(1/100\) and \(1/200\).
\end{theorem}

\runinheading{Choosing the spectral interval.} Put

\JSdisplay{\begin{gathered}[c]
u=5R/8,\qquad d=R/8,\\
I=[u,u+d].
\end{gathered}}
Outside \(I\) let \(\phi(x)=x\). Inside put \(\phi(u+dv)=u+d\psi(v)\), where \(\psi\) is piecewise affine with nodes

\JSdisplay{(0,0),\quad(1/3,1),\quad(2/3,0),\quad(1,1)}
Each of the three inverse branches contributes one third of Lebesgue measure. Thus \(\phi(a)\) has the same conditional distribution as \(b\). Moreover \(\phi(x)\le (6/5)x\) and \(\operatorname{her}(\phi(a))=\operatorname{her}(a)\).

Put \(v_0=5R/6\) and \(c=23R/24\). Interpolate the following functions affinely between the stated nodes, taking both constant equal to \(s\) from \(c\) onward. For \(K_1\) use the nodes

\JSdisplay{(0,0),\quad(v_0,v_0/2),\quad(c,s).}
and for \(K_0\) use

\JSdisplay{\begin{gathered}[c]
(0,0),\quad(u,u/2),\\
(u+d,u/2),\quad(c,s).
\end{gathered}}
With \(K_\lambda=(1-\lambda)K_0+\lambda K_1\) and \(0\le\lambda\le1\) we have

\JSdisplay{\begin{aligned}[c]
0\le K_\lambda(x)&\le (12/23)x,\\
H_\lambda(x)&=x-K_\lambda(x).
\end{aligned}}
All slopes of \(K_\lambda\) lie in \([0,9/10]\). Thus \(H_\lambda\) increases strictly from zero to \(t\).

\hypertarget{j290}{}
\topic{Both remainder products have exactly the prescribed norm}
Put \(c'=47R/48\) and choose \(1<D_n<c'/c\) with \(D_n\to1\). The module comparison of Sections~\hyperlink{j62}{12.5} and \hyperlink{j127}{6.4} applies to \(b\) and \(\phi(a)\). Both have the same distribution on their supports and full interval spectrum. It gives unitary module maps \(J_n:\overline{bA}\to\overline{aA}\). For \(p_n=J_nbJ_n^*\) and \(P_X(z)=1_{(z,\infty)}(X)\) and each \(z>0\) we have in the faithful tracial representation

\JSdisplay{\begin{aligned}[c]
P_{\phi(a)}(D_n z)&\le P_{p_n}(z),\\
P_{p_n}(z)&\le P_{\phi(a)}(z/D_n).
\end{aligned}}
Choose the grid of cuts from Section~\hyperlink{j62}{12.5} fine enough that each five neighboring steps together have ratio less than \(D_n\) as in Section~\hyperlink{j127}{6.4}. Integrating the projection inequalities over \(z>0\) gives

\JSdisplay{D_n^{-1}\phi(a)\le p_n\le D_n\phi(a).}
In particular \(p_n\) converges in norm to \(\phi(a)\). At the cut \(z=c\) we have \(D_nc<c'\). Since the fold lies below \(c'\) we also obtain

\JSdisplay{P_a(c')=P_{\phi(a)}(c')\le P_{p_n}(c).}
Put

\JSdisplay{\begin{aligned}[c]
w_{\lambda,n}&=J_n K_\lambda(b)^{1/2},\\
S_\lambda&=H_\lambda(b),\\
T_{\lambda,n}&=a-K_\lambda(p_n),\\
T_{\lambda,\infty}&=a-K_\lambda(\phi(a)).
\end{aligned}}
Continuous functional calculus for \(K_0,K_1\) gives \(T_{\lambda,n}\to T_{\lambda,\infty}\) uniformly in \(\lambda\). Moreover, \(K_\lambda(p_n)\le(12/23)D_n(6/5)a\). Thus all \(T_{\lambda,n}\) are positive for sufficiently large \(n\).

Write \(P=1_{(c',R]}(a)\). Since \(K_\lambda\) is constant equal to \(s\) from \(c\) onward, the projection \(P\) reduces \(T_{\lambda,n}\) and on \(P\) we have exactly \(T_{\lambda,n}P=(a-s)P\). This compression has norm \(t\). On \([0,c']\) the limit \(x-K_\lambda(\phi(x))\) stays uniformly strictly below \(t\). Outside \(I\) this follows from strict increase of \(H_0,H_1\). On \(I\) the value for \(\lambda=0\) is at most \(u/2+d=7R/16\) and for \(\lambda=1\) at most \(u/2+2d/3=19R/48\), as the three affine branches show directly. Convexity yields the bound for all \(\lambda\). Uniform norm convergence therefore gives simultaneously for every sufficiently large \(n\)

\JSdisplay{\left\lVert T_{\lambda,n}\right\rVert =\left\lVert S_\lambda\right\rVert =t,\qquad
\left\lVert w_{\lambda,n}\right\rVert ^2=s .}
\hypertarget{j291}{}
\topic{Calculating the error on the folded interval}
For large fixed \(n\) the function \(g_n(\lambda)=\left\lVert Q_{S_\lambda}-Q_{T_{\lambda,n}}\right\rVert _\infty\) is continuous by Section~\hyperlink{j287}{10.1}. At \(\lambda=0\), the function \(K_0\) is constant on \(I\). Thus \(T_{0,\infty}=H_0(a)\) and \(g_n(0)\to0\).

At \(\lambda=1\) the fold changes only the contribution of the coordinates in \(I\). For \(x=u+dv\) the source value is \(u/2+dv/2\) and the new target value \(u/2+d\,m(v)\) with

\JSdisplay{m(v)=v-\tfrac12\psi(v).}
The values of \(m\) at the four nodes are \(0,-1/6,2/3,1/2\). For uniformly distributed \(v\in[0,1]\) the variable \(m(v)\) has density

\JSdisplay{\begin{cases}
12/5 & -1/6<y<0,\\
2/5  & 0<y<1/2,\\
12/5 & 1/2<y<2/3,\\
0 & \text{otherwise}.
\end{cases}}
by summing the reciprocal absolute slopes of the three branches. The value \(v/2\) has density \(2\) on \((0,1/2)\). At \(0\) the distribution functions differ by exactly \(2/5\), and at \(1/2\) by exactly \(-2/5\), with affine difference in between. Its maximum absolute value is \(2/5\).

The interval \(I\) has conditional trace mass \(d/R\). Throughout the affected range the distribution function of \(H_1(b)\) equals \(y\mapsto2y/R\) since its upper endpoint \(19R/48\) lies below \(v_0/2\). Elsewhere the distribution functions agree. The target distribution function is continuous and strictly increasing. Applying the linear source quantile to the affected probabilities therefore gives

\JSdisplay{\begin{aligned}[c]
\lim_n g_n(1)
&=\frac R2\,\frac dR\,\frac25\\
&=\frac d5=\frac1{80}.
\end{aligned}}
For every prescribed \(0<r<1/80\) choose a single large \(n\) with \(g_n(0)<r<g_n(1)\). The intermediate value theorem gives \(\lambda\) with \(g_n(\lambda)=r\). With \(w=w_{\lambda,n}\) we now have Section~\hyperlink{j289}{10.3} and the full error bounds \(e_b+e_a\ge r\) from Section~\hyperlink{j286}{10.1}.

\subsection{Equal power sums and a positive norm distance}
\hypertarget{j293}{}
\topic{Equal trace moments and a prescribed positive norm error}
Let \(A=\mathcal Z\) and \(h=\iota_0(H)\) be as in Section~\hyperlink{j12}{3.4}, and let \(a=h_+\), \(b=h_-\), and \(E=\overline{aAb}\). The trace measure of \(h\) is uniform on \([-R,R]\) with \(R=1/2\). Fix the critical norm split \(t=R/2=1/4\). For \(w\in E\) write

\JSdisplay{\begin{aligned}[c]
S&=b-w^*w,\\
T&=a-ww^*,\\
g(w)&=\left\lVert Q_T-Q_S\right\rVert _\infty .
\end{aligned}}
Form the increasing quantiles as in Section~\hyperlink{j287}{10.1} on the supports of \(a\) and \(b\) with trace normalized on each.

\begin{theorem}\leavevmode\label{r293x3}\hypertarget{r293x3}{}\ignorespaces
Let \(m\ge2\) be an integer and let \(0<r<1/(512(m-1)^2)\). There is a fixed factor \(w\in E\) with \(S,T\ge0\) and

\JSdisplay{\begin{gathered}[c]
\left\lVert w\right\rVert ^2=\left\lVert S\right\rVert =\left\lVert T\right\rVert =t,\\
\tau(S^j)=\tau(T^j)
      \quad(1\le j\le m),\\
g(w)=r .
\end{gathered}}
Either sign can be prescribed for \(\tau(T^{m+1})-\tau(S^{m+1})\). The initial remainder \(S\) is a strictly increasing bi-Lipschitz function of \(b\). Hence it generates the same commutative C*-algebra as \(b\), and \(w^*w=b-S\) is also a function of \(b\).

For this factor the infimum of the final error under the exact condition \(x^*x=S\) is \(r\). Allowing both errors gives infimum \(r/2\) of their maximum at precisely \(\left\lVert x\right\rVert ^2=t\). This follows from Section~\hyperlink{j286}{10.1}. Thus even testing every polynomial up to a prescribed degree exactly can miss a positive error in completing the same \(w\).
\end{theorem}

\hypertarget{j294}{}
\phantomsection\label{ex294}
\topic{Spectral intervals with equal power sums}
Use the normalized positive coordinates \(A_0=a/R\) and \(B_0=b/R\), both uniform on \([0,1]\) on their supports. Put \(k=m-1\), \(d=1/(16k^2)\), and \(\alpha=\pi/(4k)\). For \(0\le i<2k\) define

\JSdisplay{\begin{aligned}[c]
z_i&=\cos((2i+1)\alpha),\\
q&=(1/8-d)/(2\cos\alpha),\\
\xi_i&=11/16+qz_i,\\
\ell_i&=\xi_i-d/2,\qquad
I_i=[\ell_i,\ell_i+d].
\end{aligned}}
All \(I_i\) lie in \(I=[5/8,3/4]\) and have disjoint interiors. The outermost cell boundaries are exactly the endpoints of \(I\). The minimum distance between consecutive midpoints is

\JSdisplay{\begin{aligned}[c]
2q\sin(2\alpha)\sin\alpha
  &=2(1/8-d)\sin^2\alpha\\
  &\ge d .
\end{aligned}}
For the inequality use \(\sin\alpha\ge1/(\sqrt2\,k)\) by concavity of the sine on \([0,\pi/4]\), together with \(d\le1/16\).

The Chebyshev polynomial \(T_k\) satisfies \(T_k(\cos v)=\cos(kv)\). Half the \(z_i\) satisfy \(T_k(z_i)=1/\sqrt2\) and half satisfy \(T_k(z_i)=-1/\sqrt2\). Let \(\varepsilon_i\) be the respective sign. The normalized polynomials \(2^{1-k}(T_k\mp1/\sqrt2)\) are monic and differ only in their constant terms. Newton's identities give

\JSdisplay{\begin{aligned}[c]
\sum_i\varepsilon_i z_i^j&=0
       &&(0\le j<k),\\
\sum_i\varepsilon_i z_i^k
       &=k\,2^{1-k}\sqrt2 .
\end{aligned}}
For \(j=0\) use equality of the numbers of zeros. Under an affine shift \(c_i=c_*+qz_i\) the first sums remain zero and the last is multiplied by \(q^k\). See the NIST Digital Library of Mathematical Functions \cite[Eq.~(18.5.1)]{nist}.

\hypertarget{j295}{}
\topic{Two spectral profiles and their quantile distance}
On \([0,1]\) let \(\psi\) be piecewise affine with nodes \((0,0)\), \((1/3,1)\), \((2/3,0)\), and \((1,1)\). Each inverse branch contributes one third of Lebesgue measure. On a cell \(I_i\) let \(\Phi_i\) denote the fold

\JSdisplay{\Phi_i(\ell_i+dv)=\ell_i+d\psi(v).}
For \(\varepsilon_i=1\) fold the target coordinate \(\phi_a\) and leave the source coordinate \(\phi_b\) unchanged. For \(\varepsilon_i=-1\) fold the source coordinate and leave the target coordinate unchanged. Off the cells both are the identity. The resulting continuous maps of \([0,1]\) onto itself preserve Lebesgue measure. Both satisfy \(\phi(x)\le(6/5)x\) since every folded cell stays in \(I\).

Take the continuous profile \(K_0\) affine between the nodes

\JSdisplay{\begin{gathered}[c]
(0,0),\quad (5/8,k_0),\quad (3/4,k_0),\\
(23/24,1/2),\quad(1,1/2),\\
k_0=5/16 .
\end{gathered}}
In particular \(K_0\) is constant on all of \(I\). Put \(\beta(v)=v(1-v)(2v-1)\). On \(I_i\) define

\JSdisplay{K_\lambda(\ell_i+dv)=k_0+\lambda_i\beta(v)}
and elsewhere set \(K_\lambda=K_0\). Since \(\beta(0)=\beta(1)=0\) the profile is continuous. We use \(\max_i\left|\lambda_i\right|\le1/16\). Then \(0\le K_\lambda\le1/2\) and \(K_\lambda(x)\le(9/16)x\). On \(I\) use \(\left|\beta\right|\le1/4\), and elsewhere the bound follows from the nodes.

Write \(H_{\nu,\lambda}(x)=x-K_\lambda(\phi_\nu(x))\) for \(\nu=a,b\). At common amplitude \(\lambda_i=u\), \(0\le u\le d/3\), both profiles are nondecreasing. Outside the cells \(x-K_0(x)\) increases, and inside we have \(\operatorname{Lip}(\beta)\le1\) and \(\operatorname{Lip}(\psi)\le3\). Thus the increase of the subtracted perturbation is at most the increase of \(x\). Consequently the profiles themselves are the quantiles of their distributions. In the original scaling the distance is exactly

\JSdisplay{\begin{aligned}[c]
g_\infty(u)&=Ru C_\beta,\\
C_\beta&=\left\lVert \beta\circ\psi-\beta\right\rVert _\infty
          \ \ge 3/16 .
\end{aligned}}
For the last bound put \(v=1/4\) and \(\psi(v)=3/4\). Thus \(g_\infty(0)=0\) and \(g_\infty(d/3)\ge d/32\).

\hypertarget{j296}{}
\topic{Cancellation of the first moments on the cells}
Set \(c_i=\ell_i-k_0\). For \(0\le v\le1\) and real amplitude \(u\) define

\JSdisplay{\begin{aligned}[c]
U_u(v)&=dv-u\beta(v),\\
V_u(v)&=dv-u\beta(\psi(v)),\\
P_j(c,u)&=d\int_0^1(c+V_u)^j\,dv\\
         &\quad-d\int_0^1(c+U_u)^j\,dv .
\end{aligned}}
The contribution of \(I_i\) to the target moment minus the source moment is \(\varepsilon_iP_j(c_i,\lambda_i)\). For \(j=1\) it vanishes. For \(j\ge2\) the function \(P_j\) is a polynomial in \(c\) of degree at most \(j-2\). The highest two powers cancel because \(\psi\) preserves Lebesgue measure.

\runinheading{The leading coefficient.} For uniform \(v\) the mean of \(v\) at fixed \(\psi(v)=y\) is \((4+y)/9\), as follows from the three preimages \(y/3\), \((2-y)/3\), and \((2+y)/3\). Thus with \(B=\beta\circ\psi-\beta\),

\JSdisplay{\begin{gathered}[c]
C=\int_0^1 y(1-y)(2y-1)^2\,dy=1/30,\\
\int_0^1 vB(v)\,dv=-4C/9=-2/135 .
\end{gathered}}
and in \(d\int(V_u^2-U_u^2)\) the term with \(u^2\) vanishes by measure preservation, giving

\JSdisplay{\begin{aligned}[c]
P_2(c,u)&=4d^2u/135,\\
[c^{\,j-2}]P_j(c,u)
  &=\binom j2\,4d^2u/135 .
\end{aligned}}
At equal amplitude put \(M_{j,\infty}(u)=\sum_i\varepsilon_iP_j(c_i,u)\). The power sums of Section~\hyperlink{j294}{10.4} give for every \(u\)

\JSdisplay{\begin{gathered}[c]
M_{j,\infty}(u)=0\quad(1\le j\le m),\\
M_{m+1,\infty}(u)=L_m u,\\
L_m=\frac{4d^2}{135}\binom{m+1}{2}
          \sum_i\varepsilon_i c_i^k>0 .
\end{gathered}}
Thus the profiles agree through the prescribed moment degree. The very next moment distinguishes them for every \(u>0\).

\hypertarget{j297}{}
\topic{Realization of the two profiles in the Jiang–Su algebra}
Write \(Y=\phi_b(B_0)\), \(Z=\phi_a(A_0)\), and \(F_c=\overline{cA}\) for \(c=a,b\). Both folded coordinates are uniformly distributed on their respective supports. Since each fold fixes zero and takes positive values to positive values, the corresponding Hilbert modules are \(F_b\) and \(F_a\).

Choose \(c=23/24\), \(c'=47/48\), and \(1<D_n<c'/c\) with \(D_n\to1\). Spectral cut comparison from Sections~\hyperlink{j62}{12.5}, \hyperlink{j127}{6.4}, and \hyperlink{j290}{10.3} gives unitary module maps \(J_n:F_b\to F_a\). For \(p_n=J_nYJ_n^*\) and \(P_X(y)=1_{(y,\infty)}(X)\) and each \(y>0\) we have in the faithful tracial representation

\JSdisplay{\begin{aligned}[c]
P_Z(D_ny)&\le P_{p_n}(y),\\
P_{p_n}(y)&\le P_Z(y/D_n).
\end{aligned}}
The comparison hypotheses hold for \(Y,Z\) on both sides. Their positive distributions agree and every open interior interval has positive trace mass. Choose the nested grid from Section~\hyperlink{j62}{12.5} fine enough that five neighboring steps together have ratio less than \(D_n\). Integration over \(y\) and the cut at \(y=c\) give

\JSdisplay{\begin{aligned}[c]
D_n^{-1}Z&\le p_n\le D_n Z,\\
P_{A_0}(c')&\le P_{p_n}(c).
\end{aligned}}
The second line uses \(D_nc<c'\) and the fact that \(\phi_a\) is the identity above \(I\). In particular \(p_n\to Z\) in norm. The module comparisons in Section~\hyperlink{j62}{12.5} use isomorphism and comparison of countably generated Hilbert modules at stable rank one. See Coward, Elliott and Ivanescu \cite[Theorem~3]{coward-elliott-ivanescu}.

Define actual factors and their normalized remainders by

\JSdisplay{\begin{aligned}[c]
w_{\lambda,n}&=\sqrt R\,J_nK_\lambda(Y)^{1/2},\\
S_\lambda&=B_0-K_\lambda(Y),\\
T_{\lambda,n}&=A_0-K_\lambda(p_n).
\end{aligned}}
Since \(K_\lambda(0)=0\), the element \(w_{\lambda,n}\) is a compact module map from \(F_b\) to \(F_a\) and belongs to \(E\). The original remainders are \(R S_\lambda\) and \(R T_{\lambda,n}\). We have \(S_\lambda=H_{b,\lambda}(B_0)\). Affine dependence of the profile on finitely many \(\lambda_i\) and continuous functional calculus give uniformly on the full parameter cube

\JSdisplay{T_{\lambda,n}\longrightarrow
T_{\lambda,\infty}=H_{a,\lambda}(A_0).}
\runinheading{Norm control at both endpoints.} For every parameter \(K_\lambda(p_n)\le(27/40)D_n A_0\) holds by Section~\hyperlink{j295}{10.4}. The factors \((9/16)\) and \((6/5)\) come from the bounds for \(K_\lambda\) and \(\phi_a\). Thus \(T_{\lambda,n}\) and \(S_\lambda\) are positive. On \(P=P_{A_0}(c')\) the element \(K_\lambda(p_n)\) equals \(1/2\) exactly, so \(P\) reduces the remainder and \(T_{\lambda,n}P=(A_0-1/2)P\) has norm \(1/2\). On \(1-P\) the limiting remainder is at most \(23/48\). In fact on \(I\) the upper bound is \(7/16+1/64\) and on \([0,c']\setminus I\) we have \(x-K_0(x)\le23/48\). The gap from \(1/2\) and uniform norm convergence give, for every sufficiently large \(n\) and all parameters,

\JSdisplay{\begin{aligned}[c]
\left\lVert S_\lambda\right\rVert =\left\lVert T_{\lambda,n}\right\rVert &=1/2,\\
\left\lVert w_{\lambda,n}\right\rVert ^2&=R/2 .
\end{aligned}}
On the initial side the scalar bounds apply directly and above \(c'\) we have \(K_\lambda(Y)=1/2\) on the corresponding spectral subspace of \(B_0\).

\hypertarget{j298}{}
\topic{Exact moment equations for a single factor}
On the support corners of \(a,b\) let \(\sigma_a,\sigma_b\) denote the normalized traces, each the restriction of \(2\tau\). Define

\JSdisplay{M_{j,n}(\lambda)
=\sigma_a(T_{\lambda,n}^{\,j})
-\sigma_b(S_\lambda^{\,j}).}
We have \(M_{1,n}=0\) since the initial coordinates have equal trace and both products of a factor have equal trace. For fixed \(j\) the function \(M_{j,n}\) and all its first parameter derivatives converge uniformly to the corresponding quantities for

\JSdisplay{M_{j,\infty}(\lambda)
=\sum_i\varepsilon_i P_j(c_i,\lambda_i).}
Indeed, the remainders are affine operator polynomials in the parameters. The individual coefficients for \(T_{\lambda,n}\) converge in norm by functional calculus at \(p_n\to Z\). Taking powers gives only finitely many ordered products of these coefficients.

\runinheading{Correction of \(m-1\) amplitudes.} Fix \(k=m-1\) distinct cells. Put \(\lambda_i=u+\theta_i\) on them and \(\lambda_i=u\) on all other cells. Denote by \(F_n(u,\theta)\) the vector of moments \(M_{2,n},\ldots,M_{m,n}\) at these parameters. By Section~\hyperlink{j296}{10.4} we have \(F_\infty(u,0)=0\) on \(0\le u\le d/3\).

In the derivative \(D(u)=\partial_\theta F_\infty(u,0)\) the column for \(\theta_i\) has entry \(\varepsilon_i\partial_u P_j(c_i,u)\) in row \(j\). Here \(\partial_u P_j(c,u)\) is a polynomial in \(c\) of degree \(j-2\) with leading coefficient

\JSdisplay{\binom j2\,4d^2/135\ne0 .}
Removing the signs gives the evaluations of a polynomial basis of degrees \(0,\ldots,k-1\) at \(k\) distinct points \(c_i\). Its Vandermonde determinant is nonzero for each \(u\), and \(D(u)^{-1}\) is uniformly bounded on the compact parameter interval.

Choose a fixed small ball about \(\theta=0\) keeping all amplitudes inside the cube of Section~\hyperlink{j295}{10.4}. On shrinking the ball and then choosing \(n\) sufficiently large, we obtain throughout the ball, uniformly in \(u\),

\JSdisplay{\left\lVert 1-D(u)^{-1}\partial_\theta F_n\right\rVert \le1/2 .}
At the same time \(D(u)^{-1}F_n(u,0)\) tends uniformly to zero. Thus \(\theta\mapsto\theta-D(u)^{-1}F_n(u,\theta)\) maps the closed ball contractively into itself. Its fixed point \(\theta_n(u)\) depends continuously on \(u\), satisfies all moment equations exactly, and tends uniformly to zero.

\runinheading{Prescribing the norm error.} For the corrected factors let \(g_n(u)\) be the quantile distance of the original remainders scaled by \(R\). Norm continuity of the remainders and the quantile estimate from Section~\hyperlink{j287}{10.1} give

\JSdisplay{g_n\longrightarrow g_\infty
\quad\text{uniformly on }[0,d/3] .}
The functions \(g_n\) are continuous. Thus for every \(0<r<d/32\) all sufficiently large \(n\) satisfy \(g_n(0)<r<g_n(d/3)\). Choose \(u_n\) with \(g_n(u_n)=r\). Since \(g_\infty(u)=RC_\beta u\), we have \(u_n\to u_*=r/(RC_\beta)\) with \(0<u_*<d/3\). By Section~\hyperlink{j296}{10.4} the next moment tends to \(L_m u_*>0\). For the negative sign interchange \(\phi_a\) and \(\phi_b\) in all cells and repeat the same adjustment.

At a sufficiently large index \(\max_i\left|\lambda_i\right|<d/3\) still holds after correction. On the cells the difference quotient of \(H_{b,\lambda}\) then has positive lower bound \(1-3\max_i\left|\lambda_i\right|/d\) and upper bound \(2\). Outside the cells the nodes from Section~\hyperlink{j295}{10.4} give the bounds \(1/10\) and \(1\). Thus \(S=R H_{b,\lambda}(b/R)\) is a strictly increasing bi-Lipschitz function of \(b\). In particular its quantile \(Q_S(v)=RH_{b,\lambda}(v)\) is Lipschitz with constant at most \(2R=1\). This single index gives all assertions of \hyperlink{r293x3}{Theorem~10.5} since \(d/32=1/(512(m-1)^2)\).

\hypertarget{j299}{}
\phantomsection\label{momex}
\topic{An example with equal second moments and its stability}
\emph{Stability of \hyperlink{kern299}{Zahlenbeispiels}.}\par
\runinheading{Distance from a possible exact choice.} For every \(w\) from Section~\hyperlink{j293}{10.4} and all \(x,y\in E\) with \(\left\lVert x\right\rVert =1/2\) and \(\left\lVert y\right\rVert \le1/2\) we have

\JSdisplay{\left\lVert h-\Gamma(x)-\Gamma(y)\right\rVert +\left\lVert w-y\right\rVert 
\ \ge r/2 .}
Indeed, \(\left\lVert \Gamma(w)-\Gamma(y)\right\rVert\) is the maximum of the distances between their initial and final products since the two differences have orthogonal supports. Each distance is at most \((\left\lVert w\right\rVert +\left\lVert y\right\rVert )\left\lVert w-y\right\rVert \le\left\lVert w-y\right\rVert\). The triangle inequality applied to the second infimum in Section~\hyperlink{j293}{10.4} proves the assertion. Thus in the numerical example the second factor of a fully exact critical pair would have to be at distance at least \(1/1200\) from this \(w\).

\hypertarget{j300}{}
\topic{An upper error bound from finitely many moments}
Let \(w\in E\), \(\left\lVert w\right\rVert ^2=t=1/4\), \(S,T\ge0\), and \(\left\lVert S\right\rVert =\left\lVert T\right\rVert =t\). Suppose the first \(m\) trace moments of \(S\) and \(T\) agree. If one quantile is \(L\)-Lipschitz on \([0,1]\), then

\JSdisplay{g(w)\le\sqrt{2Lt}\,m^{-1/4} .}
\begin{proof}
 For each \(1\)-Lipschitz function \(f\) on \([0,t]\) the Bernstein polynomial \(B_m f\) of degree at most \(m\) approximates it within \(t/(2\sqrt m)\). Indeed, at \(x=tu\) its value is the expectation of \(f(tX/m)\) for a binomial random variable \(X\) with parameters \(m,u\). Its variance gives

\JSdisplay{\begin{aligned}[c]
\left|B_m f(tu)-f(tu)\right|
 &\le t\sqrt{u(1-u)/m}\\
 &\le t/(2\sqrt m).
\end{aligned}}
The two distributions integrate \(B_m f\) equally. Thus their integrals of \(f\) differ by at most \(t/\sqrt m\). For the conditional distribution functions \(F_S,F_T\) take \(f\) to be a primitive of \(\operatorname{sgn}(F_S-F_T)\). Integration by parts and the area formula for monotone quantiles give

\JSdisplay{\begin{aligned}[c]
\int_0^1 \left|Q_S-Q_T\right|\,du
 &=\int_0^t \left|F_S-F_T\right|\,dx\\
 &\le t/\sqrt m .
\end{aligned}}
The first equality also follows directly by Fubini, comparing the indicators of the regions under the two quantile graphs. Suppose \(Q_S\) is the Lipschitz quantile and let \(g=g(w)\). At a point where \(Q_T-Q_S=g\), the difference to its right dominates a triangle of width \(g/L\) and height \(g\) since \(Q_T\) is nondecreasing and \(Q_S\) increases with slope at most \(L\). By \(Q_S(1)=t\) this triangle fits inside \([0,1]\). For the opposite difference use the left side and \(Q_S(0)=0\). Thus the first integral is at least \(g^2/(2L)\), proving the bound.
\end{proof}

With a common Lipschitz constant, matching progressively more moments can therefore force the norm error to zero.

\subsection{Identical full trace data and different eigenspaces}
\hypertarget{j301}{}
\phantomsection\label{ex301}
\topic{Identical full trace data for a fixed second factor}
Let \(A=\mathcal Z\) and \(h=\iota_0(H)\) be as in Section~\hyperlink{j12}{3.4}, and let \(a=h_+\), \(b=h_-\), and \(E=\overline{aAb}\). The trace measure of \(h\) is uniform on \([-R,R]\), where \(R=1/2\). Put \(t=R/2=1/4\).

\begin{theorem}\leavevmode\label{r301x1}\hypertarget{r301x1}{}\ignorespaces
For each \(\varepsilon>0\) there is a norm-continuous path \(k_u=a_u-b\) for \(0\le u\le1\) and a single factor \(w\in E\). Throughout the path,

\JSdisplay{\begin{gathered}[c]
\left\lVert k_u-h\right\rVert <\varepsilon,\qquad (k_u)_-=b,\\
(k_u)_+=a_u,\qquad
\operatorname{her}(a_u)=\operatorname{her}(a).
\end{gathered}}
Each \(k_u\) is uniformly distributed on \([-R,R]\) just like \(h\). Both remainders \(S=b-w^*w\) and \(T_u=a_u-ww^*\) are positive. We have \(\left\lVert w\right\rVert ^2=\left\lVert S\right\rVert =\left\lVert T_u\right\rVert =t\). Even the joint trace distributions of the commuting pairs \((S,w^*w)\) and \((T_u,ww^*)\) agree.

\JSdisplay{\begin{gathered}[c]
\inf_{\substack{x\in E\\ x^*x=S}}\left\lVert T_u-xx^*\right\rVert =0
                    \quad(0\le u\le1),\\
\{x\in E:x^*x=S,\ xx^*=T_u\}
       \ne\varnothing\\
\Longleftrightarrow\ u=0 .
\end{gathered}}
For every \(u\), allowing both factors to vary gives an exact pair \(x'_u,w'_u\in E\) for \(a_u,b\) with \(\left\lVert x'_u\right\rVert ^2=\left\lVert w'_u\right\rVert ^2=t\). One can achieve \(w'_u\to w\) and \(x'_u\to x_0\) in norm as \(u\downarrow0\), where \(x_0\) is an exact partner of \(w\) at \(u=0\).
\end{theorem}

\hypertarget{j302}{}
\topic{A common profile and two small folds}
Put \(F_c=\overline{cA}\) for \(c=a,b\). By Section~\hyperlink{j147}{6.5} choose a unitary module map \(J:F_b\to F_a\) with \(\left\lVert JbJ^*-a\right\rVert <\varepsilon/2\). In representations \(J\) also denotes the corresponding partial isometry between the support spaces. From \(D\in\operatorname{her}(b)\) we obtain \(JD\in E\) and \(JDJ^*\in\operatorname{her}(a)\).

On \([0,R]\) let \(K\) be the polygonal line through the nodes

\JSdisplay{\begin{gathered}[c]
(0,0),\quad (R/2,R/4),\\
(5R/8,R/4),\quad (R,t).
\end{gathered}}
Set \(I=[R/2,5R/8]\) and \(F(y)=y-K(y)\). The slopes of \(F\) are \(1/2,1,1/3\). Thus \(F\) is strictly increasing from \(0\) to \(t\). On \(I\) we have \(K=R/4\).

We need two eigenvectors in the same separable representation. Put \(d_1=17R/32\) and \(d_2=19R/32\). Extend evaluations at \(d_j\) on \(C^*(1,b)\) to states on \(A\). In the direct sum \(\pi\) of their GNS representations, the cyclic unit vectors \(\xi_j\) satisfy \(\pi(b)\xi_j=d_j\xi_j\). The set \(P=\sigma_{\mathrm p}(\pi(b))\) is countable. Choose \(1/2<\kappa<1\) outside the countable set

\JSdisplay{\left\{\frac{v-d_2}{z-d_1}:
     z,v\in P,\ z>d_1,\ v>d_2\right\}.}
Let \(\eta>0\) be small. For \(u>0\) set \(\delta_1=\eta u\), \(\delta_2=\kappa\eta u\), and \(\ell_j=d_j-\delta_j/4\). Take the cells \(I_{j,u}=[\ell_j,\ell_j+\delta_j]\) and their enlargements \([d_j-2\delta_j,d_j+2\delta_j]\) disjoint in the interior of \(I\). Fold the coordinate on each cell with the same piecewise affine function \(\psi\) as in Section~\hyperlink{j295}{10.4},

\JSdisplay{\begin{aligned}[c]
f_u(\ell_j+\delta_j v)&=\ell_j+\delta_j\psi(v),\\
\psi(0)=\psi(2/3)&=0,\\
\psi(1/3)=\psi(1)&=1 .
\end{aligned}}
and elsewhere put \(f_u(y)=y\) and \(f_0(y)=y\). The cell boundaries stay fixed. Together the three branches preserve Lebesgue measure. We have

\JSdisplay{\begin{aligned}[c]
f_u(d_j)&=d_j+\delta_j/2,\\
\left\lVert f_u-\mathrm{id}\right\rVert _\infty&=2\eta u/3,\\
K\circ f_u&=K .
\end{aligned}}
The function path is continuous in supremum norm. For \(u>0\) this follows from the moving affine pieces with common boundary values, and at zero from the displayed norm.

Now define

\JSdisplay{\begin{aligned}[c]
a_u&=J f_u(b)J^*,\\
w&=J K(b)^{1/2},\\
x_0&=J F(b)^{1/2}.
\end{aligned}}
The support of \(f_u(b)\) equals that of \(b\) since \(f_u\) vanishes only at zero. Thus \(a_u\) generates the same hereditary subalgebra as \(a\) and is orthogonal to \(b\). Measure preservation, preservation of the trace under module transport, and \(2\eta/3<\varepsilon/2\) give the assertions on \(k_u\). Moreover, exactly

\JSdisplay{\begin{aligned}[c]
w^*w=K(b),&\qquad ww^*=K(a_u),\\
S=F(b),&\qquad T_u=F(a_u).
\end{aligned}}
Thus evaluating any continuous function on \([0,t]^2\) at the two pairs gives the same conditional trace. Both remainders have norm \(t\). At \(u=0\) the element \(x_0\) is an exact completion. For every \(u\) the equal distributions give infimum zero at exact initial sum by Section~\hyperlink{j286}{10.1}. Section~\hyperlink{j287}{10.1} transfers approximate unitary equivalence from trace data to the hereditary corner. See Jacelon, Strung and Toms \cite[Theorem~5.2]{jacelon-strung-toms}.

\hypertarget{j303}{}
\topic{A missing eigenvalue and the distance between first factors}
Fix \(u>0\). By the choice of \(\kappa\) the two numbers \(f_u(d_1),f_u(d_2)\) never both belong to \(P\). Choose an index \(j\) for which \(f_u(d_j)\notin P\). Set

\JSdisplay{\lambda=F(f_u(d_j)),\qquad
\zeta=\pi^{**}(J)\xi_j .}
The vector \(\zeta\) has norm one and is an eigenvector of \(\pi(T_u)\) at \(\lambda>0\). The eigenspace of \(\pi(S)=F(\pi(b))\) at \(\lambda\) is zero since \(F\) is injective. For an exact partner \(\pi(x)^*\zeta\) would give an eigenvector of \(\pi(S)\) at \(\lambda\) of norm \(\sqrt\lambda\). This proves nonattainment for every \(u>0\), even for a partner in \(A^{**}\).

\runinheading{Distance for vanishing product errors.} Let \(y\) be any exact completion of \(w\) at \(u=0\). For fixed \(u>0\) let \((x_n)\) be a sequence in \(E\) with

\JSdisplay{x_n^*x_n\longrightarrow S,\qquad
x_nx_n^*\longrightarrow T_u}
in norm. Put \(\zeta_n=\pi(x_n)^*\zeta\). Then \(\left\lVert \zeta_n\right\rVert ^2\to\lambda\) and \((\pi(S)-\lambda)\zeta_n\to0\). The last assertion follows by inserting \(x_n^*x_n\) and \(x_nx_n^*\) and using boundedness of \(\left\lVert x_n\right\rVert\). Since \(\pi(S)-\lambda\) is self-adjoint with zero kernel it has dense range. Testing on its range shows \(\zeta_n\rightharpoonup0\). On the other hand \(\left\lVert \pi(y)^*\zeta\right\rVert ^2=F(d_j)\). Hence for each fixed \(u>0\) we have the uniform lower bound

\JSdisplay{\begin{aligned}[c]
\liminf_n\left\lVert x_n-y\right\rVert ^2
 &\ge \lambda+F(d_j)\\
 &\ge 2F(d_1)=9/32 .
\end{aligned}}
Here \(\lambda=F(d_j)+\delta_j/2\) since the cell lies in the plateau of \(K\). The order of limits matters. First the product errors tend to zero at fixed \(u\). For fixed \(x_0\) the final error is \(2\eta u/3\) and tends to zero as \(u\downarrow0\).

\hypertarget{j304}{}
\topic{Slightly changing both factors solves both equations}
For fixed \(u>0\) let \(B_j\) be the function \(f_u-\mathrm{id}\) restricted to \(I_{j,u}\) and extended by zero, and let \(D_j^{\,0}=B_j(b)\). Both \(D_j^{\,0}\) are self-adjoint with trace zero. On their respective supports the norm and the mean of the absolute value are

\JSdisplay{\begin{aligned}[c]
\left\lVert D_j^{\,0}\right\rVert &=2\delta_j/3,\\
\tau_{s(\left|D_j^{\,0}\right|)}(\left|D_j^{\,0}\right|)&=\delta_j/3 .
\end{aligned}}
since \(\int_0^1\left|\psi(v)-v\right|\,dv=1/3\) and the interior zeros of the cells have measure zero. By \hyperlink{r90x0}{Lemma~1.2} there exist \(D_j\in\operatorname{her}(\left|D_j^{\,0}\right|)\) with \(\Gamma(D_j)=D_j^{\,0}\) and \(\left\lVert D_j\right\rVert ^2\le 2C_{1/2}\delta_j/3\), where \(\Gamma(D)=DD^*-D^*D\). Let \(P_j=1_{I_{j,u}}(b)\) in the bidual. We have \(D_j=P_jD_jP_j\) and \(P_1P_2=0\).

Write \(\alpha_j=F(d_j)/d_j\) and \(\beta_j=1-\alpha_j\). In the interiors of the two cells we need the scalar profiles \(\alpha_j y,\beta_j y\). Choose a continuous cutoff \(\chi_j\) equal to one on \(I_{j,u}\), between zero and one, and zero outside the enlarged interval from Section~\hyperlink{j302}{10.5}. Put

\JSdisplay{\begin{gathered}[c]
\begin{aligned}[c]
&F_u(y)\\
&\quad{}=F(y)+\sum_j\chi_j(y)(\alpha_j y-F(y)),
\end{aligned}\\
K_u(y)=y-F_u(y).
\end{gathered}}
On the enlarged intervals \(\max(\alpha_j,\beta_j)\le3/5\) and \(y\le5R/8\). Thus the new profiles lie between zero and \(t\) both there and outside. Each differs from the old profile by at most \(2\eta u\) since the change is zero at \(d_j\) and \(F\) has slope one on the plateau.

Decrease \(\eta\) so that \(D_j^*D_j\le(R/2)P_j\le b\) and \(\sqrt{3R/8}+\left\lVert D_j\right\rVert <\sqrt t\) for every \(0<u\le1\). Put

\JSdisplay{\begin{aligned}[c]
G_j&=(b-D_j^*D_j)^{1/2},\\
Z_j&=G_j-b^{1/2}.
\end{aligned}}
We have \(Z_j=P_jZ_jP_j\) and \(\left\lVert Z_j\right\rVert \le\left\lVert D_j\right\rVert\). Form in \(\operatorname{her}(b)\)

\JSdisplay{\begin{aligned}[c]
X&=F_u(b)^{1/2}\\
 &\quad+\sum_j(\sqrt{\alpha_j}Z_j+\sqrt{\beta_j}D_j),\\
Y&=K_u(b)^{1/2}\\
 &\quad+\sum_j(\sqrt{\beta_j}Z_j-\sqrt{\alpha_j}D_j).
\end{aligned}}
On \(P_j\) the elements \(X,Y\) are the orthogonal scalar mixture of \(G_jP_j,D_j\). Their initial products sum there to \(bP_j\) and their final products to \((b+D_j^{\,0})P_j\). On the complement the sum on either side is \(b(1-P_1-P_2)\). On each \(P_j\) both factor norms are at most \(\sqrt{3R/8}+\left\lVert D_j\right\rVert\). Outside the cells the profiles reach exactly \(t\) at the upper spectral endpoint. Hence \(x'_u=JX\) and \(w'_u=JY\) satisfy

\JSdisplay{\begin{gathered}[c]
(x'_u)^*x'_u+(w'_u)^*w'_u=b,\\
x'_u(x'_u)^*+w'_u(w'_u)^*=a_u,\\
\left\lVert x'_u\right\rVert ^2=\left\lVert w'_u\right\rVert ^2=t .
\end{gathered}}
The square-root estimate for the profiles and the estimates for \(Z_j,D_j\) even give with a constant \(C\) independent of \(u\)

\JSdisplay{\left\lVert x'_u-x_0\right\rVert +\left\lVert w'_u-w\right\rVert \le C\sqrt{\eta u}.}
Thus each such \(k_u\) admits an exact critical two-factor representation. The positive distance in Section~\hyperlink{j303}{10.5} concerns the first factor for the one fixed \(w\) as the errors tend to zero.

\subsection{The second moment for monotone profiles}
\hypertarget{j305}{}
\topic{For a monotone initial profile the second moment determines the final product}
Return to \(h=\iota_0(H)\), \(a=h_+\), and \(b=h_-\). The following holds for every embedding under consideration. Work in the finite factor \(M=\pi_\tau(A)''\). Put \(p=s(a)\) and \(q=s(b)\). For \(w\in pMq\) let \(w^*w=K(b)\) with \(K:[0,R]\to[0,t]\) be continuous and nondecreasing, and let \(K(0)=0\) and \(K(y)\le y\). Set

\JSdisplay{\begin{aligned}[c]
C&=ww^*,\qquad S=b-K(b),\\
T&=a-C,\qquad F(y)=y-K(y).
\end{aligned}}
\begin{theorem}\leavevmode\label{r305x2}\hypertarget{r305x2}{}\ignorespaces
We have \(\tau(T^2)\ge\tau(S^2)\) and

\JSdisplay{\tau(T^2)=\tau(S^2)
\quad\Longleftrightarrow\quad C=K(a).}
Monotonicity and continuity of \(K\) suffice even for a singular staircase function. At equality \(S=F(b)\) and \(T=F(a)\) have identical full trace measures.
\end{theorem}

\begin{proof}
 Let \(G(x)=\int_0^x K(r)\,dr\). For \(0\le y\le K(R)\) define

\JSdisplay{\begin{aligned}[c]
G^*(y)&=\max_{0\le v\le R}(vy-G(v)),\\
B(x,y)&=G(x)+G^*(y)-xy .
\end{aligned}}
We have \(B\ge0\). Precisely when \(y=K(x)\), the point \(x\) maximizes \(v\mapsto vy-G(v)\), by the derivative \(y-K(v)\) and its monotonicity. At the endpoints use \(0\le y\le K(R)\) and \(K(0)=0\). Thus the zero set of \(B\) is exactly the graph of \(K\).

Integrate against the joint spectral measure of left multiplication by \(a\) and right multiplication by \(C\) at the trace vector \(1\). The second marginal also equals the trace measure of \(K(a)\) since \(ww^*\) and \(w^*w=K(b)\) have the same trace measure and \(a,b\) are uniformly distributed. For the pair \((a,K(a))\) the function \(B\) vanishes on the whole associated measure. Subtraction gives

\JSdisplay{\begin{aligned}[c]
\int B\,d\mu &=\tau(aK(a)-aC)\\
 &=\tfrac12\left(\tau(T^2)-\tau(S^2)\right).
\end{aligned}}
At equality the graph carries the entire measure \(\mu\). Hence \(\left\lVert C-K(a)\right\rVert _{2,\tau}^2=\int\left|y-K(x)\right|^2\,d\mu=0\) and faithfulness of the trace gives \(C=K(a)\). The converse follows from uniform distribution of \(a,b\).

Even without a Lipschitz constant we obtain an error bound. For \(\delta>0\) let \(b_\delta\) be the minimum of \(B\) on the compact set \(\left|y-K(x)\right|\ge\delta\) in the rectangle above. If this set is nonempty then \(b_\delta>0\). Splitting the integral over the set and its complement gives, with \(D=\tau(T^2)-\tau(S^2)\),

\JSdisplay{\left\lVert C-K(a)\right\rVert _{2,\tau}^2
 \le \delta^2+\frac{K(R)^2 D}{2b_\delta}.}
If the set is empty, \(\delta^2\) alone suffices.
\end{proof}

\runinheading{Exact completion for a strictly increasing remainder profile.} Now fix \(w\in E\) and suppose the second remainder moments agree. If \(F(y)=y-K(y)\) is strictly increasing then for the given embedding

\JSdisplay{\begin{gathered}[c]
\exists x\in E:\quad x^*x=S,\quad xx^*=T\\
\Longleftrightarrow\\
\exists v\in E:\quad v^*v=b,\quad vv^*=a .
\end{gathered}}
since \(S=F(b)\) and \(T=F(a)\). By the continuous inverse of \(F\) the polar factor of \(x\) also transports \(b\) to \(a\). Multiplication on the right by \(b^{1/2}\) gives an element of \(E\). As in Section~\hyperlink{j180}{7.2} approximate it by \(x\) times the quotient \(\sqrt{y/F(y)}\) cut off at zero. Below the cutoff level \(\rho\) the norm error is at most \(\sqrt\rho\). Conversely, the polar factor \(V\) of \(v\) gives the compact module operator \(VF(b)^{1/2}\in E\). The same first factor completes every fixed \(w\) with this profile and equal second remainder moments.

\hypertarget{j292}{}
\topic{A trace test for a monotone initial product}
Again fix one \(w\) as in Section~\hyperlink{j286}{10.1}. Suppose in addition \(w^*w=K(b)\) for a nondecreasing \(L\)-Lipschitz function with \(L>0\), \(K(0)=0\), and \(0\le K(x)\le x\). Put \(C=ww^*\) and assume \(\tau(S)>0\). Then

\JSdisplay{g\ \ge\ \frac{\left\lVert C-K(a)\right\rVert _{2,\tau}^2}{2L\,\tau(S)} .}
In particular \(g=0\) precisely when \(ww^*=K(a)\). At \(\left\lVert S\right\rVert =t\) this equation decides whether the final error at exact initial sum can be arbitrarily small.

\begin{proof}
 Let \(q\) be the left generalized inverse of \(K\) and let \(J(y)=\int_0^y q(r)\,dr\) on \([0,K(R)]\). Integrating the Lipschitz estimate on both sides of \(K(x)\) gives

\JSdisplay{\begin{aligned}[c]
J(y)-J(K(x))-x(y-K(x))\\
\ge\frac{(y-K(x))^2}{2L}.
\end{aligned}}
The same inequality holds on a plateau since for \(r<K(x)\) we always have \(x-q(r)\ge(K(x)-r)/L\) and for \(r>K(x)\) we have the bound \(q(r)-x\ge(r-K(x))/L\). Integrate against the joint spectral measure of left multiplication by \(a\) and right multiplication by \(C\) at the trace vector. The distributions of \(C\) and \(K(a)\) coincide. Hence

\JSdisplay{\begin{aligned}[c]
\tau(T^2)-\tau(S^2)
&=2\tau(aK(a)-aC)\\
&\ge\left\lVert C-K(a)\right\rVert _{2,\tau}^2/L .
\end{aligned}}
On the other hand \(\tau(T)=\tau(S)\). Integrating the difference of the squared quantiles therefore gives \(\tau(T^2)-\tau(S^2)\le2g\,\tau(S)\). Conversely, if \(C=K(a)\), then \(T=a-K(a)\) and \(S=b-K(b)\) have equal distributions and hence \(g=0\).
\end{proof}

For the embeddings of Section~\hyperlink{j32}{4.3} this excludes another case. If \(K\) increases strictly on an interior interval and is positive there, then \(g=0\) would give \(K(a)w=wK(b)\). For a nonzero continuous function \(j\) compactly supported inside the interval we can write \(j(x)\) and \(xj(x)\) as continuous functions of \(K(x)\). Hence \(z=w j(b)\ne0\) and \(az=zb\), so \(hz+zh=0\), contradicting Section~\hyperlink{j32}{4.3}. The error formula for the prescribed embedding \(\iota_0\) is independent of this additional property.

\hypertarget{j306}{}
\topic{Exclusion of all continuous monotone initial profiles for the embeddings of Section~\hyperlink{j32}{4.3}}
\begin{theorem}\leavevmode\label{r306x0}\hypertarget{r306x0}{}\ignorespaces
Let \(h=\iota(H)\) for an embedding from the dense \(G_\delta\) set of Section~\hyperlink{j32}{4.3}. If there exists in \(pMq\) an exact critical pair \(x,w\) with \(w^*w=K(b)\) for a real continuous function \(K\), then there are points \(u<v\) and \(r<s\) in \([0,R]\) with

\JSdisplay{\begin{aligned}[c]
K(v)&<K(u),\\
K(s)-K(r)&>s-r .
\end{aligned}}
If \(K\) is absolutely continuous, both \(K'<0\) and \(K'>1\) hold on sets of positive Lebesgue measure. The statement applies in particular to pairs in \(E\).
\end{theorem}

\runinheading{First step.} Suppose \(K\) is nondecreasing. The product equations give \(0\le K(y)\le y\), \(K(R)=t\), and \(F(R)=t\). Since \(S=x^*x\) and \(T=xx^*\), Section~\hyperlink{j305}{10.6} gives \(ww^*=K(a)\) and \(T=F(a)\).

The nontrivial level sets of \(K\) are pairwise disjoint closed intervals with nonempty interior, at most countably many. Let \(D\) be the complement of their union in \((0,R]\). On \(D\) we can recover \(y\) from \(K(y)\) by the left generalized inverse. The identity \(K(a)w=wK(b)\) also holds for bounded Borel functions of the two operators. Hence \(z=w1_D(b)\) satisfies \(az=zb\) since the levels associated with \(D\) have singleton fibers. If \(D\) had positive Lebesgue measure we would have

\JSdisplay{\left\lVert z\right\rVert _{2,\tau}^2
 =\frac1{2R}\int_D K(y)\,dy>0 .}
By monotonicity the zero level has at most the single point \(0\) outside a zero plateau. But \(az=zb\) means \(hz+zh=0\) in the directed corner, contradicting Section~\hyperlink{j32}{4.3}. Hence the plateau intervals cover almost all of \((0,R]\). This conclusion already holds for prescribed \(w\) with equal second remainder moments without an exact partner \(x\).

In particular each nonconstant absolutely continuous nondecreasing \(K\) must already satisfy \(\tau(T^2)>\tau(S^2)\). Otherwise \(K'=0\) almost everywhere on the plateaus and hence almost everywhere on the entire interval, and absolute continuity would make \(K\) constant.

\runinheading{Second step.} Even plateaus of full total mass exclude an exact completion. Set

\JSdisplay{G_2=\mathbb Z[1/2],\qquad \alpha=\sqrt2-1 .}
By Section~\hyperlink{j32}{4.3} the entire point spectrum of \(L_h+R_h\) on \(L^2(M,\tau)\) lies in \(\alpha+G_2\). Denote the plateaus by \(I_i\) and their values by \(c_i\). Form all spectral projections \(P_i^a,P_i^b\) for \(I_i\) in the respective support corners \(p,q\). They sum strongly there to \(p,q\). From \(F(a)x=xF(b)\) we have for \(x_{ij}=P_i^a xP_j^b\)

\JSdisplay{hx_{ij}+x_{ij}h=(c_i-c_j)x_{ij}.}
Thus a nonzero entry transports only from class \([c_j]\) to class \([c_j]+[\alpha]\) in \(\mathbb R/G_2\). For each class \(\gamma\) put

\JSdisplay{m(\gamma)=\frac1{2R}
 \sum_{[c_i]=\gamma}\int_{I_i} F(y)\,dy .}
The sum of the squared \(2\)-norms of all entries with source class \(\gamma\) is exactly \(m(\gamma)\) by \(x^*x=F(b)\). Their sum with target class \(\gamma+[\alpha]\) equals \(m(\gamma+[\alpha])\) by \(xx^*=F(a)\). The entry equation identifies the summands in both sums. Hence \(m\) is invariant under addition of \([\alpha]\).

This translation has infinite order since \(n(\sqrt2-1)\) is irrational for every positive integer \(n\). A single positive mass would repeat on infinitely many classes, contradicting finite positive total mass \(\tau(S)\) of the countably supported function \(m\). This excludes a nondecreasing profile \(K\). Applying the same argument to \(x\) with initial profile \(F(y)=y-K(y)\) also excludes a nondecreasing \(F\). The two strict inequalities in the theorem follow.

\runinheading{Test for the originally chosen embedding.} Let \(\Lambda_h\) be the point spectrum of \(L_h+R_h\) on \(pL^2(M,\tau)q\). At every embedding an exact critical pair with nondecreasing \(K\) requires finitely many \(\lambda_1,\ldots,\lambda_N\in\Lambda_h\), \(N\ge1\), with

\JSdisplay{\lambda_1+\cdots+\lambda_N=0 .}
For \(0\in\Lambda_h\) it suffices to take \(N=1\) in this necessary condition. Otherwise the first step again gives plateaus of full total mass. Draw a directed edge \(j\to i\) when \(\left\lVert x_{ij}\right\rVert _2^2>0\). At every vertex the product equations give equal total masses to incoming and outgoing edges. For a positive edge \(j\to i\) let \(B\) be the set of vertices reachable from \(i\) in finitely many steps, including \(i\). No edge leaves \(B\). Since the total mass is finite, summing the vertex equations over \(B\) shows that no positive edge enters from outside. Thus \(j\) belongs to \(B\). The edge lies on a finite closed walk along which the eigenvalues \(c_i-c_j\) sum to zero.

\hypertarget{j307}{}
\topic{A positive loss under weak convergence}
Retain the embedding from Section~\hyperlink{j306}{10.6} and a fixed factor \(w\in pMq\) with nondecreasing \(K\) and equal second remainder moments. Let \(\left\lVert w\right\rVert ^2=\left\lVert S\right\rVert =\left\lVert T\right\rVert =t\). Then \(S=F(b)\), \(T=F(a)\), and the plateaus have full total mass. With the weights of Section~\hyperlink{j306}{10.6} define

\JSdisplay{\Delta_K=\tfrac12\sum_\gamma
          \left|m(\gamma)-m(\gamma+[\alpha])\right| .}
It suffices to use the countably many classes on which at least one summand inside the absolute value is positive. We have \(\Delta_K>0\) since a nonzero finite atomic mass cannot be invariant under this translation.

Let \(x_n\in pMq\) satisfy \(x_n^*x_n\to S\) and \(x_nx_n^*\to T\) in norm. Every weak \(L^2\) subsequential limit \(z\) satisfies

\JSdisplay{\left\lVert z\right\rVert _{2,\tau}^2\le\tau(S)-\Delta_K .}
Indeed, the uniform operator-norm bound puts \(z\) in \(pMq\). We have \(Tz=zS\) since \(Tx_n-x_n S\to0\) in norm. Lower semicontinuity of the vector norms for \(x_n\) and \(x_n^*\) gives \(z^*z\le S\) and \(zz^*\le T\), as can be tested on vectors in the dense subset \(M\subset L^2(M,\tau)\). Thus the entries of \(z\) obey the same class condition as in Section~\hyperlink{j306}{10.6}. The mass transported from a class \(\gamma\) is at most

\JSdisplay{\min(m(\gamma),m(\gamma+[\alpha])) .}
and summation proves the assertion. Along each subsequence \(x_{n_j}\rightharpoonup z\), in particular,

\JSdisplay{\begin{aligned}[c]
&\lim_j\left\lVert x_{n_j}-z\right\rVert _{2,\tau}^2\\
&\quad{}=\tau(S)-\left\lVert z\right\rVert _{2,\tau}^2\ge\Delta_K .
\end{aligned}}
\hypertarget{j308}{}
\phantomsection\label{ex308}
\topic{A fixed second factor for a singular profile in the tracial factor}
Let \(C\) be the usual Cantor function on \([0,1]\) and let \(R=2t=1/2\). Write \(v_y=2(y-t)/t\) and choose

\JSdisplay{K(y)=
\begin{cases}
0 & 0\le y\le t,\\
t C(v_y) & t<y<3t/2,\\
t & 3t/2\le y\le2t .
\end{cases}}
For \(3^{-(n+1)}\le v\le3^{-n}\) we obtain \(C(v)\ge2^{-(n+1)}\ge v/2\). Thus \(K(y)\) and \(F(y)=y-K(y)\) both lie in \([0,t]\) and both attain \(t\). Almost every point is on a plateau of \(K\). All plateau values are dyadic since \(t=1/4\).

\runinheading{Realization.} For each trace-preserving embedding under consideration this profile gives one fixed factor \(w\) in the tracial factor \(M\). For each positive plateau value \(c\) the projections onto \(K(b)=c\) and \(K(a)=c\) have equal trace. Choose a partial isometry \(V_c\) in \(M\) from the former to the latter. The series over these pairwise orthogonal initial and final spaces converges strongly and satisfies

\JSdisplay{\begin{gathered}[c]
w=\sum_{c>0}\sqrt c\,V_c,\\
w^*w=K(b),\qquad ww^*=K(a).
\end{gathered}}
Hence the remainders have equal trace moments of every order. The construction of \(w\) uses projection comparison in the finite factor. See Anantharaman and Popa \cite[Corollary~2.4.11]{anantharaman-popa}.

Even the approximating first factors can be chosen in the algebra \(A\). For module unitaries \(J_n:F_b\to F_a\) with \(J_n b J_n^*\to a\) set

\JSdisplay{\begin{aligned}[c]
x_n&=J_n F(b)^{1/2}\in E,\\
x_n^*x_n&=F(b),\qquad
x_nx_n^*\longrightarrow F(a).
\end{aligned}}
For each embedding from Section~\hyperlink{j32}{4.3} all plateau values lie in the single class \([0]\), whereas \([\alpha]\ne[0]\). By Section~\hyperlink{j307}{10.6} we thus have \(\Delta_K=\tau(S)\), and each such approximating sequence converges weakly to zero in \(L^2\). In particular, even in \(pMq\) there is no exact first factor for this fixed \(w\). By \(\int_0^1 C(v)\,dv=1/2\) from symmetry of the Cantor function the numerical values are

\JSdisplay{\begin{aligned}[c]
\tau(w^*w)&=3/64,\\
\left\lVert x_n\right\rVert _{2,\tau}^2=\tau(S)&=5/64,\\
\lim_n\lim_m\left\lVert x_n-x_m\right\rVert _{2,\tau}^2&=5/32 .
\end{aligned}}
\hypertarget{j309}{}
\topic{A fixed initial product for the original element}
Fix once again precisely \(h=\iota_0(H)\) and put

\JSdisplay{\begin{aligned}[c]
K(y)&=\min(2y/3,t),\\
F(y)&=y-K(y),\qquad S=F(b).
\end{aligned}}
Consider all \(w\in E\) with \(w^*w=K(b)\), \(T_w=a-ww^*\ge0\), and \(\left\lVert T_w\right\rVert =t\). Each has squared norm \(t\). Require the initial product of the first factor to be precisely \(S\), also of norm \(t\). Then for the originally fixed embedding,

\JSdisplay{\inf_w\ \inf_{x\in E,\ x^*x=S}
       \left\lVert T_w-xx^*\right\rVert =0 .}
\runinheading{A sequence with fixed initial product.} Using Section~\hyperlink{j290}{10.3} with unfolded target coordinate choose module unitaries \(J_n:F_b\to F_a\) and put \(p_n=J_n bJ_n^*\). With \(c=3R/4\), \(c'=7R/8\), and \(D_n\downarrow1\) we obtain

\JSdisplay{\begin{gathered}[c]
p_n\to a,\qquad p_n\le D_n a,\\
1_{(c',R]}(a)\le1_{(c,R]}(p_n).
\end{gathered}}
Here choose \(D_n c<c'\). Put \(w_n=J_n K(b)^{1/2}\) and \(x_n=J_n F(b)^{1/2}\). For large \(n\) the remainder \(T_n=a-K(p_n)\) is positive since \(K(p_n)\le(2/3)D_n a\). On the upper cut \(P=1_{(c',R]}(a)\) the operator \(T_nP=(a-t)P\) has norm \(t\). On the complement the remainder converges to the compression of \(F(a)\) of norm at most \(F(c')=3R/8<t\). Thus \(T_n\) has norm exactly \(t\). The final error of this pair is precisely \(\left\lVert a-p_n\right\rVert \to0\).

\runinheading{Attainment of the infimum.} For these fixed initial products an exact critical pair exists if and only if there is a single factor \(v\in E\) with \(v^*v=b\) and \(vv^*=a\). Indeed, by Section~\hyperlink{j305}{10.6} the second remainder moments first force \(ww^*=K(a)\). An exact first factor thus has products \(F(b),F(a)\). The function \(F\) is strictly increasing with slopes \(1/3\) and \(1\). As in Section~\hyperlink{j180}{7.2} the polar factor \(V\) of \(x\) therefore identifies \(b\) with \(a\). Explicitly, in \(E\),

\JSdisplay{\begin{gathered}[c]
v=x\,q(b),\\
q(y)=\sqrt{y/F(y)}\quad(y>0).
\end{gathered}}
and the function extends continuously at zero with value \(q(0)=\sqrt3\). Hence \(v=V b^{1/2}\) and has the asserted products. Conversely the polar factor \(V\) of such an \(v\) gives the exact pair \(V F(b)^{1/2}\) and \(V K(b)^{1/2}\). Both belong to \(E\) since the quotients \(F(y)/y\) and \(K(y)/y\) extend continuously at zero.

For the embeddings from Section~\hyperlink{j32}{4.3} even each individual admissible \(w\) with this initial product has a strict discrepancy in the second remainder moment and hence a positive infimum of the final error over the first factor. Only by varying \(w\) can this value tend to zero.

\clearpage\section{Upper spectral sums and spectral transport}\label{th11}
Upper spectral sums detect simultaneous transport on both sides of a decomposition. For the same fixed embedded $h$ the final estimate distinguishes general critical pairs in the tracial factor from pairs with commuting products.

\subsection{A variational formula and transport on a closed set of ranks}
\hypertarget{j310}{}
\topic{Upper spectral sums of freely chosen factors}
Let \(A=\mathcal Z\) and \(h=\iota_0(H)\) be as in Section~\hyperlink{j12}{3.4}, and let \(a=h_+\), \(b=h_-\), and \(R=1/2\). In the tracial factor \(M=\pi_\tau(A)''\) let \(p=s(a)\) and \(q=s(b)\) be the supports. On each corner denote the normalized trace by \(\sigma=2\tau\). The distributions of \(a\) in \(pMp\) and of \(b\) in \(qMq\) are uniform on \([0,R]\). Put \(E=\overline{aAb}\).

For a positive operator \(B\) in one of the corners let \(\lambda_B(v)\) be its decreasing quantile, \(0<v<1\). Its upper spectral sum at trace share \(s\) is

\JSdisplay{\begin{aligned}[c]
\Phi_B(s)&=\int_0^s\lambda_B(v)\,dv,\\
\Phi_b(s)=\Phi_a(s)&=R(s-s^2/2).
\end{aligned}}
Consider any finite family \(z_1,\ldots,z_m\in pMq\) with

\JSdisplay{\begin{gathered}[c]
B_j=z_j^*z_j,\quad C_j=z_jz_j^*,\\
\sum_j B_j=b,\qquad \sum_j C_j=a .
\end{gathered}}
For \(0\le s\le1\) define

\JSdisplay{\begin{aligned}[c]
D(s)&=\sum_j\Phi_{B_j}(s)-\Phi_b(s),\\
u_s&=R(1-s),\\
Q_s&=1_{(u_s,R]}(b),\quad P_s=1_{(u_s,R]}(a).
\end{aligned}}
Form each spectral projection in its respective corner. Both \(Q_s\) and \(P_s\) have trace \(\sigma=s\). Each summand has the same distribution on both sides, including at zero, since \(p,q\) have equal trace. Hence \(D\) is continuous, \(D(0)=D(1)=0\), and

\JSdisplay{\begin{aligned}[c]
D(s)&=\sum_j\left(\Phi_{B_j}(s)-\sigma(Q_s B_j)\right)\\
&=\sum_j\left(\Phi_{C_j}(s)-\sigma(P_s C_j)\right)\ge0 .
\end{aligned}}
\runinheading{Equality at a cut.} For a projection \(e\) of trace \(s\) and \(\lambda=\lambda_B(s)\) we have \(\Phi_B(s)=\sigma((B-\lambda)_+)+s\lambda\). Write \(1\) for the unit of the corner. Then

\JSdisplay{\begin{gathered}[c]
\begin{aligned}[c]
&\Phi_B(s)-\sigma(eB)\\
&\quad{}={}\sigma\left((1-e)(B-\lambda)_+\right)
\end{aligned}\\
+\sigma\left(e(\lambda-B)_+\right).
\end{gathered}}
Both numbers are nonnegative. By faithfulness of the trace equality holds precisely when

\JSdisplay{1_{(\lambda,\infty)}(B)\le e
\le 1_{[\lambda,\infty)}(B)}
In a diffuse finite corner one can always choose the required subprojection at level \(\lambda\). This also gives the variational formula \(\Phi_B(s)=\max_{\sigma(e)=s}\sigma(eB)\). See Fack and Kosaki \cite[Lemma~4.1]{fack-kosaki}.

\hypertarget{j311}{}
\topic{Transport on the entire equality set}
Write \(r_b=q-b/R\) and \(r_a=p-a/R\). Both are uniform on \([0,1]\) in their respective corners. For a Borel set \(L\subseteq[0,1]\) put

\JSdisplay{e_b(L)=1_L(r_b),\qquad e_a(L)=1_L(r_a).}
\begin{theorem}\leavevmode\label{r311x2}\hypertarget{r311x2}{}\ignorespaces
For each family from Section~\hyperlink{j310}{11.1} let \(L=\{s:D(s)=0\}\). There is a partial isometry \(U\in pMq\) with

\JSdisplay{\begin{gathered}[c]
U^*U=e_b(L),\qquad UU^*=e_a(L),\\
aU=Ub,\qquad \sigma(U^*U)=\left|L\right|.
\end{gathered}}
where \(\left|L\right|\) denotes Lebesgue measure. In particular equality on a set of positive measure forces a nonzero operator with \(hU+Uh=0\).
\end{theorem}

\begin{proof}
 Let \(z_j=V_j B_j^{1/2}\) be the polar decomposition. At \(s\in L\cap(0,1)\) and an atomless level \(\lambda=\lambda_{B_j}(s)\) the equality cases in Section~\hyperlink{j310}{11.1} give

\JSdisplay{\begin{aligned}[c]
Q_s&=1_{(\lambda,\infty)}(B_j),\\
P_s&=1_{(\lambda,\infty)}(C_j),\\
V_j Q_s V_j^*&=P_s,\qquad Q_s\le V_j^*V_j .
\end{aligned}}
Here \(\lambda>0\). An atomless zero level would have full support and the projection strictly above zero would have trace one.

For each \(j\) its atoms correspond to open rank intervals on which \(\lambda_{B_j}\) is constant, together with at most countably many interval endpoints. Away from the endpoints, the ranks at which \textbf{all} \(m\) factors lie at atomic levels form an open set. All quantiles are constant on each of its countably many components. Thus \(D\) is quadratic there with \(D''=R>0\). Since \(D\ge0\), each component has at most one zero. Up to a null set, \(L\) therefore splits into disjoint Borel sets \(L_j\) on which the level of factor number \(j\) is atomless. Take the first qualifying index.

For \(L_j\) of positive measure put \(H_j(r)=\left|L_j\cap(r,1)\right|\). Integrating the cut equations over \(s\in L_j\) gives

\JSdisplay{\begin{gathered}[c]
H_j(r_b)=\int_{L_j}Q_s\,ds,\\
V_j H_j(r_b)V_j^*=H_j(r_a).
\end{gathered}}
Both integrals lie in the corresponding supports of \(V_j\). For almost every \(r\in L_j\) we have \(H_j(r)>0\) and \(H_j^{-1}(H_j(r))=\{r\}\). Indeed, take the Lebesgue density points of \(L_j\) in \((0,1)\). Every one-sided adjacent interval there has positive \(L_j\) mass. Measurable inverse functional calculus on these values therefore transports \(e_b(L_j)\) to \(e_a(L_j)\) and \(r_b e_b(L_j)\) to \(r_a e_a(L_j)\). One can use the generalized inverse of the monotone function \(H_j\). Null sets have zero spectral projection for \(r_a,r_b\).

The sum \(U=\sum_j V_j e_b(L_j)\) has pairwise orthogonal initial and final projections and satisfies all three operator equations. Since \(h=a-b\), we have \(hU+Uh=aU-Ub\).
\end{proof}

\runinheading{Consequence.} For every embedding from the dense \(G_\delta\) set of Section~\hyperlink{j32}{4.3} and every finite exact family in \(pMq\) we have for almost every \(s\in(0,1)\)

\JSdisplay{\sum_j\Phi_{z_j^*z_j}(s)>R(s-s^2/2).}
This applies in particular to any two factors in \(E\) regardless of their norms or commutativity of their products.

\hypertarget{j312}{}
\topic{Converse for every closed set of ranks in the tracial factor}
Let \(K\subseteq[0,1]\) be closed. For the originally chosen embedding the following conditions are equivalent.

\textup{(1)}\enspace There exists a partial isometry \(U\in pMq\) with \(U^*U=e_b(K)\), \(UU^*=e_a(K)\), and \(aU=Ub\).

\textup{(2)}\enspace There exist \(x,w\in pMq\) satisfying the two exact product sums \(b,a\), with \(\left\lVert x\right\rVert ^2=\left\lVert w\right\rVert ^2=R/2\) and with \(D(s)=0\) for every \(s\in K\).

The reverse implication follows from Section~\hyperlink{j311}{11.1} by restricting to \(e_b(K)\). For the forward direction add the endpoints to the rank set. Their spectral projections vanish. On \(e_b(K)\) use the same operator \(U b^{1/2}e_b(K)/\sqrt2\) for both factors.

\runinheading{The open gaps.} Applying \(s\mapsto R(1-s)\) to the remaining rank intervals gives disjoint intervals \((l,u)\) on the value axis. In each gap we construct both factors so that \textbf{all four} initial and final products satisfy the bounds \(l/2\) and \(u/2\) on the corresponding gap corners.

Up to countably many points divide \((l,u)\) into cells with endpoints \(l<d<e<u\) and width \(\delta=e-d\). The local calculation in Section~\hyperlink{j125}{6.3} transports the positive cell block to the negative one by a partial isometry. Let \(P\) denote the transported positive block and \(W\) the negative block. In their common cell factor there is, for an absolute constant \(C\), an element \(T\) with

\JSdisplay{\begin{gathered}[c]
TT^*-T^*T=P-W,\\
\left\lVert T\right\rVert ^2\le C\delta,\\
d1\le W\le e1 .
\end{gathered}}
Both normalized cell distributions are uniform. For the estimate Section~\hyperlink{j125}{6.3} couples a fine subdivision to the reflected subdivision on the other side. Then \(P-W\) has norm distance less than \(\delta/2048\) from \((d+e)1-2W\). Applying \hyperlink{r96x2}{Lemma~5.1} in the cell and converting to a self-commutator as there gives the bound, with constant independent of the cell.

Subdivide finely enough that \(C\delta<d\) and

\JSdisplay{2\sqrt{C\delta}<
\min\left(\sqrt d-\sqrt l,\sqrt u-\sqrt e\right).}
This can be done by finite subdivisions of compact subintervals accumulating only at \(l,u\). With \(G=(W-T^*T)^{1/2}\) put

\JSdisplay{Y_\pm=(G\pm T)/\sqrt2 .}
Their initial products sum to \(W\) and their final products to \(P\). From \(0\le W-G^2\le\left\lVert T\right\rVert ^2 1\) and operator monotonicity of the square root we get \(\left\lVert G-\sqrt W\right\rVert \le\left\lVert T\right\rVert\). Thus \(\sqrt2\,Y_\pm\) and their adjoints each have distance at most \(2\sqrt{C\delta}\) from \(\sqrt W\). The upper norm bound and the lower bound on each unit vector place the spectra of both types of product in \([l/2,u/2]\).

Transport back on the left to the positive cell block and for each factor sum strongly over all cells and the part over \(K\). Both initial spaces and final spaces are pairwise orthogonal. All products are bounded by \(R/2\). The equality \(\left\lVert b\right\rVert =R\) and the exact initial sum force both squared norms to attain their bounds.

For \(s\in K\) each gap lies entirely on one side of \(u_s\). Above \(u_s\) both products are at least \(u_s/2\), and below it they are at most \(u_s/2\). On \(K\) the products equal exactly half the values. Hence \(Q_s\) maximizes both initial products simultaneously. The cut formula of Section~\hyperlink{j310}{11.1} gives \(D(s)=0\).

\runinheading{Sharpness of the measure statement.} At every embedding we may prescribe equality on any closed null set since \(U=0\) suffices on that set. For the embeddings of Section~\hyperlink{j32}{4.3} these are precisely the closed sets on which equality can be prescribed everywhere. In particular the tracial factor admits an exact critical pair with equality on the entire middle-thirds Cantor set. The constructed pair may have additional equality points.

\hypertarget{j313}{}
\topic{Attainable gaps for exact pairs in the algebra}
Put \(t=R/2=1/4\). For \(\varepsilon>0\) consider the pairs in \(E\) with

\JSdisplay{\begin{gathered}[c]
x^*x+w^*w=b,\qquad xx^*+ww^*=a,\\
\left\lVert w\right\rVert ^2=t,\qquad t\le\left\lVert x\right\rVert ^2<t+\varepsilon .
\end{gathered}}
For the originally chosen embedding the infimum over this set satisfies

\JSdisplay{\inf_{(x,w)}\ \sup_{0<s<1}
\frac{D(s)}{\min(s,1-s)}=0 .}
\begin{proof}
 After normalization to \(R=1\), Section~\hyperlink{j150}{6.5} gives \(G\ge0\) and \(T\) in common module coordinates with \(G^2+T^*T=W\), \(\left\lVert W\right\rVert =1\), \(\left\lVert T\right\rVert \to0\), and exact final sum. Rotate as there with parameter \(v\) so that the first factor has squared norm exactly \(1/2\). Before rescaling the two initial products differ in norm by \(o(1)\) from \(vW\) and \((1-v)W\) respectively, uniformly in \(v\). This follows by multiplication and \(G^2-W=-T^*T\). Hence \(v\to1/2\). Rescaling gives exact pairs with \(\left\lVert w\right\rVert ^2=t\) and

\JSdisplay{\begin{gathered}[c]
\eta=\max\!\left(\left\lVert w^*w-b/2\right\rVert ,\left\lVert x^*x-b/2\right\rVert \right),\\
\eta\longrightarrow0 .
\end{gathered}}
The variational formula in Section~\hyperlink{j310}{11.1} gives \(\Phi_B(s)-\Phi_{b/2}(s)\le s\eta\) for each initial product. Thus \(D(s)\le2s\eta\). The lower spectral sum at trace share \(1-s\) satisfies the same Lipschitz estimate with \((1-s)\eta\) by minimizing over projections of that trace. Since the total traces sum to \(\sigma(b)\) this also gives \(D(s)\le2(1-s)\eta\). Finally the initial sum forces \(\left\lVert x\right\rVert ^2\ge t\), and \(\left\lVert x^*x-b/2\right\rVert \to0\) gives the required upper bound.
\end{proof}

At the embeddings from Section~\hyperlink{j32}{4.3} no pair attains this infimum. For an individual prescribed embedding attainment would at least give, by Section~\hyperlink{j311}{11.1}, a partial isometry \(U\in pMq\) with \(U^*U=q\), \(UU^*=p\), and \(aU=Ub\).

\subsection{Equality at a cut and singular spectral parts}
\hypertarget{j317}{}
\topic{A single equality point as an operator equation}
Let \(h=\iota_0(H)\), \(a=h_+\), \(b=h_-\), \(R=1/2\), and \(E=\overline{a\mathcal Z b}\). Fix \(z_1,\ldots,z_m\in E\) with

\JSdisplay{\begin{aligned}[c]
B_j&=z_j^*z_j,\qquad C_j=z_jz_j^*,\\
\sum_j B_j&=b,\qquad \sum_j C_j=a .
\end{aligned}}
As in Section~\hyperlink{j310}{11.1} the corner trace \(\sigma=2\tau\) has mass one on each support of \(a,b\). The upper spectral sum is \(\Phi_B(s)=\int_0^s\lambda_B(r)\,dr\) with decreasing quantile \(\lambda_B\). Put

\JSdisplay{\begin{gathered}[c]
D(s)=\sum_j\Phi_{B_j}(s)-R(s-s^2/2),\\
\gamma_j(u)=\lambda_{B_j}(1-u/R),\\
S=\{u\in(0,R):D(1-u/R)=0\}.
\end{gathered}}
\begin{theorem}\leavevmode\label{r317x4}\hypertarget{r317x4}{}\ignorespaces
For \(0<u<R\) the equality \(u\in S\) is equivalent to existence of numbers \(c_j\ge0\) with

\JSdisplay{\begin{gathered}[c]
\sum_j c_j=u,\\
\sum_j(B_j-c_j)_+=(b-u)_+ .
\end{gathered}}
These numbers are then unique, \(c_j=\gamma_j(u)\), and the same equation holds for \(C_j,a\). The initial and final sides can be interchanged.
\end{theorem}

\begin{proof}
 Set \(t_j=\left\lVert z_j\right\rVert ^2\). In \(\mathcal Z\) each \(B_j\) has interval spectrum \([0,t_j]\). An interior spectral gap would yield a nontrivial projection by continuous functional calculus. Zero belongs to the spectrum and the lower spectral bound in the support corner of \(b\) is also zero since \(0\le B_j\le b\). The faithful trace gives positive mass to every open interior spectral interval. Thus the quantile has no jumps and extends continuously to the endpoints by \(t_j\) and zero. This includes \(B_j=0\).

Consequently \(D\) is continuously differentiable. At the interior minimum \(s=1-u/R\) we have \(D'(s)=0\), so \(\sum_j\gamma_j(u)=u\). By Section~\hyperlink{j310}{11.1} the projection \(Q=1_{(u,R]}(b)\) maximizes each summand. It reduces \(B_j\) and satisfies

\JSdisplay{(B_j-c_j)_+=Q(B_j-c_j1).}
Summing gives the asserted equation in the faithful tracial representation and hence in \(\mathcal Z\). The same holds on the final side. Conversely, subtraction also gives \(\sum_j(c_j1-B_j)_+=(u1-b)_+\). Thus for each \(j\) the supports of the positive and negative parts of \(B_j-c_j1\) belong to the spectral subspaces \(b>u\) and \(b<u\) respectively. Hence \(Q\) maximizes every \(B_j\). The associated quantile level is unique by continuity of the quantile. By Section~\hyperlink{j310}{11.1} we obtain \(D(s)=0\).
\end{proof}

\runinheading{Quadratic bound.} If \(s_0\in(0,1)\) is a zero, then for every \(r\in[0,1]\),

\JSdisplay{0\le D(r)\le \frac R2(r-s_0)^2 .}
since the concave function \(\sum_j\Phi_{B_j}\) lies below its tangent at \(s_0\). Its value and derivative there agree with those of \(\Phi_b\). The same estimate holds at \(s_0=1\) since all lower quantile bounds vanish. At \(s_0=0\) it holds for critical families, that is, for \(\sum_j t_j=R\). Here the right derivative is \(D'(0)=\sum_j t_j-R\).

\hypertarget{j318}{}
\topic{Norm-optimal factors for truncated sign parts}
For \(u\in S\) put \(c_j=\gamma_j(u)\) and \(g_u(y)=\min(y,u)\). Write \(z_j=V_j B_j^{1/2}\) in the bidual. The elements

\JSdisplay{\begin{aligned}[c]
v_j&=V_j\min(B_j,c_j)^{1/2},\\
w_j&=V_j(B_j-c_j)_+^{1/2}
\end{aligned}}
already belong to \(E\). For the two functions \(f(y)=\min(y,c_j)\) and \(f(y)=(y-c_j)_+\) this follows since \(v_j\) and \(w_j\) respectively have the form \(z_j d(B_j)\) with \(d(y)=\sqrt{f(y)/y}\). The quotient has a continuous limit at zero, even for \(c_j=0\).

Section~\hyperlink{j317}{11.2} and subtraction give

\JSdisplay{\begin{aligned}[c]
\sum_j v_j^*v_j&=g_u(b),\\
\sum_j v_jv_j^*&=g_u(a),\\
\sum_j w_j^*w_j&=(b-u)_+,\\
\sum_j w_jw_j^*&=(a-u)_+ .
\end{aligned}}
For every exact initial family the first decomposition is already norm-optimal since \(\left\lVert v_j\right\rVert ^2=c_j\) and \(\sum_j c_j=u=\left\lVert g_u(b)\right\rVert\). If the initial family is critical, the second is optimal as well, with \(\left\lVert w_j\right\rVert ^2=t_j-c_j\) and sum of squared norms \(R-u\).

For two equality points \(l<u\) the same calculation gives a norm-optimal decomposition of the intervening part. Define

\JSdisplay{\begin{aligned}[c]
g(y)&=\min\left((y-l)_+,u-l\right),\\
d_j&=\gamma_j(u)-\gamma_j(l),\\
f_j(y)&=\min\left((y-\gamma_j(l))_+,d_j\right),\\
y_j&=V_j f_j(B_j)^{1/2}\in E .
\end{aligned}}
Then

\JSdisplay{\begin{gathered}[c]
\sum_j y_j^*y_j=g(b),\quad
\sum_j y_jy_j^*=g(a),\\
\left\lVert y_j\right\rVert ^2=d_j,\qquad\sum_j d_j=u-l .
\end{gathered}}
by subtracting the two positive cut equations. Monotonicity of the quantiles gives \(0\le d_j\le u-l\).

\hypertarget{j319}{}
\topic{Transport of singular spectral parts}
\begin{theorem}\leavevmode\label{r319x0}\hypertarget{r319x0}{}\ignorespaces
For every exact finite family from Section~\hyperlink{j317}{11.2} there exist a countable set \(N\subset S\) and a partial isometry \(V\in\mathcal Z^{**}\). For every Borel set \(L\subseteq S\setminus N\),

\JSdisplay{\begin{gathered}[c]
V1_L(b)V^*=1_L(a),\\
aV1_L(b)=Vb1_L(b),\\
V^*V=1_{S\setminus N}(b),\quad
VV^*=1_{S\setminus N}(a).
\end{gathered}}
The assertions are proved in the universal representation and hold under the normal extension of each nondegenerate representation. The same exceptional set works for all representations.
\end{theorem}

\runinheading{Cuts in every representation.} For \(u\in S\) and \(c=\gamma_j(u)\), Section~\hyperlink{j317}{11.2} gives in the unital algebra the two order relations

\JSdisplay{\begin{aligned}[c]
(B_j-c1)_+&\le(b-u1)_+,\\
(c1-B_j)_+&\le(u1-b)_+ .
\end{aligned}}
and similarly for \(C_j,a\). In every representation the first term is supported on \(b>u\) and the second on \(b<u\). In particular the cuts \(b>u\), \(b=u\), and \(b<u\) reduce \(B_j\). On the eigenspace \(b=u\) we have \(B_j=c1\).

\runinheading{Choosing the subsets.} Remove from \(S\) the endpoints of the open gaps of the relatively closed set \(S\) in \((0,R)\). Also remove all endpoints in \(S\) of nontrivial plateau intervals of the finitely many monotone functions \(\gamma_j\). This gives a countable exceptional set \(N\). Every remaining point \(u\) is approximated from both sides by points of \(S\). For at least one \(j\) we have

\JSdisplay{\gamma_j^{-1}\left(\{\gamma_j(u)\}\right)=\{u\},
\qquad \gamma_j(u)>0 .}
since otherwise all \(\gamma_j\) would be constant near \(u\), contradicting \(\sum_j\gamma_j(v)=v\) at neighboring equality points \(v\). A singleton interior level cannot have value zero since \(\gamma_j(0)=0\). Partition \(S\setminus N\) into disjoint Borel sets \(S_j\) by choosing the first suitable index.

\runinheading{Compact sets.} For every compact subset \(K\subseteq S_j\) we have in the universal representation

\JSdisplay{\begin{aligned}[c]
1_K(b)&=1_{\gamma_j(K)}(B_j),\\
1_K(a)&=1_{\gamma_j(K)}(C_j).
\end{aligned}}
Fix \(u\in K\). Choose \(v<u<w\) in \(S\) arbitrarily close to \(u\). We have \(\gamma_j(v)<\gamma_j(u)<\gamma_j(w)\). The two order relations give

\JSdisplay{\begin{aligned}[c]
1_{(v,w)}(b)
&\le 1_{[\gamma_j(v),\gamma_j(w)]}(B_j),\\
1_{(\gamma_j(v),\gamma_j(w))}(B_j)
&\le 1_{(v,w)}(b).
\end{aligned}}
For the first inclusion the two spectral cuts of \(b\) reduce \(B_j\) and constrain the intermediate part to the indicated values. For the second use the supports of the strict positive and negative parts. For arbitrarily small \(\delta>0\) all intervals can be kept inside the \(\delta\) neighborhoods of \(u\) and \(\gamma_j(u)\) respectively. Finite covers of \(K\) and \(\gamma_j(K)\) give both inclusions as \(\delta\downarrow0\).

Hence the polar factor \(V_j\) of \(z_j\) transports \(1_K(b)\) to \(1_K(a)\) since \(\gamma_j(K)\subset(0,t_j]\). For any Borel set \(L\subseteq S_j\), the projection \(1_L(b)\) is the supremum of the projections of compact subsets of \(L\) by inner regularity of all scalar vector spectral measures. The same holds for \(a\). Thus \(V_j\) also transports \(1_L(b)\) to \(1_L(a)\). Applying this to all Borel subsets of \(L\) gives transport of the operator \(b1_L(b)\). Now

\JSdisplay{V=\sum_j V_j1_{S_j}(b)}
has pairwise orthogonal initial and final projections and gives the conclusion.

\hypertarget{j320}{}
\topic{A local single factor in the algebra}
Let \(I\subseteq S\) be an open interval. Every nonempty open subinterval of \(I\) contains a smaller open subinterval \(J\) and admits a fixed index \(j\) such that for every \(g\in C_c(J)_+\) there is an element \(v_g\in E\) with

\JSdisplay{\begin{gathered}[c]
v_g^*v_g=g(b),\qquad v_gv_g^*=g(a),\\
av_g=v_g b .
\end{gathered}}
Such intervals \(J\) cover a dense open subset of \(I\).

\begin{proof}
 For each \(j\) let \(O_j\) be the open set where \(\gamma_j\) is locally constant. Outside the finitely many nowhere dense boundaries \(\partial O_j\), each point has an open interval on which each \(\gamma_j\) is either constant or strictly increasing. A monotone function constant on no subinterval is strictly increasing. On \(I\) we have \(\sum_j\gamma_j(y)=y\). Thus at least one \(\gamma_j\) increases strictly on the chosen interval.

At every interior point of the interval this \(\gamma_j\) has a singleton level both there and on \([0,R]\). Thus the compact-set argument from Section~\hyperlink{j319}{11.2} applies on \(J\) with this index, even where another index has a plateau endpoint. Spectral calculus gives on \(J\) both \(B_j=\gamma_j(b)\) after compression and transport of \(b\) by \(V_j\). Hence

\JSdisplay{v_g=z_j\sqrt{(g/\gamma_j)(b)}=V_j g(b)^{1/2}.}
The quotient extends continuously by zero because \(g\) has compact support in \(J\) and \(\gamma_j\) is positive there. The first formula gives \(v_g\in E\) and the second both products.
\end{proof}

\hypertarget{j321}{}
\topic{Accumulation at the spectral endpoint forces equal eigenspaces}
\begin{theorem}\leavevmode\label{r321x0}\hypertarget{r321x0}{}\ignorespaces
If there are \(u_n\in S\) with \(u_n\uparrow R\), then \(\sum_j t_j=R\). For at least one \(j\) with \(t_j>0\), in every nondegenerate representation \(\pi\) the restriction of \(\pi(z_j)/\sqrt{t_j}\) is a unitary between the two eigenspaces

\JSdisplay{\begin{aligned}[c]
&\ker\left(\pi(h)+R1\right)\\
&\quad{}\longrightarrow\
\ker\left(\pi(h)-R1\right).
\end{aligned}}
\end{theorem}

\begin{proof}
 Section~\hyperlink{j317}{11.2} gives \(\sum_j\gamma_j(u_n)=u_n\). Taking the limit and using \(\gamma_j(R)=t_j\) gives equality in the norm bound. There is a fixed index \(j\) with \(\gamma_j(u_n)<t_j\) for each \(n\). Otherwise all finitely many \(\gamma_j(u_n)\) would eventually reach their final values and their sum would be \(R\).

Suppress \(\pi\) in the formulas. For \(b\xi=R\xi\) the relation \(\sum_i(t_i1-B_i)=R1-b\) gives \(B_i\xi=t_i\xi\) for every \(i\). In particular \(\left\lVert z_j\xi\right\rVert =\sqrt{t_j}\left\lVert \xi\right\rVert\) and \(C_j z_j\xi=t_j z_j\xi\). For every \(n\) we obtain

\JSdisplay{\begin{gathered}[c]
(C_j-\gamma_j(u_n)1)_+
\le(a-u_n1)_+,\\
z_j\xi\in 1_{(u_n,R]}(a)\mathcal H .
\end{gathered}}
The intersection of these spectral subspaces is the eigenspace \(a=R\). The calculation with \(z_j^*\) gives the reverse inclusion and the inverse normalized map on the eigenspaces.

If the fixed embedding has a representation in which these eigenspaces have different dimensions, every finite exact family in \(E\) has its own \(\delta>0\) with

\JSdisplay{D(s)>0\qquad(0<s<\delta).\qedhere}
\end{proof}

In particular this holds for the reparametrizations in Section~\hyperlink{j87}{3.6}. In the tracial factor of the same element a single critical pair can attain equality at every rank \(s=2^{-n}\) by Section~\hyperlink{j312}{11.1}.

\subsection{A lower error bound and variation of a profile}
\hypertarget{j314}{}
\topic{A lower error bound for the fixed factor}
Let \(K,F\) be continuous on \([0,R]\) with \(0\le K,F\le t\) and \(K(y)+F(y)=y\). For \(0<u<R\) let

\JSdisplay{\begin{aligned}[c]
s&=1-u/R,\qquad P=P_s,\\
C&=ww^*,\qquad w^*w=K(b),\\
L_w(u)&=\Phi_{K(b)}(s)-\sigma(PC).
\end{aligned}}
At fixed \(w\in pMq\) the number \(L_w(u)\ge0\) is determined independently of the first factor.

Consider the set \(J\) of points \(u\) for which at each \(y\ne u\) both secant slopes are positive,

\JSdisplay{\begin{aligned}[c]
\frac{K(y)-K(u)}{y-u}&>0,\\
\frac{F(y)-F(u)}{y-u}&>0 .
\end{aligned}}
This set is Borel since a violation with \(\left|y-u\right|\ge1/n\) for each \(n\) can be tested on a compact set. For \(u\in J\) the two upper level sets are exactly \((u,R]\). Hence \(Q_s\) maximizes both initial products and both thresholds have atomless levels.

For every \(x\in pMq\) with \(x^*x=F(b)\) write \(H=a-ww^*-xx^*\). For \(u\in J\) the final error satisfies

\JSdisplay{\begin{aligned}[c]
0\le L_w(u)&\le \sigma(PH),\\
\left\lVert H\right\rVert &\ge \frac{L_w(u)}{\min(s,1-s)} .
\end{aligned}}
Indeed, \(\sigma(PH)\) is the sum of \(L_w(u)\) and the nonnegative expression \(\Phi_{F(b)}(s)-\sigma(Pxx^*)\). The trace of \(H\) vanishes. The estimates at \(P\) and \(p-P\) thus give the smaller of the two weights in the denominator.

\runinheading{Local consequence in the algebra.} If \(L_w(u)=0\) on a measurable subset \(B\subseteq J\), then on the whole corresponding range of values \(B\) the polar factor \(V\) of \(w\) transports \(b\) to \(a\) in \(M\). Indeed, \(Q_s=1_{(K(u),\infty)}(K(b))\) and, by Section~\hyperlink{j310}{11.1}, \(P_s=1_{(K(u),\infty)}(C)\). Thus \(V\) transports the cuts. Integrating over the ranks corresponding to \(B\) as in Section~\hyperlink{j311}{11.1} gives

\JSdisplay{\begin{gathered}[c]
V1_B(b)V^*=1_B(a),\\
aV1_B(b)=Vb1_B(b).
\end{gathered}}
If \(w\in E\) and \(J\) contains an open interval \(I\), an infimum of zero for the final error thus gives the equations on all of \(I\). For each \(g\in C_c(I)_+\) there is even a single element \(v_g\in E\) with

\JSdisplay{\begin{aligned}[c]
v_g&=w\,\sqrt{(g/K)(b)},\\
v_g^*v_g&=g(b),\qquad v_gv_g^*=g(a),\\
av_g&=v_g b .
\end{aligned}}
On \(I\) we have \(K>0\). The quotient extends continuously by zero off the compact support. The transport equations in the faithful tracial representation give the identities in \(A\).

For the embeddings of Section~\hyperlink{j32}{4.3} this implies, for \textbf{every} fixed \(w\) with this initial product, \(L_w(u)>0\) for almost every \(u\in J\). If the zero set of \(L_w\) in \(J\) had positive Lebesgue measure, we would obtain a nonzero bounded vector with \(hz+zh=0\).

\hypertarget{j316}{}
\topic{Necessary total variation of an initial profile}
Let \(K\) be as in Section~\hyperlink{j314}{11.3} and of bounded variation. For the embeddings of Section~\hyperlink{j32}{4.3} the existence of even one \(w\in pMq\) with \(w^*w=K(b)\) and

\JSdisplay{\inf_{\substack{x\in pMq\\x^*x=F(b)}}
\left\lVert a-ww^*-xx^*\right\rVert =0}
already gives the necessary bound

\JSdisplay{\operatorname{Var}_{[0,R]}(K-\tfrac12\mathrm{id})
\ge R/4=1/8 .}
In particular this holds for an exact critical pair with continuous initial profile of bounded variation. If \(K\) is absolutely continuous the left-hand side is \(\int_0^R \left|K'(y)-1/2\right|\,dy\).

\begin{proof}
 Let \(d(y)=2K(y)-y\) be extended constantly off \([0,R]\). Its variation measure \(\nu\) has no atoms by continuity. Write \(V=\nu(\mathbb R)\). For \(0<c<1\) the set of points \(y\) from which a right-adjacent interval \((y,z]\) satisfies \(\nu((y,z])>c(z-y)\) has length at most \(V/c\).

Indeed, for \(A(y)=\nu((-\infty,y])-cy\) it is the open set \(A(y)<\sup_{z\ge y}A(z)\). On each component the rightward supremum is constant. The maximum is reached to the right of each interior point, and such a maximizer lies outside the open set. Thus at both endpoints \(l,r\) we have \(A(l)=A(r)\) and hence \(c(r-l)=\nu((l,r])\). All components are bounded since \(\nu\) has compact support. Summing gives the bound. Reflection gives the bound also for left-adjacent intervals.

If \(V<R/2\), choose \(2V/R<c<1\). Outside the two open sets a subset of \((0,R)\) of length at least \(R-2V/c>0\) remains. From each of its points \(y\) we have for all \(z\in[0,R]\)

\JSdisplay{\left|d(z)-d(y)\right|\le c\,\left|z-y\right| .}
By \(c<1\) the set \(J\) of strict cuts in Section~\hyperlink{j314}{11.3} has positive measure. A fixed factor with error infimum zero forces \(L_w=0\) there, contradicting Section~\hyperlink{j314}{11.3}. Hence \(V\ge R/2\) as asserted.
\end{proof}

\subsection{A quartic profile, Cantor measure, and separated spectral parts}
\hypertarget{j315}{}
\phantomsection\label{ex315}
\topic{A quartic polynomial with two interior extrema}
Consider the critical equal split $t=R/2$. The following calculation determines the exact range of common cuts.

Write \(v=y/R\in[0,1]\). For the original \(h\) choose the two initial profiles

\JSdisplay{\begin{aligned}[c]
k(v)&=v/2-\tfrac{27}{8}v^2(1-v)^2,\\
f(v)&=v-k(v),\\
K(y)&=Rk(y/R),\\
F(y)&=Rf(y/R).
\end{aligned}}
We have \(0\le k,f\le1/2\). For \(k\ge0\) use \(\max v(1-v)^2=4/27\), and \(f(v)=1/2-k(1-v)\). Moreover \(k(1/3)=0\) and \(f(2/3)=1/2\). Since \(k(1/6)>0\) and \(f(5/6)<1/2\), both functions decrease on a subinterval.

\begin{center}\begin{minipage}{.85\linewidth}\centering\setlength{\unitlength}{\dimexpr\linewidth/279\relax}
\begin{picture}(279,105)
{\color{black!15}\put(27,17.00){\line(1,0){236}}}\put(23,17.00){\makebox(0,0)[r]{\scriptsize $0$}}
{\color{black!15}\put(27,56.00){\line(1,0){236}}}\put(23,56.00){\makebox(0,0)[r]{\scriptsize $1/4$}}
{\color{black!15}\put(27,95.00){\line(1,0){236}}}\put(23,95.00){\makebox(0,0)[r]{\scriptsize $1/2$}}
\put(27.00,15){\line(0,1){3}}\put(27.00,8){\makebox(0,0){\scriptsize $0$}}
\put(105.67,15){\line(0,1){3}}\put(105.67,8){\makebox(0,0){\scriptsize $1/3$}}
\put(184.33,15){\line(0,1){3}}\put(184.33,8){\makebox(0,0){\scriptsize $2/3$}}
\put(263.00,15){\line(0,1){3}}\put(263.00,8){\makebox(0,0){\scriptsize $1$}}
\put(27,17){\line(1,0){236}}\put(27,17){\line(0,1){78}}
\put(275,16){\makebox(0,0){\small $v$}}
{\color{blueplot}\linethickness{1pt}
\qbezier(27.00,17.00)(27.59,17.19)(28.18,17.38)
\qbezier(28.18,17.38)(28.77,17.55)(29.36,17.73)
\qbezier(29.36,17.73)(29.95,17.89)(30.54,18.06)
\qbezier(30.54,18.06)(31.13,18.21)(31.72,18.36)
\qbezier(31.72,18.36)(32.31,18.50)(32.90,18.64)
\qbezier(32.90,18.64)(33.49,18.77)(34.08,18.89)
\qbezier(34.08,18.89)(34.67,19.01)(35.26,19.13)
\qbezier(35.26,19.13)(35.85,19.24)(36.44,19.34)
\qbezier(36.44,19.34)(37.03,19.44)(37.62,19.54)
\qbezier(37.62,19.54)(38.21,19.62)(38.80,19.71)
\qbezier(38.80,19.71)(39.39,19.79)(39.98,19.87)
\qbezier(39.98,19.87)(40.57,19.94)(41.16,20.01)
\qbezier(41.16,20.01)(41.75,20.07)(42.34,20.13)
\qbezier(42.34,20.13)(42.93,20.18)(43.52,20.23)
\qbezier(43.52,20.23)(44.11,20.27)(44.70,20.32)
\qbezier(44.70,20.32)(45.29,20.35)(45.88,20.39)
\qbezier(45.88,20.39)(46.47,20.42)(47.06,20.45)
\qbezier(47.06,20.45)(47.65,20.47)(48.24,20.49)
\qbezier(48.24,20.49)(48.83,20.50)(49.42,20.52)
\qbezier(49.42,20.52)(50.01,20.53)(50.60,20.54)
\qbezier(50.60,20.54)(51.19,20.54)(51.78,20.54)
\qbezier(51.78,20.54)(52.37,20.54)(52.96,20.53)
\qbezier(52.96,20.53)(53.55,20.53)(54.14,20.52)
\qbezier(54.14,20.52)(54.73,20.50)(55.32,20.49)
\qbezier(55.32,20.49)(55.91,20.47)(56.50,20.45)
\qbezier(56.50,20.45)(57.09,20.43)(57.68,20.41)
\qbezier(57.68,20.41)(58.27,20.38)(58.86,20.35)
\qbezier(58.86,20.35)(59.45,20.32)(60.04,20.29)
\qbezier(60.04,20.29)(60.63,20.25)(61.22,20.22)
\qbezier(61.22,20.22)(61.81,20.18)(62.40,20.14)
\qbezier(62.40,20.14)(62.99,20.10)(63.58,20.06)
\qbezier(63.58,20.06)(64.17,20.01)(64.76,19.97)
\qbezier(64.76,19.97)(65.35,19.92)(65.94,19.88)
\qbezier(65.94,19.88)(66.53,19.83)(67.12,19.78)
\qbezier(67.12,19.78)(67.71,19.73)(68.30,19.68)
\qbezier(68.30,19.68)(68.89,19.62)(69.48,19.57)
\qbezier(69.48,19.57)(70.07,19.52)(70.66,19.46)
\qbezier(70.66,19.46)(71.25,19.41)(71.84,19.35)
\qbezier(71.84,19.35)(72.43,19.29)(73.02,19.24)
\qbezier(73.02,19.24)(73.61,19.18)(74.20,19.12)
\qbezier(74.20,19.12)(74.79,19.06)(75.38,19.01)
\qbezier(75.38,19.01)(75.97,18.95)(76.56,18.89)
\qbezier(76.56,18.89)(77.15,18.83)(77.74,18.77)
\qbezier(77.74,18.77)(78.33,18.71)(78.92,18.66)
\qbezier(78.92,18.66)(79.51,18.60)(80.10,18.54)
\qbezier(80.10,18.54)(80.69,18.48)(81.28,18.43)
\qbezier(81.28,18.43)(81.87,18.37)(82.46,18.31)
\qbezier(82.46,18.31)(83.05,18.26)(83.64,18.20)
\qbezier(83.64,18.20)(84.23,18.15)(84.82,18.10)
\qbezier(84.82,18.10)(85.41,18.04)(86.00,17.99)
\qbezier(86.00,17.99)(86.59,17.94)(87.18,17.89)
\qbezier(87.18,17.89)(87.77,17.84)(88.36,17.79)
\qbezier(88.36,17.79)(88.95,17.74)(89.54,17.70)
\qbezier(89.54,17.70)(90.13,17.65)(90.72,17.61)
\qbezier(90.72,17.61)(91.31,17.56)(91.90,17.52)
\qbezier(91.90,17.52)(92.49,17.48)(93.08,17.44)
\qbezier(93.08,17.44)(93.67,17.40)(94.26,17.37)
\qbezier(94.26,17.37)(94.85,17.33)(95.44,17.30)
\qbezier(95.44,17.30)(96.03,17.27)(96.62,17.24)
\qbezier(96.62,17.24)(97.21,17.21)(97.80,17.18)
\qbezier(97.80,17.18)(98.39,17.16)(98.98,17.13)
\qbezier(98.98,17.13)(99.57,17.11)(100.16,17.09)
\qbezier(100.16,17.09)(100.75,17.07)(101.34,17.06)
\qbezier(101.34,17.06)(101.93,17.04)(102.52,17.03)
\qbezier(102.52,17.03)(103.11,17.02)(103.70,17.01)
\qbezier(103.70,17.01)(104.29,17.01)(104.88,17.00)
\qbezier(104.88,17.00)(105.47,17.00)(106.06,17.00)
\qbezier(106.06,17.00)(106.65,17.00)(107.24,17.01)
\qbezier(107.24,17.01)(107.83,17.02)(108.42,17.02)
\qbezier(108.42,17.02)(109.01,17.04)(109.60,17.05)
\qbezier(109.60,17.05)(110.19,17.07)(110.78,17.09)
\qbezier(110.78,17.09)(111.37,17.11)(111.96,17.13)
\qbezier(111.96,17.13)(112.55,17.16)(113.14,17.19)
\qbezier(113.14,17.19)(113.73,17.22)(114.32,17.25)
\qbezier(114.32,17.25)(114.91,17.29)(115.50,17.33)
\qbezier(115.50,17.33)(116.09,17.37)(116.68,17.42)
\qbezier(116.68,17.42)(117.27,17.46)(117.86,17.51)
\qbezier(117.86,17.51)(118.45,17.57)(119.04,17.62)
\qbezier(119.04,17.62)(119.63,17.68)(120.22,17.74)
\qbezier(120.22,17.74)(120.81,17.81)(121.40,17.87)
\qbezier(121.40,17.87)(121.99,17.95)(122.58,18.02)
\qbezier(122.58,18.02)(123.17,18.09)(123.76,18.17)
\qbezier(123.76,18.17)(124.35,18.25)(124.94,18.34)
\qbezier(124.94,18.34)(125.53,18.43)(126.12,18.52)
\qbezier(126.12,18.52)(126.71,18.61)(127.30,18.71)
\qbezier(127.30,18.71)(127.89,18.81)(128.48,18.91)
\qbezier(128.48,18.91)(129.07,19.02)(129.66,19.13)
\qbezier(129.66,19.13)(130.25,19.24)(130.84,19.35)
\qbezier(130.84,19.35)(131.43,19.47)(132.02,19.60)
\qbezier(132.02,19.60)(132.61,19.72)(133.20,19.85)
\qbezier(133.20,19.85)(133.79,19.98)(134.38,20.11)
\qbezier(134.38,20.11)(134.97,20.25)(135.56,20.39)
\qbezier(135.56,20.39)(136.15,20.54)(136.74,20.69)
\qbezier(136.74,20.69)(137.33,20.84)(137.92,20.99)
\qbezier(137.92,20.99)(138.51,21.15)(139.10,21.31)
\qbezier(139.10,21.31)(139.69,21.47)(140.28,21.64)
\qbezier(140.28,21.64)(140.87,21.81)(141.46,21.98)
\qbezier(141.46,21.98)(142.05,22.16)(142.64,22.34)
\qbezier(142.64,22.34)(143.23,22.53)(143.82,22.71)
\qbezier(143.82,22.71)(144.41,22.90)(145.00,23.09)
\qbezier(145.00,23.09)(145.59,23.29)(146.18,23.49)
\qbezier(146.18,23.49)(146.77,23.70)(147.36,23.90)
\qbezier(147.36,23.90)(147.95,24.11)(148.54,24.32)
\qbezier(148.54,24.32)(149.13,24.54)(149.72,24.76)
\qbezier(149.72,24.76)(150.31,24.98)(150.90,25.21)
\qbezier(150.90,25.21)(151.49,25.44)(152.08,25.67)
\qbezier(152.08,25.67)(152.67,25.91)(153.26,26.15)
\qbezier(153.26,26.15)(153.85,26.39)(154.44,26.63)
\qbezier(154.44,26.63)(155.03,26.88)(155.62,27.13)
\qbezier(155.62,27.13)(156.21,27.39)(156.80,27.65)
\qbezier(156.80,27.65)(157.39,27.91)(157.98,28.18)
\qbezier(157.98,28.18)(158.57,28.44)(159.16,28.71)
\qbezier(159.16,28.71)(159.75,28.99)(160.34,29.27)
\qbezier(160.34,29.27)(160.93,29.55)(161.52,29.83)
\qbezier(161.52,29.83)(162.11,30.12)(162.70,30.41)
\qbezier(162.70,30.41)(163.29,30.70)(163.88,31.00)
\qbezier(163.88,31.00)(164.47,31.30)(165.06,31.60)
\qbezier(165.06,31.60)(165.65,31.90)(166.24,32.21)
\qbezier(166.24,32.21)(166.83,32.52)(167.42,32.84)
\qbezier(167.42,32.84)(168.01,33.16)(168.60,33.47)
\qbezier(168.60,33.47)(169.19,33.80)(169.78,34.12)
\qbezier(169.78,34.12)(170.37,34.45)(170.96,34.78)
\qbezier(170.96,34.78)(171.55,35.12)(172.14,35.45)
\qbezier(172.14,35.45)(172.73,35.79)(173.32,36.14)
\qbezier(173.32,36.14)(173.91,36.48)(174.50,36.83)
\qbezier(174.50,36.83)(175.09,37.18)(175.68,37.53)
\qbezier(175.68,37.53)(176.27,37.89)(176.86,38.25)
\qbezier(176.86,38.25)(177.45,38.61)(178.04,38.97)
\qbezier(178.04,38.97)(178.63,39.34)(179.22,39.71)
\qbezier(179.22,39.71)(179.81,40.08)(180.40,40.45)
\qbezier(180.40,40.45)(180.99,40.83)(181.58,41.20)
\qbezier(181.58,41.20)(182.17,41.59)(182.76,41.97)
\qbezier(182.76,41.97)(183.35,42.35)(183.94,42.74)
\qbezier(183.94,42.74)(184.53,43.13)(185.12,43.52)
\qbezier(185.12,43.52)(185.71,43.92)(186.30,44.31)
\qbezier(186.30,44.31)(186.89,44.71)(187.48,45.11)
\qbezier(187.48,45.11)(188.07,45.51)(188.66,45.92)
\qbezier(188.66,45.92)(189.25,46.32)(189.84,46.73)
\qbezier(189.84,46.73)(190.43,47.14)(191.02,47.55)
\qbezier(191.02,47.55)(191.61,47.97)(192.20,48.38)
\qbezier(192.20,48.38)(192.79,48.80)(193.38,49.22)
\qbezier(193.38,49.22)(193.97,49.64)(194.56,50.06)
\qbezier(194.56,50.06)(195.15,50.48)(195.74,50.91)
\qbezier(195.74,50.91)(196.33,51.33)(196.92,51.76)
\qbezier(196.92,51.76)(197.51,52.19)(198.10,52.62)
\qbezier(198.10,52.62)(198.69,53.05)(199.28,53.49)
\qbezier(199.28,53.49)(199.87,53.92)(200.46,54.36)
\qbezier(200.46,54.36)(201.05,54.79)(201.64,55.23)
\qbezier(201.64,55.23)(202.23,55.67)(202.82,56.11)
\qbezier(202.82,56.11)(203.41,56.55)(204.00,56.99)
\qbezier(204.00,56.99)(204.59,57.43)(205.18,57.88)
\qbezier(205.18,57.88)(205.77,58.32)(206.36,58.76)
\qbezier(206.36,58.76)(206.95,59.21)(207.54,59.65)
\qbezier(207.54,59.65)(208.13,60.10)(208.72,60.55)
\qbezier(208.72,60.55)(209.31,60.99)(209.90,61.44)
\qbezier(209.90,61.44)(210.49,61.89)(211.08,62.34)
\qbezier(211.08,62.34)(211.67,62.78)(212.26,63.23)
\qbezier(212.26,63.23)(212.85,63.68)(213.44,64.13)
\qbezier(213.44,64.13)(214.03,64.58)(214.62,65.03)
\qbezier(214.62,65.03)(215.21,65.47)(215.80,65.92)
\qbezier(215.80,65.92)(216.39,66.37)(216.98,66.82)
\qbezier(216.98,66.82)(217.57,67.26)(218.16,67.71)
\qbezier(218.16,67.71)(218.75,68.16)(219.34,68.60)
\qbezier(219.34,68.60)(219.93,69.05)(220.52,69.49)
\qbezier(220.52,69.49)(221.11,69.93)(221.70,70.38)
\qbezier(221.70,70.38)(222.29,70.82)(222.88,71.26)
\qbezier(222.88,71.26)(223.47,71.70)(224.06,72.14)
\qbezier(224.06,72.14)(224.65,72.57)(225.24,73.01)
\qbezier(225.24,73.01)(225.83,73.44)(226.42,73.88)
\qbezier(226.42,73.88)(227.01,74.31)(227.60,74.74)
\qbezier(227.60,74.74)(228.19,75.17)(228.78,75.60)
\qbezier(228.78,75.60)(229.37,76.02)(229.96,76.45)
\qbezier(229.96,76.45)(230.55,76.87)(231.14,77.29)
\qbezier(231.14,77.29)(231.73,77.71)(232.32,78.13)
\qbezier(232.32,78.13)(232.91,78.54)(233.50,78.95)
\qbezier(233.50,78.95)(234.09,79.36)(234.68,79.77)
\qbezier(234.68,79.77)(235.27,80.17)(235.86,80.58)
\qbezier(235.86,80.58)(236.45,80.98)(237.04,81.37)
\qbezier(237.04,81.37)(237.63,81.77)(238.22,82.16)
\qbezier(238.22,82.16)(238.81,82.55)(239.40,82.94)
\qbezier(239.40,82.94)(239.99,83.32)(240.58,83.70)
\qbezier(240.58,83.70)(241.17,84.07)(241.76,84.45)
\qbezier(241.76,84.45)(242.35,84.82)(242.94,85.19)
\qbezier(242.94,85.19)(243.53,85.55)(244.12,85.91)
\qbezier(244.12,85.91)(244.71,86.26)(245.30,86.62)
\qbezier(245.30,86.62)(245.89,86.96)(246.48,87.31)
\qbezier(246.48,87.31)(247.07,87.65)(247.66,87.99)
\qbezier(247.66,87.99)(248.25,88.32)(248.84,88.65)
\qbezier(248.84,88.65)(249.43,88.97)(250.02,89.29)
\qbezier(250.02,89.29)(250.61,89.60)(251.20,89.91)
\qbezier(251.20,89.91)(251.79,90.21)(252.38,90.52)
\qbezier(252.38,90.52)(252.97,90.81)(253.56,91.10)
\qbezier(253.56,91.10)(254.15,91.39)(254.74,91.67)
\qbezier(254.74,91.67)(255.33,91.94)(255.92,92.21)
\qbezier(255.92,92.21)(256.51,92.48)(257.10,92.74)
\qbezier(257.10,92.74)(257.69,92.99)(258.28,93.24)
\qbezier(258.28,93.24)(258.87,93.48)(259.46,93.72)
\qbezier(259.46,93.72)(260.05,93.94)(260.64,94.17)
\qbezier(260.64,94.17)(261.23,94.38)(261.82,94.60)
\qbezier(261.82,94.60)(262.41,94.80)(263.00,95.00)
}
{\color{redplot}\linethickness{1pt}
\qbezier(27.00,17.00)(27.59,17.20)(28.18,17.40)
\qbezier(28.18,17.40)(28.77,17.62)(29.36,17.83)
\qbezier(29.36,17.83)(29.95,18.06)(30.54,18.28)
\qbezier(30.54,18.28)(31.13,18.52)(31.72,18.76)
\qbezier(31.72,18.76)(32.31,19.01)(32.90,19.26)
\qbezier(32.90,19.26)(33.49,19.52)(34.08,19.79)
\qbezier(34.08,19.79)(34.67,20.06)(35.26,20.33)
\qbezier(35.26,20.33)(35.85,20.61)(36.44,20.90)
\qbezier(36.44,20.90)(37.03,21.19)(37.62,21.48)
\qbezier(37.62,21.48)(38.21,21.79)(38.80,22.09)
\qbezier(38.80,22.09)(39.39,22.40)(39.98,22.71)
\qbezier(39.98,22.71)(40.57,23.03)(41.16,23.35)
\qbezier(41.16,23.35)(41.75,23.68)(42.34,24.01)
\qbezier(42.34,24.01)(42.93,24.35)(43.52,24.69)
\qbezier(43.52,24.69)(44.11,25.04)(44.70,25.38)
\qbezier(44.70,25.38)(45.29,25.74)(45.88,26.09)
\qbezier(45.88,26.09)(46.47,26.45)(47.06,26.81)
\qbezier(47.06,26.81)(47.65,27.18)(48.24,27.55)
\qbezier(48.24,27.55)(48.83,27.93)(49.42,28.30)
\qbezier(49.42,28.30)(50.01,28.68)(50.60,29.06)
\qbezier(50.60,29.06)(51.19,29.45)(51.78,29.84)
\qbezier(51.78,29.84)(52.37,30.23)(52.96,30.63)
\qbezier(52.96,30.63)(53.55,31.02)(54.14,31.42)
\qbezier(54.14,31.42)(54.73,31.83)(55.32,32.23)
\qbezier(55.32,32.23)(55.91,32.64)(56.50,33.05)
\qbezier(56.50,33.05)(57.09,33.46)(57.68,33.87)
\qbezier(57.68,33.87)(58.27,34.29)(58.86,34.71)
\qbezier(58.86,34.71)(59.45,35.13)(60.04,35.55)
\qbezier(60.04,35.55)(60.63,35.98)(61.22,36.40)
\qbezier(61.22,36.40)(61.81,36.83)(62.40,37.26)
\qbezier(62.40,37.26)(62.99,37.69)(63.58,38.12)
\qbezier(63.58,38.12)(64.17,38.56)(64.76,38.99)
\qbezier(64.76,38.99)(65.35,39.43)(65.94,39.86)
\qbezier(65.94,39.86)(66.53,40.30)(67.12,40.74)
\qbezier(67.12,40.74)(67.71,41.18)(68.30,41.62)
\qbezier(68.30,41.62)(68.89,42.07)(69.48,42.51)
\qbezier(69.48,42.51)(70.07,42.95)(70.66,43.40)
\qbezier(70.66,43.40)(71.25,43.84)(71.84,44.29)
\qbezier(71.84,44.29)(72.43,44.74)(73.02,45.18)
\qbezier(73.02,45.18)(73.61,45.63)(74.20,46.08)
\qbezier(74.20,46.08)(74.79,46.53)(75.38,46.97)
\qbezier(75.38,46.97)(75.97,47.42)(76.56,47.87)
\qbezier(76.56,47.87)(77.15,48.32)(77.74,48.77)
\qbezier(77.74,48.77)(78.33,49.22)(78.92,49.66)
\qbezier(78.92,49.66)(79.51,50.11)(80.10,50.56)
\qbezier(80.10,50.56)(80.69,51.01)(81.28,51.45)
\qbezier(81.28,51.45)(81.87,51.90)(82.46,52.35)
\qbezier(82.46,52.35)(83.05,52.79)(83.64,53.24)
\qbezier(83.64,53.24)(84.23,53.68)(84.82,54.12)
\qbezier(84.82,54.12)(85.41,54.57)(86.00,55.01)
\qbezier(86.00,55.01)(86.59,55.45)(87.18,55.89)
\qbezier(87.18,55.89)(87.77,56.33)(88.36,56.77)
\qbezier(88.36,56.77)(88.95,57.21)(89.54,57.64)
\qbezier(89.54,57.64)(90.13,58.08)(90.72,58.51)
\qbezier(90.72,58.51)(91.31,58.95)(91.90,59.38)
\qbezier(91.90,59.38)(92.49,59.81)(93.08,60.24)
\qbezier(93.08,60.24)(93.67,60.67)(94.26,61.09)
\qbezier(94.26,61.09)(94.85,61.52)(95.44,61.94)
\qbezier(95.44,61.94)(96.03,62.36)(96.62,62.78)
\qbezier(96.62,62.78)(97.21,63.20)(97.80,63.62)
\qbezier(97.80,63.62)(98.39,64.03)(98.98,64.45)
\qbezier(98.98,64.45)(99.57,64.86)(100.16,65.27)
\qbezier(100.16,65.27)(100.75,65.68)(101.34,66.08)
\qbezier(101.34,66.08)(101.93,66.49)(102.52,66.89)
\qbezier(102.52,66.89)(103.11,67.29)(103.70,67.69)
\qbezier(103.70,67.69)(104.29,68.08)(104.88,68.48)
\qbezier(104.88,68.48)(105.47,68.87)(106.06,69.26)
\qbezier(106.06,69.26)(106.65,69.65)(107.24,70.03)
\qbezier(107.24,70.03)(107.83,70.41)(108.42,70.80)
\qbezier(108.42,70.80)(109.01,71.17)(109.60,71.55)
\qbezier(109.60,71.55)(110.19,71.92)(110.78,72.29)
\qbezier(110.78,72.29)(111.37,72.66)(111.96,73.03)
\qbezier(111.96,73.03)(112.55,73.39)(113.14,73.75)
\qbezier(113.14,73.75)(113.73,74.11)(114.32,74.47)
\qbezier(114.32,74.47)(114.91,74.82)(115.50,75.17)
\qbezier(115.50,75.17)(116.09,75.52)(116.68,75.86)
\qbezier(116.68,75.86)(117.27,76.21)(117.86,76.55)
\qbezier(117.86,76.55)(118.45,76.88)(119.04,77.22)
\qbezier(119.04,77.22)(119.63,77.55)(120.22,77.88)
\qbezier(120.22,77.88)(120.81,78.20)(121.40,78.53)
\qbezier(121.40,78.53)(121.99,78.84)(122.58,79.16)
\qbezier(122.58,79.16)(123.17,79.48)(123.76,79.79)
\qbezier(123.76,79.79)(124.35,80.10)(124.94,80.40)
\qbezier(124.94,80.40)(125.53,80.70)(126.12,81.00)
\qbezier(126.12,81.00)(126.71,81.30)(127.30,81.59)
\qbezier(127.30,81.59)(127.89,81.88)(128.48,82.17)
\qbezier(128.48,82.17)(129.07,82.45)(129.66,82.73)
\qbezier(129.66,82.73)(130.25,83.01)(130.84,83.29)
\qbezier(130.84,83.29)(131.43,83.56)(132.02,83.82)
\qbezier(132.02,83.82)(132.61,84.09)(133.20,84.35)
\qbezier(133.20,84.35)(133.79,84.61)(134.38,84.87)
\qbezier(134.38,84.87)(134.97,85.12)(135.56,85.37)
\qbezier(135.56,85.37)(136.15,85.61)(136.74,85.85)
\qbezier(136.74,85.85)(137.33,86.09)(137.92,86.33)
\qbezier(137.92,86.33)(138.51,86.56)(139.10,86.79)
\qbezier(139.10,86.79)(139.69,87.02)(140.28,87.24)
\qbezier(140.28,87.24)(140.87,87.46)(141.46,87.68)
\qbezier(141.46,87.68)(142.05,87.89)(142.64,88.10)
\qbezier(142.64,88.10)(143.23,88.30)(143.82,88.51)
\qbezier(143.82,88.51)(144.41,88.71)(145.00,88.91)
\qbezier(145.00,88.91)(145.59,89.10)(146.18,89.29)
\qbezier(146.18,89.29)(146.77,89.47)(147.36,89.66)
\qbezier(147.36,89.66)(147.95,89.84)(148.54,90.02)
\qbezier(148.54,90.02)(149.13,90.19)(149.72,90.36)
\qbezier(149.72,90.36)(150.31,90.53)(150.90,90.69)
\qbezier(150.90,90.69)(151.49,90.85)(152.08,91.01)
\qbezier(152.08,91.01)(152.67,91.16)(153.26,91.31)
\qbezier(153.26,91.31)(153.85,91.46)(154.44,91.61)
\qbezier(154.44,91.61)(155.03,91.75)(155.62,91.89)
\qbezier(155.62,91.89)(156.21,92.02)(156.80,92.15)
\qbezier(156.80,92.15)(157.39,92.28)(157.98,92.40)
\qbezier(157.98,92.40)(158.57,92.53)(159.16,92.65)
\qbezier(159.16,92.65)(159.75,92.76)(160.34,92.87)
\qbezier(160.34,92.87)(160.93,92.98)(161.52,93.09)
\qbezier(161.52,93.09)(162.11,93.19)(162.70,93.29)
\qbezier(162.70,93.29)(163.29,93.39)(163.88,93.48)
\qbezier(163.88,93.48)(164.47,93.57)(165.06,93.66)
\qbezier(165.06,93.66)(165.65,93.75)(166.24,93.83)
\qbezier(166.24,93.83)(166.83,93.91)(167.42,93.98)
\qbezier(167.42,93.98)(168.01,94.05)(168.60,94.13)
\qbezier(168.60,94.13)(169.19,94.19)(169.78,94.26)
\qbezier(169.78,94.26)(170.37,94.32)(170.96,94.38)
\qbezier(170.96,94.38)(171.55,94.43)(172.14,94.49)
\qbezier(172.14,94.49)(172.73,94.54)(173.32,94.58)
\qbezier(173.32,94.58)(173.91,94.63)(174.50,94.67)
\qbezier(174.50,94.67)(175.09,94.71)(175.68,94.75)
\qbezier(175.68,94.75)(176.27,94.78)(176.86,94.81)
\qbezier(176.86,94.81)(177.45,94.84)(178.04,94.87)
\qbezier(178.04,94.87)(178.63,94.89)(179.22,94.91)
\qbezier(179.22,94.91)(179.81,94.93)(180.40,94.95)
\qbezier(180.40,94.95)(180.99,94.96)(181.58,94.98)
\qbezier(181.58,94.98)(182.17,94.98)(182.76,94.99)
\qbezier(182.76,94.99)(183.35,95.00)(183.94,95.00)
\qbezier(183.94,95.00)(184.53,95.00)(185.12,95.00)
\qbezier(185.12,95.00)(185.71,94.99)(186.30,94.99)
\qbezier(186.30,94.99)(186.89,94.98)(187.48,94.97)
\qbezier(187.48,94.97)(188.07,94.96)(188.66,94.94)
\qbezier(188.66,94.94)(189.25,94.93)(189.84,94.91)
\qbezier(189.84,94.91)(190.43,94.89)(191.02,94.87)
\qbezier(191.02,94.87)(191.61,94.84)(192.20,94.82)
\qbezier(192.20,94.82)(192.79,94.79)(193.38,94.76)
\qbezier(193.38,94.76)(193.97,94.73)(194.56,94.70)
\qbezier(194.56,94.70)(195.15,94.67)(195.74,94.63)
\qbezier(195.74,94.63)(196.33,94.60)(196.92,94.56)
\qbezier(196.92,94.56)(197.51,94.52)(198.10,94.48)
\qbezier(198.10,94.48)(198.69,94.44)(199.28,94.39)
\qbezier(199.28,94.39)(199.87,94.35)(200.46,94.30)
\qbezier(200.46,94.30)(201.05,94.26)(201.64,94.21)
\qbezier(201.64,94.21)(202.23,94.16)(202.82,94.11)
\qbezier(202.82,94.11)(203.41,94.06)(204.00,94.01)
\qbezier(204.00,94.01)(204.59,93.96)(205.18,93.90)
\qbezier(205.18,93.90)(205.77,93.85)(206.36,93.80)
\qbezier(206.36,93.80)(206.95,93.74)(207.54,93.69)
\qbezier(207.54,93.69)(208.13,93.63)(208.72,93.57)
\qbezier(208.72,93.57)(209.31,93.52)(209.90,93.46)
\qbezier(209.90,93.46)(210.49,93.40)(211.08,93.34)
\qbezier(211.08,93.34)(211.67,93.29)(212.26,93.23)
\qbezier(212.26,93.23)(212.85,93.17)(213.44,93.11)
\qbezier(213.44,93.11)(214.03,93.05)(214.62,92.99)
\qbezier(214.62,92.99)(215.21,92.94)(215.80,92.88)
\qbezier(215.80,92.88)(216.39,92.82)(216.98,92.76)
\qbezier(216.98,92.76)(217.57,92.71)(218.16,92.65)
\qbezier(218.16,92.65)(218.75,92.59)(219.34,92.54)
\qbezier(219.34,92.54)(219.93,92.48)(220.52,92.43)
\qbezier(220.52,92.43)(221.11,92.38)(221.70,92.32)
\qbezier(221.70,92.32)(222.29,92.27)(222.88,92.22)
\qbezier(222.88,92.22)(223.47,92.17)(224.06,92.12)
\qbezier(224.06,92.12)(224.65,92.08)(225.24,92.03)
\qbezier(225.24,92.03)(225.83,91.99)(226.42,91.94)
\qbezier(226.42,91.94)(227.01,91.90)(227.60,91.86)
\qbezier(227.60,91.86)(228.19,91.82)(228.78,91.78)
\qbezier(228.78,91.78)(229.37,91.75)(229.96,91.71)
\qbezier(229.96,91.71)(230.55,91.68)(231.14,91.65)
\qbezier(231.14,91.65)(231.73,91.62)(232.32,91.59)
\qbezier(232.32,91.59)(232.91,91.57)(233.50,91.55)
\qbezier(233.50,91.55)(234.09,91.53)(234.68,91.51)
\qbezier(234.68,91.51)(235.27,91.50)(235.86,91.48)
\qbezier(235.86,91.48)(236.45,91.47)(237.04,91.47)
\qbezier(237.04,91.47)(237.63,91.46)(238.22,91.46)
\qbezier(238.22,91.46)(238.81,91.46)(239.40,91.46)
\qbezier(239.40,91.46)(239.99,91.47)(240.58,91.48)
\qbezier(240.58,91.48)(241.17,91.50)(241.76,91.51)
\qbezier(241.76,91.51)(242.35,91.53)(242.94,91.55)
\qbezier(242.94,91.55)(243.53,91.58)(244.12,91.61)
\qbezier(244.12,91.61)(244.71,91.65)(245.30,91.68)
\qbezier(245.30,91.68)(245.89,91.73)(246.48,91.77)
\qbezier(246.48,91.77)(247.07,91.82)(247.66,91.87)
\qbezier(247.66,91.87)(248.25,91.93)(248.84,91.99)
\qbezier(248.84,91.99)(249.43,92.06)(250.02,92.13)
\qbezier(250.02,92.13)(250.61,92.21)(251.20,92.29)
\qbezier(251.20,92.29)(251.79,92.38)(252.38,92.46)
\qbezier(252.38,92.46)(252.97,92.56)(253.56,92.66)
\qbezier(253.56,92.66)(254.15,92.76)(254.74,92.87)
\qbezier(254.74,92.87)(255.33,92.99)(255.92,93.11)
\qbezier(255.92,93.11)(256.51,93.23)(257.10,93.36)
\qbezier(257.10,93.36)(257.69,93.50)(258.28,93.64)
\qbezier(258.28,93.64)(258.87,93.79)(259.46,93.94)
\qbezier(259.46,93.94)(260.05,94.11)(260.64,94.27)
\qbezier(260.64,94.27)(261.23,94.45)(261.82,94.62)
\qbezier(261.82,94.62)(262.41,94.81)(263.00,95.00)
}
\end{picture}\par\raggedright\small\textbf{Figure 2.} Quartic profiles. The blue curve shows $k$ and the red curve $f(v)=v-k(v)$. Both curves are nonmonotone.\end{minipage}\end{center}
\runinheading{Varying \(w\) gives infimum zero.} For every embedding choose by Sections~\hyperlink{j147}{6.5} and \hyperlink{j309}{10.6} module unitaries \(J_n:\overline{bA}\to\overline{aA}\) with \(p_n=J_n b J_n^*\to a\) and \(p_n\le c_n a\), \(c_n\downarrow1\). Put

\JSdisplay{\begin{gathered}[c]
w_n=J_n K(b)^{1/2},\\
x_n=J_n F(b)^{1/2},\\
w_n^*w_n=K(b),\quad x_n^*x_n=F(b),\\
w_nw_n^*+x_nx_n^*=p_n\longrightarrow a .
\end{gathered}}
Both compact module maps belong to \(E\) and both squared norms equal \(t\). Since \(K(y)\le y/2\), we also have \(a-w_nw_n^*\ge(1-c_n/2)a\ge0\) for large \(n\). For the embeddings from Section~\hyperlink{j32}{4.3} this gives individual \(w_n\) with positive error infima tending to zero. For any fixed \(\iota_0\) the approximation with the prescribed initial products exact holds unconditionally.

\hypertarget{j324}{}
\phantomsection\label{ex324}
\topic{The exact equality region of the quartic profile}
For the initial products \(Rk(b/R),Rf(b/R)\) these two functions alone determine the entire curve \(D\). For every original embedding we have exactly

\JSdisplay{\begin{gathered}[c]
\{s:D(s)=0\}=\{0,1\}\cup[d,1-d],\\
d=\frac{5+\sqrt{33}-2\sqrt{1+\sqrt{33}}}{12}\\
\approx 0.462542 .
\end{gathered}}
\begin{proof}
 For an interior value \(v\) the upper interval \((v,1]\) maximizes the spectral sum of \(k\) precisely when all earlier values of the function are at most \(k(v)\) and all later values are at least \(k(v)\), by Section~\hyperlink{j310}{11.1}, continuity, and uniform distribution of the coordinate. The same test applies to \(f\). The derivative factors as

\JSdisplay{k'(v)=-\tfrac14(3v-1)(18v^2-21v+2).}
The function \(k\) increases up to \(v_*=(7-\sqrt{33})/12\), falls to zero at \(1/3\), and increases strictly again on \([1/3,1]\). Thus the interior values passing the test for \(k\) form \([d,1)\), where \(d>1/3\) is the unique solution of \(k(d)=k(v_*)\) in \((1/3,1)\). Dividing out \((v-v_*)^2\) in this equation leaves the quadratic factor

\JSdisplay{v^2-\frac{5+\sqrt{33}}{6}\,v+\frac{9+\sqrt{33}}{24}.}
Its smaller root gives the stated \(d\). For \(f\) reflection gives \((0,1-d]\). The two tests must hold simultaneously since the variational defects are nonnegative. The common interval maps to itself on passing to the rank \(s=1-v\).
\end{proof}

\begin{center}\begin{minipage}{.85\linewidth}\centering\setlength{\unitlength}{\dimexpr\linewidth/279\relax}
\begin{picture}(279,105)
{\color{black!10}\put(136.16,17){\rule{17.68\unitlength}{78\unitlength}}}
{\color{black!15}\put(27,17.00){\line(1,0){236}}}\put(23,17.00){\makebox(0,0)[r]{\scriptsize $0$}}
{\color{black!15}\put(27,56.00){\line(1,0){236}}}\put(23,56.00){\makebox(0,0)[r]{\scriptsize $1.5$}}
{\color{black!15}\put(27,95.00){\line(1,0){236}}}\put(23,95.00){\makebox(0,0)[r]{\scriptsize $3$}}
\put(27.00,15){\line(0,1){3}}\put(27.00,8){\makebox(0,0){\scriptsize $0$}}
\put(136.16,15){\line(0,1){3}}\put(136.16,8){\makebox(0,0)[r]{\scriptsize $d$}}
\put(153.84,15){\line(0,1){3}}\put(153.84,8){\makebox(0,0)[l]{\scriptsize $1-d$}}
\put(263.00,15){\line(0,1){3}}\put(263.00,8){\makebox(0,0){\scriptsize $1$}}
\put(27,17){\line(1,0){236}}\put(27,17){\line(0,1){78}}
\put(275,16){\makebox(0,0){\small $s$}}
{\color{blueplot}\linethickness{1pt}
\qbezier(27.00,17.00)(27.59,17.08)(28.18,17.16)
\qbezier(28.18,17.16)(28.77,17.39)(29.36,17.62)
\qbezier(29.36,17.62)(29.95,17.99)(30.54,18.36)
\qbezier(30.54,18.36)(31.13,18.86)(31.72,19.35)
\qbezier(31.72,19.35)(32.31,19.97)(32.90,20.59)
\qbezier(32.90,20.59)(33.49,21.31)(34.08,22.03)
\qbezier(34.08,22.03)(34.67,22.85)(35.26,23.67)
\qbezier(35.26,23.67)(35.85,24.58)(36.44,25.49)
\qbezier(36.44,25.49)(37.03,26.47)(37.62,27.46)
\qbezier(37.62,27.46)(38.21,28.52)(38.80,29.57)
\qbezier(38.80,29.57)(39.39,30.69)(39.98,31.80)
\qbezier(39.98,31.80)(40.57,32.97)(41.16,34.14)
\qbezier(41.16,34.14)(41.75,35.35)(42.34,36.56)
\qbezier(42.34,36.56)(42.93,37.81)(43.52,39.06)
\qbezier(43.52,39.06)(44.11,40.33)(44.70,41.61)
\qbezier(44.70,41.61)(45.29,42.90)(45.88,44.20)
\qbezier(45.88,44.20)(46.47,45.51)(47.06,46.82)
\qbezier(47.06,46.82)(47.65,48.14)(48.24,49.46)
\qbezier(48.24,49.46)(48.83,50.78)(49.42,52.10)
\qbezier(49.42,52.10)(50.01,53.42)(50.60,54.74)
\qbezier(50.60,54.74)(51.19,56.04)(51.78,57.35)
\qbezier(51.78,57.35)(52.37,58.64)(52.96,59.93)
\qbezier(52.96,59.93)(53.55,61.19)(54.14,62.46)
\qbezier(54.14,62.46)(54.73,63.70)(55.32,64.95)
\qbezier(55.32,64.95)(55.91,66.16)(56.50,67.37)
\qbezier(56.50,67.37)(57.09,68.55)(57.68,69.72)
\qbezier(57.68,69.72)(58.27,70.86)(58.86,72.00)
\qbezier(58.86,72.00)(59.45,73.09)(60.04,74.18)
\qbezier(60.04,74.18)(60.63,75.23)(61.22,76.28)
\qbezier(61.22,76.28)(61.81,77.27)(62.40,78.27)
\qbezier(62.40,78.27)(62.99,79.22)(63.58,80.16)
\qbezier(63.58,80.16)(64.17,81.05)(64.76,81.93)
\qbezier(64.76,81.93)(65.35,82.76)(65.94,83.59)
\qbezier(65.94,83.59)(66.53,84.36)(67.12,85.13)
\qbezier(67.12,85.13)(67.71,85.83)(68.30,86.54)
\qbezier(68.30,86.54)(68.89,87.18)(69.48,87.82)
\qbezier(69.48,87.82)(70.07,88.39)(70.66,88.96)
\qbezier(70.66,88.96)(71.25,89.47)(71.84,89.97)
\qbezier(71.84,89.97)(72.43,90.41)(73.02,90.84)
\qbezier(73.02,90.84)(73.61,91.21)(74.20,91.57)
\qbezier(74.20,91.57)(74.79,91.87)(75.38,92.16)
\qbezier(75.38,92.16)(75.97,92.39)(76.56,92.61)
\qbezier(76.56,92.61)(77.15,92.76)(77.74,92.91)
\qbezier(77.74,92.91)(78.33,92.99)(78.92,93.07)
\qbezier(78.92,93.07)(79.51,93.07)(80.10,93.08)
\qbezier(80.10,93.08)(80.69,93.02)(81.28,92.95)
\qbezier(81.28,92.95)(81.87,92.82)(82.46,92.68)
\qbezier(82.46,92.68)(83.05,92.47)(83.64,92.27)
\qbezier(83.64,92.27)(84.23,91.99)(84.82,91.72)
\qbezier(84.82,91.72)(85.41,91.37)(86.00,91.03)
\qbezier(86.00,91.03)(86.59,90.62)(87.18,90.21)
\qbezier(87.18,90.21)(87.77,89.73)(88.36,89.25)
\qbezier(88.36,89.25)(88.95,88.71)(89.54,88.17)
\qbezier(89.54,88.17)(90.13,87.57)(90.72,86.97)
\qbezier(90.72,86.97)(91.31,86.31)(91.90,85.64)
\qbezier(91.90,85.64)(92.49,84.92)(93.08,84.20)
\qbezier(93.08,84.20)(93.67,83.43)(94.26,82.65)
\qbezier(94.26,82.65)(94.85,81.82)(95.44,81.00)
\qbezier(95.44,81.00)(96.03,80.12)(96.62,79.24)
\qbezier(96.62,79.24)(97.21,78.31)(97.80,77.39)
\qbezier(97.80,77.39)(98.39,76.41)(98.98,75.44)
\qbezier(98.98,75.44)(99.57,74.43)(100.16,73.42)
\qbezier(100.16,73.42)(100.75,72.37)(101.34,71.32)
\qbezier(101.34,71.32)(101.93,70.24)(102.52,69.15)
\qbezier(102.52,69.15)(103.11,68.04)(103.70,66.92)
\qbezier(103.70,66.92)(104.29,65.78)(104.88,64.64)
\qbezier(104.88,64.64)(105.47,63.48)(106.06,62.31)
\qbezier(106.06,62.31)(106.65,61.13)(107.24,59.94)
\qbezier(107.24,59.94)(107.83,58.75)(108.42,57.55)
\qbezier(108.42,57.55)(109.01,56.34)(109.60,55.13)
\qbezier(109.60,55.13)(110.19,53.91)(110.78,52.70)
\qbezier(110.78,52.70)(111.37,51.48)(111.96,50.27)
\qbezier(111.96,50.27)(112.55,49.05)(113.14,47.84)
\qbezier(113.14,47.84)(113.73,46.63)(114.32,45.43)
\qbezier(114.32,45.43)(114.91,44.24)(115.50,43.04)
\qbezier(115.50,43.04)(116.09,41.87)(116.68,40.69)
\qbezier(116.68,40.69)(117.27,39.54)(117.86,38.39)
\qbezier(117.86,38.39)(118.45,37.27)(119.04,36.15)
\qbezier(119.04,36.15)(119.63,35.06)(120.22,33.97)
\qbezier(120.22,33.97)(120.81,32.92)(121.40,31.87)
\qbezier(121.40,31.87)(121.99,30.86)(122.58,29.86)
\qbezier(122.58,29.86)(123.17,28.90)(123.76,27.95)
\qbezier(123.76,27.95)(124.35,27.05)(124.94,26.15)
\qbezier(124.94,26.15)(125.53,25.32)(126.12,24.48)
\qbezier(126.12,24.48)(126.71,23.71)(127.30,22.94)
\qbezier(127.30,22.94)(127.89,22.25)(128.48,21.56)
\qbezier(128.48,21.56)(129.07,20.94)(129.66,20.33)
\qbezier(129.66,20.33)(130.25,19.80)(130.84,19.27)
\qbezier(130.84,19.27)(131.43,18.84)(132.02,18.40)
\qbezier(132.02,18.40)(132.61,18.07)(133.20,17.73)
\qbezier(133.20,17.73)(133.79,17.50)(134.38,17.27)
\qbezier(134.38,17.27)(134.97,17.15)(135.56,17.03)
\qbezier(135.56,17.03)(136.15,17.02)(136.74,17.00)
\qbezier(136.74,17.00)(137.33,17.00)(137.92,17.00)
\qbezier(137.92,17.00)(138.51,17.00)(139.10,17.00)
\qbezier(139.10,17.00)(139.69,17.00)(140.28,17.00)
\qbezier(140.28,17.00)(140.87,17.00)(141.46,17.00)
\qbezier(141.46,17.00)(142.05,17.00)(142.64,17.00)
\qbezier(142.64,17.00)(143.23,17.00)(143.82,17.00)
\qbezier(143.82,17.00)(144.41,17.00)(145.00,17.00)
\qbezier(145.00,17.00)(145.59,17.00)(146.18,17.00)
\qbezier(146.18,17.00)(146.77,17.00)(147.36,17.00)
\qbezier(147.36,17.00)(147.95,17.00)(148.54,17.00)
\qbezier(148.54,17.00)(149.13,17.00)(149.72,17.00)
\qbezier(149.72,17.00)(150.31,17.00)(150.90,17.00)
\qbezier(150.90,17.00)(151.49,17.00)(152.08,17.00)
\qbezier(152.08,17.00)(152.67,17.00)(153.26,17.00)
\qbezier(153.26,17.00)(153.85,17.02)(154.44,17.03)
\qbezier(154.44,17.03)(155.03,17.15)(155.62,17.27)
\qbezier(155.62,17.27)(156.21,17.50)(156.80,17.73)
\qbezier(156.80,17.73)(157.39,18.07)(157.98,18.40)
\qbezier(157.98,18.40)(158.57,18.84)(159.16,19.27)
\qbezier(159.16,19.27)(159.75,19.80)(160.34,20.33)
\qbezier(160.34,20.33)(160.93,20.94)(161.52,21.56)
\qbezier(161.52,21.56)(162.11,22.25)(162.70,22.94)
\qbezier(162.70,22.94)(163.29,23.71)(163.88,24.48)
\qbezier(163.88,24.48)(164.47,25.32)(165.06,26.15)
\qbezier(165.06,26.15)(165.65,27.05)(166.24,27.95)
\qbezier(166.24,27.95)(166.83,28.90)(167.42,29.86)
\qbezier(167.42,29.86)(168.01,30.86)(168.60,31.87)
\qbezier(168.60,31.87)(169.19,32.92)(169.78,33.97)
\qbezier(169.78,33.97)(170.37,35.06)(170.96,36.15)
\qbezier(170.96,36.15)(171.55,37.27)(172.14,38.39)
\qbezier(172.14,38.39)(172.73,39.54)(173.32,40.69)
\qbezier(173.32,40.69)(173.91,41.87)(174.50,43.04)
\qbezier(174.50,43.04)(175.09,44.24)(175.68,45.43)
\qbezier(175.68,45.43)(176.27,46.63)(176.86,47.84)
\qbezier(176.86,47.84)(177.45,49.05)(178.04,50.27)
\qbezier(178.04,50.27)(178.63,51.48)(179.22,52.70)
\qbezier(179.22,52.70)(179.81,53.91)(180.40,55.13)
\qbezier(180.40,55.13)(180.99,56.34)(181.58,57.55)
\qbezier(181.58,57.55)(182.17,58.75)(182.76,59.94)
\qbezier(182.76,59.94)(183.35,61.13)(183.94,62.31)
\qbezier(183.94,62.31)(184.53,63.48)(185.12,64.64)
\qbezier(185.12,64.64)(185.71,65.78)(186.30,66.92)
\qbezier(186.30,66.92)(186.89,68.04)(187.48,69.15)
\qbezier(187.48,69.15)(188.07,70.24)(188.66,71.32)
\qbezier(188.66,71.32)(189.25,72.37)(189.84,73.42)
\qbezier(189.84,73.42)(190.43,74.43)(191.02,75.44)
\qbezier(191.02,75.44)(191.61,76.41)(192.20,77.39)
\qbezier(192.20,77.39)(192.79,78.31)(193.38,79.24)
\qbezier(193.38,79.24)(193.97,80.12)(194.56,81.00)
\qbezier(194.56,81.00)(195.15,81.82)(195.74,82.65)
\qbezier(195.74,82.65)(196.33,83.43)(196.92,84.20)
\qbezier(196.92,84.20)(197.51,84.92)(198.10,85.64)
\qbezier(198.10,85.64)(198.69,86.31)(199.28,86.97)
\qbezier(199.28,86.97)(199.87,87.57)(200.46,88.17)
\qbezier(200.46,88.17)(201.05,88.71)(201.64,89.25)
\qbezier(201.64,89.25)(202.23,89.73)(202.82,90.21)
\qbezier(202.82,90.21)(203.41,90.62)(204.00,91.03)
\qbezier(204.00,91.03)(204.59,91.37)(205.18,91.72)
\qbezier(205.18,91.72)(205.77,91.99)(206.36,92.27)
\qbezier(206.36,92.27)(206.95,92.47)(207.54,92.68)
\qbezier(207.54,92.68)(208.13,92.82)(208.72,92.95)
\qbezier(208.72,92.95)(209.31,93.02)(209.90,93.08)
\qbezier(209.90,93.08)(210.49,93.07)(211.08,93.07)
\qbezier(211.08,93.07)(211.67,92.99)(212.26,92.91)
\qbezier(212.26,92.91)(212.85,92.76)(213.44,92.61)
\qbezier(213.44,92.61)(214.03,92.39)(214.62,92.16)
\qbezier(214.62,92.16)(215.21,91.87)(215.80,91.57)
\qbezier(215.80,91.57)(216.39,91.21)(216.98,90.84)
\qbezier(216.98,90.84)(217.57,90.41)(218.16,89.97)
\qbezier(218.16,89.97)(218.75,89.47)(219.34,88.96)
\qbezier(219.34,88.96)(219.93,88.39)(220.52,87.82)
\qbezier(220.52,87.82)(221.11,87.18)(221.70,86.54)
\qbezier(221.70,86.54)(222.29,85.83)(222.88,85.13)
\qbezier(222.88,85.13)(223.47,84.36)(224.06,83.59)
\qbezier(224.06,83.59)(224.65,82.76)(225.24,81.93)
\qbezier(225.24,81.93)(225.83,81.05)(226.42,80.16)
\qbezier(226.42,80.16)(227.01,79.22)(227.60,78.27)
\qbezier(227.60,78.27)(228.19,77.27)(228.78,76.28)
\qbezier(228.78,76.28)(229.37,75.23)(229.96,74.18)
\qbezier(229.96,74.18)(230.55,73.09)(231.14,72.00)
\qbezier(231.14,72.00)(231.73,70.86)(232.32,69.72)
\qbezier(232.32,69.72)(232.91,68.55)(233.50,67.37)
\qbezier(233.50,67.37)(234.09,66.16)(234.68,64.95)
\qbezier(234.68,64.95)(235.27,63.70)(235.86,62.46)
\qbezier(235.86,62.46)(236.45,61.19)(237.04,59.93)
\qbezier(237.04,59.93)(237.63,58.64)(238.22,57.35)
\qbezier(238.22,57.35)(238.81,56.04)(239.40,54.74)
\qbezier(239.40,54.74)(239.99,53.42)(240.58,52.10)
\qbezier(240.58,52.10)(241.17,50.78)(241.76,49.46)
\qbezier(241.76,49.46)(242.35,48.14)(242.94,46.82)
\qbezier(242.94,46.82)(243.53,45.51)(244.12,44.20)
\qbezier(244.12,44.20)(244.71,42.90)(245.30,41.61)
\qbezier(245.30,41.61)(245.89,40.33)(246.48,39.06)
\qbezier(246.48,39.06)(247.07,37.81)(247.66,36.56)
\qbezier(247.66,36.56)(248.25,35.35)(248.84,34.14)
\qbezier(248.84,34.14)(249.43,32.97)(250.02,31.80)
\qbezier(250.02,31.80)(250.61,30.69)(251.20,29.57)
\qbezier(251.20,29.57)(251.79,28.52)(252.38,27.46)
\qbezier(252.38,27.46)(252.97,26.47)(253.56,25.49)
\qbezier(253.56,25.49)(254.15,24.58)(254.74,23.67)
\qbezier(254.74,23.67)(255.33,22.85)(255.92,22.03)
\qbezier(255.92,22.03)(256.51,21.31)(257.10,20.59)
\qbezier(257.10,20.59)(257.69,19.97)(258.28,19.35)
\qbezier(258.28,19.35)(258.87,18.86)(259.46,18.36)
\qbezier(259.46,18.36)(260.05,17.99)(260.64,17.62)
\qbezier(260.64,17.62)(261.23,17.39)(261.82,17.16)
\qbezier(261.82,17.16)(262.41,17.08)(263.00,17.00)
}
\end{picture}\par\raggedright\small\textbf{Figure 3.} Difference of upper spectral sums for the quartic profile, in units of $10^{-3}R$. The curve was evaluated on $400\,000$ cells of equal length. The central zero interval $[d,1-d]$ follows from the exact calculation.\end{minipage}\end{center}
For a concrete example in Section~\hyperlink{j322}{11.4} one can take for the middle-thirds Cantor set \(\mathcal C\subset[0,1]\) the set

\JSdisplay{K=R\left(47/100+(6/100)\mathcal C\right)}
and the image of the usual Cantor measure. All its ranks are interior to \([d,1-d]\). At the constructed embedding no exact pair can have these quartic initial products. Even for a fixed \(w\) with \(w^*w=Rk(b/R)\) the infimum of the final error over \(x^*x=Rf(b/R)\) is positive. Indeed, by Section~\hyperlink{j314}{11.3} an infimum of zero would give spectral transport on the whole open interval of strict cuts. There for every continuous compactly supported \(g\ge0\) an element \(v_g\) belongs to the algebra. Take \(g=1\) on \(K\) with support in the interval on the value axis. In the representation of Section~\hyperlink{j322}{11.4} the element \(\pi(v_g)\) has norm one on \(\xi\). The equation \(av_g=v_g b\) simultaneously forces its range into the target projection on \(K\), which is zero. When both factors vary the final error is arbitrarily small at every original embedding by Section~\hyperlink{j315}{11.4}.

Realization of the prescribed Cantor measure in Section~\hyperlink{j322}{11.4} uses an arbitrarily small change of embedding. The transport formulas from Section~\hyperlink{j311}{11.1} hold for the prescribed copy.

\hypertarget{j322}{}
\phantomsection\label{ex322}
\topic{A prescribed singular spectral measure for the fixed building-block element}
Let \(K\subset(0,R)\) be compact of Lebesgue measure zero and let \(\nu\) be an atomless probability measure on \(K\). For every initial trace-preserving embedding \(\iota_0:Z_{2,3}\to\mathcal Z\) there are pointwise norm-arbitrarily-close trace-preserving embeddings \(\iota_\phi\) of the same building block with the following property. For \(h_\phi=\iota_\phi(H)\), \(a_\phi=(h_\phi)_+\), and \(b_\phi=(h_\phi)_-\) there exist a separable representation \(\pi\) and unit vectors \(\xi,\zeta\) such that for every \(f\in C([0,R])\)

\JSdisplay{\begin{gathered}[c]
\langle f(\pi(b_\phi))\xi,\xi\rangle
=\int_K f\,d\nu,\\
\pi(b_\phi)\zeta=R\zeta,\\
1_{K\cup\{R\}}\left(\pi(a_\phi)\right)=0 .
\end{gathered}}
\runinheading{The states.} The element \(H\) from Section~\hyperlink{j12}{3.4} is diagonal with entries \(X(t)-R,Y(t)-R\), each of multiplicity three. The continuous path \((X,Y)\) covers the unit square since its pushforward measure gives positive mass to each open dyadic square. Both marginals are uniform and both endpoints of the path are \((0,0)\). The closed set

\JSdisplay{F=\{t:R-X(t)\in K,Y(t)=R/2\}}
maps under \(t\mapsto R-X(t)\) onto \(K\). Choose a probability measure on \(F\) with pushforward \(\nu\) by extending the state given by \(\nu\) from the pullback of \(C(K)\) to \(C(F)\). At the points of \(F\) integrate the first diagonal coefficient of the building block against this measure. Extend the resulting state and a vector state of the boundary fiber \(t=0\) via \(\iota_0\) to \(\mathcal Z\). Hahn–Banach suffices since the norm and value at the unit remain one. See Putnam \cite[Proposition~1.12.2 and the proof of Lemma~1.12.9]{putnam}.

Let \(\pi\) be the direct sum of the two GNS representations with respective state vectors \(\xi,\zeta\). For the represented central coordinate operator of the building block let \(\mu\) be a finite measure of maximal spectral type. A positive weighted sum of vector measures of a dense sequence of unit vectors with summable weights suffices.

\runinheading{A small change of embedding.} Put \(K'=K\cup\{R\}\) and

\JSdisplay{P=X^{-1}(R+K')\cup Y^{-1}(R+K').}
The set \(P\) is compact and Lebesgue null. It is disjoint from \(F\) and the endpoints. On \(F\) both eigenvalue functions are negative. Choose an arbitrarily fine finite grid with boundaries outside \(P\), whose cells meeting \(F\) are disjoint from \(P\). Use the identity on those cells. On the others use, in normalized cell coordinates, the piecewise affine path through

\JSdisplay{\begin{gathered}[c]
(0,0),\quad (c,1),\\
\left((1+c)/2,0\right),\quad (1,1),
\end{gathered}}
with the same parameter \(1/4<c<1/3\). The glued function \(\phi_c\) preserves Lebesgue measure since the three branches each cover the entire cell interval and the lengths of the preimages sum to the cell length. It fixes \(F\) and both endpoints. Its distance from the identity is at most the mesh.

For every interior point of a modified cell, \(\phi_c(t)\) has an absolutely continuous distribution when \(c\) is uniform. In cell coordinates the three possible expressions are \(t/c\), \(1-2(t-c)/(1-c)\), and \(1-2(1-t)/(1-c)\). On each applicable parameter interval the derivative with respect to \(c\) is nonzero. The grid points and unchanged cells do not meet \(P\). Fubini therefore gives \(\mu(\phi_c^{-1}(P))=0\) for almost every \(c\).

Choose such a function \(\phi\). For a building-block element \(T\) let \(\iota_\phi(T)=\iota_0(T\circ\phi)\). This defines a trace-preserving unital embedding. Uniform continuity gives the desired proximity on every finite set. Since \(\phi\) preserves the state data on \(F\) and at zero, we obtain the two assertions on \(b_\phi\).

For the last assertion choose continuous \(0\le f_n\le1\) on \([0,R]\) with \(f_n\downarrow 1_{K'}\). The positive operator \(f_n(\pi(a_\phi))\) is bounded above by the represented central function with values \(\left\lVert f_n((H(\phi(t)))_+)\right\rVert\). These functions decrease pointwise to \(1_{\phi^{-1}(P)}\) and therefore strongly to zero in the representation. Thus the entire target projection vanishes.

\hypertarget{j323}{}
\topic{A difference between the algebra and its tracial factor}
Fix a single embedding from Section~\hyperlink{j322}{11.4} and again write \(h,a,b,E\). Let \(\widehat K=\{1-u/R:u\in K\}\). The following hold for the very same \(h\).

\runinheading{In the Jiang–Su algebra.} Every finite exact family \(z_j\in E\) satisfies for \(\nu\)-almost every \(u\in K\)

\JSdisplay{D(1-u/R)>0 .}
By Section~\hyperlink{j319}{11.2} the projection \(1_{(S\setminus N)\cap K}(\pi(b))\) is transported to the corresponding target projection, which vanishes by Section~\hyperlink{j322}{11.4}. Evaluating at \(\xi\) gives \(\nu((S\setminus N)\cap K)=0\). Since \(\nu\) has no atoms we also have \(\nu(N)=0\). Moreover, by Section~\hyperlink{j321}{11.2} each such family satisfies \(D(s)>0\) on an entire interval to the right of zero depending on the family.

\runinheading{In the tracial factor.} There is a single exact pair \(x,w\in pMq\) with both squared norms \(1/4\) and

\JSdisplay{\begin{gathered}[c]
D(s)=0\qquad(s\in K_0),\\
K_0=\widehat K\cup\{0\}\cup\{2^{-n}:n\ge1\}.
\end{gathered}}
The set \(K_0\) is compact and Lebesgue null. Its spectral projections vanish in the tracial representation, so the existence theorem in Section~\hyperlink{j312}{11.1} applies using the zero partial isometry on \(K_0\).

\runinheading{Exact pairs in the algebra with arbitrarily small integral.} Fix \(\varepsilon>0\) and consider exact pairs \((x,w)\) in \(E\) with \(\left\lVert w\right\rVert ^2=1/4\) and \(\left\lVert x\right\rVert ^2<1/4+\varepsilon\). Then

\JSdisplay{\begin{gathered}[c]
J_\nu(x,w)=\int_K D(1-u/R)\,d\nu(u)>0,\\
\inf_{(x,w)}J_\nu(x,w)=0 .
\end{gathered}}
Positivity follows from the first assertion. The pairs in Section~\hyperlink{j313}{11.1} satisfy \(\sup_s D(s)\to0\), so the integral tends to zero as well. The infimum assertion holds for every original embedding. Strict positivity for every finite exact family already follows whenever a representation has the diffuse initial measure on \(K\) and the vanishing target projection on \(K\) specified in Section~\hyperlink{j322}{11.4}.

\subsection{The upper envelope and its equality cases}
\hypertarget{j325}{}
\topic{Upper bound for two factors of critical norm}
\emph{Concerning \hyperlink{kern325}{Theorem L}.}\par
\runinheading{Upper bound.} The variational formula of Section~\hyperlink{j310}{11.1} gives \(D\ge0\). Each \(B_j\) lies between zero and \(tq\). Its upper spectral sum is at most \(ts\) and at most \(\sigma(B_j)\). Since \(\sigma(b)=R/2\),

\JSdisplay{\Phi_{B_1}(s)+\Phi_{B_2}(s)
\le \min\{Rs,R/2\}.}
and subtraction of \(\Phi_b(s)\) gives both branches of \(U\). Sharpness is proved in Section~\hyperlink{j327}{11.5}. For the variational formula for upper spectral sums see also Argerami and Massey \cite[Lemma~4.1]{argerami-massey}.

\hypertarget{j326}{}
\topic{Attainment of the upper bound}
\begin{theorem}\leavevmode\label{r326x0}\hypertarget{r326x0}{}\ignorespaces
For an exact critical pair the following conditions are equivalent.

\textup{(1)}\enspace \(D(1/2)=R/8\).

\textup{(2)}\enspace Both \(B_j\) are \(t\) times projections of corner trace \(1/2\).

\textup{(3)}\enspace \(D(s)=U(s)\) for every \(s\in[0,1]\).

The same holds for \(C_j\) in place of \(B_j\). In \(\mathcal Z\) equality at \(s=1/2\) is excluded for every exact critical pair.
\end{theorem}

\begin{proof}
 At \(s=1/2\) the two upper integrals must sum to \(t\). Each is at most \(t/2\) and thus equals \(t/2\). The two lower integrals then sum to \(\sigma(b)-t=0\). Each decreasing quantile is equal almost everywhere to \(t\) on the upper part and zero on the lower. Faithfulness of the trace gives the projection form. Conversely, for any projection of corner trace \(1/2\) the element \(tP\) has spectral sum \(t\min(s,1/2)\). In \(\mathcal Z\) the element \(B_j/t\) would be a projection with \(\tau(B_j/t)=1/4\). The only projections of the Jiang–Su algebra are \(0,1\). See Jiang and Su \cite{jiang-su}.
\end{proof}

\runinheading{Criterion for the fixed \(h\) in the tracial factor.} An exact critical pair with \(D(1/2)=R/8\) exists if and only if there are unitaries \(S_b,S_a\) in the respective corners with

\JSdisplay{\begin{aligned}[c]
S_b b S_b^*&=Rq-b,\\
S_a a S_a^*&=Rp-a.
\end{aligned}}
For the proof let \(1\) denote the respective corner unit and \(y\) stand for \(a\) or \(b\). If two projections satisfy \(y=t(P+Q)\), then

\JSdisplay{\begin{gathered}[c]
H_y=y/t-1,\qquad K=P-Q,\\
H_y K+KH_y=0,\qquad K^2=1-H_y^2 .
\end{gathered}}
The element \(H_y\) is uniform on \([-1,1]\). Both endpoints have zero spectral projection. Thus \(\operatorname{sgn}(K)\) is a self-adjoint unitary conjugating \(H_y\) to \(-H_y\).

Conversely, each such reflecting unitary \(V\) interchanges the positive and negative spectral spaces of \(H_y\). Zero has zero spectral projection. For \(e=1_{(0,1]}(H_y)\) and \(v=Ve\) the element \(S=v+v^*\) is a self-adjoint unitary with \(SH_yS=-H_y\). Put

\JSdisplay{\begin{gathered}[c]
K=S(1-H_y^2)^{1/2},\\
P_\pm=(1+H_y\pm K)/2 .
\end{gathered}}
The element \(K\) is self-adjoint and interchanges the sign spaces. Hence \(\sigma(K)=0\). Since \((H_y\pm K)^2=1\), the elements \(P_\pm\) are projections of corner trace \(1/2\) with sum \(y/t\). For \(b\) and \(a\) join the resulting projections pairwise by partial isometries in \(M\). Their multiples by \(\sqrt t\) form the required pair. This uses the classical algebra of two projections. See Halmos \cite[Theorem~2]{halmos}.

\begin{corollary}\leavevmode\label{r326x14}\hypertarget{r326x14}{}\ignorespaces
For the embeddings from Section~\hyperlink{j32}{4.3} the point spectrum of \(L_h+R_h\) lies in \(\sqrt2-1+\mathbb Z[1/2]\). A reflection in the positive corner would give \(hS_a+S_a h=RS_a\) and in the negative corner \(hS_b+S_bh=-RS_b\). The numbers \(\pm1/2\) are absent from this set. On the dense \(G_\delta\) set of Section~\hyperlink{j32}{4.3}, therefore, \(1/16\) is an unattained supremum even in the tracial factor.
\end{corollary}

\hypertarget{j327}{}
\topic{Balancing two reflected spectral intervals}
In Section~\hyperlink{j327}{11.5} multiply \(a,b\) by \(1/R\) and again write \(a,b\). Here the spectral radius is one and the desired squared factor norm is \(1/2\). Choose

\JSdisplay{\begin{gathered}[c]
I=(l,u),\quad 0<l<u<1/2,\\
I'=(1-u,1-l),\\ 
r=(l+u)/2,\qquad \delta=u-l .
\end{gathered}}
The four spectral projections of \(a,b\) for \(I,I'\) have equal trace. Identify them by partial isometries with \(e=1_I(b)\). In \(N=eMe\) denote the transported restrictions of \(b\) by \(W_0,W_1\) and those of \(a\) by \(P_0,P_1\), each in the order \(I,I'\). In this calculation \(1=e\).

\begin{lemma}\leavevmode\label{r327x3}\hypertarget{r327x3}{}\ignorespaces
The identifications can be chosen so that for \(S=P_0+P_1-W_0-W_1\) and an absolute constant \(L\) we have

\JSdisplay{S=dd^*-d^*d,\qquad \left\lVert d\right\rVert ^2\le L\delta .}
\end{lemma}

\begin{proof}
 First identify the two lower spectral intervals arbitrarily. Split each interval into equal cells of length less than \(\delta/8192\). Compare the spectral projections of equal trace. For \(W_1\) pair in reverse order with the cells of \(W_0\), and for \(P_1\) in the same order with those of \(P_0\). On each common block the operators being compared lie between the same cell bounds. Hence

\JSdisplay{\begin{aligned}[c]
\left\lVert W_1-(1-W_0)\right\rVert &<\delta/8192,\\
\left\lVert P_1-P_0-(1-2r)1\right\rVert &<\delta/8192 .
\end{aligned}}
The element \(S\) has normalized corner trace zero and \(\left\lVert S-2(P_0-r1)\right\rVert <\delta/2048\). The comparison operator \(2(P_0-r1)\) is uniform on \([-\delta,\delta]\). The quantile distance is at most the norm distance. Applying \hyperlink{r96x2}{Lemma~5.1} gives \(S=[D,C]\) with \(D=D^*\), \(C=-C^*\), \(\left\lVert D\right\rVert <2\), and \(\left\lVert C\right\rVert \le K_0\delta\). Reciprocal scaling from Section~\hyperlink{j125}{6.3} yields \(d\) with the asserted bound \(L=4K_0\).
\end{proof}

\runinheading{A unitary correction.} For \(\sqrt{L\delta}<1\) the operator \(F=1+d\) is invertible. Let \(V=F(F^*F)^{-1/2}\) be its unitary polar factor. Put

\JSdisplay{\begin{aligned}[c]
T&=r^2 1+F^*F-1,\\
VTV^*-T&=FF^*-F^*F=S .
\end{aligned}}
For \(\delta\downarrow0\) both \(\left\lVert V-1\right\rVert\) and \(\left\lVert T-r^2 1\right\rVert\) tend uniformly to zero. On each compact subinterval of \(0<r<1/2\), taking the mesh sufficiently small makes the following positive square roots well defined,

\JSdisplay{\begin{aligned}[c]
A&=VT^{1/2},\\
B&=(P_0-VTV^*)^{1/2},\\
C&=(W_0-T)^{1/2},\\
G&=(W_1-P_0+VTV^*)^{1/2}.
\end{aligned}}
The four radicands approach uniformly the scalar values \(r^2\), \(r(1-r)\), \(r(1-r)\), and \((1-r)^2\). The exact row and column equations are

\JSdisplay{\begin{aligned}[c]
A^*A+C^*C&=W_0,\\
B^*B+G^*G&=W_1,\\
AA^*+BB^*&=P_0,\\
CC^*+GG^*&=P_1 .
\end{aligned}}
For the last equation the sum on the left is \(W_0+W_1-P_0+S\).

\hypertarget{j328}{}
\topic{A sequence of exact critical pairs for the same element}
For \(0<\theta<\pi\) and the blocks of Section~\hyperlink{j327}{11.5} form in the common coordinates

\JSdisplay{\begin{gathered}[c]
Y=\begin{pmatrix}A&B\\ C&e^{\mathrm i\theta}G\end{pmatrix},\\
J=\begin{pmatrix}1&0\\0&-1\end{pmatrix},\\
X=Y/\sqrt2,\qquad W=JYJ/\sqrt2 .
\end{gathered}}
The off-diagonal entries cancel when adding the two initial products and likewise for the two final products. Section~\hyperlink{j327}{11.5} thus gives precisely the diagonal matrices with entries \(W_0,W_1\) and \(P_0,P_1\) respectively.

\runinheading{Why both norms remain critical.} Put \(c=\sqrt{r(1-r)}\). The scalar comparison matrix is

\JSdisplay{Y_\theta(r)=
\begin{pmatrix}r&c\\ c&e^{\mathrm i\theta}(1-r)\end{pmatrix}.}
We have \(\operatorname{Tr}(Y_\theta^*Y_\theta)=1\) for the ordinary matrix trace, and \(\det Y_\theta=r(1-r)(e^{\mathrm i\theta}-1)\ne0\). Both eigenvalues of \(Y_\theta^*Y_\theta\) are positive and sum to one. Thus \(\left\lVert Y_\theta(r)\right\rVert <1\). On every compact subinterval of \((0,1/2)\) the distance from one is uniformly positive. At \(\theta=0\) the matrix \(P(r)=Y_0(r)\) is the rank-one projection onto the unit vector \((\sqrt r,\sqrt{1-r})\).

Fix \(\varepsilon>0\) and \(\theta>0\) as above. Up to boundary points, partition \((0,1/2)\) into countably many compactly contained subintervals accumulating only at \(0\) and \(1/2\). Subdivide each finely enough that the square roots of Section~\hyperlink{j327}{11.5} exist and for each cell

\JSdisplay{\begin{gathered}[c]
\left\lVert Y-Y_\theta(r)\right\rVert <\varepsilon,\\
\left\lVert Y-Y_\theta(r)\right\rVert <1-\left\lVert Y_\theta(r)\right\rVert  .
\end{gathered}}
by the uniform estimates from Section~\hyperlink{j327}{11.5} and continuity of the positive square root. The missing boundary points have zero spectral projection. Transporting back and summing the \(X,W\) strongly over the orthogonal initial and final blocks gives two elements of \(pMq\). Their product sums are exactly \(b\) and \(a\). Both squared norms are at most \(1/2\), and \(\left\lVert b\right\rVert =1\) forces each to equal \(1/2\).

\runinheading{Approximating the entire curve.} In each pair of cells we have

\JSdisplay{\left\lVert Y-P(r)\right\rVert \le\varepsilon+\left|e^{\mathrm i\theta}-1\right| .}
Since \(Y\) and \(P(r)\) are contractions, \(Y^*Y/2\) and \(YY^*/2\) each lie within this distance of \(P(r)/2\). For the second factor the same estimate holds with \(JP(r)J/2\). On each side the comparison projections in the orthogonal sum have corner trace \(1/2\) because the two cells have equal size.

Choose \(\varepsilon,\theta\downarrow0\) and rescale the factors by \(\sqrt R\). This gives initial projections \(Q_{j,n}\) and final projections \(P_{j,n}\) of respective corner trace \(1/2\) with

\JSdisplay{\begin{aligned}[c]
\left\lVert B_{j,n}-tQ_{j,n}\right\rVert &\longrightarrow0,\\
\left\lVert C_{j,n}-tP_{j,n}\right\rVert &\longrightarrow0 .
\end{aligned}}
Let \(\eta_n\) be the maximum of the four norm errors. The combined errors of the two upper spectral sums are at most \(2s\eta_n\). Since on both comparison sides the total traces of the summands sum to \(t\), integration over the lower \(1-s\) trace share also gives \(2(1-s)\eta_n\). In fact,

\JSdisplay{\begin{aligned}[c]
&0\le U(s)-D_n(s)\\
&\quad{}\le 2\eta_n\min\{s,1-s\}.
\end{aligned}}
The projections may vary with \(n\). The construction applies to each embedding fixed at the outset.

\hypertarget{j329}{}
\topic{What nearly maximizing pairs imply about their products}
Again take the pair exact and critical with \(R=1/2\) and \(t=1/4\). Write \(\left\lVert X\right\rVert _{1,\sigma}=\sigma(\left|X\right|)\) and \(\left\lVert X\right\rVert _{2,\sigma}^2=\sigma(X^*X)\). Set

\JSdisplay{\Delta=R/8-D(1/2).}
\begin{theorem}\leavevmode\label{r329x2}\hypertarget{r329x2}{}\ignorespaces
The spectral sum at half trace determines exactly the distance of the two initial products from two scaled projections. Let \(\mathcal P\) be the set of projections \(P\in qMq\) with \(\sigma(P)=1/2\). Then

\JSdisplay{\min_{P_1,P_2\in\mathcal P}
\sum_{j=1}^2\left\lVert B_j-tP_j\right\rVert _{1,\sigma}=2\Delta .}
The same identity holds on the final side. Every sequence of exact critical pairs satisfying \(\Delta_n\to0\) also has

\JSdisplay{\begin{aligned}[c]
\left\lVert [B_{1,n},B_{2,n}]\right\rVert _{2,\sigma}
&\longrightarrow t^2\sqrt{2/15},\\
\left\lVert [C_{1,n},C_{2,n}]\right\rVert _{2,\sigma}
&\longrightarrow t^2\sqrt{2/15}.
\end{aligned}}
\end{theorem}

\begin{proof}
 For \(0\le B\le t1\) and \(P\in\mathcal P\) pairing with the contraction \(1-2P\) under the trace gives the lower bound

\JSdisplay{\left\lVert B-tP\right\rVert _{1,\sigma}
\ge \sigma(B)+t/2-2\sigma(PB).}
An upper spectral projection of \(B\) of trace \(1/2\) maximizes \(\sigma(PB)\) and attains equality. At an atom on the cut line take the required subprojection in the level corner. Summing over \(B_1,B_2\) gives \(2\Delta\).

Put \(F_j=B_j/t\), \(H=F_1+F_2-1\), and \(K=F_1-F_2\). Each optimal projection chosen above satisfies

\JSdisplay{\sigma(F_j(1-F_j))\le\left\lVert F_j-P_j\right\rVert _{1,\sigma}.}
blockwise by \(v(1-v)\le\min\{v,1-v\}\) for \(0\le v\le1\). With \(E_j=F_j(1-F_j)\) this gives

\JSdisplay{\begin{aligned}[c]
1-H^2-K^2&=2(E_1+E_2),\\
HK+KH&=2(E_2-E_1).
\end{aligned}}
Both right-hand sides have tracial norm at most \(4\Delta/t\). For \(\Delta_n\to0\) they also tend to zero in \(2\)-norm by their uniform operator-norm bound. Here \(H=b/t-1\) remains fixed and uniform on \([-1,1]\). From \(K_n^2\to1-H^2\) in tracial norm we obtain

\JSdisplay{\begin{aligned}[c]
\left\lVert HK_n\right\rVert _{2,\sigma}^2
&=\sigma(H^2K_n^2)\\
&\longrightarrow \tfrac13-\tfrac15=\tfrac{2}{15}.
\end{aligned}}
Now \([H,K_n]=2HK_n-(HK_n+K_nH)\) and \([B_{1,n},B_{2,n}]=-t^2[H,K_n]/2\). This proves the first commutator formula. For \(a\) use the same calculation.
\end{proof}

\runinheading{Operator norm in \(\mathcal Z\).} If an exact critical pair exists in \(\mathcal Z\), each \(B_j\) has full interval spectrum \([0,t]\) by Section~\hyperlink{j317}{11.2}. This still holds in the support corner since \(0\le B_j\le b\) and \(b\) is not invertible there. Thus for every projection \(P\) of corner trace \(1/2\) we have

\JSdisplay{\left\lVert B_j-tP\right\rVert \ge t/2=1/8 .}
since \(t/2\) belongs to the spectrum of \(B_j\) and has distance \(t/2\) from \(\{0,t\}\). The same holds for \(C_j\). This identifies the norm estimate at which the factor proof of Section~\hyperlink{j328}{11.5} fails on passage to \(\mathcal Z\).

\subsection{The sharp bound for commuting products}
\hypertarget{j330}{}
\topic{The smaller bound for commuting products}
\emph{Concerning \hyperlink{kern330}{Theorem M}.}\par
\begin{proof}
 For commuting initial products the joint spectral calculus gives random variables \(k=B_1/R\), \(f=B_2/R\), and \(v=b/R\) on one probability space, where \(v\) is uniform on \([0,1]\), \(k+f=v\), and \(0\le k,f\le1/2\). Given \(v\) the possible values of \(k\) lie between

\JSdisplay{\begin{aligned}[c]
L(v)&=(v-1/2)_+,\\ 
C(v)&=\min(v,1/2).
\end{aligned}}
For every convex function \(g\) the expression \(u\mapsto g(u)+g(v-u)\) is convex and has the same value at both endpoints. Thus pointwise \(g(k)+g(f)\le g(L)+g(C)\). The arithmetic mean of the distributions of \(L,C\) is the measure

\JSdisplay{m=\tfrac14\delta_0+1_{(0,1/2)}(y)\,dy
+\tfrac14\delta_{1/2}.}
For \(g(y)=(y-c)_+\) we have \(\Phi_k(s)\le sc+\sigma(g(k))\) and likewise for \(f\). Add before minimizing over \(c\). Denoting by \(\Phi_m\) the upper quantile sum of \(m\) we obtain

\JSdisplay{\Phi_k(s)+\Phi_f(s)\le 2\Phi_m(s).}
The decreasing quantile of \(m\) equals \(1/2\) on the first quarter, \(3/4-s\) on the two middle quarters, and zero on the final quarter. Integrating and subtracting \(s-s^2/2\) gives \(V\). For commuting final products apply the same calculation to \(a\).

\runinheading{Sharpness for scalar splits.} Let \(v\) be uniform on \([0,1]\). Take \(k_*(v)=C(v)\) on \([0,1/4]\cup[1/2,3/4]\) and \(k_*(v)=L(v)\) elsewhere. Put \(f_*(v)=v-k_*(v)\). Each \(y\in(0,1/2)\) away from the cuts occurs at exactly one of the two points \(y,y+1/2\) as a value of \(k_*\) and at the other as a value of \(f_*\). Each profile also has mass \(1/4\) at both zero and \(1/2\). Thus both have distribution \(m\) and their curve equals \(V(s)\) at \textbf{every} \(s\).

\runinheading{Continuous approximation.} Set \(0<\eta<1/8\). Replace the indicator of \([0,1/4]\cup[1/2,3/4]\) on intervals of length at most \(2\eta\) around its three jumps by a continuous selector \(\alpha_\eta\) with values in \([0,1]\). The continuous profiles

\JSdisplay{\begin{aligned}[c]
k_\eta&=\alpha_\eta C+(1-\alpha_\eta)L,\\
f_\eta(v)&=v-k_\eta(v)
\end{aligned}}
lie between \(L,C\) and converge in \(L^1([0,1])\) to \(k_*,f_*\). At \(v=1\) both equal \(1/2\).
\end{proof}

\hypertarget{j331}{}
\topic{The sharp bound for almost commuting products in the tracial factor}
\begin{theorem}\leavevmode\label{r331x0}\hypertarget{r331x0}{}\ignorespaces
Every sequence of exact critical pairs with \(\left\lVert [B_{1,n},B_{2,n}]\right\rVert _{2,\sigma}\to0\) satisfies

\JSdisplay{\sup_{0\le s\le1}(D_n(s)-RV(s))_+\longrightarrow0 .}
The corresponding hypothesis on the final side also suffices. For the same embedded \(h\) there is a sequence of exact critical pairs in \(pMq\) approximating \(RV\) uniformly with both product commutators tending to zero even in operator norm. Thus at half trace \(1/32\) is the best possible bound also for these sequences.
\end{theorem}

\runinheading{Upper bound.} First rescale by \(R=1\). If the assertion failed there would be a subsequence with \(s_n\to s\) and an excess bounded away from zero. Pass to a further subsequence on which the traces of all words in \(B_{1,n},B_{2,n}\) converge. Their limits define a tracial state on the noncommutative polynomials in two self-adjoint variables. In its GNS representation the variables \(G_1,G_2\) are positive operators with \(0\le G_j\le1/2\). The bounds follow from the inequalities in each term, also after left multiplication by \(P^*\) and right multiplication by \(P\) for any polynomial \(P\). The GNS vector is cyclic also for the right polynomial action. Since this commutes with the left action, the vector is separating for the von Neumann algebra generated on the left. The vanishing \(2\)-norm gives \([G_1,G_2]=0\). The moments of the sum remain those of the uniform distribution.

For each \(c\in[0,1/2]\) the traces of \((B_{j,n}-c)_+\) converge to those of \((G_j-c)_+\) by uniform polynomial approximation in the spectral variable. Convergence is uniform in \(c\) since as functions of \(c\) all these trace values are \(1\)-Lipschitz. Thus the minimum formula in Section~\hyperlink{j330}{11.6} gives \(\Phi_{B_{j,n}}(s_n)\to\Phi_{G_j}(s)\). The assumed excess contradicts Section~\hyperlink{j330}{11.6} for the limiting commuting pair.

\runinheading{Sharpness for the fixed element.} As in Section~\hyperlink{j185}{7.3} mix the uniformly continuous interior profiles of the commuting split from Section~\hyperlink{j330}{11.6} with the linear split $v/2$. This gives a strict norm margin on each compact cut. The cell argument there gives exact critical pairs whose four products approximate the respective continuous profiles in norm. Hence commutators tend to zero in norm on both sides. The profiles converge in $L^1$ to the extremal scalar split. The variational formula transfers convergence uniformly to the upper spectral sums.\par
\hypertarget{j332}{}
\topic{Exact product sums in the Jiang–Su algebra along the smaller curve}
\begin{theorem}\leavevmode\label{r332x0}\hypertarget{r332x0}{}\ignorespaces
For each original embedding there exist \(x_n,w_n\in\overline{a\mathcal Z b}\) with

\JSdisplay{\begin{gathered}[c]
x_n^*x_n+w_n^*w_n=b,\\
x_nx_n^*+w_nw_n^*=a,\\
\left\lVert x_n\right\rVert ^2=t,\qquad \left\lVert w_n\right\rVert ^2\longrightarrow t,\\
\sup_{0\le s\le1}\left|D_n(s)-RV(s)\right|\longrightarrow0 .
\end{gathered}}
The commutators of the two initial products and of the two final products tend to zero even in operator norm. A second sequence has equal norms at each step, with their squares tending to \(t\) and the same limiting curve.
\end{theorem}

\begin{proof}
 For \(0<\eta<1/8\) take the continuous splits \(k_\eta,f_\eta\) from Section~\hyperlink{j330}{11.6}. For \(-\eta\le u\le\eta\) define

\JSdisplay{\begin{aligned}[c]
k_{\eta,u}(v)&=(1-2\eta)k_\eta(v)+(\eta+u)v,\\
f_{\eta,u}(v)&=v-k_{\eta,u}(v).
\end{aligned}}
Both functions lie between zero and \(v\) and differ uniformly from \(k_\eta,f_\eta\) by at most \(2\eta\). Both profile maxima are at most \(1/2+\eta\). At the parameter endpoints we obtain exactly

\JSdisplay{\begin{aligned}[c]
\max k_{\eta,\eta}=\max f_{\eta,-\eta}&=1/2+\eta,\\
\max k_{\eta,-\eta}=\max f_{\eta,\eta}&=1/2-\eta .
\end{aligned}}
The upper values occur at \(v=1\). Apply \hyperlink{r177x0}{Lemma~7.1} to \(F_u(y)=Rk_{\eta,u}(y/R)\) with tolerance \(R\eta/4\). This gives norm-continuous exact pairs \(x_u,w_u\) in \(\overline{a\mathcal Z b}\). On the initial side their products are within this tolerance of \(Rk_{\eta,u}(b/R)\) and \(Rf_{\eta,u}(b/R)\), and on the final side the same holds with \(a\). The intermediate value theorem gives one parameter with \(\left\lVert x_u\right\rVert ^2=t\) and one with \(\left\lVert x_u\right\rVert ^2=\left\lVert w_u\right\rVert ^2\). In the first case

\JSdisplay{t\le\left\lVert w_u\right\rVert ^2\le t+5R\eta/4 .}
In the second the same bounds hold for both squared norms. The lower bounds follow from \(\left\lVert b\right\rVert =2t\).

On each side the profiles commute. Operator-norm approximation therefore gives actual product commutators of norm \(O(R^2\eta)\) on both sides. For the spectral sums the variational formula in Section~\hyperlink{j310}{11.1} gives

\JSdisplay{\sup_s\left|\Phi_G(s)-\Phi_H(s)\right|\le\left\lVert G-H\right\rVert _{1,\sigma}.}
Uniform distribution of \(b/R\) makes the tracial norm error between scalar profiles their ordinary \(L^1\) error. This tends to zero for both parameter choices. Section~\hyperlink{j330}{11.6} gives \(D_n\to RV\) uniformly once \(\eta\downarrow0\).
\end{proof}

\clearpage\section{Auxiliary constructions and quantitative lemmas}\label{th12}
We give the matrix and module calculations used in the main text, with the corners, supports, and normalizations for each local equation.

\subsection{Hereditary matrix models and small corrections}
\hypertarget{j14}{}
\topic{The hereditary matrix model and the matrix lemma}
For the uniformly distributed element the Cuntz class calculation gives the following explicit matrix algebra.

For the fixed uniformly distributed element in particular,

\JSdisplay{\operatorname{her}(\left\lvert h\right\rvert )\ \cong\
M_{14}\!\left(\operatorname{her}\!\left(
       \left(h-\tfrac37\,1\right)_+\right)\right).}
\smalltopic{The matrix decomposition and the theorem of Ng and Robert}
Let \(h\ne0\). Since \(\mathcal Z\) has no nontrivial projections, \(\sigma(h)\) is an interval. Faithfulness of \(\tau\) forces the spectrum to meet both signs. In particular positive spectral values of \(\left\lvert h\right\rvert\) accumulate at zero. In the Cuntz semigroup \cite{bassi},

\JSdisplay{\begin{gathered}[c]
\operatorname{Cu}(\mathcal Z)=\mathbb N_0\sqcup(0,\infty],\\
d_\tau(a)=\tau^{**}\!\left(1_{(0,\infty)}(a)\right).
\end{gathered}}
The class of \(\left\lvert h\right\rvert\) belongs to the real part and is determined there by \(r=d_\tau(\left\lvert h\right\rvert )\). Indeed, each sufficiently small positive spectral cut strictly decreases \(d_\tau\), which is impossible for a compact class. Choose \(b\in\mathcal Z_+\) with noncompact class \(r/14\). For instance, take a coordinate in \(\mathcal Z\) uniform on \([0,1]\) and cut it at \(1-r/14\). In the uniform case \(r=1\) and \(b=(h-3\,1/7)_+\) meets the requirement.

Taking \(E_a=\overline{a\mathcal Z}\) as a right Hilbert module, stable rank one and Coward–Elliott–Ivanescu \cite[Theorem~3]{coward-elliott-ivanescu} give

\JSdisplay{\begin{aligned}[c]
[\left\lvert h\right\rvert ]&=14[b],\qquad E_{\left\lvert h\right\rvert }\cong E_b^{\oplus14},\\
\operatorname{her}(\left\lvert h\right\rvert )&=\mathcal K(E_{\left\lvert h\right\rvert })\cong M_{14}(B),\\
B&=\operatorname{her}(b).
\end{aligned}}
The element \(h\) belongs to \(\operatorname{her}(\left\lvert h\right\rvert )\). Let \(T=(T_{jk})\) denote its image. Every bounded positive trace \(\omega\) on \(\operatorname{her}(\left\lvert h\right\rvert )\) is a multiple of \(\tau\) restricted to this subalgebra. By fullness of \(\left\lvert h\right\rvert\) there exist finitely many \(v_l\in\overline{\left\lvert h\right\rvert \mathcal Z}\) with \(\sum_l v_l^*v_l=1\). The extension is

\JSdisplay{\widetilde\omega(a)=\sum_l\omega(v_l a v_l^*)\qquad(a\in\mathcal Z).}
Inserting \(\sum_l v_l^*v_l\) between factors proves traciality. For \(a\ge0\) in the hereditary subalgebra, \(v_l a^{1/2}\) belongs to it as well. Cyclicity gives \(\widetilde\omega(a)=\omega(a)\). Uniqueness of the trace on \(\mathcal Z\) proves the assertion. In particular, for every bounded positive trace \(\sigma\) on \(B\),

\JSdisplay{\sigma\!\left(\sum_{j=1}^{14}T_{jj}\right)
=(\operatorname{Tr}_{14}\otimes\sigma)(T)=0.}
The algebra \(B\) is simple and as a full hereditary subalgebra is Morita equivalent to \(\mathcal Z\). Its Cuntz semigroup is almost unperforated and almost divisible. It has strict comparison by traces and one-point primitive spectrum. By Ng and Robert \cite[Theorem~4.10]{ng-robert} the element \(\sum_jT_{jj}\) is an exact sum of seven ordinary commutators in \(B\) with a uniform bound on the sum of norm products. By the universal trace characterization in \cite[Section~2]{ng-robert}, vanishing on bounded traces suffices.

For \(u=u_0+i u_1\) and \(v=v_0+i v_1\) with self-adjoint parts we have

\JSdisplay{\operatorname{Re}[u,v]=i[u_0,v_1]+i[u_1,v_0].}
Since the diagonal sum is self-adjoint, \(T\) satisfies the hypothesis of the following matrix lemma for \(n=14\). For \(h=0\) take both factors zero.

\smalltopic{A matrix lemma with factors in the nonunital algebra}
Let \(B\) be an arbitrary \(C^*\)-algebra and let \(T=T^*\in M_n(B)\). Suppose

\JSdisplay{\begin{gathered}[c]
\sum_jT_{jj}=\sum_j i[p_j,q_j],\\
p_j,q_j\in B_{\mathrm{sa}},\quad 1\le j\le n .
\end{gathered}}
Set \(s_0=0\) and \(s_j=\sum_{k=1}^j(T_{kk}-i[p_k,q_k])\), so \(s_n=0\). Allow only the following nonzero entries of \(V\in M_n(B)\),

\JSdisplay{\begin{gathered}[c]
V_{j,j+1}=\bigl((s_j)_+\bigr)^{1/2},\\
V_{j+1,j}=\bigl((s_j)_-\bigr)^{1/2}.
\end{gathered}}
Then \(\Gamma(V)_{jj}=s_j-s_{j-1}\). Thus the self-adjoint remainder matrix \(K=T-\Gamma(V)\) has diagonal \(K_{jj}=i[p_j,q_j]\).

In the unitization choose \(D_j=p_j+\lambda_j1\) with real \(\lambda_j\) so that successive spectra are separated by at least one from left to right. Write \(D=\operatorname{diag}(D_1,\ldots,D_n)\). Define the self-adjoint matrix \(Y\in M_n(B)\) by

\JSdisplay{\begin{aligned}[c]
Y_{jj}&=q_j,\\
Y_{jk}&=i\int_0^\infty e^{tD_j}K_{jk}e^{-tD_k}\,dt\\
(j&<k),\\
Y_{kj}&=Y_{jk}^* \qquad (j<k).
\end{aligned}}
The integrand has norm at most \(e^{-t}\left\lVert K_{jk}\right\rVert\). Differentiation under the integral gives \(K=i[D,Y]\). To obtain both factors in \(M_n(B)\) use the real cube root \(S\) of \(Y\) and put

\JSdisplay{\begin{aligned}[c]
S&=\operatorname{sgn}(Y)\left\lvert Y\right\rvert ^{1/3},\\
L&=DS^2+SDS+S^2D,\\
[L,S]&=[D,S^3]=[D,Y].
\end{aligned}}
The function defining \(S\) is continuous and vanishes at zero. Thus \(S\) and \(L\) belong to \(M_n(B)_{\mathrm{sa}}\). For \(W=(L-iS)/\sqrt2\) we obtain \(K=\Gamma(W)\) and hence \(T=\Gamma(V)+\Gamma(W)\).

For the norm bound normalize \(\left\lVert T\right\rVert =1\). The diagonal sum has norm at most \(n\). By reciprocal rescaling the seven pairs from \cite{ng-robert} can be chosen with individual norms bounded in terms of \(n\) and the constant from \cite{ng-robert}. This then also holds for \(p_j,q_j\) and \(s_j\). Take \(\lambda_j=j(1+2\max_k\left\lVert p_k\right\rVert )\). The integral bounds \(\left\lVert Y_{jk}\right\rVert\) by \(\left\lVert K\right\rVert\). Thus at fixed \(n=14\) the quantities \(\left\lVert V\right\rVert ,\left\lVert S\right\rVert ,\left\lVert L\right\rVert\) are uniformly bounded. Rescaling the factors by \(\sqrt{\left\lVert T\right\rVert }\) gives the homogeneous estimate.

\hypertarget{j15}{}
\topic{A block formula with a small exact correction}
\smalltopic{A block formula with an exact correction}
Put \(b=h_-\) and \(B=\operatorname{her}(b)\). Section~\hyperlink{j8}{4.1} gives an element \(v\) with \(vv^*=h_+\), \(c=v^*v\in B\), \(s(c)=s(b)\), and arbitrarily small \(\left\lVert c-b\right\rVert\). The polar decomposition of \(v\) identifies the Hilbert modules for \(b\) and \(h_+\). Since these summands are orthogonal,

\JSdisplay{\begin{gathered}[c]
\operatorname{her}(\left\lvert h\right\rvert )\cong M_2(B),\\
h\longleftrightarrow
\begin{pmatrix}c&0\\0&-b\end{pmatrix}.
\end{gathered}}
We have \(\tau(c)=\tau(b)\). Apply Section~\hyperlink{j14}{12.1} to \(c-b\in\mathcal Z\). The factors \(d,e\) lie in \(\operatorname{her}(\left\lvert c-b\right\rvert )\subset B\) and satisfy

\JSdisplay{\begin{gathered}[c]
c-b=\Gamma(d)+\Gamma(e),\\
\left\lVert d\right\rVert ^2+\left\lVert e\right\rVert ^2\le C\left\lVert c-b\right\rVert <\varepsilon .
\end{gathered}}
With \(P=(c+d^*d)^{1/2}\) the required factors in these coordinates are

\JSdisplay{z=\begin{pmatrix}0&P\\d&0\end{pmatrix},
\qquad w=\begin{pmatrix}0&0\\0&e\end{pmatrix}.}
Direct multiplication gives

\JSdisplay{\begin{gathered}[c]
\Gamma(z)=
\begin{pmatrix}c&0\\0&\Gamma(d)-c\end{pmatrix},\\
\Gamma(z)+\Gamma(w)=
\begin{pmatrix}c&0\\0&-b\end{pmatrix}.
\end{gathered}}
We have \(\left\lVert z\right\rVert ^2\le\left\lVert c\right\rVert +\left\lVert d\right\rVert ^2\) and \(\left\lVert c\right\rVert =\left\lVert h_+\right\rVert =1/2\). The lower bound follows from \(\left\lVert \Gamma(x)\right\rVert \le\left\lVert x\right\rVert ^2\). Moreover, \(z\) is at distance at most \(\left\lVert d\right\rVert\) from the square-zero factor with upper right block \(c^{1/2}\) and zero elsewhere, by \(\left\lVert P-c^{1/2}\right\rVert \le\left\lVert d\right\rVert\).

The proof also holds for symmetric trace measure with \(\left\lVert h\right\rVert\) in place of \(1/2\). Then \(h\) and \(-h\) have the same distribution, and the uniqueness theorem for interval embeddings \cite[Theorem~2.1]{rordam} again gives the approximate unitary equivalence used in Section~\hyperlink{j8}{4.1}.

\hypertarget{j49}{}
\topic{A four-by-four test for absorbing the given correction}
Retain \(c,b,d,e\) and \(k=c-b=\Gamma(d)+\Gamma(e)\) from Section~\hyperlink{j48}{6.7}. We test factorization for the chosen correction factors of \(h\). For \textbf{every} \(v\in B\) define

\JSdisplay{Z(v)=\begin{pmatrix}
0&(c+v^*v)^{1/2}\\v&0
\end{pmatrix}.}
Direct multiplication gives the exact remainder equation

\JSdisplay{\Gamma(Z(v))-h
=\operatorname{diag}(0,\Gamma(v)-k).}
\begin{theorem}\leavevmode\label{r49x4}\hypertarget{r49x4}{}\ignorespaces
For \(v\) in the complex linear span of the two chosen correction factors \(d,e\), sixteen scalar traces decide the equation \(\Gamma(Z(v))=h\).

Write \(d_1=d\) and \(d_2=e\). On the four-dimensional real space \(\mathcal H_2\) of Hermitian two-by-two matrices with inner product \(\operatorname{Tr}(ST)\) put

\JSdisplay{L(S)=\sum_{i,j=1}^2 S_{ij}[d_i,d_j^*] .}
Fix a real orthonormal basis \(F_1,\ldots,F_4\) of \(\mathcal H_2\). Put \(S_j=L(F_j)\) and \(G_{ij}=\tau(S_i S_j)\). The trace here is the original normalized trace restricted to \(B\). The Gram matrix \(G\) is real and positive semidefinite. We have

\JSdisplay{\begin{gathered}[c]
\det G=0\\
\Longleftrightarrow\\
\exists\,v\in\mathbb C d+\mathbb C e:
\quad h=\Gamma(Z(v)).
\end{gathered}}
At \(\det G=0\) the element \(Z(v)\) is a single factor \textbf{in \(\mathcal Z\)}. We can achieve \(\left\lVert v\right\rVert ^2\le2(\left\lVert d\right\rVert ^2+\left\lVert e\right\rVert ^2)\). 
\end{theorem}
For the embedding fixed at the outset no choice of correction with vanishing determinant has yet been established.

\smalltopic{Recovering the coefficients from the Gram matrix}
We have \(L(I_2)=k\). For \(v=\xi_1d+\xi_2 e\) we have \(\Gamma(v)=L(\xi\xi^*)\), where \(\xi\) is a complex column vector. Faithfulness of the trace identifies \(\ker G\) in basis coordinates precisely with \(\ker L\).

If \(L(\xi\xi^*)=L(I_2)\), the nonzero matrix \(I_2-\xi\xi^*\) belongs to the kernel. Conversely, let \(T=T^*\ne0\) lie in the kernel and let \(\lambda\) be an eigenvalue of \(T\) of largest absolute value. Then

\JSdisplay{M_0=I_2-T/\lambda\ge0,\quad
\operatorname{rank}M_0\le1 .}
The remaining eigenvalue of \(M_0\) belongs to \([0,2]\). Write \(M_0=\xi\xi^*\), taking \(\xi=0\) at rank zero. We have \(L(M_0)=k\) and \(\left\lVert \xi\right\rVert ^2\le2\). Cauchy–Schwarz gives the stated norm bound. By the remainder equation both factors lie in the original hereditary subalgebra of \(\mathcal Z\).

\runinheading{The exact remainder at \(\det G>0\).} Identify \(\mathcal H_2\) with \(\mathbb R^4\) using the same basis. For \(z\in\mathbb C^2\), \(\left\lVert z\right\rVert =1\), let \(P_z=zz^*\). Then

\JSdisplay{\begin{aligned}[c]
D&=\min_{v\in\mathbb C d+\mathbb C e}
       \left\lVert h-\Gamma(Z(v))\right\rVert _{2,\tau},\\
D^{-2}&=\max_{\left\lVert z\right\rVert =1}
       \langle P_z,G^{-1}P_z\rangle .
\end{aligned}}
\smalltopic{Distance to the positive matrices of rank at most one}
For \(T\in\mathcal H_2\) we have \(\left\lVert L(T)\right\rVert _{2,\tau}^2=\langle T,GT\rangle\). Every positive matrix \(M_0\) of rank at most one has a unit vector \(z\) in its kernel. From \(\langle P_z,I_2-M_0\rangle=1\), Cauchy–Schwarz with \(G\) and \(G^{-1}\) gives the lower distance bound.

For the reverse bound choose a maximizing projection \(P\) and put \(L_0=\langle P,G^{-1}P\rangle\). Every rank-one projection \(Q\) satisfies \(\left\lvert \langle Q,G^{-1}P\rangle\right\rvert \le L_0\), again by Cauchy–Schwarz and maximality. Hence \(I_2-G^{-1}P/L_0\) is positive. Its expectation on \(P\) is zero, so it has rank at most one. This matrix attains the distance \(L_0^{-1/2}\). The optimization here is over the specified complex span.

\runinheading{Exact absorption outside the linear span.} Now let \(B\) be a \(C^*\)-algebra, and let \(a=dd^*\) and \(ee^*\in\operatorname{her}_B(a)\). Suppose the three supports of \(a,d^*d,e^*e\) in \(B^{**}\) are pairwise orthogonal. For the polar decomposition \(d=a^{1/2}V\) put

\JSdisplay{x=(a+ee^*)^{1/2}V,\qquad y=V^*e .}
Then \(x,y\) belong to \(B\), and for \(v=x+y\) we have

\JSdisplay{v^3=0,\qquad \Gamma(v)=\Gamma(d)+\Gamma(e).}
If the correction factors of Section~\hyperlink{j48}{6.7} satisfy these support conditions then \(h=\Gamma(Z(v))\) in \(\mathcal Z\).

\smalltopic{Proof and example in the Jiang–Su algebra}
Let \(p,q,r\) be the three supports in the indicated order. The polar factor \(V\) has final support \(p\) and initial support \(q\). For \(a_n=a(a+1/n)^{-1}\) we have \(a_n V\in B\) by functional calculus at \(d\). The \(a_n\) form an approximate unit for \(\operatorname{her}_B(a)\). Thus \((a+ee^*)^{1/2}V=\lim_n (a+ee^*)^{1/2}a_nV\in B\) and \(V^*e=\lim_n (a_nV)^*e\in B\). Here \(a_n e\to e\) since \(ee^*\in\operatorname{her}_B(a)\).

The two factors belong to \(pB^{**}q\) and \(qB^{**}r\). All mixed products with the adjoint vanish. We have \(xx^*=a+ee^*\), \(x^*x=V^*(a+ee^*)V\), \(yy^*=V^*ee^*V\), and \(y^*y=e^*e\). This gives the formula and, since \(p,q,r\) are pairwise orthogonal, also \(v^3=0\).

An example lies in the building block \(Z_{2,3}\subset\mathcal Z\). Write \(E_{ij}=1_2\otimes e_{ij}\) and choose \(0\le f\in C_c((0,1))\) and \(f\ne0\). Set \(d=f E_{12}\) and \(e=f E_{13}\). The four image directions of \(L\) are linearly independent. On each fiber with \(f>0\) the two diagonal directions \(E_{11}-E_{22}\) and \(E_{11}-E_{33}\) and the two real Hermitian directions at position \((2,3)\) give four independent matrices. Nevertheless,

\JSdisplay{\begin{gathered}[c]
v=f(\sqrt2 E_{12}+E_{23}),\\
\Gamma(v)=\Gamma(d)+\Gamma(e).
\end{gathered}}
Scaling \(f\) and taking a short support interval make both corrections arbitrarily small in norm and support trace. Thus \(\det G>0\) occurs already for arbitrarily small corrections that one additional matrix entry combines exactly.

\subsection{Columns with zero compression and matrix amplifications}
\hypertarget{j18}{}
\topic{A vanishing compression after matrix amplification}
We consider $T=h^{\oplus n}\in M_n(\mathcal Z)$ and its compression to a column. The size $n$ in the auxiliary argument is chosen from the trace measure.

\smalltopic{A column with zero compression and an invertible adjacent entry}
Write \(A=\mathcal Z\) and use on \(M_n(A)\) the trace \(\Theta=\operatorname{Tr}_n\otimes\tau\) with \(\Theta(1_n)=n\). The proof holds for every \(T=T^*\in M_n(A)\) satisfying

\JSdisplay{\begin{aligned}[c]
\Theta(T)&=0,\\
d_\Theta(T_+)&>1,\qquad d_\Theta(T_-)>1 .
\end{aligned}}
For \(T=h^{\oplus n}\) the two dimension values are \(n\mu_+\) and \(n\mu_-\). Choose \(\delta>0\) small enough that \(d_\Theta((\pm T-\delta 1_n)_+)>1\) for both signs. In the uniform case \(n=3\) it suffices to take \(\delta=1/12\). Both dimension values of the cut are then \(5/4\).

By strict comparison in \(\operatorname{Cu}(\mathcal Z)\) \cite{bassi,rordam} each cut dominates the projection \(e_{11}\). Thus there are columns \(v_\pm\in M_{n,1}(A)\) with

\JSdisplay{\begin{aligned}[c]
v_\pm^*v_\pm&=1,\\
v_\pm v_\pm^*&\in\operatorname{her}\bigl((\pm T-\delta 1_n)_+\bigr).
\end{aligned}}
Indeed, for a cut \(g\) choose a column \(x\) with \(\left\lVert x^*gx-1\right\rVert <1/2\) and normalize \(g^{1/2}x\) by right multiplication by \((x^*gx)^{-1/2}\). The supports of the two cuts are orthogonal and reduce \(T\). Put

\JSdisplay{\begin{aligned}[c]
a_\pm&=\pm v_\pm^*Tv_\pm\ \ge\ \delta\,1,\\
k&=a_+^{-1}+a_-^{-1},\\
v&=\left(v_+a_+^{-1/2}+v_-a_-^{-1/2}\right)k^{-1/2}.
\end{aligned}}
The mixed products vanish. In particular,

\JSdisplay{\begin{gathered}[c]
v^*v=1,\qquad v^*Tv=0,\\
b=(v^*T^2v)^{1/2}\ge\delta\,1 .
\end{gathered}}
Now \(u=Tv b^{-1}\) is a unit column orthogonal to \(v\), and \(Tv=ub\). The complementary projection of \(uu^*+vv^*\) has unnormalized trace \(n-2\). Since projection classes in \(\mathcal Z\otimes\mathcal K\) are determined by their integer trace \cite{bassi}, the columns \(u,v\) extend to the first two columns of a unitary \(U\in\mathcal U(M_n(A))\). For \(G=U^*TU\) we have

\JSdisplay{G_{12}=b,\qquad G_{j2}=0\quad(j\ne1).}
\smalltopic{A commutator from the self-adjoint sum of diagonal entries}
Put \(S=\operatorname{diag}(1,b^{-1},1,\ldots,1)\) and \(K=S^{-1}GS\). Since \(G_{22}=0\), all diagonal entries are preserved. Thus

\JSdisplay{\begin{aligned}[c]
K_{12}&=1,\quad K_{j2}=0\quad(j\ne1),\\
g&=\sum_j K_{jj}=g^*,\\
\tau(g)&=\Theta(T)=0.
\end{aligned}}
Section~\hyperlink{j14}{12.1} gives \(g=\Gamma(t_1)+\Gamma(t_2)\) in \(A\). We give the similarities placing these two values on the diagonal. The order of the entries is essential. Write \(E_{ij}(a)\) for the matrix with single entry \(a\) at position \((i,j)\). Put

\JSdisplay{\begin{aligned}[c]
L&=\sum_{j=3}^n E_{j1}(1),\\
R&=(1+L)K(1-L),\\
N&=\sum_{j=3}^n E_{2j}(R_{jj}),\\
H&=(1+N)R(1-N).
\end{aligned}}
We have \(L^2=N^2=0\). The scalar similarity preserves the sum of all diagonal entries and gives \(R_{12}=R_{j2}=1\) for \(j\ge3\). The second similarity gives

\JSdisplay{\begin{aligned}[c]
H_{12}&=1,\qquad H_{jj}=0\quad(j\ge3),\\
H_{11}&=R_{11},\qquad H_{22}=R_{22}+\sum_{j=3}^n R_{jj}.
\end{aligned}}
Thus for \(P=E_{21}(\Gamma(t_1)-H_{11})\) the matrix \(F=(1-P)H(1+P)\) has diagonal

\JSdisplay{\begin{gathered}[c]
F_{11}=\Gamma(t_1),\qquad F_{22}=\Gamma(t_2),\\
F_{jj}=0\quad(j\ge3).
\end{gathered}}
The matrix argument of Marcoux in \cite[Lemma~2.3]{cui-ma} gives a single commutator. Explicitly put \(t_j=0\) for \(j\ge3\), \(D_j=\operatorname{Re}t_j+\lambda_j1\), and \(Y_{jj}=-2i\operatorname{Im}t_j\). Choose the real \(\lambda_j\) so that the spectral intervals of the \(D_j\) are pairwise disjoint and strictly ordered. For \(j\ne k\) the equation

\JSdisplay{D_jY_{jk}-Y_{jk}D_k=F_{jk}}
is uniquely solvable. For \(j<k\) its solution is \(-\int_0^\infty e^{sD_j}F_{jk}e^{-sD_k}\,ds\), and for \(j>k\) the corresponding solution is \(\int_0^\infty e^{-sD_j}F_{jk}e^{sD_k}\,ds\). Thus \(F=[\operatorname{diag}(D_j),Y]\). Transport back through the stated similarities proves the theorem. The first factor can even be chosen similar to a self-adjoint element.

\runinheading{Why this construction needs three copies.} If for \(T=\operatorname{diag}(h,h)\) there were a unit column \(v\) with \(v^*Tv=0\) and invertible \(b=(v^*T^2v)^{1/2}\), then \(Tv b^{-1}\) and \(v\) would already form a unitary basis since their range projections together have full trace. In this basis \(T\) would have the invertible form

\JSdisplay{\begin{pmatrix}a&b\\b&0\end{pmatrix}^{-1}
=\begin{pmatrix}0&b^{-1}\\b^{-1}&-b^{-1}ab^{-1}\end{pmatrix}.}
contrary to \(0\in\sigma(h)\). Section~\hyperlink{j19}{12.2} treats two identical copies using another change of basis.

\runinheading{Consequence for the element with the finite-stage obstruction.} Fix \(h=\iota(H)\) from Section~\hyperlink{j12}{3.4} and \(D=\iota(Z_{2,3})\). Let \(B\supseteq D\) be a unital dimension-drop building block in \(\mathcal Z\) of matrix size \(d\). Put \(\mathcal B=M_3(B)\) and \(\mathcal D=M_3(D)\). In every factorization \(h^{\oplus3}=[X,Y]\) from the theorem,

\JSdisplay{\begin{aligned}[c]
\operatorname{dist}(X,\mathcal B)\operatorname{dist}(Y,\mathcal B)
&\ge \frac{1}{64d^4},\\
\operatorname{dist}(X,\mathcal D)\operatorname{dist}(Y,\mathcal D)
&\ge \tfrac14 .
\end{aligned}}
since the normalized fiber trace of \(h^{\oplus3}\) in \(M_3(B)\) on every fiber is that of \(h\) in \(B\). The state extension argument from Section~\hyperlink{j16}{3.4} applies verbatim to the amplified fiber evaluation. Thus this fixed example admits a single commutator in the matrix norm closure although neither factor can belong to such a finite later stage.

\hypertarget{j20}{}
\topic{The trace measure condition for two copies}
\begin{theorem}\leavevmode\label{r20x0}\hypertarget{r20x0}{}\ignorespaces
Let \(T=T^*\in M_2(\mathcal Z)\) have nondegenerate interval spectrum \([a,b]\) and trace measure \(\mu\) with respect to \(\rho=\operatorname{tr}_2\otimes\tau\). Then

\JSdisplay{\begin{gathered}[c]
\rho(T)=0,\qquad
\mu(\{\lambda\})<\tfrac12\quad(\lambda\in\mathbb R)\\
\Longrightarrow\quad T=[X,Y]
\quad\bigl(X,Y\in M_2(\mathcal Z)\bigr).
\end{gathered}}
\end{theorem}

The more general compression statement is proved in the matrix model.

\smalltopic{A matrix model with the prescribed trace measure}
Let \(F(x)=\mu((-\infty,x])\) and let \(Q:[0,1]\to[a,b]\) be the nondecreasing quantile function with \(Q(0)=a\) and \(Q(1)=b\). Full support of \(\mu\) makes \(Q\) continuous even in the presence of atoms. For \(m=Q(1/2)\) put

\JSdisplay{\alpha=2F(m)-1,\qquad \beta=2F(m-).}
Then \(0\le\alpha<\beta\le1\) since \(\beta-\alpha=1-2\mu(\{m\})\). The intervals \((a,m)\) and \((m,b)\) are nonempty. Moreover,

\JSdisplay{\left\lvert m\right\rvert <\min(-a,b).}
For example, at \(m\ge0\) and \(m\ge-a\) the integral of \(x\) against \(\mu\) would be strictly greater than \((m+a)/2\ge0\) since at least half the mass lies at or above \(m\) and \((m,b)\) has positive mass. For \(m\le0\) the opposite bound follows by changing sign.

Choose four distinct \(s_j\) between these bounds with \(\mu(\{s_j\})=\mu(\{-s_j\})=0\). Set

\JSdisplay{\begin{aligned}[c]
u_j&=2F(s_j)-1\in(\alpha,1),\\
v_j&=2F(-s_j)\in(0,\beta).
\end{aligned}}
For \(j=5,6\) repeat the first pair. For each parameter \(w\) among the twelve numbers construct a continuous function \(\phi_w\) on \([0,1]\). It preserves Lebesgue measure, vanishes at both ends, and satisfies \(\phi_w(\delta)=w\) for a common \(\delta>0\). Choose

\JSdisplay{\delta<\min_w\{w,1-w\},\qquad 2\delta<\beta-\alpha .}
Let \(\ell_w\) be the polygonal line through \((0,0),(w,\delta),(1,2\delta)\) and \(r_w(x)=1-x+\ell_w(x)\). The slopes of \(\ell_w\) lie between zero and one, so \(r_w\) is strictly decreasing. Use \(\ell_w^{-1}\) on \([0,2\delta]\) and \(r_w^{-1}\) on \([2\delta,1]\) as the branches of \(\phi_w\). The preimage of \([0,x]\) has length

\JSdisplay{\ell_w(x)+1-r_w(x)=x .}
Pairing \(u=\phi_{u_j}(t)\) and \(v=\phi_{v_j}(t)\) always avoids simultaneous occurrence of \(u\le\alpha\) and \(v\ge\beta\). On \([0,\delta]\) we have \(v<\beta\), and on \([\delta,2\delta]\) we have \(u>\alpha\). On the decreasing branch \(\left\lvert u-v\right\rvert \le2\delta\) by the formula for \(r_w\). Therefore the functions

\JSdisplay{\begin{aligned}[c]
f_{+,j}(t)&=Q\!\left(\frac{1+\phi_{u_j}(t)}2\right),\\
f_{-,j}(t)&=Q\!\left(\frac{\phi_{v_j}(t)}2\right)
\end{aligned}}
are strictly ordered, \(f_{+,j}>f_{-,j}\). Equality could occur only at the common value \(m\) and would require precisely \(u\le\alpha\) and \(v\ge\beta\).

Consider \(D=Z_{2,3}\) with its standard trace and a trace-preserving embedding in \(\mathcal Z\) as in \cite{rordam}. The diagonal matrices \(F_\pm=\operatorname{diag}(f_{\pm,1},\ldots,f_{\pm,6})\) belong to \(D\) since they are scalar at both endpoints. Put

\JSdisplay{\begin{aligned}[c]
A_0&=(F_++F_-)/2,\\
C_0&=(F_+-F_-)/2\ \ge\ c_0\,1,\\
T_0&=\begin{pmatrix}A_0&C_0\\ C_0&A_0\end{pmatrix}.
\end{aligned}}
Here \(c_0>0\) by strict ordering of all six pairs of functions on the compact interval. Measure preservation of both branches gives trace measure precisely \(\mu\) for \(T_0\). After affine normalization to \([0,1]\), references \cite{bassi,robert-santiago} give approximate unitary equivalence to \(T\) as in Section~\hyperlink{j19}{12.2}. Even with atoms, the trace value determines the class of each nontrivial spectral cut since the full spectrum is an interval.

On the interior fiber at \(t=\delta\) the first four pairs of eigenvalues are \((s_j,-s_j)\). Extend a pure vector state of this \(M_6\) fiber of \(D\) to a pure state on \(\mathcal Z\). The restriction of its irreducible GNS representation to \(D\) contains a copy of the fiber representation. There take \(\eta\) to be the normalized sum of the first four coordinate vectors. On their span \(A_0=0\) and \(C_0=\operatorname{diag}(s_1,\ldots,s_4)\). Thus all hypotheses of the vector argument in Section~\hyperlink{j19}{12.2} hold and give \(T=[X,Y]\).

\runinheading{Sharpness of the atom bound for the change of basis.} Let \(C\) be the upper off-diagonal entry of a unitary conjugate of \(T\) and let \(\gamma=\left\lVert C^{-1}\right\rVert ^{-1}>0\). For every \(\lambda\in\mathbb R\) and \(0<r<\gamma\) we have

\JSdisplay{\mu([\lambda-r,\lambda+r])\le\tfrac12 .}
Let \(R=U^*TU\) denote the conjugate in question. In the finite von Neumann algebra of the trace put \(P=1_{[\lambda-r,\lambda+r]}(R)\) and \(q=e_{22}\). On the range of \(q\) the first coordinate gives \(\left\lVert (R-\lambda)\xi\right\rVert \ge\gamma\left\lVert \xi\right\rVert\). On the range of \(P\) we have \(\left\lVert (R-\lambda)\xi\right\rVert \le r\left\lVert \xi\right\rVert\). Thus \(P\wedge q=0\) and \(\rho(P)\le1-\rho(q)=1/2\). Since every point of the nondegenerate interval belongs to the support of \(\mu\), this forces \(\mu(\{\lambda\})<1/2\) for every \(\lambda\). The necessity concerns invertibility of the off-diagonal entry.

For Lebesgue trace measure on \([-1/2,1/2]\) the largest possible lower norm bound for this entry can be computed exactly. With \(\min\sigma(\left\lvert C\right\rvert )=0\) for a singular entry we have

\JSdisplay{\sup_{U\in\mathcal U(M_2(\mathcal Z))}
\min\sigma\!\left(\left\lvert(U^*TU)_{12}\right\rvert\right)
=\tfrac14 .}
The interval bound at \(\lambda=0\) gives \(\le1/4\). Conversely, take \(x\in\mathcal Z\) uniform on \([0,1]\). The matrix with both diagonal entries \((x-\tfrac12\,1)/2\) and both off-diagonal entries \(\tfrac14\,1\) has the same trace measure as \(T\). Its eigenvalue branches are \(x/2\) and \((x-1)/2\). Again \cite{robert-santiago} gives unitary conjugates of \(T\) arbitrarily close to this model.

\runinheading{Why passage back to one copy hits the threshold exactly.} For uniformly distributed \(h\in\mathcal Z\) Section~\hyperlink{j15}{12.1} gives a representation in a smaller algebra,

\JSdisplay{\begin{aligned}[c]
B&=\operatorname{her}(h_-)\subset\mathcal Z,\\
\operatorname{her}(\left\lvert h\right\rvert )&\cong M_2(B),\\
h&\longmapsto K=\operatorname{diag}(c,-h_-).
\end{aligned}}
where \(c=v^*v\) with \(vv^*=h_+\). For the normalized trace \(\rho=\operatorname{tr}_2\otimes\tau\) of the ambient algebra \(M_2(\mathcal Z)\) and each continuous \(f\) on the spectrum of \(h\) we have

\JSdisplay{\begin{aligned}[c]
\rho(f(K))
 &=\tfrac12\,\tau\bigl(f(h_+)+f(-h_-)\bigr)\\
 &=\tfrac12\,\tau(f(h))+\tfrac12 f(0).
\end{aligned}}
Thus the trace measure of \(K\) has an atom of mass exactly \(1/2\) at zero. No unitary conjugate of this matrix in \(M_2(\mathcal Z)\) can have invertible upper off-diagonal entry. For \(h\oplus h\) the same atom has mass zero.

\hypertarget{j19}{}
\topic{Compression in two copies and distance from the finite stage}
For $T=h\oplus h$ write $\mathcal D_2=M_2(\iota(Z_{2,3}))$. The following calculation controls the distances of both factors from this subalgebra.

For the factors constructed below we have

\JSdisplay{\operatorname{dist}(X,\mathcal D_2)\,
\operatorname{dist}(Y,\mathcal D_2)\ \ge\ \tfrac14 .}
At each amplified later stage \(M_2(B)\) from Section~\hyperlink{j16}{3.4} the corresponding lower bound is \(1/(64d^4)\). Both statements follow from the normalized fiber trace of \(h\oplus h\), which agrees with that of \(h\).

\begin{proof}
 Write \(A=\mathcal Z\), \(T=h\oplus h\), and \(x=h+\tfrac12\,1\). The following continuous function preserves Lebesgue measure on \([0,1]\),

\JSdisplay{\theta(t)=
\begin{cases}
\left\lvert 2t-\tfrac12\right\rvert,&0\le t\le\tfrac12,\\
t,&\tfrac12\le t\le1 .
\end{cases}}
On the left half both inverse branches have absolute slope \(1/2\). Put

\JSdisplay{\begin{aligned}[c]
d(t)&=\tfrac14\left(t-\theta(t)\right),\\
s(t)&=\tfrac14\left(t+\theta(t)\right)\ \ge\ \tfrac1{16},\\
T_0&=\begin{pmatrix}d(x)&s(x)\\s(x)&d(x)\end{pmatrix}.
\end{aligned}}
Under the normalized trace of \(M_2(A)\) the eigenvalue functions \(t/2\) and \(-\theta(t)/2\) together give the trace measure of \(T\). The classification of Ciuperca and Elliott \cite{ciuperca-elliott,robert-santiago} gives a sequence of unitary conjugates of \(T\) converging in norm to \(T_0\). Indeed, for the two shifted positive contractions all Cuntz classes of nontrivial positive spectral cuts agree. For full interval spectrum they are noncompact and determined by their trace values \cite{bassi}. The matrix algebra has stable rank one.

On \((1/2,1)\) we have \(d(t)=0\) and \(s(t)=t/2\). Choose an irreducible representation \(\pi\) of \(A\) on \(\mathcal H\). It is faithful. There is a unit vector \(\eta\) in the spectral subspace of \(\pi(x)\) corresponding to \((1/2,1)\) whose spectral measure has at least four distinct support points. Sum four unit vectors from four disjoint open subintervals and normalize. In what follows write \(s=\pi(s(x))\).

For \(\zeta=(\eta,0)\) the first four vectors of the sequence generated by \(\pi^{(2)}(T_0)\) are

\JSdisplay{\begin{aligned}[c]
v_0&=(\eta,0),&v_1&=(0,s\eta),\\
v_2&=(s^2\eta,0),&v_3&=(0,s^3\eta).
\end{aligned}}
There is a unitary conjugate \(R\) of \(T\) arbitrarily close to \(T_0\) and satisfying the three \textbf{exact} equations

\JSdisplay{\pi^{(2)}(R)v_j=v_{j+1}\qquad(0\le j\le2).}
The proof is given below. Write \(R=\left(\begin{smallmatrix}a&c\\c^*&b\end{smallmatrix}\right)\). Choose \(\left\lVert R-T_0\right\rVert <1/32\). Then \(c\in A\) is invertible. For \(\xi=s\eta\ne0\) the three equations give in the representation \(\pi\)

\JSdisplay{\begin{gathered}[c]
a\eta=0,\qquad c^*\eta=\xi,\\
b\xi=0,\qquad c\xi=s^2\eta,\qquad a s^2\eta=0 .
\end{gathered}}
Similarity by \(S=\operatorname{diag}(c,1)\) makes the upper off-diagonal entry of \(S^{-1}RS\) equal to \(1\). The sum of its diagonal entries is

\JSdisplay{\begin{aligned}[c]
g&=c^{-1}ac+b\in A,\\
\tau(g)&=2(\operatorname{tr}_2\otimes\tau)(T)=0,\\
\pi(g)\xi&=\pi(g^*)\xi=0 .
\end{aligned}}
The last adjoint equation uses \((\pi(c)^*)^{-1}\xi=\eta\). The following lemma expresses \(g\) as a sum of two commutators in \(A\). The matrix lemma of Cui and Ma \cite[Lemma~2.5]{cui-ma} now gives a commutator for \(S^{-1}RS\) and by conjugating back for \(T\).

\smalltopic{Exact solution of the three vector equations}
Identify \(M_2(A)\) with its image under the irreducible representation \(\pi^{(2)}\) on \(\mathcal H^2\). Let \(T_i\) be unitary conjugates of \(T\) satisfying \(T_i\to T_0\). The seven vectors \(T_0^j\zeta\), \(0\le j\le6\), are linearly independent. Indeed, the four even powers give the powers \(0,1,2,3\) of \(s^2\) on \(\eta\). The three odd powers give the powers \(0,1,2\) on \(s\eta\) in the orthogonal second summand. The spectral measure of \(s^2\) on \(\eta\) has at least four distinct support points.

Write \(m_j(B)=\langle B^j\zeta,\zeta\rangle\) for \(B=B^*\). The real Gram matrix \(G_0=(m_{j+k}(T_0))_{j,k=0}^6\) is positive definite, and likewise \(G_i=(m_{j+k}(T_i))_{j,k=0}^6\) is invertible for sufficiently large \(i\). Solve

\JSdisplay{\begin{aligned}[c]
\sum_{k=0}^6 (G_i)_{jk}\alpha_{ik}
 &=m_j(T_0)-m_j(T_i),\\
p_i(t)&=1+\sum_{k=0}^6\alpha_{ik}t^k .
\end{aligned}}
Then \(p_i\) converges uniformly to \(1\) on the common compact spectral interval. For large \(i\) we have \(p_i>0\) and \(\zeta_i=p_i(T_i)^{1/2}\zeta\to\zeta\). The moments through degree six agree exactly,

\JSdisplay{\langle T_i^j\zeta_i,\zeta_i\rangle=m_j(T_0)
\qquad(0\le j\le6).}
so the two quadruples \((T_0^j\zeta)_{j=0}^3\) and \((T_i^j\zeta_i)_{j=0}^3\) have the same invertible Gram matrix. Multiplying by its inverse square root gives orthonormal frames \(V,W_i:\mathbb C^4\to\mathcal H^2\) with \(W_i\to V\). Put \(P=VV^*\) and \(Q_i=W_iW_i^*\). The unitary polar factor of

\JSdisplay{W_i V^*+(1-Q_i)(1-P)}
converges in norm to \(1\), takes \(V\) to \(W_i\), and is the identity on the orthogonal complement of the two ranges. Its self-adjoint logarithm \(L_i\) with convention \(e^{iL_i}\) satisfies \(\left\lVert L_i\right\rVert \to0\). By Kadison transitivity \cite[Theorem~5.2.2]{murphy} a self-adjoint element of \(M_2(A)\) agrees with \(L_i\) on the sum of the two ranges. Truncating its spectrum to \([-\left\lVert L_i\right\rVert ,\left\lVert L_i\right\rVert ]\) preserves the restriction. Exponentiating gives unitaries \(w_i\in M_2(A)\) with

\JSdisplay{\begin{gathered}[c]
w_i\longrightarrow1,\\
w_iT_0^j\zeta=T_i^j\zeta_i\quad(0\le j\le3).
\end{gathered}}
The element \(R=w_i^*T_iw_i\) satisfies all three equations for sufficiently large \(i\) and converges to \(T_0\).
\end{proof}

\smalltopic{Two commutators for the complex diagonal sum}
\begin{lemma}\leavevmode\label{r19x32}\hypertarget{r19x32}{}\ignorespaces
Let \(g\in\mathcal Z\) satisfy \(\tau(g)=0\). If \(k=\left\lvert g\right\rvert +\left\lvert g^*\right\rvert\) is not invertible, then \(g\) is a sum of two commutators in \(\operatorname{her}(k)\). This applies in particular if a unital representation of \(\mathcal Z\) has a nonzero vector annihilated by both \(g\) and \(g^*\).
\end{lemma}

Such a vector belongs to the kernel of the image of \(k\). We have \(g\in\operatorname{her}(k)\) since the support of \(k\) contains the supports of \(\left\lvert g\right\rvert\) and \(\left\lvert g^*\right\rvert\). For \(g\ne0\) spectral values of \(k\) accumulate at zero since \(\mathcal Z\) has no nontrivial projections. As in Section~\hyperlink{j14}{12.1} this gives, for each fixed \(m\), a matrix representation

\JSdisplay{\begin{aligned}[c]
\operatorname{her}(k)&\cong M_m(B),\\
B&=\operatorname{her}(b)\subset\mathcal Z .
\end{aligned}}
By \cite[Theorems~2.7(ii) and 4.10]{ng-robert} two commutators suffice for large enough \(m\). We give a derivation placing both factors of each commutator in the nonunital algebra.

Choose \(m=8\) and denote the image of \(g\) by \(G\). For \(a=\sum_jG_{jj}\in B\) the trace extension of Section~\hyperlink{j14}{12.1} gives \(\tau(a)=0\). Apply Section~\hyperlink{j14}{12.1} to \(\operatorname{Re}a\) and \(\operatorname{Im}a\). This gives four commutators for \(a\) with factors in \(B\), the first factor of each self-adjoint. Write each first factor \(p\) as \((p_++b)-(p_-+b)\). Thus

\JSdisplay{\begin{gathered}[c]
a=\sum_{j=1}^8[p_j,q_j],\\
p_j\ge0,\qquad \operatorname{her}(p_j)=B .
\end{gathered}}
By \cite[Lemma~2.5]{ng-robert} there is \(U,V\in M_8(B)\) such that \(H=G-[U,V]\) has diagonal \(H_{jj}=[p_j,q_j]\). For \(D=\operatorname{diag}(p_j+\lambda_j1)\) use real \(\lambda_j\) to separate the spectral intervals of the diagonal entries. As in Section~\hyperlink{j18}{12.2} the equations between distinct diagonal blocks give \(Y\in M_8(B)\) with \([D,Y]=H\) and \(Y_{jj}=q_j\).

It remains to remove the multiplier \(D\) from the first factor. The element \(P=\operatorname{diag}(p_j)\) is strictly positive in \(M_8(B)\) and commutes with \(D\). There is a positive \(F=f(P)\) with \(f(0)=0\) and

\JSdisplay{2\left\lvert \operatorname{Re}Y\right\rvert +Y^*Y\le F .}
By Cohen–Hewitt factorization \cite[Section~1]{kisynski} the square root of the left-hand side in the nondegenerate left \(C^*(P)\)-module \(M_8(B)\) can be written as \(f_0(P)b_0\). It suffices to take \(F=\left\lVert b_0\right\rVert ^2 f_0(P)f_0(P)^*\), forming \(C^*(P)\) without adjoining a unit. For \(J=Y+F\) we have

\JSdisplay{\begin{aligned}[c]
J+J^*&\ge F,\\
J^*J&\le 2(1+\left\lVert F\right\rVert )F .
\end{aligned}}
Thus for sufficiently small \(t>0\) the element \(1-tJ\) is a contraction in the unitization. The absolutely convergent binomial series for the cube root of \(1-(1-tJ)\) gives after scaling an element \(W\) with \(W^3=J\). Its scalar image vanishes, so \(W\in M_8(B)\). For \(L\in M_8(B)\) from the next formula we have, since \([D,F]=0\),

\JSdisplay{\begin{aligned}[c]
L&=DW^2+WDW+W^2D,\\
[L,W]&=[D,J]=H .
\end{aligned}}
Hence \(G=[U,V]+[L,W]\). For \(g=0\) take zero factors.

\subsection{Large fixed corners, trace moments, and local equations}
\hypertarget{j21}{}
\topic{Four spectral intervals and common normalization}
In the proof for a large fixed corner we use $a=h_+$, $b=h_-$, $B=\operatorname{her}(b)$, and an initially fixed $0<s<1/8$. The following construction controls the first two compressions.

\runinheading{Choice of auxiliary operators.} Section~\hyperlink{j8}{4.1} gives \(v'_n\) with \((v'_n)^2=0\), \(v'_n(v'_n)^*=a\), and \(t_n=(v'_n)^*v'_n\to b\) in \(B\). We construct \(U_n\in\mathcal U(\widetilde B)\) and \(d\in B_+\) satisfying

\JSdisplay{\begin{gathered}[c]
U_n\longrightarrow1,\qquad d_\tau(d)>s,\\
\left(U_n^*t_nU_n-b\right)d=0 .
\end{gathered}}
Then \(v_n=v'_n U_n\) proves the theorem after discarding finitely many initial terms. The self-adjoint error \(k_n=U_n^*t_nU_n-b\) belongs to \(B\) and annihilates \(a\) and \(d\) on both sides. For the corollary apply the decomposition in Section~\hyperlink{j17}{6.7} to \(k_n\). Its factors lie in \(\operatorname{her}(\left\lvert k_n\right\rvert )\), which annihilates \(D\) on both sides. The block formula from Section~\hyperlink{j15}{12.1} places the square-zero factor in the unchanged lower corner \(B=\operatorname{her}(b)\). Choosing \(n\) gives the norm bounds.

\smalltopic{First and second moments on four spectral intervals}
Put \(m=1/4\) and \(r=1/8\). Each of the four intervals

\JSdisplay{\left(0,\tfrac18\right),\quad
\left(\tfrac18,\tfrac14\right),\quad
\left(\tfrac14,\tfrac38\right),\quad
\left(\tfrac38,\tfrac12\right)}
has mass \(1/8\) under the trace measure of \(b\). Pair the two inner intervals and the two outer ones. Each pair has one interval below \(m\) and one above. Choose nonnegative continuous functions \(f_{j,-},f_{j,+}\) compactly supported in these intervals. Each support can be chosen to satisfy \(d_\tau(f_{j,\pm}(b))>s\).

For \(F,G\in B_+\) with \(d_\tau(F),d_\tau(G)>s\) there exists \(l\in B\) with \(d_\tau(\left\lvert FlG\right\rvert )>s\). Choose a positive function of \(b\) with support dimension strictly between \(s\) and both dimension values. Strict comparison \cite{bassi} and \cite[Proposition~4.1]{rordam-winter} move the same small spectral cut of this element unitarily into \(\operatorname{her}(F)\) and \(\operatorname{her}(G)\). The cut may still have support dimension greater than \(s\). The two unitaries give an element of \(\overline{F B G}\) of this dimension. Lower semicontinuity of \(x\mapsto d_\tau(\left\lvert x\right\rvert )\) preserves the strict inequality under sufficiently close norm approximation by \(FlG\).

In what follows \(T\in B_+\) is close in norm to \(b\). Choose fixed \(l_j\in B\) so that at \(T=b\) both elements

\JSdisplay{V_j(T)=f_{j,+}(T)\,l_j\,f_{j,-}(T)}
have support dimension greater than \(s\). Choose a bounded continuous function \(g\) equal to \(\left\lvert t-m\right\rvert ^{-1/2}\) on all four supports. With \(L=T-m1\) in \(\widetilde B\) and

\JSdisplay{P_j=g(T)\left(V_j+\left\lvert V_j\right\rvert \right)}
we have \(P_j^* L P_j=0\). The upper spectral part contributes \(V_j^*V_j\) and the lower \(-\left\lvert V_j\right\rvert ^2\). Mixed products from distinct intervals vanish even after insertion of a function of \(T\).

Each of the positive elements

\JSdisplay{\begin{aligned}[c]
Q_1&=P_1^*\left(r^2 1-L^2\right)P_1,\\
Q_2&=P_2^*\left(L^2-r^2 1\right)P_2
\end{aligned}}
lies between two strictly positive scalar multiples of \(V_j^*V_j\) by compact separation of the four supports from the interval boundaries and orthogonality of the two parts of \(P_j\). Choose a nonnegative continuous function \(\psi\) with support separated from zero so that \(d_\tau(\psi(Q_j(b)))>s\) for both \(j\). By the same comparison choose a fixed \(l\in B\) such that

\JSdisplay{V(T)=\psi(Q_1)\,l\,\psi(Q_2)}
has support dimension greater than \(s\) at \(T=b\). Let \(R\) be bounded and continuous, equal to \(t^{-1/2}\) on the support of \(\psi\). Put

\JSdisplay{P(T)=P_1 R(Q_1)V+P_2 R(Q_2)\left\lvert V\right\rvert  .}
The first term contributes \(-V^*V\) to the form \(P^*(L^2-r^2 1)P\) and the second contributes \(\left\lvert V\right\rvert ^2\). Thus

\JSdisplay{\begin{aligned}[c]
P(T)^* L P(T)&=0,\\
P(T)^* L^2 P(T)&=r^2P(T)^*P(T).
\end{aligned}}
All operations depend norm-continuously on \(T\). Moreover, \(P(b)^*P(b)\) dominates a strictly positive scalar multiple of \(V(b)^*V(b)\) already by the first orthogonal summand and \(Q_1\le r^2P_1^*P_1\). Thus \(P(b)^*P(b)\) has support dimension greater than \(s\).

\smalltopic{Common normalization in the nonunital algebra}
Write \(T_0=b\), \(T_n=t_n\), \(P_n=P(T_n)\), and \(A_n=P_n^*P_n\). Choose \(\alpha>0\) sufficiently small that \(e=(A_0-\alpha 1)_+\) still satisfies \(d_\tau(e)>s\). For \(C_n=eA_ne\), from some index onward there are fixed bounds

\JSdisplay{\delta e^2\le C_n\le M e^2,\qquad \delta>0 .}
For the lower bound one may take \(\delta=\alpha/2\). Define in \(B\)

\JSdisplay{J_n=\lim_{\eta\downarrow0}
e\left(C_n+\eta1\right)^{-1/2}e .}
The limit is uniform in \(n\) including \(n=0\). Indeed on the support of \(C_n\) in the bidual the element \(eC_n^{-1/2}\) has norm at most \(\delta^{-1/2}\). Putting \(F_\eta(t)=\sqrt{t/(t+\eta)}\), we obtain from \(e^2\le\delta^{-1}C_n\)

\JSdisplay{\left\lVert \left(1-F_\eta(C_n)\right)e\right\rVert 
\le \delta^{-1/2}\sqrt{\eta}.}
This shows uniform norm convergence. Functional calculus gives \(J_n\to J_0\) and \(J_n A_nJ_n=e^2\). Set \(L_j=T_j-m1\). For \(x=P_0J_0\) and \(y_n=P_nJ_n\) we have \(y_n\to x\) and

\JSdisplay{\begin{aligned}[c]
x^*x&=y_n^*y_n=e^2,\\
x^*L_0x&=y_n^*L_ny_n=0,\\
x^*L_0^2x&=y_n^*L_n^2y_n=r^2e^2 .
\end{aligned}}
\smalltopic{A unitary change of basis exact on a fixed corner}
The two rows over \(B\)

\JSdisplay{\begin{aligned}[c]
X&=\left(x,\,(b-m1)x/r\right),\\
Y_n&=\left(y_n,\,(t_n-m1)y_n/r\right)
\end{aligned}}
satisfy \(Y_n\to X\) and the exact Gram equation

\JSdisplay{G=X^*X=Y_n^*Y_n=\operatorname{diag}(e^2,e^2).}
Choose a nonnegative continuous function \(\chi\) supported away from zero so that \(d_\tau(e^2\chi(e^2)^2)>s\). Let \(0\le f\le1\) be continuous, identically one on the support of \(\chi\) and zero near zero. Put \(g_0(t)=f(t)/t\) for \(t>0\) and \(g_0(0)=0\). In the unitization,

\JSdisplay{\begin{aligned}[c]
A&=f(XX^*),\qquad A_n'=f(Y_nY_n^*),\\
S_n&=Y_n g_0(G)X^*+(1-A_n')(1-A).
\end{aligned}}
and \(S_n\to A+(1-A)^2\ge\tfrac34\,1\). The unitary polar factors \(U_n=S_n\left\lvert S_n\right\rvert ^{-1}\) exist for large \(n\) and converge to \(1\). From \(f(G)\chi(G)=\chi(G)\) multiplication gives

\JSdisplay{\begin{aligned}[c]
S_n X\chi(G)&=Y_n\chi(G),\\
S_n^* Y_n\chi(G)&=X\chi(G).
\end{aligned}}
Thus the first equation also holds with \(U_n\) in place of \(S_n\). The two columns give for \(z_0=x\chi(e^2)\)

\JSdisplay{\begin{gathered}[c]
\left(U_n^*t_nU_n-b\right)z_0=0,\\
d=z_0z_0^*,\qquad z_0^*z_0=e^2\chi(e^2)^2 .
\end{gathered}}
The last two positive products have the same support dimension. Hence this fixed \(d\) has all the required properties.

\hypertarget{j22}{}
\topic{One copy with error of arbitrarily small support trace}
\begin{theorem}\leavevmode\label{r22x0}\hypertarget{r22x0}{}\ignorespaces
Let \(h=h^*\in\mathcal Z\) be uniformly distributed on \([-1/2,1/2]\) under \(\tau\). Write \(a=h_+\), \(b=h_-\), and \(\Gamma(v)=vv^*-v^*v\). For every \(\eta>0\) there exist \(d\in\operatorname{her}(b)_+\) and a sequence \(v_n\in\operatorname{her}(\left\lvert h\right\rvert )\) with

\JSdisplay{\begin{gathered}[c]
D=\operatorname{her}(a+d),\quad d_\tau(a+d)>1-\eta,\\
v_n^2=0,\quad v_nv_n^*=a,\quad \left\lVert v_n\right\rVert ^2=\tfrac12,\\
k_n=h-\Gamma(v_n),\qquad \left\lVert k_n\right\rVert \longrightarrow0,\\
k_n D=D k_n=0,\quad d_\tau(\left\lvert k_n\right\rvert )<\eta .
\end{gathered}}
Here \(d_\tau(c)=\tau^{**}(s(c))\) for \(c\ge0\). For each accuracy the same subalgebra \(D\) stays fixed. In particular the theorem applies to the fixed \(h=\iota(H)\) from Section~\hyperlink{j12}{3.4}.
\end{theorem}

\begin{corollary}\leavevmode\label{r22x3}\hypertarget{r22x3}{}\ignorespaces
For every \(\varepsilon>0\) there exist \(z,w\in\operatorname{her}(\left\lvert h\right\rvert )\) with

\JSdisplay{\begin{gathered}[c]
h=\Gamma(z)+\Gamma(w),\qquad w^2=0,\\
wD=Dw=0,\qquad d_\tau(w^*w)<\eta/2,\\
\left\lVert w\right\rVert ^2<\varepsilon,\qquad
\left\lVert z\right\rVert ^2+\left\lVert w\right\rVert ^2<\tfrac12+\varepsilon .
\end{gathered}}
\end{corollary}

\begin{proof}
 Set \(B=\operatorname{her}(b)\). By Section~\hyperlink{j8}{4.1} there exists \(v'_n\) with \((v'_n)^2=0\), \(v'_n(v'_n)^*=a\), and \(t_n=(v'_n)^*v'_n\to b\) in \(B\). We construct a fixed positive corner in \(B\) on which a unitary change of basis can match \(t_n\) exactly to \(b\).

\smalltopic{A model for the negative part with the same trace measure}
Choose an integer \(r\ge2\), put \(N=r^2\), and choose \(0<\delta<1\) so that

\JSdisplay{\tfrac12+\tfrac12(1-1/r)(1-\delta)>1-\eta .}
With \(x=2N(b-(1/2-1/(2N))1)_+\) and \(C=\operatorname{her}(x)\) the Hilbert module decomposition of Section~\hyperlink{j14}{12.1} gives \cite{bassi,coward-elliott-ivanescu}

\JSdisplay{\begin{gathered}[c]
d_\tau(x)=1/(2N),\qquad [b]=N[x],\\
B\cong M_N(C).
\end{gathered}}
On the support of \(x\) its normalized trace measure is uniform on \([0,1]\). In the matrix representation \(\tau|_B\) corresponds to the trace \(\operatorname{Tr}_N\otimes\tau|_C\). Both traces are proportional by Section~\hyperlink{j14}{12.1} and give the entire support the value \(1/2\).

For \(1\le j\le N\) take \(g_j\) affine on \([0,\delta]\) and \([\delta,1]\) with

\JSdisplay{\begin{gathered}[c]
g_j(0)=0,\\
g_j(\delta)=\frac{j-3/4}{N},\quad
g_j(1)=\frac{j-1/4}{N}.
\end{gathered}}
The measure \(\nu=N^{-1}\sum_j(g_j)_*\lambda\), where \(\lambda\) is Lebesgue measure, is atomless with interval support. Its distribution function \(F\) increases strictly on this interval. Put

\JSdisplay{\begin{aligned}[c]
f_j(s)&=\tfrac12 F(g_j(s)),\\
\Lambda(s)&=\operatorname{diag}(f_1(s),\ldots,f_N(s)),\\
T_0&=\Lambda(x)\in M_N(C).
\end{aligned}}
All \(f_j\) vanish at zero and the compact images \(f_j([\delta,1])\) are pairwise disjoint. The normalized trace measure of \(T_0\) on the support of \(B\) equals that of \(b\) since \(F_*\nu=\lambda\). Hence the positive spectral cuts of \(b\) and \(T_0\) have the same Cuntz classes. Each nontrivial cut has spectrum accumulating at zero and its class is determined by the support trace \cite{bassi}. Since \(B\) has stable rank one, interval classification \cite{robert-santiago} gives unitaries in \(\widetilde B\) conjugating \(b\) arbitrarily close in norm to the model \(T_0\).

\smalltopic{A rank r projection controls N diagonal entries}
In \(\mathbb C^r\) take the \(N=r^2\) vectors

\JSdisplay{e_i,\qquad e_i+e_j,\qquad e_i+\mathrm i e_j\quad(i<j),}
including the single vectors for every \(i\). Their outer products form a basis for the real space of Hermitian \(r\times r\) matrices. The single vectors give the diagonal and the two vectors in each pair give the real and imaginary off-diagonal entries. Multiply all vectors by the inverse square root of the sum of their outer products. For the resulting \(u_j\) the matrix \(V\) with rows \(u_j^*\) is an isometry. Put \(Q=VV^*\) and \(P=1_N-Q\). The map

\JSdisplay{\begin{gathered}[c]
M_r(\mathbb C)\longrightarrow\mathbb C^N,\\
Y\longmapsto (u_j^*Yu_j)_{j=1}^N
\end{gathered}}
is a complex-linear isomorphism. In particular one may prescribe the diagonal of a matrix \(QY'Q\) arbitrarily, and \(Qe_j\ne0\) for all standard basis vectors of \(\mathbb C^N\).

Put \(\phi(s)=\min(s/\delta,1)\), \(W(s)=1_N-\phi(s)P\), and

\JSdisplay{\begin{aligned}[c]
W&=W(x)\in\widetilde B,\\
d_0&=P(x-\delta1)_+\in B_+ .
\end{aligned}}
We have \(Wd_0=d_0W=0\) and

\JSdisplay{d_\tau(d_0)=\tfrac12(1-1/r)(1-\delta).}
For self-adjoint \(T\) in a norm neighborhood of \(T_0\) there exist norm-continuous choices \(V(T)\in\mathcal U(\widetilde B)\) and \(Y(T)\in B_{\mathrm{sa}}\) with

\JSdisplay{V(T)^*T V(T)=T_0+W Y(T) W .}
as proved below. The argument works for every coefficient algebra \(C\) and every diagonal \(T_0=\Lambda(x)\) with continuous real branches vanishing at zero and with pairwise disjoint images on \([\delta,1]\).

\smalltopic{The local equation for arbitrary noncommuting matrix entries}
For \(K^*=-K\) and \(Y^*=Y\) in \(B\) consider the map

\JSdisplay{\begin{aligned}[c]
\Phi(K,Y)&=e^K(T_0+WYW)e^{-K},\\
L(K,Y)&=[K,T_0]+WYW .
\end{aligned}}
Its derivative at \((0,0)\) is \(L\). We construct a bounded right inverse. First allow complex matrix variables without adjoint constraints. For \(s,t\in[0,1]\) the map on scalar matrices

\JSdisplay{\begin{aligned}[c]
L_{s,t}(k,y)={}&k\Lambda(t)-\Lambda(s)k\\
&+W(s)yW(t)
\end{aligned}}
is surjective. A target value must be provided by the last summand precisely at entries \((i,j)\) where \(f_i(s)=f_j(t)\). At all other entries use \(k_{ij}\) and divide by \(f_j(t)-f_i(s)\).

If \(s,t\ge\delta\), the equality positions lie on the diagonal. The property of \(Q\) established above gives \(y\). If \(s<\delta\le t\), then \(W(s)\) is invertible. At most one column is prescribed in each row since the \(f_j(t)\) are distinct. By \(Qe_j\ne0\) each row of \(W(s)y\) can attain this value. The case \(t<\delta\le s\) follows by taking adjoints. For \(s,t<\delta\) both weights are invertible. At \(s=t\ge\delta\) a weight of rank \(r\) has at most \(r^2\) free complex entries. Thus this diagonal construction requires \(r^2\ge N\).

For fixed \((s_0,t_0)\) choose a linear right inverse \(R_0\) of the scalar map. Its finitely many coefficients mix only matrix indices. The same formulas act boundedly on matrices over \(C\) and preserve each localization

\JSdisplay{\begin{gathered}[c]
E_{I,J}=\{H\in M_N(C):p_I H p_J=H\},\\
p_U=1_N\otimes 1_U(x)\quad (U=I,J)
\end{gathered}}
with spectral projections in the bidual representation of the unitization. Choose the interval neighborhoods \(I,J\) of \(s_0,t_0\) small enough that the difference between the localized operators \(L\) and \(L_{s_0,t_0}\) multiplied by \(\left\lVert R_0\right\rVert\) is less than \(1/2\). This follows directly by uniform control of the changes of \(\Lambda,W\) on \(I\) on the left and \(J\) on the right. For example, for \(H=p_I H p_J\),

\JSdisplay{\begin{gathered}[c]
\epsilon_J=\sup_{t\in J}\left\lVert \Lambda(t)-\Lambda(t_0)\right\rVert ,\\
\left\lVert H(\Lambda(x)-\Lambda(t_0))\right\rVert \le\left\lVert H\right\rVert \epsilon_J .
\end{gathered}}
On the closed space \(E_{I,J}\) the Neumann series now inverts \(LR_0\). Thus \(R_0(LR_0)^{-1}\) is a local right inverse. Cover the compact square by finitely many such rectangles. Take a continuous partition of unity \((\theta_i)\) on \([0,1]\) with supports so small that each product of two supports lies in a rectangle. Apply the corresponding local right inverses to

\JSdisplay{\theta_i(x)H\theta_j(x)}
and add. This gives a bounded complex-linear right inverse on \(M_N(C)\) since the localized inputs sum to \(H\).

For \(H=H^*\) replace the resulting \((K,Y)\) by \(((K-K^*)/2,(Y+Y^*)/2)\). This gives a bounded real right inverse \(R\) on \(B_{\mathrm{sa}}\). The derivative of \(H\mapsto\Phi(RH)-T_0\) at zero is the identity. The Banach inverse function theorem gives the asserted norm-continuous choice with \(V(T)=e^{K(T)}\).

\runinheading{Return to the prescribed element.} Choose \(u\in\mathcal U(\widetilde B)\) so that \(b'=ubu^*\) lies in the norm neighborhood just constructed. Then \(t'_n=ut_nu^*\) also lie there for all large \(n\). With \(V_b=V(b')\) and \(V_n=V(t'_n)\) put

\JSdisplay{\begin{aligned}[c]
S_n&=u^* V_n V_b^*u,\qquad S_n\to1,\\
d&=u^*V_b d_0 V_b^*u .
\end{aligned}}
The difference \(S_n^*t_n S_n-b\) is the conjugate of \(W(Y(t'_n)-Y(b'))W\) by \(u^*V_b\). It annihilates \(d\) on both sides and converges in norm to zero. The desired factor is \(v_n=v'_n S_n\). Its positive part remains \(a\), which the error also annihilates by \(aB=Ba=0\). The trace formula for \(d_0\) proves the theorem after discarding finitely many initial terms.

As at the end of the proof of Section~\hyperlink{j21}{12.3}, the corollary follows by applying Section~\hyperlink{j17}{6.7} to \(k_n\). The orthogonal supports of \(ww^*\) and \(w^*w\) have equal trace and both lie in the complement of the support of \(D\).
\end{proof}

\runinheading{Limiting case.} For a fixed subalgebra of support trace one, faithfulness of the trace would make \(k_nD=0\) force \(k_n=0\). The family of Section~\hyperlink{j2}{3.6} contains uniformly distributed elements admitting no exact representation with a square-zero factor.

\hypertarget{j23}{}
\topic{Atomless trace measures and nilpotent factors}
\begin{theorem}\leavevmode\label{r23x0}\hypertarget{r23x0}{}\ignorespaces
Let \(h=h^*\in\mathcal Z\) satisfy \(\tau(h)=0\) and have atomless trace measure \(\mu\). For every \(\eta>0\) there exist \(d\in E_+\) and \(E=\operatorname{her}(\left\lvert h\right\rvert )\) with \(d_\tau(d)>1-\eta\) and nilpotent elements \(z_n\in E\) such that

\JSdisplay{\begin{gathered}[c]
k_n=h-[z_n,z_n^*],\qquad \left\lVert k_n\right\rVert \longrightarrow0,\\
k_nd=dk_n=0,\qquad d_\tau(\left\lvert k_n\right\rvert )<\eta .
\end{gathered}}
\end{theorem}

\begin{corollary}\leavevmode\label{r23x2}\hypertarget{r23x2}{}\ignorespaces
All \(z_n\) can be chosen with \(z_n^2=0\) precisely when \(\mu\) is symmetric about zero. In that case \(z_nz_n^*=h_+\) is also possible. In the general theorem the nilpotence index may grow with \(n\).
\end{corollary}

For necessity in the corollary, when \(z^2=0\) the positive elements \(zz^*\) and \(z^*z\) have orthogonal supports and equal traces under every continuous functional calculus vanishing at zero. Thus \(\Gamma(z)\) has symmetric trace measure, and norm convergence preserves symmetry. Conversely, the proof of Section~\hyperlink{j8}{4.1} applies verbatim to the two identically distributed sign parts. In Section~\hyperlink{j22}{12.3} replace the uniform positive model coordinate by the quantile of the trace measure of \(h_-\) normalized on \((0,\left\lVert h\right\rVert ]\). This function is a strictly increasing homeomorphism of \([0,1]\) onto \([0,\left\lVert h\right\rVert ]\) starting at zero. Thus the model branch images on \([\delta,1]\) remain separated. Choose the Hilbert modules as in Section~\hyperlink{j14}{12.1} with support trace \(1/(2N)\) per summand.

\smalltopic{A model for the prescribed, possibly asymmetric trace measure}
Let \([\alpha,\beta]=\sigma(h)\). The spectrum is an interval since \(\mathcal Z\) has no projections other than \(0,1\). Faithfulness of \(\tau\) and \(\tau(h)=0\) imply \(\alpha<0<\beta\). The distribution function \(F_\mu\) and its inverse \(q\) are homeomorphisms between \([\alpha,\beta]\) and \([0,1]\). Write \(\theta=F_\mu(0)\).

Choose \(N=r^2\) with \(N\theta\notin\mathbb Z\) arbitrarily large. For rational \(\theta\) one can choose \(r\) coprime to its denominator. With \(j_0=\lfloor N\theta\rfloor+1\) and \(\omega=N\theta-\lfloor N\theta\rfloor\) choose \(0<\delta<\min(\omega,1/N)\). In the interior of every quantile interval

\JSdisplay{\left[q\left((j-1)/N\right),q\left(j/N\right)\right]}
choose \(\ell_j<u_j\), in interval \(j_0\) with \(\ell_{j_0}<0<u_{j_0}\). Let \(g_j\) be the polygonal line through \((0,0),(\delta,\ell_j),(1,u_j)\). Only for \(j_0\) insert \((\omega,0)\) between its second and third points. With \(\lambda\) denoting Lebesgue measure on \([0,1]\) we have

\JSdisplay{\begin{gathered}[c]
\nu=N^{-1}\sum_j (g_j)_*\lambda,\\
\nu((-\infty,0))=(j_0-1+\omega)/N=\theta .
\end{gathered}}
All branches have nonzero slope on each piece. Their images contain zero and together form an interval. Hence \(\nu\) is atomless and \(F_\nu\) strictly increasing on its support. The functions

\JSdisplay{f_j(t)=q\bigl(F_\nu(g_j(t))\bigr)}
vanish at zero, have pairwise disjoint images on \([\delta,1]\), and together give exactly the trace measure \(\mu\).

Choose a positive uniform coordinate \(y\in\mathcal Z\) on \([0,1]\) and put \(x=N(y-(1-1/N)1)_+\) and \(C=\operatorname{her}(x)\). Since \(d_\tau(\left\lvert h\right\rvert )=1\), Section~\hyperlink{j14}{12.1} gives \(E\cong M_N(C)\). The unnormalized matrix trace with \(\tau|_C\) corresponds to \(\tau|_E\). Thus \(T_0=\operatorname{diag}(f_j(x))\) has the trace measure of \(h\). As in Section~\hyperlink{j22}{12.3} the positive spectral cuts of the two sign parts agree in the Cuntz semigroup of \(E\) respectively. The uniqueness theorem for the tree \([\alpha,\beta]\) rooted at zero \cite[Theorem~2]{ciuperca-elliott-santiago} gives simultaneous approximate unitary equivalence in \(\widetilde E\) for both sign parts and hence for \(T_0\) and \(h\).

\smalltopic{Traceless matrix functions approximate h in the hereditary subalgebra generated by its absolute value}
For \(t\ge\delta\) there is exactly one \(g_j(t)\) in each of the \(N\) quantile intervals. The distribution function of these \(N\) points differs from \(F_\mu\) by at most \(1/N\). Thus the time share \(t<\delta\) gives

\JSdisplay{\left\lVert F_\nu-F_\mu\right\rVert _\infty\le\delta+1/N .}
Let \(\omega_q\) denote the modulus of continuity of \(q\). For all branches and times we then have \(\left\lvert f_j(t)-g_j(t)\right\rvert \le\omega_q(\delta+1/N)\). For \(t\ge\delta\) the mean of the \(g_j(t)\) differs from \(\int_0^1q(u)\,du=0\) by at most the sum of the quantile interval lengths divided by \(N\). The same bound holds for the mean of the \(\ell_j\). On \([0,\delta]\) multiply this by \(t/\delta\). Thus for the fiber mean,

\JSdisplay{\begin{aligned}[c]
\bar f(t)&=N^{-1}\sum_jf_j(t),\\
\left\lVert \bar f\right\rVert _\infty&\le(\beta-\alpha)/N+\omega_q(\delta+1/N).
\end{aligned}}
The functions \(f_j-\bar f\) are in increasing order, vanish at zero, and sum to zero. Hence the tail sums \(s_j=\sum_{i=j}^N(f_i-\bar f)\) are nonnegative, with \(s_1=s_{N+1}=0\). The continuous matrix function

\JSdisplay{\begin{gathered}[c]
Z(t)=\sum_{j=2}^{N}\sqrt{s_j(t)}\,e_{j,j-1},\\
Z(t)^N=0,\\
\Gamma(Z(x))=T_0-\bar f(x)1_N
\end{gathered}}
gives the asserted approximation since its diagonal entry number \(j\) is \(s_j-s_{j+1}\). As \(N\to\infty\) the norm error vanishes. The approximate unitary equivalence from the preceding paragraph thus gives a sequence \(H_n=\Gamma(Z_n)\to h\) with nilpotent \(Z_n\in E\).

For exact equality on a fixed hereditary subalgebra choose a single \(N=r^2\) and corresponding \(\delta\) such that \((1-1/r)(1-\delta)>1-\eta\). The resulting diagonal model satisfies the local matrix lemma of Section~\hyperlink{j22}{12.3}. A fixed unitary change of basis places \(h\) in its norm neighborhood. Apply the inverse transformation there to \(H_n\to h\). It gives \(S_n\in\mathcal U(\widetilde E)\) with \(S_n\to1\) and a fixed \(d\) of support trace \((1-1/r)(1-\delta)\) such that

\JSdisplay{(S_n^*H_nS_n-h)d=0.}
The elements \(z_n=S_n^*Z_nS_n\) remain nilpotent, proving the theorem.

\hypertarget{j47}{}
\topic{Approximation of both sign parts from below in the Jiang–Su algebra}
Now let \(h=h^*\in A=\mathcal Z\) be any element with uniform trace measure on \([-1/2,1/2]\). For \(c\ge0\) write \(d_\tau(c)=\tau(s(c))\) for the trace of its support projection in \(M\).

\begin{theorem}\leavevmode\label{r47x1}\hypertarget{r47x1}{}\ignorespaces
For arbitrary \(\varepsilon,\eta>0\) there exists \(v\in A\) with \(v^2=0\) such that for \(k=vv^*-v^*v\) and \(r=h-k\) we have

\JSdisplay{\begin{gathered}[c]
vv^*\le h_+,\qquad v^*v\le h_-,\\
r_+=h_+-vv^*,\qquad r_-=h_--v^*v,\\
\left\lVert r\right\rVert <\varepsilon,\qquad d_\tau(\left\lvert r\right\rvert )<\eta .
\end{gathered}}
In particular \(k\) is a self-adjoint additive commutator of two unitaries in \(A\) with the radii of \hyperlink{r39x1}{Theorem~4.26}. Indeed, \(\left\lVert v\right\rVert ^2\le1/2\), and the construction there allows equal parameters \(\sigma=\delta=\sqrt{\left\lVert v\right\rVert ^2/2}\le1/2\). At \(v=0\) scalar factors suffice.
\end{theorem}

\runinheading{Exact completion in the same algebra.} There is a sequence \(v_1=v,v_2,\ldots\) in \(A\) with

\JSdisplay{\begin{gathered}[c]
v_i v_j=0\qquad(i,j\ge1),\\
h_+=\sum_{j\ge1}v_jv_j^*,\qquad
h_-=\sum_{j\ge1}v_j^*v_j .
\end{gathered}}
Both positive series converge in norm. For \(j\ge2\) all factors belong to \(\operatorname{her}_A(\left\lvert r\right\rvert )\), and each positive remainder sum has norm less than \(\varepsilon\). Alternatively Section~\hyperlink{j17}{6.7} gives for the same remainder a \textbf{finite} exact completion

\JSdisplay{\begin{gathered}[c]
h=k+[z,z^*]+[e,e^*],\qquad e^2=0,\\
z,e\in\operatorname{her}_A(\left\lvert r\right\rvert ),\\
\left\lVert z\right\rVert ^2+\left\lVert e\right\rVert ^2\le C_0\left\lVert r\right\rVert .
\end{gathered}}
with the constant \(C_0\) from Section~\hyperlink{j17}{6.7} independent of \(h,\varepsilon,\eta\).

\smalltopic{Simultaneous order and control of both supports}
Put \(a=h_+\) and \(b=h_-\). By Section~\hyperlink{j22}{12.3} there exists \(w\in A\) with \(w^2=0\), \(ww^*=a\), and \(c=w^*w\in\operatorname{her}_A(b)\) such that

\JSdisplay{\left\lVert c-b\right\rVert <\varepsilon,\qquad d_\tau(\left\lvert c-b\right\rvert )<\eta .}
Set \(t=b-c\) and \(D=c+t_+=b+t_-\). Then \(b,c\le D\). In \(M\) there are contractions \(L,S\) with

\JSdisplay{w=L D^{1/2},\qquad b^{1/2}=D^{1/2}S.}
Define \(L\) on the range of \(D^{1/2}\) by \(D^{1/2}\xi\mapsto w\xi\) and take it zero on the orthogonal complement. Boundedness follows from \(w^*w\le D\). Applying the same construction to \(b^{1/2}\) gives \(S^*\). Both operators belong to \(M\) since they commute with the commutant of \(M\).

The element \(v=L D^{1/2}S\) belongs to \(A\) by the norm convergence

\JSdisplay{v=\lim_{\rho\downarrow0}w(D+\rho1)^{-1/2}b^{1/2}.}
The middle of the difference contains the functional calculus for \(\sqrt{s}-s/\sqrt{s+\rho}\). Its supremum for \(s\ge0\) is at most \(\sqrt\rho\). We have \(v=L b^{1/2}=w S\), so

\JSdisplay{\begin{aligned}[c]
a-vv^*&=L t_- L^*,\\
b-v^*v&=S^*t_+ S .
\end{aligned}}
Both defects are positive with norms at most \(\left\lVert t\right\rVert\). Hence the final and initial supports of \(v\) are dominated by the orthogonal supports of \(a,b\) respectively. This gives \(v^2=0\) and the formulas for \(r_\pm\).

Polar decomposition of \(L t_-^{1/2}\) and \(S^*t_+^{1/2}\) gives

\JSdisplay{\begin{aligned}[c]
d_\tau(r_+)&\le d_\tau(t_-),\\
d_\tau(r_-)&\le d_\tau(t_+).
\end{aligned}}
Orthogonality implies \(d_\tau(\left\lvert r\right\rvert )\le d_\tau(\left\lvert t\right\rvert )\). Finally \(r_+,r_-\) have equal trace. If nonzero, they agree on all lower semicontinuous traces of \(A\) by the trace argument of Section~\hyperlink{j4}{4.1}. The theorem of Cuntz–Pedersen and Robert \cite[Theorem~1(ii)]{robert} gives both norm-convergent remainder sums. Each associated factor has final support dominated by \(s(r_+)\) and initial support dominated by \(s(r_-)\). This yields the hereditary subalgebra assertion and \(v_i v_j=0\) for all indices. For zero remainder take the subsequent factors zero.

\hypertarget{j56}{}
\topic{Which odd trace moments of the small remainder can be eliminated?}
Let \(h=h^*\in\mathcal Z\) be uniform on \([-1/2,1/2]\) and let \(a=h_+\) and \(b=h_-\). Keep \(h\) itself fixed. For a factor \(w\) with \(w^2=0\) and \(ww^*=a\) let

\JSdisplay{k=h-\Gamma(w)=w^*w-b}
denote the exact remainder in the negative corner.

\begin{theorem}\leavevmode\label{r56x3}\hypertarget{r56x3}{}\ignorespaces
Fix \(n\ge1\) and \(\varepsilon,\eta>0\). In an open neighborhood of zero in \(\mathbb R^n\), \textbf{every} vector \((t_1,\ldots,t_n)\) can be realized by a choice of \(w\in\mathcal Z\) such that

\JSdisplay{\begin{gathered}[c]
w^2=0,\quad ww^*=a,\quad s(w^*w)=s(b),\\
0<\left\lVert k\right\rVert <\varepsilon,\qquad d_\tau(\left\lvert k\right\rvert )<\eta,\\
\tau(k^{2j+1})=t_j\qquad(1\le j\le n).
\end{gathered}}
In particular for every \(r\ge0\) one can satisfy the first \(r\) conditions after the automatic equality \(\tau(k)=0\) and simultaneously violate the next.

\JSdisplay{\begin{gathered}[c]
\tau(k^{2j+1})=0\quad(1\le j\le r),\\
\tau(k^{2r+3})\ne0 .
\end{gathered}}
For \textbf{this} first summand no second self-commutator of a square-zero factor can complete the equation, even with factors in the tracial closure. By \hyperlink{r40x0}{Theorem~4.27} the same conclusion holds for a second self-adjoint additive commutator of two unitaries in \(M\).
\end{theorem}

\smalltopic{A single three-by-three model gives independent moment directions}
Put \(R=1/2\) and \(B=\operatorname{her}_A(b)\) and use \(B\cong M_{6n}(C)\) with coordinate \(x\) uniform on \([0,1]\) on the support of \(C\), as in Section~\hyperlink{j53}{1.2}. Split the coordinates into \(2n\) blocks of three. Let \(F\) be the distribution function of the equally weighted mixture of the three variables \(u,2u,3u\) for uniform \(u\in[0,1]\). Set

\JSdisplay{\begin{aligned}[c]
f_j(u)&=R F(ju)\qquad(1\le j\le3),\\
S(u)&=\operatorname{diag}(f_1(u),f_2(u),f_3(u)).
\end{aligned}}
The \(2n\) identical blocks \(S(x)\) form a model \(B_0\in B\) with exactly the trace measure of \(b\) in the normalized lower corner. We have \(S(0)=0\) and \(f_1(u)<f_2(u)<f_3(u)\) for \(u>0\) since \(F\) is strictly increasing on \([0,3]\). As in Section~\hyperlink{j53}{1.2}, \(b\) is approximately unitarily equivalent in \(\widetilde B\) to \(B_0\).

Choose continuous \(0\le\phi\le1\), nonzero and compactly supported in an arbitrarily short open interval \(J\subset(0,1)\). Put

\JSdisplay{\begin{gathered}[c]
K=\frac1{\sqrt3}
\begin{pmatrix}0&-1&1\\1&0&-1\\-1&1&0\end{pmatrix},\\
U_s(u)=\exp\left(s\phi(u)K\right).
\end{gathered}}
For \(1\le j\le n\) let \(F_j(s)\) be the normalized trace moment of order \(2j+1\) of the element \(U_s S U_s^*-S\) in the three-by-three block evaluated at \(x\). It is real analytic and odd since the change at angle \(-s\) is the negative of a unitary conjugate of the change at \(s\). The derivative of the element at zero is \(\phi[K,S]\). Hence

\JSdisplay{\begin{gathered}[c]
F_j(s)=A_j s^{2j+1}+O(s^{2j+3}),\\
A_j>0 .
\end{gathered}}
For positivity consider \([K,S(u)]\) for \(u>0\). It is a real symmetric matrix with zero diagonal and the product of its entries at \((1,2),(2,3),(3,1)\) is strictly positive. A diagonal sign change therefore makes all three off-diagonal pairs strictly positive. In the trace of any odd power from three onward there is a positive contribution from the triangle followed by back-and-forth steps as needed. All other contributions are nonnegative. Integration on \(\{\phi>0\}\) gives \(A_j>0\).

\smalltopic{A local inverse function theorem for the actual pair in the negative corner}
Choose distinct \(\beta_i>0\) and for small \(s>0\) take angles \(\gamma_i=s\beta_i\). In block pair number \(i\) rotate the first three-by-three block through variable angle \(y_i\) and the second through fixed angle \(-\gamma_i\). Write \(U(y)\) for the resulting block diagonal. At \(y=\gamma\) all odd moments of the model remainder vanish by cancellation within each pair. The remainder itself has positive norm since none of the small nontrivial rotations commutes with \(S\) on \(\{\phi>0\}\).

Up to the common factor \(1/(4n)\) the derivative of the moment vector with respect to \(y\) is the matrix \((F_j'(\gamma_i))_{j,i}\). Dividing row number \(j\) by \((2j+1)A_j s^{2j}\) gives as \(s\downarrow0\) the limit

\JSdisplay{\bigl(\beta_i^{2j}\bigr)_{j,i=1}^n .}
Up to sign its determinant is the product of all \(\beta_i^2\) and the Vandermonde factors \(\beta_\ell^2-\beta_i^2\) for \(i<\ell\). Thus the derivative is invertible for sufficiently small fixed \(s>0\).

Apply the inverse function theorem with parameters to the moments of the element

\JSdisplay{U(y)c' U(y)^*-b',\qquad b',c'\in B_{\mathrm{sa}},}
at \((y,b',c')=(\gamma,B_0,B_0)\). The map to the \(n\) real trace moments is smooth in operator norm. Thus every moment vector near zero can also be attained for each sufficiently close pair \(b',c'\). Shrinking the neighborhood keeps the remainder nonzero.

Choose a unitary \(V\in\widetilde B\) with \(b'=VbV^*\) close to \(B_0\). Section~\hyperlink{j22}{12.3} gives \(w_0\) with \(w_0w_0^*=a\), \(s(c_0)=s(b)\), and \(c_0=w_0^*w_0\) sufficiently close to \(b\) for \(c'=Vc_0V^*\) also to lie in the required neighborhood. At the same time choose \(d_\tau(\left\lvert c_0-b\right\rvert )<\eta/2\). For the resulting angles put \(u=V^*U(y)V\) and \(w=w_0u^*\). This preserves the final product and initial support, and \(w^*w-b\) is unitarily conjugate to the remainder just adjusted.

For norm control choose the angles \(\gamma_i\) and their neighborhoods arbitrarily small at the outset. We have

\JSdisplay{\left\lVert k\right\rVert \le\left\lVert c_0-b\right\rVert +2R\left\lVert u-1\right\rVert .}
For \(p=s(\left\lvert u-1\right\rvert )\) we have \(\tau(p)\le \left\lvert J\right\rvert /2\) since all rotations act as the identity outside \(J\). The two terms \((u-1)bu^*\) and \(b(u^*-1)\) have left supports of trace at most \(\tau(p)\). Thus

\JSdisplay{d_\tau(\left\lvert k\right\rvert )\le d_\tau(\left\lvert c_0-b\right\rvert )+2\tau(p).}
Choose \(\left\lvert J\right\rvert <\eta/2\) before the angles to ensure both strict error bounds.

\runinheading{A positive distance for the chosen summand.} Write \(\mathcal S=\{\Gamma(v):v\in M,\ v^2=0\}\). For every odd number \(\ell\ge3\) and each self-adjoint \(k\ne0\) we have

\JSdisplay{\operatorname{dist}(k,\mathcal S)
\ge\frac{\left\lvert \tau(k^\ell)\right\rvert }
{(2^\ell-1)\left\lVert k\right\rVert ^{\ell-1}} .}
Indeed, for \(v^2=0\) the two positive parts of \(\Gamma(v)\) are orthogonal and have the same trace moments. Thus \(\tau(L^\ell)=0\) for \(L\in\mathcal S\). At \(\left\lVert k-L\right\rVert \le\left\lVert k\right\rVert\) we have \(\left\lVert L\right\rVert \le2\left\lVert k\right\rVert\), and the telescoping sum for \(k^\ell-L^\ell\) gives the bound. At larger distance the bound already follows from \(\left\lvert \tau(k^\ell)\right\rvert \le\left\lVert k\right\rVert ^\ell\). Thus the theorem decides every finite list of such tests.

\subsection{A normal multiplier with a fixed partner}
\hypertarget{j52}{}
\topic{A single commutator with a fixed partner in the Jiang–Su algebra}
Let \(A=\mathcal Z\), let \(\tau\) be the normalized trace, and let \(h=\iota_0(H)\) be the fixed copy from Section~\hyperlink{j12}{3.4}. Put \(E=\overline{\left\lvert h\right\rvert A\left\lvert h\right\rvert }\). Denote the multiplier algebra of \(E\) by \(\mathcal M(E)\) and the tracial closure by \(M=\pi_\tau(A)''\).

\begin{theorem}\leavevmode\label{r52x1}\hypertarget{r52x1}{}\ignorespaces
There are a fixed \(Y\in E\), a normal multiplier \(D\in\mathcal M(E)\), and normal elements \(X_n\in E\) with

\JSdisplay{\begin{gathered}[c]
h=[D,Y],\qquad \left\lVert D\right\rVert \le1,\\
\sup_n\left\lVert X_n\right\rVert \le1,\\
\lim_{n\to\infty}\left\lVert h-[X_n,Y]\right\rVert =0 .
\end{gathered}}
The elements \(X_n\) can be chosen to converge strictly to \(D\). Thus \(X_n z\to Dz\) and \(z X_n\to zD\) in norm for every \(z\in E\). The exact equation also holds in \(M\). With the partner \(Y\) fixed, both factors of the commutator belong to \(\mathcal Z\) at every approximation step.
\end{theorem}

\runinheading{Generality.} The same theorem holds for every \(h=h^*\in\mathcal Z\) with \(\tau(h)=0\) and with \(E=\operatorname{her}_A(\left\lvert h\right\rvert )\). There is a constant \(C\) independent of \(h\) such that \(\left\lVert Y\right\rVert \le C\left\lVert h\right\rVert\). For \(h=0\) both factors may be taken to be zero. The choice of \(Y\) depends on \(h\).

\runinheading{The fixed partner.} For the given copy, the constructed element \(D\) even has positive norm distance from \(\mathcal Z\). Write \(C_Y=\{T\in M:TY=YT\}\). For this same partner, an exact solution in \(\mathcal Z\) exists if and only if

\JSdisplay{(D+C_Y)\cap A\ne\varnothing .}
Indeed, the solutions form a coset of \(C_Y\). Another sufficient condition is the existence of a square root \(S\in E\) of \(Y\). Both factors would then belong to \(E\), since

\JSdisplay{[DS+SD,S]=[D,S^2]=h .}
Neither criterion has been established for the element \(Y\) constructed here. The estimate for \(D\) and the construction of the normal elements \(X_n\) are given in Section~\hyperlink{j54}{12.4}.

\hypertarget{j54}{}
\topic{Assembling a normal multiplier and a factor in E}
We prove \hyperlink{r52x1}{Theorem~12.10}. Wang \cite[§5]{wang} uses separated complex scalars to assemble commutators. Here the projections defining the decomposition belong to \(\mathcal M(E)\). The series defining the single second factor converges in the norm of the ideal \(E\).

\smalltopic{A normal multiplier with separated spectra at each level}
Fix the numbers

\JSdisplay{\begin{gathered}[c]
L=64,\qquad m=L^2,\\
\rho=3/m,\qquad \lambda=1/(8L).
\end{gathered}}
Start with \(P_{\varnothing}=1_{\mathcal M(E)}\). For each finite index \(v\) set \(T_v=P_v h P_v\) and \(B_v=P_v E P_v\). Apply \hyperlink{r53x1}{Lemma~1.1} to \(B_v,T_v\), allowing an additional error \(\left\lVert T_v\right\rVert /m\) when \(T_v\ne0\). When \(T_v=0\), use just the matrix decomposition. The \(m\) child projections sum to \(P_v\). They are multipliers of \(E\), since \(\mathcal M(P_v E P_v)=P_v\mathcal M(E)P_v\) for this multiplier projection. This follows, for instance, by extending an adjointable operator on the corresponding Hilbert module summand by zero. The compression in each corner still has trace zero. Induction gives

\JSdisplay{\left\lVert T_v\right\rVert \le\rho^{\left\lvert v\right\rvert }\left\lVert h\right\rVert  .}
Assign to the children the \(m\) values \(z_j=(a+\mathrm i b)/(2L)\) for \(0\le a,b<L\) with \(a,b\) integral. Distinct values are separated by at least \(1/(2L)\), and each has modulus at most \(1/\sqrt2\). For indices of length \(\left\lvert v\right\rvert\) define

\JSdisplay{D=\sum_{k=0}^\infty\lambda^k
 \sum_{\left\lvert v\right\rvert =k}\sum_j z_jP_{vj}.}
Each inner sum has norm at most \(1/\sqrt2\). All projections in the series commute, since any two nodes are nested or orthogonal. Thus \(D\) is normal and \(\left\lVert D\right\rVert \le 1/(\sqrt2(1-\lambda))<1\).

\smalltopic{Solving the off-diagonal equations and summing the norm estimates}
For distinct children \(i,j\) of a node \(v\) at depth \(k\), consider the following map on \(P_{vi} E P_{vj}\).

\JSdisplay{\mathcal L_{ij}(Z)=D Z-ZD .}
All terms of \(D\) preceding level \(k\) act on both sides by the same scalar. Thus the map is \(\lambda^k\) times the sum of the scalar \(z_i-z_j\) and a perturbation of norm at most \(\sqrt2\,\lambda/(1-\lambda)<1/(4L)\). The Neumann series gives an inverse \textbf{on this space of entries from \(E\)} satisfying

\JSdisplay{\left\lVert \mathcal L_{ij}^{-1}\right\rVert \le4L\,\lambda^{-k}.}
Put \(Y_{v,ij}=\mathcal L_{ij}^{-1}(P_{vi}hP_{vj})\) and \(Y_{v,ii}=0\). Sum first over pairs of children and then over nodes at the same level. The resulting matrix \(Y_k\) belongs to \(E\) and satisfies

\JSdisplay{\left\lVert Y_k\right\rVert \le4mL\,(\rho/\lambda)^k\left\lVert h\right\rVert  .}
The norm of a block matrix on the \(m\) children is at most \(m\) times the largest norm of its entries. The matrices associated with distinct nodes at the same level have orthogonal supports. Since \(\rho/\lambda=3/8\), the series \(Y=\sum_kY_k\) converges in \(E\) and \(\left\lVert Y\right\rVert \le4mL\left\lVert h\right\rVert /(1-3/8)\).

Write \(H_k=\sum_{\left\lvert v\right\rvert =k}P_vhP_v\). The entrywise equations give

\JSdisplay{\begin{gathered}[c]
[D,Y_k]=H_k-H_{k+1},\\
\left\lVert H_k\right\rVert \le\rho^k\left\lVert h\right\rVert .
\end{gathered}}
Since \(H_0=h\), summation yields \([D,Y]=h\). The nondegenerate tracial representation of \(E\) on its support extends to \(\mathcal M(E)\). This gives the exact equation in the corresponding corner of \(M\). For the uniformly distributed element \(h\) the support in \(M\) is the identity.

\runinheading{Normal factors in the original algebra.} Let \(D_n\) be the sum of the first \(n\) levels of \(D\). On each block of depth \(n\), the operator \(D_n\) is scalar. The direct sum of positive contractive approximate identities of the finitely many diagonal corners is an approximate identity for \(E\). For an off-diagonal entry this follows by applying the approximate identities to \(zz^*\) and \(z^*z\) in the respective corners. Each member of this approximate identity commutes with \(D_n\).

Choose such a contraction \(e_n\) acting as the identity on the left and on the right, to within \(<1/n\), on the first \(n\) elements of a fixed dense sequence in \(E\). Then the elements

\JSdisplay{X_n=e_nD_n=D_ne_n\in E}
are normal and uniformly bounded by \(1/(\sqrt2(1-\lambda))<1\). We have \(e_n\to1\) strictly and \(D_n\to D\) in norm. On the left one uses \(X_n=D_n e_n\), and on the right \(X_n=e_nD_n\). Thus \(X_n\) converges strictly to \(D\) and \([X_n,Y]\to h\) in norm.

\runinheading{Distance of the constructed multiplier.} For the uniformly distributed element \(h\) we have, in the faithful tracial representation,

\JSdisplay{\operatorname{dist}(D,\mathcal Z)
\ge \frac1{4L}-\frac{\lambda}{\sqrt2(1-\lambda)}>0 .}
\smalltopic{The spectral projection at the first lattice point}
Write \(r_0=\lambda/(\sqrt2(1-\lambda))\). On each first-level block the spectrum of \(D\) lies in the closed disk of radius \(r_0\) about its lattice point. The circle centered at zero with radius \(1/(4L)\) separates the block at zero from all the others. All these blocks have positive trace. Hence the Riesz projection associated with the circle differs from both zero and the identity.

For every \(X\in M\) with \(\left\lVert X-D\right\rVert <1/(4L)-r_0\), the circle remains in the resolvent set of every operator on the segment from \(D\) to \(X\). This follows from the resolvent norm for the normal operator \(D\) and the Neumann series. The corresponding Riesz idempotents vary continuously in norm along the segment and remain distinct from zero and the identity. If \(X\) belonged to \(\mathcal Z\), its Riesz idempotent would also belong to \(\mathcal Z\) by holomorphic functional calculus. Every idempotent in a unital \(C^*\)-algebra is similar to a projection. This contradicts the absence of nontrivial projections in \(\mathcal Z\).

\hypertarget{j58}{}
\topic{Eliminating a multiplier by means of an orthogonal corner}
\begin{lemma}\leavevmode\label{r58x0}\hypertarget{r58x0}{}\ignorespaces
Let \(F\) be a \(C^*\)-algebra, with \(D\in\mathcal M(F)\) and \(Y\in F\). Write \(Y=ab\) with \(a,b\in F\) and \(\left\lVert a\right\rVert =\left\lVert b\right\rVert =\left\lVert Y\right\rVert ^{1/2}\). In the polar decomposition \(Y=V\left\lvert Y\right\rvert\) one may take \(b=\left\lvert Y\right\rvert ^{1/2}\) and \(a=V\left\lvert Y\right\rvert ^{1/2}\). Here \(a\) belongs to \(F\) as the norm limit of \(Y(\left\lvert Y\right\rvert +\varepsilon)^{-1/2}\). Set

\JSdisplay{\begin{aligned}[c]
P&=\begin{pmatrix}0&Da\\ bD&0\end{pmatrix},&
Q&=\begin{pmatrix}0&a\\ b&0\end{pmatrix}.
\end{aligned}}
Both matrices belong to \(M_2(F)\). Their products have the same lower right entry \(bDa\). Thus

\JSdisplay{\begin{gathered}[c]
[P,Q]=\operatorname{diag}([D,Y],0),\\
\left\lVert P\right\rVert \le\left\lVert D\right\rVert \sqrt{\left\lVert Y\right\rVert },\qquad
\left\lVert Q\right\rVert =\sqrt{\left\lVert Y\right\rVert }.
\end{gathered}}
\end{lemma}

\runinheading{Consequence in \(\mathcal Z\).} Let \(J\subseteq A\) be hereditary, with \(k=k^*\in J\) and \(\tau(k)=0\). Suppose there is an element \(d\in J_+\) such that

\JSdisplay{kd=0,\qquad d_\tau(\left\lvert k\right\rvert )\le d_\tau(d).}
Then there exist \(u,v\in J\) satisfying

\JSdisplay{\begin{gathered}[c]
[u,v]=k,\\
\max(\left\lVert u\right\rVert ,\left\lVert v\right\rVert )^2\le C\left\lVert k\right\rVert  .
\end{gathered}}
The common support projection of a hereditary subalgebra containing both factors has trace \(2d_\tau(\left\lvert k\right\rvert )\). Here and below \(C\) denotes the absolute constant from \hyperlink{r52x1}{Theorem~12.10}.

\smalltopic{Embedding both matrix coordinates}
For \(k=0\) take both factors to be zero. Otherwise the Cuntz class of \(\left\lvert k\right\rvert\) is noncompact. By \cite{bassi}, the trace inequality gives \([\left\lvert k\right\rvert ]\le[d]\) in \(\operatorname{Cu}(A)\). In stable rank one, \cite[Theorem~3]{coward-elliott-ivanescu} gives an isometric module embedding

\JSdisplay{L=\overline{\left\lvert k\right\rvert A}\ \longrightarrow\ \overline{dA}.}
Let \(L'\) be its range. Since \(kd=0\), the submodules \(L\) and \(L'\) are orthogonal in \(\overline{JA}\). The compact operators on \(L\oplus L'\) act as a hereditary subalgebra of \(J\). Explicitly, the rank-one operator determined by the vectors \(\xi,\zeta\) corresponds to \(\xi\zeta^*\in J\). Under \(L'\cong L\) this algebra is \(M_2(F)\) for \(F=\operatorname{her}_A(\left\lvert k\right\rvert )\). Its first diagonal entry \(k\) acts as the original element \(k\in J\). The two module supports have equal trace.

By \hyperlink{r52x1}{Theorem~12.10} there is \(k=[D,Y]\) with \(\left\lVert D\right\rVert \le1\) and \(\left\lVert Y\right\rVert \le C\left\lVert k\right\rVert\). The assertion follows from \hyperlink{r58x0}{Lemma~12.11}. For the remainder \(k=h-[w,w^*]\) of Section~\hyperlink{j22}{12.3} one may take \(J=\operatorname{her}(h_-)\). For sufficiently small \(\eta\), the element \(d\in J\) constructed there has larger support trace than \(\left\lvert k\right\rvert\). Thus this very remainder is a single ordinary commutator in the negative corner.

\subsection{Weighted spectral modules and nearly adjoint factors}
\hypertarget{j62}{}
\topic{Simultaneous comparison down to zero in the spectrum}
Normalize \(\left\lVert h\right\rVert =1\) for \(h\ne0\). Put \(a=h_+\), \(b=h_-\) and \(r=d_\tau(a)=d_\tau(b)\). Since \(A\) has no projections other than \(0,1\) and the trace \(\tau\) is faithful, we have \(\sigma(h)=[-1,1]\). Choose \(m=48\) and \(N=2m=96\). With \(F_y=\overline{yA}\), there is an element \(x\in A_+\) with \(\left\lVert x\right\rVert =1\) such that \(x\) on \(F_x\) and \(a\) on \(F_a\) have the same \textbf{conditional} spectral distribution and \(d_\tau(x)=r/m\). The same holds for \(b\).

\smalltopic{Choosing the positive coordinate}
Let \(u\in A\) be uniformly distributed on \([0,1]\) and put \(\rho=r/m\). Then \(x_0=(u-1+\rho)_+/\rho\) is uniformly distributed on its support. The conditional distribution of \(a\) on its positive support has full support \([0,1]\) and no mass at zero. Its quantile function \(Q\) therefore extends to a continuous nondecreasing function on \([0,1]\) with \(Q(0)=0\) and \(Q(s)>0\) for \(s>0\). Indeed, a jump of \(Q\) would leave an open interval of measure zero. Taking \(x=Q(x_0)\) proves the assertion. For uniformly distributed \(h\) we have \(x=x_0\).

Let \(B=\operatorname{her}_A(x)\) and let \(W=xI_m\) act on \(F_x^{\oplus m}\). Identify \(F_a\) and \(F_b\) separately with \(F_x^{\oplus m}\). For the images \(p,q\) of \(a,b\), the following properties can be achieved simultaneously for each \(\eta>0\), where \(v=p,q\) and \(P_v(s)=1_{(s,\infty)}(v)\).

\JSdisplay{\begin{gathered}[c]
v=W+W^2 Z_v W^2,\quad Z_v=Z_v^*,\\
Z_v\in M_m(B),\qquad \left\lVert Z_v\right\rVert \le\eta,\\
P_W(2s)\le P_v(s)\le P_W(s/2)\\
(s>0).
\end{gathered}}
The projection inequalities also hold with the two operators \(v,W\) interchanged. Spectral projections are taken in the faithful tracial representation on the support of the module.

\smalltopic{Exact nesting of the cut-down modules}
Choose \(1=r_0>r_1>\cdots\downarrow0\) with \(\Delta_j=r_j-r_{j+1}\) and

\JSdisplay{r_j/r_{j+1}\le 2^{1/4},\qquad
\Delta_j\le\eta r_{j+1}^5/160 .}
A sufficiently fine finite subdivision of each dyadic interval suffices. Fix \(z=a\) or \(b\). Let \(H_j\) denote the cut-down module above \(r_j\), for \(z\) when the index \(j\) is even and for \(W\) when \(j\) is odd. Let \(H'_j\) be the cut-down module for the same operator above \((r_j+r_{j+1})/2\). Then \(H_j\) is compactly contained in \(H'_j\). The unnormalized tracial distributions on \((0,1]\) coincide for \(z\) and \(W\). Full support implies that \(H'_j\) has strictly smaller support trace than \(H_{j+1}\). Comparison in \(\operatorname{Cu}(\mathcal Z)\) and stable rank one therefore give an isometric module embedding \(H'_j\to H_{j+1}\) \cite[Example~3.8]{bassi} and \cite[Theorem~3]{coward-elliott-ivanescu}.

Choose the embeddings \(v_j\) inductively so that \(v_{j+1}v_j\) on \(H_j\) is the natural inclusion into \(H_{j+2}\). Let \(L,G\colon H'_j\to H_{j+2}\) denote the preliminary composition and the natural inclusion, respectively. Choose \(0\le e\le1\) compact on \(H'_j\) and equal to the identity on \(H_j\). The compact operator \(G e L^*\) is defined even for nonadjointable embeddings by replacing each rank-one operator \(\theta_{\xi,\zeta}\) with \(\theta_{G\xi,L\zeta}\). Its polar factor takes \(L\xi\) to \(G\xi\) for \(\xi\in H_j\), and its modulus is the identity on \(L H_j\). The compact operators on \(H_{j+2}\) have stable rank one. Pedersen's polar extension theorem \cite[Theorem~5]{pedersen} gives a unitary in the unitization agreeing with the polar factor on the spectral subspace of its modulus above \(1/2\). Left multiplication of the preliminary embedding \(v_{j+1}\) by this unitary gives the required agreement.

The even embeddings agree on the increasing union of the even modules. The odd embeddings give their inverses on the other union. Both unions are dense. The resulting unitary module identification takes \(z\) to an operator \(v\) satisfying

\JSdisplay{P_v(r_{2j})\le P_W(r_{2j+1})
       \le P_v(r_{2j+2}).}
\smalltopic{From cut-downs to the weighted norm estimate}
For \(r_{j+1}<s\le r_j\), both \(P_v(s)\) and \(P_W(s)\) lie between \(P_W(r_{(j-2)_+})\) and \(P_W(r_{j+3})\). This follows by rounding down and up to neighboring even and odd indices. The same holds with \(v\) as the comparison operator. The bound on successive grid ratios gives the asserted inequalities with \(2s,s/2\). Set

\JSdisplay{J_j=(r_{j+3},r_{(j-2)_+}],\qquad
L_j=1_{J_j}(W).}
The difference of the two projections lies between \(-L_j\) and \(L_j\) in the operator order. For \(r_{n+1}<t\le r_n\), the relation \(t\in J_j\) holds only when \(n-2\le j\le n+2\), in which case \(r_{j+1}\le2t\). Hence, pointwise,

\JSdisplay{\sum_j\Delta_j1_{J_j}(t)\le\eta t^5 .}
Integrating the spectral projections over \(s\) gives \(-\eta W^5\le v-W\le\eta W^5\). The corresponding bounded sesquilinear form on the dense range of \(W^{5/2}\) gives \(v-W=W^{5/2} C W^{5/2}\) with \(C=C^*\) and \(\left\lVert C\right\rVert \le\eta\). For \(Z=W^{1/2}CW^{1/2}\) choose continuous cutoffs \(0\le e_\epsilon\le1\) vanishing near zero and equal to one above \(\epsilon\). Then

\JSdisplay{\begin{gathered}[c]
\begin{aligned}[c]
&e_\epsilon(W)Z e_\epsilon(W)\\
&\quad{}=k_\epsilon(W)(v-W)k_\epsilon(W),
\end{aligned}\\
k_\epsilon(t)=e_\epsilon(t)/t^2 .
\end{gathered}}
The right-hand side belongs to \(M_m(B)\). The left-hand side converges in norm to \(Z\), since \(\left\lVert (1-e_\epsilon(W))W^{1/2}\right\rVert \le\sqrt\epsilon\). Hence \(Z\) lies in the required algebra.

We shall also use the following consequence. For an interval \(I=[l,u]\subset(0,\infty)\) write \(I[c]=[l/c,cu]\). The inequalities for the cut-downs and one-sided limits at the endpoints give

\JSdisplay{\begin{aligned}[c]
1_I(v)&\le1_{I[2]}(W),\\
1_I(W)&\le1_{I[2]}(v).
\end{aligned}}
Consequently each bounded spectral function of \(v\) maps the \(W\)-spectral subspace of \(I\) into that of \(I[4]\). Apply the two inclusions in succession.

\hypertarget{j63}{}
\topic{The first matrix row and the diagonal sum}
From \(F_{\left\lvert h\right\rvert }=F_a\oplus F_b\) we obtain

\JSdisplay{E=\mathcal K(F_{\left\lvert h\right\rvert })\cong M_N(B).}
The rank-one operators here act by the original elements \(\xi\zeta^*\in A\). In these coordinates \(h\) is the matrix \(\operatorname{diag}(p,-q)\). Choose a scalar unitary taking \(S_0=\operatorname{diag}(I_m,-I_m)\) to a symmetry \(S\) with \(S_{1j}=\sigma=(N-1)^{-1/2}\) for \(j>1\). As the first basis vector \(e\) take the normalized sum of a positive and a negative eigenvector. Then \(S_0e\) is orthogonal to \(e\). In \(e^\perp\) choose an orthonormal basis in which all coordinates of \(S_0e\) equal \(\sigma\).

If \(T\) denotes the operator rotated by the same unitary, then for \(0<\eta<\sigma/4\) we have

\JSdisplay{T_{ij}=S_{ij}x+x^2 z_{ij}x^2,\qquad
\left\lVert z_{ij}\right\rVert \le\eta .}
Let \(L_1=1\). For \(j>1\) put, in \(\widetilde B\),

\JSdisplay{L_j=\sigma1+xz_{1j}x^2,\qquad T_{1j}=xL_j .}
Besides \(L_j\), the following two elements are invertible, since their distance from \(\sigma1\) is at most \(\eta\).

\JSdisplay{\begin{aligned}[c]
xL_jx^{-1}&=\sigma1+x^2z_{1j}x,\\
x^{-1}L_jx&=\sigma1+z_{1j}x^3.
\end{aligned}}
All weighted products denote their bounded extensions from the dense range of the corresponding power of \(x\). Inverting the two equations gives the corresponding extensions for \(L_j^{-1}\). With \(L=\operatorname{diag}(L_j)\) and \(R=LTL^{-1}\) we have

\JSdisplay{\begin{gathered}[c]
R_{1j}=x\quad(j>1),\\
x^{-1}R_{ij},\ R_{ij}x^{-1}\in\mathcal M(B).
\end{gathered}}
The second line follows from the weighted formulas for \(T_{ij},L_i,L_j^{-1}\). The diagonal sum to be distributed later is

\JSdisplay{G=R_{11}+\sum_{j=2}^N xR_{jj}x^{-1}\in B .}
\hypertarget{j64}{}
\topic{Decomposing the diagonal sum over spectral windows}
Set \(t_n=2^{-n}\) for \(n\ge0\). For \(0<s\le1\) put \(f_n(s)=s(1-\left\lvert \log_2(s/t_n)\right\rvert )_+\), and also put \(f_n(0)=0\). Then \(\sum_n f_n(s)=s\) and \(\left\lVert f_n\right\rVert \le2t_n\). Let \(T^{(n)}\) be the image of \(\operatorname{diag}(f_n(p),-f_n(q))\) under the scalar rotation of Section~\hyperlink{j63}{12.5}. Set \(\tau_B=\tau|_B\). Then

\JSdisplay{\begin{gathered}[c]
T=\sum_{n\ge0}T^{(n)},\\
(\operatorname{Tr}_N\otimes\tau_B)(T^{(n)})=0.
\end{gathered}}
Norm convergence follows from \(\sum_n t_n<\infty\). The trace equation follows from equality of the positive distributions and trace preservation under the module identification. On rank-one operators this is the identity \(\tau(\xi\zeta^*)=\tau(\zeta^*\xi)\), with the unnormalized matrix trace on the matrix module.

\smalltopic{One-sided spectral support and the trace on each window}
Write \(E_n=1_{[t_n/4,4t_n]}(x)\) and \(P_n=1_{[t_n/16,16t_n]}(x)\). By Section~\hyperlink{j62}{12.5}, each entry \(T^{(n)}_{ii}\) is supported on \(E_n\) on both sides. Set

\JSdisplay{G_n=T^{(n)}_{11}
+\sum_{i=2}^N xL_i T^{(n)}_{ii} L_i^{-1}x^{-1}.}
We have \(P_n xL_i E_n=xL_i E_n\) because, by Section~\hyperlink{j62}{12.5}, the operator \(xL_i=T_{1i}\) enlarges the window by a factor of at most four. Since \(x\) is injective on its support, \(P_n L_iE_n=L_i E_n\) also holds. On the right we use \(E_nL_i^{-1}x^{-1}=(E_n/x)(xL_i^{-1}x^{-1})\). For the two factors this gives

\JSdisplay{\begin{aligned}[c]
\left\lVert xL_i E_n\right\rVert &\le16t_n\left\lVert L_i\right\rVert ,\\
\left\lVert E_nL_i^{-1}x^{-1}\right\rVert &\le4t_n^{-1}\left\lVert xL_i^{-1}x^{-1}\right\rVert .
\end{aligned}}
Every summand of \(G_n\) belongs to \(B\). Indeed, to the right of \(T^{(n)}_{ii}\) one may insert a continuous function of \(x\) equal to one on \(E_n\) and vanishing near zero. In reverse order the two outer factors have product \(E_n\). Cyclicity of the finite trace on the tracial closure and the trace equation for \(T^{(n)}\) therefore give

\JSdisplay{\begin{gathered}[c]
P_nG_n=G_n,\qquad \tau(G_n)=0,\\
\left\lVert G_n\right\rVert \le C_0t_n .
\end{gathered}}
Here and below the constants are independent of \(n\). We have \(\sum_n G_n=G\). The two sides agree after right multiplication by \(x\), and \(xB\) is dense in \(B\).

Choose a continuous function \(0\le\chi_n\le1\) equal to one on \([t_n/32,32t_n]\) and zero outside \([t_n/64,64t_n]\), with the intervals restricted to \((0,1]\). The term \(G_n^0=G_n\chi_n(x)\) has both left and right support in the following window.

\JSdisplay{\begin{gathered}[c]
I_n=[t_n/64,64t_n],\\
\tau(G_n^0)=\tau(\chi_n(x)G_n)=0 .
\end{gathered}}
The other term is a commutator with fixed first factor. Put \(\alpha=1/4\). According to its right support, \(G_n(1-\chi_n(x))\) splits into \(F_n^-\) on \(x\le t_n/32\) and \(F_n^+\) on \(x\ge32t_n\). Continuous functions give this decomposition because \(1-\chi_n\) vanishes between the two regions. Both left supports lie in \(P_n\). For \(F_n^-\), the left spectral values of \(x^\alpha\) exceed the right ones by at least \(c_\alpha t_n^\alpha\). For \(F_n^+\) they are smaller by at least the same amount. One may take \(c_\alpha=\min(16^{-\alpha}-32^{-\alpha},32^\alpha-16^\alpha)>0\).

For \(F=F_n^-\) let \(v(F)\) be the integral below. For \(F_n^+\) reverse both signs in the exponents and place a minus sign before the integral.

\JSdisplay{v(F)=\int_0^\infty e^{-s x^\alpha}F e^{s x^\alpha}\,ds .}
The integrand is bounded in norm by \(\left\lVert F\right\rVert \exp(-s c_\alpha t_n^\alpha)\). Differentiating and integrating gives \([x^\alpha,v(F)]=F\). Since \(\sum_n t_n^{1-\alpha}<\infty\), the following factor exists in \(B\).

\JSdisplay{v_1=\sum_{n\ge0}\bigl(v(F_n^-)+v(F_n^+)\bigr).}
For the localized term apply Section~\hyperlink{j14}{12.1} to \(\operatorname{Re}G_n^0\) and \(\operatorname{Im}G_n^0\). Both are self-adjoint and have trace zero. Each is the sum of two self-commutators with factors in its own hereditary subalgebra. Since \(\Gamma(z)=[\operatorname{Re}z,-2i\operatorname{Im}z]\), this gives

\JSdisplay{\begin{gathered}[c]
G_n^0=\sum_{\ell=1}^4[a_{n\ell},b_{n\ell}],
\qquad a_{n\ell}=a_{n\ell}^*,\\
\left\lVert a_{n\ell}\right\rVert +\left\lVert b_{n\ell}\right\rVert \le C_1\sqrt{t_n}.
\end{gathered}}
All factors are supported in \(I_n\) on both sides. For the imaginary part there is an additional \(i\) in the second factor. Within each residue class modulo \(20\) the windows \(I_n\) are pairwise disjoint. For each of the four positions, sum the first and second factors separately within a residue class. All cross products vanish. This gives \(80\) pairs \((a_j,b_j)\), \(2\le j\le81\). For \(82\le j\le96\) take both factors to be zero. It follows that

\JSdisplay{\begin{gathered}[c]
G=\sum_{j=1}^N g_j,\qquad
g_1=[x^\alpha,v_1],\\
g_j=[a_j,b_j]\quad(2\le j\le N).
\end{gathered}}
\hypertarget{j65}{}
\topic{Exact distribution over the matrix diagonal}
For \(j>1\) the following holds in the multiplier algebra of \(B\).

\JSdisplay{x^{-1}g_j,\quad x^{-2}g_j x\in\mathcal M(B).}
Indeed, the block of \(g_j\) on \(I_n\) has norm at most \(2C_1^2t_n\). On \(I_n\) we have \(t_n/64\le x\le64t_n\). The two weighted block sequences are thus uniformly bounded, as are their partial sums by orthogonality. After multiplication by \(x\) on either side, the norm of each tail tends to zero. Strict positivity of \(x\) yields strict convergence to multipliers. On each individual block the inverse powers may be replaced by continuous functions on \([0,1]\).

For each \(j>1\) choose a continuous function \(d_j\) satisfying \(d_j(0)=0\) and taking the constant value \(t_n^\alpha\) on each corresponding \(I_n\). Interpolate linearly on logarithmic scales in \(\log t\) across the gaps and extend the function before the first window so that it is comparable to \(t^\alpha\). Since the boundary values on each window are comparable to \(t^\alpha\), there are constants \(c,C>0\) such that

\JSdisplay{ct^\alpha\le d_j(t)\le Ct^\alpha .}
At unused positions and for \(j=1\) set \(d_j(t)=t^\alpha\). Since it is constant on the blocks, \(d_j(x)\) commutes with \(a_j,b_j\) for \(j>1\). The function

\JSdisplay{u_j(t)=t/d_j(t)^{1/\alpha}\quad(t>0)}
and its reciprocal are bounded and continuous on \((0,1]\). They define multipliers of \(B\), as one sees by cutting off near zero, since multiplication by \(x\) makes the cutoffs norm convergent. The scalar value of \(d_j(x)\) cancels on each block. Hence

\JSdisplay{u_j(x)^{-1}g_j u_j(x)=x^{-1}g_j x .}
\runinheading{The similarity.} Set \(m_j=x^{-1}g_j-R_{jj}x^{-1}\) for \(j>1\), and put \(K=\sum_{j>1} e_{j1}(m_j)\). Besides \(m_j\), the element \(x^{-1}m_jx=x^{-2}g_jx-x^{-1}R_{jj}\) is a bounded multiplier. Since \(K^2=0\), we have \((1+K)^{-1}=1-K\). For \(F^0=(1+K)R(1-K)\) it follows from \(R_{1j}=x\) that

\JSdisplay{\begin{aligned}[c]
F^0_{jj}&=R_{jj}+m_jx=x^{-1}g_jx &&(j>1),\\
F^0_{11}&=R_{11}-\sum_{j>1}xm_j=g_1.
\end{aligned}}
Write \(U=\operatorname{diag}(1,\allowbreak u_2(x),\ldots,\allowbreak u_N(x))\) and \(F=UF^0U^{-1}\). The final step uses the following two properties.

\JSdisplay{\begin{gathered}[c]
F_{jj}=g_j,\qquad F_{ij}=x V_{ij},\\
F_{ij}\in B,\quad V_{ij}\in\mathcal M(B).
\end{gathered}}
For the second equation put \(\mathbf x=xI_N\). Then \(\mathbf x^{-1}T\), \(\mathbf x^{-1}L\mathbf x\), \(\mathbf x^{-1}(1+K)\mathbf x\) and \(\mathbf x^{-1}U\mathbf x=U\) are bounded in \(M_N(\mathcal M(B))\). With \(P=U(1+K)L\), the identity \(F=PTP^{-1}\) therefore gives a bounded factorization \(\mathbf x^{-1}F=(\mathbf x^{-1}P\mathbf x)(\mathbf x^{-1}T)P^{-1}\).

\hypertarget{j66}{}
\topic{Solving the remaining matrix equations in the hereditary subalgebra}
Choose \(E_1=x^\alpha\) and, for \(j>1\),

\JSdisplay{E_j=M d_j(x)+a_j .}
On the block \(I_n\) we have \(\left\lVert a_{n\ell}\right\rVert \le C_1\sqrt{t_n}\le C_1t_n^\alpha\). Outside the associated blocks \(a_j\) is zero. Thus, for fixed \(M\ge 2C_1+1\),

\JSdisplay{\begin{gathered}[c]
E_j\ge (M/2)d_j(x),\\
[E_j,d_j(x)]=0\quad(j>1).
\end{gathered}}
Let \(\zeta_j\) be distinct complex numbers of modulus one satisfying \(\zeta_1=1\). In \(M_N(B)\) put

\JSdisplay{\begin{gathered}[c]
D=\operatorname{diag}(\zeta_jE_j),\qquad D_j=\zeta_j E_j,\\
Y_{11}=v_1,\qquad Y_{jj}=\overline{\zeta_j} b_j\quad(j>1).
\end{gathered}}
Then \(D\) is normal and \([D_j,Y_{jj}]=g_j\). For \(i\ne j\) choose \(\omega=\overline{\zeta_i-\zeta_j}/\left\lvert \zeta_i-\zeta_j\right\rvert\). Then \(\operatorname{Re}(\omega\zeta_i)>0>\operatorname{Re}(\omega\zeta_j)\). Define

\JSdisplay{Y_{ij}=\omega\int_0^\infty
e^{-s\omega D_i} F_{ij} e^{s\omega D_j}\,ds .}
\runinheading{Norm convergence at the spectral point zero.} We have \(F_{ij}=xV_{ij}\). The semigroup on the right is contractive. For the one on the left we have \(x=d_i(x)^2 k_i(x)\) with \(k_i(t)=t/d_i(t)^2\) bounded, since \(2\alpha<1\). The joint functional calculus for \(d_i(x),E_i\) and the estimate \(E_i\ge c' d_i(x)\) give, with \(\beta_i=\operatorname{Re}(\omega\zeta_i)>0\),

\JSdisplay{\begin{gathered}[c]
\left\lVert e^{-s\omega D_i}d_i(x)^2\right\rVert 
\le(c')^{-2}M_i(s),\\
M_i(s)=\sup_{\lambda\ge0}\lambda^2 e^{-s\beta_i\lambda}
=4e^{-2}(s\beta_i)^{-2},\\
\left\lVert e^{-s\omega D_i}x\right\rVert \le C_{ij}(1+s)^{-2}.
\end{gathered}}
The formula for \(M_i(s)\) holds for \(s>0\). The last line uses contractivity for \(0\le s\le1\). The integrand is norm continuous with values in \(B\) and its norm has an integrable majorant. Integration of its derivative gives

\JSdisplay{D_iY_{ij}-Y_{ij}D_j=F_{ij}.}
Thus \([D,Y]=F\) in \(M_N(B)\). For \(F=PTP^{-1}\) it follows that \([P^{-1}DP,P^{-1}YP]=T\). Both factors belong to \(M_N(B)\) because \(P,P^{-1}\) are multipliers. Undoing the scalar rotation and transferring back to \(E\) gives the asserted equation for the original \(h\). Scaling one factor removes the initial normalization. For \(h=0\) take \(X=Y=0\).

\hypertarget{j68}{}
\topic{A small diagonal on every spectral window}
Use \(N=96\), \(\alpha=1/4\) and the coordinate \(0\le x\le1\) from Section~\hyperlink{j62}{12.5}. Set \(W=xI_{48}\), \(\mathbf x=xI_N\) and \(B=\operatorname{her}_A(x)\). Under the module identifications of Section~\hyperlink{j62}{12.5}, the elements \(h_+\) and \(h_-\) correspond to the positive operators \(p,q\in M_{48}(B)\). For arbitrarily small \(\eta>0\) and for both choices of \(v=p,q\),

\JSdisplay{\begin{gathered}[c]
v=W+W^2 Z_vW^2,\\
Z_v=Z_v^*,\qquad \left\lVert Z_v\right\rVert \le\eta.
\end{gathered}}
The two-sided spectral subspace inclusions of Section~\hyperlink{j62}{12.5} hold with the same constants. For the functions

\JSdisplay{\begin{gathered}[c]
f(s)=s(1-\left\lvert \log_2 s\right\rvert )_+,\qquad f(0)=0,\\
t_n=2^{-n},\qquad f_n(s)=t_nf(s/t_n)
\end{gathered}}
there is a bound \(\epsilon_\eta\to0\) independent of \(n\) such that

\JSdisplay{\sup_{n\ge0}
\frac{\left\lVert f_n(v)-f_n(W)\right\rVert }{t_n}\le\epsilon_\eta.}
\smalltopic{Division by the window size}
Write \(v-W=W^{1/2}HW^{1/2}\) with \(H=W^{3/2}Z_vW^{3/2}\), so that \(\left\lVert H\right\rVert \le\eta\). For \(t>0\) put \(V=v/t\), \(D=W/t\) and \(R_C=(1+C)^{-1}\). Then \(V\ge(1-\eta)D\). The resolvent identity gives

\JSdisplay{R_V-R_D=-R_VD^{1/2}H D^{1/2}R_D .}
Since \(R_V D R_V\le(1-\eta)^{-1}R_V V R_V\) and \(\sup_{s\ge0}\sqrt{s}/(1+s)=1/2\), we obtain

\JSdisplay{\left\lVert R_V-R_D\right\rVert \le\frac{\eta}{4\sqrt{1-\eta}} .}
The continuous function \(f\) vanishes near zero and at infinity. Thus there is a continuous function \(k\) on \([0,1]\) such that \(f(C)=k(R_C)\). Uniform polynomial approximation of \(k\) on \([0,1]\) transfers the last estimate to \(\left\lVert f(V)-f(D)\right\rVert\), uniformly in \(t\). Put \(t=t_n\).

\runinheading{Choosing the scalar symmetry.} Pair the \(96\) coordinates and denote the partner of \(i\) by \(\bar i\). Positions \(1,2\) form one pair. Of the remaining positions, \(80\) are assigned to the four local commutators for each residue class in Section~\hyperlink{j64}{12.5}. Pair positions within each residue class. Pair the remaining \(14\) positions among themselves. In the resulting order of pairs let

\JSdisplay{S_*=\bigoplus_{k=1}^{48}
        \begin{pmatrix}0&i\\-i&0\end{pmatrix}.}
For every \(\gamma>0\) there is a scalar symmetry \(S\) satisfying

\JSdisplay{\begin{gathered}[c]
\left\lVert S-S_*\right\rVert <\gamma,\qquad S_{jj}=0,\\
s_j=S_{1j}\ne0\quad(j>1).
\end{gathered}}
Indeed, choose a real orthogonal matrix \(Q\) fixing the first basis vector and rotating \(e_2\) through an arbitrarily small angle to a vector in \(e_1^\perp\) whose coordinates in that subspace are all nonzero. Then \(S=QS_*Q^{\mathsf t}\) has the required first row. Skew-symmetry of \(S/i\) gives \(S_{jj}=0\) for every \(j\). Each eigenvalue \(\pm1\) has multiplicity \(48\). A scalar unitary rotation therefore takes \(\operatorname{diag}(I_{48},-I_{48})\) to \(S\).

Under this rotation let \(T\) and \(T^{(n)}\) be the images of \(\operatorname{diag}(p,-q)\) and \(\operatorname{diag}(f_n(p),-f_n(q))\), respectively. The comparison matrices \(S\mathbf x\) and \(S f_n(\mathbf x)\) both have zero diagonal. Hence

\JSdisplay{\begin{gathered}[c]
T=S\mathbf x+\mathbf x^2 Z\mathbf x^2,\quad \left\lVert Z\right\rVert \le\eta,\\
\left\lVert T^{(n)}_{jj}\right\rVert \le\epsilon_\eta t_n .
\end{gathered}}
Each \(T^{(n)}\) also has trace zero because \(p,q\) have the same positive tracial distribution. First fix \(S\) for fixed \(\gamma\) and let \(\eta\) tend to zero. Below, \(o_\gamma(1)\) denotes a quantity vanishing in this limit.

\hypertarget{j69}{}
\topic{The similarity and its limits}
Set \(L_1=1\) and normalize the other entries of the first row separately,

\JSdisplay{\begin{gathered}[c]
L_j=s_j^{-1}x^{-1}T_{1j}
     =1+s_j^{-1}xZ_{1j}x^2,\\
L=\operatorname{diag}(L_j),\qquad R=LTL^{-1}.
\end{gathered}}
For fixed \(S\) the elements \(L\), \(\mathbf x^{-1}L\mathbf x\) and \(\mathbf xL\mathbf x^{-1}\) converge in norm to \(1\), as do their inverses. This follows directly from the formula once \(\eta<\min_{j>1}\left\lvert s_j\right\rvert /2\). All inverse powers refer to the bounded extensions of the indicated products. We have

\JSdisplay{\begin{gathered}[c]
R_{1j}=s_jx\quad(j>1),\\
\left\lVert x^{-1}R_{jj}\right\rVert +\left\lVert R_{jj}x^{-1}\right\rVert =o_\gamma(1).
\end{gathered}}
\runinheading{The diagonal sum.} As in Section~\hyperlink{j64}{12.5}, put

\JSdisplay{\begin{aligned}[c]
G&=R_{11}+\sum_{j>1}xR_{jj}x^{-1},\\
G_n&=T^{(n)}_{11}
 +\sum_{j>1}xL_jT^{(n)}_{jj}L_j^{-1}x^{-1}.
\end{aligned}}
We have \(G=\sum_nG_n\) and \(\tau(G_n)=0\), and the support estimates there still apply. Indeed, \(xL_j=s_j^{-1}T_{1j}\) acts on spectral subspaces as \(T_{1j}\) does, up to a scalar factor. For \(E_n=1_{[t_n/4,4t_n]}(x)\) the two outer factors \(xL_j E_n\) and \(E_nL_j^{-1}x^{-1}\) have norms \(O_\gamma(t_n)\) and \(O_\gamma(t_n^{-1})\), respectively. Section~\hyperlink{j68}{12.5} now gives the improved bound \(\left\lVert G_n\right\rVert \le C_\gamma\epsilon_\eta t_n\).

\smalltopic{Dependence of the local commutator factors on the error}
The decomposition of Section~\hyperlink{j64}{12.5} again gives \(G=\sum_{j=1}^N g_j\). We have \(g_1=[x^\alpha,v_1]\), \(g_2=0\), and at the \(80\) local positions \(g_j=[a_j,b_j]\) with \(a_j=a_j^*\). Set all unused \(a_j,b_j\) and also \(a_1\) equal to zero. On the band \(I_n=[t_n/64,64t_n]\) of the corresponding residue class let \(a_{j,n},b_{j,n}\) denote the individual blocks. The same splitting as in Section~\hyperlink{j64}{12.5} gives

\JSdisplay{\begin{gathered}[c]
\left\lVert v_1\right\rVert \le C_\gamma\epsilon_\eta,\\
\left\lVert a_{j,n}\right\rVert +\left\lVert b_{j,n}\right\rVert \le
 C_\gamma\sqrt{\epsilon_\eta t_n}.
\end{gathered}}
The first estimate follows by summing \(C_\gamma\epsilon_\eta t_n^{1-\alpha}\) in the Sylvester integral, the second from the quadratic norm bound for the two self-commutators in Section~\hyperlink{j14}{12.1}. Thus on \(I_n\) the block of \(g_j\) for \(j>1\) has norm at most \(C_\gamma\epsilon_\eta t_n\). On this band, multiplication on the left by \(x^{-1}\), or on the left by \(x^{-2}\) and on the right by \(x\), costs at most \(C/t_n\). As in Section~\hyperlink{j65}{12.5}, the disjoint blocks in one residue class give strictly convergent sums of multipliers. In particular,

\JSdisplay{\left\lVert x^{-1}g_j\right\rVert +\left\lVert x^{-2}g_jx\right\rVert =o_\gamma(1).}
Choose the functions \(d_j\) of Section~\hyperlink{j65}{12.5} to be identical within each residue class, and take \(d_j(t)=t^\alpha\) at the free positions, including \(1,2\). Thus \(d_i=d_{\bar i}\) and, for fixed constants \(c,C>0\), we have \(ct^\alpha\le d_j(t)\le Ct^\alpha\). These functions depend only on the bands. Set

\JSdisplay{\begin{gathered}[c]
u_j(t)=t/d_j(t)^{1/\alpha},\\
U=\operatorname{diag}(u_j(x)).
\end{gathered}}
Both \(U\) and \(U^{-1}\) are fixed bounded multipliers. Since \(u_i=u_{\bar i}\), the element \(U\) commutes with \(S_*\). For \(j>1\) set

\JSdisplay{\begin{gathered}[c]
m_j=s_j^{-1}(x^{-1}g_j-R_{jj}x^{-1}),\\
K=\sum_{j>1}e_{j1}(m_j),\\
P=U(1+K)L .
\end{gathered}}
Then \(K^2=0\). Moreover \(\left\lVert K\right\rVert +\left\lVert \mathbf x^{-1}K\mathbf x\right\rVert =o_\gamma(1)\), since \(s_jx^{-1}m_jx=x^{-2}g_jx-x^{-1}R_{jj}\). For \(F=PTP^{-1}\) the direct diagonal calculation in Section~\hyperlink{j65}{12.5} gives

\JSdisplay{\begin{gathered}[c]
R_{jj}+s_j m_jx=x^{-1}g_jx\quad(j>1),\\
R_{11}-\sum_{j>1}s_jxm_j=g_1,\qquad F_{jj}=g_j .
\end{gathered}}
Here \(x^{-1}g_jx\) is conjugated by \(u_j(x)\) to \(g_j\). In the first limit we obtain norm convergence as follows.

\JSdisplay{\begin{gathered}[c]
P\longrightarrow U,\qquad P^{-1}\longrightarrow U^{-1},\\
\mathbf x^{-1}P\mathbf x\longrightarrow U .
\end{gathered}}
From \(\mathbf x^{-1}F=(\mathbf x^{-1}P\mathbf x)(\mathbf x^{-1}T)P^{-1}\) we obtain \(\mathbf x^{-1}F\to USU^{-1}\). Together with \(\kappa=\left\lVert U\right\rVert \left\lVert U^{-1}\right\rVert\) this gives

\JSdisplay{\left\lVert \mathbf x^{-1}F-S_*\right\rVert \le
\kappa\gamma+o_\gamma(1).}
\hypertarget{j70}{}
\topic{An exact pair with nearly optimal norms}
Choose distinct phases \(\zeta_j\) with \(\zeta_1=1\) and \(\zeta_{\bar i}=-\zeta_i\). The \(96\)th roots of unity may be assigned to antipodal pairs. Set \(e_j(t)=t^\alpha\) at the free positions. At the local positions set

\JSdisplay{e_j(t)=\min(1,c^{-1}d_j(t)).}
Here \(c\) is the lower comparison constant of Section~\hyperlink{j69}{12.5}. We obtain \(t^\alpha\le e_j(t)\le1\) and \(e_j=e_{\bar j}\). On each associated \(I_n\) the function \(e_j\) is constant.

\runinheading{The comparison pair.} Let \(D_*=\operatorname{diag}(\zeta_i e_i(x))\). The only nonzero entries of \(Y_*\) are

\JSdisplay{(Y_*)_{i\bar i}=
 \frac{(S_*)_{i\bar i}}{\zeta_i-\zeta_{\bar i}}\,
 \frac{x}{e_i(x)} .}
The quotient \(t/e_i(t)\) extends continuously by zero at \(t=0\), since it is bounded by \(t^{1-\alpha}\). Both matrices therefore belong to \(M_N(B)\). The two phases in each pair are at distance \(2\). From \(e_i=e_{\bar i}\) we obtain directly

\JSdisplay{\begin{gathered}[c]
[D_*,Y_*]=S_*\mathbf x,\\
\left\lVert D_*\right\rVert \le1,\qquad \left\lVert Y_*\right\rVert \le\tfrac12,\\
UD_*=D_*U,\qquad UY_*=Y_*U .
\end{gathered}}
\runinheading{The exact correction.} Put \(D=\operatorname{diag}(D_i)\) with \(D_i=\zeta_i E_i\) and \(E_i=e_i(x)+a_i\). At every local position we have \([a_i,e_i(x)]=[b_i,e_i(x)]=0\). On \(I_n\) we have \(e_i(x)\ge(t_n/64)^\alpha\). The block estimate of Section~\hyperlink{j69}{12.5} and the inequality \(1/2>\alpha\) give, for sufficiently small \(\eta\) and fixed \(S\),

\JSdisplay{E_i\ge\tfrac12 e_i(x),\qquad
 \left\lVert D-D_*\right\rVert =o_\gamma(1).}
We solve \([D,Z]=H\) for the right-hand side \(H=F-[D,Y_*]\). The required weighted norm satisfies

\JSdisplay{\left\lVert \mathbf x^{-1}H\right\rVert 
\le\kappa\gamma+o_\gamma(1).}
In addition to Section~\hyperlink{j69}{12.5} it suffices to establish \(\left\lVert \mathbf x^{-1}[D-D_*,Y_*]\right\rVert =o_\gamma(1)\). On the corresponding block of \(a_i\), the two products have the following forms up to scalar factors of modulus at most one.

\JSdisplay{x^{-1}a_{i,n}x/e_i(x),\qquad
e_i(x)^{-1}a_{\bar i,n}.}
The first product has norm at most \((64/t_n)\left\lVert a_{i,n}\right\rVert (64t_n)^{1-\alpha}\). For the second it suffices to multiply \(\left\lVert a_{\bar i,n}\right\rVert\) by \((64/t_n)^\alpha\). Thus both norms are bounded by \(C_\gamma\sqrt{\epsilon_\eta}\,t_n^{1/2-\alpha}\). Taking the disjoint blocks together gives the asserted norm bound. This error vanishes at the free positions.

\smalltopic{An off-diagonal inverse valid for all small perturbations}
Choose \(Z_{11}=v_1\) and \(Z_{jj}=\overline{\zeta_j}b_j\) for \(j>1\). Since \(Y_*\) has zero diagonal, \(H_{jj}=g_j\) and hence \([D_j,Z_{jj}]=H_{jj}\). These diagonal entries have norm \(o_\gamma(1)\).

For \(i\ne j\) let \(\omega=\overline{\zeta_i-\zeta_j}/\left\lvert \zeta_i-\zeta_j\right\rvert\). Then \(\operatorname{Re}(\omega\zeta_i)>0>\operatorname{Re}(\omega\zeta_j)\). Write \(H_{ij}=xV_{ij}\) and put

\JSdisplay{Z_{ij}=\omega\int_0^\infty
e^{-s\omega D_i}H_{ij}e^{s\omega D_j}\,ds .}
Section~\hyperlink{j66}{12.5} gives a constant independent of \(\gamma,\eta\). Indeed, \(e_i(x)^{-2}x\) is bounded by \(1\) because \(2\alpha<1\). The positive operators \(E_i,e_i(x)\) commute and \(e_i(x)\le2E_i\). With \(\beta_i=\operatorname{Re}(\omega\zeta_i)\) we obtain, for \(s>0\),

\JSdisplay{\begin{gathered}[c]
\left\lVert e^{-s\omega D_i}x\right\rVert 
\le 4\sup_{\lambda\ge0}\lambda^2 e^{-s\beta_i\lambda},\\
\left\lVert e^{s\omega D_j}\right\rVert \le1 .
\end{gathered}}
For \(0\le s\le1\) the bound \(1\) suffices on the left. The integral converges in \(B\), solves \(D_i Z_{ij}-Z_{ij}D_j=H_{ij}\) and satisfies \(\left\lVert Z_{ij}\right\rVert \le C_{ij}\left\lVert V_{ij}\right\rVert\). The constants \(C_{ij}\) depend only on the fixed phases. Since the matrix size is fixed, there is a constant \(C\) independent of \(\gamma\) such that

\JSdisplay{[D,Z]=H,\qquad \left\lVert Z\right\rVert \le C\gamma+o_\gamma(1).}
Thus \([D,Y_*+Z]=F\). For \(T\) the factors are \(\widehat X=P^{-1}DP\) and \(\widehat Y=P^{-1}(Y_*+Z)P\). Since the comparison pair commutes with the limit \(U\) of \(P\), we obtain

\JSdisplay{\begin{aligned}[c]
\left\lVert \widehat X\right\rVert &\le1+o_\gamma(1),\\
\left\lVert \widehat Y\right\rVert &\le\tfrac12+C'\gamma+o_\gamma(1).
\end{aligned}}
Here \(C'\) is independent of \(\gamma\). The inverse scalar rotation and the module identification of Section~\hyperlink{j62}{12.5} preserve both norms. The factors belong to \(E\), since conjugation by invertible multipliers preserves \(M_N(B)\). For any prescribed error, first choose \(\gamma\) small, then \(\eta\) sufficiently small for this \(\gamma\). The equation for \(h\) holds exactly at every such choice. Rescaling gives \hyperlink{r80x1}{Theorem~B}.

\runinheading{For the example with \(\left\lVert h\right\rVert =1/2\).} Reciprocal rescaling of the factors even yields \(\left\lVert X_\varepsilon\right\rVert =\left\lVert Y_\varepsilon\right\rVert <1/2+\varepsilon\).

\hypertarget{j72}{}
\topic{Norm control by refinement of the spectral windows}
In the following calculations the tracial measure is symmetric and $\|h\|=1$. We describe the factors before the final correction.

\JSdisplay{\begin{gathered}[c]
h=\Gamma(z+r^*/2)+\tfrac14\Gamma(r),\\
\left\lVert h-\Gamma(z+r^*/2)\right\rVert \le\varepsilon^2/4 .
\end{gathered}}
Here we used \(\left\lVert \Gamma(r)\right\rVert \le\left\lVert r\right\rVert ^2\). For nearly optimal ordinary commutators the inverse linear transformation \(X=z+y\), \(Y=(y-z)/2\) gives simultaneously

\JSdisplay{\begin{gathered}[c]
[X,Y]=h,\qquad \left\lVert XY+YX\right\rVert \longrightarrow0,\\
\left\lVert X\right\rVert \longrightarrow\sqrt R,\qquad
\left\lVert Y\right\rVert \longrightarrow\sqrt R/2 .
\end{gathered}}
Here and below the limit is \(\varepsilon\downarrow0\). It follows from \(X\approx w+w^*\) and \(Y\approx (w^*-w)/2\). When \(w^2=0\), the last two elements anticommute and their respective norms are \(\left\lVert w\right\rVert\) and \(\left\lVert w\right\rVert /2\).

\smalltopic{Refining the spectral windows of Section~\hyperlink{j62}{12.5}}
First normalize \(R=1\). Let \(1<b<2\) and \(0<\alpha<1/2\). In Section~\hyperlink{j62}{12.5} choose the grid to satisfy \(r_j/r_{j+1}\le b^{1/4}\). The additional condition on the mesh can still be met. The cut-down projection inclusions now hold with \(bs,s/b\). The two bounds for closed intervals have enlargement factor \(b\), and applying them twice gives \(b^2\).

Put \(t_n=b^{-n}\). Again the functions \(f_n(t)=t(1-\left\lvert \log_b(t/t_n)\right\rvert )_+\) decompose \(t\) for \(0<t\le1\). For fixed \(b\) the resolvent estimate of Section~\hyperlink{j68}{12.5} holds for every \(n\). The diagonal entries \(T^{(n)}_{ii}\) are now supported in \([t_n/b^2,b^2t_n]\), and the left support of \(G_n\) lies in \([t_n/b^4,b^4t_n]\). For the continuous cutoff of Section~\hyperlink{j64}{12.5} use the exponents \(5\) and \(6\). Both spectral gaps for \(x^\alpha\) have size at least \(c_{b,\alpha}t_n^\alpha\), where

\JSdisplay{c_{b,\alpha}=b^{-5\alpha}(b^\alpha-1)>0 .}
The series \(\sum_n t_n^{1-\alpha}\) converges. The bands \(I_n=[t_n/b^6,b^6t_n]\) are disjoint within each residue class modulo \(20\). The decomposition of the diagonal sum, the block bound \(O(\sqrt{\epsilon_\eta t_n})\) and the similarity calculation of Section~\hyperlink{j69}{12.5} therefore hold with the same matrix size. The constants may depend on \(b,\alpha\). The choice \(0<\alpha<1/2\) preserves the estimates for the weighted products and the integral in Section~\hyperlink{j70}{12.5}.

On \(I_n\) the local functions \(d_i\) equal \(t_n^\alpha\). Interpolating \(\log d_i\) in \(\log t\) across the gaps, with constant ratio to \(t^\alpha\) on the remaining upper interval, gives

\JSdisplay{b^{-6\alpha}t^\alpha\le d_i(t)\le b^{6\alpha}t^\alpha .}
At local positions put \(e_i=\min(1,b^{6\alpha}d_i)\), and at free positions \(e_i(t)=t^\alpha\). Paired positions use the same function. For all \(i\) and \(0<t\le1\) we obtain

\JSdisplay{\begin{aligned}[c]
t^\alpha&\le e_i(t)\le b^{12\alpha}t^\alpha,\\
b^{-12\alpha}t^{1-\alpha}&\le t/e_i(t)\le t^{1-\alpha}.
\end{aligned}}
Thus as \(b\downarrow1\) and \(\alpha\uparrow1/2\), both \(e_i(t)\) and \(t/e_i(t)\) converge uniformly on \([0,1]\) to \(\sqrt t\), with the quotients extended continuously at zero.

\smalltopic{The square-zero model and the exact inverse transformation}
In each of the \(48\) pairs of Section~\hyperlink{j68}{12.5}, assign sign \(+1\) to one position and \(-1\) to the other. Let \(J\) be the resulting diagonal matrix with first entry \(1\). Then \(J=J^*=J^{-1}\) and \(JS_*=-S_*J\). The phases \(\zeta_i\) of Section~\hyperlink{j70}{12.5} can be chosen pairwise distinct, antipodal within each pair and arbitrarily close to their respective signs \(J_{ii}\), with \(\zeta_1=1\).

In matrix coordinates set \(\mathbf x=xI_{96}\) and

\JSdisplay{\begin{gathered}[c]
A_0=J\sqrt{\mathbf x},\qquad
B_0=\tfrac12 JS_*\sqrt{\mathbf x},\\
w_0=A_0/2-B_0,\quad w_0^*=A_0/2+B_0 .
\end{gathered}}
Since \(A_0B_0=-B_0A_0\) and \(A_0^2=-4B_0^2=\mathbf x\), we have \(w_0^2=0\). Moreover \(w_0=J(1-S_*)\sqrt{\mathbf x}/2\), so \(\left\lVert w_0\right\rVert =1\). By the formulas of Section~\hyperlink{j70}{12.5}, the elements \(D_*\) and \(Y_*\) are arbitrarily close to \(A_0\) and \(B_0\), respectively, when the weights and phases are chosen as above. For \(Y_*\) use \((\zeta_i-\zeta_{\bar i})^{-1}=\overline{\zeta_i}/2\).

With these weights and phases fixed, the exact construction for the matrix \(T\) of the prescribed \(h\) gives factors \(\widehat X,\widehat Y\) satisfying

\JSdisplay{\begin{gathered}[c]
[\widehat X,\widehat Y]=T,\\
\left\lVert \widehat X-D_*\right\rVert =o_\gamma(1),\\
\left\lVert \widehat Y-Y_*\right\rVert \le C\gamma+o_\gamma(1).
\end{gathered}}
This follows before the final norm estimate in Section~\hyperlink{j70}{12.5} from \(P\to U\), commutation of both comparison factors with \(U\), and the bound there for \(Z\). The constant \(C\) may depend on the parameters already chosen. Choose first \(\gamma\), and then, for fixed \(\gamma\), the parameter \(\eta\) of Section~\hyperlink{j68}{12.5}. This makes \(\widehat X-A_0\) and \(\widehat Y-B_0\) arbitrarily small in norm.

The elements \(\widehat X/2-\widehat Y\) and \(\widehat X/2+\widehat Y\) have exactly the prescribed commutator \(T\). They are arbitrarily close to \(w_0\) and \(w_0^*\). The inverse scalar rotation and the module identification transfer all three elements isometrically to \(E\). Multiplication by \(\sqrt R\) gives the theorem for arbitrary \(R\).

\subsection{Commuting cutoffs from functional calculus}
\hypertarget{j57}{}
\topic{An exact commutator after a spectral cutoff at zero}
Let \(A=\mathcal Z\) have normalized trace \(\tau\). Suppose \(h=h^*\in A\) is uniformly distributed on \([-R,R]\) with \(R=1/2\). In particular, \(h=\iota_0(H)\) from Section~\hyperlink{j12}{3.4} may remain fixed. Write \(E=\operatorname{her}_A(\left\lvert h\right\rvert )\) and \([X,Y]=XY-YX\).

\begin{theorem}\leavevmode\label{r57x1}\hypertarget{r57x1}{}\ignorespaces
Let \(0<t<R\). Suppose \(\varphi:[0,R]\to[0,\infty)\) is continuous, vanishes on \([0,t]\) and is strictly increasing on \([t,R]\). The prescribed element

\JSdisplay{H_\varphi=\varphi(h_+)-\varphi(h_-)}
admits an exact factorization. The infimum of the norm products is sharp.

\JSdisplay{\begin{gathered}[c]
H_\varphi=[X,Y],\qquad X,Y\in E,\\
\inf_{\substack{X,Y\in E\\{}[X,Y]=H_\varphi}}
\left\lVert X\right\rVert \,\left\lVert Y\right\rVert =\frac{\varphi(R)}2 .
\end{gathered}}
\end{theorem}

\runinheading{A modification confined to a neighborhood of zero.} For \(0<\delta<R\) put

\JSdisplay{\varphi_\delta(s)=
\begin{cases}
0&0\le s\le\delta/2,\\
2s-\delta&\delta/2\le s\le\delta,\\
s&\delta\le s\le R .
\end{cases}}
Write \(H_\delta=H_{\varphi_\delta}\) and \(r_\delta=h-H_\delta\). In \(A\), and for the support trace \(d_\tau\) in the tracial representation, we have

\JSdisplay{\begin{gathered}[c]
H_\delta=[X_\delta,Y_\delta]\in C^*(h),\\
[h,H_\delta]=0,\qquad
\left\lVert r_\delta\right\rVert =\delta/2,\\
d_\tau(\left\lvert r_\delta\right\rvert )=2\delta .
\end{gathered}}
On \(1_{[\delta,R]}(\left\lvert h\right\rvert )\) the elements \(H_\delta\) and \(h\) agree. This projection has trace \(1-2\delta\). For every \(\delta\) the infimum of the norm products for \(H_\delta\) equals \(1/4\). The factors may depend on \(\delta\). Section~\hyperlink{j60}{12.6} also gives a single commutator for \(r_\delta\).

\runinheading{Atomless symmetric tracial measure.} Let \(g=g^*\in A\) have atomless symmetric tracial measure and spectrum \([-S,S]\). Its distribution function \(G\) is continuous and strictly increasing on this interval. Then \(u=G(g)-1/2\) is uniformly distributed on \([-1/2,1/2]\), and

\JSdisplay{g=G^{-1}(u+1/2).}
The function \(s\mapsto G^{-1}(s+1/2)\) is odd. Composing with it transfers \hyperlink{r57x1}{Theorem~12.12} to \(\varphi(g_+)-\varphi(g_-)\) for every corresponding function on \([0,S]\). The factors lie in \(\operatorname{her}(\left\lvert g\right\rvert )=\operatorname{her}(\left\lvert u\right\rvert )\), since each of \(\left\lvert g\right\rvert\) and \(\left\lvert u\right\rvert\) is a continuous function of the other vanishing at zero. For the linear transition at \(\delta\) the support trace of the error equals \(\mu_g((-\delta,\delta))\).

\hypertarget{j59}{}
\topic{A common local unit and the two factors}
Assume the hypotheses on the functional cutoff in Section~\hyperlink{j57}{12.6}. The function $\varphi$ vanishes in a neighborhood of zero.

Put \(b=h_-\) and \(B=\operatorname{her}_A(b)\). Identify the two sign modules as in Section~\hyperlink{j15}{12.1}. In \(E\cong M_2(B)\), the element \(h\) has the form \(\operatorname{diag}(c,-b)\). The two positive coordinates \(c,b\in B\) have the same uniform tracial measure on their supports. We may conjugate the two coordinates separately by unitaries in \(\widetilde B\). Conjugating back preserves \(M_2(B)\) and the norms of the factors.

\smalltopic{Both sign parts in a corner with a common local unit}
For \(0<\alpha<t\) set

\JSdisplay{\begin{gathered}[c]
J=\operatorname{her}_A((b-\alpha)_+),\\
e=\min(1,b/\alpha)\in B .
\end{gathered}}
Then \(ej=je=j\) for every \(j\in J\). In particular \(q_0=\varphi(b)\) belongs to \(J\). The element \(\varphi(c)\) can also be moved \textbf{exactly} into \(J\) by an element \(U\in\mathcal U(\widetilde B)\).

Choose \(\alpha<\beta<t\). For \(F_z=\overline{zA}\), comparing the support traces \(R-\beta<R-\alpha\) gives an isometric embedding

\JSdisplay{V:F_{(c-\beta)_+}\longrightarrow F_{(b-\alpha)_+}.}
This follows from \cite{bassi} and \cite[Theorem~3]{coward-elliott-ivanescu}. Choose a continuous function \(f\) satisfying \(0\le f\le1\), equal to zero on \([0,\beta]\) and one on \([t,R]\). Then \(x=Vf(c)\) defines an element of \(B=\mathcal K(F_b)\) with \(\left\lvert x\right\rvert =f(c)\). Indeed, left composition with \(V\) sends each rank-one operator \(\theta_{\xi,\zeta}\) to \(\theta_{V\xi,\zeta}\) and extends to the compact operators. The polar factor of \(x\) acts on \(s(\varphi(c))\) as \(V\). Since \(B\) has stable rank one, Pedersen's theorem \cite[Theorem~5]{pedersen} gives a unitary \(U\in\widetilde B\) agreeing with this polar factor on \(1_{(1/2,1]}(\left\lvert x\right\rvert )\). This spectral support contains \(s(\varphi(c))\). Thus

\JSdisplay{p_0=U\varphi(c)U^*\ \in J .}
\smalltopic{The mass at zero after the cutoff and a corner for the exact remainder}
Choose \(\alpha<t\) sufficiently close to \(t\) that the model of Section~\hyperlink{j22}{12.3} remains positive on its separated branches. Use \(r=4\) and \(N=16\) there and end the short initial ramp at \(\xi=1/8\). For the scalar branches \(g_j\) and the distribution function \(F\) of their equally weighted mixture put \(z_j=F\circ g_j\). They vanish at zero, their mixed distribution is uniform on \([0,1]\), and the images \(z_j([\xi,1])\) are pairwise disjoint compact intervals in \((0,1]\). With

\JSdisplay{m_0=\min_{j,\,s\in[\xi,1]} z_j(s)>0}
choose \(\alpha\in(0,t)\) so that \(\alpha+(R-\alpha)m_0>t\). By Section~\hyperlink{j53}{1.2}, we have \(J\cong M_{16}(J_0)\) for a hereditary subalgebra \(J_0\subseteq A\) with a strictly positive coordinate \(x_0\) uniformly distributed on \([0,1]\) relative to its support. Put

\JSdisplay{\begin{aligned}[c]
f_j(s)&=\varphi(\alpha+(R-\alpha)z_j(s)),\\
T_0&=\operatorname{diag}(f_j(x_0))_{j=1}^{16}.
\end{aligned}}
We have \(f_j(0)=0\). On \([\xi,1]\) the images of the \(f_j\) are pairwise disjoint because \(\varphi\) is strictly increasing above \(t\). With respect to the trace normalized on \(J\), the distribution of \(q_0=\varphi(b)\) is that of \(\varphi(\alpha+(R-\alpha)S)\) for \(S\) uniformly distributed on \([0,1]\). The model \(T_0\) has exactly the same distribution, including the mass \((t-\alpha)/(R-\alpha)\) at zero. So does \(p_0\), since its positive spectral cut-downs have the same support traces as those of \(q_0\).

Zero is an accumulation point of the spectrum of each nonzero positive spectral cut-down of these three elements. Its Cuntz class is therefore determined by its support trace. By interval classification \cite{robert-santiago} in \(J\), the elements \(p_0\) and \(q_0\) can each be conjugated arbitrarily close to \(T_0\) by unitaries in \(\widetilde J\).

The local equation in Section~\hyperlink{j22}{12.3} applies under precisely this condition on the branches. After one further unitary conjugation of each element, it gives elements \(p,q\in J\) of the form

\JSdisplay{\begin{aligned}[c]
p&=T_0+W L_pW,\\
q&=T_0+W L_qW ,
\end{aligned}}
where \(\left\lVert L_p\right\rVert +\left\lVert L_q\right\rVert\) can be arbitrarily small. Here \(W\) annihilates the positive element \(d_0=P(x_0-\xi)_+\) of Section~\hyperlink{j22}{12.3}. The scalar projection \(P\) has rank \(12\). Writing \(d_J\) for the normalized support trace in \(J\), we obtain for \(k=p-q\)

\JSdisplay{\begin{gathered}[c]
kd_0=0,\qquad \tau(k)=0,\\
d_J(d_0)=\frac{12}{16}(1-\xi)=\frac{21}{32},\\
d_J(\left\lvert k\right\rvert )\le\frac{11}{32}.
\end{gathered}}
On passing to \(d_\tau\), both dimension values are multiplied by the same factor \(R-\alpha\). Section~\hyperlink{j58}{12.4} gives \(u,v\in J\) with \(k=[u,v]\) and arbitrarily small factor norms if the two conjugations are sufficiently accurate. The matrix \(\operatorname{diag}(p,-q)\) remains unitarily conjugate to \(H_\varphi\) in the chosen coordinates.

\runinheading{The two factors.} Write \(w=e+u\), \(T=p+vw\) and \(\lambda=\varphi(R)/2\). Then \(T\in J\), \(eT=Te=T\) and \([w,v]=p-q\). In \(M_2(B)\) set

\JSdisplay{\begin{aligned}[c]
X&=\begin{pmatrix}0&e\\w&0\end{pmatrix},\\
Y_0&=\begin{pmatrix}0&v\\T&0\end{pmatrix},
\qquad Y=Y_0-\lambda X .
\end{aligned}}
The two diagonal entries of the commutator are \(T-vw=p\) and \(wv-T=-q\). After conjugation back, the commutator thus equals the prescribed \(H_\varphi\).

Since \(ep=p\) and \(0\le p\le 2\lambda e\), we have \(\left\lVert p-\lambda e\right\rVert \le\lambda\). It follows that

\JSdisplay{\begin{aligned}[c]
\left\lVert X\right\rVert &\le1+\left\lVert u\right\rVert ,\\
\left\lVert Y\right\rVert &\le\lambda+\left\lVert v\right\rVert (1+\left\lVert u\right\rVert )+\lambda\left\lVert u\right\rVert .
\end{aligned}}
As \(\left\lVert u\right\rVert +\left\lVert v\right\rVert\) tends to zero, the upper bound on the norm product tends to \(\lambda\). The reverse bound follows from \(\left\lVert [X,Y]\right\rVert \le2\left\lVert X\right\rVert \left\lVert Y\right\rVert\). This proves \hyperlink{r57x1}{Theorem~12.12}.

\hypertarget{j60}{}
\topic{Two commuting summands in the algebra generated by h}
\begin{corollary}\leavevmode\label{r60x0}\hypertarget{r60x0}{}\ignorespaces
For each \(0<\delta\le1/4\) the following decomposition is exact in \(E\).

\JSdisplay{\begin{gathered}[c]
h=H_\delta+r_\delta,\\
H_\delta=[X_1,Y_1],\quad r_\delta=[X_2,Y_2],\\
H_\delta,r_\delta\in C^*(h),\quad [H_\delta,r_\delta]=0 .
\end{gathered}}
All four factors belong to \(E\). The second pair can be chosen in a hereditary subalgebra of \(E\) with support trace \(4\delta\). It satisfies

\JSdisplay{\left\lVert X_2\right\rVert \,\left\lVert Y_2\right\rVert \le C\delta/2 .}
In the tracial representation the support of \(r_\delta\) is precisely \(0<\left\lvert h\right\rvert <\delta\). Moreover \(\tau(r_\delta)=0\), since \(r_\delta\) is an odd function of \(h\). For \(d=(\left\lvert h\right\rvert -\delta)_+\) we obtain

\JSdisplay{\begin{gathered}[c]
r_\delta d=0,\\
d_\tau(\left\lvert r_\delta\right\rvert )=2\delta\le 1-2\delta=d_\tau(d).
\end{gathered}}
Section~\hyperlink{j58}{12.4} thus applies with \(J=E\), also in the equality case \(\delta=1/4\). The first summand is given by \hyperlink{r57x1}{Theorem~12.12}. In particular, over all exact decompositions as two ordinary commutators whose values both belong to \(C^*(h)\), the infimum of

\JSdisplay{\left\lVert X_1\right\rVert \,\left\lVert Y_1\right\rVert +\left\lVert X_2\right\rVert \,\left\lVert Y_2\right\rVert}
equals \(1/4\). 
\end{corollary}
For the upper bound let \(\delta\) tend to zero. The lower bound follows from the triangle inequality.

\runinheading{The fixed embedding of Section~\hyperlink{j12}{3.4}.} For this embedding \(H_\delta\) already belongs to the source algebra \(Z_{2,3}\) in \(\mathcal Z\). At the endpoint fiber at zero its value is \(-1_6/2\). Its distance from the finite sums of ordinary commutators in the source algebra is therefore exactly \(1/2\). The normalized fiber trace gives the lower bound and the zero commutator gives the upper bound.

If the source algebra lies in a unital dimension-drop building block \(D\) of matrix size \(d\), then for every finite sum \(L\) of commutators from \(D\), Section~\hyperlink{j12}{3.4} and \(\left\lVert h-H_\delta\right\rVert =\delta/2\) give

\JSdisplay{\left\lVert H_\delta-L\right\rVert \ge\frac{1}{32d^4}-\frac{\delta}{2}.}
For \(0<\delta<1/(16d^4)\) the same spectral cutoff, which has an exact solution in \(\mathcal Z\), is thus at positive distance from all these sums in \(D\).

\runinheading{The endpoint.} For \(\varphi(s)=s\) the proof would require \(\alpha=0\). Then \(J=B=\operatorname{her}(h_-)\) is nonunital. In this case there is no element \(e\in B\) acting as the identity on all of \(J\).

\subsection{Local rotations, Gram matrices and transport calculations}
\hypertarget{j130}{}
\topic{Two prescribed norms in the algebra and a remainder in the positive spectrum}
Let \(A=\mathcal Z\), let \(h=\iota_0(H)\) be as in §~\hyperlink{j12}{3.4}, and write \(R=\left\lVert h\right\rVert =1/2\), \(a=h_+\), \(b=h_-\) and \(\Gamma(x)=xx^*-x^*x\). A factor in \(\overline{aAb}\) maps the negative sign module into the positive one.

\begin{theorem}\leavevmode\label{r130x1}\hypertarget{r130x1}{}\ignorespaces
Fix \(0<t<R\), \(0<l<u<R\) and \(\varepsilon>0\). There are \(v,w\in\overline{aAb}\) and \(z\in\operatorname{her}(a)\) such that

\JSdisplay{\begin{aligned}[c]
b&=v^*v+w^*w,\\
a&=vv^*+ww^*+\Gamma(z),\\
\left\lVert v\right\rVert ^2&=t,\qquad \left\lVert w\right\rVert ^2=R-t,\\
\left\lVert z\right\rVert ^2&<\varepsilon .
\end{aligned}}
The remainder even splits into two separately traceless terms. For the spectral projections of \(a\) in \(A^{**}\) we have

\JSdisplay{\begin{gathered}[c]
z=z_0+z_1,\qquad z_j=P_jz_jP_j,\\
P_0=1_{(0,l)}(a),\qquad P_1=1_{(u,R]}(a),\\
\Gamma(z)=\Gamma(z_0)+\Gamma(z_1).
\end{gathered}}
Since the fixed element \(h\) is uniformly distributed, its distribution gives the support trace estimate

\JSdisplay{d_\tau(\left\lvert z\right\rvert ),\ d_\tau(\left\lvert \Gamma(z)\right\rvert )
\ \le\ \frac{l+R-u}{2R}.}
Both sign equations hold exactly on \(l\le h\le u\). The first holds without a remainder on the entire negative sign module.
\end{theorem}

\runinheading{The operator represented exactly.} Put \(k=\Gamma(v)+\Gamma(w)\) and \(\alpha=t/R\), with \(\beta=1-\alpha\). The following hold simultaneously.

\JSdisplay{\begin{gathered}[c]
k_-=b,\quad k_+=vv^*+ww^*,\\
\left\lVert k_+\right\rVert =\left\lVert k_-\right\rVert =R,\qquad \left\lVert k-h\right\rVert <\varepsilon,\\
\left\lVert v/\sqrt\alpha-w/\sqrt\beta\right\rVert <\varepsilon .
\end{gathered}}
For every bounded Borel function \(g\) supported in \([l,u]\) the same pair can be chosen to give \(g(k)=g(h)\) in \(A^{**}\). In particular the spectral projections also agree on the prescribed interval. For every prescribed \(\eta>0\) one also has

\JSdisplay{(1-\eta)a\le k_+\le(1+\eta)a .}
The perturbation has trace zero on each of the two spectral subspaces at the ends. The full tracial measure of \(k\) may change there.

For \(t=R/2\), the elements \(X=v+w^*\) and \(Y=v^*-w\) give the exact identity in \(A\)

\JSdisplay{\begin{gathered}[c]
h=[X,Y]+\Gamma(z),\qquad [X,Y]=k,\\
\left\lVert X\right\rVert \,\left\lVert Y\right\rVert =R/2=1/4 .
\end{gathered}}
This pair attains the smallest possible norm product for \(k\), since \(\left\lVert k\right\rVert =R\). Applying the construction to \(-h\) likewise keeps \(h_+\) fixed in its entirety. The construction in §~\hyperlink{j131}{12.7} applies to every self-adjoint \(h\ne0\) with symmetric tracial measure in \(\mathcal Z\). The actual tracial mass of \((0,l)\cup(u,R]\) then replaces the stated bound in terms of length.

\hypertarget{j131}{}
\topic{Three spectral functions with separate errors at the ends}
Scale \(h,l,u\) so that \(R=1\). On the module \(F=\overline{bA}\) let \(W=b\), let \(B=\mathcal K(F)=\operatorname{her}(b)\), and let \(\sigma\) denote the trace normalized on the support of \(W\). Choose numbers

\JSdisplay{0<s_0<s_1<l<u<s_2<s_3<1 .}
For \(i<j\) let \(\chi_{ij}\) be zero up to \(s_i\), one from \(s_j\) onwards and affine between these points. On \([0,1]\) use

\JSdisplay{\begin{aligned}[c]
f_0(s)&=s(1-\chi_{01}(s)),\\
f_1(s)&=s\chi_{23}(s),\\
f_m(s)&=s-f_0(s)-f_1(s).
\end{aligned}}
Each function equals \(s\) on a separate open subinterval where the other two vanish. Choose three such open intervals \(J_0,J_m,J_1\) with compact closures in \((0,s_0)\), \((l,u)\) and \((s_3,1)\), respectively.

\runinheading{A self-commutator for each function.} For \(i\in\{0,m,1\}\) there is a skew-adjoint element \(K_i\in B\) supported on both sides by \(1_{J_i}(W)\) and satisfying \([K_i,W]\ne0\). Choose two separated open subintervals of \(J_i\) and nonzero positive continuous functions of \(W\) supported there. Simplicity of \(B\) provides a nonzero entry \(y\ne0\) between them. The spectral gap gives \([y,W]\ne0\). For \(K_i=y-y^*\) the two commutator terms lie in opposite corners. Set

\JSdisplay{U_\theta=\exp\left(\theta\sum_i K_i\right),\qquad \theta>0 .}
Fix \(d>1\) sufficiently close to one that

\JSdisplay{\begin{gathered}[c]
d^2s_1<l,\\
s_2/d^2>u,\qquad d s_3<1 .
\end{gathered}}
All cuts at \(s_j\) and their shifts by the factors \(d^{\pm1},d^{\pm2}\) needed in the proof are to lie outside the closures of the three intervals \(J_i\). For arbitrarily small \(d_\theta-1>0\) with \(d_\theta\le d\), §~\hyperlink{j119}{6.4} gives a unitary module identification \(J:\overline{aA}\to F\). Write \(p_0=JaJ^*\) and \(P_D(s)=1_{(s,\infty)}(D)\). Then

\JSdisplay{P_W(d_\theta s)\le P_{p_0}(s)\le P_W(s/d_\theta).}
Integration gives \(W/d_\theta\le p_0\le d_\theta W\). Continuous functional calculus thus allows the choice

\JSdisplay{\max_i\left\lVert f_i(p_0)-f_i(W)\right\rVert \le\theta^2 .}
Put \(V=U_\theta J\), \(p=VaV^*\) and \(T_i=f_i(p)-f_i(W)\). The trace-preserving identification gives \(\sigma(T_i)=0\). The rotations have orthogonal supports. On \(J_i\) we have \(f_i(W)=W\), while \(f_i(W)=0\) on the other rotation regions. Hence in norm

\JSdisplay{T_i/\theta\longrightarrow [K_i,W]\ne0 .}
In particular, for small \(\theta\) the quantity \(\sigma(\left\lvert T_i\right\rvert )/\left\lVert T_i\right\rVert\) has a strictly positive lower bound. Normalizing the trace on the possibly smaller support of \(\left\lvert T_i\right\rvert\) increases the quotient. At the same time \hyperlink{r90x0}{Lemma~1.2} gives

\JSdisplay{\begin{gathered}[c]
T_i=\Gamma(D_i),\qquad D_i\in\operatorname{her}(\left\lvert T_i\right\rvert ),\\
\max_i\left\lVert D_i\right\rVert ^2\le C\theta .
\end{gathered}}
The constant depends on the fixed intervals and on \(K_i\).

\runinheading{Supports in both sign coordinates.} For a closed interval \(I=[x,y]\subset(0,1]\) write \(I[d]=[x/d,dy]\cap(0,1]\). The cut-down inequalities and their one-sided limits give \(1_I(p_0)\le1_{I[d]}(W)\) and the reverse assertion with \(p_0,W\) interchanged (§~\hyperlink{j62}{12.5}). This also holds for lower intervals \((0,y]\) on the full module supports. The inclusions hold first in the faithful tracial representation. Whenever the desired spectral boundary is at positive distance from the support in question, a continuous cutoff transfers the support assertion to the algebra and hence to its bidual.

In \(W\)-coordinates the three elements \(D_i\) are supported by the projections for the following intervals.

\JSdisplay{\begin{aligned}[c]
I_0&=(0,d s_1],\\
I_m&=[s_0/d,d s_3],\\
I_1&=[s_2/d,1].
\end{aligned}}
Indeed, \(f_i(W)\) has the indicated support, and the cut-down inequalities place \(f_i(p_0)\) in the same corner. The operator \(U_\theta\) commutes with the three projections. Thus in \(p\)-coordinates the elements \(D_0,D_1\) lie in \((0,d^2s_1]\) and \([s_2/d^2,1]\), respectively. Apply the reverse cut-down inequalities to \(I_0,I_1\) and conjugate by \(U_\theta\). At the lower open endpoint, membership in \(\operatorname{her}(a)\) after transport back already follows from compactness on \(\overline{aA}\).

\hypertarget{j132}{}
\topic{The middle self-commutator and the exact division of norms}
Write \(D=D_m\), \(c_-=s_0/d\), \(c_+=d s_3\) and \(E=1_{[c_-,c_+]}(W)\). We have \(0<c_-<c_+<1\) and \(D=EDE\). With \(q=\min(\sqrt{\alpha/\beta},\sqrt{\beta/\alpha})\) choose \(\theta\) so small that

\JSdisplay{\begin{gathered}[c]
\left\lVert D\right\rVert ^2<c_-,\\
\left\lVert D\right\rVert <q(1-\sqrt{c_+}).
\end{gathered}}
Now \(G=W-D^*D\ge0\). In \(B\) put

\JSdisplay{\begin{aligned}[c]
x&=\sqrt{\alpha}\,G^{1/2}+\sqrt{\beta}\,D,\\
y&=\sqrt{\beta}\,G^{1/2}-\sqrt{\alpha}\,D .
\end{aligned}}
On the corner \(E\) we have \(\left\lVert G^{1/2}E\right\rVert \le\sqrt{c_+}\). Our bounds give \(\left\lVert xE\right\rVert \le\sqrt\alpha\) and \(\left\lVert yE\right\rVert \le\sqrt\beta\) there. On \(1-E\) the elements \(x,y\) are the respective scalar multiples of \(W^{1/2}\). The spectral values of \(W\) there extend up to one. Hence \(\left\lVert x\right\rVert ^2=\alpha\) and \(\left\lVert y\right\rVert ^2=\beta\). Expanding the products gives

\JSdisplay{\begin{aligned}[c]
x^*x+y^*y&=W,\\
xx^*+yy^*&=W+\Gamma(D),\\
x/\sqrt\alpha-y/\sqrt\beta&=D/\sqrt{\alpha\beta}.
\end{aligned}}
Set \(v=V^*x\) and \(w=V^*y\) as compact module operators from \(F\) to \(\overline{aA}\). Under the usual identification they belong to \(\overline{aAb}\). With \(z_j=V^*D_j V\) for \(j=0,1\), the other two self-commutators transfer to \(\operatorname{her}(a)\). Since \(\sum_i f_i(s)=s\), the sum of their differences is exactly \(p-W\). Transporting back therefore gives both equations of \hyperlink{r130x1}{Theorem~12.14}. All pairwise products of the factors \(v,w\) vanish. On \(1-E\) the positive part of the model equals \(W\), so \(k_+\) also has norm one. The choice of \(\theta\) makes \(\left\lVert z\right\rVert ^2\) and the normalized difference of \(v,w\) arbitrarily small. For general \(R\) rescale all factors by \(\sqrt R\).

For the relative order choose \(d_\theta\downarrow1\). The rotation is the identity outside the three intervals \(J_i\) and \(\left\lVert U_\theta-1\right\rVert \to0\). On their union \(W\) has a fixed positive lower bound. Thus \(p\) lies between \((1-o(1))W\) and \((1+o(1))W\). Since \(-\left\lVert D\right\rVert ^2 E\le\Gamma(D)\le\left\lVert D\right\rVert ^2 E\) and \(c_-E\le W\), the same holds for \(W+\Gamma(D)\). Comparison and transport back give both order bounds of §~\hyperlink{j130}{12.7}.

For the Borel calculus use the strict gaps \(l-d^2s_1>0\) and \(s_2/d^2-u>0\). Choose the norms of both remainder commutators smaller than these gaps. On the spectral subspace \(0<a\le d^2s_1\), the operator \(k_+\) then stays below \(l\), and on \(a\ge s_2/d^2\) it stays above \(u\). Both subspaces reduce \(a\) and \(k_+\). The operators agree on the common complement. This proves \(g(h)=g(k)\).

\runinheading{Necessity of two factors.} For each embedding of §~\hyperlink{j32}{4.3}, the smallest number of common factors for the element \(k\) constructed here equals two, even in the tracial factor. Suppose there were a factor \(y\) there with \(yy^*=k_+\) and \(y^*y=b\). Put \(P=1_{[l,u]}(a)\). Positive mass on \([l,u]\) gives \(PaP\ne0\). Since \(P\) reduces the operator \(k_+\) and \(Pk_+=Pa\), we have

\JSdisplay{\begin{gathered}[c]
(Py)(Py)^*=PaP\ne0,\\
aPy=P k_+ y=Py b .
\end{gathered}}
By \(Py=s(a)(Py)s(b)\) it follows that \(h(Py)+(Py)h=0\), contradicting §~\hyperlink{j32}{4.3}.

\runinheading{Passage to the original element.} Fix \(t\) and choose \(\varepsilon_n\downarrow0\) and pairs as in \hyperlink{r130x1}{Theorem~12.14}. Put \(s_n=v_n/\sqrt\alpha\). Since \(w_n/\sqrt\beta-s_n\to0\) and all factors are bounded, the product equations give in norm

\JSdisplay{\begin{gathered}[c]
s_ns_n^*\longrightarrow a,\qquad s_n^*s_n\longrightarrow b,\\
a s_n-s_n b\longrightarrow0 .
\end{gathered}}
Every norm limit of a subsequence would thus be a single common factor for the original \(h\). For the embeddings of §~\hyperlink{j32}{4.3}, the sequence \(s_n\) even converges weakly to zero in the tracial factor. Each weak cluster point \(s\) belongs to the directed corner and satisfies \(as=sb\), hence \(hs+sh=0\). At the same time \(\left\lVert s_n\right\rVert _{2,\tau}^2\to\tau(b)=1/8\). For these embeddings no subsequence therefore converges strongly in the tracial space.

\hypertarget{j141}{}
\topic{Transporting the entire lower spectral part inside the algebra}
In the proof scale \(a,b\) to norm one. On \(F=\overline{bA}\) let \(W=b\) and \(B=\mathcal K(F)=\operatorname{her}(b)\). The identity is the module identity. With respect to the trace \(\sigma\) normalized on \(s(W)\), the element \(W\) is uniformly distributed on \([0,1]\). We first take cut-downs of \(W\) in the faithful tracial representation. The compact operators used below belong to \(B\).

\runinheading{The isometric embedding.} With \(g(x)=x(2r-x)_+\) and a continuous function \(\phi\ge0\) positive precisely on \((3r,6r)\), put

\JSdisplay{\begin{gathered}[c]
Q=1_{(0,2r)}(W),\\
M=1_{(3r,6r)}(W).
\end{gathered}}
The support traces are \(2r\) and \(3r\). Strict comparison in \(\mathcal Z\) and stable rank one give an isometric Hilbert module map

\JSdisplay{j:\overline{g(W)A}\longrightarrow\overline{\phi(W)A}.}
For strict comparison use \cite{bassi}, and for realization of the Cuntz order by module embeddings use \cite[Theorem~3]{coward-elliott-ivanescu}. The partial isometry \(L\in B^{**}\) associated with \(j\) satisfies

\JSdisplay{\begin{gathered}[c]
L^*L=Q,\qquad LL^*\le M,\\
L\xi=j(\xi).
\end{gathered}}
Indeed, let \((e_n)\) be a contractive approximate identity of \(\operatorname{her}(g(W))\). A weak-star cluster point of \(j(e_n)\) has right support in \(Q\) and left support in \(M\), and acts on the source module as \(j\). Since \(j(\xi)^*j(\eta)=\xi^*\eta\), we have \(L^*L=Q\). For every \(c\in\operatorname{her}(g(W))\) the weighted expressions satisfy

\JSdisplay{Lc,\quad cL^*,\quad LcL^*\quad\text{in }B.}
Indeed, \(Lc=j(c)\in A\), and for \(c\ge0\) we have \(LcL^*=(Lc^{1/2})(Lc^{1/2})^*\). All these elements are supported on both sides by \(s(b)\).

Here the distinction from the upper cut-down is essential. No unitary in \(\mathcal M(B)\) can move all of \(Q\) into \(M\). Otherwise, transporting back a continuous compact cutoff equal to one on \([3r,6r]\) would give \(c\in B\) with \(cQ=Q\). Yet for norm-one functions \(q_n\) supported in \((0,1/n)\) we have \(\left\lVert c q_n(W)\right\rVert \to0\), since \(W\) is strictly positive in \(B\). For large \(n\) the element \(c q_n(W)=q_n(W)\) would also have norm one.

\runinheading{Two maps in opposite directions.} Let \(\chi_0=\chi_0(W)\) be one up to \(r\), zero from \(3r/2\) onwards and affine in between. For \(p=VaV^*\) from §~\hyperlink{j142}{12.7} set

\JSdisplay{\begin{aligned}[c]
A_0&=\chi_0 W\chi_0,\qquad B_0=\chi_0 p\chi_0,\\
w_0&=L A_0^{1/2}+B_0^{1/2}L^* .
\end{aligned}}
The element \(\chi_0\) is a multiplier. Both compressions belong to \(B\) and are supported by \(Q\), so they belong to \(\operatorname{her}(g(W))\). Hence \(w_0\) lies in \(B\). Since \(QM=0\), we have

\JSdisplay{\begin{aligned}[c]
w_0^*w_0&=A_0+L B_0L^*,\\
w_0 w_0^*&=B_0+L A_0L^* .
\end{aligned}}
At the smallest spectral values, before transport back, \(w_0\) thus supplies right mass \(W\) and left mass \(p\). Their difference occurs again on the interval \((3r,6r)\), now with the opposite sign.

\hypertarget{j140}{}
\topic{Coordinates of the two spectral windows}
For fixed $0<t<R$ and $r<\min(t,R-t)/(100R)$ choose $100Rr<c<\min(t,R-t)$ and the upper cutoff $J=R(1-r,1-r/3)$ from Section~\hyperlink{j169}{8.3}. For $r<c/(100R)$ the remainder lies entirely in $I_1$. The formulas with two window projections follow by taking $z_0=0$ and $H=\Gamma(z_1)$. The following calculation gives the original coordinates of both windows.

Let \(A=\mathcal Z\), let \(h=\iota_0(H)\) be as in §~\hyperlink{j12}{3.4}, and write \(R=\left\lVert h\right\rVert =1/2\), \(a=h_+\), \(b=h_-\) and \(\Gamma(x)=xx^*-x^*x\). Keep the embedding and the element \(h\) fixed. Fix \(0<t<R\). Put \(\alpha=t/R\) and \(\beta=1-\alpha\). For \(0<r<\min(\alpha,\beta)/100\) let

\JSdisplay{\begin{aligned}[c]
I_0&=R[r/3,\,16r],\\
I_1&=R[1-16r,\,1-r/3],\\
P_i&=1_{I_i}(a)\quad(i=0,1).
\end{aligned}}
\runinheading{Spectral projections.} Put \(k=\Gamma(v)+\Gamma(w)\) and

\JSdisplay{\begin{aligned}[c]
O_0&=R(r/4,\,17r),\\
O_1&=R(1-17r,\,1-r/4),\\
O&=O_0\cup O_1 .
\end{aligned}}
The factors can be chosen so that for every bounded Borel function \(g\) with \(g=0\) on \(O\) the following equality holds in \(A^{**}\).

\JSdisplay{g(k)=g(h).}
In particular, the projections for \(\{0\}\) and \(\{R\}\) agree in every representation. The original trace assigns to \(1_O(a)\) the mass \(67r/4\). The window width and the norm of the remainder may be prescribed independently and arbitrarily small. For each \(0<l<u<R\), if \(r\) is sufficiently small, \(O_0\) lies below \(l\) and \(O_1\) above \(u\).

\hypertarget{j142}{}
\topic{The division of norms and the three spectral functions}
\runinheading{Module coordinates.} Fix \(1<d<1+r/100\). In \(\psi_0(x)=x\varphi_0(x)\) use an affine transition from \(\varphi_0=1\) up to \(12r\) to \(\varphi_0=0\) from \(14r\) onwards. Set \(\varphi_1(x)=\varphi_0(1-x)\) and

\JSdisplay{\begin{aligned}[c]
\psi_1(x)&=x\varphi_1(x),\\
\psi_m(x)&=x-\psi_0(x)-\psi_1(x).
\end{aligned}}
Choose three small open intervals with closures in \((8r,9r)\), \((2/5,3/5)\) and \((1-9r,1-8r)\), respectively. On each, exactly one of \(\psi_0,\psi_m,\psi_1\) equals \(x\) and the other two vanish. As in §~\hyperlink{j131}{12.7} there are skew-adjoint elements \(K_i\in B\) supported in their respective intervals with \([K_i,W]\ne0\). For \(\theta\downarrow0\) the grid of §~\hyperlink{j127}{6.4} gives a unitary module map \(J:\overline{aA}\to F\). With \(p_0=JaJ^*\) and \(P_c(x)=1_{(x,\infty)}(c)\) we have

\JSdisplay{\begin{gathered}[c]
P_W(dx)\le P_{p_0}(x)\le P_W(x/d),\\
\left\lVert \psi_i(p_0)-\psi_i(W)\right\rVert \le\theta^2 .
\end{gathered}}
To see this, refine the five neighboring grid steps simultaneously for the three continuous, piecewise smooth functions. Equivalently, choose the comparison ratio before rotation sufficiently close to one that the second line follows by continuous functional calculus.

Put \(U=\exp(\theta(K_0+K_m+K_1))\), \(V=UJ\), \(p=VaV^*\), \(T=p-W\) and \(T_i=\psi_i(p)-\psi_i(W)\). Disjointness of the rotation regions gives in norm

\JSdisplay{T_i/\theta\ \longrightarrow\ [K_i,W].}
All \(T_i\) are traceless. At the thresholds used below the relevant \(W\)-spectral projections commute with \(U\), also after the required shifts by \(d^{\pm1}\) and \(d^{\pm2}\). For instance, all rotation regions avoid neighborhoods of \(r/2\), \(3r/2\), \(1-3r/2\) and \(1-r/2\). The cut-down inequalities for \(p_0\) therefore also embed the corresponding lower or upper spectral subspaces of \(p\) into the subspaces of the other operator enlarged by the factor \(d\). In particular,

\JSdisplay{\begin{gathered}[c]
0\le B_0\le(3dr/2)Q,\\
T_0=1_{(0,15r]}(W)\,T_0\,1_{(0,15r]}(W),\\
T_1=1_{[1-15r,1]}(W)\,T_1\,1_{[1-15r,1]}(W),\\
T_m=E T_m E,\\
E=1_{[10r,1-10r]}(W).
\end{gathered}}
\runinheading{The upper spectral part.} Set \(Q_1=1_{[1-3r/2,1]}(W)\) and \(M_1=1_{(1-6r,1-3r)}(W)\). The construction in §~\hyperlink{j136}{6.4} gives \(S\in\mathcal U(\widetilde B)\) with

\JSdisplay{SQ_1S^*\le M_1,\qquad S^2 Q_1=-Q_1 .}
In detail, the region \((1-2r,1]\) has mass \(2r<3r=\sigma(M_1)\). Use the continuous cutoff there with \(b_0=1-2r\), \(b'=1-7r/4\), \(c_0=1-3r/2\) and the unitary comparison \cite[Proposition~4.1]{rordam-winter}. The subsequent rotation is the identity outside \((1-6r,1]\). Let \(\chi_1=\chi_1(W)\) be zero up to \(1-3r/2\), one from \(1-r\) onwards and affine in between. Put

\JSdisplay{\begin{aligned}[c]
A_1&=\chi_1(1-W)\chi_1,\\
B_1&=\chi_1(1-p)\chi_1 .
\end{aligned}}
Both operators are supported by \(Q_1\). Since \(Q_1\le1_{[(1-3r/2)/d,1]}(p)\), their norms are less than \(2r\).

\runinheading{The two initial factors.} Choose the continuous function \(f\) on \([0,1]\) as follows.

\JSdisplay{\begin{aligned}[c]
f(x)&=0 &&(x\le6r),\\
f(x)&=\beta x &&(8r\le x\le1-8r),\\
f(x)&=\beta &&(x\ge1-6r).
\end{aligned}}
Interpolate affinely on the two intermediate intervals. Then \(0\le f(x)\le\min(x,\beta)\). On the supports of the upper rotation \(f(W)=\beta\), so \(S\) commutes with \(f(W)\). In \(B\) form

\JSdisplay{\begin{aligned}[c]
X&=f(W)-A_1-S B_1 S^*,\\
w_*&=S X^{1/2}+w_0,\\
Y&=W-w_*^*w_* .
\end{aligned}}
In \(X\) the two subtracted terms act on the orthogonal spaces \(Q_1,M_1\), where \(f(W)=\beta>2r\). Moreover \(X\) vanishes up to \(6r\). Thus \(SX^{1/2}\) and \(w_0\) have orthogonal supports on both sides. We obtain

\JSdisplay{0\le w_*^*w_*\le\beta,\qquad 0\le Y\le\alpha .}
For the lower bound on \(Y\), the term subtracted on \(Q\) is \(A_0=\chi_0^2 W\le W\), and on \(M\) we have \(\left\lVert LB_0L^*\right\rVert <2r<3r\). Above \(6r\) we have \(X\le f(W)\le W\). For the upper bound we already have \(W\le8r<\alpha\) up to \(8r\). On \(Q_1\) we have \(Y=\alpha-(1-\chi_1^2)(1-W)\), and on \(M_1\) we have \(Y\le1-3r-\beta+2r<\alpha\). On the rest of the upper region \(f(W)\ge\beta W\) and hence \(W-f(W)\le\alpha\). In the middle region \(Y\) agrees with \(\alpha W\).

The space \(E\) reduces \(Y\) and \(w_*\). The initial factors there are \(\sqrt\alpha\,W^{1/2}\) and \(\sqrt\beta\,W^{1/2}\). On the whole module §~\hyperlink{j141}{12.7} and \(S^2Q_1=-Q_1\) give

\JSdisplay{\begin{aligned}[c]
\Gamma(w_*)&=C_0-L C_0 L^*\\
           &\quad+C_1-S C_1 S^*,\\
C_i&=\chi_i T\chi_i\quad(i=0,1).
\end{aligned}}
\hypertarget{j145}{}
\topic{A correction on the lower interval}
\begin{proof}
 Normalize to \(R=1\). Retain the lower transport \(w_0\) of §~\hyperlink{j141}{12.7}. Use \(\psi_0\) from §~\hyperlink{j142}{12.7} and just one more function \(\psi_m(x)=x-\psi_0(x)\). The two test rotations are supported in \((8r,9r)\) and \((2/5,3/5)\). The cut-down and trace calculations of §~\hyperlink{j143}{12.7} give \(d_0,D\in B\) with arbitrarily small norms and

\JSdisplay{\begin{aligned}[c]
T&=\Gamma(w_0)+\Gamma(d_0)+\Gamma(D),\\
d_0&=1_{J_0}(W)d_0 1_{J_0}(W),\\
D&=E'DE',\qquad E'=1_{[10r,1]}(W).
\end{aligned}}
To divide the norms, vary \(\alpha'\) in \([\alpha-\gamma,\alpha+\gamma]\) with \(0<\gamma<\min(\alpha,\beta)/4\) and put \(\beta'=1-\alpha'\). Keep the module transport and the correction factors just chosen fixed. Let \(m(x)\) be zero up to \(6r\), one from \(8r\) onwards and affine in between. Put

\JSdisplay{\begin{aligned}[c]
F'&=\beta' W m(W),\\
w'&=(F')^{1/2}+w_0,\\
Y'&=W-(w')^*w'.
\end{aligned}}
The separated supports give \(\Gamma(w')=\Gamma(w_0)\). Moreover \(0\le Y'\le\alpha'\) and \(\left\lVert w'\right\rVert ^2\le\beta'\) as in §~\hyperlink{j142}{12.7}. On \(E'\) the initial factors reduce to \(\sqrt{\alpha'}W^{1/2}\) and \(\sqrt{\beta'}W^{1/2}\). On \(E'\) insert the term \(D\) according to the formula for \(x,y\) of §~\hyperlink{j143}{12.7}, now with the primed parameters. Expanding gives

\JSdisplay{\begin{aligned}[c]
x^*x+y^*y&=W,\\
xx^*+yy^*&=p-\Gamma(d_0).
\end{aligned}}
For \(\left\lVert D\right\rVert <1\) the squared norms are bounded above, uniformly in \(\alpha'\), by \(\alpha'+3\left\lVert D\right\rVert\) and \(\beta'+3\left\lVert D\right\rVert\), respectively. Indeed, on \(E'\) we now have \(\left\lVert G E'\right\rVert \le1\). The right product equation gives the corresponding lower bounds. In particular,

\JSdisplay{\begin{gathered}[c]
\left\lvert \left\lVert x\right\rVert ^2-\alpha'\right\rvert \le3\left\lVert D\right\rVert ,\\
0\le\left\lVert x\right\rVert ^2+\left\lVert y\right\rVert ^2-1\le6\left\lVert D\right\rVert  .
\end{gathered}}
Choose \(3\left\lVert D\right\rVert <\gamma\) and \(6R\left\lVert D\right\rVert <\delta\). The function \(\alpha'\mapsto\left\lVert x\right\rVert ^2\) is continuous. Its values at the two ends of the parameter interval lie respectively below and above \(\alpha\). The intermediate value theorem gives a choice with \(\left\lVert x\right\rVert ^2=\alpha\). Transporting back and rescaling proves the theorem. The proof for the Borel calculus is that of §~\hyperlink{j143}{12.7} with a single window.

\hypertarget{j143}{}
\topic{The remaining error and the exact spectral projections}
Put \(L_0=L\) and \(L_1=S\). In \(C_i\) one may replace \(T\) by \(T_i\), since in these coordinates the other two spectral functions have supports orthogonal to \(\chi_i\). Define

\JSdisplay{\begin{aligned}[c]
H_i&=T_i-C_i+L_i C_i L_i^*
                        \quad(i=0,1),\\
T&=\Gamma(w_*)+T_m+H_0+H_1 .
\end{aligned}}
The elements \(H_i\) are traceless. Their supports in \(W\)-coordinates lie in the intervals

\JSdisplay{\begin{aligned}[c]
J_0&=[r/2,15r],\\
J_1&=[1-15r,1-r/2] .
\end{aligned}}
At the lower end put \(P=1_{(0,r/2]}(W)\). The cut-down inequalities give

\JSdisplay{P\le1_{(0,dr/2]}(p)\le1_{(0,d^2r/2]}(W).}
The last subspace lies where \(\chi_0=1\). Hence the ranges of \(\psi_0(p)P\) and \(\psi_0(W)P\) both lie there, and \((T_0-C_0)P\) vanishes. The additional term \(LC_0L^*\) lies in \(M\). At the upper endpoint apply the same calculation to \(P'=1_{[1-r/2,1]}(W)\). The twice-enlarged upper subspace begins at \((1-r/2)/d^2>1-r\), where \(\chi_1=1\). The additional term \(SC_1S^*\) lies in \(M_1\).

\runinheading{Small factors for the three traceless terms.} The linear maps taking \(T_i\) to \(H_i\) have norm at most three and fix \([K_i,W]\). Hence in each case \(H_i/\theta\) converges in norm to \([K_i,W]\ne0\). This was already shown for \(T_m/\theta\). Thus for all three terms \(H\) the quotient \(\sigma(\left\lvert H\right\rvert )/\left\lVert H\right\rVert\) is uniformly bounded away from zero. Normalizing the trace on the support preserves this lower bound. By \hyperlink{r90x0}{Lemma~1.2},

\JSdisplay{\begin{gathered}[c]
\Gamma(d_0)=H_0,\quad\Gamma(d_1)=H_1,\\
\Gamma(D)=T_m,\qquad D=EDE,\\
d_i=1_{J_i}(W)d_i1_{J_i}(W),\\
\max(\left\lVert d_0\right\rVert ^2,\left\lVert d_1\right\rVert ^2,\left\lVert D\right\rVert ^2)\le C_r\theta .
\end{gathered}}
\runinheading{Inserting \(D\).} Let \(q=\min(\sqrt{\alpha/\beta},\sqrt{\beta/\alpha})\). Choose \(\theta\) so small that \(\left\lVert D\right\rVert ^2<10r\) and \(\left\lVert D\right\rVert <q(1-\sqrt{1-10r})\). Set

\JSdisplay{\begin{aligned}[c]
G&=(W-D^*D)^{1/2},\\
Z&=G-W^{1/2},\\
x&=Y^{1/2}+\sqrt\alpha\,Z+\sqrt\beta\,D,\\
y&=w_*+\sqrt\beta\,Z-\sqrt\alpha\,D .
\end{aligned}}
On \(E\) we have \(x=\sqrt\alpha\,G+\sqrt\beta\,D\) and \(y=\sqrt\beta\,G-\sqrt\alpha\,D\). By \(\left\lVert GE\right\rVert \le\sqrt{1-10r}\) the required norm bounds \(\sqrt\alpha,\sqrt\beta\) hold there. Outside \(E\) the elements \(Z,D\) vanish. Expanding on these two reducing subspaces gives

\JSdisplay{\begin{aligned}[c]
x^*x+y^*y&=W,\\
xx^*+yy^*&=W+\Gamma(w_*)+\Gamma(D)\\
          &=p-H_0-H_1 .
\end{aligned}}
Since the upper bounds sum to \(\left\lVert W\right\rVert =1\), we obtain \(\left\lVert x\right\rVert ^2=\alpha\) and \(\left\lVert y\right\rVert ^2=\beta\). The compact module maps \(V^*x,V^*y\) from \(F\) to \(\overline{aA}\) belong to \(\overline{aAb}\). Rescaling by \(\sqrt R\) gives \(v,w\). For \(z_i=\sqrt R\,V^*d_iV\), the reverse cut-down inequalities of \(J_i\) give the intervals \(I_i\) stated in \hyperlink{r169x3}{Theorem~8.3}. Indeed, \([r/(2d),15rd]\) and \([(1-15r)/d,d(1-r/2)]\) already lie strictly inside \(I_0/R\) and \(I_1/R\), respectively. Continuous cutoffs using this gap give the same support assertion in \(A^{**}\).

\runinheading{Borel calculus.} Both \(P_i\) reduce \(h\) and \(k\). On their complement \(h=k\). On \(P_i\) the norm of the difference is at most \(\left\lVert z_i\right\rVert ^2\). Choose this norm also less than \(Rr/24\), the distance from \(I_i\) to the complement of \(O_i\). On \(P_i\) the spectra of both compressions then lie in \(O_i\). This gives the assertion for all Borel functions simultaneously.
\end{proof}

\hypertarget{j151}{}
\topic{Spectral windows for a variable division of norms}
Let \(A=\mathcal Z\), let \(h=\iota_0(H)\) be as in §~\hyperlink{j12}{3.4}, and write \(R=\left\lVert h\right\rVert =1/2\), \(a=h_+\) and \(b=h_-\). Put \(\Gamma(z)=zz^*-z^*z\). Fix \(0<c<R/2\), \(\varepsilon>0\) and a dimensionless number \(0<r<c/(100R)\). The intervals

\JSdisplay{\begin{aligned}[c]
I_r&=R[1-16r,\,1-r/3],\\
O_r&=R(1-17r,\,1-r/4)
\end{aligned}}
lie strictly below \(R\). Put \(P_r=1_{I_r}(a)\) in \(A^{**}\).

\hypertarget{j152}{}
\topic{The lower self-commutator with an upper bound on its support}
In the proof scale \(a,b\) to norm one. On \(F=\overline{bA}\) let \(W=b\) and \(B=\mathcal K(F)\). Write \(\sigma\) for the trace normalized on the module support. Choose \(1<d<1+r/100\). Let \(\varphi\) be zero up to \(1-14r\), one from \(1-12r\) onwards and affine in between. Put

\JSdisplay{\begin{aligned}[c]
\psi_1(u)&=u\varphi(u),\\
\psi_0(u)&=u-\psi_1(u),\\
E&=1_{(0,1-10r]}(W).
\end{aligned}}
\begin{lemma}\leavevmode\label{r152x2}\hypertarget{r152x2}{}\ignorespaces
For each \(\rho>0\) there are a unitary module map \(V:\overline{aA}\to F\) and an element \(D\in B\) such that, with \(p=VaV^*\) and \(T_i=\psi_i(p)-\psi_i(W)\),

\JSdisplay{\begin{aligned}[c]
T_0&=\Gamma(D),\qquad D=EDE,\\
D^*D&\le\rho W^2,\qquad DD^*\le\rho W^2 .
\end{aligned}}
The choices can also be made along \(\theta\downarrow0\) so that \(T_1/\theta\) converges in norm to a fixed nonzero operator supported in \((1-9r,1-8r)\) for \(W\). As \(\theta\downarrow0\), both relative bounds can also be made arbitrarily small.
\end{lemma}

\begin{proof}
 Use the grid identifications and the fixed column \(X\) of §~\hyperlink{j147}{6.5} with exponent \(1\). Denote the sequence of unitarily transported operators constructed there by \(p'_n\). Then

\JSdisplay{\begin{gathered}[c]
(p'_n-W)X=0,\\
\left\lVert p'_n-W\right\rVert \longrightarrow0 .
\end{gathered}}
The column \(X\), its image under \(W\) and the deviations of the two correcting unitaries from the identity are supported in the \(W\)-spectral subspace below \(3/4\). For the unitaries \(u_n\) of §~\hyperlink{j147}{6.5} this follows from their three intervals. For the polar extension of §~\hyperlink{j148}{6.5} the ranges of both row maps lie there. The additional term \(Z_0\) is supported low in the spectrum. The formula for \(M\) acts as the identity on the orthogonal complement, as does its polar factor. Thus the original grid inclusions are preserved at the upper cut levels.

Choose skew-adjoint elements \(K_0,K_1\in B\) with \([K_i,W]\ne0\) supported on both sides in \((0.78,0.80)\) and \((1-9r,1-8r)\), respectively. Two separated subintervals in each case give such operators as in §~\hyperlink{j131}{12.7}. Set

\JSdisplay{\begin{gathered}[c]
U_\theta=\exp\bigl(\theta(K_0+K_1)\bigr),\\
p=U_\theta p'_n U_\theta^* .
\end{gathered}}
Choose \(n=n(\theta)\) so large that \(\left\lVert \psi_i(p'_n)-\psi_i(W)\right\rVert \le\theta^2\) holds for both \(i\). This follows by continuous functional calculus. The two test intervals are disjoint. On its own interval each function satisfies \(\psi_i(u)=u\), and on the other \(\psi_i(u)=0\). It follows that

\JSdisplay{T_i/\theta\longrightarrow[K_i,W],
\qquad \sigma(T_i)=0 .}
For the trace equation use equality of the positive distributions of \(a,b\) and trace preservation on compact module operators. The rotation fixes \(X\) and \(WX\), hence \(pX=WX\). For \(W\) and \(p\) the ranges of \(X\) lie below \(1-14r\). For \(p\) this follows from the upper grid comparison, since \((1-14r)/d>3/4\) and the rotations preserve the relevant high cut-downs. Thus \(T_0X=0\). Moreover,

\JSdisplay{\begin{aligned}[c]
T_0&=ET_0E,\\
T_1&=E_1T_1E_1,\\
E_1&=1_{[1-15r,1]}(W).
\end{aligned}}
For the first line use \(d(1-12r)<1-10r\), and for the second \((1-14r)/d>1-15r\). The rotations cross none of these cut levels.

Let \(P=s(\left\lvert T_0\right\rvert )\) in the faithful tracial representation. From \(T_0X=0\) we obtain \(X^*P=0\). As in §~\hyperlink{j149}{6.5} we have \(X=if+\sum_{j=1}^3 L_j x\) with \(x=W|_{\overline{g(W)A}}\) and \(f=1\) up to \(s\). On \(0<W\le s\) this equation gives \(\left\lVert W^{-1}1_{(0,s]}(W)P\right\rVert \le3\), and above it the bound \(s^{-1}\) holds. Thus

\JSdisplay{P\le (3+s^{-1})^2W^2,\qquad P\le E .}
The nonzero norm limit of \(T_0/\theta\) and faithfulness of \(\sigma\) give \(\sigma(\left\lvert T_0\right\rvert )\ge\gamma\left\lVert T_0\right\rVert\) with a fixed \(\gamma>0\). Normalization on the support of \(\left\lvert T_0\right\rvert\) preserves the bound. By \hyperlink{r90x0}{Lemma~1.2} there is \(D\in\operatorname{her}(\left\lvert T_0\right\rvert )\) with \(\Gamma(D)=T_0\) and \(\left\lVert D\right\rVert ^2\le C_\gamma\left\lVert T_0\right\rVert\). Since \(PDP=D\), both order estimates and \(D=EDE\) follow.
\end{proof}

\hypertarget{j153}{}
\topic{The upper rotation and the two factors}
Retain \(p,T_0,T_1,D\) from §~\hyperlink{j152}{12.7}. Set

\JSdisplay{\begin{aligned}[c]
Q&=1_{[1-3r/2,1]}(W),\\
M&=1_{(1-6r,1-3r)}(W).
\end{aligned}}
As in §§~\hyperlink{j136}{6.4} and \hyperlink{j142}{12.7}, there is a fixed \(S\in\mathcal U(\widetilde B)\) with \(SQS^*\le M\) and \(S^2Q=-Q\). The rotation is the identity outside \((1-6r,1]\) and therefore commutes with \(E\). Here we use uniform distribution. The interval \((1-2r,1]\) has conditional tracial mass \(2r\), and the target interval has mass \(3r\). Strict comparison with a continuous cutoff and the unitary polar extension give \(S\) as in §~\hyperlink{j136}{6.4} \cite[Proposition~4.1]{rordam-winter}.

Let \(\chi=\chi(W)\) be zero up to \(1-3r/2\), one from \(1-r\) onwards and affine in between. Define

\JSdisplay{\begin{gathered}[c]
A_1=\chi(1-W)\chi,\\
B_1=\chi(1-p)\chi,\\
C=\chi T_1\chi,\qquad H=T_1-C+SCS^* .
\end{gathered}}
We have \(0\le A_1,B_1\le 2rQ\). For \(B_1\) use \(Q\le1_{[(1-3r/2)/d,1]}(p)\). Also \(C=\chi(p-W)\chi\), since \(T_0\) is supported by \(E\).

\runinheading{The single remainder.} With \(J=[1-15r,1-r/2]\) we have

\JSdisplay{H=1_J(W)H1_J(W),\qquad \sigma(H)=0 .}
For the lower cutoff use the support of \(T_1\) from §~\hyperlink{j152}{12.7} and \(SQS^*\le M\). For the upper one put \(P'=1_{[1-r/2,1]}(W)\). Two successive upper cut comparisons place \(P'\) first in the \(p\)-subspace above \((1-r/2)/d\) and then in the \(W\)-subspace above \((1-r/2)/d^2>1-r\). Hence the ranges of \(\psi_1(p)P'\) and \(\psi_1(W)P'\) lie where \(\chi=1\). It follows that \((T_1-C)P'=0\), and \(SCS^*\) is orthogonal to \(P'\).

The linear map \(T_1\mapsto H\) fixes \([K_1,W]\), since \(\chi\) vanishes on the test interval. As in §~\hyperlink{j152}{12.7}, it follows from \hyperlink{r90x0}{Lemma~1.2} that

\JSdisplay{\begin{gathered}[c]
H=\Gamma(d_1),\qquad d_1\in\operatorname{her}(\left\lvert H\right\rvert ),\\
\left\lVert d_1\right\rVert ^2\longrightarrow0\qquad(\theta\downarrow0).
\end{gathered}}
\runinheading{Dividing the norms.} Write \(\alpha=t/R\) and \(\beta=1-\alpha\). Let the continuous function \(f_\beta\) equal \(\beta u\) up to \(1-8r\), equal \(\beta\) from \(1-6r\) onwards and be affine in between. Then \(\beta u\le f_\beta(u)\le\min(u,\beta)\) and \(S\) commutes with \(f_\beta(W)\). Form

\JSdisplay{\begin{aligned}[c]
X_\beta&=f_\beta(W)-A_1-SB_1S^*,\\
Y_\beta&=W-X_\beta,\qquad w_*=S X_\beta^{1/2}.
\end{aligned}}
The terms subtracted in \(X_\beta\) lie in the orthogonal subspaces \(Q,M\). There \(f_\beta(W)=\beta>2r\). Consequently \(0\le X_\beta\le\beta\) and \(Y_\beta\ge0\). On \(Q\) we have

\JSdisplay{Y_\beta Q=
\bigl(\alpha-(1-\chi^2)(1-W)\bigr)Q .}
On \(M\) we have \(Y_\beta\le(1-3r-\beta+2r)1\), and on the remaining subspace \(Y_\beta=W-f_\beta(W)\le\alpha\). These three subspaces reduce \(Y_\beta\). Hence \(Y_\beta\le\alpha\). Since \(S^2Q=-Q\), subtraction gives

\JSdisplay{\Gamma(w_*)=C-SCS^* .}
On \(E\) the two initial factors \(Y_\beta^{1/2}\) and \(w_*\) equal \(\sqrt\alpha\,W^{1/2}\) and \(\sqrt\beta\,W^{1/2}\), respectively. The operator \(D=EDE\) of §~\hyperlink{j152}{12.7} can be inserted throughout this region. Choose \(\rho<1\) and set

\JSdisplay{\begin{aligned}[c]
G&=(W-D^*D)^{1/2},\\
Z&=G-W^{1/2}.
\end{aligned}}
By \(D^*D\le\rho W^2\le W\) the radicand is positive even at arbitrarily small positive spectral values. The space \(E\) reduces \(G\) and \(Z=EZE\). The desired operators in \(B\) are

\JSdisplay{\begin{aligned}[c]
x_t&=Y_\beta^{1/2}+\sqrt\alpha\,Z+\sqrt\beta\,D,\\
y_t&=w_*+\sqrt\beta\,Z-\sqrt\alpha\,D .
\end{aligned}}
On \(E\) they give the scalar rotation of \(G,D\), and on \(1-E\) the two initial factors. Since \(\left\lVert GE\right\rVert \le\sqrt{1-10r}\), the same data work for all \(t\in[c,R-c]\). Choose \(\theta\) small enough that, with \(q=\sqrt{c/(R-c)}\),

\JSdisplay{\left\lVert D\right\rVert <q\bigl(1-\sqrt{1-10r}\bigr).}
The triangle inequality on \(E\) and the bounds for \(X_\beta,Y_\beta\) on \(1-E\) give \(\left\lVert x_t\right\rVert \le\sqrt\alpha\) and \(\left\lVert y_t\right\rVert \le\sqrt\beta\). The cross terms on \(E\) cancel in each sum. We obtain

\JSdisplay{\begin{aligned}[c]
x_t^*x_t+y_t^*y_t&=W,\\
x_t x_t^*+y_ty_t^*&=W+\Gamma(w_*)+\Gamma(D)\\
                   &=p-H .
\end{aligned}}
The sum of the right products has norm one. Both norm bounds are therefore equalities. Functional calculus and the piecewise affine dependence of \(\beta\) give norm continuity in \(t\).

\hypertarget{j154}{}
\topic{Transport back, spectral projections and the upper spectral endpoint}
\begin{proof}[Completion of the proof]
 In the original coordinates put

\JSdisplay{\begin{aligned}[c]
v_t&=\sqrt R\,V^*x_t,\qquad w_t=\sqrt R\,V^*y_t,\\
z&=\sqrt R\,V^* d_1V .
\end{aligned}}
The first two operators are compact maps from \(\overline{bA}\) to \(\overline{aA}\) and belong to \(\overline{aAb}\). The third belongs to \(\operatorname{her}(a)\) and is supported in \(I_r\). Indeed, the reverse cut comparisons place \(1_J(W)\) in the \(p\)-subspace corresponding to the interval

\JSdisplay{[(1-15r)/d,\, d(1-r/2)]}
whose closure lies inside \(I_r/R\). The rotations of §§~\hyperlink{j147}{6.5} and \hyperlink{j152}{12.7} commute with the \(W\)-cutoffs required here. A continuous cutoff supported in the interior of \(I_r/R\) and equal to one on the smaller interval transfers the support assertion from the faithful tracial representation to \(A^{**}\). The two equations of §~\hyperlink{j153}{12.7} give \hyperlink{r169x3}{Theorem~8.3}.

Choose also \(\left\lVert z\right\rVert ^2<\min(\varepsilon,Rr/24)\). Since \(zz^*,z^*z\) lie between \(0\) and \(\left\lVert z\right\rVert ^2 1\), we have \(\left\lVert \Gamma(z)\right\rVert \le\left\lVert z\right\rVert ^2\). The projection \(P_r\) reduces \(h\) and \(k\). They agree on \(1-P_r\). On \(P_r\) the spectrum of \(h\) lies in \(I_r\) and the spectrum of \(k\) is at distance at most \(\left\lVert \Gamma(z)\right\rVert\) from \(I_r\). The distance from \(I_r\) to the complement of \(O_r\) is \(Rr/12\). Both compressed spectra therefore lie in \(O_r\). This proves equality of the Borel calculi as claimed in §~\hyperlink{j151}{12.7}. Orthogonality of \(a,b\) also gives \(k_-=b\) and \(k_+=a-\Gamma(z)\).

\runinheading{Equal norms.} For \(t=R/2\) write \(v=v_t\) and \(w=w_t\). With \(X=v+w^*\) and \(Y=v^*-w\) we have

\JSdisplay{\begin{gathered}[c]
h=[X,Y]+\Gamma(z),\\
\left\lVert X\right\rVert \,\left\lVert Y\right\rVert =R/2=1/4 .
\end{gathered}}
The norms are already attained in \(\mathcal Z\). On the entire negative spectrum, at zero, on any prescribed compact subinterval of \((0,R)\) for sufficiently small \(r\), and at the upper endpoint, the Borel calculus agrees with that of \(h\). For the embeddings of §~\hyperlink{j32}{4.3} this \(k\) also requires at least two directed factors. Otherwise a factor \(u\) with \(uu^*=k_+\) and \(u^*u=b\) would give, on each nonempty compact interval \(L\) with nonempty interior lying below \(I_r\) and above zero, a nonzero operator \(1_L(a)u\) in the tracial factor. By \(a1_L(a)u=1_L(a)ub\) it anticommutes with \(h\), contradicting §~\hyperlink{j32}{4.3}.
\end{proof}

\runinheading{Why the weighted bound of §~\hyperlink{j149}{6.5} can fail at the upper endpoint.} Consider an embedding of §~\hyperlink{j87}{3.6} with a representation \(\pi\) in which \(-R\) is an eigenvalue and \(+R\) is not an eigenvalue of \(\pi(h)\). For each module unitary \(V\) as above, \(W\) then has eigenvalue one on the represented negative support module, whereas \(p=VaV^*\) has no eigenvalue one on that space. Here \(a,b\) have been normalized to norm one. Tensoring the module unitary with the representation Hilbert space gives a unitary between the two support spaces.

Let \(e=1_{\{1\}}(W)\) in this representation. For \(C>0\) and \(\nu>0\) even the one-sided bound

\JSdisplay{p-W\ge -C(1-W)^\nu}
would be impossible. It would give \(epe\ge e\). Then \(p\le1\) would imply \((1-p)^{1/2}e=0\) and hence \(pe=e\ne0\). In particular, for these embeddings one cannot repeat the lower construction at the upper end by requiring, for instance, \(D^*D\le C(1-W)^\nu\) for \(p-W=\Gamma(D)\), since \(\Gamma(D)\ge -D^*D\).

The asymmetry of the endpoint eigenspaces thus rules out this argument for the embeddings of §~\hyperlink{j87}{3.6}.

\hypertarget{j160}{}
\topic{The support trace of the error band}
Let \(A=\mathcal Z\), let \(h=\iota_0(H)\) be as in §~\hyperlink{j12}{3.4}, and write \(R=1/2\), \(a=h_+\) and \(b=h_-\). The tracial measure of \(h\) is uniform on \([-R,R]\). Fix \(0<c<R/2\) and \(0<r<c/(100R)\). For the intervals \(I_r,O_r\) from §~\hyperlink{j155}{8.3} write

\JSdisplay{\begin{aligned}[c]
P_r&=1_{I_r}(a),\\
m_r&=\tau^{**}(P_r)=47r/6,\\
d_\tau(x)&=\tau^{**}(s(x))\quad(x\ge0).
\end{aligned}}
\hypertarget{j156}{}
\topic{A unitary change of the second factor}
For §~\hyperlink{j156}{12.7}, scale \(a,b\) to norm one. On \(F=\overline{bA}\) let \(W=b\), let \(B=\mathcal K(F)\), and let \(\sigma\) be the trace normalized on the module support. Use the data of §~\hyperlink{j152}{12.7}. Write

\JSdisplay{\begin{aligned}[c]
J_M&=(1-6r,1-3r),\\
M&=1_{J_M}(W),\\
D_M&=\operatorname{her}(\phi(W)),\\
Q&=1_{[1-3r/2,1]}(W),
\end{aligned}}
where \(\phi\ge0\) is continuous and positive precisely on \(J_M\). With \(\chi\) from §~\hyperlink{j153}{12.7} put \(A_1=\chi(1-W)\chi\) and \(T=S A_1 S^*\). We have \(0\ne T\in D_M\). Indeed §~\hyperlink{j136}{6.4} gives a unitary \(u\) with \(SQ=uQ\) and \(u(e(W)-1/2)_+u^*\in D_M\), where \(e(W)Q=Q\). Membership then follows from \(A_1\le2\left\lVert A_1\right\rVert (e(W)-1/2)_+\). Since \(\chi=1\) on an open interval below one, \(A_1\ne0\).

\runinheading{Choosing \(S\).} The upper rotation of §~\hyperlink{j153}{12.7} may be unitarily changed to \(V_0 S V_0^*\) with \(V_0-1\in D_M\). Indeed, \(V_0\) fixes \(Q\), preserves \(M\) and commutes with \(f_\beta(W)\), which is constant there. All calculations of §~\hyperlink{j153}{12.7} still hold. In this way choose \(S\) with the following property for every real continuous function \(g\) on \([0,1]\).

\JSdisplay{[T,g(W)]=0\quad\Longrightarrow\quad
g|_{J_M}\in\mathbb R1 .}
For the proof choose, in each open interval \(J\) with rational endpoints and closure in \(J_M\), a nonzero positive continuous function \(e_J\) compactly supported in \(J\). For each pair of intervals \(I,J\) with disjoint closures it suffices to obtain

\JSdisplay{e_I(W) T e_J(W)\ne0 .}
If \(g\) is nonconstant on \(J_M\), there are two such intervals whose closures have disjoint compact images under \(g\). A continuous cutoff in \(g(W)\) then separates the supports. If \(T\) commuted with \(g(W)\), the displayed entry would vanish.

The required nonvanishing conditions are open and dense in the complete metric group of unitaries \(V_0\) with \(V_0-1\in D_M\). To prove density, represent \(D_M\) irreducibly. The representation is faithful because \(D_M\), as a hereditary subalgebra of \(\mathcal Z\), is simple. The algebra \(D_M\) has no unit, since its image in \(\mathcal Z\) would be a nontrivial projection. Hence every unitary conjugate of \(T\) is a nonscalar self-adjoint operator.

For such an operator there are two orthonormal vectors with a nonzero mixed matrix entry. Choose two more orthonormal unit vectors in the ranges of \(e_I(W)\) and \(e_J(W)\). A unitary on the finite-dimensional span of the two pairs takes the first pair to the second. Choose a self-adjoint logarithm of this unitary. By Kadison's transitivity theorem \cite[Theorem~1]{kadison} there is \(L=L^*\in D_M\) whose exponential unitary has the same action on this span. The mixed entry after conjugation is therefore nonzero at angle one. Norm-analytic dependence on \(s\) under conjugation by \(\exp(\mathrm i sL)\) gives nonzero entries at angles arbitrarily close to zero. This proves density starting from any unitary. The Baire category theorem gives a single choice for the countably many pairs.

\runinheading{The change in the sum of products.} For \(p=VaV^*\), \(H\) and \(x_t,y_t\) of §~\hyperlink{j152}{12.7} write \(L_0=p-H\). The space \(M\) reduces \(y_ty_t^*\), and with \(\beta=1-t/R\) we have

\JSdisplay{M y_t y_t^*M=\beta M-T .}
Indeed, the final product on this space is \(S X_\beta S^*\), and after two rotations the term \(B_1\) of §~\hyperlink{j153}{12.7} is supported in \(Q\). For any unitary \(u\) with \(u-1\in D_M\), now replace only \(y_t\) by \(u y_t\). Both individual norms and the right sum \(W\) are preserved exactly. For the left sum one obtains, independently of \(t\),

\JSdisplay{\begin{aligned}[c]
L(u)&=x_tx_t^*+u y_t y_t^*u^*\\
    &=L_0+T-uTu^* .
\end{aligned}}
\hypertarget{j157}{}
\topic{Matching the traces simultaneously}
Put \(F_j(s)=f_j(Rs)\). For complex-valued tests use their real and imaginary parts. From the real linear span of the real-valued functions choose representatives \(F_1,\ldots,F_m\) of a basis modulo affine functions. For every \(L(u)\) the traces of the constant and linear functions already agree with those of \(p\). If \(m=0\), §~\hyperlink{j151}{12.7} suffices. Otherwise put

\JSdisplay{\begin{gathered}[c]
B_j=\mathrm i[T,F_j'(W)]\in (D_M)_{\mathrm{sa}},\\
G_{ij}=\sigma(B_i B_j).
\end{gathered}}
The real Gram matrix \(G\) is positive definite. If a real linear combination of the \(B_j\) were zero, §~\hyperlink{j156}{12.7} would imply that the corresponding combination of the \(F_j'\) is constant on \(J_M\). By the identity theorem for real-analytic functions the combination of the \(F_j\) would be affine on the entire interval. The choice of basis and faithfulness of \(\sigma\) prove the assertion.

For \(s\in\mathbb R^m\) write

\JSdisplay{\begin{aligned}[c]
u(s)&=\exp\left(\mathrm i\sum_{j=1}^m s_jB_j\right),\\
L(s)&=L_0+T-u(s)T u(s)^* .
\end{aligned}}
The case \(\eta=1\) proves the theorem. The parameter \(0\le\eta\le1\) also accounts for the mixed traces of §~\hyperlink{j158}{8.4}. With \(E(s)=L(s)-p\) and \(P_v=p+v\eta E(s)\) put

\JSdisplay{\mathcal F_i(s)=\int_0^1
 \sigma\left(F_i'(P_v)\,E(s)\right)\,dv .}
For \(\eta>0\) this is the difference of the traces of \(F_i(p+\eta E(s))\) and \(F_i(p)\) divided by \(\eta\). At \(\eta=0\) we have \(\mathcal F_i(s)=\sigma(F_i'(p)E(s))\). The differentiation rule follows by holomorphic functional calculus on a neighborhood of the compact spectral interval. In the Cauchy formula, cyclicity of the trace brings the two resolvent factors together. This gives, for \(P=P^*\) and \(D=D^*\), the scalar derivative

\JSdisplay{\left.\frac{d}{dv}\sigma(F_i(P+vD))\right|_{v=0}
=\sigma(F_i'(P)D).}
At the base data \(p=L_0=W\) and \(s=0\) we have \(E(0)=0\). For every choice of \(\eta\) this gives

\JSdisplay{\begin{aligned}[c]
\partial_j \mathcal F_i
 &=-\mathrm i\,\sigma(F_i'(W)[B_j,T])\\
 &=-\sigma(B_i B_j)=-G_{ij}.
\end{aligned}}
\runinheading{Size of the change.} In the construction of §~\hyperlink{j152}{12.7} choose the grid index large enough that \(\left\lVert p'_n-W\right\rVert\) and both errors for \(\psi_0,\psi_1\) are at most \(\theta^2\). The two rotations there have disjoint test intervals. Since \(\chi[K_1,W]=0\), §~\hyperlink{j152}{12.7} gives in norm

\JSdisplay{\begin{aligned}[c]
p&=W+\theta[K_0+K_1,W]+O(\theta^2),\\
H&=\theta[K_1,W]+O(\theta^2),\\
L_0&=W+\theta[K_0,W]+O(\theta^2).
\end{aligned}}
The trace of \(F_i'(W)[K_1,W]\) is zero. The holomorphic function \(F_i'\) is operator Lipschitz on a fixed norm neighborhood of \(W\), by the resolvent identity on a fixed contour. Substitution therefore gives, uniformly in \(\eta\),

\JSdisplay{\mathcal F(0)=O(\theta^2).}
On a fixed neighborhood of \((p,L_0,s)=(W,W,0)\) the derivative in \(s\) is close to \(-G\) uniformly for \(0\le\eta\le1\). Choose the neighborhood small enough that the derivative of \(s\mapsto s+G^{-1}\mathcal F(s)\) has norm at most \(1/2\). On the closed ball centered at zero with radius \(2\left\lVert G^{-1}\mathcal F(0)\right\rVert\), for small \(\theta\) we obtain a contraction of the ball into itself. Its fixed point satisfies

\JSdisplay{\mathcal F(s)=0,\qquad \left\lvert s\right\rvert =O(\theta^2).}
Within this neighborhood the solution depends continuously on \(\eta\). The constants may depend on the prescribed test functions and on \(r\).

\runinheading{Transport back.} The new remainder \(H'=p-L(s)\) is traceless, is still supported by \(1_{[1-15r,1-r/2]}(W)\) and satisfies

\JSdisplay{H'/\theta\longrightarrow[K_1,W]\ne0.}
Indeed, the change \(u(s)T u(s)^*-T\) lies in \(D_M\) and has norm \(O(\theta^2)\). Faithfulness of \(\sigma\) gives a fixed lower bound for \(\sigma(\left\lvert H'\right\rvert )/\left\lVert H'\right\rVert\) when \(\theta\) is sufficiently small. Applying \hyperlink{r90x0}{Lemma~1.2} to \(\operatorname{her}(\left\lvert H'\right\rvert )\) gives \(d\in\operatorname{her}(\left\lvert H'\right\rvert )\) with \(\Gamma(d)=H'\) and \(\left\lVert d\right\rVert ^2=O(\theta)\). Hence

\JSdisplay{\begin{aligned}[c]
v_t&=\sqrt R\,V^*x_t,\\
w_t&=\sqrt R\,V^*u(s)y_t,\\
z&=\sqrt R\,V^*dV .
\end{aligned}}
For \(\eta=1\) the equations \(\mathcal F_i(s)=0\) on the positive module give the prescribed traces. The negative part for all factors remains \(b\) in the original scaling. On the positive support the normalized module trace is the original trace divided by the mass \(1/2\) of the support. Thus the trace identity also holds for functions with \(f_j(0)\ne0\) on the whole of \(h\). The cut comparisons of §~\hyperlink{j154}{12.7} give \(z=P_r zP_r\). Shrinking \(\theta\) further yields \(\left\lVert z\right\rVert ^2<\min(\varepsilon,Rr/24)\). As in §~\hyperlink{j154}{12.7}, the spectra of \(h\) and \(k\) on \(P_r\) lie in \(O_r\), and the operators agree on \(1-P_r\). This proves \hyperlink{r169x3}{Theorem~8.3}.

\hypertarget{j162}{}
\topic{Changing both factors together}
\begin{proof}[Proof of \hyperlink{r169x3}{Theorem~8.3}]
 In the preceding construction of the trace-matched element, let \(\widetilde k\) denote the initial element and put \(a'=\widetilde k_+\). The distance \(\left\lVert a'-a\right\rVert\) can be arbitrarily small. Transport back in §~\hyperlink{j154}{12.7} already gives a fixed compact set \(J\) in the interior of \(I_r\). More precisely, for \(\kappa=1+r/100\) one may take

\JSdisplay{J=R\left[(1-15r)/\kappa,\ \kappa(1-r/2)\right].}
Indeed, in §~\hyperlink{j157}{12.7} the difference before transport back lies in the \(W\)-interval \([1-15r,1-r/2]\), and the comparison factor in §~\hyperlink{j154}{12.7} is smaller than \(\kappa\). Thus \(a'-a\) is supported by \(1_J(a)\).

Choose \((\ell,u)\) with \(J\subset(\ell,u)\) and \([\ell,u]\subset\operatorname{int} I_r\). With \(\gamma=\eta/2\), the result \hyperlink{r161x2}{Lemma~8.6} gives the first error \(H_0=a-U^*a'U\). Choose also an open interval \(L\) with closure in \(\operatorname{int} I_r\), disjoint from \([\ell,u]\) and satisfying

\JSdisplay{0<\tau^{**}(1_L(a))<\eta m_r/2 .}
In \(D_L\) there is a fixed \(K^*=-K\) such that \([K,a]\ne0\). Choose two nonzero continuous positive cutoffs on separated subintervals of \(L\). Simplicity of \(A\) provides a nonzero operator \(x\) between their supports. The separated spectra give \([x,a]\ne0\), and for \(K=x-x^*\) the two opposite corners of the commutator cannot cancel.

For \(\theta\downarrow0\) choose the initial data in §~\hyperlink{j155}{8.3} sufficiently accurately that \(\left\lVert H_0\right\rVert <\theta^2\). This is possible since \(U\to1\). Put \(V_\theta=e^{\theta K}\), \(S=U V_\theta\) and \(H=a-S^*a'S\). The changes have disjoint supports. Hence

\JSdisplay{\begin{aligned}[c]
H&=H_0+a-V_\theta^*aV_\theta,\\
H/\theta&\longrightarrow [K,a]\ne0,\\
d_\tau(\left\lvert H\right\rvert )&<\eta m_r .
\end{aligned}}
The trace of \(H\) is zero. Indeed, \(\tau(a')=\tau(a)\) by \hyperlink{r169x3}{Theorem~8.3} and its product equations. Norm convergence and faithfulness of \(\tau\) give

\JSdisplay{\frac{\tau(\left\lvert H\right\rvert )}{\left\lVert H\right\rVert }
\longrightarrow
\frac{\tau(\left\lvert [K,a]\right\rvert )}{\left\lVert [K,a]\right\rVert }>0 .}
The trace normalized on \(s(\left\lvert H\right\rvert )\) is at least \(\tau\) on \(\left\lvert H\right\rvert\). Thus \hyperlink{r90x0}{Lemma~1.2} gives \(z\in\operatorname{her}(\left\lvert H\right\rvert )\) with \(H=\Gamma(z)\) and \(\left\lVert z\right\rVert ^2\le C\left\lVert H\right\rVert\). The constant \(C\) is the same for all sufficiently small \(\theta\). It follows that \(\left\lVert z\right\rVert ^2<\varepsilon\). By \(H=P_rHP_r\) we also have \(z=P_r zP_r\).

Multiply both factors of \hyperlink{r169x3}{Theorem~8.3} on the left by \(S^*\). This preserves their norms, the sum of right products and norm continuity in \(t\). On the left this gives \(S^*a'S=a-H\). Since \(S-1\) belongs to \(\operatorname{her}(a)\), we have \(S^*bS=b\) and \(k=S^*\widetilde k S\). Thus all the required traces agree. For \(g|_{O_r}=0\) we have \(g(h)P_r=0\) and \(S-1=P_r(S-1)P_r\). From §~\hyperlink{j155}{8.3} we obtain \(g(k)=S^*g(h)S=g(h)\).
\end{proof}

\hypertarget{j165}{}
\topic{Incorporating a local self-commutator into the two factors}
Use the normalized module coordinates of §~\hyperlink{j152}{12.7}. On \(F=\overline{bA}\) let \(B=\mathcal K(F)\), \(W=b/R\) and \(p=V(a/R)V^*\) for the unitary module map \(V\) introduced there. Write \(\alpha=t/R\) and \(\beta=1-\alpha\). For the open interval

\JSdisplay{\begin{gathered}[c]
J=(1-10r,1-8r),\\
P=1_J(W)
\end{gathered}}
the projection \(P\) reduces both factors \(x_t,y_t\) from §~\hyperlink{j153}{12.7}. On \(P\) they are exactly \(\sqrt{\alpha}\,W^{1/2}\) and \(\sqrt{\beta}\,W^{1/2}\). Indeed, the lower correction factor is supported below \(J\), the upper rotation acts as the identity there, and \(f_\beta(W)=\beta W\) on \(P\). The change in §~\hyperlink{j157}{12.7} also acts outside \(J\).

\begin{lemma}\leavevmode\label{r165x3}\hypertarget{r165x3}{}\ignorespaces
Let \(d=PdP\in B\). If \(\left\lVert d\right\rVert\) is sufficiently small, the factors can be changed by elements of \(P B^{**}P\cap B\) so that

\JSdisplay{\begin{aligned}[c]
x_t'^*x_t'+y_t'^*y_t'&=W,\\
x_t'x_t'^*+y_t'y_t'^*&=L+\Gamma(d),\\
L&=x_tx_t^*+y_ty_t^* .
\end{aligned}}
Both norms are preserved exactly. The construction works simultaneously and norm continuously in \(t\). It applies on any smaller interval independently of changes on disjoint intervals.
\end{lemma}

\begin{proof}
 Write \(\ell=1-10r\), \(u=1-8r\) and \(q=\sqrt{c/(R-c)}\). It suffices to have \(\left\lVert d\right\rVert ^2<\ell\) and \(\left\lVert d\right\rVert <q(1-\sqrt u)\). Put

\JSdisplay{\begin{aligned}[c]
G&=(W-d^*d)^{1/2},\quad Z=G-W^{1/2},\\
x'_t&=x_t+\sqrt\alpha\,Z+\sqrt\beta\,d,\\
y'_t&=y_t+\sqrt\beta\,Z-\sqrt\alpha\,d .
\end{aligned}}
We have \(Z=PZP\in B\). On \(P\) the new pair is the scalar orthogonal rotation of \((G,d)\). The right sum of products is \(G^2+d^*d=W\) and the left sum is \(G^2+dd^*=W+\Gamma(d)\) on \(P\). By \(\left\lVert GP\right\rVert \le\sqrt u\) the bounds \(\sqrt\alpha,\sqrt\beta\) hold there. On \(1-P\) the factors remain as before. The right sum of products has norm one, forcing both norm equalities.
\end{proof}

\hypertarget{j164}{}
\topic{A fixed cut-down and distinct eigenspaces}
Let $0<c<R/2$ and $0<r<c/(100R)$, and suppose the analytic test functions are defined on an open interval containing $[-R,R]$. The upper error bands and the support bound are given in Section~\hyperlink{j169}{8.3}.

Let \(A=\mathcal Z\), \(h=\iota_0(H)\), \(R=1/2\), \(a=h_+\) and \(b=h_-\). Fix \(0<c<R/2\), \(0<r<c/(100R)\) and the intervals \(I_r,O_r\) from §~\hyperlink{j155}{8.3}. In the interior of \(I_r\) fix the open interval

\JSdisplay{J_*=R\left(1-\tfrac{35}{4}r,\ 1-\tfrac{17}{2}r\right)}
On this interval, changing both factors eliminates the entire leading error of §~\hyperlink{j158}{8.4}.

\runinheading{Required changes to the factors.} For the same data one can choose a continuum of models, all \textbf{with the same full tracial measure}. Each model satisfies \(\tau(f_j(k))=\tau(f_j(h))\) for every prescribed \(j\). Their positive parts are pairwise unitarily inequivalent in \(A^{**}\) and are also unitarily inequivalent to \(a\). Nevertheless, for any two distinct models \(k,l\) in this family,

\JSdisplay{\inf_{u\in\mathcal U(\widetilde{\operatorname{her}(a)})}
       \left\lVert u^*k_+u-l_+\right\rVert =0 .}
The obstruction can be kept fixed as the accuracy increases. There are a fixed separable representation \(\pi\) and a point \(\lambda\in I_r\) outside \(\overline{J_*}\) with the following property. For every tolerance, every support bound and every finite list of tests one of the models can be chosen to satisfy

\JSdisplay{\begin{aligned}[c]
1_{\{\lambda\}}(\pi(k_+))&\ne0,\\
1_{\{\lambda\}}(\pi(a))&=0 .
\end{aligned}}
\hypertarget{j166}{}
\topic{Eliminating the leading error while preserving the trace constraints}
Choose open intervals with

\JSdisplay{\begin{gathered}[c]
\overline{J_*/R}\subset J_0\Subset J_1\Subset J_2,\\
J_2\Subset(1-9r,1-8r).
\end{gathered}}
Here \(\Subset\) denotes compact containment. The operator \(K_1\) of §~\hyperlink{j152}{12.7} may be chosen with compact spectral support in \(J_*/R\) while still satisfying \([K_1,W]\ne0\). Choose a continuous real function \(\psi\) compactly supported in \(J_2\) with \(\psi(s)=s\) on \(J_1\). Set

\JSdisplay{T_{\mathrm{m}}=\psi(p)-\psi(W).}
The grid factor of §§~\hyperlink{j147}{6.5} and \hyperlink{j152}{12.7} may be arbitrarily close to one. For each interval \([l,u]\) in the part of the spectrum in question, two-sided grid comparison places its \(p\)-cut-down inside the \(W\)-cut-down for \([l/d,du]\) and conversely, provided the rotations preserve the relevant cut levels. At each required outer boundary the supports of \(K_0,K_1\) lie entirely to one side. Choose \(d\) so close to one that the enlarged cuts for \(\operatorname{supp}\psi\) lie in \(J\) and those for \(\overline{J_0}\) in \(J_1\). Then \(T_{\mathrm{m}}=P T_{\mathrm{m}}P\) and \(\sigma(T_{\mathrm{m}})=0\) for the normalized module trace \(\sigma\).

In §~\hyperlink{j152}{12.7} the grid index can also be chosen large enough to give \(\left\lVert \psi(p_n')-\psi(W)\right\rVert \le\theta^2\). On the support of \(K_1\) we have \(\psi(W)=W\), and on the support of \(K_0\) we have \(\psi(W)=0\). Hence in norm

\JSdisplay{\begin{aligned}[c]
T_{\mathrm{m}}&=\theta[K_1,W]+O(\theta^2),\\
p-L_0&=\theta[K_1,W]+O(\theta^2).
\end{aligned}}
The second line is §~\hyperlink{j157}{12.7} before the traces are matched. The nonzero limit of \(T_{\mathrm{m}}/\theta\) ensures a fixed positive lower bound for the ratio of the trace of the modulus to the norm, as in §~\hyperlink{j152}{12.7}. By \hyperlink{r90x0}{Lemma~1.2} there is \(\Gamma(d_{\mathrm{m}})=T_{\mathrm{m}}\) with \(d_{\mathrm{m}}\in\operatorname{her}(\left\lvert T_{\mathrm{m}}\right\rvert )\) and \(\left\lVert d_{\mathrm{m}}\right\rVert ^2=O(\theta)\). By \hyperlink{r165x3}{Lemma~12.16}, the element \(L_1=L_0+T_{\mathrm{m}}\) is the sum of the left products of a pair with both norms exact. It follows that \(\left\lVert p-L_1\right\rVert =O(\theta^2)\).

\runinheading{The exact spectral cut-down.} Let \(\psi_1\) be as in §~\hyperlink{j152}{12.7} and let \(f=\psi_1-\psi\). On \(J_1\) the function \(f\) vanishes. Write \(f=f_{\mathrm{l}}+f_{\mathrm{r}}\) by taking the values to the left and right of \(J_1\) separately and extending each by zero. With \(C,S\) from §~\hyperlink{j153}{12.7} we have

\JSdisplay{\begin{aligned}[c]
p-L_1&=H_{\mathrm{l}}+H_{\mathrm{r}},\\
H_{\mathrm{l}}&=f_{\mathrm{l}}(p)-f_{\mathrm{l}}(W),\\
H_{\mathrm{r}}&=f_{\mathrm{r}}(p)-f_{\mathrm{r}}(W)\\
         &\quad-C+SCS^* .
\end{aligned}}
Both differences of spectral functions have trace zero. The other two terms have opposite traces and are supported above \(J_1\). The cut comparisons place the supports of \(H_{\mathrm{l}},H_{\mathrm{r}}\) in separated \(W\)-intervals to the left and right of \(\overline{J_0}\). Both also lie in \([1-15r,1-r/2]\) because their sum is supported there (§~\hyperlink{j153}{12.7}) and their supports are orthogonal. One more grid comparison places their \(p\)-supports in fixed compact intervals to the left and right of \(\overline{J_*/R}\). It suffices to allow for two enlargements when choosing \(d\). After rescaling, both intervals lie in the interior of \(I_r\) by §~\hyperlink{j154}{12.7}. The error support assertions hold in the universal bidual. Indeed, the strict gaps allow each error in the faithful tracial representation to be multiplied on both sides by a continuous cutoff equal to one on its support and zero near the other interval. These equalities between algebra elements hold in every representation.

\runinheading{Matching the traces.} The final left multiplication of the second factor by \(u(s)\) from §~\hyperlink{j157}{12.7} changes \(L_1\) only by \(T-u(s)Tu(s)^*\) on \(M=1_{(1-6r,1-3r)}(W)\). There \hyperlink{r165x3}{Lemma~12.16} left both factors as they were. At \(p=L_1=W\) the derivative test in §~\hyperlink{j157}{12.7} therefore gives the same invertible Gram matrix after affine dependencies are removed. We already have \(\left\lVert p-L_1\right\rVert =O(\theta^2)\). The contraction argument there gives \(\left\lvert s\right\rvert =O(\theta^2)\) for all prescribed trace tests. The additional term lies in the right error interval and has trace zero. The resulting left sum \(L\) still satisfies \(\left\lVert p-L\right\rVert =O(\theta^2)\). The Borel calculi of \(L\) and \(p\) agree on \(J_*/R\), since for small \(\theta\) the compressed spectra on both error intervals remain separated from \(\overline{J_*/R}\).

\hypertarget{j168}{}
\topic{Small correction factors on both sides of the exact interval}
After transport back, \(a-a_\lambda=B_{\mathrm{l}}+B_{\mathrm{r}}\) splits into two traceless self-adjoint terms supported in fixed, separated compact subintervals of \(\operatorname{int} I_r\) to the left and right of \(\overline{J_*}\). Their norms tend to zero uniformly in \(\lambda\) because \(\left\lVert p-L\right\rVert =O(\theta^2)\) and \(\left\lVert F_x\right\rVert \le 2\theta^2/3\). Enclose the two subintervals in separated open intervals whose closures lie in \(\operatorname{int}I_r\setminus\overline{J_*}\).

On each side \(i\in\{\mathrm l,\mathrm r\}\), apply \hyperlink{r161x2}{Lemma~8.6} to \(a\) and \(a-B_i\) in a slightly smaller open interval still containing the compact support. There \(a-B_i\) is the corresponding compression of \(a_\lambda\), and outside it equals \(a\). The two unitaries act on orthogonal supports. Simultaneous left multiplication of both factors gives two errors \(B_i'\) with

\JSdisplay{\begin{gathered}[c]
P_r=1_{I_r}(a),\\
d_\tau(\left\lvert B_i'\right\rvert )<\eta\,\tau^{**}(P_r)/4 .
\end{gathered}}
Each error still has trace zero. The assertion is uniform for all \(\lambda\) in the following sense. For each \(\rho>0\) the same sufficiently small choice of \(\theta,\delta\) suffices for both norm bounds \(\left\lVert B_i'\right\rVert <\rho^2\). This uses continuity of the local choice at \(a\) in §~\hyperlink{j161}{8.4}.

On each side take an interval of positive support trace less than \(\eta\,\tau^{**}(P_r)/4\) in the strip left free at the edge, and in it choose, as in §~\hyperlink{j162}{12.7}, a fixed \(K_i^*=-K_i\) with \([K_i,a]\ne0\). Multiplying both factors on the left by the adjoints of the unitaries \(e^{\rho K_i}\) gives two orthogonal errors \(H_i\). On each side suitable initial data give, uniformly in \(\lambda\),

\JSdisplay{\begin{aligned}[c]
H_i/\rho&\longrightarrow[K_i,a],\\
d_\tau(\left\lvert H_i\right\rvert )&<\eta\,\tau^{**}(P_r)/2 .
\end{aligned}}
For small \(\rho\) the trace of \(\left\lvert H_i\right\rvert /\left\lVert H_i\right\rVert\) normalized on \(s(\left\lvert H_i\right\rvert )\) thus has a uniform positive lower bound. By \hyperlink{r90x0}{Lemma~1.2} there is \(z_i\in\operatorname{her}(\left\lvert H_i\right\rvert )\) with \(\Gamma(z_i)=H_i\) and \(\left\lVert z_i\right\rVert ^2<\varepsilon\). For \(z=z_{\mathrm{l}}+z_{\mathrm{r}}\) and \(H=H_{\mathrm{l}}+H_{\mathrm{r}}\) we obtain

\JSdisplay{\begin{aligned}[c]
\Gamma(z)&=H,\qquad \left\lVert z\right\rVert ^2<\varepsilon,\\
d_\tau(\left\lvert H\right\rvert )&<\eta\,\tau^{**}(P_r).
\end{aligned}}
The last changes conjugate the left sum unitarily and fix \(b\). They preserve both the full tracial distribution throughout the family and the eigenvalue distinctions of §~\hyperlink{j167}{8.4}. The spectral projections for \(a\) associated with the two error intervals reduce \(h,k\), and for sufficiently small \(\rho\) the compressed spectra remain inside \(O_r\setminus\overline{J_*}\). On the complement \(k=h\). This proves the assertion about the Borel calculus.

Finally, all \(k_+\) have the same spectrum \([0,R]\) and the same tracial measure. The spectrum is an interval because \(A\) has no nontrivial projections, and it contains \(0,R\) by \(b\ne0\) and agreement at the upper end. Zero is an accumulation point of the spectrum of each nonzero positive cut-down below \(R\). Its Cuntz class in \(\operatorname{her}(a)\) is determined by its support trace \cite{bassi}. Interval classification in stable rank one \cite{robert-santiago} gives approximate unitary equivalence in the unitization of \(\operatorname{her}(a)\). The failure of exact unitary equivalence follows from §~\hyperlink{j167}{8.4}.

\runinheading{Consequence for the fixed \(h\).} Fix an admissible \(\lambda\) and the representation \(\pi\) from §~\hyperlink{j167}{8.4}. Choose the support bounds and tolerances as in §~\hyperlink{j163}{8.3}. This gives \(k_n\to h\) in norm and a single hereditary subalgebra \(D=\operatorname{her}(e)\) with \(d_\tau(e)<\eta\tau^{**}(P_r)\) and \(k_n^j-h^j\in D\) for \(1\le j\le n\). At the same time, for all \(n\) and all unitaries \(U_n\in A^{**}\),

\JSdisplay{\left\lVert E_\lambda(U_n k_{n,+}U_n^*)-E_\lambda(a)\right\rVert =1 .}
\subsection{Balancing on overlapping cut-downs}
\hypertarget{j202}{}
\topic{A cut-down inside the upper rotation}
Let \(a=h_+\), \(b=h_-\), \(R=1/2\) and \(A=\mathcal Z\). Take the factors of §~\hyperlink{j171}{8.3} before the optional trace adjustments of §~\hyperlink{j172}{8.3}. Equal norm shares \(\alpha=\beta=1/2\) suffice. In normalized module coordinates write

\JSdisplay{\begin{gathered}[c]
\mathcal B=\operatorname{her}(b),\qquad W=b/R,\\
V:\overline{aA}\longrightarrow\overline{bA},\qquad p=V(a/R)V^*,\\
L=xx^*+yy^*,\qquad H=p-L,\\
x^*x+y^*y=W .
\end{gathered}}
The identity is the module identity. The products are compact module operators. Transport back gives \(v=\sqrt R\,V^*x\) and \(w=\sqrt R\,V^*y\). For fixed intervals the norm of the remainder \(H\) can be arbitrarily small.

In §~\hyperlink{j171}{8.3} the unitary \(S\) maps the high source cut-down \(Q\) into a lower interval \(M\),

\JSdisplay{\begin{aligned}[c]
Q&=1_{[q_0,1]}(W),\\
M&=1_{(m_1,m_2)}(W),\\
SQS^*&\le M,\qquad S^2Q=-Q .
\end{aligned}}
The continuous cutoff \(\chi(W)\) used there equals one from \(q_1\) onwards, where \(m_2<q_0<q_1<q_2<1\). Choose an open interval \(I\) with compact closure in \((q_2,1)\) and a compact interval \(I_0\) with nonempty interior in \(I\). For the grid factor \(d>1\) also require \(d\sup I<1\). It may be chosen arbitrarily close to one after \(I\) has been chosen. Put

\JSdisplay{\begin{aligned}[c]
P&=1_I(W),\qquad  P'=SPS^*,\\
F_0&=1_{I_0}(W),\\
F_1&=SF_0S^*,\qquad F=V^*F_1V .
\end{aligned}}
The projection \(F\) is the transported cut-down of the source operator \(W\). It lies in the original error interval \(J\) of \(a\) because \(P'\le M\) and because the cut comparison of §~\hyperlink{j171}{8.3} applies to \(V^* M V\). For the module trace \(\sigma\) normalized on \(s(b)\) we have \(\sigma(F_1)=\left|I_0\right|>0\).

\begin{theorem}\leavevmode\label{r202x8}\hypertarget{r202x8}{}\ignorespaces
For a sufficiently small initial remainder there are \(v',w'\in\overline{aAb}\) such that

\JSdisplay{\begin{aligned}[c]
v'^*v'+w'^*w'&=b,\\
\left\lVert v'\right\rVert ^2=\left\lVert w'\right\rVert ^2&=1/4,\\
F(a-v'v'^*-w'w'^*)F&=0 .
\end{aligned}}
Write \(H_A=a-vv^*-ww^*\), \(H_A'=a-v'v'^*-w'w'^*\) and \(E_b=1_{\{R\}}(b)\) in the universal bidual. For fixed windows and auxiliary functions there is a constant \(C\) independent of the size of the initial remainder such that

\JSdisplay{\begin{gathered}[c]
\max(\left\lVert v'-v\right\rVert ,\left\lVert w'-w\right\rVert )\le C\sqrt{\left\lVert H_A\right\rVert },\\
\left\lVert H_A'\right\rVert \le C\left\lVert H_A\right\rVert ,\\
v'E_b=vE_b,\qquad w'E_b=wE_b .
\end{gathered}}
The change in the final sum is supported entirely in \(V^*P'V\). In particular the equation remains exact outside the original \(J\). The windows can be chosen freely before refinement. The module identification \(V\) belongs to the respective initial pair. In \hyperlink{r206x0}{Theorem~8.9} the upper rotation is chosen so that even \(H_A'F=FH_A'=0\) holds.
\end{theorem}

\hypertarget{j204}{}
\topic{Eliminating the compression of the actual remainder}
Now use the specific remainder \(H=p-L\) from §~\hyperlink{j202}{12.8} and put \(e=\lVert H\rVert\). For \(e=0\) no change is needed. Let \(\varphi=\varphi(W)\) be a continuous cutoff with values in \([0,1]\), equal to one on \(I_0\) and compactly supported in the interior of \(I\). Write

\JSdisplay{\Phi=S\varphi S^*,\qquad B_0=S^*\Phi H\Phi S .}
Then \(B_0\) is self-adjoint and \(\left\lVert B_0\right\rVert \le e\). In two open subintervals of \(I\) separated from each other and from \(\operatorname{supp}\varphi\), choose compactly supported continuous functions of \(W\),

\JSdisplay{\begin{gathered}[c]
m\ge0,\quad\sigma(m)=1,\qquad N=N^*,\\
\sigma(N)=0,\quad \sigma(\left|N\right|)>0 .
\end{gathered}}
For \(N\) one may subtract two disjointly supported positive functions of equal integral. Uniform distribution of \(W\) ensures that they exist. Choose \(\varphi\) so as to leave room for both intervals. Set

\JSdisplay{B=B_0-\sigma(B_0)m+eN .}
Now \(\sigma(B)=0\) and \(\left\lVert B\right\rVert \le C_0e\). The disjoint support of \(N\) gives \(\sigma(\left|B\right|)\ge e\,\sigma(\left|N\right|)\). The trace normalized on \(s(\left|B\right|)\) satisfies the same lower bound. Hence \hyperlink{r90x0}{Lemma~1.2} gives, with a fixed constant,

\JSdisplay{\begin{gathered}[c]
B=zz^*-z^*z,\\
z\in\operatorname{her}(\left|B\right|),\qquad
\left\lVert z\right\rVert ^2\le C_1e .
\end{gathered}}
The support of \(z\) lies in the same compact subinterval of \(I\) as the three summands of \(B\). Apply \hyperlink{r203x7}{Lemma~8.8} with \(T=0\). For the new remainder we have the exact identities

\JSdisplay{\begin{aligned}[c]
H'&=H-SBS^*,\\
H'F_1&=(1-\Phi)HF_1,\\
F_1H'&=F_1H(1-\Phi),\\
F_1H'F_1&=0.
\end{aligned}}
Both auxiliary terms annihilate \(F_1\) and \(\Phi F_1=F_1\). This gives the formulas and \(\left\lVert H'\right\rVert \le (1+C_0)e\). If \(\varphi\) equals one on a larger compact window, all mixed compressions with \(F_1\) vanish there as well.

\runinheading{Distance between the factors.} We have \(\left\lVert U-1\right\rVert =O(\left\lVert z\right\rVert )\) because the spectral values of \(\left|1+z^*\right|\) lie between \(1-\lVert z\rVert\) and \(1+\lVert z\rVert\). Moreover \(\left\lVert K\right\rVert =O(\sqrt e)\). Throughout the reducing region \(Q+M\) the original \(X,Y\) and, for sufficiently small \(e\), also \(X+K,Y-K\) are bounded below by a fixed positive scalar. Outside \(Q+M\) the square roots do not change. For \(A_0,B_0\ge \nu1>0\) we have

\JSdisplay{\left\lVert A_0^{1/2}-B_0^{1/2}\right\rVert \le\frac{\left\lVert A_0-B_0\right\rVert }{2\sqrt\nu}.}
This follows by integrating \(e^{-tA_0^{1/2}}(A_0-B_0)e^{-tB_0^{1/2}}\) over \(t\ge0\). Thus each factor changes by at most \(C_2\sqrt e\). On \(1_{\{1\}}(W)\) we had \(X=\beta\) and \(Y=\alpha\). Since \(\sup I<1\), both \(K\) and \(U-1\) annihilate this cut-down. Thus \(x',y'\) also act there exactly as \(x,y\). Transporting back with the same \(V\) and rescaling by \(\sqrt R\) proves \hyperlink{r202x8}{Theorem~12.17}.

\hypertarget{j205}{}
\topic{The remaining mixed terms}
The exact condition for the correction of §~\hyperlink{j204}{12.8} to eliminate the entire column on \(F_1\) is

\JSdisplay{H'F_1=0\quad\Longleftrightarrow\quad(1-\Phi)HF_1=0 .}
Any change in the final sum supported by \(P'\) preserves the following part of the original column.

\JSdisplay{(1-P')H'F_1=(1-P')HF_1 .}
The distinction is already visible inside \(\mathcal B\). Choose a nonzero continuous positive cutoff \(f\) in the interior of \(I_0\) and a continuous positive cutoff \(g\ne0\) in an interval of \(W\) disjoint from \(M\). By simplicity of \(\mathcal B\) there is \(\xi\in\mathcal B\) with \(y=g\,\xi\,SfS^*\ne0\). For \(D=y+y^*\) we have

\JSdisplay{\begin{gathered}[c]
\sigma(D)=0,\qquad F_1DF_1=0,\\
(1-P')DF_1=y\ne0 .
\end{gathered}}
\runinheading{The column of the actual remainder.} Put \(C=\chi(p-W)\chi\) and \(T_1=\psi_1(p)-\psi_1(W)\), where \(\psi_1(s)=s-\phi(s)\) is the upper function of §~\hyperlink{j171}{8.3}. On \(M\) and on sufficiently small grid enlargements of it, \(\psi_1(s)=s\). By §~\hyperlink{j171}{8.3},

\JSdisplay{H=T_1-C+SCS^* .}
Since \(F_1\le M\) and since \(C\) is supported by \(Q\), we have \(CF_1=0\). The cut comparison gives \(T_1F_1=(p-W)F_1\). Choose \(\varphi=1\) on an open interval around \(I_0=[l_0,u_0]\) and refine the grid until \([l_0/d^2,d^2u_0]\) lies inside this interval and above \(q_1\). The double cut comparison of §~\hyperlink{j171}{8.3} gives

\JSdisplay{\begin{gathered}[c]
F_0\le 1_{[l_0/d,du_0]}(p)
    \le 1_{[l_0/d^2,d^2u_0]}(W),\\
\varphi C F_0=C F_0=(p-W)F_0 .
\end{gathered}}
Indeed the range of \(pF_0\) lies in the middle cut-down in the first line. Thus §~\hyperlink{j204}{12.8} removes the entire term transported from above from this column, including its mixed entries. What remains is precisely

\JSdisplay{H'F_1=(1-\Phi)(p-W)F_1 .}
\hypertarget{j207}{}
\topic{Compression to the image of the upper rotation}
Let \(A=\mathcal Z\), let \(h=\iota_0(H)\) be the element of §~\hyperlink{j12}{3.4}, and write \(a=h_+\), \(b=h_-\), \(R=1/2\) and \(\Gamma(z)=zz^*-z^*z\). Spectral projections are taken in \(A^{**}\).

The equation holds also on the image of the upper rotation. In the module coordinates \(\widehat V\), \(S\), \(W\) and \(q_2\) used in the proof we obtain

\JSdisplay{\begin{gathered}[c]
F=\widehat V^*S1_{[q_2,1]}(W)S^*\widehat V,\\
\begin{aligned}[c]
&(a-vv^*-ww^*)F\\
&\quad{}=F(a-vv^*-ww^*)=0 .
\end{aligned}
\end{gathered}}
The closed terminal interval contains \(1_{\{1\}}(W)\). This projection is nonzero in the universal bidual and has trace zero. The factors are chosen anew for each width and remainder norm.

\hypertarget{j208}{}
\topic{Three middle columns for the entire upper cut-down}
Write \(\mathcal F=\overline{bA}\), \(\mathcal B=\mathcal K(\mathcal F)=\operatorname{her}(b)\) and \(W=b/R\), and let \(\sigma\) be the trace normalized on \(s(b)\). For \(W\) the distribution is uniform on \([0,1]\). For \(\alpha=\beta=1/2\) the module identification \(V:\overline{aA}\to\mathcal F\) and the factors of §~\hyperlink{j171}{8.3} satisfy

\JSdisplay{\begin{aligned}[c]
p&=V(a/R)V^*, &x^*x+y^*y&=W,\\
L&=xx^*+yy^*, &H&=p-L .
\end{aligned}}
\runinheading{Order of the choices.} Fix \(s=0.83\) and a closed interval \(M_*\) with nonempty interior contained in the interior of \((0.87,0.93)\). Choose three distinct centers \(m_j\) and \(c>0\) such that their intervals \([m_j-3c,m_j+3c]\subset\operatorname{int}(M_*)\) are pairwise disjoint. The construction of §§~\hyperlink{j21}{12.3} and \hyperlink{j147}{6.5} gives three fixed elements \(d_j=z_j^0(z_j^0)^*\ne0\) in these intervals. After local unitary changes to the module identification we have \(p z_j^0=Wz_j^0\) for all three indices \(j\). The changes are confined to \(M_*\) and converge in norm to the identity as the grid is refined. The lower data of §~\hyperlink{j171}{8.3} lie outside \(M_*\).

Take \(\sup M_*<b_e<1\) sufficiently close to one that \(1-b_e<\min_j\sigma(s(d_j))\). Now fix \(t\in(b_e,1)\) close enough to one for the bounds of §~\hyperlink{j171}{8.3}. The two spectral values in the theorem are then

\JSdisplay{\lambda_1=Rs,\qquad \lambda_2=Rt .}
For \(\mathcal E=\overline{(W-b_e)_+A}\), strict comparison gives an isometric module embedding into each \(\overline{\left|z_j^0\right|A}\) because \(\left|z_j^0\right|\) and \(d_j\) have the same support trace. Composition with the polar map \(\left|z_j^0\right|\xi\mapsto z_j^0\xi\) gives \(Z_j:\mathcal E\to\mathcal F\) as in §~\hyperlink{j147}{6.5} (Coward–Elliott–Ivanescu \cite{coward-elliott-ivanescu}). The moment equations for \(z_j^0\) pass to \(Z_j\). For \(r=0,1,2\) we have

\JSdisplay{\begin{aligned}[c]
Z_i^*W^r Z_j&=\delta_{ij}m_{rj}1_{\mathcal E},\\
pZ_j&=WZ_j,\\
m_{0j}&=1,\qquad m_{1j}=m_j,\\
m_{2j}&=\nu_j=m_j^2+c^2 .
\end{aligned}}
Adjoints of these embeddings are understood on the bidual modules. For \(k\in\mathcal K(\mathcal E)\) both \(Z_jk\) and \(Z_ikZ_j^*\) are compact, first for rank-one operators and then by norm closure.

Put \(\delta=\rho/R\) and decrease \(\delta\) if necessary. All subsequent gaps may depend on \(\delta\). In the notation of §~\hyperlink{j171}{8.3} choose

\JSdisplay{\begin{gathered}[c]
\begin{aligned}[c]
&s-\delta/10<e_0<e_1<e_2\\
&\quad{}<m_{\mathrm f}<s+\delta/10,
\end{aligned}\\
\begin{aligned}[c]
&t-\delta/10<b_0<q_0<q_1\\
&\quad{}<q_2<u<t+\delta/10 .
\end{aligned}
\end{gathered}}
The function \(f_\beta\) equals \(\beta\) from \(m_{\mathrm f}\) onwards. Between \(\sup M_*\) and \(b_e\) choose an upper bound \(m_{\mathrm u}\) for the middle target interval. The choice of \(t\) ensures \(1-b_0<m_{\mathrm u}-m_{\mathrm f}\) and \(1-q_0/d<\min(\beta,1-m_{\mathrm u})\) for sufficiently small \(\delta\) and \(d-1>0\). The other strict gaps of §~\hyperlink{j171}{8.3} can be achieved simultaneously. Refine the grid so that enlargement by the factors \(d^{\pm k}\) for \(k\le4\) moves each endpoint used here by less than \(\delta/40\).

Denote the inclusion of \(\mathcal E\) by \(i\). Put \(J=(Z_1+Z_2+Z_3)/\sqrt3\). Let \(g\) be continuous, zero up to \(b_0\) and one from \(q_0\) onwards. Then \(G=Jg(W)i^*\) is compact, where \(g(W)\) in this expression acts on \(\mathcal E\). The orthogonal source and target supports give the rotation of §~\hyperlink{j136}{6.4},

\JSdisplay{\begin{aligned}[c]
S&=\exp\left(\pi(G-G^*)/2\right),\\
Q&=1_{[q_0,1]}(W),\\
SQ&=Ji^*Q, \qquad S^2Q=-Q .
\end{aligned}}
The operator \(S\) commutes with \(f_\beta(W)\), which equals \(\beta\) on both rotation regions. Identify the compact operators on \(\mathcal E\) with their corner in \(\mathcal B\). For the function \(\chi\) of §~\hyperlink{j171}{8.3} and for \(\psi_1(r)=r-\phi(r)\) we have

\JSdisplay{\begin{gathered}[c]
C=\chi(W)(p-W)\chi(W),\\
T_1=\psi_1(p)-\psi_1(W),\\
H=T_1-C+JCJ^*, \qquad HJ=JC,\\
LJ=WJ-JC, \qquad \left\lVert C\right\rVert \le\left\lVert H\right\rVert .
\end{gathered}}
Indeed, \(CJ=0\). On the grid enlargements of \(M_*\) we have \(\psi_1(r)=r\), so \(T_1J=(p-W)J=0\). With all intervals fixed, the norm of \(H\) may be arbitrarily small by §~\hyperlink{j171}{8.3}.

\hypertarget{j209}{}
\topic{Two moments determine the entire endpoint column}
Put \(m=\sum_jm_j/3\), \(\nu=\sum_j\nu_j/3\) and \(\omega=(\nu-m^2)^{1/2}>0\). Solve the following three equations in \(\mathcal K(\mathcal E)_{\mathrm{sa}}\).

\JSdisplay{\begin{gathered}[c]
\sum_j K_j=0,\qquad
\sum_j m_jK_j=-C,\\
\sum_j\nu_j K_j=-2mC+C^2 .
\end{gathered}}
Subtracting \(c^2\) times the first row from the third gives the Vandermonde matrix for the \(m_j\). The norms of the \(K_j\) are \(O(\left\lVert C\right\rVert )\) for \(\left\lVert C\right\rVert \le1\). Thus for a sufficiently small remainder

\JSdisplay{J'=\sum_j Z_j(1_{\mathcal E}/3+K_j)^{1/2}}
is an isometry. Its first two moments for \(p\) are \(m1_{\mathcal E}-C\) and \(\nu1_{\mathcal E}-2mC+C^2\). For the second moment use \((pZ_i)^*pZ_j=(WZ_i)^*WZ_j\). Hence the following two row maps from \(\mathcal E^{\oplus2}\) to \(\mathcal F\) both have Gram matrix \(1_{\mathcal E^{\oplus2}}\).

\JSdisplay{\begin{aligned}[c]
I&=\left(J,\ (WJ-Jm)/\omega\right),\\
I'&=\left(J',\ (pJ'-J'(m-C))/\omega\right).
\end{aligned}}
The second centered variance is exactly \(\nu-2mC+C^2-(m-C)^2=\omega^2 1_{\mathcal E}\). The difference \(I'-I\) is compact of norm \(O(\left\lVert C\right\rVert )\), and \(I^*(I'-I)\) is also compact. Expanding introduces only \(Z_i^*W^r Z_j\) for \(r\le2\) together with compact factors. Thus the polar extension of §~\hyperlink{j148}{6.5} applies even when the embeddings \(Z_j\) are nonadjointable. For

\JSdisplay{\begin{aligned}[c]
D_0&=I'I^*+(1-I'I'^*)(1-II^*),\\
U&=D_0(D_0^*D_0)^{-1/2}
\end{aligned}}
we have \(U\in1+\mathcal B\), \(UI=I'\) and \(\left\lVert U-1\right\rVert =O(\left\lVert C\right\rVert )\). Indeed, the identity of §~\hyperlink{j148}{6.5} shows that \(D_0-1\) is compact with norm at most \(3\lVert I'-I\rVert\). Both columns lie in \(M_*\), so \(U-1\) is supported by \(M_*\). The two column equations give

\JSdisplay{\begin{aligned}[c]
UJ&=J', \qquad U(WJ-JC)=pJ',\\
\widehat p&=U^*pU, \qquad \widehat V=U^*V,\\
\widehat pJ&=LJ,\\
H'&=\widehat p-L,\qquad H'J=0 .
\end{aligned}}
The original operator \(a\) remains fixed since \(\widehat p=\widehat V(a/R)\widehat V^*\). We have \(e=\left\lVert H'\right\rVert =O(\left\lVert H\right\rVert )\). The support of \(\widehat p-p\) lies in a grid enlargement of \(M_*\), as is seen from \((U^*-1)pU+p(U-1)\). Thus \(H'\) still vanishes below \(e_0/d\) and from \(q_2\) onwards for \(W\). Since \(H'J=0\), the equation holds on the entire transported image of \(Q\), including its endpoint. For \(e=0\) the assertion of \hyperlink{r239x1}{Theorem~I} already holds.

\hypertarget{j210}{}
\topic{Two separated remainders, each of trace zero}
Let \(\varphi=\varphi(W)\) be a positive continuous cutoff bounded by one, compactly supported in \((s+\delta/5,t-\delta/5)\) and equal to one on \([s+\delta/3,t-\delta/3]\). In particular \(\varphi J=J\). Put

\JSdisplay{\begin{aligned}[c]
P_{\mathrm m}&=1_{[s+\delta/2,t-\delta/2]}(W),\\
T'&=\varphi H'\varphi,\qquad H^0=H'-T'.
\end{aligned}}
Then \(T'J=0\) and \(H^0P_{\mathrm m}=0\). For the second equation it suffices to have \(\varphi H'P_{\mathrm m}=H'P_{\mathrm m}\). By two grid comparisons the range support of \(T_1P_{\mathrm m}\) lies in the \(d^2\)-enlargement of the middle interval together with the fixed middle regions of the local changes of basis. All these regions lie where \(\varphi=1\). Moreover \(CP_{\mathrm m}=0\), \(JCJ^*\) and \(\widehat p-p\) are supported by the enlargement of \(M_*\).

Thus \(H^0\) lies in the union of the two \(W\)-bands

\JSdisplay{\begin{gathered}[c]
B_s=[e_0/d,s+\delta/2],\\
B_t=[t-\delta/2,q_2] .
\end{gathered}}
The mixed corner is zero. Indeed, the range support of \(T_1 1_{B_s}(W)\) lies in the \(d^2\)-enlargement of \(B_s\). The local changes of basis on \(M_*\) and at the lower cuts, including their enlargements, lie outside both bands. The operators \(C\) and \(JCJ^*\) annihilate \(1_{B_s}(W)\). Multiplication by \(\varphi(W)\) preserves the band boundaries. A continuous cutoff equal to one on \(B_s\) and zero on \(B_t\) therefore splits \(H^0\) inside the algebra into two orthogonal summands \(H_s^0,H_t^0\).

\runinheading{Balancing each trace separately.} For \(j=s,t\) choose continuous functions \(l_j,N_j\) of \(W\) with compact, pairwise disjoint supports in the open intervals

\JSdisplay{\begin{gathered}[c]
(s+\delta/8,s+\delta/5),\\
(t-\delta/5,t-\delta/8)
\end{gathered}}
on the respective sides. Require \(l_j\ge0\), \(\sigma(l_j)=1\), \(N_j=N_j^*\), \(\sigma(N_j)=0\) and \(\sigma(\left|N_j\right|)>0\). Such functions exist by uniform distribution. Their supports lie in \(B_j\), outside the support of \(\varphi\), above \(m_{\mathrm f}\) and below \(b_0\). With \(\gamma_j=\sigma(H_j^0)\) choose

\JSdisplay{\begin{aligned}[c]
b_\delta&=2(1+\max_j\left\lVert l_j\right\rVert ),\\
c_j&=(b_\delta+1)/\sigma(\left|N_j\right|),\\
T&=T'+\sum_{j=s,t}(\gamma_j l_j+c_jeN_j),\\
D_j&=H_j^0-\gamma_j l_j-c_jeN_j .
\end{aligned}}
Since \(\sigma(\widehat p)=\sigma(L)\), we have \(\sigma(T)=0\). Moreover,

\JSdisplay{\begin{gathered}[c]
T J=0, \qquad H'-T=D_s+D_t,\\
D_sD_t=0,\\
\sigma(D_j)=0,\\
\left\lVert T\right\rVert +\left\lVert D_s\right\rVert +\left\lVert D_t\right\rVert \le C_\delta e .
\end{gathered}}
The support of \(N_t\) is separated from those of all other summands in \(T\). Thus \(\sigma(\left|T\right|)\ge c_te\sigma(\left|N_t\right|)\). By \(\left\lVert H_j^0-\gamma_j l_j\right\rVert \le b_\delta e\), the triangle inequality for the trace norm also gives \(\sigma(\left|D_j\right|)\ge e\). Hence for \(e>0\) the result \hyperlink{r90x0}{Lemma~1.2} gives

\JSdisplay{\begin{gathered}[c]
T=\Gamma(z), \qquad  z\in\operatorname{her}(\left|T\right|),\\
D_j=\Gamma(\zeta_j), \qquad \zeta_j\in\operatorname{her}(\left|D_j\right|),\\
\left\lVert z\right\rVert ^2+\left\lVert \zeta_s\right\rVert ^2+\left\lVert \zeta_t\right\rVert ^2\le C'_\delta e .
\end{gathered}}
On positive elements the trace normalized on the respective support is at least \(\sigma\). Below, only \(T\) is incorporated into the two factors. The elements \(D_j\) are the stated remainder operators.

\hypertarget{j211}{}
\topic{Incorporation into the two factors and transport back}
For the initial upper factors \(Y^{1/2},SX^{1/2}\), §~\hyperlink{j171}{8.3} gives

\JSdisplay{\begin{aligned}[c]
A_1&=\chi(W)(1-W)\chi(W),\\
B_1&=\chi(W)(1-p)\chi(W),\\
X&=f_\beta(W)-A_1-JB_1J^*,\\
Y&=W-X .
\end{aligned}}
Choose a continuous positive cutoff \(k\) in \(\mathcal K(\mathcal E)\) bounded by one and equal to one on the support of \(g\). Choose \(0\le g_0(W)\le1\) compactly supported in \((m_{\mathrm f},b_0)\) and equal to one on \(M_*\) and the supports of \(\varphi,l_s,l_t,N_s,N_t\). Put

\JSdisplay{\theta=g_0(W)-JkJ^*,\qquad 0\le\theta\le1 .}
We have \(g_0(W)J=J\). The rotation generator \(G-G^*\) annihilates \(\theta\) on both sides, so \(S\theta=\theta S=\theta\). Since \(kB_1=B_1\), we have \(X\theta=\theta X=\beta\theta\). From \(TJ=0\), \(T=T^*\) and \(z\in\operatorname{her}(\left|T\right|)\) we obtain \(zJ=z^*J=0\) and \(\theta z=z\theta=z\).

For small \(e\) the element \(D=1+z\) is invertible. In the unitization form

\JSdisplay{\begin{aligned}[c]
B&=D(D^*D)^{-1/2},\\
c_0&=2\left\lVert z\right\rVert +\left\lVert z\right\rVert ^2,\\
K&=D^*D-1-c_0\theta,\\
-2c_0\theta&\le K\le0 .
\end{aligned}}
The order bound follows because \(\theta\) acts as the identity on the supports of \(z\) and \(z^*\) and because \(\left\lVert D^*D-1\right\rVert \le c_0\). The operator \(B-1\) belongs to \(\operatorname{her}(\left|T\right|)\). On its support \(S\) acts as the identity and \(X\) as \(\beta\). Consequently \(B\) commutes with \(SXS^*\) and with \(\theta\). We have \(SKS^*=K\) and

\JSdisplay{\begin{aligned}[c]
&BKB^*-K=DD^*-D^*D\\
&\quad{}=\Gamma(z)=T .
\end{aligned}}
Replace the two upper factors by

\JSdisplay{\begin{gathered}[c]
x'=(Y-K)^{1/2},\\
y'=BS(X+K)^{1/2}.
\end{gathered}}
On the lower cut-down of §~\hyperlink{j171}{8.3} use the factors constructed there. Formally, add to \(x,y\) the differences between the new and old upper expressions. These compact differences vanish on the lower cut-down.

\runinheading{Norm bounds.} The support of \(K\) lies in a compact subinterval of \((m_{\mathrm f},b_0)\) containing \(M_*\). Its spectral projection reduces \(X,Y\). There \(X=\beta1-JB_1J^*\) is uniformly positive and \(X+K\le X\le\beta1\). On \(M_*\) we have \(Y\le(\sup M_*-\beta+\left\lVert B_1\right\rVert )1<\alpha1\). On the rest of the subinterval \(Y=W-\beta1\le(b_0-\beta)1<\alpha1\). Since \(\left\lVert K\right\rVert \to0\), we obtain throughout

\JSdisplay{\begin{gathered}[c]
0\le X+K\le\beta1,\\
0\le Y-K\le\alpha1 .
\end{gathered}}
Direct multiplication gives \(x'^*x'+y'^*y'=W\) and

\JSdisplay{\begin{aligned}[c]
&x'x'^*+y'y'^*-L\\
&\quad{}=-K+BKB^*=T .
\end{aligned}}
The initial sum has norm one, forcing each individual squared norm to equal \(\alpha=\beta=1/2\). With \(v=\sqrt R\,\widehat V^*x'\) and \(w=\sqrt R\,\widehat V^*y'\), transport back within the compact module operators gives

\JSdisplay{\begin{gathered}[c]
H_1=R\widehat V^*D_s\widehat V,\qquad
H_2=R\widehat V^*D_t\widehat V,\\
\begin{aligned}[c]
&a-vv^*-ww^*\\
&\quad{}=R\widehat V^*(H'-T)\widehat V=H_1+H_2 .
\end{aligned}
\end{gathered}}
The grid comparison places \(1_{B_j}(W)\) in the respective \(d\)-enlargement of the \(\widehat p\)-band. The comparison in the original coordinates of §~\hyperlink{j171}{8.3} applies, since the additional unitaries are localized in \(M_*\) and orthogonal there to the spectral cut-downs in question. The strict gaps to \(j\pm\delta\) allow intermediate continuous cutoffs. Their product identities already hold in \(\mathcal B\) and hence in the universal bidual. After transport back, \(H_i\) is supported by \(P_i\). The factors \(z_i\) are obtained by transporting back the \(\sqrt R\,\zeta_j\). For sufficiently small \(e\) the bounds of §~\hyperlink{j210}{12.8} give the required accuracy. Finally \((H'-T)J=0\), so the entire column on \(F\) of §~\hyperlink{j207}{12.8} also vanishes.

\hypertarget{j212}{}
\topic{Two initial intervals for the exchange calculation}
We use the following auxiliary construction on two separated intervals of the positive spectrum to estimate the change in a fixed initial pair.

\runinheading{Initial data for the correction.} One can fix \(s=0.83\) and \(t<1\) with \(s<t\). For each half-width \(\rho>0\) and each tolerance \(\varepsilon>0\) there are \(v,w\in\overline{aAb}\) and self-adjoint elements \(H_s,H_t\in\operatorname{her}(a)\) such that

\JSdisplay{\begin{gathered}[c]
v^*v+w^*w=b,\\
\left\lVert v\right\rVert ^2=\left\lVert w\right\rVert ^2=\tfrac14,\\
a-vv^*-ww^*=H_s+H_t,\\
H_sH_t=0,\qquad \tau(H_s)=\tau(H_t)=0 .
\end{gathered}}
Write \(P(I)=1_I(a)\) in \(A^{**}\). The supports can be chosen so that

\JSdisplay{\begin{gathered}[c]
\begin{aligned}[c]
&H_s=P((Rs-\rho,Rs+\rho))\\
&\quad{}H_s\,P((Rs-\rho,Rs+\rho)),
\end{aligned}\\
\begin{aligned}[c]
&H_t=P((Rt-\rho,Rt))\\
&\quad{}H_t\,P((Rt-\rho,Rt)),
\end{aligned}\\
(a-vv^*-ww^*)\,1_{[Rt,R]}(a)=0 .
\end{gathered}}
The supports are at positive distance from the indicated interval boundaries. For \(k=vv^*+ww^*-b\) one can simultaneously ensure \(g(k)=g(h)\) for every bounded Borel function supported in \([Rt,R]\). There are also \(z_j\in\operatorname{her}(\left|H_j\right|)\) satisfying \(H_j=z_jz_j^*-z_j^*z_j\) and

\JSdisplay{\max\left(\left\lVert H_s+H_t\right\rVert ,\left\lVert z_s\right\rVert ^2,\left\lVert z_t\right\rVert ^2\right)<\varepsilon .}
The construction modifies an existing pair. In module coordinates a self-adjoint operator \(\Delta\) in the upper interval is transported to the lower one by an isometric embedding \(I\). The old and new left remainders satisfy the exact identities

\JSdisplay{\begin{gathered}[c]
D_s^{\mathrm{new}}=D_s+I\Delta I^*,\\
D_t^{\mathrm{new}}=D_t-\Delta .
\end{gathered}}
In this step the original module identification, the starting point \(t\) of the upper rotation and its range from §~\hyperlink{j209}{12.8} stay fixed. Both changes have norm \(\left\lVert \Delta\right\rVert\). The exact equation of §~\hyperlink{j207}{12.8} continues to hold on the entire transported terminal interval.

\hypertarget{j213}{}
\topic{A common function for the source and target coordinates}
Use \(\mathcal F=\overline{bA}\), \(\mathcal B=\mathcal K(\mathcal F)\), \(W=b/R\), \(p=V(a/R)V^*\) and the normalized module trace \(\sigma\). In the calculation \(\alpha,\beta>0\) may vary subject to \(\alpha+\beta=1\). Initially \(\alpha=\beta=1/2\) suffices. The middle columns \(J\) from §~\hyperlink{j208}{12.8} lie in \(M_*\Subset(s,t)\). The upper rotation \(S\) starts at \(b_0=t\) and on \(Q=1_{[q_0,1]}(W)\) is the full rotation to \(J\).

Modify the two positive terms subtracted in §~\hyperlink{j208}{12.8}. Choose

\JSdisplay{\begin{gathered}[c]
t<q_0<q_x<q_1<q_2<1,\\
k(u)=(1-u)\chi(u)^2 ,
\end{gathered}}
where \(\chi=0\) up to \(q_x\) and \(\chi=1\) from \(q_1\) onwards. Take the comparison grid fine enough that \(q_x/d>q_0\) and \(q_2/d^2>q_1\). Put

\JSdisplay{\begin{gathered}[c]
A_1=k(W),\qquad B_1=k(p),\\
C=A_1-B_1 .
\end{gathered}}
Both subtracted terms are supported in \(Q\) and have norm at most \(1-q_x\). In particular \(0\le B_1\le1-p\). As the grid is refined the functions of \(p\) and \(W\) on this upper region become close in norm. We have \(\left\lVert C\right\rVert \to0\). For \(X=f_\beta(W)-A_1-JB_1J^*\) and \(Y=W-X\) the calculation of §~\hyperlink{j171}{8.3} still applies. On \(Q\) we have \(Y=W-\beta+A_1\le\alpha\). On the middle range we have \(Y\le \sup M_*-\beta+\left\lVert B_1\right\rVert <\alpha\) as before. Choose \(q_x\) sufficiently close to one.

For the lower correction factor of §~\hyperlink{j171}{8.3} and for \(\psi_1(u)=u-\phi(u)\) we again obtain

\JSdisplay{\begin{gathered}[c]
\begin{aligned}[c]
&p-L\\
&\quad{}=\psi_1(p)-\psi_1(W)-C+JCJ^*,
\end{aligned}\\
(p-L)J=JC,\qquad L=xx^*+yy^* .
\end{gathered}}
In the first identity use \(SXS^*-X=C-JCJ^*\). The second follows from \(pJ=WJ\). Thus the two moments can be matched exactly as in §~\hyperlink{j209}{12.8}. Write \(\widehat p=U^*pU\), \(\widehat V=U^*V\) and \(H'=\widehat p-L\). Then \(H'J=0\) and \(e=\left\lVert H'\right\rVert \to0\). All additional changes of basis are supported at positive distance from the upper transition interval.

On an interval about \(t\) above all middle modifications, the first final product is a function of \(W\). The second contains the corresponding function of \(p\). With sufficient separation of the grid levels we have there

\JSdisplay{\begin{gathered}[c]
F_\beta(u)=u-\beta+k(u),\\
xx^*=F_\beta(W),\qquad yy^*=\beta1-k(p),\\
H'=F_\beta(p)-F_\beta(W).
\end{gathered}}
The last equation holds on entire columns in the interior of the interval. For \(u\ge q_1\) we have \(F_\beta(u)=\alpha\). Grid comparison therefore gives \(H'1_{[q_2,1]}(W)=0\), including the endpoint projection. Below \(q_x\) we have \(F_\beta(u)=u-\beta\). These two values enter the norm bounds for the exchange.

\hypertarget{j215}{}
\topic{Transferring the error from the region of the upper rotation}
Put \(\delta=\rho/R\) and decrease \(\delta\) if necessary. In the lower window of §~\hyperlink{j210}{12.8} leave an open interval \(I_s\Subset(s+\delta/8,s+\delta/5)\) free, separated from the trace corrections. In §~\hyperlink{j211}{12.8} take \(g_0(W)\) to vanish on a neighborhood of \(\overline{I_s}\). This is compatible with the conditions there because \(\varphi,l_s,N_s,l_t,N_t\) and \(M_*\) also vanish there or have disjoint support. Thus on \(I_s\) the two factors take the positive values \((W-\beta)^{1/2},\sqrt\beta\,1\).

\textbf{After this choice}, take \(0<\eta<\delta\) so small that

\JSdisplay{I_h=(t-\eta/10,t+\eta/2)}
has smaller support trace than an interior subinterval of \(I_s\). This is possible because the normalized distribution of \(W\) is uniform. Strict comparison gives the ordering of the Cuntz classes as in §~\hyperlink{j208}{12.8}. In stable rank one this yields the embedding \(I\) of §~\hyperlink{j214}{8.5} by Theorem 3 of Coward, Elliott and Ivanescu.

The point \(t\) and the three middle columns are fixed before \(\eta\) is chosen. Only the narrow interval \(I_h\) is embedded for this second exchange.

Choose \(t<q_0<q_x<q_1<q_2<t+\eta/8\) in §~\hyperlink{j213}{12.8}. Use width \(\eta\) at the upper end of the cut-downs from §~\hyperlink{j210}{12.8} and width \(\delta\) at the lower end. The middle cutoff ends at \(t-\eta/2\), and the support of \(\varphi\) ends before \(t-\eta/5\). The upper trace corrections are supported between \(t-\eta/5\) and \(t-\eta/8\). The cutoff \(g_0\) of §~\hyperlink{j211}{12.8} may end below \(t-\eta/9\). Choose \(d-1\) small enough that grid enlargements remain in all the indicated gaps. Then §~\hyperlink{j209}{12.8} applies with the subtracted terms of §~\hyperlink{j213}{12.8}. For the resulting pair write

\JSdisplay{\widehat p-L_{\mathrm{old}}=D_s+D_t .}
The element \(D_t\) is supported in the \(W\)-band \([t-\eta/2,q_2]\). Both remainders are traceless and have norm \(O_{\delta,\eta}(e)\). On \(I_h\) the formula of §~\hyperlink{j213}{12.8} still holds, since the middle polar correction and the trace corrections both end below \(I_h\).

Let \(0\le u=u(W)\le1\) be compactly supported in \(I_h\), zero below \(t-\eta/20\) and equal to one on a neighborhood of \([t-\eta/30,q_2]\). Let \(m=m(W)\ge0\) with \(\sigma(m)=1\) be compactly supported in \((t-\eta/12,t-\eta/16)\). Put

\JSdisplay{\begin{aligned}[c]
\Delta_0&=u\left(F_\beta(p)-F_\beta(W)\right)u,\\
\Delta&=\Delta_0-\sigma(\Delta_0)m .
\end{aligned}}
We have \(\left\lVert \Delta_0\right\rVert \le e\) since \(\Delta_0=uH'u\), and \(\sigma(\Delta)=0\). The required upper bound on \(\mathcal E_h\) follows from

\JSdisplay{\begin{aligned}[c]
&F_\beta(W)+\Delta_0=(1-u^2)F_\beta(W)\\
&\quad{}+uF_\beta(p)u\le\alpha1 .
\end{aligned}}
Here \(F_\beta(r)\le\alpha\) for \(0\le r\le1\). The first summand commutes with \(u\). For a sufficiently fine grid, a lower bound on the upper module is \((t-\eta/10)/d-\beta\), since the \(p\)-spectral values used are at least \((t-\eta/10)/d\). Choose the parameters so that this lower bound is strictly greater than \(\sup I_s-\beta\). On the support of \(m\) we have \(u=0\) and \(F_\beta(W)=W-\beta\), with positive gaps to \(\alpha\) and to the lower bound \(\sup I_s-\beta\). Thus for sufficiently small \(e\) all inequalities of \hyperlink{r214x3}{Lemma~8.10} hold for \(\Delta\).

In the original module coordinates we obtain

\JSdisplay{\begin{gathered}[c]
\widehat p-L_{\mathrm{new}}
=(D_s+I\Delta I^*)+(D_t-\Delta),\\
(D_t-\Delta)\,1_{[t-\eta/40,1]}(W)=0 .
\end{gathered}}
For the second equation consider first \([t-\eta/40,q_2]\). There \(u=1\), including on the images under \(F_\beta(p)\) after two grid comparisons. The additional term \(m\) has disjoint support. Thus on these entire columns \(\Delta\) equals \(D_t\). Above \(q_2\) the old difference vanishes and \(F_\beta(p)-F_\beta(W)\) annihilates the corresponding cut-down. Each remainder still has trace zero, since \(\sigma(I\Delta I^*)=\sigma(\Delta)=0\).

The new terms are separated from the test functions \(N_s,N_t\) of §~\hyperlink{j210}{12.8}. Thus for \(j=s,t\), compression of the new remainder to \(s(\left|N_j\right|)\) has the same trace norm as before, at least \(e\). This follows from the choice \(c_j\sigma(\left|N_j\right|)=b_\delta+1\) in §~\hyperlink{j210}{12.8} and the bound \(b_\delta e\) there for the other compressed term. The trace norm of the entire remainder is at least as large. From the norm bound \(O_{\delta,\eta}(e)\), the result \hyperlink{r90x0}{Lemma~1.2} again gives self-commutator factors with squared norm \(O_{\delta,\eta}(e)\). The case \(e=0\) is immediate.

The new upper support for \(W\) lies in \([t-\eta/2,t-\eta/40]\). We may require \(d(t-\eta/40)<t\). Grid comparison and transport back by \(\widehat V\) give the open upper boundary \(Rt\) of \hyperlink{r239x1}{Theorem~I}. Both new terms are also orthogonal to the fixed middle range of \(J\). Thus the identity on the transported column of §~\hyperlink{j207}{12.8} holds for the new pair. As in §~\hyperlink{j211}{12.8} continuous intermediate cutoffs give all support assertions in the universal bidual.

If the remainder norm is smaller than the distance from both support intervals to \(Rt\), the spectrum of the perturbed compressions stays below \(Rt\). Their spectral projections for \(a\) also reduce \(k\). On the complement \(k=h\), which proves the assertion about \(g(k)\). The values of both factors on \(1_{\{R\}}(b)\) also agree exactly with their values before the exchange. The preparation changes them only on \(I_s\). Before the left rotation, the first factor acts at the upper endpoint by \(\sqrt\alpha\,1\) in module coordinates, and \(S_0\) is the identity there.

\hypertarget{j216}{}
\topic{Constant remainder operators along a rotation}
\begin{proof}
 Put \(\alpha=r/R\) and \(\beta=1-\alpha\). For \([1/8,3/8]\) we have \(\max(\alpha,\beta)\le3/4<s\). In general choose \(s>\max(4/5,\sup\alpha,\sup\beta)\). The lower data of §~\hyperlink{j171}{8.3} work uniformly because \(\alpha,\beta\) are bounded away from zero. The middle and upper cuts are chosen after \(s\). The bounds for \(X,Y\) and for the insertion of §~\hyperlink{j211}{12.8} are then uniform. For the lower exchange interval we have \(\alpha<\inf I_s\), and the other required gap follows from \(\inf I_h/d>\sup I_s\).

The elements \(C\), the change of basis \(U\), the remainder \(H'\), the middle correction \(T\) and both old remainders are independent of \(r\). Indeed, the difference between the final sum and the target coordinate involves \(f_\beta\) only through \(Sf_\beta(W)S^*-f_\beta(W)=0\). In \(F_\beta(p)-F_\beta(W)\) the term \(-\beta1\) cancels. Hence \(\Delta\), \(I\Delta I^*\) and both new remainders are also independent of \(r\). All positive square roots and the interpolation on \(I_s\) are norm continuous in \(r\). The normalized initial sum has norm one, so both upper norm bounds are attained. Rescaling by \(\sqrt R\) proves the assertion.
\end{proof}

\hypertarget{j217}{}
\topic{Exchange with the initial pair fixed}
For the initial pair we estimate the exchange in terms of its two interval remainders.

\runinheading{Quantitative initial form.} For each half-width \(\rho>0\) choose \(s=0.83\), \(t<1\) and the upper width \(\eta\) as above. Let \(m\) be the norm of the upper remainder operator in \(A\) after §~\hyperlink{j215}{12.8}. For fixed intervals this norm may be arbitrarily small. Put

\JSdisplay{\begin{gathered}[c]
I_s=(Rs-\rho,Rs+\rho),\\
\ell=t-\tfrac35\eta .
\end{gathered}}
The constants may depend on the fixed auxiliary intervals. Shrink the interval \(I_s\) if necessary so that its closure lies below \(R\ell\). Thus in \(A^{**}\), for \(P_+=1_{[R\ell,R]}(a)\),

\JSdisplay{\begin{aligned}[c]
&(a-v_rv_r^*-w_rw_r^*)P_+\\
&\quad{}=P_+(a-v_rv_r^*-w_rw_r^*)=0 .
\end{aligned}}
Even the \textbf{lower} boundary of the upper support band actually used in §~\hyperlink{j215}{12.8} lies above \(R\ell\). The bound for \(E\) concerns the upper remainder of \textbf{this same initial pair}. The correction uses these fixed data.

\hypertarget{j218}{}
\topic{A small spectral cut-down in the actual first final product}
Write \(\mathcal F=\overline{bA}\), \(\mathcal B=\mathcal K(\mathcal F)\), \(W=b/R\) and \(p=\widehat V(a/R)\widehat V^*\), and let \(\sigma\) denote the trace normalized on the module support. Henceforth all operators are normalized. For the pair \(x,y\) obtained in §~\hyperlink{j215}{12.8} put

\JSdisplay{\begin{aligned}[c]
\alpha&=r/R,\qquad \beta=1-\alpha,\\
L_0&=xx^*+yy^*=p-D_s-D_t,\\
A_\beta&=xx^*+\beta1,\\
m_0&=\left\lVert D_t\right\rVert =m/R .
\end{aligned}}
The number \(e\) of §~\hyperlink{j209}{12.8} satisfies \(e\le m_0\le C_\rho e\) for the chosen initial data. The lower bound follows by compression to the support of \(N_t\) in §~\hyperlink{j215}{12.8}. We also have \(\left\lVert D_s\right\rVert \le C_\rho e\). If \(e=0\), no correction is needed.

\runinheading{Choice of the intervals.} Choose two disjoint open subintervals \(J_1,J_2\) inside the lower interval, allowing a gap around each. Use \(J_1\) for §~\hyperlink{j215}{12.8}. Leave \(J_2\) with an interior interval \(J_2'\Subset J_2\) free for the present step. Choose first \(J_2'\), then \(J_1\) with less than one tenth of its length, and finally \(\eta\) small enough for both embeddings. On \(J_2\) the \(W\)-cut-downs reduce both factors. There \(x=(W-\beta)^{1/2}\) and \(y=\sqrt\beta\,1\). The test function \(N_s\) is supported away from both intervals.

Take the grid factor sufficiently close to one to preserve all the strict gaps used here. In the notation \(1_J(p)\) put

\JSdisplay{\begin{aligned}[c]
P&=1_{[t-0.55\eta,\ t-0.023\eta]}(p),\\
Q&=1_{[t-0.60\eta,\ t-0.020\eta]}(p),\\
P_-&=1_{[0,\ell)}(p),\qquad P\le Q .
\end{aligned}}
The \(W\)-support \([t-\eta/2,t-\eta/40]\) in §~\hyperlink{j215}{12.8} gives \(D_t=PD_tP\). On \(P_{\mathrm o}=1_{[t-\eta/45,1]}(p)\) we also have

\JSdisplay{A_\beta P_{\mathrm o}=(p+k(p))P_{\mathrm o}.}
Indeed, grid comparison places \(P_{\mathrm o}\) above \(t-\eta/40\) for \(W\). There the final sum of §~\hyperlink{j215}{12.8} equals \(p\). By §~\hyperlink{j213}{12.8} the second final product equals \(\beta1-k(p)\) on these columns. The preparation in the first lower interval acts only on its support there. Thus \(P_{\mathrm o}\) also reduces \(A_\beta\). In all grid comparisons the inner cuts lie at positive distance from the boundaries of the outer ones. As in §~\hyperlink{j211}{12.8} continuous intermediate cutoffs give the product identities in \(\mathcal B\) and hence the support assertions in the universal bidual.

\runinheading{Two continuous cutoffs.} Choose \(0\le g,d\le1\) smooth with \(g=1\) on the interval of \(Q\). Let the support of \(g\) lie in \((t-0.70\eta,t-0.010\eta)\). Take the cutoff \(d\) equal to one on an open neighborhood of this support and compactly supported in

\JSdisplay{J=(t-0.90\eta,t-0.004\eta).}
The following two estimates hold.

\JSdisplay{\begin{aligned}[c]
\left\lVert (1-d(A_\beta))g(p)\right\rVert &\le C_\rho\sqrt e,\\
\sigma(1_J(A_\beta))&<\sigma(1_{J_2'}(W)).
\end{aligned}}
To prove them, remove from \(A_\beta\) the term \(-K\) of §~\hyperlink{j211}{12.8} and the upper exchange term \(\Delta\) of §~\hyperlink{j215}{12.8}. Write \(A_\beta^0=A_\beta+K-\Delta\). Then \(\left\lVert A_\beta-A_\beta^0\right\rVert \le C_\rho\sqrt e\). On the grid enlargement of the support of \(g(p)\) we have \(A_\beta^0=W\) as a restriction to the corresponding \(W\)-spectral subspace. Thus \(d(A_\beta^0)g(p)=g(p)\). For \(f\in C_c^\infty(\mathbb R)\) the Fourier formula together with \(\left\lVert \exp(iuX)-\exp(iuY)\right\rVert \le \left|u\right|\,\left\lVert X-Y\right\rVert\) gives \(\left\lVert f(X)-f(Y)\right\rVert \le C_f\left\lVert X-Y\right\rVert\). This proves the first line.

For the second line choose \(0\le f\le1\) smooth, equal to one on \(\overline J\) and supported in a slightly larger interval \(J^*\) below \(t\). Outside \(J_1\) the element \(A_\beta^0\) takes spectral values in \(J^*\) only on the \(W\)-interval \(J^*\). The gaps matter here. On the lower cut-down \(W\le e_2\) we have, by §~\hyperlink{j171}{8.3},

\JSdisplay{\left\lVert x1_{(0,e_2]}(W)\right\rVert \le\sqrt{\alpha e_2}+\sqrt\beta\,\left\lVert D\right\rVert .}
In the ensuing transition region \(W+\beta-f_\beta(W)\le\beta+\alpha W\). On the middle column region the upper bound is \(\sup M_*+\left\lVert k(p)\right\rVert\). All three bounds for \(A_\beta^0\) lie a fixed distance below \(t\) if \(t\) is first chosen sufficiently close to one and the lower factor \(D\) sufficiently small. Above this, outside \(J_1\) we have the function \(u+k(u)\), which equals \(u\) below \(t\) and is at least \(t\) above it. The modified lower interval \(J_1\) reduces \(A_\beta^0\) by the exchange identity for the first final product in §~\hyperlink{j214}{8.5}. Thus, writing \(\operatorname{len}\) for length,

\JSdisplay{\begin{aligned}[c]
&\sigma(1_J(A_\beta))
\le \sigma(f(A_\beta))\\
&\quad{}\le \operatorname{len}(J_1)+\operatorname{len}(J^*)+C_\rho\sqrt e .
\end{aligned}}
The order of the choices proves the assertion. The module \(\mathcal E_J=\overline{f_J(A_\beta)\mathcal F}\), where \(f_J\) is continuous and positive precisely on \(J\), therefore embeds isometrically in the \(W\)-module for \(J_2'\). Call the embedding \(I\). Use the same strict comparison as in §~\hyperlink{j215}{12.8} and Theorem 3 of Coward, Elliott and Ivanescu.

\hypertarget{j219}{}
\topic{Prescribing the upper compression exactly for noncommuting \(K\)}
In the multiplier algebra put

\JSdisplay{\begin{gathered}[c]
G=g(p),\qquad d_1=d(A_\beta),\\
M=1+G(d_1-1),\qquad Z=d_1M^{-1}.
\end{gathered}}
By §~\hyperlink{j218}{12.8} we have \(\left\lVert M-1\right\rVert \le C_\rho\sqrt e<1/2\). Since \(QG=Q\), we have \(QM=Qd_1\) and hence

\JSdisplay{\begin{gathered}[c]
QZ=Q,\qquad ZP=P+N,\\
N=P_-NP,\qquad \kappa=\left\lVert N\right\rVert \le C_\rho\sqrt e .
\end{gathered}}
For the norm use \(\left\lVert (1-d_1)P\right\rVert \le C_\rho\sqrt e\) and \(\left\lVert M^{-1}-1\right\rVert \le2\left\lVert M-1\right\rVert\). The range of \(N\) is orthogonal to \(Q\). Also \(P_{\mathrm o}\) reduces \(G,d_1,M\) and is orthogonal to \(P\). Since \(Q\) and \(P_{\mathrm o}\) together cover the entire cut-down from \(\ell\) onwards, the support formula for \(N\) follows.

Now let \(T=T^*\in\mathcal B\) satisfy \(T=PTP\) and have small norm. The operator \(ZTZ^*\) is supported by \(\operatorname{supp}d\) for \(A_\beta\). On the module \(\mathcal E_J\) the first final product is \(A_\beta-\beta1\). Its upper and lower bounds both have strict margins,

\JSdisplay{\begin{gathered}[c]
\sup J_2-\beta<\inf J-\beta,\\
\sup J-\beta<\alpha,\qquad \alpha<\inf J_2 .
\end{gathered}}
The exchange lemma (\hyperlink{r214x3}{Lemma~8.10}) applies here with the cut-downs of the \textbf{first final product} on the source side. In its proof replace \(d_0(W),k_0(W)\) by functions of \(A_\beta\) equal to one on \(\operatorname{supp}d\) and \(\operatorname{supp}d_0\), respectively. They commute with \(xx^*=A_\beta-\beta1\). On the receiving side the positive factors are still functions of \(W\), and the displayed gaps ensure the order bounds also hold for the change \(ZTZ^*\). This gives the final sum

\JSdisplay{L(T)=L_0+ZTZ^*-I ZTZ^* I^* .}
The initial sum remains \(W\). In particular \(PZTZ^*P=T\). On \(P\oplus P_-\) the operator \(L(T)\) has the following block form, with \(A_0=pP\), \(C_0=pP_-\) and \(J(T)=I ZTZ^* I^*\).

\JSdisplay{\begin{pmatrix}
A_0-D_t+T & T N^*\\
N T & \begin{gathered}C_0-D_s\\ {}+N T N^*-J(T)\end{gathered}
\end{pmatrix}.}
On the orthogonal complement \(L(T)=p\). At \(T=D_t\) the upper compression already agrees exactly with \(A_0\). The mixed entries have norm at most \(\kappa m_0\). The entry \(N T N^*\) has norm at most \(\kappa^2m_0\).

\hypertarget{j220}{}
\topic{A common unitary also eliminates the mixed entries}
The spectra of \(A_0\) on \(P\) and of \(C_0\) on \(P_-\) are separated by at least \(\gamma=\eta/20\). On the spectral strip between them all \(L(T)\) already agree with \(p\). For \(\left\lVert T\right\rVert \le2m_0\) and sufficiently small \(e\), the gap between the diagonal blocks on the indicated two-block space is at least \(\gamma/2\).

Let \(P_T\) be the upper spectral projection of \(L(T)\) \textbf{on this two-block space}. For \(N T=0\) we have \(P_T=P\). The resolvent identity on a contour in the gap gives \(\left\lVert P_T-P\right\rVert \le C_\gamma\kappa\left\lVert T\right\rVert\). The unitary polar factor of

\JSdisplay{P_TP+(1-P_T)(1-P)}
on this space maps \(P\) to \(P_T\). Extend it by the identity on the complement and denote the extension by \(U_T\). Then \(\left\lVert U_T-1\right\rVert \le C_\gamma\kappa\left\lVert T\right\rVert\) and \(U_T^*L(T)U_T\) is block diagonal.

\runinheading{Membership in the algebra.} Let \(f\) be a smooth real function equal to zero on a fixed neighborhood of the lower part of the spectrum and one on a neighborhood of the upper part. Then \(D_f=f(L(T))-f(L_0)\) is compact. In the two-block space \(D_f=P_T-P\), and on its complement \(D_f=0\). Thus the operator above, extended globally by the identity, is

\JSdisplay{1+D_f(2 f(L_0)-1)\in1+\mathcal B .}
It follows that \(U_T\) also belongs to \(1+\mathcal B\). The sharp spectral cut-downs need not be multipliers.

Let \(J_+(T),J_-(T)\) denote the changes in the two diagonal blocks under this conjugation. For fixed \(\gamma\) the following estimates hold uniformly.

\JSdisplay{\begin{aligned}[c]
\left\lVert J_+(T)\right\rVert +\left\lVert J_-(T)\right\rVert 
&\le C_\gamma\kappa^2\left\lVert T\right\rVert ^2,\\
\left\lVert J_+(T)-J_+(T')\right\rVert 
&\le C_\gamma r_0\left\lVert T-T'\right\rVert ,\\
\left\lVert T\right\rVert ,\left\lVert T'\right\rVert &\le r_0 .
\end{aligned}}
For the first bound hold the diagonal fixed and multiply the off-diagonal part by a real number \(u\). By the contour integral of the resolvent the spectral projection is analytic in \(u\). For the polar factor use the same power series as in the formula

\JSdisplay{\begin{aligned}[c]
&U_T=\left(P_TP+(1-P_T)(1-P)\right)\\
&\quad\left(1-(P_T-P)^2\right)^{-1/2}
\end{aligned}}
on the active space. Conjugation by \(\operatorname{diag}(1,-1)\) changes the sign of \(u\). Both conjugated diagonal blocks are therefore even in \(u\). The first nonzero term in their error is at least quadratic in the off-diagonal part. On a fixed operator norm ball with radius depending only on \(\gamma\), the first two derivatives of the resolvent and square-root series are uniformly bounded. Here \(\left\lVert N\right\rVert \le1\), \(\left\lVert Z\right\rVert \le2\) and \(\left\lVert I\right\rVert =1\). Thus the second derivative of \(T\mapsto J_+(T)\) is uniformly bounded as well. Since \(J_+(0)=0\) and \(J_+'(0)=0\), the second bound follows.

Now solve in the closed real Banach space \(\{T\in\mathcal B_{\mathrm{sa}}:T=PTP\}\) the equation

\JSdisplay{T=D_t-J_+(T).}
The element \(J_+(T)\) belongs to this space. The upper corner of the compact diagonal change can be cut out by multiplication with \(f(L_0)\) on both sides. For small \(m_0\) the ball of radius \(2m_0\) maps into itself, and \(2C_\gamma m_0<1\) makes this map a contraction. Its solution satisfies \(\left\lVert T-D_t\right\rVert \le4C_\gamma\kappa^2m_0^2\). After left multiplication of both factors by \(U_T^*\) the upper diagonal block is exactly \(A_0\) and both mixed blocks vanish.

\hypertarget{j221}{}
\topic{Quadratic order for the first exchange}
In module coordinates the new remainder is exactly

\JSdisplay{\begin{gathered}[c]
p-U_T^*L(T)U_T=D_s+J(T)+E_0,\\
E_0=-N T N^*-J_-(T),\\
E_0=P_-E_0P_-,\\
\left\lVert E_0\right\rVert \le 2\kappa^2m_0+4C_\gamma\kappa^2m_0^2
          \le C_\rho m_0^2 .
\end{gathered}}
The element \(J(T)\) is supported entirely in the second lower receiving interval. After transport back by \(\widehat V\), grid comparison places this interval inside the interior of \(I_s\). By §~\hyperlink{j215}{12.8} the same holds for \(D_s\). Multiplication by \(R\) for the final operators and by \(\sqrt R\) for the factors gives the bounds of \hyperlink{r223x2}{Theorem~8.11}.

\runinheading{Traces and self-commutators.} The total remainder has trace zero. Denote the two transported summands before balancing the traces by \(H^0,E^0\). Choose a positive function \(l(a)\) compactly supported in \(I_s\) with \(\tau(l(a))=1\). Put

\JSdisplay{\begin{gathered}[c]
H^1=H^0-\tau(H^0)l(a),\\
E^1=E^0+\tau(H^0)l(a).
\end{gathered}}
Both now have trace zero and, since \(\left|\tau(H^0)\right|\le\left\lVert E^0\right\rVert\), we still have \(\left\lVert E^1\right\rVert \le C_\rho m^2\). If needed, one can also obtain \(H_{\mathrm{loc}}=\Gamma(z_s)\) and \(E=\Gamma(z_E)\) with

\JSdisplay{\begin{gathered}[c]
\left\lVert z_s\right\rVert ^2\le C_\rho m,\qquad
\left\lVert z_E\right\rVert ^2\le C_\rho m^2,\\
z_j\in\operatorname{her}(\left|\Gamma(z_j)\right|).
\end{gathered}}
Choose \(n=n^*\) as a function of \(a\) compactly supported in \(I_s\) with \(\tau(n)=0\) and \(\tau(\left|n\right|)>0\). Move \(c\left\lVert E^1\right\rVert n\) from \(H^1\) to \(E^1\), where \(c\tau(\left|n\right|)\ge2\). The resulting \(E\) satisfies \(\tau(\left|E\right|)\ge\left\lVert E^1\right\rVert\). For \(H^0\), compression to the old test support of \(N_s\) from §~\hyperlink{j215}{12.8} still gives a trace norm lower bound of order \(m\). Indeed, \(J(T)\) lies in the separated interval \(J_2'\) and \(m_0\le C_\rho e\). Corrections of order \(m^2\) preserve this lower bound for small \(m\). The result \hyperlink{r90x0}{Lemma~1.2} now applies to both operators. A vanishing summand admits the zero factor.

\runinheading{Spectral projections.} Put \(k_r=v_rv_r^*+w_rw_r^*-b\). For every bounded Borel function \(g\) supported in \((R\ell+C_\rho m^2,R]\) we have \(g(k_r)=g(h)\). Indeed, on \(1_{I_s}(a)\) the operator \(a-H_{\mathrm{loc}}\) is below \(R\ell\) for small \(m\), and on the rest of the lower cut-down \(a-H_{\mathrm{loc}}=a\). The perturbation by \(E\) can raise its upper spectral bound by at most \(C_\rho m^2\). On \(P_+\) the operators agree exactly.

\runinheading{Simultaneous norm divisions.} On the \(W\)-region from \(m_{\mathrm f}\) onwards, \(A_\beta\) is the same operator for every \(r\). There \(f_\beta(W)=\beta\). In the preparation on \(J_1\), after addition of \(\beta1\) one interpolates between \(W\) and \(1\), and the inserted expression \(F_\beta-\alpha\) is also independent of \(r\). The \(W\)-region below \(m_{\mathrm f}\) reduces \(A_\beta\) and its spectrum lies below \(J\). Thus \(d(A_\beta)\), the module for \(J\), \(Z\), \(I\) and the entire block equation are the same for all \(r\). Only the positive square roots in the preparation of the factors depend on \(r\), and the dependence is norm continuous. The initial sum has norm one in module coordinates. From \(\left\lVert x\right\rVert ^2\le\alpha\), \(\left\lVert y\right\rVert ^2\le\beta\) and \(\alpha+\beta=1\) we obtain equality in both norm bounds.

\subsection{Two lower subintervals and a reverse rotation}
\hypertarget{j228}{}
\topic{The one-sided spectral projection}
In the following exchange the spaces and both initial factors are fixed. For the resulting family $H_\rho=a-v_rv_r^*-w_rw_r^*$ we compute how the norm changes as the window shrinks. The calculation uses a restricted choice among those allowed by the general localization theorem.

Let \(A=\mathcal Z\), let \(h=\iota_0(H)\) be as in §~\hyperlink{j12}{3.4}, and write \(a=h_+\), \(b=h_-\), \(R=1/2\) and \(s=0.83\). Let the trace \(\tau\) be normalized. For \(\rho>0\) put

\JSdisplay{\begin{gathered}[c]
I_\rho=(Rs,Rs+\rho),\\
P_\rho=1_{I_\rho}(a)\ \in A^{**}.
\end{gathered}}
\hypertarget{j229}{}
\topic{Two lower subintervals and the module maps}
Start with the pair of §~\hyperlink{j215}{12.8} and the one-sided lower cut-downs of §~\hyperlink{j226}{8.5}. In normalized coordinates write

\JSdisplay{\begin{gathered}[c]
\mathcal F=\overline{bA},\quad \mathcal B=\mathcal K(\mathcal F)=\operatorname{her}(b),\\
W=b/R,\qquad p=\widehat V(a/R)\widehat V^*,\\
x^*x+y^*y=W,\\
L_0=xx^*+yy^*=p-D_s-D_t,\\
\alpha=r/R,\qquad \beta=1-\alpha .
\end{gathered}}
Here \(\widehat V\) identifies the modules \(\overline{aA}\) and \(\mathcal F\). The support trace \(\sigma\) is normalized on \(\mathcal F\). Relative to \(\sigma\) both \(p\) and \(W\) are uniformly distributed on \([0,1]\). Fix \(t\in(s,1)\) as in §~\hyperlink{j212}{12.8}. Choose \(\delta>0\) with \(R\delta<\rho\) and \(s+\delta<t\), sufficiently small for §~\hyperlink{j226}{8.5}. With \(\eta>0\) from §~\hyperlink{j215}{12.8} and a sufficiently fine grid, §§~\hyperlink{j218}{12.8} and \hyperlink{j226}{8.5} give

\JSdisplay{\begin{aligned}[c]
S&=1_{(s+\delta/40,\,s+\delta)}(p),\\
D_s&=SD_sS,\\
K&=[t-0.55\eta,\,t-0.023\eta],\\
P&=1_K(p),\qquad D_t=PD_tP .
\end{aligned}}
The two remainders are independent of \(r\). For fixed intervals \(m_0=\left\lVert D_t\right\rVert\) and \(\left\lVert D_s\right\rVert \le C_{\delta,\eta}m_0\) may be arbitrarily small. In the free interval \(J_2\Subset(s+\delta/8,s+\delta/5)\) of §~\hyperlink{j218}{12.8} every \(W\)-cut-down reduces both factors. There they are \((W-\beta1)^{1/2}\) and \(\sqrt\beta\,1\).

Choose two open intervals \(U,V\) with disjoint closures in \(J_2\), and inside them choose \(U_0\Subset U\) and \(V_0\Subset V\). Choose the lower intervals first and then take \(\eta\) small enough that the open interval \(O\) satisfies

\JSdisplay{\begin{gathered}[c]
\begin{aligned}[c]
&K\Subset O=(t-0.60\eta,\,t-0.010\eta)\\
&\quad{}\Subset(s+\delta,t),
\end{aligned}\\
\begin{aligned}[c]
&\operatorname{len}(O)<\operatorname{len}(U_0)\\
&\quad{}<\operatorname{len}(U)<\operatorname{len}(V_0).
\end{aligned}
\end{gathered}}
The receiving interval for §~\hyperlink{j215}{12.8} lies in a region \(J_1\) separated from \(J_2\). For the lower \(W\)-cut-down \(E=1_{U\cup V}(W)\) we have \(E\le S\). Choose the grid after the intervals. The closures of \(U,V\) lie strictly inside the lower bounds for \(p\) from §~\hyperlink{j226}{8.5}. Grid comparison with continuous intermediate cutoffs as in §§~\hyperlink{j211}{12.8} and \hyperlink{j226}{8.5} gives the inclusion.

For \(T=p,W\) and an open interval \(G\) let \(\mathcal F_T(G)=\overline{f_G(T)\mathcal F}\), where \(f_G\ge0\) is continuous and positive precisely on \(G\). The strict length inequalities and strict comparison in \(\mathcal Z\) give the corresponding order of the Cuntz classes. In stable rank one this yields two isometric module embeddings as in §~\hyperlink{j208}{12.8} by Theorem 3 of Coward, Elliott and Ivanescu.

\JSdisplay{\begin{gathered}[c]
I:\mathcal F_p(O)\longrightarrow\mathcal F_W(U_0),\\
J:\mathcal F_W(U)\longrightarrow\mathcal F_W(V_0).
\end{gathered}}
Take adjoints in the bidual, extending by zero on the orthogonal complement of the source support. If \(T\) is compact on the respective source module, then \(IT\) or \(JT\), respectively, and their products with the adjoint embeddings are compact on the corresponding modules. This follows first for rank-one operators from \(I\theta_{\xi,\zeta}=\theta_{I\xi,\zeta}\) and then by norm closure.

\hypertarget{j230}{}
\topic{The first rotation produces a copy of the upper final sum}
Choose continuous cutoffs \(0\le d,\chi,k,q_V\le1\) satisfying

\JSdisplay{\begin{aligned}[c]
d,\chi&\in C_c(O),\qquad  d=1\text{ on }K,\\
\chi&=1\text{ on }\operatorname{supp}d,\\
k&\in C_c(U),\qquad  k=1\text{ on }\overline{U_0},\\
q_V&\in C_c(V),\qquad  q_V=1\text{ on }\overline{V_0}.
\end{aligned}}
First modify both positive factors on the reducing \(V\)-module. For their new squares take \(F_V,W-F_V\) there, with

\JSdisplay{\begin{aligned}[c]
F_V={}&W-\beta1+q_V(W)(t1-W)\\
&+(JI)\chi(p)(p-t1)\chi(p)(JI)^* .
\end{aligned}}
On \(1_{V_0}(W)\) the first two terms sum to \((t-\beta)1\). The last term is supported there, is negative and has norm at most \(t-\inf O\). Since \(\sup V<\inf O\), the element \(F_V\) dominates \(W-\beta1\) there as well. On the rest of the \(V\)-module the formula interpolates between \(W-\beta1\) and \((t-\beta)1\). It follows that

\JSdisplay{\begin{aligned}[c]
0\le W-\beta1&\le F_V\le(t-\beta)1\le\alpha1,\\
0&\le W-F_V\le\beta1 ,
\end{aligned}}
since \(\alpha\le3/4<\inf V\). Replace the old factors on \(V\) by the positive square roots. The differences of the two squares are compact on \(\mathcal F_W(V)\). By continuous functional calculus in the quotient, the differences of their square roots are compact as well. They can be inserted as compact changes to the old factors in \(\mathcal B\). The initial and final sums remain \(W\) and \(L_0\) because both the old and new squares sum to \(W\) on \(V\).

Let \(F\) be the first left product after this preparation and let \(\widetilde x,\widetilde y\) be the prepared factors. Rotate only \(\widetilde x\) on the left by

\JSdisplay{\begin{aligned}[c]
&S_1=\exp\left(\frac{\pi}{2}\left(Jk(W)-(Jk(W))^*\right)\right)\\
&\quad{}\in1+\mathcal B .
\end{aligned}}
The new final sum is \(L_1=L_0+C\). With \(\gamma=\inf(U\cup V)\) we have

\JSdisplay{\begin{aligned}[c]
C&=S_1FS_1^*-F=ECE,\\
\sigma(C)&=0,\\
\left\lVert C\right\rVert &\le t-\gamma .
\end{aligned}}
Indeed, \(E\) reduces \(F\), the operator \(S_1\) is the identity outside \(E\), and on \(E\) both conjugated products lie between \((\gamma-\beta)1\) and \((t-\beta)1\). On \(E\) the element \(F+\beta1\) is independent of \(r\). Thus \(C\) is also independent of \(r\).

On \(I\mathcal F_p(O)\) we have \(k(W)=1\). The rotation takes \(I\xi\) to \(JI\xi\) and \(JI\xi\) to \(-I\xi\). From \(\chi d=d\) we obtain

\JSdisplay{\begin{aligned}[c]
FJI d(p)&=JI(p-\beta1)d(p),\\
(S_1FS_1^*)I d(p)&=I(p-\beta1)d(p).
\end{aligned}}
On the range of \(I\) the second left product still acts as \(\beta1\). Thus on entire columns

\JSdisplay{L_1I d(p)=I p\,d(p).}
\hypertarget{j234}{}
\topic{The reverse rotation of the first factor cancels the large norm contribution}
Use the normalized coordinates of §§~\hyperlink{j229}{12.9} and \hyperlink{j231}{8.6}. In \(\mathcal B=\mathcal K(\overline{bA})\) let \(W=b/R\), \(p=\widehat V(a/R)\widehat V^*\) and \(\beta=1-r/R\). For the pair of §~\hyperlink{j215}{12.8} write

\JSdisplay{\begin{gathered}[c]
F_0=xx^*,\qquad A_\beta=F_0+\beta1,\\
L_0=p-D_s-D_t,\qquad m_0=\left\lVert D_t\right\rVert .
\end{gathered}}
Choose the lower receiving intervals \(U,V\), the upper source region \(O\) and the embeddings \(I,J\) as in §~\hyperlink{j229}{12.9}. Then

\JSdisplay{\begin{gathered}[c]
\begin{aligned}[c]
&E=1_{U\cup V}(W)\le S\\
&\quad{}=1_{(s+\delta/40,\,s+\delta)}(p),
\end{aligned}\\
O=(t-0.60\eta,\,t-0.010\eta),\\
D_s=SD_sS,\\
D_t=P D_t P,\qquad P=1_K(p).
\end{gathered}}
Here \(K\Subset O\) and \(R\delta<\rho\). The cutoff \(d=d(p)\) from §~\hyperlink{j230}{12.9} is compactly supported in \(O\) with \(0\le d\le1\) and \(dP=P\). Preparation on the \(V\)-module gives the factors \(\widetilde x,\widetilde y\) and the first final product \(F=\widetilde x\widetilde x^*\). With the lower rotation \(S_1\) of §~\hyperlink{j230}{12.9} put

\JSdisplay{\begin{gathered}[c]
F_1=S_1 F S_1^*,\\
C=F_1-F=ECE .
\end{gathered}}
The preparation and \(S_1\) act only on the reducing cut-down \(E\). Hence \(F_1-F_0=E(F_1-F_0)E\). The column formula for the first final product of §~\hyperlink{j230}{12.9} reads

\JSdisplay{F_1 I d=I(p-\beta1)d .}
\runinheading{Estimate on the source region.} With \(u=\left\lVert z\right\rVert\) and the scalar shift \(\lambda=2u\) of §~\hyperlink{j224}{8.5}, we have for fixed intervals

\JSdisplay{\left\lVert (A_\beta-p)d\right\rVert \le C_{\delta,\eta}m_0 .}
Indeed, take \(H'=\widehat p-L\) of §~\hyperlink{j209}{12.8} in the present coordinates, so \(\widehat p=p\), and put \(e=\left\lVert H'\right\rVert\). On the entire columns of \(d\) we have \(H'd=(p-W)d\). The interval enlarged by the grid margins lies above \(M_*\) and below \(t\). Both subtracted terms of §~\hyperlink{j213}{12.8} vanish there, and the uncorrected final sum acts as \(W\). By §§~\hyperlink{j215}{12.8} and \hyperlink{j225}{8.5} we have

\JSdisplay{(A_\beta-p)d=(W-p)d-K_{2u}d+\Delta d .}
The exchange term in the first lower receiving interval annihilates \(d\). Now \(\left\lVert K_{2u}\right\rVert +\left\lVert \Delta\right\rVert \le C_{\delta,\eta} e\) and \(e\le m_0\) by §§~\hyperlink{j218}{12.8} and \hyperlink{j224}{8.5}. The whole column \((A_\beta-p)d\) is independent of \(r\). On it \(-\beta1\) cancels against \(+\beta1\). For \(e=0\) use the uncorrected factors directly.

For \(\zeta=+1,-1\) choose

\JSdisplay{\begin{aligned}[c]
G&=I d,\\
U_\zeta&=\exp\left(\zeta\frac{\pi}{2}(G-G^*)\right),\\
x_\zeta&=S_1^* U_\zeta S_1\widetilde x,\qquad
y_\zeta=U_\zeta\widetilde y .
\end{aligned}}
Both unitaries \(U_\zeta\) perform the common rotation of §~\hyperlink{j231}{8.6}. On \(P\) they act as \(\zeta I\) and both fix \(L_0+C+D_t\). In \(x_\zeta\) this is followed by the reverse rotation \(S_1^*\). Write

\JSdisplay{\begin{gathered}[c]
M_\zeta=U_\zeta F_1U_\zeta^*-F_1,\\
D_\zeta=p-x_\zeta x_\zeta^*-y_\zeta y_\zeta^* .
\end{gathered}}
The common rotation alone gives the remainder \(D_s-C+ID_tI^*\). The reverse rotation adds \(C+M_\zeta-S_1^*M_\zeta S_1\) to the remainder. Consequently

\JSdisplay{D_\zeta=D_s+ID_tI^*+M_\zeta-S_1^*M_\zeta S_1 .}
The column formula gives \([F_1,G]=-I d(A_\beta-p)\). Hence the adjoint commutator is also small in norm. Integrating the derivative of \(u\mapsto e^{u(G-G^*)}F_1e^{-u(G-G^*)}\) gives

\JSdisplay{\begin{gathered}[c]
\left\lVert M_\zeta\right\rVert \le\pi\left\lVert (A_\beta-p)d\right\rVert ,\\
\begin{aligned}[c]
&\left\lVert D_\zeta\right\rVert \le\left\lVert D_s\right\rVert +m_0+2\pi\left\lVert (A_\beta-p)d\right\rVert\\
&\quad{}\le C'_{\delta,\eta}m_0 .
\end{aligned}
\end{gathered}}
The same integral formula shows that \(M_\zeta\) is independent of \(r\). Since \(S_1(1-S)=1-S\), we have \((1-S)D_\zeta(1-S)=0\). All operations on the prepared factors are left multiplications by unitaries. This preserves both initial products, their norms and continuity in \(r\) from §~\hyperlink{j231}{8.6}. Transport back by \(\sqrt R\,\widehat V^*\) gives \(v_{r,\zeta},w_{r,\zeta}\) and \(H_\zeta=R\widehat V^*D_\zeta\widehat V\). The trace formula follows from \(\tau(a)=\tau(b)\).

\clearpage\section*{Conclusions and open questions}\phantomsection\addcontentsline{toc}{section}{Conclusions and open questions}
The trace criterion settles the existence of a single self-commutator for self-adjoint $h\in\mathcal Z$ in the hereditary subalgebra generated by $|h|$. For the explicit element $h_0=\iota_0(H)$, comparison of the finite-dimensional fibre traces with the unique trace of the limit explains how an exact factorization becomes possible in the limit despite the obstruction at every trace-compatible finite stage.

\runinheading{Attainment of the norm infima.} For the fixed $h_0$ we have $\inf_{\Gamma(z)=h_0}\|z\|^2=1/2$ and $\inf_{[x,y]=h_0}\|x\|\|y\|=1/4$. For each equation the existence of minimizing factors in the original copy remains open. The explicit dense families and the constructions in the tracial factor give answers under their respective hypotheses.

\runinheading{Two factors between the sign supports.} For $a=(h_0)_+$, $b=(h_0)_-$ and $0<t<R$ the remaining question is whether $\overline{a\mathcal Z b}$ contains a pair satisfying
\JSdisplay{\begin{gathered}[c]
v^*v+w^*w=b,\quad vv^*+ww^*=a,\\
\|v\|^2=t,\quad\|w\|^2=R-t.
\end{gathered}}
Even $t=R/2=1/4$ is open for the initially chosen embedding. Three factors attain every positive critical split exactly. With two factors in $\mathcal Z$, both product equations and one critical norm can be attained exactly, with the other norm arbitrarily close to its critical value. The sharp upper spectral bounds in the tracial factor impose further necessary conditions.

\runinheading{General trace-zero elements.} For $x\in\mathcal Z$ satisfying $\tau(x)=0$ the main theorem gives $x=\Gamma(z)+\mathrm i\Gamma(w)$. Whether a single ordinary commutator suffices for every such $x$, including non-self-adjoint elements, remains open here.
\clearpage\section*{Index of examples}\phantomsection\addcontentsline{toc}{section}{Index of examples}
\topic{Matrix examples and embeddings}\begingroup\small\setlength{\parskip}{2pt}
\noindent\hyperref[ex1]{An explicit family on an interval with nilpotency index three}\nobreak\hfill\,p.\,\pageref{ex1}\par
\noindent\hyperref[ex3]{A square-zero model giving norm-dense approximation}\nobreak\hfill\,p.\,\pageref{ex3}\par
\noindent\hyperref[ex5]{A prescribed minimum number of factors and an error of $1/18$ when three are required}\nobreak\hfill\,p.\,\pageref{ex5}\par
\noindent\hyperref[ex11]{The central coordinate function after a change of stage}\nobreak\hfill\,p.\,\pageref{ex11}\par
\noindent\hyperref[ex13]{A nonlinear example with monotone fibre trace}\nobreak\hfill\,p.\,\pageref{ex13}\par
\noindent\hyperref[ex12]{The Hölder-continuous element $H$ at positive distance at every finite stage}\nobreak\hfill\,p.\,\pageref{ex12}\par
\noindent\hyperref[ex25]{Nearby embeddings of the same building block}\nobreak\hfill\,p.\,\pageref{ex25}\par
\noindent\hyperref[ex86]{Two attained norm minima and an unattained infimum}\nobreak\hfill\,p.\,\pageref{ex86}\par
\noindent\hyperref[ex88]{The asymmetric element $u^2-1/3$}\nobreak\hfill\,p.\,\pageref{ex88}\par
\endgroup
\topic{Positive decompositions, supports and moments}\begingroup\small\setlength{\parskip}{2pt}
\noindent\hyperref[ex117]{The Hopf line bundle over $S^2$}\nobreak\hfill\,p.\,\pageref{ex117}\par
\noindent\hyperref[ex123]{Arbitrarily many common factors can be necessary in the full algebra}\nobreak\hfill\,p.\,\pageref{ex123}\par
\noindent\hyperref[ex133]{Exactly two common factors with a prescribed split of squared norms}\nobreak\hfill\,p.\,\pageref{ex133}\par
\noindent\hyperref[ex134]{Error for unequal squared norms in an endpoint fibre}\nobreak\hfill\,p.\,\pageref{ex134}\par
\noindent\hyperref[ex144]{Two models with a common prescribed functional calculus}\nobreak\hfill\,p.\,\pageref{ex144}\par
\noindent\hyperref[ex155]{Power moments and resolvents of the uniform distribution}\nobreak\hfill\,p.\,\pageref{ex155}\par
\noindent\hyperref[ex167]{Identical tracial distributions with different eigenspaces}\nobreak\hfill\,p.\,\pageref{ex167}\par
\noindent\hyperref[ex175]{Exact squared norms $1/4$ and $1/4+\delta$ with equal trace contributions}\nobreak\hfill\,p.\,\pageref{ex175}\par
\noindent\hyperref[ex190]{A boundary moment with an unattained infimum}\nobreak\hfill\,p.\,\pageref{ex190}\par
\noindent\hyperref[ex193]{A cosine test with two prescribed moments}\nobreak\hfill\,p.\,\pageref{ex193}\par
\endgroup
\topic{Local errors, coefficients and spectral profiles}\begingroup\small\setlength{\parskip}{2pt}
\noindent\hyperref[ex222]{The quadratic remainder of a $2\times2$ matrix}\nobreak\hfill\,p.\,\pageref{ex222}\par
\noindent\hyperref[ex237]{A matrix test for the off-diagonal corner}\nobreak\hfill\,p.\,\pageref{ex237}\par
\noindent\hyperref[ex249]{Three linearly dependent factors in the same two-dimensional space}\nobreak\hfill\,p.\,\pageref{ex249}\par
\noindent\hyperref[ex263]{A counterexample with a coefficient algebra without a trace}\nobreak\hfill\,p.\,\pageref{ex263}\par
\noindent\hyperref[ex283]{Support and trace of a remainder factor between the sign supports}\nobreak\hfill\,p.\,\pageref{ex283}\par
\noindent\hyperref[ex285]{The off-diagonal matrix entry at the norm boundary}\nobreak\hfill\,p.\,\pageref{ex285}\par
\noindent\hyperref[ex289]{A folded coordinate with a prescribed lower bound on the error}\nobreak\hfill\,p.\,\pageref{ex289}\par
\noindent\hyperref[ex294]{Spectral cells with identical power sums}\nobreak\hfill\,p.\,\pageref{ex294}\par
\noindent\hyperref[ex299]{Bounds $1/600$ and $1/1200$ with equal second moments of the remainders}\nobreak\hfill\,p.\,\pageref{ex299}\par
\noindent\hyperref[ex301]{Identical tracial data with a fixed second factor}\nobreak\hfill\,p.\,\pageref{ex301}\par
\noindent\hyperref[ex308]{A singular profile in the tracial factor}\nobreak\hfill\,p.\,\pageref{ex308}\par
\noindent\hyperref[ex315]{A quartic profile with two interior extrema}\nobreak\hfill\,p.\,\pageref{ex315}\par
\noindent\hyperref[ex324]{An exact equality set and the middle-thirds Cantor set}\nobreak\hfill\,p.\,\pageref{ex324}\par
\noindent\hyperref[ex322]{A prescribed singular spectral measure}\nobreak\hfill\,p.\,\pageref{ex322}\par
\noindent\hyperref[ex330]{Both sharp upper bounds at half the trace}\nobreak\hfill\,p.\,\pageref{ex330}\par
\endgroup
\clearpage
\phantomsection
\end{document}